\documentclass[notitlepage, 12pt]{report}

\usepackage[utf8]{inputenc}
\usepackage[T1]{fontenc}
\usepackage{tipa}
\usepackage{dsfont}
\usepackage{xcolor} 
                    
\usepackage{a4wide}                  
\usepackage[margin=2cm]{geometry}
\usepackage{mathrsfs}
\usepackage{comment}
\usepackage{graphicx}
\usepackage{tikz} 
\usepackage{url}

\usepackage[russian, english]{babel}

\usepackage{amsmath}
\usepackage{amsfonts}
\usepackage{amssymb}
\usepackage{amsthm}

\usepackage{enumitem}
\usepackage{csquotes}
\usepackage{mathdots}
\usepackage{placeins}
\usepackage{cite}

\usepackage{hyperref}

\newcommand{\dd}{\textup{d}}
\newcommand{\w}{u}
\newcommand{\rw}{\mathrm{w}}
\newcommand{\uu}{\tau}
\newcommand{\ii}{\mathbf{i}}
\newcommand{\oo}{\mathrm{O}}
\newcommand{\Li}{\mathrm{Li}}
\newcommand{\NN}{\mathbb{N}}
\newcommand{\ZZ}{\mathbb{Z}}
\newcommand{\QQ}{\mathbb{Q}}
\newcommand{\RR}{\mathbb{R}}
\newcommand{\CC}{\mathbb{C}}
\newcommand{\GG}{\mathbf{G}}
\newcommand{\RE}{\operatorname{Re}}
\newcommand{\IM}{\operatorname{Im}}
\newcommand{\RES}{\operatorname{Res}}
\newcommand{\calFbar}{\overline{\mathcal{F}}}
\newcommand{\qbar}{\overline{\mathbb{Q}}}

\newcommand{\intervv}[1]{\lbrack\!\lbrack #1 \rbrack\!\rbrack}
\DeclareMathOperator{\degtr}{degtr}

\newcommand{\tantie}{\foreignlanguage{russian}{\CYREREV}}
\newcommand{\antie}{\text{\tantie}}

\newcommand{\pFq}[5]{%
  \, _{#1}F_{#2}\left[
  \genfrac{}{}{0pt}{}{#3}{#4};{#5}\right]}

\theoremstyle{definition}
\newtheorem{thm}{Theorem}[chapter]
\newtheorem*{dem}{Proof}
\newtheorem{rem}[thm]{Remark}
\newtheorem{cor}[thm]{Corollary}
\newtheorem{ex}[thm]{Example}
\newtheorem{lem}[thm]{Lemma}
\newtheorem{prop}[thm]{Property}
\newtheorem{propo}[thm]{Proposition}
\newtheorem{df}[thm]{Definition}
\newtheorem{conj}[thm]{Conjecture}
\newtheorem{ques}[thm]{Question}
\newtheorem{nota}[thm]{Notation}
\newtheorem*{thm*}{Theorem}
\newtheorem*{cor*}{Corollary}
\newtheorem*{lem*}{Lemma}

\allowdisplaybreaks
\begin{document}

\title{Explicit asymptotic expansion of hypergeometric functions and applications}
\date\today
\author{Marc Coulomb\footnote{Universit\'e Paris-Saclay, CNRS, Laboratoire de math\'ematiques d'Orsay, 91405 Orsay, France.
}}
\maketitle

\begin{center}
\textbf{Abstract}
\end{center}

We write out explicitly in full the asymptotic expansion, in any allowed large sector, of entire hypergeometric functions, including when some parameters are repeated. We begin by writing explicitly the analytic continuation of $\pFq{q+1}{q}{}{}{}$, then we make explicit, one by one, all the quantities involved in the Fischler-Rivoal 2016 theorem giving the asymptotic expansion of any $E$-function. We specialize it to about ten examples: we recover and generalize known results on classical special functions. We then make explicit the asymptotic expansion matrix of the hypergeometric differential equation, including when some parameters are repeated. We invert this matrix by factorizing it into a product of 8 matrices, which allows us to obtain explicitly the Borel-Laplace summations of hypergeometric divergent series and the Stokes matrices of all anti-Stokes directions associated with the hypergeometric differential equation.
\vspace{2cm}

Use of A.I.: This document is a preliminary version of my thesis, supervised by Stéphane Fischler at the University of Paris-Saclay, begun in September 2024 and which I expect to defend in 2027. Artificial intelligence tools have been used mainly to assist me in the drafting of this manuscript (correction of \LaTeX{} bugs, translation into English, bibliography, search of motivations for the introduction) and for the detection of potential mathematical errors. This manuscript is above all the result of my own work, the essential part of which was already completed before April 2026.

\tableofcontents

\cleardoublepage

\chapter{Introduction, motivations and principal results}

\section{The hypergeometric functions}

Introduced by Euler \cite{Euler1748} and systematized by Gauss \cite{Gauss1812}, the hypergeometric functions occupy a central place in the theory of special functions. Numerous special functions (see Chapter 5 for some examples) occurring in mathematical physics can be expressed in terms of hypergeometric functions, possibly at the price of elementary operations and/or of a change of variable.
\bigskip

A generalized hypergeometric function (see Section \ref{section def pFq}) is formally defined by:
\begin{equation}
\pFq{p}{q}{a_1, \ldots, a_p}{b_1, \ldots, b_q}{z} := \sum_{n=0}^{+\infty} \frac{(a_1)_n \ldots (a_p)_n}{(1)_n (b_1)_n \ldots (b_q)_n} z^n \label{def pFq introduction}
\end{equation}
where~ $p$, $q \in \mathbb{N}$, $a_1$, $\ldots$, $a_p \in \CC$, $-b_1$, $\ldots$, $-b_q \in \CC\setminus\mathbb{N}$ and $(a)_n := \prod\limits_{k=0}^{n-1} (a+k)$ denotes the Pochhammer symbol (see Section \ref{section pochhammer}). Throughout this text we write $\NN=\{0,1,2,\cdots\}$ and $\NN^{*}=\{1,2,\cdots\}$.
\bigskip

If $p \leq q $, the series $\pFq{p}{q}{-}{-}{z}$ defines an entire function on $\CC$. If $ p = q + 1 $, the series converges in the disk $ |z| < 1 $ and can be analytically continued to $\CC\setminus\left[1,+\infty\right[$. If $p \geq q + 2$, the series diverges for all $z \in \CC^*$, unless one of the $a_i$ is a non-positive integer.
\bigskip

The function $\pFq{p}{q}{a_1, \ldots, a_p}{b_1, \ldots, b_q}{z}$ is a solution of the hypergeometric differential equation $L_{p,q}~y(z) = 0$ where
\begin{equation}
L_{p,q} := \delta \prod_{j=1}^q (\delta + b_j - 1) - z \prod_{i=1}^p (\delta + a_i) \quad\text{and}\quad \delta := z \frac{d}{dz}~~.
\label{eq Lpq de l'intro}
\end{equation}
When $p\leq q$, the point at infinity is an irregular singularity, which explains the richness of the associated asymptotic phenomena.
\bigskip

\section{Asymptotic expansion and Borel-Laplace summation}

For more on asymptotic expansions in a large sector, see for example \cite{loday1991classification, ramis1993series, DAGevrey, DAintroduction}. We refer to \cite{fischler2016arithmetic} for the following definition which is suitable when $f(z)$ is an $E$-function (see Definition \ref{def E fonction}), for instance $\pFq{p}{q}{a_1, \ldots, a_p}{b_1, \ldots, b_q}{z^{\kappa}}$ with $p \leq q $ and $\kappa=q-p+1$.

\begin{df}
Let $\theta \in \RR$, and $\Sigma \subset \mathbb{C}$, $S \subset \mathbb{Q}$, $T \subset \mathbb{N}$ be finite subsets. Given complex numbers $c_{\rho, \alpha, i, n}$, we write
\label{def DA intro}
\begin{equation}
    f(z) \underset{z \to \infty}\approx \sum_{\rho \in \Sigma} e^{\rho z} \sum_{\alpha \in S} \sum_{i \in T} \sum_{n=0}^{+\infty} c_{\rho, \alpha, i, n} z^{-n-\alpha} (\log(1/z))^i
\label{DA}
\end{equation}
and we say that the right-hand side is the asymptotic expansion of $f(z)$ in a large sector bisected by the direction $\theta$, if there exist $B \in \RR$, $~\varepsilon, R, C > 0$ and, for every $\rho$ in $\Sigma$, a function $f_{\rho}(z)$ holomorphic on
\[
U = \{ z \in \mathbb{C} \, | \, |z| > R, \, \theta - \frac{\pi}{2} - \varepsilon < \arg(z) < \theta + \frac{\pi}{2} + \varepsilon \},
\]
such that
\[
f(z) = \sum_{\rho \in \Sigma} e^{\rho z} f_{\rho}(z)
\]
and
\[
|f_{\rho}(z) - \sum_{\alpha \in S} \sum_{i \in T} \sum_{n=0}^{N-1} c_{\rho, \alpha, i, n} z^{-n-\alpha} (\log(1/z))^i| \leq C^{N} N! |z|^{B-N}
\]
for all $z \in U$ and all $N \ge 0$.
\end{df}

Numerous examples of asymptotic expansions are given in Chapter 5. 

\begin{rem}
\label{rem def DA autre que E fct}
There is uniqueness \cite[Lemma 1 page 42]{fischler2016arithmetic} of the function giving an asymptotic expansion in this setting (namely of the right-hand side of (\ref{DA})), because it holds in a large sector of opening $>\pi$. We choose the symbol $\underset{z \to \infty}\approx$ to mark this uniqueness and to show the difference between this complete asymptotic expansion and a simple asymptotic behaviour. We will keep this same notation $\underset{z \to \infty}\approx$ for an asymptotic expansion of an $E$-function (see Definition \ref{def E fonction}) evaluated at $z^{\mu}$; this time the large sector will be of opening $>\frac{\pi}{|\mu|}$.
\end{rem}

When crossing certain critical half-lines of the complex plane, known as anti-Stokes direction (or Stokes directions or singular directions), the coefficient of the exponentially subdominant (or non-dominant) term in an asymptotic expansion may undergo discontinuous jumps. These jumps are encoded by unipotent matrices called Stokes matrices (see examples in Chapter 5).
\bigskip

Let us add finally that asymptotic expansion possesses good stability properties: it is compatible with the usual algebraic operations, as well as with derivation and integration (taking care of the constant of integration). Moreover there is a converse to the asymptotic expansion, known as Borel-Laplace summation, also referred to as 1-summation.
\bigskip

The Borel transform of a power series without constant term is formally defined (see for instance \cite{ramis1993series}) by:
$$\widehat{\mathscr{B}}\left(z \mapsto \sum_{n=0}^{+\infty} a_n z^{-n-1}\right) :=\left(\xi \mapsto \sum_{n=0}^{+\infty} \frac{a_n}{n!} \xi ^n\right) $$
and the Laplace transform in a direction $-\theta$ by:
$$\mathscr{L}_{\theta}(\xi \mapsto y(\xi) ) := \left(z \mapsto \int_{0}^{e^{-\ii\theta} \infty} y(\xi) e^{-\xi z}d\xi \right)  $$
in case this is a convergent integral. Then, the 1-summation or Borel-Laplace summation of $f$ is defined by:
$$\mathscr{L}_{\theta} \circ \widehat{\mathscr{B}}(f)$$
and we write $f \overset{1}{=} \mathscr{L}_{\theta} \circ \widehat{\mathscr{B}}(f)$ to express that $\mathscr{L}_{\theta} \circ \widehat{\mathscr{B}}(f)$ is the 1-summation of $f$. The important point is that, under suitable assumptions (for instance if $f(z)=\pFq{q+1}{p-1}{a_1, \ldots, a_{q+1}}{b_1, \ldots, b_{p-1}}{\frac{1}{z^{\kappa}}}$ with $p \leq q $, $\kappa=q-p+1$ and $\theta$ is not an anti-Stokes direction) we have the following asymptotic expansion in a large sector bisected by $\theta$:
$$\mathscr{L}_{\theta} \circ \widehat{\mathscr{B}}(f)(z) \underset{z \to \infty}\approx f(z).$$

\begin{rem}
Let us give a small heuristic (for $\theta=0$): \\
$$\sum_{k \geq 0} u_{k} t^{-k-1} = \sum_{k \geq 0} \frac{u_{k}}{k!} t^{-k-1} \int_{0}^{+\infty} \xi^k e^{-\xi} d\xi = \sum_{k \geq 0} \frac{u_{k}}{k!} \int_{0}^{+\infty} \xi^k e^{-\xi t} d\xi$$ \\
Thus, 1-summation amounts to formally permuting a limit and an integral:
$$\sum_{k \geq 0} u_{k} t^{-k-1} \overset{1}{=} \int_{0}^{+\infty} \left( \sum_{k \geq 0} \frac{u_{k}}{k!} \xi^k \right) e^{-\xi t} d\xi$$
In particular, when the interchange is licit, this shows that 1-summation coincides with summation in the usual sense and therefore, more generally, that it extends it. 
\end{rem}

\section{Motivations and perspectives}

The primary motivations of this work, which will be seen in detail in Sections 1.3.3 and 1.3.4, were in number theory. Nevertheless, this work is at the interface of many other domains, of which we will say a few words in Sections 1.3.1 and 1.3.2, be it in analysis, in mathematical physics, in combinatorics, in algorithmics, in differential algebra, etc.

\subsection{Analytic and algorithmic motivations}

The formulas appearing in this manuscript employ combinatorial objects (Bell polynomials, Stirling numbers, symmetric functions) that are well-suited for implementation. Consequently, it becomes feasible with the help of a computer algebra software to explicitly determine asymptotic expansions, Borel-Laplace summations, and Stokes matrices for hypergeometric functions, without requiring genericity assumptions; this would overcome the limitations of existing computer algebra systems. Furthermore, it is likely possible to automate this process by incorporating Zeilberger’s reduction method \cite{Zeilberger1990}, which allows for the identification of hypergeometric functions.
\bigskip

From the point of view of analysis, the deepened study of asymptotic expansions of hypergeometric functions answers a fundamental need of global understanding of the solutions of linear differential equations in the complex plane. In particular, following \cite{zeropFq,zeroasymppFq,zeropFqSokal2022, SFzeroEfct2026}, and with the results of this manuscript, it is perhaps possible to better understand the properties of the zeros of hypergeometric $E$-functions.
\bigskip

The Stokes phenomenon (passage from one angular sector to another across anti-Stokes directions) and resurgence are well put in light in this manuscript. The universality of hypergeometric functions confers to these results a broad significance (see Chapter 5) and provides a unified vision of certain analytic properties of special functions.
\bigskip

\subsection{Algebraic motivations: the differential Galois group}

The reconstruction of a differential equation from its monodromy and Stokes data is a central problem, called the Riemann-Hilbert problem. With the results of this manuscript, the model case of hypergeometric equations (\ref{eq Lpq de l'intro}) is henceforth explicit.
\bigskip

The explicit determination of monodromy and Stokes matrices also opens the way to an effective description of the differential Galois group. Indeed, according to the Picard-Vessiot theory and the density theorem of Ramis, see \cite{GaloisRamis1985} \cite[Proposition 1.3.27 page 20]{GaloisSinger2006} \cite{GaloisBeukersnFn-1} \cite[Theorem 1.15 page 370]{GaloisMitschi1996} and \cite{GaloisLoday1994,GaloisvanderPut2003,GaloisDreyfusthese2013}, the differential Galois group $\mathcal{G}_{PV}$ of a linear differential equation is the Zariski closure of the group generated by the local monodromy matrices around regular singularities, the formal monodromy matrices around irregular singularities, as well as the exponential torus and the Stokes matrices associated to singular directions. The explicit formulas obtained in this manuscript provide thus effective generators, in the sense of Zariski density, of $\mathcal{G}_{PV}$ for generalized hypergeometric equations.
\bigskip

\subsection{Arithmetic motivations: transcendence and irrationality}

From the point of view of number theory, the deepened study of asymptotic expansions of hypergeometric functions gives a large collection of examples that could be used to find new Diophantine results. For more details see \cite{survol2022, Fresannote2023}.
\bigskip

The study of arithmetic properties of values of special functions finds one of its most fecund formulations in the works of Siegel at the end of the 1920s \cite{Siegel}. Wishing to generalize the classical theorems of Hermite and Lindemann on the transcendence of values of the exponential function, Siegel introduced two fundamental classes of power series solutions of linear differential equations with rational coefficients: the $E$-functions and the $G$-functions. Let us denote by $\qbar \subset \mathbb{C}$ the field of algebraic numbers.

\begin{df} A power series $ F(z) = \sum_{n=0}^{+\infty} \frac{a_n}{n!} z^n \in \qbar [[z]] $ is called an $E$-function if:
\label{def E fonction}
\begin{enumerate}[label=\roman*)]
    \item $F(z)$ is a solution of a non-zero linear differential equation with coefficients in $\qbar (z)$.
    \item There exists a constant $C > 0$ such that for all $\sigma \in \mathrm{Gal}(\qbar /\mathbb{Q})$ and all $n \geq 0$, one has $|\sigma(a_n)| \leq C^{n+1}$.
    \item There exist a constant $D > 0$ and a sequence of integers $d_n$, with $1 \leq d_n \leq D^{n+1}$, such that the $d_n a_m$ are algebraic integers for all $m \leq n$.
\end{enumerate}
\end{df}

\begin{df} For an $E$-function $E(z) = \sum_{n=0}^{+\infty} \frac{a_n}{n!} z^n \in \qbar [[z]]$, we call associated $G$-function the series $\sum_{n=0}^{+\infty} a_n z^n \in \qbar [[z]]$ and associated $\antie$-function (following André \cite{andre2000series}) the series $\sum_{n=0}^{+\infty} a_n n! z^n \in \qbar [[z]]$.
\end{df}

One remarks that point (i) implies that the $a_n$ all belong to a certain number field $K$, so that at point (ii), there are only a finite number of Galois conjugates $\sigma(a_n)$ to consider, namely for $\sigma \in \mathrm{Gal}(K/\mathbb{Q})$ (supposing for simplicity that $K$ is a Galois extension of $\mathbb{Q}$).
\bigskip

The $E$-functions are entire and form a ring stable by derivation $\frac{d}{dz}$ and by integration $\int_0^z$.
\bigskip

Siegel proved that, for all integers $q \geq p \geq 0$, the series
\begin{equation}
\pFq{p}{q}{a_1, \ldots, a_p}{b_1, \ldots, b_q}{z^{q - p + 1}}
\label{pFq = E fonction}
\end{equation}
is an $E$-function when $a_j \in \QQ$ and $b_j \in \QQ \setminus -\NN$ for all $j$. He called them hypergeometric $E$-functions.
\bigskip

Moreover, for all integers $p = q+1 \geq 1$, the series
\begin{equation}
\pFq{p}{q}{a_1, \ldots, a_p}{b_1, \ldots, b_q}{z}
\end{equation}
is a $G$-function, when $a_j \in \QQ$ and $b_j \in \QQ \setminus -\NN$. We call them the hypergeometric $G$-functions.
\bigskip

Finally, for all integers $p > q+1 \geq 1$, the series
\begin{equation}
\pFq{p}{q}{a_1, \ldots, a_p}{b_1, \ldots, b_q}{z^{p-q-1}}
\label{pFq = antie fonction}
\end{equation}
is an $\antie$-function, when $a_j \in \QQ$ and $b_j \in \QQ \setminus -\NN$. We call them the hypergeometric $\antie$-functions.
\bigskip

Siegel proved \cite{Siegel} a result about the Diophantine nature of the values taken by $E$-functions at algebraic points, which resolves the Bourget hypothesis of 1866. This result was improved by Shidlovskii in 1956 (see \cite{Shidlovskii1989}).

\begin{thm}[Siegel-Shidlovskii, 1956]
\label{thm Sidlovskii}
Let $Y(z) = (f_1(z), \dots, f_n(z))^{\mathsf{T}}$ be a vector of $E$-functions such that $Y'(z) = A(z)Y(z)$ where $A(z) \in M_n(\qbar(z))$. Set $T(z) \in \qbar[z]$ such that $T(z)A(z) \in M_n(\qbar[z])$. Then for any $\alpha \in \qbar$ such that $\alpha T(\alpha) \neq 0$,
\[
\degtr_{\qbar}(f_1(\alpha), \dots, f_n(\alpha)) = \degtr_{\qbar(z)}(f_1(z), \dots, f_n(z)).
\]
\end{thm}

This statement is further refined by Beukers \cite{Beukers2006} using André's results \cite{andre2000series}.

\begin{thm}[Beukers, 2006]
Under the same assumptions as in Theorem \ref{thm Sidlovskii}, for any homogeneous polynomial $P \in \qbar[X_1, \dots, X_n]$ such that $P(f_1(\alpha), \dots, f_n(\alpha)) = 0$, there exists a polynomial $Q \in \qbar[Z, X_1, \dots, X_n]$, homogeneous in the variables $X_1, \dots, X_n$, such that $Q(\alpha, X_1, \dots, X_n) = P(X_1, \dots, X_n)$ and $Q(z, f_1(z), \dots, f_n(z)) = 0$.
\end{thm}

The links between these classes of special functions and their values do not stop there. André defined \cite{andre2000series} $E$-operators, and proved that any $E$-function is a solution of an $E$-operator. Moreover, any $E$-operator has a basis of local solutions at $0$ consisting in linear combinations of $E$-functions, multiplied by exponentials, logarithms and rational powers of $z$. The same holds at infinity:

\begin{thm}[André, 2000]
The formal solutions of an $E$-operator at infinity are linear combinations of $\antie$-functions multiplied by exponentials, logarithms and rational powers of $z$.
\end{thm}

\begin{rem}
The theorem of André explains why the asymptotic expansion of an $E$-function naturally involves divergent series in $1/z$: these are precisely $\antie$-functions.
\end{rem}

Values of these special functions are of special interest (see \cite{fischler2014Gvaleurs, fischler2016arithmetic}).
\begin{df}
\label{def valeur G E D}
The values at algebraic numbers of the analytic continuations of $G$-functions (resp. of $E$-functions, of the 1-summations of $\antie$-functions) form a ring denoted $\textbf{G}$ (resp. $\textbf{E}$, $\textbf{D}$).
\end{df}

Theorem 5 of \cite[p. 45]{fischler2024relations} asserts, in particular, that it is possible to write every element of $\textbf{G}$ as a polynomial with algebraic coefficients, evaluated at values of $\textbf{E}$ and $\textbf{D}$.
\bigskip

These works of André \cite{andre2000series} then of Fischler and Rivoal \cite{fischler2016arithmetic} have renewed the understanding of these special functions by linking the theory of $E$-operators to that of $G$-operators by Laplace transform, and by revealing a fine structure of $\antie$-functions, and of values of $G$-functions, involved in the asymptotic behaviour of $E$-functions. New perspectives then emerge. Can one obtain Diophantine results on the values of $\textbf{G}$ by expressing them with the help of values of $\textbf{E}$ and $\textbf{D}$ then by applying known results for the values of $\textbf{E}$ (which one supposes conjecturally true for the values of $\textbf{D}$), or new ones? This manuscript thus fits in this long-term approach in order to obtain notably results on the values of $\textbf{G}$. It introduces also new questions:

\begin{ques}
Let us denote by $\textbf{G}_{h}$ the set of values of the analytic continuations of hypergeometric $G$-functions at algebraic points, $\textbf{E}_{h}$ the set of values of hypergeometric $E$-functions at algebraic points and $\textbf{D}_{h}$ the set of values of the 1-summations (in non-anti-Stokes directions) of hypergeometric $\antie$-functions at algebraic points. Although the Siegel problem has been disproven \cite{probSiegelfaux}, which relations does one have between $\textbf{G}_{h}$, $\textbf{E}_{h}$, $\textbf{D}_{h}$, $\textbf{G}$, $\textbf{E}$ and $\textbf{D}$? Does one have that the values of $\textbf{G}_{h}$ can be written as polynomials evaluated at elements of $\textbf{E}_{h}$ and of $\textbf{D}_{h}$? If so, can one determine explicitly such a polynomial from a given value of $\textbf{G}_{h}$?
\end{ques}

In summary, the asymptotic expansions of hypergeometric functions offer an analytic tool perfectly adapted to explore the functional independence and the Diophantine properties of the values of hypergeometric functions.
\bigskip

\subsection{Geometric motivations: the theory of periods}

From the geometric point of view, the deepened study of asymptotic expansions of hypergeometric functions is motivated in part by the two following conjectures: the Bombieri-Dwork conjecture (see \cite{fischler2014Gvaleurs}) and its analogue for exponential periods (see \cite{fischler2018microsolutions, Fresanperiodeexp}).
\begin{conj} The ring $\mathbf{G}$ of values taken at algebraic points by the analytic continuations of $G$-functions satisfies $\mathbf{G} = \mathcal{P}\left[\frac{1}{\pi}\right]$ where $\mathcal{P}$ denotes the ring of periods in the sense of Kontsevich-Zagier.
\end{conj}
\begin{conj}
The ring $\mathbf{V}$ generated by $\mathbf{E}$ and $\mathbf{D}$ (see Definition \ref{def valeur G E D}) satisfies $\mathbf{V} = \mathcal{P}_{\mathrm{exp}}\left[\frac{1}{\pi}\right]$ where $\mathcal{P}_{\mathrm{exp}}$ denotes the ring of exponential periods.
\end{conj}

\section{Principal results: manuscript outline}

\begin{sloppypar}
Although the general theory of asymptotic expansions of hypergeometric $E$-functions $\pFq{p}{q}{a_1, \ldots, a_p}{b_1, \ldots, b_q}{z^{q-p+1}}$ has been abundantly studied since the works of Barnes, Meijer, Fox, Wright, Braaksma, Joshi, McDonald or Luke \cite{barnes1906, Fox1928, Wright1940, Braaksma1964, Joshi1972, luke1975mathematical}, the literature suffers often from genericity hypotheses on the parameters (non-repetition of the parameters). The major stake of this manuscript is precisely to lift these restrictions by providing formulas that are even more explicit, closed, effective and entirely proved for the complete asymptotic expansions, for every choice of parameters, including in presence of multiple poles. We deduce from it an explicit formula of the Borel-Laplace summations and of the Stokes matrices associated with hypergeometric functions.
\end{sloppypar}
\bigskip

\begin{rem}
We assume that the parameters $a_i$ and $b_j$ belong to $\QQ$ throughout this manuscript, in order to remain within the framework of $E$-functions. However, all the statements remain valid if the parameters belong to $\CC$.
\end{rem}

Following this Chapter 1 of introduction, the present manuscript contains the following seven other chapters.
\bigskip
   
\textbf{Chapter 2 - Analytic and combinatorial tools:} We gather the fundamental properties of special functions and combinatorial objects mobilized all along the manuscript: Gamma, digamma and polygamma functions, Pochhammer symbols, complete Bell polynomials, symmetric functions and Stirling numbers.\\
    
\textbf{Chapter 3 - A continuation theorem for hypergeometric functions:} We establish a theorem of analytic continuation of generalized hypergeometric functions in the neighbourhood of infinity, providing both a concise proof via the Meijer $G$-functions and a complete, self-contained proof based on the residue theorem. We obtain precisely the following theorem.

\begin{thm*}\textbf{\ref{thm ancien lem pFq= residus}} \!\\
Let $p=q+1 \in \NN^{*}$. Let $a_1, \ldots, a_p, b_{1},\ldots, b_{q} \in \QQ \setminus -\NN $ be such that for all $i \neq j \in  [\![1,p]\!]$,~$a_i-a_j \notin \ZZ\setminus\{0\}$ and for all $i \in  [\![1,p]\!]$ and for all $j \in  [\![1,q]\!]$,~$a_i-b_j \notin \ZZ$.\\ 
Then there exists a function $h$ holomorphic on $\CC\setminus \RR_{-}$ such that:
\begin{align*}
\begin{cases}
\forall ~|z|<1, \quad h(z)&=\frac{\prod_{j=1}^{q} \Gamma(b_{j})}{\prod_{j=1}^{p} \Gamma(a_{j})} \sum\limits_{y \in \left\{a_{1}, \ldots, a_{p}\right\}} \sum\limits_{k=0}^{+\infty} \RES\left(\frac{\Gamma(-s) \prod_{j=1}^{p} \Gamma(a_j + s)}
{\prod_{j=1}^{q} \Gamma(b_j + s)} \, z^{-s} ,-y-k\right) \\
\forall ~|z|>1, \quad h(z)&=\pFq{p}{q}{a_1, \ldots, a_p}{b_1, \ldots, b_q}{\frac{-1}{z}}
\end{cases}.
\end{align*}
Here $\RES\left(g(s),s_0\right)$ is the residue at $s=s_0$ of a meromorphic function $g$. By abuse of notation, for $|\arg(z)| < \pi$, we will write:
\begin{align*}
&\hspace{2cm} \pFq{p}{q}{a_1, \ldots, a_p}{b_1, \ldots, b_q}{\frac{-1}{z}} \\
&= \frac{\prod_{j=1}^{q} \Gamma(b_{j})}{\prod_{j=1}^{p} \Gamma(a_{j})} \sum_{y \in \left\{a_{1}, \ldots, a_{p}\right\}} \sum_{k=0}^{+\infty} \RES\left(\frac{\Gamma(-s) \prod_{j=1}^{p} \Gamma(a_j + s)}
{\prod_{j=1}^{q} \Gamma(b_j + s)} \, z^{-s} ,-y-k\right). \nonumber
\end{align*}
\end{thm*}

The sum $\sum_{y\in\{a_1,\ldots,a_p\}}$ is taken over the distinct values among the parameters $a_i$. If some $a_i$ coincide, the corresponding residue must be counted only once. Thus the number of terms in this sum is the cardinality of the set $\{a_1,\ldots,a_p\}$.
\bigskip

\textbf{Chapter 4 - Explicit asymptotic expansion of hypergeometric $E$-functions:} This is the heart of this manuscript. We prove explicit formulas of asymptotic expansions in any allowed large sector (with possible repetitions of the parameters) thanks to the construction a suitable differential operator $D$ and with the help of the Laplace transform. Using Notations \ref{notation 1 kappa nu sigma tau m rho m}, \ref{notation c_k} and \ref{notation psi et P}, we obtain precisely the following theorem.

\begin{thm*}\textbf{\ref{thm DA alpha avec rep}} (with possible repetition of upper parameters)\! \\
Let $ n \leq p \leq q \in \NN$ and $\alpha \in \ZZ$.\\
Let $a_1, \ldots, a_n, b_{1},\ldots, b_{q} \in \QQ \setminus -\NN $ (where the $a_i$, pairwise distinct, are repeated $m_i$ times in the hypergeometric function below, with $\sum_{i=1}^{n}m_i=p$) satisfy: for all $i \in  [\![1,n]\!]$ and for all $j \in  [\![1,q]\!]$,~$a_i-b_j \notin \NN$ and for all $i \neq j \in  [\![1,n]\!]$, $a_i-a_j \notin \ZZ$. \\
Then for $\arg(z) \in \left]\frac{\alpha\pi}{\kappa}-\frac{\pi}{2}, \frac{(\alpha+1)\pi}{\kappa}+\frac{\pi}{2}\right[$, we have the following two equivalent asymptotic expansions, as $|z|\to +\infty$:
\begin{align*}
&\qquad \pFq{p}{q}{a_1, \ldots, a_1,a_2, \ldots, a_2,  \ldots, a_n\ldots, a_n}{b_1, \ldots, b_q}{-z^{\kappa}} \\
& \underset{z \to \infty}\approx  \frac{\prod_{j=1}^{q}\Gamma(b_{j})}{\prod_{j=1}^{n}\Gamma(a_{j})^{m_j}}\sum_{i = 1}^{n} \frac{(-1)^{m_i-1}}{(m_i-1)!} \frac{d^{m_i-1}}{ds^{m_i-1}} \Bigg( \left(\frac{\sigma^{\dd}}{z}\right)^{\kappa s} \frac{\prod_{j=1,j\neq i }^{n} \Gamma(a_j-s)^{m_j}}{\prod_{j=1}^{q} \Gamma(b_j-s)} \\
&\qquad \Gamma(s)\Gamma(s-a_i+1)^{m_i} \pFq{q+2}{p}{1,s,1+s-b_1,\ldots,1+s-b_q}{1+s-a_1,\ldots,1+s-a_n}{-\left(\frac{-1}{z}\right)^{\kappa}} \Bigg)\Bigg|_{s=a_i}\\
&\qquad +\frac{\prod_{j=1}^{q}\Gamma(b_{j})}{\prod_{j=1}^{n}\Gamma(a_{j})^{m_j}}\frac{(2\pi)^{\frac{1}{2}(p - q)}}{\sqrt{\kappa}}  \sum_{m=0}^{\kappa-1} e^{\kappa\rho_m z} \delta_{\tau_m}^{\pm} \sigma^{-\dd\nu} \rho_{\tau_m}^{\nu} z^{\nu}\sum_{k=0}^{+\infty} c_k \left(\frac{1}{\kappa \rho_m z}\right)^{k}\\
& \underset{z \to \infty}\approx \sum_{i = 1}^{n}\sum _{r=0}^{m_i-1} C_{i,r}(\dd) H_{i,r}(z) + \sum_{m=0}^{\kappa-1} C_{m}^{\pm}(\dd) H_{m}(z),
\end{align*}
valid in a large sector bisected by any direction of $\left]\frac{\alpha\pi}{\kappa}, \frac{(\alpha+1)\pi}{\kappa}\right[$. We use the following notations:
\begin{align*}
C_{i,r}(\dd)&:=  \frac{\prod_{j=1}^{q}\Gamma(b_{j})}{\prod_{j=1}^{n}\Gamma(a_{j})^{m_j}} \frac{\prod_{j=1,j \neq i}^{n}\Gamma(a_j -a_i)^{m_j}}{\prod_{j=1}^{q} \Gamma(b_j -a_i)}\frac{\Gamma(a_i) e^{2\ii\pi\dd a_i}}{r!(m_i-1-r)!}\nonumber \\
& \quad \quad B_{m_i-1-r}(\Psi_{i,0}-2\ii\pi\dd,\Psi_{i,1},\ldots ,\Psi_{i,m_i-r-2})\\
H_{i,r}(z)&:= z^{-\kappa a_i} \sum\limits_{k=0}^{+\infty} \frac{(a_i)_k \prod_{j=1}^{q} (1+a_i-b_j)_k}{k!^{m_i} \prod_{j=1,j \neq i}^{n} (1-a_j+a_i)^{m_j}_k}\left(-\left(\frac{-1}{z}\right)^{\kappa}\right)^{k} \nonumber \\
& \quad \quad B_{r}\left(P_{i,0}(k)-\kappa \log\left(\frac{1}{z}\right),P_{i,1}(k),\ldots ,P_{i,r-1}(k)\right) \\
C_{m}^{\pm}(\dd)&:=  \frac{\prod_{j=1}^{q}\Gamma(b_{j})}{\prod_{j=1}^{n}\Gamma(a_{j})^{m_j}} \frac{(2\pi)^{\frac{1}{2}(p - q)}}{\sqrt{\kappa}}  \delta_{\tau_m}^{\pm} \sigma^{-\dd\nu} \rho_{\tau_m}^{\nu} \\
H_{m}(z)&:= e^{\kappa \rho_m z}  z^{\nu} \sum_{k=0}^{+\infty} c_k \left(\frac{1}{\kappa \rho_m  z}\right)^{k}
\end{align*}
with the sign $+$ if $\alpha$ is even, the sign $-$ if $\alpha$ is odd, and:
\begin{align*}
\dd &:= \left\lceil \frac{\alpha}{2} \right\rceil 
= \left\{
    \begin{array}{ll}
        \frac{\alpha}{2} & \mbox{if }  \alpha \text{ is even} \\
        \frac{\alpha+1}{2} & \mbox{if } \alpha \text{ is odd}
    \end{array}
\right..
\end{align*}
\end{thm*}
    
\textbf{Chapter 5 - Corollaries and examples:} We apply the general theorems of the preceding chapter on numerous classical special functions of analysis and of mathematical physics: Kummer functions ($\pFq{1}{1}{}{}{}$), Bessel functions ($J_\alpha$, $I_\alpha$ and $p$-Bessel), Whittaker functions ($W_{k,m}$), Fresnel functions, exponential integral ($E_1$), parabolic cylinder functions ($U$), Weber functions ($D_m$) and Airy functions ($\mathrm{Ai}$). In most examples we also compute the asymptotic expansion and Stokes matrices.\\

\textbf{Chapter 6 - Explicit asymptotic expansion matrices:} We construct an explicit basis of solutions with rational coefficients of the hypergeometric differential equation, establish the asymptotic expansion of each of its elements and deduce from it an explicit formula for the associated asymptotic expansion matrix. We obtain precisely the following theorem.

\begin{thm*}\textbf{\ref{thm matrice avec rep}} (with possible repetition of parameters)\! \\
Let $ n \leq p \leq q \in \NN$ and $\rw \leq q \in \NN$. We set $\kappa=q-p+1 \in \NN^{*}$.\\
Let $a_1, \ldots, a_n,~ b_0=1,~ b_{1},\ldots, b_{\rw} \in \QQ \setminus -\NN $ be pairwise distinct and $ m_1, \ldots, m_n, w_0,~ w_1 \ldots, w_{\rw} \in \NN^{*}$. We set $j_{0}=
\begin{cases}
    1 & \text{if } w_0 = 1 \\
    0 & \text{if } w_0 > 1
\end{cases}$. We require that for all $j \in  [\![1,n]\!]$ and for all $\ell \in  [\![j_{0},\rw]\!]$,~$a_j-b_{\ell} \notin \ZZ$ ; that for all $i \neq j \in  [\![1,n]\!]$, $a_i-a_j \notin \ZZ$ and that for all $\ell \neq j \in  [\![0,\rw]\!]$, $b_{\ell}-b_j \notin \ZZ$.\\
Let $\dd \in \ZZ$ and $\theta_0 \in \RR^{*}$ of sign $\pm$ be such that $|\theta_0|<\frac{\pi}{\kappa}$.\\
Then, in a large sector bisected by $\frac{2\pi}{\kappa} \dd + \theta_0$, the matrix associated with the asymptotic expansions of solutions of the hypergeometric differential equation (\ref{def T ed diff}) satisfied by $\pFq{p}{q}{a_1, \dots, a_n}{b_{j_{0}}, \dots, b_{\rw}}{-z^{\kappa}}$ is given by:
\begin{align*}
M^{\pm}(\dd):=&\begin{pmatrix}
C^{0,0}_{1,0}(\dd) & \ldots & C^{0,w_{0}-1}_{1,0}(\dd)
& \cdots &
C^{\rw,0}_{1,0}(\dd) & \ldots & C^{\rw, w_{\rw}-1}_{1,0}(\dd)\\
\vdots & \vdots & \vdots & \vdots & \vdots & \vdots & \vdots\\
C^{0,0}_{1,m_1-1}(\dd) & \ldots & C^{0,w_{0}-1}_{1,m_1-1}(\dd)
& \cdots &
C^{\rw,0}_{1,m_1-1}(\dd) & \ldots & C^{\rw, w_{\rw}-1}_{1,m_1-1}(\dd)\\
C^{0,0}_{2,0}(\dd) & \ldots & C^{0,w_{0}-1}_{2,0}(\dd)
& \cdots &
C^{\rw,0}_{2,0}(\dd) & \ldots & C^{\rw, w_{\rw}-1}_{2,0}(\dd)\\
\vdots & \vdots & \vdots & \vdots & \vdots & \vdots & \vdots\\
C^{0,0}_{n,m_n-1}(\dd) & \ldots & C^{0,w_{0}-1}_{n,m_n-1}(\dd)
& \cdots &
C^{\rw,0}_{n,m_n-1}(\dd) & \ldots & C^{\rw, w_{\rw}-1}_{n,m_n-1}(\dd)\\
C^{0,0}_{0}(\dd) & \ldots & C^{0,w_{0}-1}_{0}(\dd)
& \cdots &
C^{\rw,0}_{0}(\dd) & \ldots & C^{\rw, w_{\rw}-1}_{0}(\dd)\\
\vdots & \vdots & \vdots & \vdots & \vdots & \vdots & \vdots\\
C^{0,0}_{\kappa-1}(\dd) & \ldots & C^{0,w_{0}-1}_{\kappa-1}(\dd)
& \cdots &
C^{\rw,0}_{\kappa-1}(\dd) & \ldots & C^{\rw, w_{\rw}-1}_{\kappa-1}(\dd)
\end{pmatrix}\\
=& \left(
\begin{array}{c}
\displaystyle
\left(C_{i,r}^{\ell,\w}(\dd)
\right)_{\substack{
1\le i\le n,\ 0\le r\le m_i-1\\[1pt]
0\le \ell\le \rw,\ 0\le \w\le w_\ell-1}}\\[2em]
\displaystyle
\left(C_{m}^{\ell,\w}(\dd)
\right)_{\substack{
0\le m\le \kappa-1\\[1pt]
0\le \ell\le \rw,\ 0\le \w\le w_\ell-1}}
\end{array}
\right) \in \mathcal{M}_{q+1}(\CC) \nonumber
\end{align*}
with:
\begin{align*}
C_{i,r}^{\ell,\w}(\dd)&:= \sum_{k=0}^{\w} {\w \choose k} \gamma^{(\w-k)}(b_{\ell},\dd)  \sum _{h=0}^{m_i-1-r} {r+h \choose h} C_{i,r+h}(\dd) ~\Lambda_{i,h}^{\ell,k} \\
C_{m}^{\ell,\w}(\dd)&:= C_{m}(\dd) \sum_{k=0}^{\w} {\w \choose k} \gamma^{(\w-k)}(b_{\ell},\dd) (\ii\pi (1+2 \tau_{m, \kappa}))^{k} e^{\ii\pi(b_\ell-1)(1+2 \tau_{m, \kappa})}\\
\Lambda_{i,h}^{\ell,k} &:= (-1)^{h}\frac{\partial^{k}}{\partial b_{\ell}^{k}}\,\frac{\partial^{h}}{\partial a_i^{h}}\left(\frac{\sin(\pi a_i)}{\sin(\pi(b_{\ell}-a_i))}\right)\\
\gamma(s,\dd)&:=\frac{\prod_{j=0}^{\rw}\Gamma(1+b_{j}-s)^{w_j}}{\prod_{j=1}^{n}\Gamma(1+a_{j}-s)^{m_j}}  e^{2\ii\pi\dd(1-s)} \frac{\prod_{j=1}^{n}\Gamma(a_{j})^{m_j}}{\prod_{j=0}^{\rw}\Gamma(b_{j})^{w_j}}\\
\gamma^{(u)}(b_\ell,\dd)&:= \frac{d^u}{ds^u} \left(\gamma(s,\dd) \right)\big|_{s=b_\ell}\\
\tau_{m, \kappa}&:=\left\{
    \begin{array}{ll}
        \tau_m & \mbox{if } 0 < \frac{\pi}{\kappa}(2\tau_m+1) < \pi-\theta_0 \\
        \tau_m-\kappa & \mbox{if } \pi-\theta_0 < \frac{\pi}{\kappa}(2\tau_m+1) < 2\pi
    \end{array}
\right.
\end{align*}
where $C_{i,r+h}(\dd)$ is defined in (\ref{def C i r}) and $C_{m}(\dd)$  in (\ref{def C m}), that is (see Notations \ref{notation 1 kappa nu sigma tau m rho m}, \ref{notation psi et P} and (\ref{def delta tau m theta0})):
\begin{align*}
C_{i,r}(\dd)&=  \frac{\prod_{j=1}^{\rw}\Gamma(b_{j})^{w_{j}}}{\prod_{j=1}^{n}\Gamma(a_{j})^{m_j}} \frac{\prod_{j=1,j \neq i}^{n}\Gamma(a_j -a_i)^{m_j}}{\prod_{j=0}^{\rw} \Gamma(b_j -a_i)^{w_{j}}}\frac{\Gamma(1-a_i)\Gamma(a_i) e^{2\ii\pi\dd a_i}}{r!(m_i-1-r)!}\nonumber \\
& \quad \quad B_{m_i-1-r}(\Psi_{i,0}-2\ii\pi\dd,\Psi_{i,1},\ldots ,\Psi_{i,m_i-r-2})\\
C_{m}(\dd)&=  \frac{\prod_{j=1}^{\rw}\Gamma(b_{j})^{w_{j}}}{\prod_{j=1}^{n}\Gamma(a_{j})^{m_j}} \frac{(2\pi)^{\frac{1}{2}(p - q)}}{\sqrt{\kappa}}  \delta_{\tau_m}(\theta_0) \sigma^{-\dd\nu} \rho_{\tau_m}^{\nu}.
\end{align*}
\bigskip

The columns of $M^{\pm}(\dd)$ are indexed by the pairs $(\ell,\w)$ with $\ell \in [\![0, \rw]\!]$ and $\w \in[\![0, w_{\ell}-1]\!]$, while the rows are indexed by the pairs $(i,r)$ and then the indices $m$ with $i \in [\![1,n]\!], ~r \in [\![0,m_i-1]\!]$ and $m \in [\![0,\kappa-1]\!]$. Thus, this matrix is indeed square of size $\sum_{\ell=0}^{\rw}w_{\ell}=q+1=p+\kappa=\sum_{i=1}^{n}m_i+\kappa$. When rows or columns are indexed by pairs such as $(\ell,\w)$ or $(i,r)$, these pairs are always taken in lexicographic order.
\end{thm*}
    
\textbf{Chapter 7 - Explicit Borel-Laplace summation of hypergeometric $\antie$-functions:} By remarking a factorization property of the asymptotic expansion matrix, we succeed in inverting it, in the general case, and in finding an explicit formula for the Borel-Laplace summation. In particular, when there is no repetition of the parameters, we obtain the following theorem.

\begin{thm*}\textbf{\ref{thm 1‑sommation sans répétition}} \!\\
Let $ p \leq q \in \NN$. We set $\kappa=q-p+1 \in \NN^{*}$.\\
Let $a_1, \ldots, a_p, b_{1},\ldots, b_{q} \in \QQ \setminus -\NN $ be such that for all $i \in  [\![1,p]\!]$ and for all $j \in  [\![1,q]\!]$,~$a_i-b_j \notin \ZZ$, for all $i \neq j \in  [\![1,p]\!]$, $a_i-a_j \notin \ZZ$ and for all $i \neq j \in  [\![1,q]\!]$, $b_i-b_j \notin \ZZ$. \\
Let $\dd \in \ZZ$ and $\theta_0 \in \RR^{*}$ be such that $|\theta_0|<\frac{\pi}{\kappa}$.\\
Then, $\theta = \frac{2\pi}{\kappa} \dd + \theta_0$ is not an anti-Stokes direction and in a  large sector bisected by $\theta$, the 1-summation of the following hypergeometric $\antie$-function is given by:
\begin{align*}
&\qquad \pFq{q+1}{p-1}{(b_j)_{1 \leq j \leq q+1}}{(a_j)_{1 \leq j \leq p-1}}{-\left(\frac{-1}{z}\right)^{\kappa}}\\
\overset{1}{=}& \sum_{\ell=1}^{q+1} e^{\ii\pi b_{\ell}(\kappa+2\mu-2\dd)}\frac{\prod_{r=1,r\neq\ell}^{q+1} \Gamma(b_r-b_{\ell})}{\prod_{r=1, r\neq\ell}^{q+1}\Gamma(b_{r})}  \frac{\prod_{j=1}^{p-1}\Gamma(a_{j})}{\prod_{j=1}^{p-1}\Gamma(a_j-b_{\ell})} z^{\kappa b_{\ell}}\pFq{p}{q}{b_{\ell},(1+b_{\ell}-a_j)_{1 \leq j \leq p-1}}{(1+b_{\ell}-b_j)_{1 \leq j \leq q+1,~ j\neq\ell}}{-z^{\kappa}} \nonumber
\end{align*}
where $\mu = \min\limits_{0 \leq m < \kappa} \tau_{m, \kappa}$ depends on the sign of $\theta_0$ since:
\begin{align*}
\forall~ m \in [\![0,\kappa-1]\!],~ \tau_m  &\in [\![0,\kappa-1]\!] \text{ is the integer such that } \dd +m \equiv \tau_m \mod \kappa,\\
\text{and } \quad \tau_{m, \kappa}&=\left\{
    \begin{array}{ll}
        \tau_m & \mbox{if } 0 < \frac{\pi}{\kappa}(2\tau_m+1) < \pi-\theta_0 \\
        \tau_m-\kappa & \mbox{if } \pi-\theta_0 < \frac{\pi}{\kappa}(2\tau_m+1) < 2\pi
    \end{array}\right..\nonumber
\end{align*}
Moreover, if $\kappa$ is even, then  $\mu$ does not depend on $\theta_0=0$ and the result holds true when $\theta_0=0$.
\end{thm*}

\textbf{Chapter 8 - Stokes matrices associated with hypergeometric $E$-functions:} We deduce the Stokes matrices for all anti-Stokes directions, and verify rigorously their unipotence property in the case without repetition.
\bigskip

\section{Our principal tool: the Fischler-Rivoal 2016 theorem}

In 2016, Fischler and Rivoal, see \cite{fischler2016arithmetic, fischlerPadova}, gave an expression of the asymptotic expansion of any $E$-function.
\bigskip

Let $E$ be an $E$-function which vanishes at $0$ and $G$ its associated $G$-function. It is possible to choose $D$ a $G$-operator such that $\overline{\mathcal{F}} D E = 0$, see \cite{andre2000series}; here the Fourier transform of differential operators, denoted $\calFbar$, is defined from $\CC[z,\frac{\dd}{\dd z}]$ into $\CC[x,\frac{\dd}{\dd x}]$ as the algebra morphism over $\CC$ which verifies $\calFbar(z) = \frac{\dd}{\dd x}$ and $\calFbar(\frac{\dd}{\dd z}) = -x$.
\bigskip

We denote by $\delta$ the degree of $D$ and by $\Sigma$ the set of singularities of $D$. We let $g$ be the Laplace transform of $E$, that is:
\begin{equation}
\label{def g laplace dans intro}
g(z)=\frac{1}{z}G\left(\frac{1}{z}\right)
\end{equation}
which is holomorphic for $|z|$ large enough.
\bigskip

We choose $\theta$ such that $-\theta \neq \arg(\rho-\rho')\mod 2\pi$ for all $\rho\neq \rho'$ in $\Sigma$. We consider, in all the following, a determination of the logarithm, $\log$, defined on
$$W_{\theta} = \mathbb{C} \setminus \bigcup\limits_{\rho \in \Sigma} { \Delta_{\rho}} \text{ with } \Delta_{\rho} = \rho - e^{-i\theta} \mathbb{R}^{+}.$$
\bigskip

For $\rho \in \Sigma$, let $t_{1}^{\rho},...,t_{J(\rho)}^{\rho} \in \mathbb{Q}$, $\omega_{j,k}^{\rho} \in \mathbb{C}$ and $(g_{j,k}^{\rho})_{\stackrel{1 \leq j \leq J(\rho)}{0 \leq k \leq K(\rho,j)}}$ be $G$-functions given by the theorem of André, Chudnovski and Katz, such that the
\begin{equation}
 f_{j,k}^{\rho}(z-\rho)=(z-\rho)^{t_{j}^{\rho}} \sum_{k'=0}^{k} g_{j,k-k'}^{\rho}(z-\rho)\frac{(\log(z-\rho))^{k'}}{k'!}
\label{f_k = base}
\end{equation}
form a local basis of solutions of $(\frac{d}{dz})^{\delta} D$ in the neighbourhood of $\rho$ on $W_{\theta}$ and
\begin{equation}
g(z)= \sum\limits_{j=1}^{J(\rho)} \sum \limits_{k=0}^{K(j,\rho)} \omega_{j,k}^{\rho} f_{j,k}^{\rho}(z-\rho)
\label{g = base DA}.
\end{equation}

\begin{rem}
\label{rem à holo près}
It suffices, in reality, to express $g(z)$ in a family of solutions of $(\frac{d}{dz})^{\delta} D$ in the neighbourhood of $\rho$ up to a holomorphic function. Indeed, as Fischler and Rivoal remark in \cite[p. 45]{fischler2016arithmetic}, the functions $f_{j,k}^{\rho}$ holomorphic at $\rho$ will be of zero contribution in the asymptotic expansion. Moreover, the family does not need to be linearly independent; if there exist simplifications between the $f_{j,k}^{\rho}$ they will be conserved up to the asymptotic expansion, and the computations remain correct.
\end{rem}

\begin{rem}
\label{rem constante de connexion dans G}
Fischler and Rivoal proved \cite{fischler2014Gvaleurs} that the coefficients $\omega_{j,k}^{\rho}$ (called connection constants) belong to $\textbf{G}$ (see Definition \ref{def valeur G E D}).
\end{rem}

We denote by $\{y\}=y-\lfloor y\rfloor \in \left[0,1\right[$ the fractional part of a real number $y$, and we agree that all the derivatives of a function taken at integer points will be right derivatives. We denote equally:
\begin{equation}
y_{\alpha,i}(z) = \sum_{k=0}^{+\infty} \frac{1}{i!} \frac{d^{i}}{dy^{i}} \left(\frac{\Gamma(1-\{y\})}{\Gamma(-y-k)}\right) \Bigg|_{y=\alpha} z^{k}.
\label{y dans DA}
\end{equation}
  
\begin{rem}
\label{rem eta=y=0 si t dans N}
When $\alpha \in \NN$, then $y_{\alpha,0}(z)=0$.
\end{rem}
For $t \in \mathbb{Q}$ and $s \in \mathbb{N}$, we define:
\begin{equation}
\label{def lambda dans DA}
\lambda_{t,s}(z) =
\sum_{\ell=0}^{s}
\frac{(-1)^{s - \ell}}{(s - \ell)!} ~~
\widehat{\Gamma}^{(s - \ell)}(1 - \{t\}) ~ \frac{(\log(z))^{\ell}}{\ell!}
\end{equation}
where $\widehat{\Gamma} = \frac{1}{\Gamma}$. In particular, we have:
\begin{equation}
\label{Valeur particulière lambda}
\lambda_{t,0}(z) = \widehat{\Gamma}(1 - \{t\}) ~~~\text{and}~~~
\lambda_{t,1}(z) = \widehat{\Gamma}(1 - \{t\}) \log(z) - \widehat{\Gamma}^{'}(1 - \{t\}).
\end{equation}

We denote finally:
\begin{align}
\label{def eta DA}
\eta_{j,k}^{\rho}(z)&=\sum\limits_{m=0}^{k} (y_{t_{j}^{\rho},m} \circledast g_{j,k-m}^{\rho})(z)\\
\text{ and } \qquad  h^{\rho}(z)&=
\sum_{j = 1}^{J(\rho)}
\sum_{k = 0}^{K(j, \rho)}
\omega^{\rho}_ {j, k} \, z^{t^{\rho}_j + 1}
\sum_{s = 0}^{k}
\lambda_{t^{\rho}_j, s}(z) \eta^{\rho}_{j, k - s}(z)
\label{thm E_dev avec lambda def h}
\end{align}
where $\circledast$ symbolizes the Hadamard product, formally defined by:
\begin{align*}
\left(\sum_{n=0}^{+\infty} a_n z^n \circledast \sum_{n=0}^{+\infty} b_n z^n\right)(z) := \sum_{n=0}^{+\infty} a_n b_n z^n. 
\end{align*}

Fischler and Rivoal \cite[Theorem 5]{fischler2016arithmetic} give the asymptotic expansion of $E(z)$ in a large sector, in the sense of Definition \ref{def DA intro}.

\begin{thm}[Fischler-Rivoal, 2016] \! \\
\!\! In a large sector bisected by $\theta$, we have:
\label{thm DA Rivoal Fischler}
\begin{equation}
\label{thm E_dev avec lambda}
E(z) \underset{z \to \infty}\approx \sum_{\rho \in \Sigma}
e^{\rho z} h^{\rho}\left(\frac{1}{z}\right).
\end{equation}
\end{thm} 

\begin{rem}
Although in appearance universal, this formula depends in reality on the determination of the logarithm which depends on the direction $\theta$; so in particular the connection constants $\omega_{j,k}^{\rho}$ in (\ref{g = base DA}) depend on $\theta$. An asymptotic expansion of an $E$-function valid on certain angular sectors can change when crossing an anti-Stokes direction: this is the Stokes phenomenon. 
\end{rem}

\begin{rem}
The asymptotic expansion provided by Theorem \ref{thm DA Rivoal Fischler} is explicit once the $\omega_{j,k}^{\rho}$ and $f_{j,k}^{\rho}$ of (\ref{g = base DA}) are explicitly known. The beginning of Chapter 4 consists precisely in determining them when $E(z)$ is hypergeometric; in particular, we will check (see § \ref{section résultats complémentaires}) that $\omega_{j,k}^{\rho} \in \textbf{G}$ (see Remark \ref{rem constante de connexion dans G}).
\end{rem}

We will use this theorem to obtain a new explicit expression of the asymptotic expansion of hypergeometric $E$-functions $\pFq{p}{q}{a_1, \ldots, a_p}{b_1, \ldots, b_q}{z^{q-p+1}}$. We will succeed in it even when certain parameters are repeated with the help of the tools introduced in the following Chapter 2.

\chapter{Analytical and combinatorial tools}

The results presented in the following chapters require a range of analytical and combinatorial tools. We gather here these definitions and essential properties. This chapter has no theoretical ambition; this is simply a collection of formulas designed to simplify the subsequent proofs.\\
~\\

We begin by introducing the Gamma, digamma and polygamma functions, with emphasis on the reflection, duplication and logarithmic derivative identities. We then discuss the Pochhammer symbol and the complete Bell polynomials, which play a central role in the proof of Theorem \ref{thm DA}. Finally, we present symmetric functions and Stirling numbers, which appear in the factorization of Cauchy-Vandermonde matrices.\\
~\\

For references on the following results, see \cite{luke1975mathematical, abramowitz1948handbook, NIST:DLMF, livreDuverneypFq}.

\section{The Gamma function}

The Gamma function is defined for $ z \in \CC $ such that  $\RE(z) > 0 $ by:
\begin{equation}
\Gamma(z) := \int_0^{+\infty} t^{z-1} e^{-t} \, dt.
\label{def gamma}
\end{equation} 
It satisfies the following recurrence relation:
\begin{equation}
\forall z \in \CC,~~ \RE(z) > 0 , \quad \Gamma(z+1) = z\Gamma(z)
\label{rec gamma}
\end{equation} 
and has the special values:
\begin{equation}
\forall n \in \NN^{*}, \Gamma\left(n \right) = (n-1)! \hspace{1cm} \text{ and } \hspace{1cm} \Gamma\left( \frac{1}{2} \right) = \sqrt{\pi}.
\label{valeur particulière gamma}
\end{equation} 
Using (\ref{rec gamma}), one can extend the Gamma function to $\CC\setminus -\NN$. The extended function, still denoted by $\Gamma$, then satisfies (\ref{rec gamma}) on all of $\CC\setminus-\NN$. It has a pole of order 1 at $z=-n$ for every $n \in \NN$.
The residues at these poles are given by:
\begin{equation}
\RES(\Gamma, -n) = \frac{(-1)^n}{n!}.
\label{résidu gamma}
\end{equation}
The extended Gamma function then satisfies the Euler's reflection formula:
\begin{equation}
\forall z \in \CC\setminus\ZZ, \quad \Gamma(z) \Gamma(1-z) = \frac{\pi}{\sin(\pi z)}.
\label{formule compléments gamma sinus }
\end{equation} 
This relation implies two corollaries: 
\begin{equation}
\forall z \in \CC\setminus\ZZ, \forall k \in \ZZ \quad \Gamma(z+k) \Gamma(1-z-k) = (-1)^{k} \Gamma(z) \Gamma(1-z)
\label{formule compléments corrollaire +k -k gamma}
\end{equation}
\begin{equation}
\text{ and } \quad y \Gamma(y) = \frac{\pi y}{\sin(\pi y)\Gamma(1-y)} \underset{y \rightarrow 0}{\longrightarrow} 1.
\label{limite y Gamma y = 1}
\end{equation} 
Furthermore, we have the multiplication formula:
\begin{equation}
\forall m \in \NN^*,\forall z \in \CC, mz \not \in -\NN,  \quad 
\prod_{k=0}^{m-1} \Gamma\left(z + \frac{k}{m}\right) = (2\pi)^{\frac{m-1}{2}} m^{\frac{1}{2} - mz} \Gamma(mz).
\label{duplication gamma}
\end{equation}
We also have Stirling's asymptotic behaviour \cite[Eq (6.1.37)]{abramowitz1948handbook}:
\begin{equation}
\forall z \in \CC, ~ |\arg(z)|<\pi,  \quad \Gamma(z) \underset{|z| \to +\infty}\sim \sqrt{2\pi} ~ z^{z-\frac{1}{2}} ~ e^{-z}.
\label{equivalent Stirling}
\end{equation}
Finally, the beta function is defined by:
\begin{equation}
\label{fonction beta def et prop}
\forall x,y \in \CC,~\RE(x) > 0 ,\RE(y) > 0, \quad \mathrm{B}(x,y) := \int_{0}^{1} t^{x-1} (1-t)^{y-1} \, \mathrm{d}t =\frac{\Gamma(x)\,\Gamma(y)}{\Gamma(x+y)}.
\end{equation}

\section{The digamma function}
\label{section digamma}

The digamma function is defined on $ \CC\setminus-\NN $ as the logarithmic derivative of the Gamma function:
\begin{equation}
\psi(z) = \frac{d}{dz} \ln \Gamma(z) = \frac{\Gamma'(z)}{\Gamma(z)}.
\label{def digamma}
\end{equation}
It is related to the derivative of $\widehat{\Gamma} = \frac{1}{\Gamma} $ by: 
\begin{equation}
(~\widehat{\Gamma}~)'(z)\Gamma(z)=-\psi(z) .
\label{derive gamma chapeau}
\end{equation}
On the other hand, taking the logarithmic derivative of (\ref{rec gamma}), we obtain:  
\begin{equation}
\forall z \in \CC\setminus-\NN, \quad \psi(z+1) = \psi(z) + \frac{1}{z}.
\label{digamma (x+1) - digamma (x) = 1/x}
\end{equation}
From this last relation follows an explicit formula for the values of the digamma function:
\begin{equation}
\forall z \in \CC\setminus-\NN, \quad \psi(z) = -\gamma + \sum_{k=0}^{+\infty} \Big(\frac{1}{1+k}-\frac{1}{z+k}\Big)
\label{digamma serie harmonique en z}
\end{equation}
\begin{equation}
\forall n \in \NN^{*},\quad \psi(n) = -\gamma + \sum_{k=1}^{n-1} \frac{1}{k} \text{ where } \gamma=-\Gamma'(1) \text{ is the Euler-Mascheroni constant}.
\label{digamma serie harmonique}
\end{equation}
We also obtain by induction from (\ref{digamma (x+1) - digamma (x) = 1/x}):
\begin{align}
\forall z \in \CC\setminus-\NN,~ \forall k \in \NN, \quad \psi(z+k)&=\psi(z)+\sum_{j=1}^{k}\frac{1}{z+j-1} \label{psi(z+k)}\\
\forall z \in \CC\setminus\ZZ,~ \forall k \in \NN, \quad \psi(z-k)&=\psi(z)-\sum_{j=1}^{k}\frac{1}{z-j}. \label{psi(z-k)}
\end{align}
There exists an integral representation:
\begin{equation}
\forall z \in \CC, \RE(z) > 0, \quad \psi(z) = - \gamma +  \int_0^{+\infty} \left( \frac{e^{-t} - e^{-zt}}{1 - e^{-t}} \right) \, dt.
\end{equation}
Moreover, taking the logarithmic derivative of ($\ref{formule compléments gamma sinus }$), we obtain: 
\begin{equation}
\forall z \in \CC\setminus\ZZ, \quad \psi(1-z) - \psi(z) = \pi \cot({\pi z}).
\label{digamma (1-x) - digamma (x) = pi cot(pi x) }
\end{equation}
Now, we have:
\begin{equation}
\forall k \in \ZZ, \quad \cot({\pi (z+k)}) =\frac{\cos(\pi(z+k))}{\sin(\pi (z+k))}=\frac{\cos(\pi z)(-1)^{k}}{\sin(\pi z) (-1)^{k}} = \cot({\pi z}).
\label{cot(pi a+k)= cot(pi z) }
\end{equation}
Therefore, we deduce from ($\ref{digamma (1-x) - digamma (x) = pi cot(pi x) }$), ($\ref{cot(pi a+k)= cot(pi z) }$) and ($\ref{digamma serie harmonique}$) that:
\begin{equation}
\forall k \in \ZZ, \quad y \, \psi(y-k) = y \,  \psi(1-y+k)- y \,  \pi \cot({\pi y}) \underset{y \rightarrow 0}{\longrightarrow} -1.
\label{limite psi = -1 }
\end{equation}
Furthermore, taking the logarithmic derivative of  ($\ref{duplication gamma}$), we obtain: 
\begin{equation}
\forall m \in \NN^*,\forall z \in \CC, mz \not \in -\NN,  \quad \psi (mz)={\frac {1}{m}}\sum _{k=0}^{m-1}\psi \left(z+{\frac {k}{m}}\right)+\ln m.
\label{digamma (x) multiplication }
\end{equation}

\section{The polygamma functions}
\label{section polygamma}

The digamma function $\psi$ is holomorphic on $\CC\setminus-\NN$. For every $n \in \NN^{*}$ the polygamma function of order $n$ is defined as the $n$-th derivative of $\psi$, which gives, using ($\ref{digamma serie harmonique en z}$):
\begin{equation}
 \forall n \in \NN^*, \forall z \in \CC\setminus-\NN,\quad \psi_{n}(z) =\psi^{(n)}(z) = (-1)^{n+1} n! \sum_{k=0}^{+\infty} \frac{1}{(z + k)^{n+1}}.
\label{def polygamma}
\end{equation}
There exist integral representations:
\begin{equation}
\forall n \in \NN^{*},\forall z \in \CC, \RE(z) > 0, \quad \psi_{n}(z) = (-1)^{n+1} \int_0^{+\infty} \frac{t^n e^{-z t}}{1 - e^{-t}} \, dt.
\label{def polygamma integrale}
\end{equation}
We obtain some properties by differentiating $n$ times ($\ref{digamma (x+1) - digamma (x) = 1/x}$),($\ref{digamma (1-x) - digamma (x) = pi cot(pi x) }$) and ($\ref{digamma (x) multiplication }$):
\begin{equation}
\forall n \in \NN^{*}, \forall z \in \CC\setminus-\NN, \quad \psi_{n}(z+1) = \psi_{n}(z) + (-1)^n \frac{n!}{z^{n+1}}
\label{prop polygamma 1/x}
\end{equation}
\begin{equation}
\forall n \in \NN^{*}, \forall z \in \CC\setminus\ZZ, \quad (-1)^n \psi_{n}(1 - z) - \psi_{n}(z) =  \pi \frac{d^n}{dz^n} \cot(\pi z)
\label{prop polygamma cot nième}
\end{equation}
\begin{equation}
\forall n \in \NN^{*}, \forall m \in \NN^*,\forall z \in \CC, mz \not \in -\NN,  \quad m^{n+1}\psi_{n} (mz)=\sum _{k=0}^{m-1}\psi_{n} \left(z+{\frac {k}{m}}\right).
\label{prop polygamma multiplication}
\end{equation}
We also obtain by induction from (\ref{prop polygamma 1/x}):
\begin{align}
\forall n \in \NN^{*},~\forall z \in \CC\setminus-\NN,~ \forall k \in \NN, \quad \psi_{n}(z+k)&=\psi_{n}(z)+\sum_{j=1}^{k}\frac{(-1)^n n!}{(z+j-1)^{n+1}} \label{polygamma(z+k)}\\
\forall n \in \NN^{*},~\forall z \in \CC\setminus\ZZ,~ \forall k \in \NN, \quad \psi_{n}(z-k)&=\psi_{n}(z)-\sum_{j=1}^{k}\frac{(-1)^n n!}{(z-j)^{n+1}}. \label{polygamma(z-k)}
\end{align}
Moreover, we have:
\begin{equation}
\frac{d^n}{dz^n} \cot(z)= \frac{P_n(\cos(z))}{\sin^{n+1}(z)}
\label{derive cot}
\end{equation}
where $P_n$ is an explicit polynomial satisfying:
\begin{align*}
P_0(x)&=x\\
P_{n+1}(x)&=-(1-x^2)P'_n(x)-(n+1)xP_n(x)
\end{align*}
hence, in particular, one can show by induction that:
\begin{equation}
P_n((-1)^k)=n!(-1)^{(k+1)n+k}.
\label{P_n(-1) polynome cot}
\end{equation}

\section{The Pochhammer symbol}
\label{section pochhammer}

The Pochhammer symbol is defined for all $a \in \CC$ and $
n \in \NN$  by:
\begin{equation}
(a)_n := \prod_{k=0}^{n-1} (a+k).
\label{def pochhamer}
\end{equation} 
In particular, 
\begin{equation}
(a)_0 := 1 \hspace{2cm} (1)_n = n!
\label{particulier pochhamer}
\end{equation} 
This symbol is related to the computation of $n$-th derivatives: 
\begin{align}
 (x^{a})^{(n)} &= a(a-1) \ldots (a-n+1)x^{a-n}=(-1)^{n}(-a)_{n}x^{a-n} \label{lien derivée pochhammer}\\
\text{ and } \quad (x^{a+n-1})^{(n)}&=(a+n-1)\ldots a ~ x^{a-1}=(a)_{n}x^{a-1} \label{derivé nième pochhammer x^a+n-1}.
\end{align}
By identifying the coefficients of the $n$-th derivative of $x^{-a-b}=x^{-a}x^{-b}$, using  (\ref{lien derivée pochhammer}), we obtain:
\begin{equation}
\forall a,b \in \CC, \forall n \in \NN, \quad (a+b)_{n}= \sum _{j=0}^{n}{n \choose j}(a)_{j}(b)_{n-j} .
\label{pochhamer prop (a+b)_n}
\end{equation} 
We have the following relation: 
\begin{equation}
\forall a \in \CC, \forall k,n \in \NN, \quad  (a)_{n+k} = (a)_{n}(a+n)_{k} = (a)_{k}(a+k)_{n}.
\label{pochhammer (a)_n+k}
\end{equation} 
This implies:
\begin{equation}
\forall a \in \CC\setminus-\NN, \forall k,n \in \NN, \quad  \frac{(a+k)_{n}}{(a)_{n}} = \frac{(a+n)_{k}}{(a)_{k}} .
\label{pochhamer produit en croix}
\end{equation}
Moreover, one can also write the Pochhammer symbol in the form:
\begin{equation}
\forall n \in \NN, \forall a \in \CC\setminus-\NN, \quad  (a)_n = \frac{\Gamma(a+n) }{\Gamma(a)} 
\label{def pochhamer avec gamma}
\end{equation} 
\begin{equation}
\forall n \in \NN, \forall a \in -\NN, \quad (a)_n = (-1)^{n} n! {-a \choose n}.
\label{pochhamer avec a = -k}
\end{equation} 
Thus, using ($\ref{formule compléments gamma sinus }$), we obtain:
\begin{align}
\forall y \in \CC\setminus\ZZ,& \forall n \in \NN, \quad \frac{1}{\Gamma(1-y-n)} = \frac{(y)_n (-1)^{n}}{\Gamma(1-y)}
\label{Gamma(1-y-n) =}\\
\forall y \in \CC\setminus\ZZ,& \forall n \in \NN, \quad \frac{\Gamma(y)}{\Gamma(y-n)} = (1-y)_n (-1)^{n}
\label{Gamma(y)/Gamma(y-n)=}
\end{align}
which can be rewritten, using (\ref{def pochhamer avec gamma}), as:
\begin{align*}
\forall y \in \CC\setminus\ZZ,& \forall n \in \NN, \quad (1-y-n)_n =(-1)^{n} (y)_n \\
\forall y \in \CC\setminus\ZZ,& \forall n \in \NN, \quad (y-n)_n =(-1)^{n} (1-y)_n.
\end{align*}
Moreover, using ($\ref{duplication gamma}$) twice with $z=y+n$ and $z=y$, and by (\ref{def pochhamer avec gamma}), we have:
\begin{equation}
\forall n \in \NN, \forall \kappa \in \NN^{*},\forall y \in \CC, -y\kappa \not \in \NN,  \quad \Gamma(\kappa(y+n))=\Gamma(\kappa y) \kappa^{\kappa n} \prod_{i=0}^{\kappa-1} (y+i/\kappa)_{n}.
\label{Gamma(K(y+n))=}
\end{equation}
In particular for  $y=\frac{1}{\kappa}$, we have:
\begin{equation}
\forall n \in \NN, \forall \kappa \in \NN^{*}, \quad (\kappa n)!= \kappa^{\kappa n}  \prod_{i=1}^{\kappa} (i/\kappa)_{n}.
\label{prod (i/K)n = factorielle}
\end{equation}
Now, using ($\ref{formule compléments corrollaire +k -k gamma}$), we have:
\begin{equation}
\forall n \in \NN, \forall \kappa \in \NN^{*},\forall y \in \CC, -y\kappa \not \in \NN,\quad \frac{1}{\Gamma(1-\kappa(y+n))} = \frac{\Gamma(\kappa(y+n))(-1)^{\kappa n}}{\Gamma(\kappa y)\Gamma(1-\kappa y)}
\label{1/Gamma(1-K(y+n)) =}
\end{equation}
 which implies, together with ($\ref{Gamma(K(y+n))=}$) that:
\begin{equation}
\frac{\Gamma(1-\kappa y)}{\Gamma(1-\kappa(y+n))} = (-1)^{\kappa n} \kappa^{\kappa n} \prod_{i=0}^{\kappa-1} (y+i/\kappa)_{n}.
\label{Gamma(1-Ky)/Gamma(1-K(y+n))=}
\end{equation}
Taking the logarithmic derivative of (\ref{def pochhamer avec gamma}), we obtain the derivative of the Pochhammer symbol: 
\begin{equation}
\frac{d}{dy} (y)_n \Big{|}_{y=a} = (a)_n (\psi(a+n)-\psi(a)).
\label{derivee pochhammer}
\end{equation}

\section{Complete Bell polynomials}

The partial Bell polynomials, $B_{n,k}(x_1, x_2, \dots, x_{n-k+1})$, and the complete Bell polynomials, \\
$B_n(x_1, x_2, \dots, x_n)$, are defined by their generating series, cf. \cite[p. 134]{comtet1974} or \cite[§ 2.8]{riordan1958}:
\begin{align}
\forall k \in \NN, \quad \frac{1}{k!}\left( \sum_{j=1}^{+\infty} \frac{x_j}{j!} t^j \right)^{k} &= \sum_{n=k}^{+\infty} B_{n,k}(x_1, x_2, \dots, x_{n-k+1}) \frac{t^n}{n!}
\label{def bell non complet}\\
\text{ and } \quad \exp\left( \sum_{j=1}^{+\infty} \frac{x_j}{j!} t^j \right)
&= \sum_{n=0}^{+\infty} B_n(x_1, x_2, \dots, x_n) \frac{t^n}{n!}
\label{def bell}
\end{align}
that is:
\begin{align}
B_{n,k}(x_1, x_2, \dots, x_{n-k+1})&=\left.\left({\frac {\partial }{\partial t}}\right)^{n}\frac{1}{k!}\left( \sum_{j=1}^{+\infty} \frac{x_j}{j!} t^j \right)^{k}\right|_{t=0}\nonumber\\
\text{ and } \quad B_{n}(x_{1},\ldots ,x_{n})&=\left.\left({\frac {\partial }{\partial t}}\right)^{n}\exp \left(\sum _{j=1}^{n}x_{j}{\frac {t^{j}}{j!}}\right)\right|_{t=0}.
\label{def bell avec derivée en 0}
\end{align}
The first few complete Bell polynomials are:
\begin{align}
\label{premiers bell B0 B1}
& B_0 = 1 \\
& B_1(x_1) = x_1 \nonumber \\
& B_2(x_1, x_2) = x_1^2 + x_2 \nonumber \\
& B_3(x_1, x_2, x_3) = x_1^3 + 3x_1x_2 + x_3 \nonumber \\
& B_4(x_1, x_2, x_3, x_4) = x_1^4 + 6x_1^2x_2 + 4x_1x_3 + 3x_2^2 + x_4. \nonumber 
\end{align}
\begin{rem}
\label{rem coeff de bell}
The partial Bell polynomials $B_{n,k}(x_1, x_2, \dots, x_{n-k+1})$ have integer coefficients, are homogeneous of degree $k$ and of weight $n$. To be more precise \cite[p. 134]{comtet1974}, their exact expression is:
\begin{align*}
\forall ~ 1\le k\le n, \qquad B_{n,k}(x_1,x_2,\dots,x_{n-k+1})
= n! \sum \prod_{j=1}^{\infty}
\frac{1}{c_j!}
\left(\frac{x_j}{j!}\right)^{c_j}
\end{align*}
where the summation takes place over all integers  $c_1, c_2, \dots \ge 0$, such that $c_1+c_2+c_3+\cdots=k$ and $c_1+2c_2+3c_3+\cdots=n$. Consequently, by  (\ref{bell complet somme bell partiel}) below, the complete Bell polynomials $B_n(x_1, x_2, \dots, x_n)$ also have integer coefficients and are homogeneous of weight $n$.
\end{rem}
We have the following elementary properties for all $n \in \NN$ and for all $\alpha \in \CC$:
\begin{equation}
B_{n}(x_{1},\ldots ,x_{n})=\sum_{k=0}^{n}B_{n,k}(x_1, x_2, \dots, x_{n-k+1})
\label{bell complet somme bell partiel}
\end{equation}
\begin{equation}
B_{n}(\alpha x_{1},\alpha ^{2}x_{2},\dots ,\alpha ^{n}x_{n})=\alpha ^{n}B_{n}(x_{1},x_{2},\dots ,x_{n})
\label{bell alpha^n Bn }
\end{equation}
\begin{equation}
B_{n}(x_{1}+y_{1},\ldots ,x_{n}+y_{n})=\sum _{i=0}^{n}{n \choose i}B_{n-i}(x_{1},\ldots ,x_{n-i})B_{i}(y_{1},\ldots ,y_{i})
\label{bell xi + yi somme}
\end{equation}
\begin{equation}
\sum _{i=0}^{n}{n \choose i}B_{n-i}(x_{1}+\alpha, x_{2}, \ldots ,x_{n-i}) B_{i}(y_{1},\ldots ,y_{i})=\sum _{i=0}^{n}{n \choose i}B_{n-i}(x_{1},\ldots ,x_{n-i})B_{i}(y_{1}+\alpha, y_{2}, \ldots ,y_{i})
\label{bell manipulation x+a vers y+a}
\end{equation}
\begin{equation}
B_{n}(x_{1}+\alpha,x_{2},\dots ,x_{n-1},x_{n})=\sum _{i=0}^{n}{n \choose i}B_{n-i}(x_{1},\ldots ,x_{n-i})\alpha^i
\label{bell x1 + alpha}
\end{equation}
\begin{equation}
\frac {\partial B_{n}}{\partial x_{i}}(x_{1},\ldots ,x_{n})={\binom {n}{i}}B_{n-i}(x_{1},\ldots ,x_{n-i})
\label{bell derivée par xi}
\end{equation}
\begin{equation}
B_{n+1}(x_{1},\ldots ,x_{n+1})=\sum _{i=0}^{n}{n \choose i} B_{n-i}(x_{1},\ldots ,x_{n-i})x_{i+1}
\label{bell Bn en fonction des précédents}
\end{equation}
\begin{equation}
B_{n}(x_{1},x_{2},\dots ,x_{n-1},x_{n}+\alpha)=B_{n}(x_{1},x_{2},\dots ,x_{n-1},x_{n})+\alpha
\label{bell xn + alpha}
\end{equation}

\begin{lem}
Let $f$ be a holomorphic function that does not vanish on an open set $U \subset \CC$, and let $g := \frac{f'}{f}$ be its logarithmic derivative. Then:
\begin{equation}
\forall n \in \NN,\forall z \in U, \quad  f^{(n)}(z) = f(z) \cdot B_n\left(g(z), g'(z), g''(z), \dots, g^{(n-1)}(z)\right)
\label{bell lien derive n ième}
\end{equation}
\end{lem}
\begin{dem}
We proceed by induction. The formula holds for $n=0$ since $B_0=1$. Assume Eq. ($\ref{bell lien derive n ième}$) holds for some $n$; let us prove it for $n+1$.  \\
By ($\ref{bell Bn en fonction des précédents}$) and ($\ref{bell derivée par xi}$), we have:
\begin{align*}
&B_{n+1}\left(g(z), g'(z), \dots, g^{(n)}(z)\right) = \sum _{i=0}^{n}{n \choose i} B_{n-i}\left(g(z), g'(z),  \dots, g^{(n-i-1)}(z)\right) g^{(i)}(z)\\
&= g(z) B_n\left(g(z), g'(z),\dots, g^{(n-1)}(z)\right) +\sum _{i=1}^{n} g^{(i)}(z) \frac {\partial B_{n}}{\partial x_i}\left(g(z), g'(z), g''(z), \dots, g^{(n-1)}(z)\right)\\
&= g(z) B_n\left(g(z), g'(z), \dots, g^{(n-1)}(z)\right) +\frac {\partial}{\partial z}B_{n}\left(g(z), g'(z), \dots, g^{(n-1)}(z)\right)
\end{align*}
and finally:
\begin{align*}
f^{(n+1)}(z) &= f'(z) B_n\left(g(z), g'(z), \dots, g^{(n-1)}(z)\right)+f(z) \frac {\partial}{\partial z}B_{n}\left(g(z), g'(z), \dots, g^{(n-1)}(z)\right)\\
&=f(z) B_{n+1}\left(g(z), g'(z), \dots, g^{(n)}(z)\right).
\end{align*}
\begin{flushright}
$\blacksquare$
\end{flushright}
\end{dem}
In particular, this lemma applies:\\
- by ($\ref{def digamma}$), to $f(z)=\Gamma(z)$ and $g(z)=\psi(z)$ \\
- by ($\ref{derive gamma chapeau}$), to $f(z)=\widehat{\Gamma}(z)$ and $g(z)=-\psi(z)$ \\
- by ($\ref{derivee pochhammer}$), to $f(z)=(z)_{k}$ and $g(z)=\psi(z+k)-\psi(z)$.

\section{Symmetric functions}

For further details on the material described in this section, we  refer to \cite{livreMacdonald}. Let $\alpha_1,\dots,\alpha_p$ be variables (or the roots, counted with multiplicity, of a split polynomial of degree $p$). The elementary symmetric functions are defined, for $1 \le k \le p$, by:
\begin{align}
e_k=e_k(\alpha_1,\dots,\alpha_p) := \sum_{1 \le i_1 < i_2 < \dots < i_k \le p} \alpha_{i_1}\alpha_{i_2}\cdots\alpha_{i_k}
\label{def ek fct symétrique elementaire}
\end{align}
with the conventions $e_0 = 1$ and $e_k = 0$ for $k > p$. The complete homogeneous symmetric functions are also defined, for all $k \ge 0$, by:
\begin{align}
h_k=h_k(\alpha_1,\dots,\alpha_p) := \sum_{1 \le i_1 \le i_2 \le \dots \le i_k \le p} \alpha_{i_1}\alpha_{i_2}\cdots\alpha_{i_k}
\label{def hk fct symétrique complete homogene} 
\end{align}
with, in particular, $h_0 = 1$. The difference between these two definitions lies in the strict or large inequalities in the summation indices. In particular, $h_k$ is generally non-zero for every $k \in \NN$.\\
Moreover, we have the following generating series:
\begin{align}
\sum_{k=0}^{p} e_k t^k = \prod_{i=1}^{p} (1 + \alpha_i t) \quad \text{and} \quad
\sum_{k \ge 0} h_k t^k = \prod_{i=1}^{p} \frac{1}{1 - \alpha_i t}
\label{fct symétrique series génératrices}
\end{align}
where the first is a polynomial and the second is a power series with positive radius of convergence. Since the generating series are inverses of each other up to a sign change in the $\alpha_i$, we have:
\begin{align}
\left(\sum_{k\ge 0} (-1)^k e_k t^k\right) \cdot \left(\sum_{j\ge 0} h_j t^j\right) = 1.
\end{align}
This gives, for all $n \ge 1$:
\begin{align}
\sum_{i=0}^{n} (-1)^i e_i\, h_{n-i} = 0.
\label{somme e_i h_n-i fct symétrique}
\end{align}
Furthermore, we have Newton's identities for the power sums  $p_k = \sum_{i=1}^{p} \alpha_i^k$, see \cite[Eq. (2.11)]{livreMacdonald}:
\begin{align}
\forall k \in \NN, \quad k e_k = \sum_{i=1}^{k} (-1)^{i-1} e_{k-i} p_i  \quad \text{and} \quad
k h_k = \sum_{i=1}^{k} h_{k-i} p_i.
\end{align}

\section{Stirling numbers}
\label{section nombre Stirling}

We refer to \cite{comtet1974, riordan1958} and \cite[\href{https://dlmf.nist.gov/26.8}{§26.8}]{NIST:DLMF} for more details and for the proofs.

The Stirling numbers of the first kind, denoted by $s(n,k)$, are defined by the expansion of the falling factorials:
\begin{align}
\label{def stirling 1 s(n,k)}
\forall n \in \NN, \forall x \in \CC,\quad \prod_{j=0}^{n-1} (x-j) = \sum_{k=0}^{n} s(n,k)\, x^k.
\end{align}
They are also called signed Stirling numbers. The Stirling numbers of the second kind, denoted by $S(n,k)$, count the number of partitions of a set of cardinality $n$ into $k$ non-empty subsets. They are characterized by:
\begin{align}
\label{def stirling 2 S(n,k)}
x^n = \sum_{k=0}^{n} S(n,k)\, \prod_{j=0}^{k-1} (x-j).
\end{align}
The Stirling numbers of the first kind satisfy:
\begin{align*}
\forall ~ 1\le k\le n-1, \qquad s(n,k) = s(n-1,k-1) - (n-1)\, s(n-1,k), 
\end{align*}
with initial conditions $s(n,n)=1$ for all $n \in \NN$ and  $s(n,0)=0$ for all $n \in \NN^{*}$.\\
The Stirling numbers of the second kind satisfy:
\begin{align*}
\forall ~ 1\le k\le n-1, \qquad S(n,k) = S(n-1,k-1) + k\, S(n-1,k)
\end{align*}
with initial conditions $S(n,n)=1$ for all $n \in \NN$ and $S(n,0)=0$ for all $n \in \NN^{*}$.\\
There also exist explicit formulas:
\begin{align*}
\forall ~ 0\le k\le n, \qquad  S(n,k) = \frac{1}{k!} \sum_{j=0}^{k} (-1)^{k-j} \binom{k}{j} j^n
\end{align*}
and, by (\ref{def stirling 1 s(n,k)}) and (\ref{def ek fct symétrique elementaire}), using the relations between coefficients and roots:
\begin{align*}
\forall ~0\le k\le n, \qquad 
s(n,k) = (-1)^{n-k} e_{n-k}(0,1,2,\dots,n-1).
\end{align*}
%Moreover, in connection with the complete homogeneous symmetric functions (\ref{def hk fct symétrique complete homogene}), we have:
%\begin{align*}
%\forall ~0\le k\le n, \qquad S(n,k) = h_{n-k}(0,1,2,\dots,n-1).
%\end{align*}

Finally, by their definition, the Stirling numbers of the first and second kind, arranged in two triangular matrices, form the transition matrices between two bases of the space of polynomials: the canonical basis of monomials $X^k$ and the basis of Pochhammer symbols $X(X-1)(X-2)\dots(X-k+1)$. The fact that these two matrices are inverses of each other \cite[Eq. (5c), p. 213]{comtet1974} is expressed by:
\begin{align}
\label{relation nombre de Stirling 1er et 2eme}
\forall ~ m \le n, \qquad \sum_{k=m}^{n}  s(k,m)\, S(n,k) = \sum_{k=m}^{n}  S(k,m)\, s(n,k) = \delta_{m,n}
\end{align}
where $\delta_{m,n}$ is the Kronecker delta. 
%This relation can also be deduced from (\ref{somme e_i h_n-i fct symétrique}).

\chapter{A continuation theorem for hypergeometric functions}

Generalized hypergeometric functions are the class of objects at the heart of this work. They are related to many special functions. This makes them a particularly suitable field of study for the theory of $E$-functions and the Stokes phenomenon. This chapter has two goals.\\

First, we recall in §3.1 the definition and elementary properties of hypergeometric functions $\pFq{p}{q}{}{}{}$, with a focus on the differential identities that will be used in the following chapters.\\

Second, we will establish an identity, probably well-known to specialists, between a hypergeometric function evaluated at $1/z$ and a series in $z$ (convergent for $|z|<1$). More precisely, we will prove the following continuation theorem:

\begin{thm}\!\\
Let $p=q+1 \in \NN^{*}$. Let $a_1, \ldots, a_p, b_{1},\ldots, b_{q} \in \QQ \setminus -\NN $ be such that for all $i \neq j \in  [\![1,p]\!]$,~$a_i-a_j \notin \ZZ\setminus\{0\}$ and for all $i \in  [\![1,p]\!]$ and for all $j \in  [\![1,q]\!]$,~$a_i-b_j \notin \ZZ$. \label{thm ancien lem pFq= residus}\\ 
Then there exists a function $h$ holomorphic on $\CC\setminus \RR_{-}$ such that:
\begin{align*}
\begin{cases}
\forall ~|z|<1, \quad h(z)&=\frac{\prod_{j=1}^{q} \Gamma(b_{j})}{\prod_{j=1}^{p} \Gamma(a_{j})} \sum\limits_{y \in \left\{a_{1}, \ldots, a_{p}\right\}} \sum\limits_{k=0}^{+\infty} \RES\left(\frac{\Gamma(-s) \prod_{j=1}^{p} \Gamma(a_j + s)}
{\prod_{j=1}^{q} \Gamma(b_j + s)} \, z^{-s} ,-y-k\right) \\
\forall ~|z|>1, \quad h(z)&=\pFq{p}{q}{a_1, \ldots, a_p}{b_1, \ldots, b_q}{\frac{-1}{z}}
\end{cases}.
\end{align*}
Here $\RES\left(g(s),s_0\right)$ is the residue at $s=s_0$ of a meromorphic function $g$. By abuse of notation, for $|\arg(z)| < \pi$, we will write:
\begin{align}
\label{relation hypergeom(1/x) = somme residus }
&\hspace{2cm} \pFq{p}{q}{a_1, \ldots, a_p}{b_1, \ldots, b_q}{\frac{-1}{z}} \\
&= \frac{\prod_{j=1}^{q} \Gamma(b_{j})}{\prod_{j=1}^{p} \Gamma(a_{j})} \sum_{y \in \left\{a_{1}, \ldots, a_{p}\right\}} \sum_{k=0}^{+\infty} \RES\left(\frac{\Gamma(-s) \prod_{j=1}^{p} \Gamma(a_j + s)}
{\prod_{j=1}^{q} \Gamma(b_j + s)} \, z^{-s} ,-y-k\right). \nonumber
\end{align}
\end{thm}

The sum $\sum_{y\in\{a_1,\ldots,a_p\}}$ is taken over the distinct values among the parameters $a_i$. If some $a_i$ coincide, the corresponding residue must be counted only once. Thus the number of terms in this sum is the cardinality of the set $\{a_1,\ldots,a_p\}$.
\bigskip

We will give two proofs of this theorem. The first one (see §3.2), based on the properties of Meijer $G$-functions, is shorter but it makes use of results stated without proof in the literature. The second one (see §3.3) is self-contained, based only on the residue theorem  and Stirling's formula; it is fully detailed for the reader's convenience.
\bigskip

Theorem \ref{thm ancien lem pFq= residus} is the central result of this chapter. It is the tool that will allow us, in chapter 4, to decompose the Laplace transform of a hypergeometric $E$-function into a sum of residues, opening the way to the explicit asymptotic expansion.\\

\section{Generalized hypergeometric functions}
\label{section def pFq}

For a more complete presentation of hypergeometric functions, see the reference works \cite{Bailey1935, Norlund1955, Slater1966, AndrewsAskeyRoy1999, NIST:DLMF}.\\

We gather here the definitions and fundamental properties of generalized hypergeometric functions $\pFq{p}{q}{}{}{}$. We start by recalling their definition as a power series and their domain of convergence, distinguishing the cases $p \leq q$, $p=q+1$ and $p>q+1$. Then we present the differential identities that they satisfy, as well as the successive differentiation formulas that will be used several times later. Finally, we establish a lemma linking a function $\pFq{p}{q}{}{}{}$ whose upper and lower parameters differ by an integer to a derivative or an integral of a function $\pFq{p-1}{q-1}{}{}{}$; this lemma will allow us to handle degenerate cases later.\\

Generalized hypergeometric functions are defined by the formal series:
\begin{equation}
\pFq{p}{q}{a_1, \ldots, a_p}{b_1, \ldots, b_q}{z} := \sum_{k=0}^{+\infty} \frac{(a_1)_k \ldots (a_p)_k}{(1)_k (b_1)_k \ldots (b_q)_k} z^k
\label{def pFq}
\end{equation}
where~ $p$, $q \in \mathbb{N}$, $a_1$, $\ldots$, $a_p \in \CC$ and $-b_1$, $\ldots$, $-b_q \in \CC\setminus\mathbb{N}$.\\
By definition, we can switch the order of the parameters: 
\begin{equation}
\forall \sigma \in \mathfrak {S}_p, \forall \tau \in \mathfrak {S}_q, \quad \pFq{p}{q}{a_1, \ldots, a_p}{b_1, \ldots, b_q}{z} = \pFq{p}{q}{a_{\sigma(1)}, \ldots, a_{\sigma(p)}}{b_{\tau(1)}, \ldots, b_{\tau(q)}}{z}.
\label{pFq ordre des paramètres}
\end{equation}
For $n \in \NN$, by (\ref{pochhamer avec a = -k}), we have for all $ k > n,~~ (-n)_k=0$, and so the series $\pFq{p}{q}{-n,a_2, \ldots, a_p}{b_1, \ldots, b_q}{z}$ reduces to a polynomial of degree at most $n$.
\bigskip

If $p \leq q $, the series $\pFq{p}{q}{-}{-}{z}$ represents an entire function on $\CC$. If $ p = q + 1 $, the series converges in the disk $ |z| < 1 $ and can be analytically continued to $\CC\setminus\left[1,+\infty\right[$. If $p \geq q + 2$, the series diverges for all $z \in \CC^*$. However, it appears in asymptotic expansions, cf. (\ref{DA}), and can be summed in the Borel-Laplace sense (see chapter 7).
\bigskip

Generalized hypergeometric functions satisfy, for all  $i \in \intervv{1,p}$ and for all $j \in \intervv{1,q}$, with $b_j \neq 1$ in the second identity, the following differential identities:
\begin{align}
\left( z \frac{d}{dz} + a_i \right) \pFq{p}{q}{a_1, \ldots, a_i, \ldots, a_p}{b_1, \ldots, b_q}{z}
&= a_i \, \pFq{p}{q}{a_1, \ldots, a_i+1, \ldots, a_p}{b_1, \ldots, b_q}{z}
\label{ai pFq}\\
\left( z \frac{d}{dz} + b_j - 1 \right) \pFq{p}{q}{a_1, \ldots, a_p}{b_1, \ldots, b_j, \ldots, b_q}{z}
&= (b_j - 1) \, \pFq{p}{q}{a_1, \ldots, a_p}{b_1, \ldots, b_j - 1, \ldots, b_q}{z}
\label{bj pFq}\\
\frac{d}{dz} \, \pFq{p}{q}{a_1, \ldots, a_p}{b_1, \ldots, b_q}{z}
&= \frac{ \prod_{i=1}^{p} a_i }{ \prod_{j=1}^{q} b_j } \,
\pFq{p}{q}{a_1+1, \ldots, a_p+1}{b_1+1, \ldots, b_q+1}{z}
\label{derivé pFq}
\end{align}
Combining these three identities, we get that $\pFq{p}{q}{a_1, \ldots, a_p}{b_1, \ldots, b_q}{z}$ is a solution of the hypergeometric differential equation $L_{p,q}~y(z) = 0$ with
\begin{equation}
L_{p,q} := \delta \prod_{j=1}^q (\delta + b_j - 1) - z \prod_{i=1}^p (\delta + a_i)~~~~\text{where}~~ \delta := z \frac{d}{dz}~~.
\label{Lpq eq pFq}
\end{equation}
Moreover, we also have, by induction from ($\ref{ai pFq}$),($\ref{bj pFq}$) and ($\ref{derivé pFq}$): 
\begin{align}
(\delta+a_i)_n ~ \pFq{p}{q}{a_1, \ldots, a_p}{b_1, \ldots, b_q}{z} &= (a_i)_n ~ \pFq{p}{q}{a_1, \ldots, a_i+n, \ldots, a_p}{b_1, \ldots, b_q}{z} 
\label{derivé nième ai pFq}\\
(\delta+b_j-n)_n ~ \pFq{p}{q}{a_1, \ldots, a_p}{b_1, \ldots, b_q}{z} &= (b_j - n)_n \, \pFq{p}{q}{a_1, \ldots, a_p}{b_1, \ldots, b_j - n, \ldots, b_q}{z}
\label{derivé nième bj pFq}\\
\frac{d^{n}}{dz^{n}} \, \pFq{p}{q}{a_1, \ldots, a_p}{b_1, \ldots, b_q}{z}
& = \frac{ \prod_{i=1}^{p} (a_i)_n }{ \prod_{j=1}^{q} (b_j)_n } \, \pFq{p}{q}{a_1+n, \ldots, a_p+n}{b_1+n, \ldots, b_q+n}{z}
\label{derivé nième pFq}
\end{align}
where $(\delta+x)_n :=(\delta+x+n-1) \ldots (\delta+x+1)(\delta+x)=(\delta+x)\ldots (\delta+x+n-1)$ because the factors commute. \\
On the other hand, we have by induction: 
\begin{equation}
\frac{d^{n}}{dz^{n}} \, \pFq{p}{q}{a_1, \ldots, a_p}{b_1, \ldots, b_q}{\frac{1}{z}}
=\sum_{k=0}^{n} \frac{L(n, k) \prod_{i=1}^{p} (a_i)_k }{ z^{n+k} \prod_{j=1}^{q} (b_j)_k} \,
\pFq{p}{q}{a_1+k, \ldots, a_p+k}{b_1+k, \ldots, b_q+k}{\frac{1}{z}}
\label{derivé nième pFq 1/z}
\end{equation}
where $L(n, k) = \begin{cases}
(-1)^n \binom{n}{k} \frac{(n-1)!}{(k-1)!} \text{ if } 1 \leq k \leq n \\
1 \quad \text{ if }  k=n=0 \\
0 \quad \text{ otherwise }
\end{cases}$ are the Lah numbers, cf. \cite[p. 156]{comtet1974} or \cite[p. 44]{riordan1958}. They satisfy the following recurrence relation:
\begin{equation}
\forall n,k \in \NN, \quad L(n+1,k)=-(n+k)L(n,k)-L(n,k-1).
\end{equation}
Moreover, it is possible to reduce a hypergeometric function when an upper and a lower parameter differ by an integer.
\begin{lem}
Let $p$, $q,n \in \mathbb{N}$, $a,a_2$, $\ldots$, $a_p \in \CC$ and $-b_2$, $\ldots$, $-b_q \in \CC\setminus\mathbb{N}$ with $-a\notin \NN$. Then we have:\\
\begin{align}
\pFq{p}{q}{a+n,a_2, \ldots, a_p}{a,b_2, \ldots, b_q}{z}&=\frac{z^{1-a}}{(a)_n}\frac{d^{n}}{dz^{n}}\left(z^{n+a-1}\pFq{p-1}{q-1}{a_2, \ldots, a_p}{b_2, \ldots, b_q}{z}\right)
\label{lien dérivé pFq Fp-1Fq-1}\\
\pFq{p}{q}{a,a_2, \ldots, a_p}{a+n,b_2, \ldots, b_q}{z} &=\frac{(a)_n}{z^{a+n-1}}\int_{z_{n-1}=0}^{z} \cdots\int_{z_0=0}^{z_{1}} \label{lien integration pFq Fp-1Fq-1}\\
& \hspace{2cm} z_{0}^{a-1} \pFq{p-1}{q-1}{a_2, \ldots, a_p}{b_2, \ldots, b_q}{z_0}  dz_0 \ldots dz_{n-1}. \nonumber
\end{align}
\end{lem}
\begin{dem}
By ($\ref{pochhamer produit en croix}$) and ($\ref{derivé nième pochhammer x^a+n-1}$), we have:
\begin{align*}
(a)_n z^{n+a-1}\pFq{p}{q}{a+n,a_2, \ldots, a_p}{a,b_2, \ldots, b_q}{z}&=\sum_{k=0}^{+\infty} \frac{(a_2)_k \ldots (a_p)_k}{k! (b_2)_k \ldots (b_q)_k} (a+k)_n z^{n+a-1+k}\\
&=z^n\frac{d^{n}}{dz^{n}}\left(z^{n+a-1}\pFq{p-1}{q-1}{a_2, \ldots, a_p}{b_2, \ldots, b_q}{z}\right).
\end{align*}
This proves the first equality.\\
On the other hand, $\int_{z_{0}=0}^{z_{1}} z_{0}^{a-1+k} dz_{0} =\frac{z_1^{a+k}}{a+k}$ and by induction:
\begin{equation}
\int_{z_{n-1}=0}^{z_{n}}\cdots\int_{z_0=0}^{z_{1}}z_{0}^{a-1+k}dz_0 \ldots dz_{n-1}=\frac{z_n^{a+k+n-1}}{(a+k)_n}.
\nonumber
\end{equation}
This proves the second equality, using again ($\ref{pochhamer produit en croix}$).
\end{dem}
\begin{flushright}
$\blacksquare$
\end{flushright}

\section{A short proof of Theorem \ref{thm ancien lem pFq= residus} using Meijer $G$-functions}

For a more complete presentation of Meijer $G$-functions, see \cite{refGMeijer, NIST:DLMF}.\\

Meijer $G$-functions are defined by a contour integral involving products of Gamma functions. After recalling the definition and the different possible contours of integration, we state a theorem which gives the expression of a Meijer $G$-function as a linear combination of hypergeometric functions under certain assumptions. This allows us to give a short proof of Theorem \ref{thm ancien lem pFq= residus} on analytic continuation stated in the introduction of this chapter.\\

Let us recall the following facts \cite[\href{https://dlmf.nist.gov/16.17}{Chapter 16.17}]{NIST:DLMF};  the illustration in Figure 3.1 below is also taken from this reference. Meijer $G$-functions are defined by: 
\begin{equation}
G_{p,q}^{m,n}\left( \begin{array}{c}
a_1, \ldots, a_p \\
b_1, \ldots, b_q
\end{array} \Bigg|\ z \ \right) = \frac{1}{2\pi \ii} \int_L \frac{\prod_{j=1}^{m} \Gamma(b_j - s) \prod_{j=1}^{n} \Gamma(1 - a_j + s)}{\prod_{j=m+1}^{q} \Gamma(1 - b_j + s) \prod_{j=n+1}^{p} \Gamma(a_j - s)} z^s \, ds,
\label{def G-meijer}
\end{equation}
where:
\begin{itemize}
    \item $p$, $q$, $m$, and $n$ are non-negative integers such that $0 \leq m \leq q$ and $0 \leq n \leq p$.
    \item $a_1, \ldots, a_p$ and $b_1, \ldots, b_q$ are complex numbers such that for all $k \in \{1, \ldots, n\}$ and for all $j \in \{1, \ldots, m\}$, we have $ a_k - b_j \notin \mathbb{N}^* $.
    \item $L$ is a path in the complex plane which separates the poles of the functions $\Gamma(b_j - s)$ for $j \in \{1, \ldots, m\}$ and the poles of the functions $\Gamma(1 - a_k + s)$ for $k \in \{1, \ldots, n\}$ (see Figure 3.1).
\end{itemize}

\begin{figure}
\includegraphics[scale=0.5]{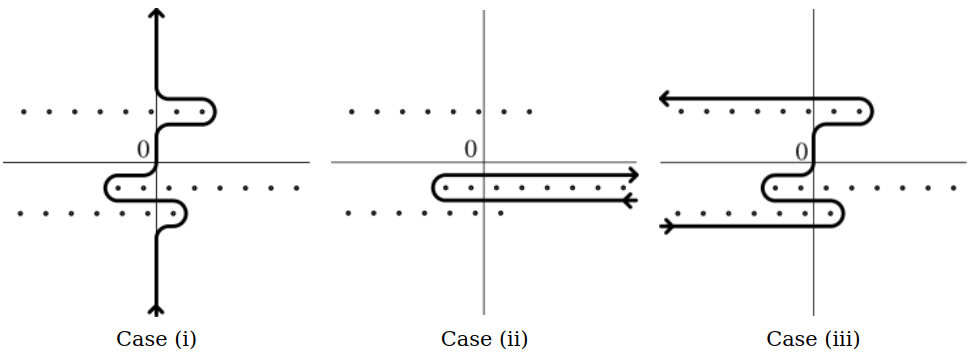}
\caption{The contour $L$}
\end{figure}

There are three possible choices for the contour $L$, illustrated in Figure 3.1 in the case $m = 1, n = 2$:
\begin{enumerate}
  \item[(i)] $L$ is a vertical line going from  $-\ii\infty$ to $+\ii\infty$ that we shift such that all poles of $\Gamma(b_j - s)$, $j \in \{1, \ldots, m\}$, are on the right of the line, while all poles of $\Gamma(1 - a_k + s)$, $k \in \{1, \ldots, n\}$, are on the left. 
  The integral converges if $p + q < 2(m + n)$ and $|\arg z| < \left(m + n - \frac{1}{2}(p + q)\right)\pi$.

  \item[(ii)] $L$ is a loop starting from infinity along a line parallel to the positive real axis, encircling the poles of $\Gamma(b_\ell - s)$ once in the negative direction, then returning to infinity along another line parallel to the positive real axis.
  The integral converges for all $z \neq 0$ if $p < q$, and for $0 < |z| < 1$ if $p = q \geq 1$.

  \item[(iii)] $L$ is a loop starting from infinity along a line parallel to the negative real axis, encircling the poles of $\Gamma(1 - a_\ell + s)$ once in the positive direction, then returning to infinity along another line parallel to the negative real axis. 
  The integral converges for all $z$ if $p > q$, and for $|z| > 1$ if $p = q \geq 1$.
\end{enumerate}
When several of these cases apply, the Meijer $G$-function takes the same value.
$\vspace{1cm}$

On the one hand, we define: 
\begin{equation}
R_{p,q}^{m,n}\left( \begin{array}{c}
a_1, \ldots, a_p \\
b_1, \ldots, b_q
\end{array} \Bigg| z, s \right) := \frac{\prod_{j=1}^{m} \Gamma(b_j - s) \prod_{j=1}^{n} \Gamma(1 - a_j + s)}{\prod_{j=m+1}^{q} \Gamma(1 - b_j + s) \prod_{j=n+1}^{p} \Gamma(a_j - s)} z^s
\label{def Rmnpq}
\end{equation}
in order to apply the residue theorem to a contour inspired by case (ii) above. This gives for $p<q$ or ($p=q$ and $|z|<1$) and $a_1, \ldots, a_p, b_{1},\ldots, b_{q} \in \QQ \setminus -\NN $ such that for all $i \neq j \in  [\![1,q]\!]$,~$b_i-b_j \notin \ZZ\setminus\{0\}$ and for all $i \in  [\![1,p]\!]$ and for all $j \in  [\![1,q]\!]$,~$a_i-b_j \notin \ZZ$ (see \cite[p. 137]{MeijerGpdf}):
\begin{equation}
G_{p,q}^{m,n}\left( \begin{array}{c}
a_1, \ldots, a_p \\
b_1, \ldots, b_q
\end{array} \Bigg|\ z \ \right) = \sum_{y \in \left\{b_{1}, \ldots, b_{m}\right\}} \sum_{k=0}^{+\infty} \RES\Big(R_{p,q}^{m,n}\left( \begin{array}{c}
a_1, \ldots, a_p \\
b_1, \ldots, b_q
\end{array} \Bigg| z, -s \right) ,-y-k\Big)
\label{relation G meijer et résidus}
\end{equation}
However, I have not found any complete proof of this equality in the literature. This fundamental formula will be proved in detail below (Step 3 in § 3.3), in the particular case where we will apply it.
\bigskip

If all poles are simple, one can recognize hypergeometric functions by computing the residues in (\ref{relation G meijer et résidus}); this gives the following theorem, see \cite[p. 208]{livre1953} or \cite[\href{https://dlmf.nist.gov/16.17.E2}{Eq. (16.17.2)}]{NIST:DLMF}: 

\begin{thm}
\label{thm Slater}
Let $p \leq q$ and $|z|<1$. Assume that no pair of lower parameters $b_j$ (with $j = 1,\ldots,m$) differs by an integer, and that $a_j - b_k \notin \mathbb{N}^*$ for all $j = 1,\ldots,n$ and $k = 1,\ldots,m$. Then:
\begin{equation}
G_{p,q}^{m,n}\left( \! \begin{array}{c}
a_1, \ldots, a_p \\
b_1, \ldots, b_q
\end{array} \Bigg| z \right) = \sum_{k=1}^{m} A^{m,n}_{p,q,k}(z)
\pFq{p}{q-1}{1 + b_k - a_1 ~ \ldots ~ 1 + b_k - a_p}{1 + b_k - b_1 ~\widehat{\ldots}~ 1 + b_k - b_q}{(-1)^{p-m-n} z}
\label{residue simple G-meijer}
\end{equation}
where the symbol $\widehat{\ldots}$ indicates that the term ${1 + b_k - b_k}$ is omitted.
\medskip
The coefficients $A^{m,n}_{p,q,k}(z)$ are given by:
\begin{equation}
A^{m,n}_{p,q,k}(z) =
\frac{
\prod_{\substack{\ell=1 \\ \ell \neq k}}^{m} \Gamma(b_\ell - b_k)
 \prod_{\ell=1}^{n} \Gamma(1 + b_k - a_\ell) \, z^{b_k}
}{
\prod_{\ell = m+1}^{q} \Gamma(1 + b_k - b_\ell)
 \prod_{\ell = n+1}^{p} \Gamma(a_\ell - b_k)
}
\label{def Apqmnz G-meijer}.
\end{equation}
\end{thm}
This theorem is interesting since it shows a close connection of Meijer $G$-functions with hypergeometric functions. However, we won't make use of it.
\bigskip

On the other hand, let $|z|>1$ be such that $|\arg(z)| < \pi$. Then we have (see \cite[\href{https://dlmf.nist.gov/16.18.E1}{(16.18.1)}]{NIST:DLMF} or \cite[(1.8)]{refGMeijer}  or \cite[p. 43]{Srivastava1984}):
\begin{equation}
\pFq{q+1}{q}{a_1, \ldots, a_{q+1}}{b_1, \ldots, b_q}{\frac{-1}{z}} = \frac{\prod_{j=1}^{q} \Gamma(b_{j})}{\prod_{j=1}^{q+1} \Gamma(a_{j})} G_{q+1,q+1}^{q+1,1}\left( \begin{array}{c}
1,~b_1, \ldots, b_q \\
a_1, \ldots, a_{q+1}
\end{array} \Bigg|\ z\right).
\label{relation hypergeom(1/x) = G meijer (x) }
\end{equation}

Note that the lower and upper parameters are inverted on both sides of equation (\ref{relation hypergeom(1/x) = G meijer (x) }).

However, formula (\ref{relation hypergeom(1/x) = G meijer (x) }) is not completely proved in any of these three references. This formula will be proved in detail below (Step 2 in § 3.3). 
\bigskip

Case (i) above shows that $G_{q+1,q+1}^{q+1,1}\left( \begin{array}{c}
1,~b_1, \ldots, b_q \\
a_1, \ldots, a_{q+1}
\end{array} \Bigg|\ z\right)$ is holomorphic on $\CC \setminus \RR_{-}$. We demonstrate this in detail below (Step 1 in §3.3). Thus, by analytic continuation, combining ($\ref{relation hypergeom(1/x) = G meijer (x) }$) and ($\ref{relation G meijer et résidus}$) with $a_i$ and $b_j$ inverted, and $a_i-a_j \notin \ZZ\setminus\{0\}$, we get a short proof of Theorem \ref{thm ancien lem pFq= residus}.
\bigskip

For the reader's convenience, we give now in § 3.3 a complete proof of Theorem \ref{thm ancien lem pFq= residus} without using Meijer $G$-functions explicitly.

\section{A detailed proof of Theorem \ref{thm ancien lem pFq= residus} using the residue theorem}

This section is devoted to a more detailed proof of Theorem \ref{thm ancien lem pFq= residus}, which does not use any assumed result. The proof, based on the residue theorem and an analytic continuation argument, is divided into three steps: convergence of the integral, computation in the domain $|z|>1$, then computation in the domain $|z|<1$. \\

\begin{dem}
First, for complex $z$ and $s$, we have:
\begin{align} 
z^{s}&=e^{s\ln(z)}=e^{(\RE(s)+\ii\IM(s))(\ln|z|+\ii\arg(z))} \nonumber \\
\text{ so } \quad |z^{s}|&=e^{\RE(s)\ln|z|-\IM(s)\arg(z)}.
\label{module z s}
\end{align}
Stirling's asymptotic expansion (\ref{equivalent Stirling}) then becomes:
\begin{align}
&\forall \alpha \in \RR, \forall s \in \CC,|\arg(s)|<\pi,\nonumber\\
&|\Gamma(\alpha \pm s)| \underset{|s| \to +\infty}\sim \sqrt{2\pi} ~ e^{\RE(\alpha \pm s -\frac{1}{2})\ln|\alpha \pm s|\mp \IM(s)\arg(\alpha \pm s)} ~ e^{-\alpha \mp \RE(s)}.
\label{stirling alpha +-s}
\end{align}
We set:
\begin{align}
R(z,s)&:=\frac{\Gamma(s) \prod_{j=1}^{p} \Gamma(a_j - s)}
{\prod_{j=1}^{q} \Gamma(b_j - s)} \, z^{s} \label{def R(z,s)}\\
\text{and} \qquad I(z)&:= \frac{1}{2\pi \ii} \int_{L} R(z,s) ds \label{def I(z)}
\end{align}
where $L$ is a line from $-\ii\infty$ to $+\ii\infty$ modified if necessary to avoid the poles (as for the red path in Figure 3.2 below, and as in case (i) of Figure 3.1 in §3.2). For fixed $z$, the function $s \mapsto R(z,s)$ is  meromorphic. We observe, using definitions (\ref{def G-meijer}) and (\ref{def Rmnpq}), that:
\begin{align}
R(z,s)=R_{q+1,q+1}^{q+1,1}\left( \begin{array}{c}
1,~b_1, \ldots, b_q \\
a_1, \ldots, a_{q+1}
\end{array} \Bigg| z, s \right) \qquad \text{and} \qquad I(z)=G_{q+1,q+1}^{q+1,1}\left( \begin{array}{c}
1,~b_1, \ldots, b_q \\
a_1, \ldots, a_{q+1}
\end{array} \Bigg|\ z\right).
\label{lien entre R(z,s) I(z) et R et G meijer}
\end{align}
Let us divide the proof into three steps.

\subsection*{Step 1: holomorphy of $I$ on $\CC \setminus \RR_{-}$}
We will show, by the dominated convergence theorem, that $\left|R(z,s) \right|$ is integrable on $L$, for any parameters $a_i$ and $b_j$, as soon as $|\arg(z)|< \pi$. This will ensure the holomorphy of $I$ on $\CC \setminus \RR_{-}$.\\
To study the convergence of the integral, since the path $L$ goes from $-\ii\infty$ to $+\ii\infty$, we may assume that $\RE(s)$ is zero. We then write $s=\pm \ii t$ with $t>0$. Noting that
\begin{align*}
\forall \alpha \in \RR, \qquad \arg(\alpha \pm \ii t) \underset{t \to +\infty}{\longrightarrow} \pm \frac{\pi}{2},
\end{align*}
we have by (\ref{stirling alpha +-s}):
\begin{align*}
|\Gamma(\alpha \pm \ii t)| & \underset{t \to +\infty}\sim  \sqrt{2\pi} ~ e^{(\alpha -\frac{1}{2})\ln|\alpha \pm \ii t| - t \frac{\pi}{2}} ~ e^{-\alpha}  \\
 & \hspace{0.4cm} =  \underset{t \to +\infty}{\mathcal{O}} \Big(t^{\alpha-\frac{1}{2}} e^{- t \frac{\pi}{2}}  \Big).
\end{align*}
Combining this with (\ref{def R(z,s)}) and (\ref{module z s}), we have for some constant $A$:
\begin{align*}
\left| R(z,\pm \ii t)\right| &= \left| \frac{\Gamma(\pm \ii t) \prod_{j=1}^{p} \Gamma(a_j \mp \ii t)}
{\prod_{j=1}^{q} \Gamma(b_j \mp \ii t)} z^{\pm \ii t} \right| \\
&=  \underset{t \to +\infty}{\mathcal{O}} \Big(t^{A} ~ \frac{e^{- t \frac{\pi}{2}(1+p)}}{e^{- t \frac{\pi}{2}q}} ~ e^{\mp t \arg(z)} \Big)\\
&=  \underset{t \to +\infty}{\mathcal{O}} \Big(t^{A} ~ e^{-t\pi} ~ e^{\mp t \arg(z)} \Big) \qquad \text{since } p=q+1.
\end{align*}
And since $~~ -t\pi \mp t \arg(z) < 0 \Longleftrightarrow \mp \arg(z) < \pi\Longleftrightarrow |\arg(z)| < \pi$, we have by comparison of growth that $\left|R(z,s) \right|$ is integrable on $L$ as soon as $|\arg(z)|< \pi$.

\subsection*{Step 2: value of $I(z)$ for $|z|>1$}

\tikzset{every picture/.style={line width=0.75pt}} %set default line width to 0.75pt        

\begin{tikzpicture}[x=0.75pt,y=0.75pt,yscale=-1,xscale=1]

\draw   (576.15,200.36) -- (597.85,179.64)(576.64,179.15) -- (597.36,200.85) ;
%Straight Lines [id:da534586808571947] 
\draw    (330.23,-2.3) -- (329.23,301.7) ;
%Straight Lines [id:da7721112514112474] 
\draw    (618.73,146.7) -- (-6.77,144.7) ;
\draw   (255.15,91.36) -- (276.85,70.64)(255.64,70.15) -- (276.36,91.85) ;
\draw   (288.15,91.36) -- (309.85,70.64)(288.64,70.15) -- (309.36,91.85) ;
\draw   (542.15,199.36) -- (563.85,178.64)(542.64,178.15) -- (563.36,199.85) ;
\draw   (471.15,202.36) -- (492.85,181.64)(471.64,181.15) -- (492.36,202.85) ;
\draw   (506.15,201.36) -- (527.85,180.64)(506.64,180.15) -- (527.36,201.85) ;
\draw   (77.15,155.36) -- (98.85,134.64)(77.64,134.15) -- (98.36,155.85) ;
\draw   (112.15,154.36) -- (133.85,133.64)(112.64,133.15) -- (133.36,154.85) ;
\draw   (143.15,154.36) -- (164.85,133.64)(143.64,133.15) -- (164.36,154.85) ;
\draw   (177.15,154.36) -- (198.85,133.64)(177.64,133.15) -- (198.36,154.85) ;
\draw   (212.15,155.36) -- (233.85,134.64)(212.64,134.15) -- (233.36,155.85) ;
\draw   (248.15,154.36) -- (269.85,133.64)(248.64,133.15) -- (269.36,154.85) ;
\draw   (282.15,155.36) -- (303.85,134.64)(282.64,134.15) -- (303.36,155.85) ;
\draw   (320.15,155.36) -- (341.85,134.64)(320.64,134.15) -- (341.36,155.85) ;
\draw   (573.15,85.36) -- (594.85,64.64)(573.64,64.15) -- (594.36,85.85) ;
\draw   (536.15,86.36) -- (557.85,65.64)(536.64,65.15) -- (557.36,86.85) ;
\draw   (501.15,86.36) -- (522.85,65.64)(501.64,65.15) -- (522.36,86.85) ;
\draw   (466.15,88.36) -- (487.85,67.64)(466.64,67.15) -- (487.36,88.85) ;
\draw   (430.15,89.36) -- (451.85,68.64)(430.64,68.15) -- (451.36,89.85) ;
\draw   (391.15,90.36) -- (412.85,69.64)(391.64,69.15) -- (412.36,90.85) ;
\draw   (355.15,91.36) -- (376.85,70.64)(355.64,70.15) -- (376.36,91.85) ;
\draw   (319.15,89.36) -- (340.85,68.64)(319.64,68.15) -- (340.36,89.85) ;
\draw   (319.15,236.36) -- (340.85,215.64)(319.64,215.15) -- (340.36,236.85) ;
\draw   (504.15,233.36) -- (525.85,212.64)(504.64,212.15) -- (525.36,233.85) ;
\draw   (470.15,233.36) -- (491.85,212.64)(470.64,212.15) -- (491.36,233.85) ;
\draw   (434.15,233.36) -- (455.85,212.64)(434.64,212.15) -- (455.36,233.85) ;
\draw   (398.15,235.36) -- (419.85,214.64)(398.64,214.15) -- (419.36,235.85) ;
\draw   (356.15,233.36) -- (377.85,212.64)(356.64,212.15) -- (377.36,233.85) ;
\draw   (284.15,237.36) -- (305.85,216.64)(284.64,216.15) -- (305.36,237.85) ;
\draw   (540.15,231.36) -- (561.85,210.64)(540.64,210.15) -- (561.36,231.85) ;
\draw   (576.15,231.36) -- (597.85,210.64)(576.64,210.15) -- (597.36,231.85) ;
%Curve Lines [id:da8341630317298045] 
\draw [color={rgb, 255:red, 208; green, 2; blue, 27 }  ,draw opacity=1 ][line width=1.5]    (274.23,224.7) .. controls (301.23,185.7) and (334.23,241.7) .. (330.23,165.7) ;
%Curve Lines [id:da7063578082225055] 
\draw [color={rgb, 255:red, 208; green, 2; blue, 27 }  ,draw opacity=1 ][line width=1.5]    (329.82,257.13) .. controls (336.32,215.63) and (281.23,272.7) .. (274.23,224.7) ;
%Curve Lines [id:da9936637758419882] 
\draw [color={rgb, 255:red, 208; green, 2; blue, 27 }  ,draw opacity=1 ][line width=1.5]    (330.23,121.7) .. controls (338.73,63.2) and (239.23,125.7) .. (242.73,70.2) ;
%Curve Lines [id:da6912213872671383] 
\draw [color={rgb, 255:red, 208; green, 2; blue, 27 }  ,draw opacity=1 ][line width=1.5]    (328.23,27.7) .. controls (348.23,94.7) and (244.23,36.7) .. (242.23,80.7) ;
%Straight Lines [id:da5538377900660655] 
\draw [color={rgb, 255:red, 208; green, 2; blue, 27 }  ,draw opacity=1 ][line width=1.5]    (330.23,-2.3) -- (329.23,43.7) ;
%Curve Lines [id:da9692203308645835] 
\draw [color={rgb, 255:red, 208; green, 2; blue, 27 }  ,draw opacity=1 ][line width=1.5]    (354.23,146.7) .. controls (356.23,117.7) and (322.23,143.7) .. (330.23,121.7) ;
%Curve Lines [id:da7196097424680734] 
\draw [color={rgb, 255:red, 208; green, 2; blue, 27 }  ,draw opacity=1 ][line width=1.5]    (330.23,165.7) .. controls (341.57,165.13) and (345.01,166.81) .. (349.83,164.01) .. controls (354.66,161.21) and (355.1,157.1) .. (354.23,146.7) ;
%Straight Lines [id:da7128990084539618] 
\draw [line width=1.5]    (329.82,30.27) -- (330.2,0.7) ;
\draw [shift={(330.23,-2.3)}, rotate = 90.73] [color={rgb, 255:red, 0; green, 0; blue, 0 }  ][line width=1.5]    (14.21,-4.28) .. controls (9.04,-1.82) and (4.3,-0.39) .. (0,0) .. controls (4.3,0.39) and (9.04,1.82) .. (14.21,4.28)   ;
%Straight Lines [id:da9102471319009214] 
\draw [line width=1.5]    (618.73,146.7) -- (637.23,146.7) ;
\draw [shift={(640.23,146.7)}, rotate = 180] [color={rgb, 255:red, 0; green, 0; blue, 0 }  ][line width=1.5]    (14.21,-4.28) .. controls (9.04,-1.82) and (4.3,-0.39) .. (0,0) .. controls (4.3,0.39) and (9.04,1.82) .. (14.21,4.28)   ;
%Shape: Arc [id:dp9919344604980105] 
\draw  [draw opacity=0][line width=1.5]  (329.82,257.13) .. controls (316.97,262.02) and (303.06,264.7) .. (288.53,264.7) .. controls (223.2,264.7) and (170.23,210.53) .. (170.23,143.7) .. controls (170.23,76.87) and (223.2,22.7) .. (288.53,22.7) .. controls (303.06,22.7) and (316.97,25.38) .. (329.82,30.27) -- (288.53,143.7) -- cycle ; \draw  [color={rgb, 255:red, 65; green, 117; blue, 5 }  ,draw opacity=1 ][line width=1.5]  (329.82,257.13) .. controls (316.97,262.02) and (303.06,264.7) .. (288.53,264.7) .. controls (223.2,264.7) and (170.23,210.53) .. (170.23,143.7) .. controls (170.23,76.87) and (223.2,22.7) .. (288.53,22.7) .. controls (303.06,22.7) and (316.97,25.38) .. (329.82,30.27) ;  
%Straight Lines [id:da6401909265694005] 
\draw [color={rgb, 255:red, 65; green, 117; blue, 5 }  ,draw opacity=1 ][line width=1.5]    (198.23,66.7) -- (189.09,78.34) ;
\draw [shift={(187.23,80.7)}, rotate = 308.16] [color={rgb, 255:red, 65; green, 117; blue, 5 }  ,draw opacity=1 ][line width=1.5]    (14.21,-4.28) .. controls (9.04,-1.82) and (4.3,-0.39) .. (0,0) .. controls (4.3,0.39) and (9.04,1.82) .. (14.21,4.28)   ;
%Straight Lines [id:da156927183148173] 
\draw [color={rgb, 255:red, 65; green, 117; blue, 5 }  ,draw opacity=1 ][line width=1.5]    (214.23,237.7) -- (229.8,248.94) ;
\draw [shift={(232.23,250.7)}, rotate = 215.84] [color={rgb, 255:red, 65; green, 117; blue, 5 }  ,draw opacity=1 ][line width=1.5]    (14.21,-4.28) .. controls (9.04,-1.82) and (4.3,-0.39) .. (0,0) .. controls (4.3,0.39) and (9.04,1.82) .. (14.21,4.28)   ;
%Straight Lines [id:da843620511473804] 
\draw [color={rgb, 255:red, 208; green, 2; blue, 27 }  ,draw opacity=1 ][line width=1.5]    (284.23,62.7) -- (305.23,62.7) ;
\draw [shift={(308.23,62.7)}, rotate = 180] [color={rgb, 255:red, 208; green, 2; blue, 27 }  ,draw opacity=1 ][line width=1.5]    (14.21,-4.28) .. controls (9.04,-1.82) and (4.3,-0.39) .. (0,0) .. controls (4.3,0.39) and (9.04,1.82) .. (14.21,4.28)   ;
%Straight Lines [id:da4367047949459214] 
\draw [color={rgb, 255:red, 208; green, 2; blue, 27 }  ,draw opacity=1 ][line width=1.5]    (305.23,208.7) -- (310.23,208.7) ;
\draw [shift={(313.23,208.7)}, rotate = 180] [color={rgb, 255:red, 208; green, 2; blue, 27 }  ,draw opacity=1 ][line width=1.5]    (14.21,-4.28) .. controls (9.04,-1.82) and (4.3,-0.39) .. (0,0) .. controls (4.3,0.39) and (9.04,1.82) .. (14.21,4.28)   ;
%Straight Lines [id:da32988854006478774] 
\draw [color={rgb, 255:red, 208; green, 2; blue, 27 }  ,draw opacity=1 ][line width=1.5]    (354.23,157.9) -- (354.23,138.5) ;
\draw [shift={(354.23,135.5)}, rotate = 90] [color={rgb, 255:red, 208; green, 2; blue, 27 }  ,draw opacity=1 ][line width=1.5]    (14.21,-4.28) .. controls (9.04,-1.82) and (4.3,-0.39) .. (0,0) .. controls (4.3,0.39) and (9.04,1.82) .. (14.21,4.28)   ;
\draw   (49.15,155.36) -- (70.85,134.64)(49.64,134.15) -- (70.36,155.85) ;
\draw   (17.15,153.36) -- (38.85,132.64)(17.64,132.15) -- (38.36,153.85) ;
%Shape: Moon [id:dp9041932103339411] 
\draw  [color={rgb, 255:red, 255; green, 255; blue, 255 }  ,draw opacity=1 ][fill={rgb, 255:red, 255; green, 255; blue, 255 }  ,fill opacity=1 ][line width=2.25]  (260.59,98) .. controls (243.31,95.41) and (230.58,84.81) .. (232.15,74.32) .. controls (233.72,63.83) and (248.99,57.41) .. (266.27,60) .. controls (252.44,60.16) and (241.33,66.35) .. (239.97,75.49) .. controls (238.6,84.63) and (247.41,93.79) .. (260.59,98) -- cycle ;
\node[below=0.5cm] at (current bounding box.south) {Figure 3.2: The contour $\gamma_r$};
\end{tikzpicture}

For $r$ large enough, the circle centered at $O$ with radius $r$ has only two intersection points with the path $L$ going from $-i\infty$ to $+i\infty$. We consider the closed contour $\gamma_r$ joining these two points along the same path as $L$ (red path in Figure 3.2) and closing along the half-circle of radius $r$ (green path in Figure 3.2). We only consider this contour for $r$ avoiding the poles (represented by crosses in Figure 3.2).\\
On the one hand, for all $r$ large enough, we have:

\begin{align}
\int_{\gamma_r} = \int_{red~path} + \int_{green~path}
\label{égalité intégrale pour tout r 1}
\end{align}
On the other hand, for all $r$ large enough, the poles inside $\gamma_r$ are the $-k \in -\NN$ with $k<r$. So we have, by the residue theorem:
\begin{align*}
\int_{\gamma_r} R(z,s) ds &= 2\pi \ii \sum_{0\leq k<r} \RES\Big(R(z,s),-k\Big) \\
&=2\pi \ii \sum_{0\leq k<r} \frac{\prod_{j=1}^{q+1} \Gamma(a_j +k)}{\prod_{j=1}^{q} \Gamma(b_j +k)} \frac{(-1)^k}{k!}z^{-k} \quad \text{ by } (\ref{def R(z,s)}) \text{ and }(\ref{résidu gamma}).
\end{align*}
Hence, taking the limit as $r$ tends to $+\infty$, and using (\ref{def pochhamer avec gamma}), we get:
\begin{align}
\lim\limits_{r\to+\infty}\int_{\gamma_r} R(z,s) ds = 2\pi \ii \frac{\prod_{j=1}^{q+1} \Gamma(a_j)}{\prod_{j=1}^{q} \Gamma(b_j)}\pFq{q+1}{q}{a_1, \ldots, a_{q+1}}{b_1, \ldots, b_q}{\frac{-1}{z}}
\label{limite int gamma r 1}
\end{align}
which indeed converges when $|z|>1$. \\
Moreover, by (\ref{def I(z)}), we have:
\begin{align}
\lim\limits_{r\to+\infty}\int_{red~path} R(z,s) ds = 2\pi \ii ~ I(z).
\label{limite int rouge 1}
\end{align}
Let us show that:
\begin{align}
\lim\limits_{r\to+\infty}\int_{green~path} R(z,s) ds = 0.
\label{limite int vert 1}
\end{align}
On the green path, we write $s=r\cos(\theta)+\ii ~ r\sin(\theta)=re^{\ii\theta}$ with $-\pi <\theta <\pi$.\\
By (\ref{module z s}) and (\ref{stirling alpha +-s}), we have:
\begin{align}
&|z^{s}|=e^{r \cos(\theta)\ln|z|-r\sin(\theta)\arg(z)} \label{module z s applique} \\
\forall \alpha \in \RR, \quad &|\Gamma(\alpha \pm s)| =  \underset{r \to +\infty}{\mathcal{O}} \Big(r^{\alpha \pm r\cos(\theta) -\frac{1}{2}} ~ e^{\mp r\sin(\theta)\arg(\pm e^{\ii\theta})} ~ e^{\mp r\cos(\theta)} \Big)\label{module gamma alpha +- s applique}  \\
\text{and} ~  \arg\left(-e^{\ii\theta}\right)=& \left\{
    \begin{array}{ll}
        \theta + \pi & \mbox{if } \theta \in \left]-\pi,0\right] \\
        \theta - \pi & \mbox{if}~ \theta \in \left]0,\pi\right]
    \end{array}
\right. = \theta + \varepsilon \pi
~~\text{where} ~~ \varepsilon := \left\{
    \begin{array}{ll}
        +1 & \mbox{if } \theta \in \left]-\pi,0\right] \\
        -1 & \mbox{if}~ \theta \in \left]0,\pi\right]
    \end{array}
\right. \label{arg -e i theta} .
\end{align}
Combining this with (\ref{def R(z,s)}), we have for some constant $A'$: 
\begin{align*}
&\left| R \left(z,r e^{\ii\theta} \right) \right| = \Bigg|\frac{\prod_{j=1}^{q+1} \Gamma\left(a_j -re^{\ii\theta}\right)}{\prod_{j=1}^{q} \Gamma\left(b_j -re^{\ii\theta}\right)} \Gamma\left(r e^{\ii\theta}\right) z^{re^{\ii\theta}} \Bigg| \\
&=\underset{r \to +\infty}{\mathcal{O}} \Big( r^{A'} r^{-r\cos(\theta)}~e^{r\sin(\theta)(\theta+\varepsilon \pi)}~e^{r\cos(\theta)}~r^{r\cos(\theta)}~e^{-r\sin(\theta)\theta}e^{-r\cos(\theta)}~e^{r \cos(\theta)\ln|z|-r\sin(\theta)\arg(z)} \Big)\\
&=\underset{r \to +\infty}{\mathcal{O}} \Big( r^{A'} e^{r\sin(\theta)(\varepsilon \pi-\arg(z))}~e^{r \cos(\theta)\ln|z|} \Big)
\end{align*}
Now, for all $\theta \in \left]-\pi,-\frac{\pi}{2}\right[ \cup \left]\frac{\pi}{2},\pi\right[$, corresponding to the values of $\theta$ on the green path, we have:
\begin{align*}
\sin(\theta)(\varepsilon \pi-\arg(z)) &< 0 \quad \text{ since } |\arg(z)|<\pi \\
\text{ and }~~ \quad \cos(\theta)\ln|z|&<0 \quad \text{ since } |z|>1.
\end{align*} 
So we get:
\begin{align*}
\forall \theta \in \left]-\pi,-\frac{\pi}{2}\right[ \cup \left]\frac{\pi}{2},\pi\right[,\quad \left| R \left(z,r e^{\ii\theta} \right) \right| = \underset{r \to +\infty}{\mathcal{O}} \Big( \frac{1}{r^{2}} \Big)
\end{align*}
and we indeed have:
\begin{align*}
\left| \int_{green~path} R(z,s) ds \right| = \underset{r \to +\infty}{\mathcal{O}} \Big( \frac{1}{r^{2}} \pi r \Big).
\end{align*}
Thus, passing to the limit in (\ref{égalité intégrale pour tout r 1}) and combining (\ref{limite int gamma r 1}),(\ref{limite int rouge 1}) and (\ref{limite int vert 1}), we obtain:
\begin{align}
\forall z \in \CC, |z|>1,\quad I(z)=\frac{\prod_{j=1}^{q+1} \Gamma(a_j)}{\prod_{j=1}^{q} \Gamma(b_j)}\pFq{q+1}{q}{a_1, \ldots, a_{q+1}}{b_1, \ldots, b_q}{\frac{-1}{z}}.
\label{I z>1}
\end{align}

We have indeed proved, using (\ref{lien entre R(z,s) I(z) et R et G meijer}), formula (\ref{relation hypergeom(1/x) = G meijer (x) }).

\subsection*{Step 3: value of $I(z)$ for $|z|<1$}

By (\ref{def I(z)}), and by the change of variable $s \to -s$, we have:
\begin{align}
2\pi \ii ~ I(z)= \int_{L'} R(z,-s) ds
\label{def I(z) en -s}
\end{align}
where $L'$ is the symmetric of $L$ about $0$. We consider this integral to express $I(z)$ throughout this step. Figure 3.3 below is the symmetric of Figure 3.2 about $0$.\\

\tikzset{every picture/.style={line width=0.75pt}} %set default line width to 0.75pt        

\begin{tikzpicture}[x=0.75pt,y=0.75pt,yscale=-1,xscale=1]
%uncomment if require: \path (0,355); %set diagram left start at 0, and has height of 355

\draw   (112.29,97.12) -- (90.61,117.85)(111.82,118.33) -- (91.09,96.64) ;
%Straight Lines [id:da7000648421529064] 
\draw    (361.29,302.7) -- (362.18,-1.3) ;
%Straight Lines [id:da3316824484904566] 
\draw    (3.23,153.82) -- (652.38,155.7) ;
\draw   (436.33,209.01) -- (414.65,229.74)(435.86,230.22) -- (415.13,208.53) ;
\draw   (403.33,209.02) -- (381.65,229.75)(402.86,230.23) -- (382.13,208.54) ;
\draw   (150.29,97.11) -- (128.61,117.84)(149.82,118.32) -- (129.09,96.63) ;
\draw   (223.29,95.08) -- (201.61,115.81)(222.82,116.29) -- (202.09,94.61) ;
\draw   (187.29,97.1) -- (165.61,117.83)(186.82,118.3) -- (166.09,96.62) ;
\draw   (614.31,144.95) -- (592.63,165.68)(613.83,166.15) -- (593.1,144.47) ;
\draw   (579.31,145.96) -- (557.63,166.69)(578.83,167.17) -- (558.1,145.48) ;
\draw   (548.31,145.97) -- (526.63,166.7)(547.83,167.18) -- (527.1,145.49) ;
\draw   (514.31,145.98) -- (492.63,166.71)(513.83,167.19) -- (493.1,145.5) ;
\draw   (479.31,144.99) -- (457.63,165.72)(478.83,166.2) -- (458.1,144.52) ;
\draw   (443.31,146.01) -- (421.63,166.74)(442.83,167.21) -- (422.1,145.53) ;
\draw   (409.31,145.02) -- (387.63,165.75)(408.83,166.23) -- (388.1,144.54) ;
\draw   (371.31,145.03) -- (349.63,165.76)(370.83,166.24) -- (350.1,144.55) ;
\draw   (115.33,213.12) -- (93.65,233.85)(114.86,234.33) -- (94.13,212.64) ;
\draw   (155.34,214.11) -- (133.65,234.84)(154.86,235.31) -- (134.13,213.63) ;
\draw   (190.34,214.09) -- (168.65,234.82)(189.86,235.3) -- (169.13,213.62) ;
\draw   (225.33,212.08) -- (203.65,232.81)(224.86,233.29) -- (204.13,211.6) ;
\draw   (261.33,211.07) -- (239.65,231.8)(260.86,232.28) -- (240.13,210.59) ;
\draw   (300.33,210.06) -- (278.65,230.79)(299.86,231.26) -- (279.13,209.58) ;
\draw   (336.33,209.04) -- (314.65,229.77)(335.86,230.25) -- (315.13,208.57) ;
\draw   (372.33,209.03) -- (350.65,229.76)(371.86,230.24) -- (351.13,208.55) ;
\draw   (372.28,64.03) -- (350.6,84.76)(371.81,85.24) -- (351.07,63.55) ;
\draw   (186.28,65.1) -- (164.6,85.83)(185.81,86.3) -- (165.08,64.62) ;
\draw   (222.28,64.08) -- (200.6,84.81)(221.81,85.29) -- (201.07,63.61) ;
\draw   (259.28,64.07) -- (237.6,84.8)(258.81,85.28) -- (238.07,63.59) ;
\draw   (296.28,64.06) -- (274.6,84.79)(295.81,85.27) -- (275.07,63.58) ;
\draw   (334.28,64.04) -- (312.6,84.77)(333.81,85.25) -- (313.07,63.57) ;
\draw   (407.28,63.02) -- (385.6,83.75)(406.8,84.23) -- (386.07,62.54) ;
\draw   (151.28,64.11) -- (129.6,84.84)(150.81,85.32) -- (130.07,63.63) ;
\draw   (115.28,61.12) -- (93.6,81.85)(114.8,82.33) -- (94.07,60.64) ;
%Curve Lines [id:da5764918418286179] 
\draw [color={rgb, 255:red, 208; green, 2; blue, 27 }  ,draw opacity=1 ][line width=1.5]    (417.21,75.68) .. controls (390.22,114.69) and (357.2,58.7) .. (361.23,134.7) ;
%Curve Lines [id:da10535689592497299] 
\draw [color={rgb, 255:red, 208; green, 2; blue, 27 }  ,draw opacity=1 ][line width=1.5]    (360.62,29.64) .. controls (354.13,71.14) and (410.19,27.68) .. (417.21,75.68) ;
%Curve Lines [id:da699218853187479] 
\draw [color={rgb, 255:red, 208; green, 2; blue, 27 }  ,draw opacity=1 ][line width=1.5]    (361.24,178.7) .. controls (352.76,237.2) and (452.24,174.66) .. (448.76,230.17) ;
%Curve Lines [id:da2669980550021218] 
\draw [color={rgb, 255:red, 208; green, 2; blue, 27 }  ,draw opacity=1 ][line width=1.5]    (360.62,256.89) .. controls (362.23,214.7) and (446.27,262.67) .. (448.26,218.67) ;
%Curve Lines [id:da9596957004847237] 
\draw [color={rgb, 255:red, 208; green, 2; blue, 27 }  ,draw opacity=1 ][line width=1.5]    (337.23,153.7) .. controls (335.24,182.71) and (366.24,155.69) .. (361.24,178.7) ;
%Curve Lines [id:da3705031871199753] 
\draw [color={rgb, 255:red, 208; green, 2; blue, 27 }  ,draw opacity=1 ][line width=1.5]    (361.23,134.7) .. controls (349.9,135.27) and (346.45,133.59) .. (341.63,136.39) .. controls (336.8,139.2) and (336.36,143.3) .. (337.23,153.7) ;
%Straight Lines [id:da4180017312359321] 
\draw [color={rgb, 255:red, 208; green, 2; blue, 27 }  ,draw opacity=1 ][line width=1.5]    (391.23,237.7) -- (412.23,237.7) ;
\draw [shift={(415.23,237.7)}, rotate = 180] [color={rgb, 255:red, 208; green, 2; blue, 27 }  ,draw opacity=1 ][line width=1.5]    (14.21,-4.28) .. controls (9.04,-1.82) and (4.3,-0.39) .. (0,0) .. controls (4.3,0.39) and (9.04,1.82) .. (14.21,4.28)   ;
%Straight Lines [id:da4038142338555484] 
\draw [color={rgb, 255:red, 208; green, 2; blue, 27 }  ,draw opacity=1 ][line width=1.5]    (337.73,164.7) -- (336.87,145.7) ;
\draw [shift={(336.73,142.7)}, rotate = 87.4] [color={rgb, 255:red, 208; green, 2; blue, 27 }  ,draw opacity=1 ][line width=1.5]    (14.21,-4.28) .. controls (9.04,-1.82) and (4.3,-0.39) .. (0,0) .. controls (4.3,0.39) and (9.04,1.82) .. (14.21,4.28)   ;
%Straight Lines [id:da910580693531224] 
\draw [color={rgb, 255:red, 208; green, 2; blue, 27 }  ,draw opacity=1 ][line width=1.5]    (396.23,50.7) -- (375.23,49.82) ;
\draw [shift={(372.23,49.7)}, rotate = 2.39] [color={rgb, 255:red, 208; green, 2; blue, 27 }  ,draw opacity=1 ][line width=1.5]    (14.21,-4.28) .. controls (9.04,-1.82) and (4.3,-0.39) .. (0,0) .. controls (4.3,0.39) and (9.04,1.82) .. (14.21,4.28)   ;
%Shape: Arc [id:dp5456526490251885] 
\draw  [draw opacity=0][line width=1.5]  (360.62,256.89) .. controls (347.72,261.66) and (333.79,264.27) .. (319.26,264.27) .. controls (252.97,264.27) and (199.23,210.09) .. (199.23,143.27) .. controls (199.23,76.44) and (252.97,22.27) .. (319.26,22.27) .. controls (333.79,22.27) and (347.72,24.87) .. (360.62,29.64) -- (319.26,143.27) -- cycle ; \draw  [color={rgb, 255:red, 65; green, 117; blue, 5 }  ,draw opacity=1 ][line width=1.5]  (360.62,256.89) .. controls (347.72,261.66) and (333.79,264.27) .. (319.26,264.27) .. controls (252.97,264.27) and (199.23,210.09) .. (199.23,143.27) .. controls (199.23,76.44) and (252.97,22.27) .. (319.26,22.27) .. controls (333.79,22.27) and (347.72,24.87) .. (360.62,29.64) ;  
%Straight Lines [id:da960097905730317] 
\draw [line width=1.5]    (360.62,29.64) -- (362.04,1.69) ;
\draw [shift={(362.19,-1.3)}, rotate = 92.91] [color={rgb, 255:red, 0; green, 0; blue, 0 }  ][line width=1.5]    (14.21,-4.28) .. controls (9.04,-1.82) and (4.3,-0.39) .. (0,0) .. controls (4.3,0.39) and (9.04,1.82) .. (14.21,4.28)   ;
%Straight Lines [id:da2767703877475315] 
\draw [line width=1.5]    (642.23,155.7) -- (659.53,155.7) ;
\draw [shift={(662.53,155.7)}, rotate = 180] [color={rgb, 255:red, 0; green, 0; blue, 0 }  ][line width=1.5]    (14.21,-4.28) .. controls (9.04,-1.82) and (4.3,-0.39) .. (0,0) .. controls (4.3,0.39) and (9.04,1.82) .. (14.21,4.28)   ;
%Straight Lines [id:da716024391257003] 
\draw [color={rgb, 255:red, 65; green, 117; blue, 5 }  ,draw opacity=1 ][line width=1.5]    (289.23,26.7) -- (276.1,30.81) ;
\draw [shift={(273.23,31.7)}, rotate = 342.65] [color={rgb, 255:red, 65; green, 117; blue, 5 }  ,draw opacity=1 ][line width=1.5]    (14.21,-4.28) .. controls (9.04,-1.82) and (4.3,-0.39) .. (0,0) .. controls (4.3,0.39) and (9.04,1.82) .. (14.21,4.28)   ;
%Straight Lines [id:da7952705169823592] 
\draw [color={rgb, 255:red, 65; green, 117; blue, 5 }  ,draw opacity=1 ][line width=1.5]    (203.23,172.7) -- (206.41,183.82) ;
\draw [shift={(207.23,186.7)}, rotate = 254.05] [color={rgb, 255:red, 65; green, 117; blue, 5 }  ,draw opacity=1 ][line width=1.5]    (14.21,-4.28) .. controls (9.04,-1.82) and (4.3,-0.39) .. (0,0) .. controls (4.3,0.39) and (9.04,1.82) .. (14.21,4.28)   ;
%Straight Lines [id:da5757649582131739] 
\draw [color={rgb, 255:red, 65; green, 117; blue, 5 }  ,draw opacity=1 ][line width=1.5]    (311.23,263.7) -- (330.24,262.84) ;
\draw [shift={(333.23,262.7)}, rotate = 177.4] [color={rgb, 255:red, 65; green, 117; blue, 5 }  ,draw opacity=1 ][line width=1.5]    (14.21,-4.28) .. controls (9.04,-1.82) and (4.3,-0.39) .. (0,0) .. controls (4.3,0.39) and (9.04,1.82) .. (14.21,4.28)   ;
%Shape: Moon [id:dp38296825886067354] 
\draw  [color={rgb, 255:red, 255; green, 255; blue, 255 }  ,draw opacity=1 ][fill={rgb, 255:red, 255; green, 255; blue, 255 }  ,fill opacity=1 ][line width=2.25]  (447.92,213.42) .. controls (455.57,216.82) and (459.05,225.71) .. (455.69,233.25) .. controls (452.33,240.8) and (443.4,244.15) .. (435.74,240.74) .. controls (441.11,239.86) and (446.16,236) .. (448.76,230.17) .. controls (451.36,224.33) and (450.85,217.99) .. (447.92,213.42) -- cycle ;
\node[below=0.5cm] at (current bounding box.south) {Figure 3.3: The contour $\gamma_r$};
\end{tikzpicture}

As in the previous step, for $r$ large enough, the circle centered at $O$ with radius $r$ has only two intersection points with the path $L'$. We consider the closed contour $\gamma_r$ joining these two points along the same path as $L'$ (red path in Figure 3.3) and closing along the half-circle of radius $r$ (green path in Figure 3.3).\\
On the one hand, for all $r$ large enough, we have:
\begin{align}
\int_{\gamma_r} = \int_{red~path} + \int_{green~path}
\label{égalité intégrale pour tout r 2}
\end{align}
On the other hand, for all $r$ large enough, we have by the residue theorem:
\begin{align*}
\int_{\gamma_r} R(z,-s) ds ~ = ~2\pi \ii \sum_{\substack{y \text{ poles} \\ \text{inside } \gamma_r}} \RES\Big(R(z,-s),y\Big).
\end{align*}
Since for all $i \neq j \in  [\![1,p]\!]$,~$a_i-a_j \notin \ZZ\setminus\{0\}$, we have:
\begin{align}
\lim\limits_{r\to+\infty} \int_{\gamma_r} R(z,-s) ds = 2\pi \ii \sum_{y \in \left\{a_{1}, \ldots, a_{q+1}\right\}} \sum_{k=0}^{+\infty} \RES\Big(R(z,-s),-y-k\Big)
\label{limite int gamma r 2}
\end{align}
which indeed converges for $|z|<1$ (cf. (\ref{q+1Fq(1/z) = somme residus}), (\ref{M(i/kappa)}), (\ref{M(1)}) and (\ref{M(a_i)})).\\
Moreover, by (\ref{def I(z) en -s}), we have:
\begin{align}
\lim\limits_{r\to+\infty}\int_{red~path} R(z,-s) ds = 2\pi \ii ~ I(z).
\label{limite int rouge 2}
\end{align}
Let us show that:
\begin{align}
\lim\limits_{r\to+\infty}\int_{green~path} R(z,-s) ds = 0.
\label{limite int vert 2}
\end{align}
On the green path, we write, as before, $s=r\cos(\theta)+\ii ~ r\sin(\theta)=re^{\ii\theta}$ with $-\pi<\theta<\pi$.
Combining  (\ref{module z s applique}),(\ref{module gamma alpha +- s applique}), (\ref{arg -e i theta}) with (\ref{def R(z,s)}), for some constant $A''$, we have: 
\begin{align*}
&\left| R \left(z, -r e^{\ii\theta} \right) \right| = \Bigg|\frac{\prod_{j=1}^{q+1} \Gamma\left(a_j +re^{\ii\theta}\right)}{\prod_{j=1}^{q} \Gamma\left(b_j +re^{\ii\theta}\right)} \Gamma\left(-r e^{\ii\theta}\right) z^{-re^{\ii\theta}} \Bigg| \\
&=\underset{r \to +\infty}{\mathcal{O}} \Big( r^{A''} r^{r\cos(\theta)}~e^{-r\sin(\theta)\theta}~e^{-r\cos(\theta)}~r^{-r\cos(\theta)}~e^{r\sin(\theta)(\theta+\varepsilon \pi)}e^{r\cos(\theta)}~e^{-r \cos(\theta)\ln|z|+r\sin(\theta)\arg(z)} \Big)\\
&=\underset{r \to +\infty}{\mathcal{O}} \Big( r^{A''} e^{r\sin(\theta)(\varepsilon \pi+\arg(z))}~e^{-r \cos(\theta)\ln|z|} \Big).
\end{align*}
Now, for all $\theta \in \left]-\pi,-\frac{\pi}{2}\right[ \cup \left]\frac{\pi}{2},\pi\right[$, corresponding to the values of $\theta$ on the green path, we have:
\begin{align*}
\sin(\theta)(\varepsilon \pi+\arg(z)) &< 0 \quad \text{ since } |\arg(z)|<\pi \\
\text{ and }~~ \quad -\cos(\theta)\ln|z|&<0 \quad \text{ since } |z|<1.
\end{align*}
So we get:
\begin{align*}
\forall \theta \in \left]-\pi,-\frac{\pi}{2}\right[ \cup \left]\frac{\pi}{2},\pi\right[,\quad \left| R \left(z, - r e^{\ii\theta} \right) \right| = \underset{r \to +\infty}{\mathcal{O}} \Big( \frac{1}{r^{2}} \Big)
\end{align*}
and we indeed have:
\begin{align*}
\Bigg| \int_{green~path} R(z,-s) ds \Bigg| = \underset{r \to +\infty}{\mathcal{O}} \Big( \frac{1}{r^{2}} \pi r \Big).
\end{align*}
Thus, passing to the limit in (\ref{égalité intégrale pour tout r 2}) and combining (\ref{limite int gamma r 2}), (\ref{limite int rouge 2}) and (\ref{limite int vert 2}), we obtain:
\begin{align}
\forall z \in \CC, |z|<1,~~ I(z)=  \sum_{y \in \left\{a_{1}, \ldots, a_{q+1}\right\}} \sum_{k=0}^{+\infty} \RES\Big(R(z,-s),-y-k\Big).
\label{I z<1}
\end{align}

We have indeed proved, using (\ref{lien entre R(z,s) I(z) et R et G meijer}), the particular case of (\ref{relation G meijer et résidus}) that interests us.
\bigskip
 
By the three previous steps, cf. (\ref{I z>1}) and (\ref{I z<1}), and by uniqueness of the analytic continuation, we have proved Theorem \ref{thm ancien lem pFq= residus}.
\begin{flushright}
$\blacksquare$
\end{flushright}
\end{dem}

\chapter{Explicit asymptotic expansion of hypergeometric $E$-functions}

The previous chapters provided the necessary foundations for the study of hypergeometric $E$-functions. Chapter 2 gathered the analytical and combinatorial tools, while Chapter 3 established Theorem \ref{thm ancien lem pFq= residus} on the analytic continuation of hypergeometric $G$-functions. The purpose of the present chapter is to use these tools to prove the main theorem of this thesis: the explicit asymptotic expansion of hypergeometric $E$-functions.
\bigskip

We begin (Section 4.1) by stating this theorem. We give two equivalent forms of the asymptotic expansion, one with $(m_i-1)$-th derivatives, the other with complete Bell polynomials. We then give a reformulation of this theorem (Section 4.2) and present the plan of the proof, divided into four steps (Section 4.3). In a first step (Section 4.4), we construct a suitable differential operator $D$. Its singularities determine the anti-Stokes directions and the exponential contributions. In a second step (Section 4.5), we decompose the Laplace transform of the $E$-function into a family of solutions of $D$ near $0$. In a third step, we compute explicitly the function $h^0$ (Section 4.6) appearing in Theorem \ref{thm DA Rivoal Fischler} of Fischler-Rivoal. In a fourth step (Section 4.7), we determine explicitly the functions $h^{\rho_m}$ for all $m \in [\![0,\kappa-1]\!]$. The proof ends by unifying all these results (Section 4.8). Lastly, in the final section (4.9), we present some additional results.
\bigskip

This asymptotic expansion is the starting point of the following chapters, in which we will deduce from it the Borel-Laplace summation of hypergeometric $\antie$-functions as well as the Stokes matrices associated with hypergeometric differential equations.
\bigskip

\section{Statement of the main theorem}

We first state Theorem \ref{thm DA alpha sans rep}, in the particular case where there is no repetition of upper parameters, then Theorem \ref{thm DA alpha avec rep} in the general case allowing repetitions of upper parameters. We then gather several remarks clarifying some aspects of Theorems \ref{thm DA alpha sans rep} and \ref{thm DA alpha avec rep}: arithmetic nature of the coefficients, extension to degenerate parameters, anti-Stokes directions, etc. We shall give later (§4.2) a reformulation of these two theorems.

\begin{nota}
\label{notation 1 kappa nu sigma tau m rho m}
Given integers $p \leq q \in \NN$, parameters $a_1, \ldots, a_p,$ $b_{1},\ldots, b_{q} \in \QQ \setminus -\NN $ and an integer $\dd \in \ZZ$ (which will be related to the large sector considered), we set:
\begin{align*}
\kappa &:=q-p+1 \in \NN^{*}\\
\sigma &:= e^{2\pi i/\kappa} \\
\nu &:= a_1 + \ldots + a_p - b_1 - \ldots - b_q + \frac{1}{2}(q - p),\\
\forall~ m \in [\![0,\kappa-1]\!],~ \tau_m  &\in [\![0,\kappa-1]\!] \text{ is the integer such that } \dd +m \equiv \tau_m \mod \kappa,\\
\delta_{\tau_m}^{-}&:= \left\{
    \begin{array}{ll}
        1 & \mbox{if }  0 < 2\tau_m+1 \leq \kappa  \\
        e^{-2\ii\pi\nu} & \mbox{if } \kappa+1 \leq 2\tau_m+1 < 2 \kappa
    \end{array}
\right.\\
\delta_{\tau_m}^{+} &:= \left\{
    \begin{array}{ll}
        1 & \mbox{if }  0 < 2\tau_m+1 \leq \kappa-1  \\
        e^{-2\ii\pi\nu} & \mbox{if } \kappa \leq 2\tau_m+1 < 2 \kappa
    \end{array}
\right.\\
\forall~ m \in [\![0,\kappa-1]\!],~ \rho_m &:=\exp\left(\frac{(2m+1)\ii\pi}{\kappa}\right). 
\end{align*}
Notably, we shall always take:
$$\arg(\rho_m)=\frac{(2m+1)\pi}{\kappa}$$
hence, for all $r \in \QQ,~~ \rho_m^{r}= \exp\left( \frac{\ii\pi(2m+1)r}{\kappa}\right)$.\\
These notations will be used systematically, even without explicit reference.
\end{nota}

\begin{nota}
\label{notation c_k}
Given integers $p \leq q \in \NN$ and parameters $a_1, \ldots, a_p,$ $b_{1},\ldots, b_{q} \in \QQ \setminus -\NN $, we introduce the coefficients $c_k$, whose explicit formula is due to Volkmer \cite{VolkmerpFp,VolkmerpFq}:\\
$\bullet$ if $\kappa=1$:
\begin{equation*}
c_k = \sum_{K_{q} = k} \frac{ (1 - a_q)_{k_q} \prod_{j=1}^{q-1}\bigl(b_{j+1} - a_j\bigr)_{k_j}\prod_{j=1}^{q}\bigl(B_j + K_{j-1}\bigr)_{k_j}
}{\prod_{j=1}^{q} k_j!}
\vspace{-0.3cm}
\end{equation*}
where the sum $\sum\limits_{K_q=k}$ is taken over all $q$-tuples $(k_1,\ldots,k_q)\in\mathbb{N}^q$ such that $k_1+\cdots+k_q=k$;\\
$\bullet$ if $\kappa>1$, $c_k = \sum\limits_{n=0}^{k} \kappa^{n} s_{n} r_{k-n,n} (n- \nu)_{k-n}$, \\
where:
\begin{align*}
s_{n} &= \sum_{K_{q-1}=n} \prod_{j=1}^{q-1} \frac{(\alpha_{j+1} + \beta_{j+1} - \alpha_{j})_{k_j} (B_j + K_{j-1})_{k_j}}{k_j!} \\
r_{m,n} &= \sum_{K_{\kappa-1} = m} \prod_{j=1}^{\kappa-1} \frac{(1 + \nu - n)_{k_j}}{k_j! (1 - \sigma^j)^{k_j}}, ~~ \alpha_j = \begin{cases}
a_j & \text{if } j \in [\![1,p]\!] \\
\frac{q - j + 1}{\kappa} & \text{if } j \in [\![p+1,q]\!] \\
\end{cases} \hspace{-0.1cm},  \\
\sigma &= e^{2\pi i/\kappa},  \quad \beta_j = b_j - \alpha_j, \quad B_j=\sum_{m=1}^{j} \beta_m ~\text{ and }~ K_j=\sum_{m=1}^{j}k_m.
\end{align*}
These notations will be used systematically, even without explicit reference.
\end{nota}

\begin{thm}[case without repetition of upper parameters]\,\\ 
Let $ p \leq q \in \NN$ and $\alpha \in \ZZ$.\\
Let $a_1, \ldots, a_p, b_{1},\ldots, b_{q} \in \QQ \setminus -\NN $ be such that for all $i \in  [\![1,p]\!]$ and for all $j \in  [\![1,q]\!]$,~$a_i-b_j \notin \NN$ and for all $i \neq j \in  [\![1,p]\!]$, $a_i-a_j \notin \ZZ$. \\
Then for $\arg(z) \in \left]\frac{\alpha\pi}{\kappa}-\frac{\pi}{2}, \frac{(\alpha+1)\pi}{\kappa}+\frac{\pi}{2}\right[$, we have the following asymptotic expansion, as $|z|\to +\infty$:
\label{thm DA alpha sans rep} 
\begin{align*}
\pFq{p}{q}{a_1,\ldots, a_p}{b_1, \ldots, b_q}{-z^{\kappa}} \underset{z \to \infty}\approx \sum_{i = 1}^{p} C_{i,0}(\dd) H_{i,0}(z) + \sum_{m=0}^{\kappa-1} C_{m}^{\pm}(\dd) H_{m}(z),
\end{align*}
valid in a large sector bisected by any direction of $\left]\frac{\alpha\pi}{\kappa}, \frac{(\alpha+1)\pi}{\kappa}\right[$. We use the following notations:
\begin{align}
C_{i,0}(\dd)&:=  \frac{\prod_{j=1}^{q}\Gamma(b_{j})}{\prod_{j=1}^{p}\Gamma(a_{j})} \frac{\prod_{j=1,j \neq i}^{p}\Gamma(a_j -a_i)}{\prod_{j=1}^{q} \Gamma(b_j -a_i)}\Gamma(a_i) e^{2\ii\pi\dd a_i} \label{def C i r sans rep}\\
H_{i,0}(z)&:= z^{-\kappa a_i} \pFq{q+1}{p-1}{a_i,1+a_i-b_1,\ldots,1+a_i-b_q}{1+a_i-a_1,\widehat{\ldots},1+a_i-a_p}{-\left(\frac{-1}{z}\right)^{\kappa}} \label{def H i r sans rep}\\
C_{m}^{\pm}(\dd)&:=  \frac{\prod_{j=1}^{q}\Gamma(b_{j})}{\prod_{j=1}^{p}\Gamma(a_{j})} \frac{(2\pi)^{\frac{1}{2}(p - q)}}{\sqrt{\kappa}}  \delta_{\tau_m}^{\pm} \sigma^{-\dd\nu} \rho_{\tau_m}^{\nu} \label{def C m + - sans rep}\\
H_{m}(z)&:= e^{\kappa \rho_m z}  z^{\nu} \sum_{k=0}^{+\infty} c_k \left(\frac{1}{\kappa \rho_m  z}\right)^{k} \label{def H m sans rep}
\end{align}
with the sign $+$ if $\alpha$ is even, the sign $-$ if $\alpha$ is odd, and:
\begin{align*}
\dd &:= \left\lceil \frac{\alpha}{2} \right\rceil 
= \left\{
    \begin{array}{ll}
        \frac{\alpha}{2} & \mbox{if }  \alpha \text{ is even} \\
        \frac{\alpha+1}{2} & \mbox{if } \alpha \text{ is odd}
    \end{array}
\right..
\end{align*}
\end{thm}
The symbol $\widehat{\ldots}$ in Eq. (\ref{def H i r sans rep}) means that the term ${1+a_i-a_i}$ is omitted.
\bigskip

In the case with possible repetitions of upper parameters, the following Theorem \ref{thm DA alpha avec rep} gives two equivalent expressions of the asymptotic expansion, one with $(m_i-1)$-th derivatives, the other one with complete Bell polynomials defined in (\ref{def bell}).

\begin{nota}
\label{notation psi et P}
Recall that the digamma function $\psi$ and the polygamma functions $\psi_{\ell}$ are defined in §§ \ref{section digamma} and \ref{section polygamma}. Let $n \leq p \leq q \in \NN$ and parameters $a_1, \ldots, a_n,$ $b_{1},\ldots, b_{q} \in \QQ \setminus -\NN $ (where the $a_i$ are repeated $m_i$ times in the hypergeometric function we consider, with $\sum_{i=1}^{n}m_i=p$) satisfy: for all $i \in  [\![1,n]\!]$ and for all $j \in  [\![1,q]\!]$,~$a_i-b_j \notin \NN$ and for all $i \neq j \in  [\![1,n]\!]$, $a_i-a_j \notin \ZZ$. Then, for the rest of the chapter, we define $\Psi_{i,0}, P_{i,0}(k)$ and $\Psi_{i,\ell}, P_{i,\ell}(k)$, for all $i \in [\![1,n]\!]$, for all $\ell \in [\![1,q]\!]$, and for all $k \in \NN$, by:
\begin{align*}
&\Psi_{i,0}:=-\sum_{j=1}^{q}\psi(b_j-a_i)+\sum_{j=1,j \neq i}^{n}m_j \psi(a_j-a_i)-\psi(a_i)+m_i \psi(1)\\ 
&\Psi_{i,\ell}:=-\sum_{j=1}^{q}\psi_{\ell}(b_j-a_i)+\sum_{j=1,j \neq i}^{n}m_j \psi_{\ell}(a_j-a_i)-(-1)^{\ell} \psi_{\ell}(a_i)+m_i \psi_{\ell}(1) \\
&P_{i,0}(k):=\sum_{t=1}^{k}\left(\sum_{j=1}^{q}\frac{1}{b_j-a_i-t}-\sum_{j=1,j \neq i}^{n} \frac{m_j}{a_j-a_i-t}-\frac{1}{a_i+t-1}+\frac{m_i}{t}\right)\\
&P_{i,\ell}(k):=\ell!\sum_{t=1}^{k}\Big(\sum_{j=1}^{q}\frac{(-1)^{\ell}}{(b_j-a_i-t)^{\ell+1}}-\sum_{j=1,j \neq i}^{n} \frac{m_j(-1)^{\ell}}{(a_j-a_i-t)^{\ell+1}}\\
&\hspace{3cm} -\frac{1}{(a_i+t-1)^{\ell+1}}+\frac{m_i}{t^{\ell+1}}\Big).
\end{align*}
These notations will be used systematically, even without explicit reference.
\end{nota}

\begin{thm}[case with possible repetition of upper parameters]\! \\
Let $ n \leq p \leq q \in \NN$ and $\alpha \in \ZZ$.\\
Let $a_1, \ldots, a_n, b_{1},\ldots, b_{q} \in \QQ \setminus -\NN $ (where the $a_i$, pairwise distinct, are repeated $m_i$ times in the hypergeometric function below, with $\sum_{i=1}^{n}m_i=p$) satisfy: for all $i \in  [\![1,n]\!]$ and for all $j \in  [\![1,q]\!]$,~$a_i-b_j \notin \NN$ and for all $i \neq j \in  [\![1,n]\!]$, $a_i-a_j \notin \ZZ$. \\
Then for $\arg(z) \in \left]\frac{\alpha\pi}{\kappa}-\frac{\pi}{2}, \frac{(\alpha+1)\pi}{\kappa}+\frac{\pi}{2}\right[$, we have the following two equivalent asymptotic expansions, as $|z|\to +\infty$:
\label{thm DA alpha avec rep} 
\begin{align*}
&\qquad \pFq{p}{q}{a_1, \ldots, a_1,a_2, \ldots, a_2,  \ldots, a_n\ldots, a_n}{b_1, \ldots, b_q}{-z^{\kappa}} \\
& \underset{z \to \infty}\approx  \frac{\prod_{j=1}^{q}\Gamma(b_{j})}{\prod_{j=1}^{n}\Gamma(a_{j})^{m_j}}\sum_{i = 1}^{n} \frac{(-1)^{m_i-1}}{(m_i-1)!} \frac{d^{m_i-1}}{ds^{m_i-1}} \Bigg( \left(\frac{\sigma^{\dd}}{z}\right)^{\kappa s} \frac{\prod_{j=1,j\neq i }^{n} \Gamma(a_j-s)^{m_j}}{\prod_{j=1}^{q} \Gamma(b_j-s)} \\
&\qquad \Gamma(s)\Gamma(s-a_i+1)^{m_i} \pFq{q+2}{p}{1,s,1+s-b_1,\ldots,1+s-b_q}{1+s-a_1,\ldots,1+s-a_n}{-\left(\frac{-1}{z}\right)^{\kappa}} \Bigg)\Bigg|_{s=a_i}\\
&\qquad +\frac{\prod_{j=1}^{q}\Gamma(b_{j})}{\prod_{j=1}^{n}\Gamma(a_{j})^{m_j}}\frac{(2\pi)^{\frac{1}{2}(p - q)}}{\sqrt{\kappa}}  \sum_{m=0}^{\kappa-1} e^{\kappa\rho_m z} \delta_{\tau_m}^{\pm} \sigma^{-\dd\nu} \rho_{\tau_m}^{\nu} z^{\nu}\sum_{k=0}^{+\infty} c_k \left(\frac{1}{\kappa \rho_m z}\right)^{k}\\
& \underset{z \to \infty}\approx \sum_{i = 1}^{n}\sum _{r=0}^{m_i-1} C_{i,r}(\dd) H_{i,r}(z) + \sum_{m=0}^{\kappa-1} C_{m}^{\pm}(\dd) H_{m}(z),
\end{align*}
valid in a large sector bisected by any direction of $\left]\frac{\alpha\pi}{\kappa}, \frac{(\alpha+1)\pi}{\kappa}\right[$. We use the following notations:
\begin{align}
C_{i,r}(\dd)&:=  \frac{\prod_{j=1}^{q}\Gamma(b_{j})}{\prod_{j=1}^{n}\Gamma(a_{j})^{m_j}} \frac{\prod_{j=1,j \neq i}^{n}\Gamma(a_j -a_i)^{m_j}}{\prod_{j=1}^{q} \Gamma(b_j -a_i)}\frac{\Gamma(a_i) e^{2\ii\pi\dd a_i}}{r!(m_i-1-r)!}\nonumber \\
& \quad \quad B_{m_i-1-r}(\Psi_{i,0}-2\ii\pi\dd,\Psi_{i,1},\ldots ,\Psi_{i,m_i-r-2}) \label{def C i r}\\
H_{i,r}(z)&:= z^{-\kappa a_i} \sum\limits_{k=0}^{+\infty} \frac{(a_i)_k \prod_{j=1}^{q} (1+a_i-b_j)_k}{k!^{m_i} \prod_{j=1,j \neq i}^{n} (1-a_j+a_i)^{m_j}_k}\left(-\left(\frac{-1}{z}\right)^{\kappa}\right)^{k} \nonumber \\
& \quad \quad B_{r}\left(P_{i,0}(k)-\kappa \log\left(\frac{1}{z}\right),P_{i,1}(k),\ldots ,P_{i,r-1}(k)\right) \label{def H i r}\\
C_{m}^{\pm}(\dd)&:=  \frac{\prod_{j=1}^{q}\Gamma(b_{j})}{\prod_{j=1}^{n}\Gamma(a_{j})^{m_j}} \frac{(2\pi)^{\frac{1}{2}(p - q)}}{\sqrt{\kappa}}  \delta_{\tau_m}^{\pm} \sigma^{-\dd\nu} \rho_{\tau_m}^{\nu} \label{def C m avec alpha}\\
H_{m}(z)&:= e^{\kappa \rho_m z}  z^{\nu} \sum_{k=0}^{+\infty} c_k \left(\frac{1}{\kappa \rho_m  z}\right)^{k} \label{def H m}
\end{align}
with the sign $+$ if $\alpha$ is even, the sign $-$ if $\alpha$ is odd, and:
\begin{align*}
\dd &:= \left\lceil \frac{\alpha}{2} \right\rceil 
= \left\{
    \begin{array}{ll}
        \frac{\alpha}{2} & \mbox{if }  \alpha \text{ is even} \\
        \frac{\alpha+1}{2} & \mbox{if } \alpha \text{ is odd}
    \end{array}
\right..
\end{align*}
\end{thm}
The constants $C_{m}^{\pm}(\dd)$ and functions $H_{m}(z)$ are the same in Theorems \ref{thm DA alpha sans rep} and \ref{thm DA alpha avec rep}.

\begin{rem}
\label{rem base à l'infini}
This asymptotic expansion is written with $\sum_{i=1}^{n}m_i=p$ constants $C_{i,r}(\dd)$ and functions $H_{i,r}$, as well as $\kappa=q-p+1$ constants $C_{m}^{\pm}(\dd)$ and functions $H_{m}$, that is $q+1$ in total. This was expected because the operator defined in (\ref{Lpq eq pFq}) has order $q+1$ and does not change order under the change of variable $z \to -z^{\kappa}$. The functions $H_{i,r}$ and $H_{m}$ form a basis of formal solutions at infinity (see § \ref{section résultats complémentaires}).
\end{rem}

\begin{rem}
The functions $H_{i,r}$ and $H_{m}$, defined in (\ref{def H i r}) and (\ref{def H m}), belong to the following spaces:
\begin{align*}
H_{i,r} \in z^{-\kappa a_i} ~ \QQ\left[\log\left(\frac{1}{z}\right)\right]\left[\left[\frac{1}{z^{\kappa}}\right]\right] \quad \text{and} \quad H_m &\in e^{\kappa \rho_{m} z} z^{\nu} ~ \QQ\left[e^{\frac{\ii \pi}{\kappa}}\right]\left[\left[\frac{1}{z}\right]\right]
\end{align*}
since $\rho_m =\exp\left(\frac{(2m+1)\ii\pi}{\kappa}\right)$ and $\sigma = e^{2\pi i/\kappa}$.
\end{rem}

\begin{rem}
\label{rem direction anti-Stokes au chap 4}
In the expression (\ref{def C m avec alpha}) of $C_{m}^{\pm}(\dd)$, we have the following equalities:
\begin{align*}
\delta_{\tau_m}^{-}\sigma^{-\dd\nu}\rho_{\tau_m}^{\nu} &= \left\{
    \begin{array}{ll}
        \exp(\frac{\ii\pi}{\kappa}(2(\tau_m-\dd)+1)\nu) & \mbox{if }~~  0 < 2\tau_m+1 \leq \kappa \\
        \exp(\frac{\ii\pi}{\kappa}(2(\tau_m-\dd-\kappa)+1)\nu) & \mbox{if }~~ \kappa +1 \leq 2\tau_m+1 < 2 \kappa
    \end{array}
\right.,\\
\text{and }~~ \delta_{\tau_m}^{+}\sigma^{-\dd\nu}\rho_{\tau_m}^{\nu} &= \left\{
    \begin{array}{ll}
        \exp(\frac{\ii\pi}{\kappa}(2(\tau_m-\dd)+1)\nu) & \mbox{if }~~  0 < 2\tau_m+1 \leq \kappa-1  \\
        \exp(\frac{\ii\pi}{\kappa}(2(\tau_m-\dd-\kappa)+1)\nu) & \mbox{if }~~ \kappa \leq 2\tau_m+1 < 2 \kappa
    \end{array}
\right..
\end{align*}
The only difference between these expressions occurs when $2\tau_m+1=\kappa$. If $\kappa$ is even, this does not happen. Accordingly, when $\kappa$ is even, the asymptotic expansion depends only on $\dd$, not really on $\alpha$: if $\alpha$ is even, it is the same for $\alpha$ and $\alpha-1$ ; it holds in a large sector bisected by any direction of $\left]\frac{(\alpha-1)\pi}{\kappa}, \frac{(\alpha+1)\pi}{\kappa}\right[$. The anti-Stokes directions are then the directions $\frac{\pi}{\kappa}\alpha$ with $\alpha$ odd.\\
When $\kappa$ is odd, $\delta_{\tau_m}^{+}$ is almost always equal to $\delta_{\tau_m}^{-}$, except for a single index $m \in [\![0,\kappa-1]\!]$. Thus the constants in front of the $H_m$ do not change when an even $\alpha$ is replaced by $\alpha-1$, except for a single $m \in [\![0,\kappa-1]\!]$. This is perfectly consistent with the Stokes phenomenon. The anti-Stokes directions are then the directions $\frac{\pi}{\kappa}\alpha$ with $\alpha \in \ZZ$.\\
The Stokes matrices are the subject of Chapter 8.
\end{rem}

\begin{rem}
The integers $\tau_m  \in [\![0,\kappa-1]\!]$, defined for every $m \in [\![0,\kappa-1]\!]$ by $\dd +m \equiv \tau_m \mod \kappa$, can be interpreted as a permutation. Indeed, for every $m \in [\![0,\kappa-1]\!]$, we have $\tau_m=\gamma^{\dd}(m)$ where $\gamma : [\![0,\kappa-1]\!] \to [\![0,\kappa-1]\!],\quad x \mapsto x+1 \mod \kappa$. This is why $H_m$ is written with $\rho_m$ whereas $C_{m}^{\pm}(\dd)$ is written with $\rho_{\tau_m}$.
\end{rem}

\begin{rem}
As a corollary, we obtain an asymptotic expansion for any choice of parameters, by using formulas ($\ref{derivé nième ai pFq}$), ($\ref{lien dérivé pFq Fp-1Fq-1}$) and ($\ref{lien integration pFq Fp-1Fq-1}$) several times. Indeed, by reordering the parameters using ($\ref{pFq ordre des paramètres}$), and knowing that an asymptotic expansion is stable under elementary operations, differentiation and integration, we can reduce the cases $a_i-b_j \in \NN$ and $a_i-a_j \in \ZZ$ to the framework of the previous theorem. It is even possible, by uniqueness of the expansion, to keep intact the part with the $c_k$ (these being defined for any choice of parameters, including these cases).
\end{rem}

\begin{rem}
We obtain a new proof of \cite[Theorem 4]{fischlerPadova}: the coefficients of the asymptotic expansion of a hypergeometric $E$-function, that is the $C_{i,r}(\dd)$ and the $C_m^{\pm}(\dd)$ defined in (\ref{def C i r}) and (\ref{def C m avec alpha}), belong to the ring generated by $\overline{\QQ},1/\pi$ and the values $\Gamma^{(n)}(r)$, $ n \geq 0, r \in \mathbb{Q} \setminus -\NN$.
\end{rem}

\section{Another notation for the angles}
\label{section une autre notation des angles}

It is possible to reformulate Theorems \ref{thm DA alpha sans rep} and \ref{thm DA alpha avec rep} to treat all directions simultaneously without distinguishing according to the parity of $\alpha$. This reformulation consists of an asymptotic expansion valid in a large sector bisected by a direction $\theta =\frac{2\pi}{\kappa}\dd+\theta_0$, with $\dd \in \ZZ$ and $\theta_0 \in \RR^{*}$ such that $|\theta_0|<\frac{\pi}{\kappa}$. As we will see in Remark \ref{rem delta ne depend que du signe de theta 0}, this asymptotic expansion in a large sector depends on $\theta_0$ only through its sign. We have the following correspondence:
\begin{center}
\begin{tabular}{c|c}
$\alpha$  & sign of $\theta_0$ \\
\hline
$2\dd$ &  $>0$ \\
$2\dd-1$ &  $<0$
\end{tabular}
\end{center}
In other words, the sector $\left]\frac{\alpha\pi}{\kappa}-\frac{\pi}{2}, \frac{(\alpha+1)\pi}{\kappa}+\frac{\pi}{2}\right[$ is the union of the large sectors bisected by $\theta=\frac{2\pi}{\kappa}\dd+\theta_0$, where $\theta_0$ runs through $\begin{cases}
\left]0,\frac{\pi}{\kappa}\right[ &\text{ if } \alpha=2\dd, \\
\left]-\frac{\pi}{\kappa},0\right[ &\text{ if } \alpha=2\dd-1.
\end{cases}$
\bigskip

This correspondence shows that the reformulation involving $\dd$ and $\theta_0$ is indeed equivalent to Theorems \ref{thm DA alpha sans rep} and \ref{thm DA alpha avec rep} and that the integer $\dd$ is the same in all theorems. Using Notations \ref{notation 1 kappa nu sigma tau m rho m}, \ref{notation c_k} and \ref{notation psi et P}, we can state the results in the following form.

\begin{thm}[reformulation without repetition of upper parameters]\,\\
Let $ p \leq q \in \NN$. We set $\kappa=q-p+1 \in \NN^{*}$.\\
Let $a_1, \ldots, a_p, b_{1},\ldots, b_{q} \in \QQ \setminus -\NN $ be such that for all $i \in  [\![1,p]\!]$ and for all $j \in  [\![1,q]\!]$,~$a_i-b_j \notin \NN$ and for all $i \neq j \in  [\![1,p]\!]$, $a_i-a_j \notin \ZZ$. \\
Let $\dd \in \ZZ$ and $\theta_0 \in \RR^{*}$ be such that $|\theta_0|<\frac{\pi}{\kappa}$.\\
Then, $\theta = \frac{2\pi}{\kappa} \dd + \theta_0$ is not an anti-Stokes direction and in a large sector bisected by $\theta$, we have the following asymptotic expansion, as $|z|\to +\infty$:
\label{thm DA d sans répétition} 
\begin{align*}
\pFq{p}{q}{a_1,\ldots, a_p}{b_1, \ldots, b_q}{-z^{\kappa}} \underset{z \to \infty}\approx \sum_{i = 1}^{p} C_{i,0}(\dd) H_{i,0}(z) + \sum_{m=0}^{\kappa-1} C_{m}(\dd) H_{m}(z)
\end{align*}
where:
\begin{align}
C_{i,0}(\dd)&:=  \frac{\prod_{j=1}^{q}\Gamma(b_{j})}{\prod_{j=1}^{p}\Gamma(a_{j})} \frac{\prod_{j=1,j \neq i}^{p}\Gamma(a_j -a_i)}{\prod_{j=1}^{q} \Gamma(b_j -a_i)}\Gamma(a_i) e^{2\ii\pi\dd a_i}\\
H_{i,0}(z)&:= z^{-\kappa a_i} \pFq{q+1}{p-1}{a_i,1+a_i-b_1,\ldots,1+a_i-b_q}{1+a_i-a_1,\widehat{\ldots},1+a_i-a_p}{-\left(\frac{-1}{z}\right)^{\kappa}}\\
C_{m}(\dd)&:=  \frac{\prod_{j=1}^{q}\Gamma(b_{j})}{\prod_{j=1}^{p}\Gamma(a_{j})} \frac{(2\pi)^{\frac{1}{2}(p - q)}}{\sqrt{\kappa}}  \delta_{\tau_m}(\theta_0) \sigma^{-\dd\nu} \rho_{\tau_m}^{\nu} \label{def C m sans rep}\\
H_{m}(z)&:= e^{\kappa \rho_m z}  z^{\nu} \sum_{k=0}^{+\infty} c_k \left(\frac{1}{\kappa \rho_m  z}\right)^{k}
\end{align}
with:
\begin{align}
\label{def delta tau m theta0}
\delta_{\tau_m}(\theta_0) := \left\{
    \begin{array}{ll}
        1 & \mbox{if }  0 < \frac{\pi}{\kappa}(2\tau_m+1) < \pi-\theta_0  \\
        e^{-2\ii\pi\nu} & \mbox{if } \pi-\theta_0 < \frac{\pi}{\kappa}(2\tau_m+1) < 2\pi
    \end{array}
\right..
\end{align}
Moreover, if $\kappa$ is even, then the result is also true when $\theta_0=0$. 
\end{thm}

With Notations \ref{notation 1 kappa nu sigma tau m rho m}, \ref{notation c_k} and Eq. \ref{notation psi et P}, and (\ref{def delta tau m theta0}), we also have the following theorem.

\begin{thm}[reformulation with possible repetition of upper parameters]\,\\
Let $ n \leq p \leq q \in \NN$. We set $\kappa=q-p+1 \in \NN^{*}$.\\
Let $a_1, \ldots, a_n, b_{1},\ldots, b_{q} \in \QQ \setminus -\NN $ (where the $a_i$, pairwise distinct, are repeated $m_i$ times in the hypergeometric function below, with $\sum_{i=1}^{n}m_i=p$) satisfy: for all $i \in  [\![1,n]\!]$ and for all $j \in  [\![1,q]\!]$,~$a_i-b_j \notin \NN$ and for all $i \neq j \in  [\![1,n]\!]$, $a_i-a_j \notin \ZZ$. \\
Let $\dd \in \ZZ$ and $\theta_0 \in \RR^{*}$ be such that $|\theta_0|<\frac{\pi}{\kappa}$.\\
Then, $\theta = \frac{2\pi}{\kappa} \dd + \theta_0$ is not an anti-Stokes direction and in a large sector bisected by $\theta$, we have the following asymptotic expansions, as $|z|\to +\infty$:
\label{thm DA} 
\label{thm DA d avec répétition}  
\begin{align*}
&\qquad \pFq{p}{q}{a_1, \ldots, a_1,a_2, \ldots, a_2,  \ldots, a_n\ldots, a_n}{b_1, \ldots, b_q}{-z^{\kappa}} \\
& \underset{z \to \infty}\approx  \frac{\prod_{j=1}^{q}\Gamma(b_{j})}{\prod_{j=1}^{n}\Gamma(a_{j})^{m_j}}\sum_{i = 1}^{n} \frac{(-1)^{m_i-1}}{(m_i-1)!} \frac{d^{m_i-1}}{ds^{m_i-1}} \Bigg( \left(\frac{\sigma^{\dd}}{z}\right)^{\kappa s} \frac{\prod_{j=1,j\neq i }^{n} \Gamma(a_j-s)^{m_j}}{\prod_{j=1}^{q} \Gamma(b_j-s)} \\
&\qquad \Gamma(s)\Gamma(s-a_i+1)^{m_i} \pFq{q+2}{p}{1,s,1+s-b_1,\ldots,1+s-b_q}{1+s-a_1,\ldots,1+s-a_n}{-\left(\frac{-1}{z}\right)^{\kappa}} \Bigg)\Bigg|_{s=a_i}\\
&\qquad +\frac{\prod_{j=1}^{q}\Gamma(b_{j})}{\prod_{j=1}^{n}\Gamma(a_{j})^{m_j}}\frac{(2\pi)^{\frac{1}{2}(p - q)}}{\sqrt{\kappa}}  \sum_{m=0}^{\kappa-1} e^{\kappa\rho_m z} \delta_{\tau_m}(\theta_0) \sigma^{-\dd\nu} \rho_{\tau_m}^{\nu} z^{\nu}\sum_{k=0}^{+\infty} c_k \left(\frac{1}{\kappa \rho_m z}\right)^{k}\\
& \underset{z \to \infty}\approx \sum_{i = 1}^{n}\sum _{r=0}^{m_i-1} C_{i,r}(\dd) H_{i,r}(z) + \sum_{m=0}^{\kappa-1} C_{m}(\dd) H_{m}(z)
\end{align*}
where:
\begin{align}
C_{i,r}(\dd)&:=  \frac{\prod_{j=1}^{q}\Gamma(b_{j})}{\prod_{j=1}^{n}\Gamma(a_{j})^{m_j}} \frac{\prod_{j=1,j \neq i}^{n}\Gamma(a_j -a_i)^{m_j}}{\prod_{j=1}^{q} \Gamma(b_j -a_i)}\frac{\Gamma(a_i) e^{2\ii\pi\dd a_i}}{r!(m_i-1-r)!}\nonumber \\
& \quad \quad B_{m_i-1-r}(\Psi_{i,0}-2\ii\pi\dd,\Psi_{i,1},\ldots ,\Psi_{i,m_i-r-2}) \label{def C i r avec d}\\
H_{i,r}(z)&:= z^{-\kappa a_i} \sum\limits_{k=0}^{+\infty} \frac{(a_i)_k \prod_{j=1}^{q} (1+a_i-b_j)_k}{k!^{m_i} \prod_{j=1,j \neq i}^{n} (1-a_j+a_i)^{m_j}_k}\left(-\left(\frac{-1}{z}\right)^{\kappa}\right)^{k} \nonumber \\
& \quad \quad B_{r}\left(P_{i,0}(k)-\kappa \log\left(\frac{1}{z}\right),P_{i,1}(k),\ldots ,P_{i,r-1}(k)\right) \label{def H i r avec d}\\
C_{m}(\dd)&:=  \frac{\prod_{j=1}^{q}\Gamma(b_{j})}{\prod_{j=1}^{n}\Gamma(a_{j})^{m_j}} \frac{(2\pi)^{\frac{1}{2}(p - q)}}{\sqrt{\kappa}}  \delta_{\tau_m}(\theta_0) \sigma^{-\dd\nu} \rho_{\tau_m}^{\nu} \label{def C m}\\
H_{m}(z)&:= e^{\kappa \rho_m z}  z^{\nu} \sum_{k=0}^{+\infty} c_k \left(\frac{1}{\kappa \rho_m  z}\right)^{k}. \label{def H m avec d}
\end{align}
with:
\begin{align*}
\delta_{\tau_m}(\theta_0) := \left\{
    \begin{array}{ll}
        1 & \mbox{if }  0 < \frac{\pi}{\kappa}(2\tau_m+1) < \pi-\theta_0  \\
        e^{-2\ii\pi\nu} & \mbox{if } \pi-\theta_0 < \frac{\pi}{\kappa}(2\tau_m+1) < 2\pi
    \end{array}
\right..
\end{align*}
Moreover, if $\kappa$ is even, then the result is also true when $\theta_0=0$.
\end{thm}
The constants $C_{m}(\dd)$ and functions $H_{m}(z)$ are the same in Theorems \ref{thm DA d sans répétition} and \ref{thm DA d avec répétition}.

\begin{rem}
\label{rem delta ne depend que du signe de theta 0}
We can make equation (\ref{def delta tau m theta0}) more explicit. Indeed, for $|\theta_0|<\frac{\pi}{\kappa}$ and $m \in [\![0,\kappa-1]\!]$, we have:
\begin{align*}
0 < \frac{\pi}{\kappa}(2m+1) < \pi-\theta_0 &\iff 0 < 2m+1 < \kappa-\frac{\kappa}{\pi}\theta_0 \\
&\iff \left\{
    \begin{array}{ll}
        0 < 2m+1 \leq \kappa  & \mbox{if } \theta_0<0 \\
        0 < 2m+1 \leq \kappa-1  & \mbox{if } 0<\theta_0
    \end{array}
\right.\\
\text{and } \quad \pi-\theta_0 < \frac{\pi}{\kappa}(2m+1) < 2\pi & \iff \kappa-\frac{\kappa}{\pi}\theta_0 < 2m+1 < 2\kappa \\
&\iff \left\{
    \begin{array}{ll}
        \kappa+1 \leq 2m+1 < 2 \kappa  & \mbox{if } \theta_0 < 0 \\
        \kappa \leq 2m+1 < 2 \kappa  & \mbox{if } 0 < \theta_0
    \end{array}
\right..
\end{align*}
We deduce that $\delta_{\tau_m}(\theta_0)$ depends only on the sign of $\theta_0$ (and is independent of it when $\kappa$ is even). By Notation \ref{notation 1 kappa nu sigma tau m rho m} and (\ref{def C m + - sans rep}), thus we have $\delta_{\tau_m}(\theta_0)=
\begin{cases}
\delta_{\tau_m}^{+} & \text{if } \theta_0>0\\
\delta_{\tau_m}^{-} & \text{if } \theta_0<0
\end{cases}$ and $C_m(\dd)=
\begin{cases}
C_m^{+}(\dd) & \text{if } \theta_0>0\\
C_m^{-}(\dd) & \text{if } \theta_0<0
\end{cases}$.
\bigskip

Moreover, in the asymptotic expansion, only $\delta_{\tau_m}(\theta_0)$ depends on $\theta_0$, so the asymptotic expansion depends only on the sign of $\theta_0$. More precisely, for fixed $\dd$, as long as $\theta_0$ remains in $\left]-\frac{\pi}{\kappa},\frac{\pi}{\kappa}\right[$ without changing sign, the asymptotic expansion associated with the large sector bisected by $\theta=\frac{2\pi}{\kappa}\dd+\theta_0$ remains unchanged.
\end{rem}

\begin{rem}
\label{rem simplification delta 0 thm4}
We can make equation (\ref{def C m}) more explicit. Indeed, according to Remark \ref{rem delta ne depend que du signe de theta 0}, we have the following equalities:
\begin{align*}
\delta_{\tau_m}(\theta_0)\sigma^{-\dd\nu}\rho_{\tau_m}^{\nu}&= \left\{
    \begin{array}{ll}
        \exp(\frac{\ii\pi}{\kappa}(2(\tau_m-\dd)+1)\nu) & \mbox{if }~  0 < \frac{\pi}{\kappa}(2\tau_m+1) < \pi-\theta_0  \\
        \exp(\frac{\ii\pi}{\kappa}(2(\tau_m-\dd-\kappa)+1)\nu) & \mbox{if }~ \pi-\theta_0 < \frac{\pi}{\kappa}(2\tau_m+1) < 2\pi
    \end{array}
\right.\\
&= \left\{
    \begin{array}{ll}
        \exp(\frac{\ii\pi}{\kappa}(2(\tau_m-\dd)+1)\nu) & \mbox{if }~ 2\tau_m+1 \le \kappa -1   \\
        \exp(\frac{\ii\pi}{\kappa}(2(\tau_m-\dd)+1)\nu) & \mbox{if }~ 2\tau_m+1 = \kappa \text{ and } \theta_0<0   \\
        \exp(\frac{\ii\pi}{\kappa}(2(\tau_m-\dd-\kappa)+1)\nu) & \mbox{if }~ 2\tau_m+1 = \kappa \text{ and } \theta_0>0   \\
        \exp(\frac{\ii\pi}{\kappa}(2(\tau_m-\dd-\kappa)+1)\nu) & \mbox{if }~ 2\tau_m+1 \ge \kappa +1
    \end{array}
\right..
\end{align*}
Thus, when $\kappa$ is even, this expression is independent of $\theta_0$.\\
Furthermore, we have:
\begin{align}
\delta_{\tau_m}(\theta_0)\sigma^{-\dd\nu}\rho_{\tau_m}^{\nu}&=e^{\frac{\ii\pi\nu}{\kappa}\left(1+2\tau_{m, \kappa}-2\dd\right)}
\label{Cm pour unil}
\end{align}
where:
\begin{align*}
\tau_{m, \kappa}:=\left\{
    \begin{array}{ll}
        \tau_m & \mbox{if } 0 < \frac{\pi}{\kappa}(2\tau_m+1) < \pi-\theta_0 \\
        \tau_m-\kappa & \mbox{if } \pi-\theta_0 < \frac{\pi}{\kappa}(2\tau_m+1) < 2\pi
    \end{array}
\right..
\end{align*} 
\end{rem}

\begin{rem}
\label{rem invariance par rotation}
The asymptotic expansions of Theorems \ref{thm DA d sans répétition} and \ref{thm DA d avec répétition} are invariant under rotation as expected. This property is in fact used in the proof (in Lemma \ref{lem hp pour tout theta}) to determine the $C_m(\dd)$ from the $C_m(0)$. One can check (see § 4.9) that this rotation invariance property is also satisfied by $\sum_{i = 1}^{n}\sum _{r=0}^{m_i-1} C_{i,r}(\dd) H_{i,r}(z)$.
\end{rem}

\section{Structure of the proof}
\label{section plan de la démonstration}

We obtain Theorem \ref{thm DA alpha sans rep} directly by replacing $n$ by $p$ and all the $m_i$ by $1$ in Theorem \ref{thm DA alpha avec rep}. Theorem \ref{thm DA d sans répétition} follows in the same way from Theorem \ref{thm DA d avec répétition}. To prove these four theorems, it is therefore enough to prove Theorem \ref{thm DA d avec répétition}, which is a reformulation of Theorem \ref{thm DA alpha avec rep} (as explained in the beginning of §4.2).
\bigskip

To carry out the proof, we impose more restrictive conditions on the parameters than those of Theorem \ref{thm DA}: we exclude the case of a parameter in $\frac{1}{\kappa}\ZZ $, of a difference $a_i-b_j$ in $\ZZ$ and of $\nu = m_1 a_1 + \ldots + m_n a_n - b_1 - \ldots - b_q + \frac{1}{2}(q - p) \in \ZZ$. These special cases will be treated at the end (§ 4.8) by passing to the limit.
\bigskip

Throughout the rest of this chapter, we therefore consider $ n \leq p \leq q \in \NN$, $\kappa=q-p+1 \in \NN^{*}$ and parameters $a_1, \ldots, a_n $, $ b_{1},\ldots, b_{q} \in \QQ \setminus \frac{1}{\kappa}\ZZ $ such that for all $i \in  [\![1,n]\!]$ and for all $j \in  [\![1,q]\!]$,~$a_i-b_j \notin \ZZ$, such that for all $i \neq j \in  [\![1,n]\!]$, $a_i-a_j \notin \ZZ$ and such that $\nu = m_1 a_1 + \ldots + m_n a_n - b_1 - \ldots - b_q + \frac{1}{2}(q - p) \notin \ZZ$.\\
We also consider the function:
\begin{equation}
E(z):=\pFq{p}{q}{a_1, \ldots, a_1,a_2, \ldots, a_2,  \ldots, a_n\ldots, a_n}{b_1, \ldots, b_q}{-\left(\frac{z}{\kappa}\right)^{\kappa}} - 1
\label{def E}
\end{equation}
where the $a_i$, pairwise distinct, are repeated $m_i$ times with $\sum_{i=1}^{n}m_i=p$.\\
To simplify this notation, we will also write:
\begin{equation}
E(z)=\pFq{p}{q}{a_1,\ldots, a_n}{b_1, \ldots, b_q}{-\left(\frac{z}{\kappa}\right)^{\kappa}} - 1
\end{equation}
Since $E$ is an $E$-function that vanishes at $0$, we use all notations introduced in Chapter 1. In what follows, we make explicit, one by one, all quantities that appear in Theorem \ref{thm DA Rivoal Fischler} of Fischler-Rivoal, until we obtain the asymptotic expansion of Theorem \ref{thm DA}.
\bigskip

We divide the proof into four steps (Sections 4.4 to 4.7). In a first step, we begin by determining explicitly an operator $D$ such that $\overline{\mathcal{F}} D E = 0$. We obtain it in Section 4.4:
\begin{equation}
D=\left(z(1-\kappa)-\frac{d}{dz} z^2\right) \prod_{j=1}^q \left(z\frac{d}{dz} + \kappa (1-b_j)+1 \right) -\frac{d^{\kappa}}{dz^{\kappa}} z \prod_{i=1}^n \left(z\frac{d}{dz} - \kappa a_i +1 \right)^{m_i}. \label{opérateur D}
\end{equation} 
The leading coefficient of $D$ is the term in front of $\frac{d^{q+1}}{dz^{q+1}}$, which is $-z^{q+2}-z^{p+1}$. So the set of singularities of $D$ is:
\begin{align}
\Sigma&=\{z \in \CC \mid -z^{q+2}-z^{p+1}=0\}=\{0\} \cup \{z \in \CC \mid z^{q-p+1}=-1\}\nonumber\\
&=\{0\} \cup \mathbb{U}_{\kappa}(-1)
\label{def singularités racine -1}
\end{align}
where: $$\mathbb{U}_{\kappa}(-1) := \left\{e^{\ii (2m+1)\pi/\kappa} \mid m = 0, \dots, \kappa-1 \right\}=\left\{\rho_m \mid m = 0, \dots, \kappa-1 \right\}$$ 
is the set of $\kappa$-th roots of $-1$, which has cardinality $\kappa \geq 1$.\\
So the set of forbidden directions (for applying Theorem \ref{thm DA Rivoal Fischler}) is:
\begin{align}
\operatorname{Dir}_{\kappa}:=&\{\arg(\rho-\rho') \mod \pi \mid \rho\neq \rho' \in \Sigma\} \label{directions interdites}\\
= & \{\arg\left(e^{\ii (2j+1)\pi/\kappa}-0\right) \mod \pi \mid j \in [\![0,\kappa-1]\!]\} \nonumber\\
&\cup \{\arg\left(e^{\ii (2j+1)\pi/\kappa}-e^{\ii (2j'+1)\pi/\kappa}\right) \mod \pi \mid j \neq j' \in [\![0,\kappa-1]\!]\}\nonumber\\
= & \biggl\{ \frac{(2j+1)\pi}{\kappa}\mod \pi \mid j \in [\![0,\kappa-1]\!] \biggl\} \nonumber\\
&\cup \biggl\{\frac{(j+j'+1)\pi}{\kappa}+\frac{\pi}{2} \mod \pi \mid j \neq j' \in [\![0,\kappa-1]\!]\biggl\} \nonumber\\
= & \biggl\{ \frac{(2j+1)\pi}{\kappa}\mod \pi \mid j \in [\![0,\kappa-1]\!] \biggl\} \cup \biggl\{\frac{\ell \pi}{\kappa}+\frac{\pi}{2} \mod \pi \mid \ell \in [\![2,2\kappa-2]\!]\biggl\} \nonumber
\end{align}
because $e^{\ii (2j+1)\pi/\kappa}-e^{\ii (2j'+1)\pi/\kappa}=e^{\ii (j+j'+1)\pi/\kappa}2\ii\sin(\frac{j-j'}{\kappa}\pi)$.\\
In particular, for $\kappa=1$, we have $\operatorname{Dir}_{\kappa}=\{0\mod\pi\}$.
\bigskip

In all that follows, we will choose only directions $\theta \in \RR \setminus \operatorname{Dir}_{\kappa}$ and a determination of the logarithm, $\log$, defined on
\begin{equation}
\label{def W theta}
W_{\theta} = \mathbb{C} \setminus \bigcup\limits_{\rho \in \Sigma} {\Delta_{\rho}} \text{ with } \Delta_{\rho} = \rho - e^{-i\theta} \mathbb{R}^{+}.
\end{equation}
Theorem $\ref{thm DA Rivoal Fischler}$ then asserts that, in a large sector bisected by $\theta$, we have an asymptotic expansion of the form:
\begin{equation}
E(z) \underset{z \to \infty}\approx h^{0}\left(\frac{1}{z}\right)+\sum_{m=0}^{\kappa-1}
e^{\rho_m z} h^{\rho_m}\left(\frac{1}{z}\right)
\label{thm applique h0 h1 def}
\end{equation}
where, for every $m \in [\![0,\kappa-1]\!],~ \rho_m=\exp(\ii\pi(2m+1)/\kappa)\in \mathbb{U}_{\kappa}(-1)\subset \Sigma$.
\bigskip

In a second step, we determine explicitly the Laplace transform $g$ of the function $E$ defined in (\ref{def g laplace dans intro}). It is given, when $|z|$ is large enough, by:
\begin{align}
\label{g laplace app}
g(z)=\frac{1}{z} G\left( \frac{1}{z} \right)
\end{align} 
where:
\begin{equation}
\label{G pour g laplace app}
G(z)= \sum_{k=0}^{\infty} \frac{(a_1)_k^{m_1} \ldots (a_n)_k^{m_n}}{k! (b_1)_k \ldots (b_q)_k} (\kappa k)! \left(-\left(\frac{z}{\kappa}\right)^{\kappa}\right)^k -1.
\end{equation}
Then, we express $g$ explicitly as a linear combination of a family of solutions of $D$ as in (\ref{g = base DA}); we obtain this decomposition near $0$ in (\ref{g en fct des omega i}) for directions close to $0$ (Subsection 4.5.1), then in (\ref{g(d)}) on all of $W_{\theta}$ (Subsection 4.5.2); and near $\rho_m$ in (\ref{g par elena formule}). The functions defined in general by (\ref{f_k = base}) are obtained in (\ref{def f n+i}), (\ref{def f n+K}) and (\ref{def f i}); the latter are indeed solutions of $D$ (Subsection 4.5.3).
\bigskip

It remains to make explicit the $h^{\rho}$, defined in (\ref{thm E_dev avec lambda def h}), which naturally split in (\ref{thm applique h0 h1 def}) into two groups: $h^{0}$ associated with the singularity $0$ and the $h^{\rho_m}$ associated with the exponential contributions. In a third step, we obtain two expressions of $h^{0}$ in (\ref{h0 explicite}) and (\ref{h0 explicite avec B Psi dehors}) (Section 4.6). In a fourth step, in (\ref{hp toute direction}), thanks to recent results \cite{Elena2021newidentity,VolkmerpFp,VolkmerpFq}, we obtain an explicit formula for the $h^{\rho_m}$ (Section 4.7). By combining all these results in (\ref{thm applique h0 h1 def}), we obtain Theorem \ref{thm DA} (Section 4.8).
\bigskip

In summary, we follow the procedure given by Theorem \ref{thm DA Rivoal Fischler} of Fischler-Rivoal and we make all the quantities explicit, one by one, simplifying as much as possible each time.

\section{Step 1: Construction of a suitable $G$-operator $D$}

In this section, we check that the operator $D$ defined in (\ref{opérateur D}) satisfies $\overline{\mathcal{F}} D E = 0$, where $E$ is defined in (\ref{def E}). Such an operator is used in Theorem \ref{thm DA Rivoal Fischler} because it admits the Laplace transform of the function $E$ as a solution.

\begin{lem}
\label{lem opérateur D}
The operator $D$ defined in (\ref{opérateur D}) by:
\begin{equation*}
D=\left(z(1-\kappa)-\frac{d}{dz} z^2\right) \prod_{j=1}^q \left(z\frac{d}{dz} + \kappa (1-b_j)+1 \right) -\frac{d^{\kappa}}{dz^{\kappa}} z \prod_{i=1}^n \left(z\frac{d}{dz} - \kappa a_i +1 \right)^{m_i}
\end{equation*}
satisfies $\overline{\mathcal{F}} D E = 0$.
\end{lem}
\begin{dem}
Indeed, by ($\ref{Lpq eq pFq}$), $\pFq{p}{q}{a_1,\ldots, a_n}{b_1, \ldots, b_q}{y}$ is annihilated by:
\begin{equation}
L_{p,q} = \delta \prod_{j=1}^q (\delta + b_j - 1) - y \prod_{i=1}^n (\delta + a_i)^{m_i}~~~~\text{where}~~ \delta := y \frac{d}{dy}.\nonumber
\end{equation}
Hence $\pFq{p}{q}{a_1,\ldots, a_n}{b_1, \ldots, b_q}{y}-1$ is annihilated by:
\begin{equation}
\frac{d^2}{dy^{2}} \prod_{j=1}^q (\delta + b_j - 1) - \frac{d}{dy} \prod_{i=1}^n (\delta + a_i)^{m_i}.\nonumber
\end{equation}
We make the following change of variables:
\begin{align*}
y&=-\left(\frac{z}{\kappa}\right)^{\kappa}\\
\frac{d}{dy}&=-\left(\frac{\kappa}{z}\right)^{\kappa-1}\frac{d}{dz}\\
\delta &= \frac{z}{\kappa}\frac{d}{dz}.
\end{align*}
Thus, $E(z)=\pFq{p}{q}{a_1,\ldots, a_n}{b_1, \ldots, b_q}{-\left(\frac{z}{\kappa}\right)^{\kappa}} - 1$ is annihilated by:
\begin{equation}
\frac{d}{dz} \frac{\kappa^{\kappa-1}}{z^{\kappa-1}} \frac{d}{dz} \prod_{j=1}^q \left(\frac{z}{\kappa}\frac{d}{dz} + b_j - 1\right) + \frac{d}{dz} \prod_{i=1}^n \left(\frac{z}{\kappa}\frac{d}{dz} + a_i\right)^{m_i}.\nonumber
\end{equation}
Multiplying by $\kappa^p z^{\kappa}$, we find a simpler operator that also annihilates $E$, namely:
\begin{equation*}
\left((1-\kappa)\frac{d}{dz} + z\frac{d^2}{dz^2}\right) \prod_{j=1}^q \left(z \frac{d}{dz} + \kappa (b_j - 1) \right) + z^{\kappa} \frac{d}{dz} \prod_{i=1}^n \left(z \frac{d}{dz} + \kappa a_i\right)^{m_i}.
\end{equation*}
We apply the inverse of the Fourier transform of differential operators, which sends:
\begin{align*}
z \to -\frac{d}{dz}, \quad \quad \frac{d}{dz} \to z \quad \text{ and }\quad z\frac{d}{dz} \to -1-z\frac{d}{dz}.
\end{align*}
We thus obtain the operator:
\begin{align*}
&\left(z(1-\kappa)-\frac{d}{dz} z^2\right) \prod_{j=1}^q \left(-1-z\frac{d}{dz} + \kappa (b_j - 1) \right) \\
&\qquad + (-1)^{\kappa}\frac{d^{\kappa}}{dz^{\kappa}} z \prod_{i=1}^n \left(-1-z\frac{d}{dz} + \kappa a_i\right)^{m_i}.
\end{align*}
Multiplying by $(-1)^q$, we recover $D$, which therefore indeed satisfies $\overline{\mathcal{F}} D E = 0$.
\begin{flushright}
$\blacksquare$
\end{flushright}
\end{dem}

\section{Step 2: Decomposition of the Laplace transform into a family of solutions of $D$ at $0$}

In this section we write the Laplace transform $g$ of the function $E$ as a linear combination of local solutions at $0$ of the operator $D$; these solutions have a form of the type (\ref{f_k = base}). This writing depends on the direction $\theta \in \RR \setminus \operatorname{Dir}_{\kappa}$ chosen (see § \ref{section plan de la démonstration}), because we make the analytic continuation in the simply connected open subset $W_{\theta}$.
\bigskip

We achieve this (Subsection 4.5.1) for a direction $\theta$ close to $0$ with the help of Theorem \ref{thm ancien lem pFq= residus} of analytic continuation proved in Chapter 3. We then achieve it (Subsection 4.5.2) for any non-forbidden direction by reducing to a direction close to $0$. We end this section by checking that the family indeed consists of solutions of $D$ (Subsection 4.5.3).

\subsection{For a direction close to $0$} 

In this subsection, thanks to Theorem \ref{thm ancien lem pFq= residus}, we obtain a decomposition of the Laplace transform $g$ of the function $E$ into a family of the form (\ref{f_k = base}).
\bigskip

\begin{nota} \label{notation omega g f i u} In all that follows, we will use the following notations. For every $i \in [\![n+1,n+\kappa]\!]$, we set $m_i=1$. Now we shall define complex numbers  $\omega_{i,\w}^{0}$ and functions $f_{i,\w}^{0}(z),~g_{i,\w}^{0}(z)$ for $1\le i \le n+\kappa$ and $0\le \w \le m_i-1$. \\
$\bullet$  For  $i=\kappa$:
\begin{align}
\omega_{n+\kappa,0}^{0}&:= -1
\label{def omega n+K}\\
g_{n+\kappa,0}^{0}(z)&:= \pFq{q+1}{q}{1,1-b_1,\ldots,1-b_q}{1-a_1,\ldots,1-a_n,1-\frac{1}{\kappa},\ldots,1-\frac{\kappa-1}{\kappa}}{-z^{\kappa}}\label{def g n+K}\\
f_{n+\kappa,0}^{0}(z)&:=z^{-1} g_{n+\kappa,0}^{0}(z). \label{def f n+K}
\end{align}
$\bullet$ For every $i \in [\![1,\kappa-1]\!]$:
\begin{align}
\omega_{n+i,0}^{0}&:= \left(\prod_{j=1}^{q}\frac{\Gamma(b_{j})}{\Gamma(b_j -\frac{i}{\kappa})}\right)\left(\prod_{j=1}^{n}\frac{\Gamma(a_j -\frac{i}{\kappa})^{m_j}}{\Gamma(a_{j})^{m_j}}\right)\left(\prod_{j=1, j \neq i}^{\kappa}\frac{\Gamma(\frac{j-i}{\kappa})}{\Gamma(\frac{j}{\kappa})}\right)
\label{def omega n+i}\\
g_{n+i,0}^{0}(z)&:= \pFq{q}{q-1}{1+i/\kappa-b_1,\ldots,1+i/\kappa-b_q}{1+i/\kappa-a_1,\ldots,1+i/\kappa-a_n,1+\frac{i-1}{\kappa},\widehat{\ldots},1+\frac{i-\kappa+1}{\kappa}}{-z^{\kappa}}\nonumber\\
&\widehat{\ldots} \text{ meaning that the term } 1+\frac{i-i}{\kappa} \text{ is omitted }\label{def g n+i}  \\
f_{n+i,0}^{0}(z)&:=z^{i-1} g_{n+i,0}^{0}(z) \label{def f n+i}
\end{align}
$\bullet$ For every $i \in [\![1,n]\!]$ and for every $\w,\ell \in [\![0,m_i-1]\!]$:
\begin{align}
\omega_{i,\w}^{0}&:=0 \hspace{2cm} \text{if } \w \neq m_i-1 \nonumber \\
\omega_{i,m_i-1}^{0}&:= \left(\prod_{j=1}^{q} \frac{\Gamma(b_{j})}{\Gamma(b_j -a_i)}\right)\left(\prod_{j=1,j \neq i}^{n}\frac{\Gamma(a_j -a_i)^{m_j}}{\Gamma(a_{j})^{m_j}}\right)\left(\prod_{j=1}^{\kappa}\frac{\Gamma(j/\kappa -a_i)}{\Gamma(\frac{j}{\kappa})}\right)\frac{1}{\Gamma(a_i)^{m_i-1}} \label{def omega i}\\
g_{i,\ell}^{0}(z)&:=\sum_{k=0}^{+\infty}\frac{(a_i)_k \prod_{j=1}^{q} (1+a_i-b_j)_k (-\kappa)^{m_i-1-\ell} }{(k!)^{m_i} \prod_{j=1,j \neq i}^{n} (1-a_j+a_i)^{m_j}_k \prod_{j=1}^{\kappa} (1-j/\kappa +a_i)_k \ell!} \label{def g i}\\
& \hspace{2cm} B_{\ell}\left(S^{0}(-a_i-k), \dots, S^{\ell-1}(-a_i-k)\right) (-z^{\kappa})^{k} \nonumber\\
f_{i,\w}^{0}(z)&:= z^{\kappa a_i-1} \sum_{\ell=0}^{\w}g_{i,\w-\ell}^{0}(z) \frac{(\log(z))^{\ell}}{\ell!}
\label{def f i}
\end{align}
where we define $ S^{0}(-a_i-k)$ and $S^{\ell}(-a_i-k)$ for every $i \in \intervv{1,n}$ and $\ell \ge 1$ by:
\begin{align}
S^{0}(-a_i-k) := & -\sum_{j=1}^{q}\psi(b_j-a_i-k)+\sum_{j=1,j \neq i}^{n}m_j \psi(a_j-a_i-k)
\nonumber\\
&+\sum_{j=1}^{\kappa}\psi(j/\kappa-a_i-k)-\psi(a_i+k)+m_i \psi(1+k)\label{limite de S0} \\
\text{ and } \quad S^{\ell}(-a_i-k) :=& -\sum_{j=1}^{q}\psi_{\ell}(b_j-a_i-k)+\sum_{j=1,j \neq i}^{n}m_j \psi_{\ell}(a_j-a_i-k)
\nonumber\\
& +\sum_{j=1}^{\kappa}\psi_{\ell}(j/\kappa-a_i-k)-(-1)^{\ell}\psi_{\ell}(a_i+k) \label{limite de Sl} \\
&+m_i \left((-1)^{\ell} \psi_{\ell}(1+k)+((-1)^{\ell+1}+1)\psi_{\ell}(1)\right).\nonumber
\end{align}
\end{nota}
\bigskip

\begin{lem}
\label{lem g proche de 0}
The Laplace transform $g$ of $E$, defined by (\ref{g laplace app}) and (\ref{G pour g laplace app}), satisfies:
\begin{equation}
\label{g en fct des omega i}
\forall z \in \CC^{*}, |\arg(z)|<\frac{\pi}{\kappa}, \quad  g(z)=\sum_{i=1}^{n+\kappa}\sum_{\w=0}^{m_i-1} \omega_{i,\w}^{0} f_{i,\w}^{0}(z)
\end{equation}
\end{lem}
\begin{rem}
\label{rem simplification double somme}
In particular, with the notations of (\ref{g = base DA}), we have $J(0)=n+\kappa$ and for every $i \in [\![1,n+\kappa]\!],$ $K(i,0)=m_i-1$. We shall prove in Subsection \ref{section verification solutions de D} that the $f_{i,\w}^{0}$ are solutions of $D$.
\end{rem}
\begin{rem}
The constants $\omega_{i,\w}^{0}$ in (\ref{g en fct des omega i}) do not belong to \textbf{G} a priori. We give in the complementary results of Section \ref{section résultats complémentaires} a decomposition of $g$ with constants in \textbf{G} (see Eq. (\ref{g(d) algébrique})).
\end{rem}
\begin{rem}
\label{rem passage de C a W theta pour direction 0}
For $|\theta|<\frac{\pi}{\kappa}$, the non-empty open set $\{z \in \CC^{*}, |\arg(z)|<\frac{\pi}{\kappa}\} \cap W_{\theta} $ is contained in the cut plane $W_{\theta}$ defined in (\ref{def W theta}). By analytic continuation, Lemma \ref{lem g proche de 0} provides an expression of $g(z)$ on all of $W_{\theta}$. See Remark \ref{rem passage de C à W theta} for a proof for any direction $\theta \in \RR \setminus \operatorname{Dir}_{\kappa}$.
\end{rem}

\begin{dem} In this proof all functions are viewed as analytic on $\{z \in \CC^{*}, |\arg(z)|<\frac{\pi}{\kappa}\}$ by extending them when they are defined by series that converge only on a smaller non-empty open set.
\bigskip

Using ($\ref{prod (i/K)n = factorielle}$) in (\ref{G pour g laplace app}), (\ref{g laplace app}) becomes:
\begin{align}
g(z)&=\frac{1}{z}\left(\sum_{k=0}^{\infty} \frac{(a_1)_k^{m_1} \ldots (a_n)_k^{m_n}\prod_{i=1}^{\kappa}(i/\kappa)_k}{k! (b_1)_k \ldots (b_q)_k} \left(-\left(\frac{1}{z}\right)^{\kappa}\right)^k-1\right) \nonumber \\
&=\frac{1}{z}\left(\pFq{q+1}{q}{a_1,\ldots, a_n, 1/\kappa, \ldots,\kappa/\kappa}{b_1, \ldots, b_q}{-\left(\frac{1}{z}\right)^{\kappa}} - 1\right).
\label{def g q+1Fq}
\end{align}
By Theorem \ref{thm ancien lem pFq= residus} applied at $z^{\kappa}$ with $|\arg(z)|<\frac{\pi}{\kappa}$ hence $|\arg(z^{\kappa})|<\pi$, we have for all $z \in \CC^{*}$ such that $|\arg(z)|<\frac{\pi}{\kappa}$:
\begin{equation}
\label{q+1Fq(1/z) = somme residus}
\pFq{q+1}{q}{a_1,\ldots, a_n, 1/\kappa, \ldots,\kappa/\kappa}{b_1, \ldots, b_q}{-\frac{1}{z^{\kappa}}} = \sum_{y \in \{a_{1}, \ldots, a_{n}, 1/\kappa,...,\kappa/\kappa\}} M(y) \hspace{1.5cm} \text{where} \hspace{1.5cm}
\end{equation}
\begin{equation}
\label{def M(y)}
M(y):= \frac{\prod\limits_{j=1}^{q} \Gamma(b_{j}) \sum\limits_{k=0}^{+\infty} \RES\left(\frac{\prod_{j=1}^{n} \Gamma(a_j + s)^{m_j}\prod_{j=1}^{\kappa} \Gamma(j/\kappa + s)\Gamma(-s)}{ \prod_{j=1}^{q} \Gamma(b_j + s)} z^{-\kappa s} ,-y-k\right)}{\prod\limits_{j=1}^{n} \Gamma(a_{j})^{m_j}\prod\limits_{j=1}^{\kappa} \Gamma(\frac{j}{\kappa})} .
\end{equation}
We point out that $a_1, \ldots, a_n,\frac{1}{\kappa},\ldots,\frac{\kappa}{\kappa}$ are pairwise distinct since we assume $a_1, \ldots, a_n \not \in \frac{1}{\kappa}\ZZ $ (see the beginning of § \ref{section plan de la démonstration}). We will explicitly compute all residues of this sum. Let us start with those at $y=\frac{i}{\kappa}$, for $i \in [\![1,\kappa]\!]$, which are all simple residues because $a_1, \ldots, a_n \not \in \frac{1}{\kappa}\ZZ $:
\begin{align*}
&\RES\left(\frac{\prod_{j=1}^{n} \Gamma(a_j + s)^{m_j}\prod_{j=1}^{\kappa} \Gamma(j/\kappa + s)\Gamma(-s)}{ \prod_{j=1}^{q} \Gamma(b_j + s)} z^{-\kappa s},-\frac{i}{\kappa}-k\right) \\
&= \frac{\prod_{j=1}^{n} \Gamma(a_j -\frac{i}{\kappa}-k)^{m_j}\prod_{j=1, j \neq i}^{\kappa} \Gamma(j/\kappa -\frac{i}{\kappa}-k)(-1)^{k}\Gamma(\frac{i}{\kappa}+k)}{k! \prod_{j=1}^{q} \Gamma(b_j -\frac{i}{\kappa}-k)} z^{i+\kappa k} && \text{by } (\ref{résidu gamma}) \\
&=z^{i}\frac{\Gamma(\frac{i}{\kappa})\prod_{j=1}^{n} \Gamma(a_j -\frac{i}{\kappa})^{m_j} \prod_{j=1, j \neq i}^{\kappa} \Gamma(\frac{j-i}{\kappa})}{\prod_{j=1}^{q} \Gamma(b_j -\frac{i}{\kappa})}  \\
&\hspace{1cm} \times \frac{(\frac{i}{\kappa})_k \prod_{j=1}^{q}(1-b_j+\frac{i}{\kappa})_k}{k!\prod_{j=1}^{n}(1-a_j+\frac{i}{\kappa})_{k}^{m_j}\prod_{j=1, j \neq i}^{\kappa} (1+\frac{i-j}{\kappa})_k}(-1)^{k(p+q+\kappa-1)} (-z^{\kappa})^{k}
\end{align*}
by (\ref{def pochhamer avec gamma}) and (\ref{Gamma(y)/Gamma(y-n)=}). Now, $p+q+\kappa-1=2q$ is even, so by (\ref{def M(y)}), we have:
\begin{align*}
M\left(\frac{i}{\kappa}\right)
&=z^{i} \frac{\prod_{j=1}^{q} \Gamma(b_{j})}{\prod_{j=1}^{n} \Gamma(a_{j})^{m_j}\prod_{j=1}^{\kappa} \Gamma(\frac{j}{\kappa})}\frac{\Gamma(\frac{i}{\kappa})\prod_{j=1}^{n} \Gamma(a_j -\frac{i}{\kappa})^{m_j} \prod_{j=1, j \neq i}^{\kappa} \Gamma(\frac{j-i}{\kappa})}{\prod_{j=1}^{q} \Gamma(b_j -\frac{i}{\kappa})}  \\
&\hspace{2cm} \times \sum_{k=0}^{+\infty} \frac{(\frac{i}{\kappa})_k \prod_{j=1}^{q}(1-b_j+\frac{i}{\kappa})_k}{k!\prod_{j=1}^{n}(1-a_j+\frac{i}{\kappa})_{k}^{m_j}\prod_{j=1, j \neq i}^{\kappa} (1+\frac{i-j}{\kappa})_k}(-z^{\kappa})^{k}.
\end{align*}
Thus, for every $i \in [\![1,\kappa-1]\!]$:
\begin{align}
M\left(\frac{i}{\kappa}\right) =z ~ \omega_{n+i,0}^{0} f_{n+i,0}^{0}(z) \label{M(i/kappa)}
\end{align}
where, as in Eqns. (\ref{def omega n+i}), (\ref{def g n+i}) and (\ref{def f n+i}):
\begin{align*}
\omega_{n+i,0}^{0}&:= \left(\prod_{j=1}^{q}\frac{\Gamma(b_{j})}{\Gamma(b_j -\frac{i}{\kappa})}\right)\left(\prod_{j=1}^{n}\frac{\Gamma(a_j -\frac{i}{\kappa})^{m_j}}{\Gamma(a_{j})^{m_j}}\right)\left(\prod_{j=1, j \neq i}^{\kappa}\frac{\Gamma(\frac{j-i}{\kappa})}{\Gamma(\frac{j}{\kappa})}\right)\\
g_{n+i,0}^{0}(z)&:= \pFq{q}{q-1}{1+i/\kappa-b_1,\ldots,1+i/\kappa-b_q}{1+i/\kappa-a_1,\ldots,1+i/\kappa-a_n,1+\frac{i-1}{\kappa},\widehat{\ldots},1+\frac{i-\kappa+1}{\kappa}}{-z^{\kappa}}\\
f_{n+i,0}^{0}(z)&:=z^{i-1} g_{n+i,0}^{0}(z)\\
&\text{ and } \widehat{\ldots} \text{ means that the term } 1+\frac{i-i}{\kappa} \text{ is omitted}.
\end{align*}

For $y=\frac{\kappa}{\kappa}=1$, that is for $i=\kappa$, $M(y)$ can be simplified further:
\begin{align}
M\left(\frac{\kappa}{\kappa}\right)
&=z^{\kappa} \frac{\prod_{j=1}^{q} \Gamma(b_{j})}{\prod_{j=1}^{n} \Gamma(a_{j})^{m_j}\prod_{j=1}^{\kappa} \Gamma(\frac{j}{\kappa})}\frac{\prod_{j=1}^{n} \Gamma(a_j -1)^{m_j} \prod_{j=1}^{\kappa-1} \Gamma(\frac{j}{\kappa}-1)}{\prod_{j=1}^{q} \Gamma(b_j -1)} \nonumber \\
&\hspace{2cm} \times \sum_{k=0}^{+\infty} \frac{\prod_{j=1}^{q}(2-b_j)_k}{\prod_{j=1}^{n}(2-a_j)_{k}^{m_j}\prod_{j=1}^{\kappa-1} (2-\frac{j}{\kappa})_k}(-z^{\kappa})^{k}\nonumber\\
&=z^{\kappa}(-1)^{q+p+\kappa-1} \prod_{j=1}^{q}(1-b_{j})\prod_{j=1}^{n}\frac{1}{(1-a_{j})^{m_j}}\prod_{j=1}^{\kappa-1}\frac{1}{(1-\frac{j}{\kappa})}\nonumber\\
&\hspace{2cm} \times \sum_{k=0}^{+\infty} \frac{\prod_{j=1}^{q}(2-b_j)_k}{\prod_{j=1}^{n}(2-a_j)_{k}^{m_j}\prod_{j=1}^{\kappa-1} (2-\frac{j}{\kappa})_k}(-z^{\kappa})^{k}\nonumber\\
&=-\sum_{k=1}^{+\infty} \frac{\prod_{j=1}^{q}(1-b_{j})(2-b_j)_{k-1}}{\prod_{j=1}^{n}(1-a_{j})^{m_j}(2-a_j)_{k-1}^{m_j}\prod_{j=1}^{\kappa-1}(1-\frac{j}{\kappa})(2-\frac{j}{\kappa})_{k-1}}(-z^{\kappa})^{k}\nonumber\\
&=- \sum_{k=1}^{+\infty} \frac{\prod_{j=1}^{q}(1-b_j)_{k}}{\prod_{j=1}^{n}(1-a_j)_{k}^{m_j}\prod_{j=1}^{\kappa-1}(1-\frac{j}{\kappa})_{k}}(-z^{\kappa})^{k}\nonumber\\
&=-\pFq{q+1}{q}{1,1-b_1,\ldots,1-b_q}{1-a_1,\ldots,1-a_n,1-\frac{1}{\kappa},\ldots,1-\frac{\kappa-1}{\kappa}}{-z^{\kappa}}+1 \nonumber\\
&=z ~ \omega_{n+\kappa,0}^{0} f_{n+\kappa,0}^{0}(z)+1 \label{M(1)}
\end{align}
where, as in Eqns. (\ref{def omega n+K}), (\ref{def g n+K}) and (\ref{def f n+K}):
\begin{align*}
\omega_{n+\kappa,0}^{0}&:= -1\\
g_{n+\kappa,0}^{0}(z)&:= \pFq{q+1}{q}{1,1-b_1,\ldots,1-b_q}{1-a_1,\ldots,1-a_n,1-\frac{1}{\kappa},\ldots,1-\frac{\kappa-1}{\kappa}}{-z^{\kappa}}\\
f_{n+\kappa,0}^{0}(z)&:=z^{-1} g_{n+\kappa,0}^{0}(z).
\end{align*}

Let us now compute the residues corresponding to $y=a_i \not \in \frac{1}{\kappa}\ZZ $, for $i \in [\![1,n]\!]$, which are of order $m_i$, possibly greater than 1.\\
We set
\begin{align}
\Phi_{i,k}(s)&:=h_{i,k}(s)z^{-\kappa s} \label{fonction Phi pour limit} \quad \text{ with } \\
h_{i,k}(s) &:=\frac{\prod_{j=1,j \neq i}^{n} \Gamma(a_j + s)^{m_j}\prod_{j=1}^{\kappa} \Gamma(j/\kappa + s)\Gamma(-s)}{ \prod_{j=1}^{q} \Gamma(b_j + s)} \frac{\Gamma(a_i + s+k+1)^{m_i}}{(a_i+s)_k^{m_i}}
\end{align}
so that, by $(\ref{def pochhamer avec gamma})$:
\begin{align}
&\RES\left(\frac{\prod_{j=1}^{n} \Gamma(a_j + s)^{m_j}\prod_{j=1}^{\kappa} \Gamma(j/\kappa + s)\Gamma(-s)}{ \prod_{j=1}^{q} \Gamma(b_j + s)} z^{-\kappa s}, -a_i-k\right)\label{lien residu derivé mi-1} \\
&=\lim\limits_{s \rightarrow -a_i-k} \frac{1}{(m_i-1)!} \Phi_{i,k}^{(m_i-1)}(s).\nonumber
\end{align}
We shall compute this limit now. Eq. (\ref{fonction Phi pour limit}) yields
\begin{equation}
\label{phi derivé mi-1 fois}
\Phi_{i,k}^{(m_i-1)}(s)=\sum_{\ell=0}^{m_i-1}{m_i-1 \choose \ell}(-\kappa \log(z))^{\ell}z^{-\kappa s}h_{i,k}^{(m_i-1-\ell)}(s)
\end{equation}
with, by $(\ref{bell lien derive n ième})$:
\begin{equation}
\label{h derivé mi-1-l fois}
h_{i,k}^{(m_i-1-\ell)}(s)=h_{i,k}(s) B_{m_i-1-\ell}\left(S^{0}(s), S^{1}(s), \dots, S^{m_i-\ell-2}(s)\right)
\end{equation}
where, by (\ref{def digamma}) and (\ref{def pochhamer avec gamma}):
\begin{align}
S^{0}(s)=& -\sum_{j=1}^{q}\psi(b_j+s)+\sum_{j=1,j \neq i}^{n}m_j \psi(a_j+s)+\sum_{j=1}^{\kappa}\psi(j/\kappa+s)-\psi(-s)\nonumber  \\ &+m_i\left(\psi(a_i+s+k+1)-\psi(a_i+s+k)+\psi(a_i+s)\right) \\
\text{ and, for } & \ell \geq 1, \text{ by } (\ref{def polygamma}) :\nonumber  \\
S^{\ell}(s)=&-\sum_{j=1}^{q}\psi_{\ell}(b_j+s)+\sum_{j=1,j \neq i}^{n}m_j \psi_{\ell}(a_j+s)+\sum_{j=1}^{\kappa}\psi_{\ell}(j/\kappa+s)-(-1)^{\ell}\psi_{\ell}(-s)\nonumber \\
&+m_i\left(\psi_{\ell}(a_i+s+k+1)-\psi_{\ell}(a_i+s+k)+\psi_{\ell}(a_i+s)\right). 
\end{align}

Let us check that these definitions are consistent (as $s \rightarrow -a_i-k$) with Eqns. (\ref{limite de S0}) and (\ref{limite de Sl}). To begin with,
\begin{align*}
&\psi(a_i+s+k+1)-\psi(a_i+s+k)+\psi(a_i+s)\\
&= \frac{1}{a_i+s+k}+\psi(a_i+s)
&&\text{ by } (\ref{digamma (x+1) - digamma (x) = 1/x})\\
&= \frac{1}{a_i+s+k}+\psi(1-a_i-s)-\pi \cot(\pi (a_i+s))
&&\text{ by } (\ref{digamma (1-x) - digamma (x) = pi cot(pi x) })\\
& \underset{s \rightarrow -a_i-k}{\longrightarrow} \psi(1+k) 
\qquad \qquad \text{ since } \lim\limits_{t \rightarrow 0} ~~ \pi \cot (\pi t)-\frac{1}{t}=0
\end{align*}
and this is consistent with (\ref{limite de S0}):
\begin{align*}
\lim\limits_{s \rightarrow -a_i-k} S^{0}(s) =&S^{0}(-a_i-k).
\end{align*}
Similarly, for any $\ell \in \intervv{1,q}$, we have:
\begin{align*}
&\lim\limits_{s \rightarrow -a_i-k}\psi_{\ell}(a_i+s+k+1)-\psi_{\ell}(a_i+s+k)+\psi_{\ell}(a_i+s)\\
= &\lim\limits_{s \rightarrow -a_i-k}(-1)^{\ell}\frac{\ell!}{(a_i+s+k)^{\ell+1}}+\psi_{\ell}(a_i+s)&& \text{ by } (\ref{prop polygamma 1/x}) \\
=&\lim\limits_{t \rightarrow 0} (-1)^{\ell}\frac{\ell!}{t^{\ell+1}}+\psi_{\ell}(t-k)\\
=&(-1)^{\ell+1} \ell! \sum_{j=0,j \neq k}^{\infty} \frac{1}{(j-k)^{\ell+1}} && \text{ by } (\ref{def polygamma}) \\
=&(-1)^{\ell+1} \ell!\sum_{j=1}^{+\infty} \frac{1}{j^{\ell+1}}+\ell!\sum_{j=1}^{k} \frac{1}{j^{\ell+1}}\\
=&((-1)^{\ell+1}+1) \ell!\sum_{j=1}^{+\infty} \frac{1}{j^{\ell+1}}-\ell!\sum_{j=k+1}^{+\infty} \frac{1}{j^{\ell+1}}\\
=&(-1)^{\ell} \psi_{\ell}(1+k)+((-1)^{\ell+1}+1)\psi_{\ell}(1) && \text{ by } (\ref{def polygamma}).
\end{align*}
which is consistent with (\ref{limite de Sl}):
\begin{align*}
\lim\limits_{s \rightarrow -a_i-k} S^{\ell}(s) = S^{\ell}(-a_i-k).
\end{align*}
Moreover, we have:
\begin{align*}
& h_{i,k}(s) =\frac{\prod_{j=1,j \neq i}^{n} \Gamma(a_j + s)^{m_j}\prod_{j=1}^{\kappa} \Gamma(j/\kappa + s)\Gamma(-s)}{ \prod_{j=1}^{q} \Gamma(b_j + s)} \frac{\Gamma(a_i + s+k+1)^{m_i}}{(a_i+s)_k^{m_i}}\\
&\underset{s \rightarrow -a_i-k}{\longrightarrow} \frac{\prod_{j=1,j \neq i}^{n} \Gamma(a_j -a_i-k)^{m_j}\prod_{j=1}^{\kappa} \Gamma(j/\kappa -a_i-k)\Gamma(a_i+k)}{ \prod_{j=1}^{q} \Gamma(b_j -a_i-k)} \frac{1}{(-k)_k^{m_i}}\\
&=\frac{\prod\limits_{j=1,j \neq i}^{n} \Gamma(a_j -a_i)^{m_j}\prod\limits_{j=1}^{\kappa} \Gamma(j/\kappa -a_i)\Gamma(a_i)(a_i)_k \prod\limits_{j=1}^{q} (1+a_i-b_j)_k}{ \prod\limits_{j=1}^{q} \Gamma(b_j -a_i)(k!)^{m_i} \prod\limits_{j=1,j \neq i}^{n} (1-a_j+a_i)^{m_j}_k \prod\limits_{j=1}^{\kappa} (1-j/\kappa +a_i)_k}(-1)^{k (p+q+\kappa)}\\ &\text{ by } (\ref{def pochhamer avec gamma}), (\ref{pochhamer avec a = -k})\text{ and }(\ref{Gamma(y)/Gamma(y-n)=}).
\end{align*}
Thus, by (\ref{phi derivé mi-1 fois}) and (\ref{h derivé mi-1-l fois}), we obtain:
\begin{align*}
& \quad \Phi_{i,k}^{(m_i-1)}(s)\\
&=z^{-\kappa s} h_{i,k}(s) \sum_{\ell=0}^{m_i-1}{m_i-1 \choose \ell}(-\kappa \log(z))^{\ell}B_{m_i-1-\ell}\left(S^{0}(s), S^{1}(s), \dots, S^{m_i-\ell-2}(s)\right)\\
&\underset{s \rightarrow -a_i-k}{\longrightarrow} z^{\kappa (a_i+k)} \frac{\prod\limits_{j=1,j \neq i}^{n} \Gamma(a_j -a_i)^{m_j}\prod\limits_{j=1}^{\kappa} \Gamma(j/\kappa -a_i)\Gamma(a_i)(a_i)_k \prod\limits_{j=1}^{q} (1+a_i-b_j)_k}{ \prod\limits_{j=1}^{q} \Gamma(b_j -a_i)(k!)^{m_i} \prod\limits_{j=1,j \neq i}^{n} (1-a_j+a_i)^{m_j}_k \prod\limits_{j=1}^{\kappa} (1-j/\kappa +a_i)_k}(-1)^{k}\\
& \qquad \sum_{\ell=0}^{m_i-1}{m_i-1 \choose \ell}(-\kappa \log(z))^{\ell}B_{m_i-1-\ell}\left(S^{0}(-a_i-k), \dots, S^{m_i-\ell-2}(-a_i-k)\right).
\end{align*}
Then, (\ref{def M(y)}) and (\ref{lien residu derivé mi-1}) give:
\begin{align}
M(a_i)=&z^{\kappa a_i}\frac{\prod_{j=1}^{q} \Gamma(b_{j})}{\prod_{j=1}^{n} \Gamma(a_{j})^{m_j}\prod_{j=1}^{\kappa} \Gamma(\frac{j}{\kappa})} \frac{\prod_{j=1,j \neq i}^{n} \Gamma(a_j -a_i)^{m_j}\prod_{j=1}^{\kappa} \Gamma(j/\kappa -a_i)\Gamma(a_i)}{ \prod_{j=1}^{q} \Gamma(b_j -a_i)} \nonumber \\
&\sum_{k=0}^{+\infty}\frac{(a_i)_k \prod_{j=1}^{q} (1+a_i-b_j)_k}{(k!)^{m_i} \prod_{j=1,j \neq i}^{n} (1-a_j+a_i)^{m_j}_k \prod_{j=1}^{\kappa} (1-j/\kappa +a_i)_k}\nonumber \\
&\sum_{\ell=0}^{m_i-1}\frac{(-\kappa \log(z))^{\ell}}{\ell!(m_i-1-\ell)!} B_{m_i-1-\ell}\left(S^{0}(-a_i-k), \dots, S^{m_i-\ell-2}(-a_i-k)\right) (-z^{\kappa})^{k} \nonumber \\
=& z ~ \omega_{i,m_i-1}^{0} f_{i,m_i-1}^{0}(z) \label{M(a_i)}
\end{align}
where, for every $i \in [\![1,n]\!]$ and for all $\w,\ell \in [\![0,m_i-1]\!]$, as in Eqns. (\ref{def omega i}), (\ref{def g i}) and (\ref{def f i}):
\begin{align*}
\omega_{i,m_i-1}^{0}&:= \left(\prod_{j=1}^{q} \frac{\Gamma(b_{j})}{\Gamma(b_j -a_i)}\right)\left(\prod_{j=1,j \neq i}^{n}\frac{\Gamma(a_j -a_i)^{m_j}}{\Gamma(a_{j})^{m_j}}\right)\left(\prod_{j=1}^{\kappa}\frac{\Gamma(j/\kappa -a_i)}{\Gamma(\frac{j}{\kappa})}\right)\frac{1}{\Gamma(a_i)^{m_i-1}}\\
g_{i,\ell}^{0}(z)&:=\sum_{k=0}^{+\infty}\frac{(a_i)_k \prod_{j=1}^{q} (1+a_i-b_j)_k (-\kappa)^{m_i-1-\ell} }{(k!)^{m_i} \prod_{j=1,j \neq i}^{n} (1-a_j+a_i)^{m_j}_k \prod_{j=1}^{\kappa} (1-j/\kappa +a_i)_k \ell!} \\
& \hspace{2cm} B_{\ell}\left(S^{0}(-a_i-k), \dots, S^{\ell-1}(-a_i-k)\right) (-z^{\kappa})^{k} \nonumber\\
f_{i,\w}^{0}(z)&:= z^{\kappa a_i-1} \sum_{\ell=0}^{\w}g_{i,\w-\ell}^{0}(z) \frac{(\log(z))^{\ell}}{\ell!}.
\end{align*}
Finally, combining (\ref{q+1Fq(1/z) = somme residus}), (\ref{M(i/kappa)}), (\ref{M(1)}) and (\ref{M(a_i)}), for all $z \in \CC^{*}$  such that $|\arg(z)|<\frac{\pi}{\kappa}$, we have:
\begin{equation*}
\pFq{q+1}{q}{a_1,\ldots, a_n, 1/\kappa, \ldots,\kappa/\kappa}{b_1, \ldots, b_q}{-\frac{1}{z^{\kappa}}}=1+\sum_{i=1}^{n+\kappa}\sum_{\w=0}^{m_i-1} z ~ \omega_{i,\w}^{0} f_{i,\w}^{0}(z)
\end{equation*}
where we have set as in Notation \ref{notation omega g f i u}, for every $i \in [\![n+1,n+\kappa]\!], ~ m_i=1$ and for every $i \in [\![1,n]\!]$, $\omega_{i,\w}^{0}=0$ if $\w \neq m_i-1$. By (\ref{def g q+1Fq}), we indeed recover:
\begin{equation*}
\forall z \in \CC^{*}, |\arg(z)|<\frac{\pi}{\kappa}, \quad  g(z)=\sum_{i=1}^{n+\kappa}\sum_{\w=0}^{m_i-1} \omega_{i,\w}^{0} f_{i,\w}^{0}(z).
\end{equation*}
\begin{flushright}
$\blacksquare$
\end{flushright}
\end{dem}

\subsection{For all non-forbidden directions} 

In this subsection, we determine an identity similar to (\ref{g en fct des omega i}), by reducing to it, for all non-forbidden directions (\ref{directions interdites}). We deduce from this, in Remark \ref{rem passage de C à W theta}, such an identity on all of $W_{\theta}$ for $\theta=-\frac{2\pi\dd}{\kappa}-\theta_0$ with $\dd \in \ZZ$ and $|\theta_0|<\frac{\pi}{\kappa}$.
\bigskip

\begin{lem}
\label{lem g(d) dans C}
Let $\dd \in \ZZ$. Then we have:
\begin{equation}
\forall z \in \CC^{*},\left| \arg(z)- \frac{2\pi}{\kappa} \dd \right| < \frac{\pi}{\kappa}, \qquad g(z)=\sum_{i=1}^{n+\kappa} \sum_{\w=0}^{m_i-1} \omega_{i,\w}^{0}(\dd) f_{i,\w}^{0}(z) \label{g(d)}
\end{equation}
with Notation \ref{notation omega g f i u} as well as:
\begin{align}
\forall i \in [\![1,n]\!], \forall \w \in [\![0,m_i-1]\!], \quad \omega_{i,\w}^{0}(\dd)&:= \sigma^{-\dd\kappa a_i}  \omega_{i,m_i-1}^{0} \frac{\left(-2\ii\pi\frac{\dd}{\kappa}\right)^{m_i-1-\w}}{(m_i-1-\w)!} \label{w(d) n}\\
\text{and} \quad \quad \forall i \in [\![1,\kappa]\!],\quad \omega_{n+i,0}^{0}(\dd)&:=e^{\frac{-2\ii\pi}{\kappa}\dd i} ~ \omega_{n+i,0}^{0}~. \label{w(d) K}
\end{align}
\end{lem}
\begin{rem}
\label{rem les coeff ne sont pas dans G}
The constants $\omega_{i,\w}^{0}(\dd)$ in (\ref{g(d)}) do not belong to \textbf{G} a priori. We give in the complementary results of Section \ref{section résultats complémentaires} a decomposition of $g$ with constants in \textbf{G} (see Eq. (\ref{g(d) algébrique})).
\end{rem}
\begin{rem}
\label{rem passage de C à W theta}
According to Lemma \ref{lem g(d) dans C}, in the sector $\left\{ z\in\mathbb{C}^* \mid \left|\arg z - \frac{2\pi d}{\kappa}\right| < \frac{\pi}{\kappa} \right\}$ equality (\ref{g(d)}) holds. Given $\theta = -\frac{2\pi \dd}{\kappa} - \theta_0$ with $\dd \in \ZZ$ and $|\theta_0| < \frac{\pi}{\kappa}$, the direction $-\theta = \frac{2\pi d}{\kappa} + \theta_0$ lies inside this sector. Moreover, $\theta$ is a non-forbidden direction, in the sense of (\ref{directions interdites}). Consequently, there exists a small open angular sector $\mathcal{S}$, bisected by $-\theta$, which is contained both in the previous sector and in $W_\theta$. On $\mathcal{S}$, a non-empty open set, equality (\ref{g(d)}) holds. Since both sides of the equality are holomorphic and $W_\theta$ is simply connected, by analytic continuation, Lemma \ref{lem g(d) dans C} provides an expression of $g(z)$ on all of $W_{\theta}$.
\end{rem}

\begin{dem} Setting $\sigma=e^{\frac{2\ii\pi}{\kappa}}$ and $z_0=|z|e^{\ii\theta_0}=ze^{\frac{-2\ii\pi}{\kappa}\dd}=z \sigma^{-\dd}$, we have $ z_0^{\kappa}=z^{\kappa}$ and $\arg(z_0)=\theta_0$. We can therefore apply (\ref{g en fct des omega i}) to $z_0$. This gives:
\begin{equation}
g(z_0)=\sum_{i=1}^{n+\kappa}\sum_{\w=0}^{m_i-1} \omega_{i,\w}^{0} f_{i,\w}^{0}(z_0).
\label{g(z0)}
\end{equation}
Since $ z_0^{\kappa}=z^{\kappa}$, by (\ref{def g q+1Fq}), (\ref{def g n+i}), (\ref{def f n+i}), (\ref{def g n+K}), (\ref{def f n+K}) and (\ref{def g i}), we have:
\begin{align*}
g(z_0)&=e^{\frac{2\ii\pi}{\kappa}\dd}g(z)\\
\forall i \in [\![1,\kappa-1]\!],\quad f_{n+i,0}^{0}(z_0)&= e^{\frac{2\ii\pi}{\kappa}\dd(1-i)}f_{n+i,0}^{0}(z)\\
f_{n+\kappa,0}^{0}(z_0)&=e^{\frac{2\ii\pi}{\kappa}\dd} f_{n+\kappa,0}^{0}(z)\\
\forall i \in [\![1,n]\!], \ell \in [\![0,m_i-1]\!], \quad g_{i,\ell}^{0}(z_0)&=g_{i,\ell}^{0}(z).
\end{align*}
Moreover, we have:
\begin{align}
\log(z_0)&=\log(z)+\ii(\arg(z_0)-\arg(z)) \nonumber \\
&=\log(z)-2\ii\pi\frac{\dd}{\kappa} \label{log alpha d} \\
\text{and so}, \quad  \forall \nu \in & \QQ, (z_0)^{\nu}=z^{\nu} \sigma^{-\dd\nu} \label{z0 puissance nu}.
\end{align}
By (\ref{def f i}), we deduce:
\begin{align*}
f_{i,\w}^{0}(z_0)&= z_0^{\kappa a_i-1} \sum_{\ell=0}^{\w}g_{i,\w-\ell}^{0}(z) \frac{(\log(z_0))^{\ell}}{\ell!}\\
&= z^{\kappa a_i-1} \sigma^{\dd(1-\kappa a_i)} \sum_{\ell=0}^{\w}g_{i,\w-\ell}^{0}(z) \frac{\left(\log(z)-2\ii\pi\frac{\dd}{\kappa}\right)^{\ell}}{\ell!}\\
&=\sigma^{\dd(1-\kappa a_i)} z^{\kappa a_i-1} \sum_{\ell=0}^{\w}g_{i,\w-\ell}^{0}(z) \sum_{k=0}^{\ell} \frac{(\log(z))^k}{k!}\frac{\left(-2\ii\pi\frac{\dd}{\kappa}\right)^{\ell-k}}{(\ell-k)!}\\
&= \sigma^{\dd} \sigma^{-\dd\kappa a_i} z^{\kappa a_i-1} \sum_{k=0}^{\w} \sum_{\ell=0}^{\w-k}g_{i,\w-\ell-k}^{0}(z) \frac{(\log(z))^k}{k!}\frac{\left(-2\ii\pi\frac{\dd}{\kappa}\right)^{\ell}}{\ell!}\\
&= \sigma^{\dd} \sigma^{-\dd\kappa a_i} \sum_{\ell=0}^{\w} \frac{\left(-2\ii\pi\frac{\dd}{\kappa}\right)^{\ell}}{\ell!} z^{\kappa a_i-1} \sum_{k=0}^{\w-\ell} g_{i,\w-\ell-k}^{0}(z) \frac{(\log(z))^k}{k!}\\
&= \sigma^{\dd} \sigma^{-\dd\kappa a_i} \sum_{\ell=0}^{\w} \frac{\left(-2\ii\pi\frac{\dd}{\kappa}\right)^{\ell}}{\ell!} f_{i,\w-\ell}^{0}(z).
\end{align*}
Thus, simplifying by $e^{\frac{2\ii\pi}{\kappa}\dd}=\sigma^{\dd}$ on both sides, equation (\ref{g(z0)}) becomes:
\begin{align}
g(z)&=\sum_{i=1}^{\kappa} \omega_{n+i,0}^{0} e^{\frac{-2\ii\pi}{\kappa}\dd i}f_{n+i,0}^{0}(z)+\sum_{i=1}^{n} \sum_{\w=0}^{m_i-1} \sigma^{-\dd\kappa a_i} \omega_{i,\w}^{0} \sum_{\ell=0}^{\w} \frac{\left(-2\ii\pi\frac{\dd}{\kappa}\right)^{\ell}}{\ell!} f_{i,\w-\ell}^{0}(z)\nonumber\\
&=\sum_{i=1}^{\kappa} \omega_{n+i,0}^{0} e^{\frac{-2\ii\pi}{\kappa}\dd i}f_{n+i,0}^{0}(z)+\sum_{i=1}^{n}\sum_{\ell=0}^{m_i-1} \sum_{\w=0}^{m_i-1-\ell} \sigma^{-\dd\kappa a_i} \omega_{i,\w+\ell}^{0} \frac{\left(-2\ii\pi\frac{\dd}{\kappa}\right)^{\ell}}{\ell!} f_{i,\w}^{0}(z)\nonumber\\
&=\sum_{i=1}^{\kappa} \sum_{\w=0}^{m_i-1} \omega_{n+i,\w}^{0} e^{\frac{-2\ii\pi}{\kappa}\dd i}f_{n+i,\w}^{0}(z)+\sum_{i=1}^{n} \sum_{\w=0}^{m_i-1} \sum_{\ell=0}^{m_i-1-\w} \sigma^{-\dd\kappa a_i} \omega_{i,\w+\ell}^{0} \frac{\left(-2\ii\pi\frac{\dd}{\kappa}\right)^{\ell}}{\ell!} f_{i,\w}^{0}(z)\nonumber\\
&=\sum_{i=1}^{\kappa} \sum_{\w=0}^{m_i-1} e^{\frac{-2\ii\pi}{\kappa}\dd i} \omega_{n+i,\w}^{0} f_{n+i,\w}^{0}(z)+\sum_{i=1}^{n} \sum_{\w=0}^{m_i-1} \sigma^{-\dd\kappa a_i} \omega_{i,m_i-1}^{0} \frac{\left(-2\ii\pi\frac{\dd}{\kappa}\right)^{m_i-1-\w}}{(m_i-1-\w)!} f_{i,\w}^{0}(z)\nonumber.
\end{align}
Finally, we obtain:
\begin{equation*}
\forall z \in \CC^{*},~ \arg(z)=\frac{2\pi}{\kappa} \dd + \theta_0, \qquad g(z)=\sum_{i=1}^{n+\kappa} \sum_{\w=0}^{m_i-1} \omega_{i,\w}^{0}(\dd) f_{i,\w}^{0}(z).
\end{equation*}
\begin{flushright}
$\blacksquare$
\end{flushright}
\end{dem}

\subsection{Verification that the functions $f_{i,\w}^{0}$ are solutions of $D$} 
\label{section verification solutions de D}

In this subsection, we show that for every $ i \in [\![1,\kappa+n]\!]$ and every $\w \in [\![0,m_i-1]\!]$ the functions $f_{i,\w}^{0}$, defined in Notation \ref{notation omega g f i u}, are indeed solutions of the operator $D$ defined in (\ref{opérateur D}). This follows from the following five lemmas, and confirms that we have indeed decomposed the Laplace transform $g$ of the function $E$ along a family of solutions of $D$.
\bigskip

\begin{lem}
The function $f_{n+\kappa,0}^{0}(z)=z^{-1} \pFq{q+1}{q}{1,1-b_1,\ldots,1-b_q}{1-a_1,\ldots,1-a_n,1-\frac{1}{\kappa},\ldots,1-\frac{\kappa-1}{\kappa}}{-z^{\kappa}}$, defined in (\ref{def f n+K}), is a solution of $D$.
\end{lem}

\begin{dem}
By (\ref{Lpq eq pFq}), $\pFq{q+1}{q}{1,1-b_1,\ldots,1-b_q}{1-a_1,\ldots,1-a_n,1-\frac{1}{\kappa},\ldots,1-\frac{\kappa-1}{\kappa}}{y}$ is annihilated by:
$$\delta \prod_{j=1}^{\kappa -1} \left(\delta - \frac{j}{\kappa}\right) \prod_{j=1}^n (\delta -a_j)^{m_j} - y (\delta +1) \prod_{j=1}^q (\delta -b_j+1)~~~~\text{where}~~ \delta := y \frac{d}{dy}~.$$
Making the change of variable:
 $$y=-z^{\kappa},\quad \frac{d}{dy}=\frac{-z^{1-\kappa}}{\kappa}\frac{d}{dz}, \quad \delta=\frac{z}{\kappa}\frac{d}{dz}$$
and multiplying by $\kappa^{q+1}$, we obtain that $f_{n+\kappa,0}^{0}$ is annihilated by:
$$ \Bigg\lbrack \prod_{j=0}^{\kappa -1} \left(z \frac{d}{dz} - j \right) \prod_{j=1}^n \left(z \frac{d}{dz} -\kappa a_j\right) ^{m_j} +z^{\kappa} \left(z \frac{d}{dz} +\kappa \right) \prod_{j=1}^q \left(z \frac{d}{dz} + \kappa(1-b_j)\right)  \Bigg\rbrack z~.$$
Now, we have the following commutation rule:
\begin{equation}
\forall x \in \CC, \quad \delta z^{x}= z^{x} (\delta + x)
\label{delta+x}
\end{equation}
which in particular gives $z \frac{d}{dz} z = z(z \frac{d}{dz}+1)$, and we obtain by induction that: $\prod_{j=0}^{\kappa -1} \left(z \frac{d}{dz} - j \right)=z^{\kappa}\frac{d^{\kappa}}{dz^{\kappa}}$. \\
This gives that $f_{n+\kappa,0}^{0}$ is annihilated by: 
$$ z^{\kappa} \frac{d^{\kappa}}{dz^{\kappa}} z \prod_{j=1}^n \left(z \frac{d}{dz} -\kappa a_j+1\right) ^{m_j} +z^{\kappa} \left(z \frac{d}{dz} +\kappa \right)z \prod_{j=1}^q \left(z \frac{d}{dz} + \kappa(1-b_j)+1\right).$$
Since $\left(z \frac{d}{dz} +\kappa\right)z=\left(\frac{d}{dz}z +\kappa-1\right)z=\left(\frac{d}{dz}z^{2} +(\kappa-1)z\right)$, simplifying by $-z^{\kappa}$, we conclude that $f_{n+\kappa,0}^{0}$ is indeed a solution of:
$$D=\left(z(1-\kappa)-\frac{d}{dz} z^2\right) \prod_{j=1}^q \left(z\frac{d}{dz} + \kappa (1-b_j)+1 \right) -\frac{d^{\kappa}}{dz^{\kappa}} z \prod_{i=1}^n \left(z\frac{d}{dz} - \kappa a_i +1 \right)^{m_i}.$$
\begin{flushright}
$\blacksquare$
\end{flushright}
\end{dem}

\begin{lem} \label{lemme la parenthèse = 0}
For every $s \in \CC$, and every $p,q,k \in \NN$, with $\kappa = q-p+1$, we have:
$$\kappa^{q+1}(s+k+1) - \frac{\kappa^{p} (-1)^{\kappa} (-\kappa(s+k+1))_{\kappa}}{\prod_{j=1}^{\kappa-1} \left( 1+s-\frac{j}{\kappa}+k\right)} = 0.$$
\end{lem}
\begin{dem}
Indeed, we have:
\begin{align*}
& \kappa^{q+1}(s+k+1) - \frac{\kappa^{p} (-1)^{\kappa} (-\kappa(s+k+1))_{\kappa}}{\prod_{j=1}^{\kappa-1} \left( 1+s-\frac{j}{\kappa}+k\right)} = 0 \\
&\Longleftrightarrow (-\kappa)^{\kappa} \prod_{j=0}^{\kappa-1} \left(1+s-\frac{j}{\kappa}+k\right)=(-\kappa(s+k+1))_{\kappa}\\
&\Longleftrightarrow \prod_{j=0}^{\kappa-1}(j-\kappa(1+s+k))=(-\kappa(s+k+1))_{\kappa} \hspace{2cm} \text{which is true by } (\ref{def pochhamer}).
\end{align*}
\begin{flushright}
$\blacksquare$
\end{flushright}
\end{dem}

\begin{lem}
For all $ i \in [\![1,\kappa-1]\!],$ the function $f_{n+i,0}^{0}(z)$, defined in (\ref{def g n+i}) and (\ref{def f n+i}) by $z^{i-1} \pFq{q}{q-1}{1+i/\kappa-b_1,\ldots,1+i/\kappa-b_q}{1+i/\kappa-a_1,\ldots,1+i/\kappa-a_n,1+\frac{i-1}{\kappa},\widehat{\ldots},1+\frac{i-\kappa+1}{\kappa}}{-z^{\kappa}}$, is a solution of the operator $D$.
\end{lem}
\begin{dem}
Let $ i \in [\![1,\kappa-1]\!]$; we are going to compute $ D (f_{n+i,0}^{0}(z))$. On the one hand,
\begin{align*}
&\left(z(1-\kappa)-\frac{d}{dz} z^2\right) \prod_{j=1}^q \left(z\frac{d}{dz} + \kappa (1-b_j)+1 \right)(f_{n+i,0}^{0}(z))\\
&=\left(z(1-\kappa)-\frac{d}{dz} z^2\right) \prod_{j=1}^q \left(z\frac{d}{dz} + \kappa (1-b_j)+1 \right) \\
& \qquad \qquad \left(\sum\limits_{k=0}^{+\infty} 
\frac{ \prod_{j=1}^{q} \left(1+\frac{i}{\kappa}-b_j\right)_k (-1)^{k} z^{\kappa k+i-1}}{k! \prod_{j=1}^{n}\left(1+\frac{i}{\kappa}-a_j\right)_k^{m_j} \prod_{j=1,j \neq i}^{\kappa-1} \left(1+\frac{i-j}{\kappa}\right)_k}\right)\\
&=\sum\limits_{k=0}^{+\infty} 
\frac{ \prod_{j=1}^{q} \left(1+\frac{i}{\kappa}-b_j\right)_k (-1)^{k}}{k!\prod_{j=1}^{n}\left(1+\frac{i}{\kappa}-a_j\right)_k^{m_j} \prod_{j=1,j \neq i}^{\kappa-1} \left(1+\frac{i-j}{\kappa}\right)_k} \\
&\qquad \qquad \left((1-\kappa)-\frac{d}{dz} z\right) \prod_{j=1}^q \left(\kappa (1-b_j+k)+i\right)(z^{\kappa k +i})\\
&=\sum\limits_{k=0}^{+\infty} 
\frac{ \prod_{j=1}^{q} \left(1+\frac{i}{\kappa}-b_j\right)_{k+1} (-1)^{k}}{k!\prod_{j=1}^{n}\left(1+\frac{i}{\kappa}-a_j\right)_k^{m_j} \prod_{j=1,j \neq i}^{\kappa-1} \left(1+\frac{i-j}{\kappa}\right)_k} \kappa^{q} \left((1-\kappa)-(\kappa k +i+1)\right) z^{\kappa k +i}\\
&=\sum\limits_{k=0}^{+\infty} 
\frac{ \prod_{j=1}^{q} \left(1+\frac{i}{\kappa}-b_j\right)_{k+1} (-1)^{k+1}}{k!\prod_{j=1}^{n}\left(1+\frac{i}{\kappa}-a_j\right)_k^{m_j} \prod_{j=1,j \neq i}^{\kappa-1} \left(1+\frac{i-j}{\kappa}\right)_k} \kappa^{q+1} \left(1+k+\frac{i}{\kappa}\right) z^{\kappa k +i}
\end{align*}
and on the other hand, using (\ref{lien derivée pochhammer}), we have:
\begin{align*}
&\frac{d^{\kappa}}{dz^{\kappa}} z \prod_{j=1}^n \left(z\frac{d}{dz} - \kappa a_j +1 \right)^{m_j}(f_{n+i,0}^{0}(z))\\
&=\frac{d^{\kappa}}{dz^{\kappa}} z \prod_{j=1}^n \left(z\frac{d}{dz} - \kappa a_j +1 \right)^{m_j} \left(\sum\limits_{k=0}^{+\infty} \frac{ \prod_{j=1}^{q} \left(1+\frac{i}{\kappa}-b_j\right)_k (-1)^{k} z^{\kappa k+i-1}}{k!\prod_{j=1}^{n}\left(1+\frac{i}{\kappa}-a_j\right)_k^{m_j} \prod_{j=1,j \neq i}^{\kappa-1} \left(1+\frac{i-j}{\kappa}\right)_k}\right)\\
&=\sum\limits_{k=0}^{+\infty} \frac{ \prod_{j=1}^{q} \left(1+\frac{i}{\kappa}-b_j\right)_k (-1)^{k}}{k!\prod_{j=1}^{n}\left(1+\frac{i}{\kappa}-a_j\right)_k^{m_j} \prod_{j=1,j \neq i}^{\kappa-1} \left(1+\frac{i-j}{\kappa}\right)_k}\prod_{j=1}^n \left(\kappa (k-a_j)+i\right)^{m_j}\frac{d^{\kappa}}{dz^{\kappa}} (z^{\kappa k +i})\\
&= \sum\limits_{k=0}^{+\infty} \frac{ \prod_{j=1}^{q} \left(1+\frac{i}{\kappa}-b_j\right)_k (-1)^{k}}{k!\prod_{j=1}^{n}\left(1+\frac{i}{\kappa}-a_j\right)_k^{m_j} \prod_{j=1,j \neq i}^{\kappa-1} \left(1+\frac{i-j}{\kappa}\right)_k} \\
&\qquad \qquad \prod_{j=1}^n \left(\kappa (k-a_j)+i\right)^{m_j} (-1)^{\kappa} (-(\kappa k +i))_{\kappa} z^{\kappa k +i-\kappa}
\end{align*}
whose term $k=0$ is equal to 
$$\prod_{j=1}^n \left(-\kappa a_j+i\right)^{m_j} (-1)^{\kappa} (-i)_{\kappa} z^{i-\kappa}=0 \quad \text{since} \quad (-i)_{\kappa}=0.$$
This gives, after a change of variable $k \to k-1$:
\begin{align*}
&\frac{d^{\kappa}}{dz^{\kappa}} z \prod_{j=1}^n \left(z\frac{d}{dz} - \kappa a_j +1 \right)^{m_j}(f_{n+i,0}^{0}(z))\\
=&\sum\limits_{k=0}^{+\infty} \frac{ \prod_{j=1}^{q} \left(1+\frac{i}{\kappa}-b_j\right)_{k+1} (-1)^{k+1} \kappa^{p} (-1)^{\kappa} (-(\kappa(k+1)+i))_{\kappa}}{(k+1)!\prod_{j=1}^{n}\left(1+\frac{i}{\kappa}-a_j\right)_{k} ^{m_j} \prod_{j=1,j \neq i}^{\kappa-1} \left(1+\frac{i-j}{\kappa}\right)_{k+1} } z^{\kappa k +i}.\\
\end{align*}
Finally, we obtain:
\begin{align*}
&D (f_{n+i,0}^{0}(z))\\
&=\sum\limits_{k=0}^{+\infty} 
\frac{ \prod_{j=1}^{q} \left(1+\frac{i}{\kappa}-b_j\right)_{k+1} (-1)^{k+1}}{k!\prod_{j=1}^{n}\left(1+\frac{i}{\kappa}-a_j\right)_k^{m_j} \prod_{j=1,j \neq i}^{\kappa-1} \left(1+\frac{i-j}{\kappa}\right)_k} \kappa^{q+1} \left(1+k+\frac{i}{\kappa}\right) z^{\kappa k +i}\\
&\qquad -\sum\limits_{k=0}^{+\infty} \frac{ \prod_{j=1}^{q} \left(1+\frac{i}{\kappa}-b_j\right)_{k+1} (-1)^{k+1} \kappa^{p} (-1)^{\kappa} (-(\kappa (k+1)+i))_{\kappa}}{(k+1)!\prod_{j=1}^{n}\left(1+\frac{i}{\kappa}-a_j\right)_{k} ^{m_j} \prod_{j=1,j \neq i}^{\kappa-1} \left(1+\frac{i-j}{\kappa}\right)_{k+1} } z^{\kappa k +i}\\
&=\sum\limits_{k=0}^{+\infty} \frac{ \prod_{j=1}^{q} \left(1+\frac{i}{\kappa}-b_j\right)_{k+1} (-1)^{k+1} z^{\kappa k +i}}{k!\prod_{j=1}^{n}\left(1+\frac{i}{\kappa}-a_j\right)_{k} ^{m_j} \prod_{j=1,j \neq i}^{\kappa-1} \left(1+\frac{i-j}{\kappa}\right)_{k}}\\
& \qquad \qquad \left(\kappa^{q+1} \left(1+k+\frac{i}{\kappa}\right) -\frac{\kappa^{p} (-1)^{\kappa} (-\kappa k-\kappa-i)_{\kappa}}{\prod_{j=1}^{\kappa-1} \left(1+\frac{i-j}{\kappa}+k\right)}\right).\\
\end{align*}
By Lemma \ref{lemme la parenthèse = 0} applied to $s=\frac{i}{\kappa}$, we obtain $D (f_{n+i,0}^{0}(z))=0$.
\begin{flushright}
$\blacksquare$
\end{flushright}
\end{dem}

\begin{lem}
\label{lem autre ecriture de f i u}
For every $ i \in [\![1,n]\!], \w \in [\![0,m_i-1]\!],$ there exists a constant $C_{i,\w}$ independent of $z$ such that:
\begin{equation*}
f_{i,\w}^{0}(z)\!=\! C_{i,\w}\frac{d^{\w}}{ds^{\w}}\!\Bigg(\! \frac{\Gamma(s) \prod_{j=1,j \neq i}^{n} \Gamma(a_j-s)^{m_j} \Gamma(1+s-a_i)^{m_i}\prod_{j=1}^{\kappa}\left(\frac{j}{\kappa}-s\right)}{\prod_{j=1}^{q} \Gamma(b_j-s)} f(s,z)\!\! \Bigg)\! \Bigg|_{s=a_i}
\end{equation*}
with:
\begin{equation}
f(s,z):=z^{\kappa s-1} \pFq{q+2}{q+1}{1,s,1+s-b_1,\ldots,1+s-b_q}{1+s-a_1,\ldots,1+s-a_n,1+s-\frac{1}{\kappa}\ldots,1+s-\frac{\kappa}{\kappa}}{-z^{\kappa}}\! .
\label{def fs}
\end{equation}
\end{lem}
\begin{rem}
This lemma is at the origin of the intuition that leads to the statement of Lemma \ref{lem base de sol de T}.
\end{rem}

\begin{dem} We set:
\begin{align*}
D(a_i,z)\! :=\!\frac{d^{\w}}{ds^{\w}}\Bigg(\!\frac{\Gamma(s) \prod_{j=1,j \neq i}^{n} \Gamma(a_j-s)^{m_j} \Gamma(1+s-a_i)^{m_i}\prod_{j=1}^{\kappa}\left(\frac{j}{\kappa}-s\right)}{\prod_{j=1}^{q} \Gamma(b_j-s)} f(s,z)\!\!\Bigg)\Bigg|_{s=a_i}\!\!\!.
\end{align*}
Expanding $f(s,z)$, then using (\ref{Gamma(y)/Gamma(y-n)=}) and (\ref{def pochhamer avec gamma}), we have:
\begin{align*}
&D(a_i,z):=\frac{d^{\w}}{ds^{\w}}\Bigg(z^{\kappa s-1} \sum\limits_{k=0}^{+\infty} \Gamma(s+k) \frac{\Gamma(1+s-a_i)^{m_i}}{(1+s-a_i)_k^{m_i}} \prod_{j=1,j \neq i}^{n} \frac{\Gamma(a_j-s)^{m_j}}{(1+s-a_j)_k^{m_j}}\\
& \hspace{+3cm} \prod_{j=1}^{\kappa} \frac{\Gamma\left(\frac{j}{\kappa}-s\right)}{\left(1+s-\frac{j}{\kappa}\right)_k}\prod_{j=1}^{q} \frac{(1+s-b_j)_k}{\Gamma(b_j-s)} (-z^{\kappa})^{k} \Bigg)\Bigg|_{s=a_i}\\
&=\frac{d^{\w}}{ds^{\w}}\Bigg(z^{\kappa s-1} \sum\limits_{k=0}^{+\infty} \frac{\Gamma(s+k)\prod_{j=1,j \neq i}^{n} \Gamma(a_j-s-k)^{m_j} \prod_{j=1}^{\kappa} \Gamma\left(\frac{j}{\kappa}-s-k\right)}{\Gamma(1+s-a_i+k)^{m_i} \prod_{j=1}^{q} \Gamma(b_j-s-k)} \\
& \hspace{5cm} (-1)^{k m_i}z^{k \kappa}\Bigg)\Bigg|_{s=a_i}.
\end{align*}
Then, by the Leibniz rule and (\ref{bell lien derive n ième}), we obtain:
\begin{align*}
&D(a_i,z)= \sum_{\ell=0}^{\w} {\w \choose \ell} (\kappa \log(z))^\ell z^{\kappa a_i-1} \\
&\quad \sum\limits_{k=0}^{+\infty} \frac{\Gamma(a_i+k)\prod_{j=1,j \neq i}^{n} \Gamma(a_j-a_i-k)^{m_j} \prod_{j=1}^{\kappa} \Gamma\left(\frac{j}{\kappa}-a_i-k\right)}{\Gamma(1+k)^{m_i} \prod_{j=1}^{q} \Gamma(b_j-a_i-k)}\\
&\quad (-1)^{k m_i}z^{k \kappa} B_{\w-\ell}\left((-1)^1 S^{0}(-a_i-k), \dots,(-1)^{\w-\ell} S^{\w-\ell-1}(-a_i-k)\right).
\end{align*}
This allows us to conclude with the help of (\ref{def pochhamer avec gamma}), (\ref{Gamma(y)/Gamma(y-n)=}), (\ref{bell alpha^n Bn }), (\ref{def g i}) and (\ref{def f i}). Indeed, we have:
\begin{align*}
&D(a_i,z)=
z^{\kappa a_i-1} \w! (-1)^{\w} \sum_{\ell=0}^{\w} \frac{(-\kappa \log(z))^\ell}{\ell!(\w-\ell)!} \sum\limits_{k=0}^{+\infty} \frac{\Gamma(a_i)(a_i)_k}{k!^{m_i}} \prod_{j=1,j \neq i}^{n} \frac{\Gamma(a_j-a_i)^{m_j}}{(1+a_i-a_j)_k^{m_j}} \\
&\prod_{j=1}^{\kappa} \frac{\Gamma\left(\frac{j}{\kappa}-a_i\right)}{\left(1+a_i-\frac{j}{\kappa}\right)_k}\prod_{j=1}^{q}  \frac{(1+a_i-b_j)_k}{\Gamma(b_j-a_i)} (-z^{\kappa})^{k} B_{\w-\ell}\left(S^{0}(-a_i-k), \dots, S^{\w-\ell-1}(-a_i-k)\right)\\
& \hspace{1.7cm} = C_{i,\w}^{-1}~f_{i,\w}^{0}(z)
\end{align*}
where we have set:
$$C_{i,\w}^{-1}=\frac{\w! (-1)^{\w}\Gamma(a_i)\prod_{j=1,j \neq i}^{n} \Gamma(a_j-a_i)^{m_j} \prod_{j=1}^{\kappa} \Gamma\left(\frac{j}{\kappa}-a_i\right)}{(-\kappa)^{m_i-1-\w}\prod_{j=1}^{q} \Gamma(b_j-a_i)}.$$
\begin{flushright}
$\blacksquare$
\end{flushright}
\end{dem}

\begin{lem}
\label{lem f i u sol de D}
For every $ i \in [\![1,n]\!]$ and for every $\w \in [\![0,m_i-1]\!]$ the function $f_{i,\w}^{0}$, defined in (\ref{def f i}), is a solution of the operator $D$.
\end{lem}
\begin{dem}
Let $ i \in [\![1,n]\!]$ and $\w \in [\![0,m_i-1]\!]$. By the previous lemma, it suffices to show that:
$$ \frac{d^{\w}}{ds^{\w}}\Bigg(\frac{\Gamma(s) \prod_{j=1,j \neq i}^{n} \Gamma(a_j-s)^{m_j} \Gamma(1+s-a_i)^{m_i}\prod_{j=1}^{\kappa}\left(\frac{j}{\kappa}-s\right)}{\prod_{j=1}^{q} \Gamma(b_j-s)} D (f(s,z))\Bigg)\Bigg|_{s=a_i}=0.$$
Let us compute $ D (f(s,z))$ using (\ref{opérateur D}) and (\ref{def fs}). On the one hand,
\begin{align*}
&\left(z(1-\kappa)-\frac{d}{dz} z^2\right) \prod_{j=1}^q \left(z\frac{d}{dz} + \kappa (1-b_j)+1 \right)(f(s,z))\\
&=\left(z(1-\kappa)-\frac{d}{dz} z^2\right) \prod_{j=1}^q \left(z\frac{d}{dz} + \kappa (1-b_j)+1 \right) \\
& \qquad \qquad \left(\sum\limits_{k=0}^{+\infty} \frac{ \prod_{j=1}^{q} (1+s-b_j)_k (-1)^{k} z^{\kappa(s+k)-1}}{\prod_{j=1}^{n}(1+s-a_j)_k^{m_j} \prod_{j=1}^{\kappa-1} \left(1+s-\frac{j}{\kappa}\right)_k}\right)\\
&=\sum\limits_{k=0}^{+\infty} \frac{\prod_{j=1}^{q} (1+s-b_j)_k (-1)^{k}}{\prod_{j=1}^{n}(1+s-a_j)_k^{m_j} \prod_{j=1}^{\kappa-1} \left(1+s-\frac{j}{\kappa}\right)_k} \\
& \qquad \qquad \left(z(1-\kappa)-\frac{d}{dz} z^2\right) \prod_{j=1}^q \left(\kappa (1+s-b_j+k)\right)(z^{\kappa(s+k)-1})\\
&=\sum\limits_{k=0}^{+\infty} \frac{ \prod_{j=1}^{q} (1+s-b_j)_{k+1} (-1)^{k}}{\prod_{j=1}^{n}(1+s-a_j)_k^{m_j} \prod_{j=1}^{\kappa-1} \left(1+s-\frac{j}{\kappa}\right)_k} \left((1-\kappa)-\frac{d}{dz} z\right) \kappa^q (z^{\kappa(s+k)})\\
&=\sum\limits_{k=0}^{+\infty} \frac{\prod_{j=1}^{q} (1+s-b_j)_{k+1} (-1)^{k}}{\prod_{j=1}^{n}(1+s-a_j)_k^{m_j} \prod_{j=1}^{\kappa-1} \left(1+s-\frac{j}{\kappa}\right)_k} \kappa^q \left((1-\kappa)-\kappa(s+k)-1\right) z^{\kappa(s+k)}\\
&=\sum\limits_{k=0}^{+\infty} \frac{\prod_{j=1}^{q} (1+s-b_j)_{k+1} (-1)^{k+1}}{\prod_{j=1}^{n}(1+s-a_j)_k^{m_j} \prod_{j=1}^{\kappa-1} \left(1+s-\frac{j}{\kappa}\right)_k} \kappa^{q+1}(s+k+1)z^{\kappa(s+k)}
\end{align*}
and on the other hand, using (\ref{lien derivée pochhammer}) and making a change of variable $k \to k-1$, after isolating the term at $k=0$, we have:
\begin{align*}
&\frac{d^{\kappa}}{dz^{\kappa}} z \prod_{j=1}^n \left(z\frac{d}{dz} - \kappa a_j +1 \right)^{m_j}(f(s,z))\\
=&\frac{d^{\kappa}}{dz^{\kappa}} z \prod_{j=1}^n \left(z\frac{d}{dz} - \kappa a_j +1 \right)^{m_j} \left(\sum\limits_{k=0}^{+\infty} \frac{\prod_{j=1}^{q} (1+s-b_j)_k (-1)^{k} z^{\kappa(s+k)-1}}{\prod_{j=1}^{n}(1+s-a_j)_k^{m_j} \prod_{j=1}^{\kappa-1} \left(1+s-\frac{j}{\kappa}\right)_k} \right)\\
=&\sum\limits_{k=0}^{+\infty} \frac{ \prod_{j=1}^{q} (1+s-b_j)_k (-1)^{k}}{\prod_{j=1}^{n}(1+s-a_j)_k^{m_j} \prod_{j=1}^{\kappa-1} \left(1+s-\frac{j}{\kappa}\right)_k} \frac{d^{\kappa}}{dz^{\kappa}} z \prod_{j=1}^n \left(\kappa (s+k-a_j)\right)^{m_j} (z^{\kappa(s+k)-1})\\
=& \sum\limits_{k=0}^{+\infty} \frac{\prod_{j=1}^{q} (1+s-b_j)_k (-1)^{k} \prod_{j=1}^n (s+k-a_j)^{m_j}}{\prod_{j=1}^{n}(1+s-a_j)_k^{m_j} \prod_{j=1}^{\kappa-1} \left(1+s-\frac{j}{\kappa}\right)_k} \kappa^{p} (-1)^{\kappa} (-\kappa(s+k))_{\kappa} z^{\kappa(s+k-1)}\\
=& \kappa^{p} (-1)^{\kappa} (-\kappa s)_{\kappa} z^{\kappa(s-1)}\prod_{j=1}^n (s-a_j)^{m_j} ~~~~ +\\
& \sum\limits_{k=0}^{+\infty} \frac{\prod_{j=1}^{q} (1+s-b_j)_{k+1} (-1)^{k+1}\kappa^{p} (-1)^{\kappa} (-\kappa(s+k+1))_{\kappa}}{\prod_{j=1}^{n}(1+s-a_j)_{k}^{m_j} \prod_{j=1}^{\kappa-1} \left(1+s-\frac{j}{\kappa}\right)_{k+1}} z^{\kappa(s+k)}\\
\end{align*}
We therefore obtain:
\begin{align*}
D (f(s,z))= & -\kappa^{p}(-1)^{\kappa} (-\kappa s)_{\kappa} z^{\kappa(s-1)}\prod_{j=1}^n (s-a_j)^{m_j}\\
& \quad+ \sum\limits_{k=0}^{+\infty} \frac{\prod_{j=1}^{q} (1+s-b_j)_{k+1} (-1)^{k+1} z^{\kappa(s+k)}}{\prod_{j=1}^{n}(1+s-a_j)_k^{m_j} \prod_{j=1}^{\kappa-1} \left(1+s-\frac{j}{\kappa}\right)_k} \\
&\qquad \left(\kappa^{q+1}(s+k+1) - \frac{\kappa^{p} (-1)^{\kappa} (-\kappa(s+k+1))_{\kappa}}{\prod_{j=1}^{\kappa-1} \left(1+s-\frac{j}{\kappa}+k\right)} \right)\\
= & -\kappa^{p}(-1)^{\kappa} (-\kappa s)_{\kappa} z^{\kappa(s-1)}\prod_{j=1}^n (s-a_j)^{m_j} \quad \text{ by Lemma} ~ \ref{lemme la parenthèse = 0}.
\end{align*}
Finally, we have:
\begin{align*}
&\frac{d^{\w}}{ds^{\w}}\Bigg(\frac{\Gamma(s) \prod_{j=1,j \neq i}^{n} \Gamma(a_j-s)^{m_j} \Gamma(1+s-a_i)^{m_i}\prod_{j=1}^{\kappa}\left(\frac{j}{\kappa}-s\right)}{\prod_{j=1}^{q} \Gamma(b_j-s)} D (f(s,z))\Bigg)\Bigg|_{s=a_i}\\
&=\frac{d^{\w}}{ds^{\w}}\Bigg((s-a_i)^{m_i} \frac{\Gamma(s) \prod_{j=1}^{\kappa}\left(\frac{j}{\kappa}-s\right) \prod_{j=1,j \neq i}^{n} \Gamma(a_j-s)^{m_j} (s-a_j)^{m_j}}{\prod_{j=1}^{q} \Gamma(b_j-s)} \\
& \hspace{3cm}\Gamma(1+s-a_i)^{m_i} \kappa^{p}(-1)^{\kappa+1}(-\kappa s)_{\kappa} z^{\kappa(s-1)} \Bigg)\Bigg|_{s=a_i}\\
&=0
\end{align*}
by the Leibniz rule, because $\w<m_i$, hence $\forall \ell \in [\![0,\w]\!],\frac{d^{\ell}}{ds^{\ell}}\Big((s-a_i)^{m_i}\Big)\Big|_{s=a_i}=0$. 
\begin{flushright}
$\blacksquare$
\end{flushright}
\end{dem}

\section{Step 3: Computation of $h^{0}$}

In this section, we determine two equivalent expressions for the function $h^{0}$ that appears in (\ref{thm applique h0 h1 def}): one more compact using $(m_i-1)$-th derivatives, the other more practical (since it gives a basis of formal solutions at infinity) using complete Bell polynomials. Both expressions are determined by computation using the formulas given in Theorem \ref{thm DA Rivoal Fischler} of Fischler-Rivoal.

\subsection{A first expression for $h^{0}$}

In this subsection, we explicitly determine a first expression for the function $h^{0}(z)$ (defined in (\ref{thm E_dev avec lambda def h})), using the properties of complete Bell polynomials ((\ref{bell alpha^n Bn }) to (\ref{bell lien derive n ième})).

\begin{lem}
For $\theta = -\frac{2\pi\dd}{\kappa}-\theta_0$, with
$\dd\in\ZZ$ and $|\theta_0|<\frac{\pi}{\kappa}$
(see Remark \ref{rem passage de C à W theta}), the function
$h^{0}(z)$ has the following explicit expression:
\begin{align}
h^{0}(z)&=-1+\frac{\prod_{j=1}^{q}\Gamma(b_{j})}{\prod_{j=1}^{n}\Gamma(a_{j})^{m_j}}\sum_{i = 1}^{n} \frac{(-1)^{m_i-1}}{(m_i-1)!}\nonumber\\
& \frac{d^{m_i-1}}{ds^{m_i-1}} \Bigg(\sigma^{-\dd\kappa s} z^{\kappa s}\kappa^{\kappa s}\frac{\Gamma(s) \prod_{j=1,j\neq i }^{n} \Gamma(a_j-s)^{m_j} \Gamma(s-a_i+1)^{m_i}}{\prod_{j=1}^{q} \Gamma(b_j-s)} \nonumber \\
&\pFq{q+2}{p}{1,s,1+s-b_1,\ldots,1+s-b_q}{1+s-a_1,\ldots,1+s-a_n}{-(-\kappa z)^{\kappa}} \Bigg)\Bigg|_{s=a_i}. \label{h0 explicite} 
\end{align}
\end{lem}

\begin{dem}
We begin by expressing the $t_{i}^{0}$ and the $\eta_{j,k}^{0}$ that appear in ($\ref{f_k = base}$) and ($\ref{def eta DA}$).\\
By (\ref{def f n+i}), (\ref{def f n+K}) and (\ref{def f i}), we have:
\begin{align}
\forall i \in [\![1,\kappa-1]\!]&, \quad t_{n+i}^{0}:=i-1 \\
& ~ \quad t_{n+\kappa}^{0}:=-1\label{calcul t n+K=-1}\\
\forall i \in [\![1,n]\!]~&, \quad t_{i}^{0}:=\kappa a_{i}-1. \label{calcul t i = K ai -1}
\end{align}
Hence $t_{n+i}^{0} \in \NN$ for all $i \in [\![1,\kappa-1]\!]$, so that Remark \ref{rem eta=y=0 si t dans N} yields:
\begin{align}
&\eta_{n+i,0}^{0}(z)=0. \label{calcul eta n+i =0}
\end{align}
Moreover, denoting by $\circledast$ the Hadamard product (as in (\ref{def eta DA})), we have:
\begin{align}
&\eta_{n+\kappa,0}^{0}(z)=(y_{-1,0} \circledast g_{n+\kappa,0}^{0})(z)\nonumber\\
&=\sum\limits_{k=0}^{+\infty} \left( \frac{\Gamma(1-\{y\})}{\Gamma(-y-k)}\right) \Bigg|_{y=-1} \hspace{-1cm} z^{k} \circledast \sum_{k=0}^{+\infty} \frac{\prod_{j=1}^{q}(1-b_j)_{k}}{\prod_{j=1}^{n}(1-a_j)_{k}^{m_j}\prod_{j=1}^{\kappa-1}(1-\frac{j}{\kappa})_{k}}(-z^{\kappa})^{k} && ~~ \text{ by } (\ref{def g n+K}) \nonumber\\
&=\sum\limits_{k=0}^{+\infty} \frac{\Gamma(1-\{-1\})}{\Gamma(1-\kappa k)}\frac{\prod_{j=1}^{q}(1-b_j)_{k}}{\prod_{j=1}^{n}(1-a_j)_{k}^{m_j}\prod_{j=1}^{\kappa-1}(1-\frac{j}{\kappa})_{k}}(-z^{\kappa})^{k}\nonumber\\
&=1. \label{calcul eta n+K =1}
\end{align}
Besides, for all $i \in [\![1,n]\!]$ and for all $\w \in [\![0,m_i-1]\!]$, we have:
\begin{align}
&\eta_{i,\w}^{0}(z)=\sum\limits_{m=0}^{\w} (y_{\kappa a_{i}-1,m} \circledast g_{i,\w-m}^{0})(z)\nonumber\\
&=\sum\limits_{m=0}^{\w} \sum\limits_{k=0}^{+\infty} \frac{1}{m!} \frac{d^{m}}{dy^{m}} \left( \frac{\Gamma(1-\{y\})}{\Gamma(-y-k)}\right) \Bigg|_{y=\kappa a_{i}-1} z^{k} ~~ \circledast  \nonumber\\
& \hspace{1.5cm} \sum_{k=0}^{+\infty}\frac{(a_i)_k \prod_{j=1}^{q} (1+a_i-b_j)_k (-\kappa)^{m_i-1-\w+m} }{(k!)^{m_i} \prod_{j=1,j \neq i}^{n} (1-a_j+a_i)^{m_j}_k \prod_{j=1}^{\kappa} (1-j/\kappa +a_i)_k (\w-m)!} \nonumber\\
& \hspace{1.5cm} B_{\w-m}\left(S^{0}(-a_i-k), \dots, S^{\w-m-1}(-a_i-k)\right) (-z^{\kappa})^{k} && \text{ by } (\ref{def g i}). \nonumber
\end{align}
Now, by (\ref{bell lien derive n ième}), we have:
\begin{align*}
\frac{d^{m}}{dy^{m}} \left(\frac{\Gamma(1-\{y\})}{\Gamma(-y-k)}\right)=\left(\frac{\Gamma(1-\{y\})}{\Gamma(-y-k)}\right) B_{m}\left(\uu_{k}^{0}(y), \uu_{k}^{1}(y), \ldots, \uu_{k}^{m-1}(y)\right)
\end{align*}
where:
\begin{align}
\uu_{k}^{0}(y)&=-\psi(1-\{y\})+\psi(-y-k) \label{valeur u_0}\\
\text{and} \quad \forall \ell \geq 1, ~ \uu_{k}^{\ell}(y)&=-(-1)^{\ell}\psi_{\ell}(1-\{y\})+(-1)^{\ell}\psi_{\ell}(-y-k).\label{valeur u_l}
\end{align}
We deduce
\begin{align}
&\eta_{i,\w}^{0}(z)= \sum\limits_{m=0}^{\w} \sum\limits_{k=0}^{+\infty} \frac{\Gamma(1-\{\kappa a_{i}\})}{\Gamma(1-\kappa a_{i}-\kappa k)} B_{m}\left(\uu_{\kappa k}^{0}(\kappa a_{i}-1),\ldots,\uu_{\kappa k}^{m-1}(\kappa a_{i}-1)\right) \nonumber\\
& \hspace{1.5cm} \frac{(a_i)_k \prod_{j=1}^{q} (1+a_i-b_j)_k (-\kappa)^{m_i-1-\w+m} }{(k!)^{m_i} \prod_{j=1,j \neq i}^{n} (1-a_j+a_i)^{m_j}_k \prod_{j=1}^{\kappa} (1-j/\kappa +a_i)_k m!(\w-m)!} \nonumber\\
& \hspace{1.5cm} B_{\w-m}\left(S^{0}(-a_i-k), \dots, S^{\w-m-1}(-a_i-k)\right) (-z^{\kappa})^{k} \nonumber\\
&= \sum\limits_{k=0}^{+\infty} \frac{\Gamma(1-\{\kappa a_{i}\})}{\Gamma(1-\kappa (a_{i}+ k))} \frac{(a_i)_k \prod_{j=1}^{q} (1+a_i-b_j)_k (-\kappa)^{m_i-1-\w} (-z^{\kappa})^{k}}{(k!)^{m_i} \prod_{j=1,j \neq i}^{n} (1-a_j+a_i)^{m_j}_k \prod_{j=1}^{\kappa} (1-j/\kappa +a_i)_k w!} \nonumber\\
&\quad \sum\limits_{m=0}^{\w} {\w \choose m}(-\kappa)^{m} B_{m}\left(\uu_{\kappa k}^{0}(\kappa a_{i}-1),\ldots,\uu_{\kappa k}^{m-1}(\kappa a_{i}-1)\right) \nonumber \\
&\hspace{3cm} B_{\w-m}\left(S^{0}(-a_i-k), \dots, S^{\w-m-1}(-a_i-k)\right) \nonumber\\
&= \sum\limits_{k=0}^{+\infty} \frac{\Gamma(1-\{\kappa a_{i}\})}{\Gamma(1-\kappa(a_{i}+k))} \frac{(a_i)_k \prod_{j=1}^{q} (1+a_i-b_j)_k (-\kappa)^{m_i-1-\w} (-z^{\kappa})^{k}}{(k!)^{m_i} \prod_{j=1,j \neq i}^{n} (1-a_j+a_i)^{m_j}_k \prod_{j=1}^{\kappa} (1-j/\kappa +a_i)_k \w!} \nonumber\\
& \quad B_{\w}\Big((-\kappa)^{1}\uu_{\kappa k}^{0}(\kappa a_{i}-1)+S^{0}(-a_i-k),\ldots, \qquad \text{ by } (\ref{bell alpha^n Bn }), (\ref{bell xi + yi somme})\nonumber \\
&\hspace{2cm} (-\kappa)^{\w} \uu_{\kappa k}^{\w-1}(\kappa a_{i}-1)+S^{\w-1}(-a_i-k)\Big) \nonumber\\
&=\frac{\Gamma(1-\{\kappa a_{i}\})(-\kappa)^{m_i-1-\w}}{\Gamma(1-\kappa a_{i})} \sum\limits_{k=0}^{+\infty} \frac{(a_i)_k \prod_{j=1}^{q} (1+a_i-b_j)_k}{(k!)^{m_i} \prod_{j=1,j \neq i}^{n} (1-a_j+a_i)^{m_j}_k \w!}(-(-\kappa z)^{\kappa})^{k} \label{valeur eta a_i}\\
& B_{\w}\left((-\kappa)^{1}\uu_{\kappa k}^{0}(\kappa a_{i}-1)+S^{0}(-a_i-k),\ldots,(-\kappa)^{\w} \uu_{\kappa k}^{\w-1}(\kappa a_{i}-1)+S^{\w-1}(-a_i-k)\right) \nonumber
\end{align}
by (\ref{Gamma(1-Ky)/Gamma(1-K(y+n))=}). We have finished computing the $\eta_{j,k}^{0}$ explicitly. 
\bigskip

Using (\ref{thm E_dev avec lambda def h}), we now compute the function $h^{0}$ explicitly. Notice that the coefficients $\omega^{0}_{j,k}$ that appear in (\ref{g = base DA}) and (\ref{thm E_dev avec lambda def h}) are the $\omega^{0}_{i,\w}(\dd)$ of (\ref{g(d)}). Accordingly, we have:
\begin{equation}
h^{0}(z)\!=\!\sum_{i = 1}^{n}\sum_{\w=0}^{m_i-1}
\omega^{0}_{i,\w}(\dd) \, z^{t^{0}_i + 1}\!\sum_{s = 0}^{m_i-1}\lambda_{t^{0}_i, s}(z) \eta^{0}_{i, m_i-1-s}(z)+\!\sum_{i=n+1}^{n+\kappa}\omega^{0}_{i,0}(\dd) \, z^{t^{0}_i + 1}\lambda_{t^{0}_i, 0}(z) \eta^{0}_{i,0}(z).
\label{h 0 première expression}
\end{equation}
Now, on the one hand, by (\ref{calcul eta n+i =0}) and (\ref{calcul eta n+K =1}) then by (\ref{def omega n+K}) and (\ref{calcul t n+K=-1}) and finally by (\ref{Valeur particulière lambda}), we have:
\begin{align}
\sum_{i=n+1}^{n+\kappa}\sum_{\w=0}^{m_i-1} \omega^{0}_{i,0}(\dd) \, z^{t^{0}_i + 1} \lambda_{t^{0}_i, 0}(z) \eta^{0}_{i,0}(z)&=\omega^{0}_{n+\kappa,0}(\dd) \, z^{t^{0}_{n+\kappa} + 1} \lambda_{t^{0}_{n+\kappa}, 0}(z)=-\lambda_{-1, 0}(z) \nonumber\\
&=-\widehat{\Gamma}(1-\{-1\})=-1.
\label{simplification somme eta}
\end{align}
On the other hand, by (\ref{bell lien derive n ième}), we have:
\begin{equation}
\widehat{\Gamma}^{(s - \ell)}(z) = \widehat{\Gamma}(z) B_{s-\ell}\left(-\psi(z),\ldots,-\psi_{s-\ell-1}(z)\right)
\label{derivé gamma chapeau s-l ième}
\end{equation}
then, by (\ref{def lambda dans DA}), (\ref{derivé gamma chapeau s-l ième}), (\ref{calcul t i = K ai -1}) and (\ref{valeur eta a_i}), we have:
\begin{align*}
&\quad \sum_{s = 0}^{\w} \lambda_{t^{0}_i, s}(z) \eta^{0}_{i, \w-s}(z) \\
&=\sum_{s = 0}^{\w} \sum_{\ell=0}^{s} \frac{(-1)^{s - \ell}}{(s - \ell)!} \widehat{\Gamma}(1 - \{\kappa a_{i}\}) B_{s-\ell}\left(-\psi(1 - \{\kappa a_{i}\}),\ldots,-\psi_{s-\ell-1}(1 - \{\kappa a_{i}\})\right) \\
&\quad \frac{(\log(z))^{\ell}}{\ell!} \frac{\Gamma(1-\{\kappa a_{i}\})(-\kappa)^{m_i-1-\w+s}}{\Gamma(1-\kappa a_{i})} \sum\limits_{k=0}^{+\infty} \frac{(a_i)_k \prod_{j=1}^{q} (1+a_i-b_j)_k}{(k!)^{m_i} \prod_{j=1,j \neq i}^{n} (1-a_j+a_i)^{m_j}_k (\w-s)!}\\
&\quad (-(-\kappa z)^{\kappa})^{k} B_{\w-s}\Big((-\kappa)^{1}\uu_{\kappa k}^{0}(\kappa a_{i}-1)+S^{0}(-a_i-k),\ldots,\\
&\hspace{4.2cm} (-\kappa)^{\w-s} \uu_{\kappa k}^{\w-s-1}(\kappa a_{i}-1)+S^{\w-s-1}(-a_i-k)\Big).
\end{align*}
Permuting the two first sums $\sum\limits_{s = 0}^{\w} \sum\limits_{\ell=0}^{s} = \sum\limits_{\ell = 0}^{\w} \sum\limits_{s=\ell}^{\w}$ and making a change of variable $s \to s-\ell$, we obtain:
\begin{align}
&\sum_{s = 0}^{\w} \lambda_{t^{0}_i, s}(z) \eta^{0}_{i, \w-s}(z) \nonumber\\
=&\sum_{\ell = 0}^{\w} \sum_{s=0}^{\w-\ell} \frac{(-1)^{s}}{s!} B_{s}\left(-\psi(1 - \{\kappa a_{i}\}),\ldots,-\psi_{s-1}(1 - \{\kappa a_{i}\})\right) \frac{(\log(z))^{\ell}}{\ell!} \nonumber\\
&\frac{(-\kappa)^{m_i-1-\w+s+\ell}}{\Gamma(1-\kappa a_{i})} \sum\limits_{k=0}^{+\infty} \frac{(a_i)_k \prod_{j=1}^{q} (1+a_i-b_j)_k}{(k!)^{m_i} \prod_{j=1,j \neq i}^{n} (1-a_j+a_i)^{m_j}_k (\w-s-\ell)!}(-(-\kappa z)^{\kappa})^{k} \nonumber\\
& B_{\w-s-\ell}\Big((-\kappa)^{1}\uu_{\kappa k}^{0}(\kappa a_{i}-1)+S^{0}(-a_i-k),\ldots,\nonumber\\
& \hspace{2cm} (-\kappa)^{\w-s-\ell} \uu_{\kappa k}^{\w-s-\ell-1}(\kappa a_{i}-1)+S^{\w-s-\ell-1}(-a_i-k)\Big)\nonumber \\
=&\frac{(-\kappa)^{m_i-1-\w}}{\Gamma(1-\kappa a_{i})} \sum_{\ell = 0}^{\w} \frac{(-\kappa\log(z))^{\ell}}{\ell!(\w-\ell)!} \sum\limits_{k=0}^{+\infty} \frac{(a_i)_k \prod_{j=1}^{q} (1+a_i-b_j)_k}{(k!)^{m_i} \prod_{j=1,j \neq i}^{n} (1-a_j+a_i)^{m_j}_k}(-(-\kappa z)^{\kappa})^{k} \nonumber\\
&\sum_{s=0}^{\w-\ell}{\w-\ell \choose s} \kappa^{s} B_{s}\left(-\psi(1 - \{\kappa a_{i}\}),\ldots,-\psi_{s-1}(1 - \{\kappa a_{i}\})\right) \nonumber\\
& B_{\w-s-\ell}\Big((-\kappa)^{1} \uu_{\kappa k}^{0}(\kappa a_{i}-1)+S^{0}(-a_i-k),\ldots,\nonumber\\
& \hspace{2cm} (-\kappa)^{\w-s-\ell} \uu_{\kappa k}^{\w-s-\ell-1}(\kappa a_{i}-1)+S^{\w-s-\ell-1}(-a_i-k)\Big)\nonumber \\
=&\frac{(-\kappa)^{m_i-1-\w}}{\Gamma(1-\kappa a_{i})} \sum_{\ell = 0}^{\w} \frac{(-\kappa \log(z))^{\ell}}{\ell!(\w-\ell)!} \sum\limits_{k=0}^{+\infty} \frac{(a_i)_k \prod_{j=1}^{q} (1+a_i-b_j)_k}{(k!)^{m_i} \prod_{j=1,j \neq i}^{n} (1-a_j+a_i)^{m_j}_k}(-(-\kappa z)^{\kappa})^{k} \nonumber\\
& B_{\w-\ell} \Big(-\kappa^{1}\psi(1 - \{\kappa a_{i}\})+(-\kappa)^{1} \uu_{\kappa k}^{0}(\kappa a_{i}-1)+S^{0}(-a_i-k),\ldots, \label{expression somme eta i }\\
&\hspace{1.2cm} -\kappa^{\w-\ell}\psi_{\w-\ell-1}(1 - \{\kappa a_{i}\})+(-\kappa)^{\w-\ell} \uu_{\kappa k}^{\w-\ell-1}(\kappa a_{i}-1)+S^{\w-\ell-1}(-a_i-k)\Big)\nonumber
\end{align}
by (\ref{bell alpha^n Bn }) and (\ref{bell xi + yi somme}). We can now simplify the Bell polynomial. Indeed, by (\ref{valeur u_0}), (\ref{digamma (x) multiplication }) applied at $z=\frac{1}{\kappa}-a_i-k$, and (\ref{limite de S0}), we have:
\begin{align}
v^{0}&:=-\kappa^{1}\psi(1 - \{\kappa a_{i}\})+(-\kappa)^{1} \uu_{\kappa k}^{0}(\kappa a_{i}-1)+S^{0}(-a_i-k) \nonumber\\
&=-\kappa\psi(1 - \{\kappa a_{i}\})-\kappa(-\psi(1-\{\kappa a_i\})+\psi(1-\kappa(a_i+k)))+S^{0}(-a_i-k) \nonumber\\
&=-\kappa \psi(1-\kappa(a_i+k))+S^{0}(-a_i-k) \nonumber\\
&=-\sum_{j=1}^{\kappa}\psi(j/\kappa-a_i-k)-\kappa \ln(\kappa)+S^{0}(-a_i-k) \nonumber \\
&=-\kappa \ln(\kappa)-\sum_{j=1}^{q}\psi(b_j-a_i-k)+\sum_{j=1,j \neq i}^{n}m_j \psi(a_j-a_i-k)
\label{def v0} \\
&\quad -\psi(a_i+k)+m_i \psi(1+k). \nonumber
\end{align}
\bigskip

Moreover, by (\ref{valeur u_l}), (\ref{prop polygamma multiplication}) applied at $z=\frac{1}{\kappa}-a_i-k$, and (\ref{limite de Sl}), we have for all $\ell \geq 1$:
\begin{align}
v^{\ell}&:=-\kappa^{\ell+1}\psi_{\ell}(1 - \{\kappa a_{i}\})+(-\kappa)^{\ell+1} \uu_{\kappa k}^{\ell}(\kappa a_{i}-1)+S^{\ell}(-a_i-k) \nonumber\\
&=-\kappa^{\ell+1}\psi_{\ell}(1 - \{\kappa a_{i}\})\!+\kappa^{\ell+1}\left(\psi_{\ell}(1-\{\kappa a_{i}\})-\psi_{\ell}(1-\kappa (a_{i}+k))\right)+\! S^{\ell}(-a_i-k) \nonumber\\
&=-\kappa^{\ell+1}\psi_{\ell}(1-\kappa (a_{i}+k))+S^{\ell}(-a_i-k) \nonumber\\
&=-\sum_{j=1}^{\kappa}\psi_{\ell}(j/\kappa-a_i-k)+S^{\ell}(-a_i-k) \nonumber\\
&=-\sum_{j=1}^{q}\psi_{\ell}(b_j-a_i-k)+\sum_{j=1,j \neq i}^{n}m_j \psi_{\ell}(a_j-a_i-k)-(-1)^{\ell}\psi_{\ell}(a_i+k)\nonumber \\
&+m_i \left((-1)^{\ell} \psi_{\ell}(1+k)+((-1)^{\ell+1}+1)\psi_{\ell}(1)\right).
\label{def vl}
\end{align}
\bigskip

Finally, we obtain from (\ref{h 0 première expression}):
\begin{align}
h^{0}(z)=& \sum_{i = 1}^{n}\sum_{\w=0}^{m_i-1}\omega^{0}_{i,\w}(\dd) \, z^{t^{0}_i + 1}\sum_{s = 0}^{\w}\lambda_{t^{0}_i, s}(z) \eta^{0}_{i,\w-s}(z)+\sum_{i=n+1}^{n+\kappa}\omega^{0}_{i,0}(\dd)\, z^{t^{0}_i + 1}\lambda_{t^{0}_i, 0}(z) \eta^{0}_{i,0}(z)\nonumber \\
=&-1+\sum_{i = 1}^{n}\sum_{\w=0}^{m_i-1}\omega^{0}_{i,\w}(\dd) \, z^{\kappa a_i}\sum_{s = 0}^{\w}\lambda_{t^{0}_i, s}(z) \eta^{0}_{i, \w-s}(z) \quad \hspace{1.5cm} \text{ by } (\ref{simplification somme eta}) \text{ and } (\ref{calcul t i = K ai -1}) \nonumber \\
=&-1+\sum_{i = 1}^{n}\sum_{\w=0}^{m_i-1}\frac{\omega^{0}_{i,\w}(\dd) z^{\kappa a_i}(-\kappa)^{m_i-1-\w}}{\Gamma(1-\kappa a_{i})} \sum_{\ell = 0}^{\w} \frac{(-\kappa \log(z))^{\ell}}{\ell!(\w-\ell)!} \hspace{2cm} \text{ by } (\ref{expression somme eta i }) \nonumber \\
&\sum\limits_{k=0}^{+\infty} \frac{(a_i)_k \prod_{j=1}^{q} (1+a_i-b_j)_k}{k!^{m_i} \prod_{j=1,j \neq i}^{n} (1-a_j+a_i)^{m_j}_k}(-(-\kappa z)^{\kappa})^{k} B_{\w-\ell} \Big(v^{0},\ldots,v^{\w-\ell-1}\Big) \label{exp h0 avec log pour la preuve} \\
=&-1+\sum_{i = 1}^{n}\sum_{\w=0}^{m_i-1}\frac{\omega^{0}_{i,\w}(\dd)(-1)^{\w}(-\kappa)^{m_i-1-\w}}{\Gamma(1-\kappa a_{i})\w!} \sum_{\ell = 0}^{\w} {\w \choose \ell} \left[(\kappa \log(z))^{\ell} z^{\kappa a_i} \right] \nonumber \\
&\frac{\prod_{j=1}^{q} \Gamma(b_j-a_i)}{\kappa^{\kappa a_i}\Gamma(a_i) \prod_{j=1,j \neq i}^{n} \Gamma(a_j-a_i)^{m_j}}\Bigg[\frac{\kappa^{\kappa a_i}\Gamma(a_i) \prod_{j=1,j \neq i}^{n} \Gamma(a_j-a_i)^{m_j}}{\prod_{j=1}^{q} \Gamma(b_j-a_i)} \nonumber \\
&\sum\limits_{k=0}^{+\infty} \frac{(a_i)_k \prod_{j=1}^{q} (1+a_i-b_j)_k}{k!^{m_i}\prod_{j=1,j\neq i}^{n} (1-a_j+a_i)^{m_j}_k}(-(-\kappa z)^{\kappa})^{k} (-1)^{\w-\ell} B_{\w-\ell} \Big(v^{0},\ldots,v^{\w-\ell-1}\Big)\Bigg] \nonumber \\
=&-1+\sum_{i = 1}^{n}\sum_{\w=0}^{m_i-1}\frac{\omega^{0}_{i,\w}(\dd)(-1)^{\w}(-\kappa)^{m_i-1-\w}}{\Gamma(1-\kappa a_{i})\w!} \sum_{\ell = 0}^{\w} {\w \choose \ell}\frac{d^{\ell}}{ds^{\ell}}\left(z^{\kappa s}\right)\Bigg|_{s=a_i} \nonumber \\
&\frac{\prod_{j=1}^{q} \Gamma(b_j-a_i)}{\kappa^{\kappa a_i}\Gamma(a_i) \prod_{j=1,j \neq i}^{n} \Gamma(a_j-a_i)^{m_j}} \Bigg[\sum\limits_{k=0}^{+\infty} \kappa^{\kappa a_i} \frac{\Gamma(a_i+k) \prod_{j=1,j\neq i}^{n} \Gamma(a_j-a_i-k)^{m_j}}{\prod_{j=1}^{q} \Gamma(b_j-a_i-k)k!^{m_i}} \nonumber \\
&(-1)^{k m_i}(\kappa z)^{\kappa k} B_{\w-\ell} \Big((-1)^{1} v^{0},\ldots,(-1)^{\w-\ell}v^{\w-\ell-1}\!\Big)\!\Bigg] \text{ by } (\ref{def pochhamer avec gamma}), (\ref{Gamma(y)/Gamma(y-n)=}) \text{ and } (\ref{bell alpha^n Bn })\nonumber \\
=&-1+\sum_{i = 1}^{n}\sum_{\w=0}^{m_i-1}\frac{\omega^{0}_{i,\w}(\dd)(-1)^{\w}(-\kappa)^{m_i-1-\w}}{\Gamma(1-\kappa a_{i})\w!} \frac{\prod_{j=1}^{q} \Gamma(b_j-a_i)}{\kappa^{\kappa a_i}\Gamma(a_i) \prod_{j=1,j \neq i}^{n} \Gamma(a_j-a_i)^{m_j}} \nonumber \\
& \sum_{\ell = 0}^{\w} {\w \choose \ell}\frac{d^{\ell}}{ds^{\ell}}\left(z^{\kappa s}\right)\Bigg|_{s=a_i} \Bigg[\frac{d^{\w-\ell}}{ds^{\w-\ell}} \nonumber \\
&\sum\limits_{k=0}^{+\infty} \kappa^{\kappa s} \frac{\Gamma(s+k) \prod_{j=1,j\neq i}^{n} \Gamma(a_j-s-k)^{m_j} \Gamma(s-a_i+1)^{m_i}}{\prod_{j=1}^{q} \Gamma(b_j-s-k)(1+s-a_i)_{k}^{m_i}}(-1)^{k m_i}(\kappa z)^{\kappa k}\Bigg|_{s=a_i}\Bigg] \nonumber \\
& \quad \text{ by } (\ref{bell lien derive n ième}), (\ref{derivee pochhammer}), (\ref{def v0}) \text{ and }(\ref{def vl})\nonumber \\
=&-1+\sum_{i = 1}^{n}\sum_{\w=0}^{m_i-1}\frac{\omega^{0}_{i,\w}(\dd)(-1)^{\w}(-\kappa)^{m_i-1-\w}}{\Gamma(1-\kappa a_{i})\w!} \frac{\prod_{j=1}^{q} \Gamma(b_j-a_i)}{\kappa^{\kappa a_i}\Gamma(a_i) \prod_{j=1,j \neq i}^{n} \Gamma(a_j-a_i)^{m_j}} \nonumber \\
& \sum_{\ell = 0}^{\w} {\w \choose \ell}\frac{d^{\ell}}{ds^{\ell}}\left(z^{\kappa s}\right)\Bigg|_{s=a_i} \frac{d^{\w-\ell}}{ds^{\w-\ell}} \Bigg(\kappa^{\kappa s}\frac{\Gamma(s) \prod_{j=1,j \neq i}^{n} \Gamma(a_j-s)^{m_j} \Gamma(s-a_i+1)^{m_i}}{\prod_{j=1}^{q} \Gamma(b_j-s)}\nonumber \\
&\pFq{q+2}{p}{1,s,1+s-b_1,\ldots,1+s-b_q}{1+s-a_1,\ldots,1+s-a_n}{-(-\kappa z)^{\kappa}} \Bigg)\Bigg|_{s=a_i} \text{ by } (\ref{def pochhamer avec gamma}) \text{ and } (\ref{Gamma(y)/Gamma(y-n)=}) \nonumber \\
=&-1+\sum_{i = 1}^{n}\sum_{\w=0}^{m_i-1}\frac{\omega^{0}_{i,\w}(\dd)(-1)^{m_i-1} \kappa^{m_i-1-\w}\prod_{j=1}^{q} \Gamma(b_j-a_i)}{\Gamma(1-\kappa a_{i})\w!\kappa^{\kappa a_i}\Gamma(a_i) \prod_{j=1,j \neq i}^{n} \Gamma(a_j-a_i)^{m_j}} \nonumber \\
&\quad \frac{d^{\w}}{ds^{\w}}\Bigg(z^{\kappa s}\kappa^{\kappa s}\frac{\Gamma(s) \prod_{j=1,j \neq i}^{n} \Gamma(a_j-s)^{m_j} \Gamma(s-a_i+1)^{m_i}}{\prod_{j=1}^{q} \Gamma(b_j-s)}\nonumber \\
&\quad \pFq{q+2}{p}{1,s,1+s-b_1,\ldots,1+s-b_q}{1+s-a_1,\ldots,1+s-a_n}{-(-\kappa z)^{\kappa}} \Bigg)\Bigg|_{s=a_i}. \nonumber
\end{align}
We can still simplify the expression of $h^{0}$ a little. Indeed, by (\ref{duplication gamma}) applied at $z=\frac{1}{\kappa}$ and at $z=\frac{1}{\kappa}-a_i$, we have:
\begin{equation*}
\Gamma(1-\kappa a_{i})\kappa^{\kappa a_i}=\prod_{j=1}^{\kappa}\frac{\Gamma(j/\kappa -a_i)}{\Gamma(\frac{j}{\kappa})}
\end{equation*}
so, by (\ref{def omega i}) and (\ref{w(d) n}):
\begin{align*}
\frac{\omega^{0}_{i,\w}(\dd)}{\Gamma(1-\kappa a_{i})\kappa^{\kappa a_i}} = \frac{\sigma^{-\dd\kappa a_i} \left(-2\ii\pi\frac{\dd}{\kappa}\right)^{m_i-1-\w}}{(m_i-1-\w)! \Gamma(a_i)^{m_i-1}}\left(\prod_{j=1}^{q} \frac{\Gamma(b_{j})}{\Gamma(b_j -a_i)}\right)\left(\prod_{j=1,j \neq i}^{n}\frac{\Gamma(a_j -a_i)^{m_j}}{\Gamma(a_{j})^{m_j}}\right).
\end{align*}
Accordingly,
\begin{align} 
\label{simplification omega(d)}
\frac{\omega^{0}_{i,\w}(\dd)\prod_{j=1}^{q} \Gamma(b_j-a_i)}{\Gamma(1-\kappa a_{i})\kappa^{\kappa a_i}\Gamma(a_i) \prod_{j=1,j \neq i}^{n} \Gamma(a_j-a_i)^{m_j}} = \frac{\sigma^{-\dd\kappa a_i} \left(-2\ii\pi\frac{\dd}{\kappa}\right)^{m_i-1-\w}}{(m_i-1-\w)!}\frac{\prod_{j=1}^{q}\Gamma(b_{j})}{\prod_{j=1}^{n}\Gamma(a_{j})^{m_j}}.
\end{align}
This gives finally:
\begin{align*}
h^{0}(z)&=-1+\frac{\prod_{j=1}^{q}\Gamma(b_{j})}{\prod_{j=1}^{n}\Gamma(a_{j})^{m_j}}\sum_{i = 1}^{n}\sum_{\w=0}^{m_i-1}\frac{(-1)^{m_i-1}\left(-2\ii\pi\dd \right)^{m_i-1-\w}}{\w!} \frac{\sigma^{-\dd\kappa a_i}}{(m_i-1-\w)!} \nonumber \\
& \frac{d^{\w}}{ds^{\w}}\Bigg(z^{\kappa s}\kappa^{\kappa s}\frac{\Gamma(s) \prod_{j=1,j\neq i }^{n} \Gamma(a_j-s)^{m_j} \Gamma(s-a_i+1)^{m_i}}{\prod_{j=1}^{q} \Gamma(b_j-s)} \nonumber\\
&\pFq{q+2}{p}{1,s,1+s-b_1,\ldots,1+s-b_q}{1+s-a_1,\ldots,1+s-a_n}{-(-\kappa z)^{\kappa}} \Bigg)\Bigg|_{s=a_i}\nonumber \\
&=-1+\frac{\prod_{j=1}^{q}\Gamma(b_{j})}{\prod_{j=1}^{n}\Gamma(a_{j})^{m_j}}\sum_{i = 1}^{n} \frac{(-1)^{m_i-1}}{(m_i-1)!} \sum_{\w=0}^{m_i-1} {m_i-1 \choose \w} \nonumber \\
& \frac{d^{m_i-1-\w}}{ds^{m_i-1-\w}} \Big(\sigma^{-\dd\kappa s}\Big)\Big|_{s=a_i} ~ \frac{d^{\w}}{ds^{\w}}\Bigg(z^{\kappa s}\kappa^{\kappa s}\frac{\Gamma(s) \prod_{j=1,j\neq i }^{n} \Gamma(a_j-s)^{m_j} \Gamma(s-a_i+1)^{m_i}}{\prod_{j=1}^{q} \Gamma(b_j-s)} \nonumber \\
&\pFq{q+2}{p}{1,s,1+s-b_1,\ldots,1+s-b_q}{1+s-a_1,\ldots,1+s-a_n}{-(-\kappa z)^{\kappa}} \Bigg)\Bigg|_{s=a_i}\nonumber \\
&=-1+\frac{\prod_{j=1}^{q}\Gamma(b_{j})}{\prod_{j=1}^{n}\Gamma(a_{j})^{m_j}}\sum_{i = 1}^{n} \frac{(-1)^{m_i-1}}{(m_i-1)!}\nonumber\\
& \frac{d^{m_i-1}}{ds^{m_i-1}} \Bigg(\sigma^{-\dd\kappa s} z^{\kappa s}\kappa^{\kappa s}\frac{\Gamma(s) \prod_{j=1,j\neq i }^{n} \Gamma(a_j-s)^{m_j} \Gamma(s-a_i+1)^{m_i}}{\prod_{j=1}^{q} \Gamma(b_j-s)} \nonumber \\
&\pFq{q+2}{p}{1,s,1+s-b_1,\ldots,1+s-b_q}{1+s-a_1,\ldots,1+s-a_n}{-(-\kappa z)^{\kappa}} \Bigg)\Bigg|_{s=a_i}.
\end{align*}
\begin{flushright}
$\blacksquare$
\end{flushright}
\end{dem}

\subsection{A second expression for $h^{0}$}

The following computation gives another interesting expression for $h^{0}(z)$, which allows us to obtain the $H_{i,r}$ defined in (\ref{def H i r}), and thereby a basis of formal solutions at infinity. This second expression is necessary for the applications to Chapters 6 and 7.

\begin{lem}
For $\theta = -\frac{2\pi\dd}{\kappa}-\theta_0$, with
$\dd\in\ZZ$ and $|\theta_0|<\frac{\pi}{\kappa}$
(see Remark \ref{rem passage de C à W theta}), the function
$h^{0}(z)$ has the following explicit expression:
\begin{align}
h^{0}(z)= &-1+\sum_{i = 1}^{n}\sum _{r=0}^{m_i-1}\frac{(\kappa z)^{\kappa a_i}\sigma^{-\dd\kappa a_i}}{r!(m_i-1-r)!\Gamma(a_i)^{m_i-1}} B_{m_i-1-r}(\Psi_{i,0}+2\ii\pi\dd, \Psi_{i,1}, \ldots ,\Psi_{i,m_i-r-2}) \nonumber\\
& \left(\prod_{j=1}^{q} \frac{\Gamma(b_{j})}{\Gamma(b_j -a_i)}\right)\left(\prod_{j=1,j \neq i}^{n}\frac{\Gamma(a_j -a_i)^{m_j}}{\Gamma(a_{j})^{m_j}}\right) \sum\limits_{k=0}^{+\infty} \frac{(a_i)_k \prod_{j=1}^{q} (1+a_i-b_j)_k}{k!^{m_i} \prod_{j=1,j \neq i}^{n} (1-a_j+a_i)^{m_j}_k} \nonumber \\
& (-(-\kappa z)^{\kappa})^{k} B_{r}\left(P_{i,0}(k)-\kappa \log(\kappa z),P_{i,1}(k),\ldots ,P_{i,r-1}(k)\right). 
\label{h0 explicite avec B Psi dehors} 
\end{align}
\end{lem}
\bigskip

\begin{dem}
By (\ref{def v0}), (\ref{def vl}) and (\ref{exp h0 avec log pour la preuve}), we have:
\begin{align}
h^{0}(z)&=-1+\sum_{i = 1}^{n}\sum_{\w=0}^{m_i-1}\frac{\omega^{0}_{i,\w}(\dd) z^{\kappa a_i}(-\kappa)^{m_i-1-\w}}{\Gamma(1-\kappa a_{i})} \sum_{\ell = 0}^{\w} \frac{(-\kappa \log(z))^{\ell}}{\ell!(\w-\ell)!} \nonumber \\
&\quad \sum\limits_{k=0}^{+\infty} \frac{(a_i)_k \prod_{j=1}^{q} (1+a_i-b_j)_k}{k!^{m_i} \prod_{j=1,j \neq i}^{n} (1-a_j+a_i)^{m_j}_k}(-(-\kappa z)^{\kappa})^{k} B_{\w-\ell} \Big(v^{0},\ldots,v^{\w-\ell-1}\Big)\nonumber \\
&=-1+\sum_{i = 1}^{n}\sum_{\w=0}^{m_i-1}\frac{(\kappa z)^{\kappa a_i}(2\ii\pi\dd)^{m_i-1-\w} \sigma^{-\dd\kappa a_i}}{(m_i-1-\w)! \Gamma(a_i)^{m_i-1}} \nonumber\\
& \quad \left(\prod_{j=1}^{q} \frac{\Gamma(b_{j})}{\Gamma(b_j -a_i)}\right)\left(\prod_{j=1,j \neq i}^{n}\frac{\Gamma(a_j -a_i)^{m_j}}{\Gamma(a_{j})^{m_j}}\right) \sum_{\ell = 0}^{\w} \frac{(-\kappa \log(z))^{\ell}}{\ell!(\w-\ell)!} \nonumber\\
&\quad \sum\limits_{k=0}^{+\infty} \frac{(a_i)_k \prod_{j=1}^{q} (1+a_i-b_j)_k}{k!^{m_i} \prod_{j=1,j \neq i}^{n} (1-a_j+a_i)^{m_j}_k}(-(-\kappa z)^{\kappa})^{k} B_{\w-\ell} \Big(v^{0},\ldots,v^{\w-\ell-1}\Big) && \text{by } (\ref{simplification omega(d)})  \nonumber \\
&=-1+\sum_{i = 1}^{n}\frac{(\kappa z)^{\kappa a_i}\sigma^{-\dd\kappa a_i}}{\Gamma(a_i)^{m_i-1}}\left(\prod_{j=1}^{q} \frac{\Gamma(b_{j})}{\Gamma(b_j -a_i)}\right)\left(\prod_{j=1,j \neq i}^{n}\frac{\Gamma(a_j -a_i)^{m_j}}{\Gamma(a_{j})^{m_j}}\right) \nonumber\\
& \quad \sum_{\ell = 0}^{m_i-1} \frac{(-\kappa \log(z))^{\ell}}{\ell!} \sum\limits_{k=0}^{+\infty} \frac{(a_i)_k \prod_{j=1}^{q} (1+a_i-b_j)_k}{k!^{m_i} \prod_{j=1,j \neq i}^{n} (1-a_j+a_i)^{m_j}_k}(-(-\kappa z)^{\kappa})^{k} \nonumber\\
&\quad \sum_{\w=0}^{m_i-1-\ell} \frac{(2\ii\pi\dd)^{m_i-1-\w-\ell}}{(m_i-1-\w-\ell)!\w!} B_{\w} \Big(v^{0},\ldots,v^{\w-1}\Big)\nonumber\\
&=-1+\sum_{i = 1}^{n}\frac{(\kappa z)^{\kappa a_i}\sigma^{-\dd\kappa a_i}}{\Gamma(a_i)^{m_i-1}}\left(\prod_{j=1}^{q} \frac{\Gamma(b_{j})}{\Gamma(b_j -a_i)}\right)\left(\prod_{j=1,j \neq i}^{n}\frac{\Gamma(a_j -a_i)^{m_j}}{\Gamma(a_{j})^{m_j}}\right) \nonumber \\
& \quad \sum_{\ell = 0}^{m_i-1} \frac{(-\kappa \log(z))^{\ell}}{\ell!(m_i-1-\ell)!} \sum\limits_{k=0}^{+\infty} \frac{(a_i)_k \prod_{j=1}^{q} (1+a_i-b_j)_k}{k!^{m_i} \prod_{j=1,j \neq i}^{n} (1-a_j+a_i)^{m_j}_k}  \label{h0 explicite avec Bell}\\
& \quad (-(-\kappa z)^{\kappa})^{k} B_{m_i-1-\ell} \Big(v^{0}+2\ii\pi\dd,v^{1},\ldots,v^{m_i-2-\ell}\Big) && \text{by } (\ref{bell x1 + alpha}) \nonumber\\
&=-1+\sum_{i = 1}^{n}\frac{(\kappa z)^{\kappa a_i}\sigma^{-\dd\kappa a_i}}{(m_i-1)!\Gamma(a_i)^{m_i-1}}\left(\prod_{j=1}^{q} \frac{\Gamma(b_{j})}{\Gamma(b_j -a_i)}\right)\left(\prod_{j=1,j \neq i}^{n}\frac{\Gamma(a_j -a_i)^{m_j}}{\Gamma(a_{j})^{m_j}}\right)\nonumber\\
& \quad \sum\limits_{k=0}^{+\infty} \frac{(a_i)_k \prod_{j=1}^{q} (1+a_i-b_j)_k}{k!^{m_i} \prod_{j=1,j \neq i}^{n} (1-a_j+a_i)^{m_j}_k}(-(-\kappa z)^{\kappa})^{k} \label{h0 explicite avec log dans Bell}\\
& \quad B_{m_i-1} \Big(v^{0}+2\ii\pi\dd-\kappa \log(z),v^{1},\ldots,v^{m_i-2}\Big) && \text{by } (\ref{bell x1 + alpha}) . \nonumber
\end{align}

We rewrite (\ref{h0 explicite avec log dans Bell}) by taking the (conjecturally) transcendental constants out of the sum over $k$, exactly as we will do in Subsection \ref{sous-section omega(d) dans G}. On the one hand, by (\ref{psi(z+k)}), (\ref{psi(z-k)}) and (\ref{def v0}), we have:

\begin{equation}
v^{0}=-\kappa \ln(\kappa)+\Psi_{i,0}+P_{i,0}(k) \label{decomposition v0}
\end{equation}
with, as in Notation \ref{notation psi et P}: 
\begin{align}
\quad \quad \Psi_{i,0}&:=-\sum_{j=1}^{q}\psi(b_j-a_i)+\sum_{j=1,j \neq i}^{n}m_j \psi(a_j-a_i)-\psi(a_i)+m_i \psi(1) \label{def Psi 0 pour v}\\
\text{and} \quad P_{i,0}(k)&:=\sum_{t=1}^{k}\left(\sum_{j=1}^{q}\frac{1}{b_j-a_i-t}-\sum_{j=1,j \neq i}^{n} \frac{m_j}{a_j-a_i-t}-\frac{1}{a_i+t-1}+\frac{m_i}{t}\right)\label{def P 0 pour v}.
\end{align}
On the other hand, by (\ref{polygamma(z+k)}), (\ref{polygamma(z-k)}) and (\ref{def vl}), we have:
\begin{equation}
\forall \ell \geq 1, \quad v^{\ell}=\Psi_{i,\ell}+P_{i,\ell}(k) \label{decomposition vl}
\end{equation}
with, as in Notation \ref{notation psi et P}:
\begin{align}
\quad \Psi_{i,\ell}&:=-\sum_{j=1}^{q}\psi_{\ell}(b_j-a_i)+\sum_{j=1,j \neq i}^{n}m_j \psi_{\ell}(a_j-a_i)-(-1)^{\ell}\psi_{\ell}(a_i)+m_i \psi_{\ell}(1) \label{def Psi l pour v}\\
\text{and} \quad P_{i,\ell}(k)&:=\ell!\sum_{t=1}^{k}\Bigg(\sum_{j=1}^{q}\frac{(-1)^{\ell}}{(b_j-a_i-t)^{\ell+1}}-\sum_{j=1,j \neq i}^{n} \frac{m_j(-1)^{\ell}}{(a_j-a_i-t)^{\ell+1}}\nonumber \\
&\qquad \qquad -\frac{1}{(a_i+t-1)^{\ell+1}}+\frac{m_i}{t^{\ell+1}}\Bigg). \label{def P l pour v} 
\end{align}
Thus, by (\ref{decomposition v0}), (\ref{decomposition vl}) and (\ref{bell xi + yi somme}), we have:
\begin{align}
&B_{m_i-1} \Big(v^{0}+2\ii\pi\dd-\kappa \log(z),v^{1},\ldots,v^{m_i-2}\Big)\nonumber\\
=&B_{m_i-1} \Big(\Psi_{i,0}+P_{i,0}(k)+2\ii\pi\dd-\kappa \log(\kappa z),\Psi_{i,1}+P_{i,1}(k),\ldots,\Psi_{i,m_i-2}+P_{i,m_i-2}(k)\Big)\nonumber\\
=&\sum _{r=0}^{m_i-1}{m_i-1 \choose r}B_{m_i-1-r}(\Psi_{i,0}+2\ii\pi\dd, \Psi_{i,1}, \ldots, \Psi_{i,m_i-r-2})\nonumber\\
&\qquad \qquad B_{r}\left(P_{i,0}(k)-\kappa \log(\kappa z),P_{i,1}(k),\ldots ,P_{i,r-1}(k)\right).\nonumber
\end{align}
Using (\ref{h0 explicite avec log dans Bell}), we deduce: 
\begin{align*}
&h^{0}(z) \!=\! -1+\sum_{i = 1}^{n}\sum _{r=0}^{m_i-1}\frac{(\kappa z)^{\kappa a_i}\sigma^{-\dd\kappa a_i}}{r!(m_i-1-r)!\Gamma(a_i)^{m_i-1}} B_{m_i-1-r}(\Psi_{i,0}+2\ii\pi\dd, \Psi_{i,1},\ldots ,\Psi_{i,m_i-r-2})\\
& \left(\prod_{j=1}^{q} \frac{\Gamma(b_{j})}{\Gamma(b_j -a_i)}\right)\left(\prod_{j=1,j \neq i}^{n}\frac{\Gamma(a_j -a_i)^{m_j}}{\Gamma(a_{j})^{m_j}}\right) \sum\limits_{k=0}^{+\infty} \frac{(a_i)_k \prod_{j=1}^{q} (1+a_i-b_j)_k}{k!^{m_i} \prod_{j=1,j \neq i}^{n} (1-a_j+a_i)^{m_j}_k} \\
& \quad (-(-\kappa z)^{\kappa})^{k} B_{r}\left(P_{i,0}(k)-\kappa \log(\kappa z),P_{i,1}(k),\ldots ,P_{i,r-1}(k)\right) \\
=&-1+\sum_{i = 1}^{n}\sum _{r=0}^{m_i-1}\frac{(\kappa z)^{\kappa a_i}\sigma^{-\dd\kappa a_i}}{(m_i-1-r)!\Gamma(a_i)^{m_i-1}}B_{m_i-1-r}(\Psi_{i,0}+2\ii\pi\dd,\Psi_{i,1},\ldots ,\Psi_{i,m_i-r-2}) \nonumber \\
& \left(\prod_{j=1}^{q} \frac{\Gamma(b_{j})}{\Gamma(b_j -a_i)}\right)\left(\prod_{j=1,j \neq i}^{n}\frac{\Gamma(a_j -a_i)^{m_j}}{\Gamma(a_{j})^{m_j}}\right)\sum_{\ell = 0}^{r}\frac{(-\kappa\log(\kappa z))^{r-\ell}}{\ell!(r-\ell)!} \nonumber \\
& \sum\limits_{k=0}^{+\infty} \frac{(a_i)_k \prod_{j=1}^{q} (1+a_i-b_j)_k}{k!^{m_i} \prod_{j=1,j \neq i}^{n} (1-a_j+a_i)^{m_j}_k}(-(-\kappa z)^{\kappa})^{k} B_{\ell}\left(P_{i,0}(k),\ldots ,P_{i,\ell-1}(k)\right) \qquad \qquad \text{by } (\ref{bell x1 + alpha}). \nonumber 
\end{align*}
\begin{flushright}
$\blacksquare$
\end{flushright}
\end{dem}

\section{Step 4: Computation of the other $h^{\rho}$}

Before completing the proof, it remains to determine explicitly the $h^{\rho_m}$ appearing in (\ref{thm applique h0 h1 def}). This is the goal of this section. To do this, we will use a result of Çetinkaya, Karp and Prilepkina \cite[Eq. 3.1]{Elena2021newidentity} and one of Volkmer \cite{VolkmerpFp, VolkmerpFq}.

\subsection{A first expression of the $h^{\rho_m}$}

We determine here a first expression of the $h^{\rho_m}$, for a direction close to $0$ (see (\ref{h p selon elena}) below), in which the coefficients $d_k$, related to N{\o}rlund coefficients, are the same for all $m$. Regardless of their explicit value, the essential point is precisely that they are common to all the $h^{\rho_m}$. This common structure will allow us, in the next subsection, to simplify the $d_k$ by identifying only one of the functions $h^{\rho_m}$ (in a well-chosen direction, where Volkmer's theorem gives its value independently), thereby yielding a usable expression for all the $h^{\rho_m}$.
\bigskip

\begin{lem}
\label{lem hp pour tout theta avec Nk}
Let $\theta \in \RR^{*}$ be such that $|\theta|<\frac{\pi}{\kappa}$. Then, in the asymptotic expansion (\ref{thm applique h0 h1 def}) in a large sector bisected by $\theta$, we have:
\begin{equation}
\forall m \in [\![0,\kappa-1]\!], \quad h^{\rho_m}(z)= ~\varpi_m(\theta)~ z^{\nu'+1} \sum\limits_{k=0}^{+\infty}\frac{d_k}{\rho_m^{k}~\Gamma(-\nu'-k)}z^{k} \label{h p selon elena}
\end{equation}
where $\rho_m =\exp\left(\frac{(2m+1)\ii\pi}{\kappa}\right)$, the coefficients $d_k$, related to N{\o}rlund coefficients, are defined explicitly in the proof (see Eqns. (\ref{valeur N(0)}), (\ref{dk eq A}), (\ref{dk eq B}) and (\ref{dk eq C}) below), and where:
\begin{align}
\nu'&:=\sum_{j=1}^{q}b_j-\sum_{j=1}^{n}m_j a_j-\sum_{j=1}^{\kappa}\frac{j}{\kappa} \label{def v prime Elena}\\
\varpi_m(\theta)&:= \varpi(\rho_m) \delta_m(\theta):=\left\{ \begin{array}{ll}
        \varpi(\rho_m) & \mbox{if } 0 < \frac{\pi}{\kappa}(2m+1) < \pi-\theta \\
        \varpi(\rho_m)e^{2\ii\pi\nu'} & \mbox{if } \pi-\theta < \frac{\pi}{\kappa}(2m+1) < 2\pi
\end{array}
\right. \label{def varpi m theta}\\
\text{with } \quad \varpi(\rho_m)&:=\frac{\prod\limits_{j=1}^{q} \Gamma(b_{j})}{\prod\limits_{j=1}^{n} \Gamma(a_{j})^{m_j}\prod\limits_{j=1}^{\kappa} \Gamma(\frac{j}{\kappa})}~\frac{1}{\rho_m}\left(\frac{\kappa}{\rho_m}\right)^{\nu'}. \label{def varpi elena en rho m}
\end{align}
\end{lem}
\bigskip

In the proof of Theorem \ref{thm DA}, we shall not use this expression the coefficients of $d_k$; this is why we do not state it explicitly here.

\begin{rem}
By Remark \ref{rem delta ne depend que du signe de theta 0} and since $|\theta|<\frac{\pi}{\kappa}$, we have:
\begin{align*}
\varpi_m(\theta)= \left\{
    \begin{array}{ll}
        \varpi(\rho_m) & \mbox{if }~ 2m+1 \le \kappa -1   \\
        \varpi(\rho_m) & \mbox{if }~ 2m+1 = \kappa \text{ and } \theta<0   \\
        \varpi(\rho_m)e^{2\ii\pi\nu'} & \mbox{if }~ 2m+1 = \kappa \text{ and } \theta>0   \\
        \varpi(\rho_m)e^{2\ii\pi\nu'} & \mbox{if }~ 2m+1 \ge \kappa +1
    \end{array}
\right..
\end{align*}
\label{rem simplication omega m theta selon m}
\end{rem}

\begin{rem}
Using (\ref{def v prime Elena}) and Notation \ref{notation 1 kappa nu sigma tau m rho m} (or (\ref{def nu volk}) below), we see that $\nu$ and $\nu'$ are related by:
\begin{align*}
-\nu'-1=-\sum_{j=1}^{q}b_j+\sum_{j=1}^{n}m_j a_j+\sum_{j=1}^{\kappa}\frac{j}{\kappa}-1=\sum_{j=1}^{n}m_j a_j-\sum_{j=1}^{q}b_j+\frac{\kappa+1}{2}-1=\nu
\end{align*}
Accordingly, as requested in the assumptions of \cite[Eq. 3.1]{Elena2021newidentity}, $\nu' \notin \ZZ$ due to the more restrictive assumptions imposed in § \ref{section plan de la démonstration}.
\label{rem lien entre les nu}
\end{rem}

\begin{dem}
Çetinkaya, Karp and Prilepkina succeeded \cite[Eq. 3.1]{Elena2021newidentity} in expressing a $\pFq{q+1}{q}{}{}{}$ in a neighbourhood of $1$. In particular, they proved for $y$ such that $|y|<1$ and $|1-y|<1$:
\begin{align}
&\frac{\prod\limits_{j=1}^{n} \Gamma(a_{j})^{m_j}\prod\limits_{j=1}^{\kappa} \Gamma(\frac{j}{\kappa})}{\prod\limits_{j=1}^{q} \Gamma(b_{j})}\pFq{q+1}{q}{a_1,\ldots, a_n, 1/\kappa, \ldots,\kappa/\kappa}{b_1, \ldots, b_q}{y} \nonumber\\
& = (1-y)^{\nu'}\sum\limits_{k=0}^{+\infty} N_q(k)(1-y)^{k}+ \oo(hol(1)) \label{resultat elena}
\end{align}
where $\oo(hol(1))$ means up to a function holomorphic in a neighbourhood of $1$, where $\nu'$ (see Remark \ref{rem lien entre les nu}) is defined in (\ref{def v prime Elena}), and where the coefficients $N_q(k)$ are related to the N{\o}rlund coefficients $g_k^{q+1}$ \cite[(3.2a)]{Elena2021newidentity} by:
\begin{align}
\forall k \in \NN, \qquad N_q(k):=\frac{\Gamma(-\nu')}{(1+\nu')_k} g_k^{q+1} \quad \text{ so, in particular } \quad N_q(0):= \Gamma(-\nu').
\label{valeur N(0)}
\end{align}
We do not reproduce the expression for the $g_k^{q+1}$ because we will not need it in what follows.
\bigskip

We will make a change of variable in this equality.\\ 
Let $\theta \in \RR^{*}$ be such that $|\theta|<\frac{\pi}{\kappa}$. We denote the set of $\kappa$-th roots of $-1$ lying in $W_{\theta}$ by:
\begin{align}
\mathbb{U}^{\theta}_{\kappa}(-1)\!&:=\!\left\{\exp\left(\frac{\ii\pi}{\kappa}(2m+1)\right), m \in \ZZ ~\text{ and }-\pi-\theta < \frac{\pi}{\kappa}(2m+1) < \pi-\theta \right\} \! \subset W_{\theta} \nonumber \\
&=\!\left\{\rho_m~, \pi-\theta > \frac{\pi}{\kappa}(2m+1) > 0 \right\} \cup \left\{\rho_m e^{-2\ii\pi}~, 2\pi> \frac{\pi}{\kappa}(2m+1) > \pi-\theta \right\} \label{def U theta -1}
\end{align}
The point here is that throughout the proof, we agree that $\arg(\rho_m)=\frac{\pi}{\kappa}(2m+1)$. Here any element $\rho \in \mathbb{U}^{\theta}_{\kappa}(-1) \subset W_{\theta}$ satisfies $-\pi-\theta < \arg(\rho) < \pi-\theta$, so we write either $\rho=\rho_m$ or $\rho=\rho_m e^{-2\ii\pi}$ according to $m$, since we have either $\arg(\rho)=\frac{\pi}{\kappa}(2m+1)$ or $\arg(\rho)=\frac{\pi}{\kappa}(2m+1)-2\pi$.
\bigskip

Let $\rho \in \mathbb{U}^{\theta}_{\kappa}(-1)$. We shall use the following observation: \\
$z$ is close to $\rho \iff \varepsilon:=z-\rho$ is close to $0  \implies y:=\left(\frac{\rho}{z}\right)^{\kappa}$ is close to $1$.
\bigskip

There exists a ball $\mathfrak{B}$ centred at $(1+\eta)\rho$, with $\eta>0$ and a radius small enough to be included in $W_{\theta}$, such that for $ z \in \mathfrak{B} \subset W_{\theta}$ we have $|z|>1$:
\begin{align*}
|y|=&\left|\frac{\rho}{z}\right|^{\kappa} < 1 \\
\text{ and } \quad |1-y|=&\frac{|z^{\kappa}-\rho^{\kappa}|}{|z|^{\kappa}}
=\frac{|z-\rho|\left|\sum_{j=0}^{\kappa-1}z^{\kappa-1-j}\rho^{j}\right|}{|z|^{\kappa}}\\
\le & \frac{|z-\rho|\sum_{j=0}^{\kappa-1}|z|^{\kappa-1-j}}{|z|^{\kappa}} \le \frac{|z-\rho|\,\kappa |z|^{\kappa-1}}{|z|^{\kappa}} <\kappa |z-\rho| < 1.
\end{align*} 
Moreover, for $ z \in \mathfrak{B}$, we have $\arg(z-\rho) \simeq \arg(\rho) \simeq \arg(z)$ and we choose:
\begin{align*}
y&=\left(\frac{\rho}{z}\right)^{\kappa} \text{  with  } \arg(y)=\kappa(\arg(\rho)-\arg(z)) \simeq 0 \\
\text{and }~1-y&= z^{-\kappa} (z^{\kappa}-\rho^{\kappa})= z^{-\kappa}(z-\rho)(z^{\kappa-1}+z^{\kappa-2}\rho+ \ldots +\rho^{\kappa-1})\\
\text{  with  } & \arg(1-y) \simeq -\kappa \arg(z)+\arg(z-\rho)+(\kappa-1)\arg(z) \simeq 0.
\end{align*}
Thus, the change of variable $y=\left(\frac{\rho}{z}\right)^{\kappa}$ is legitimate on $\mathfrak{B}$ and provides a complex number $y$ to which (\ref{resultat elena}) applies; then we extend the equality obtained on $W_{\theta}$ by analytic continuation.\\
Therefore, for $z \in W_{\theta}$, close to $\rho$, where $\theta \in \RR^{*}$ is such that $|\theta|<\frac{\pi}{\kappa}$, we have:
\begin{align}
&\frac{\prod\limits_{j=1}^{n} \Gamma(a_{j})^{m_j}\prod\limits_{j=1}^{\kappa} \Gamma(\frac{j}{\kappa})}{\prod\limits_{j=1}^{q} \Gamma(b_{j})}\pFq{q+1}{q}{a_1,\ldots, a_n, 1/\kappa, \ldots,\kappa/\kappa}{b_1, \ldots, b_q}{\left(\frac{\rho}{z}\right)^{\kappa}} \nonumber \\
& = \left(1-\left(\frac{\rho}{z}\right)^{\kappa}\right)^{\nu'}\sum\limits_{k=0}^{+\infty} N_q(k)\left(1-\left(\frac{\rho}{z}\right)^{\kappa}\right)^{k}+ \oo(hol(\rho)) \label{formule elena}
\end{align}
where $\oo(hol(\rho))$ means up to a function holomorphic in a neighbourhood of $\rho$. Furthermore, when $z$ is close to $\rho$, recall that $\varepsilon=z-\rho$ is close to $0$ so that:
\begin{align}
1-\left(\frac{\rho}{z}\right)^{\kappa}&=1-\left(\frac{z}{\rho}\right)^{-\kappa}=1-\left(1+\frac{\varepsilon}{\rho}\right)^{-\kappa}\label{exp 1 z K}\\
&=-\sum\limits_{m=1}^{+\infty}\frac{(-1)^{m}(\kappa)_m}{m!}\left(\frac{\varepsilon}{\rho}\right)^{m}\nonumber\\
&=\frac{\kappa \varepsilon}{\rho}\left(1+\sum\limits_{m=1}^{+\infty}\frac{(-1)^{m}(\kappa+1)_m}{(m+1)!}\left(\frac{\varepsilon}{\rho}\right)^{m}\right) \label{exp 2 z K}
\end{align}
where all terms have argument $\simeq 0$ for $z \in \mathfrak{B}$, since $\arg\left(\frac{\varepsilon}{\rho}\right) = \arg\left(\frac{z-\rho}{\rho}\right) \simeq 0$, so all these equalities are correct. Thus, on the one hand, by (\ref{exp 2 z K}) and (\ref{def bell non complet}):
\begin{align}
\left(1-\left(\frac{\rho}{z}\right)^{\kappa}\right)^{\nu'}&=\left(\frac{\kappa \varepsilon}{\rho}\right)^{\nu'}\sum\limits_{\ell=0}^{+\infty}\frac{(-1)^{\ell}(-\nu')_{\ell}}{\ell!}\left(\sum\limits_{m=1}^{+\infty}\frac{(-1)^{m}(\kappa+1)_m}{(m+1)!}\left(\frac{\varepsilon}{\rho}\right)^{m}\right)^\ell \nonumber \\
&=\left(\frac{\kappa \varepsilon}{\rho}\right)^{\nu'}\sum\limits_{\ell=0}^{+\infty}(-1)^{\ell}(-\nu')_{\ell}\sum\limits_{s=\ell}^{+\infty} \frac{B_{s,\ell}\left(\frac{(-1)^{1}(\kappa+1)_1}{2},\frac{(-1)^{2}(\kappa+1)_2}{3},\ldots\right)}{s!}\left(\frac{\varepsilon}{\rho}\right)^s \nonumber \\
&=\left(\frac{\kappa \varepsilon}{\rho}\right)^{\nu'}\sum\limits_{s=0}^{+\infty}\mu_s \left(\frac{\varepsilon}{\rho}\right)^s \label{expression elena avec mu s}\\
\text{where } ~~ \mu_s:&= \sum\limits_{\ell=0}^{s}  \frac{(-1)^{\ell}(-\nu')_{\ell}}{s!}B_{s,\ell}\left(\frac{(-1)^{1}(\kappa+1)_1}{2},\frac{(-1)^{2}(\kappa+1)_2}{3},\ldots\right) \label{dk eq A}.
\end{align}
On the other hand, by (\ref{exp 1 z K}), we have:
\begin{align*}
\left(1-\left(\frac{\rho}{z}\right)^{\kappa}\right)^{k}\!\! =\!\sum_{j=0}^{k}{k \choose j}(-1)^{j}\left(1+\frac{\varepsilon}{\rho}\right)^{-\kappa j}\!\!\!=\!\sum_{j=0}^{k}{k \choose j}(-1)^{j}\sum\limits_{m=0}^{+\infty}\frac{(-1)^{m}(\kappa j)_{m}}{m!}\left(\frac{\varepsilon}{\rho}\right)^{m}
\end{align*}
so that
\begin{align}
\sum\limits_{k=0}^{+\infty} N_q(k)\left(1-\left(\frac{\rho}{z}\right)^{\kappa}\right)^{k}&=\sum\limits_{k=0}^{+\infty} N_q(k)\sum_{j=0}^{k}{k \choose j}(-1)^{j}\sum\limits_{m=0}^{+\infty}\frac{(-1)^{m}(\kappa j)_{m}}{m!}\left(\frac{\varepsilon}{\rho}\right)^{m}\nonumber \\
&=\sum\limits_{m=0}^{+\infty} \delta_m \left(\frac{\varepsilon}{\rho}\right)^{m}
\nonumber \\
\text{where } ~~ \delta_m:&=\frac{(-1)^{m}}{m!}\sum\limits_{k=0}^{+\infty} N_q(k)\sum_{j=0}^{k}{k \choose j}(-1)^{j}(\kappa j)_{m} \label{dk eq B}.
\end{align}
Using (\ref{expression elena avec mu s}) we obtain:
\begin{align*}
\left(1-\left(\frac{\rho}{z}\right)^{\kappa}\right)^{\nu'}\sum\limits_{k=0}^{+\infty} N_q(k)\left(1-\left(\frac{\rho}{z}\right)^{\kappa}\right)^{k}=&\left(\frac{\kappa \varepsilon}{\rho}\right)^{\nu'}\sum\limits_{s=0}^{+\infty}\mu_s \left(\frac{\varepsilon}{\rho}\right)^s\sum\limits_{m=0}^{+\infty} \delta_m \left(\frac{\varepsilon}{\rho}\right)^{m}\\
=& \left(\frac{\kappa \varepsilon}{\rho}\right)^{\nu'}\sum\limits_{m=0}^{+\infty} \sum\limits_{s=0}^{m}\mu_s \delta_{m-s} \left(\frac{\varepsilon}{\rho}\right)^{m}.
\end{align*}
Now $\frac{1}{z}=\frac{1}{\rho}\sum\limits_{i=0}^{+\infty}(-1)^{i}\left(\frac{\varepsilon}{\rho}\right)^{i}$ since in $\mathfrak{B}$ we have $\arg\left(\frac{1}{z}\right) \simeq \arg\left(\frac{1}{\rho}\right)$ and $\arg\left(1+\sum\limits_{i=1}^{+\infty}(-1)^{i}\left(\frac{\varepsilon}{\rho}\right)^{i}\right) \simeq 0$, so that:
\begin{align}
& \frac{1}{z}\left(1-\left(\frac{\rho}{z}\right)^{\kappa}\right)^{\nu'}\sum\limits_{k=0}^{+\infty} N_q(k)\left(1-\left(\frac{\rho}{z}\right)^{\kappa}\right)^{k}\nonumber\\
=~~ &\frac{1}{\rho}\left(\sum\limits_{i=0}^{+\infty}(-1)^{i}\left(\frac{\varepsilon}{\rho}\right)^{i}\right)\left(\frac{\kappa \varepsilon}{\rho}\right)^{\nu'}\sum\limits_{m=0}^{+\infty} \sum\limits_{s=0}^{m}\mu_s \delta_{m-s} \left(\frac{\varepsilon}{\rho}\right)^{m} \nonumber \\
=~~ & \frac{1}{\rho}\left(\frac{\kappa \varepsilon}{\rho}\right)^{\nu'}\sum\limits_{i=0}^{+\infty} d_i \left(\frac{\varepsilon}{\rho}\right)^{i} \label{expression elena avec di}\\
\text{where } ~~ d_i :&=\sum\limits_{m=0}^{i} \sum\limits_{s=0}^{m}\mu_s \delta_{m-s} (-1)^{i-m}. \label{dk eq C}
\end{align}
Finally, we obtain for every $z \in W_{\theta}$ and $\theta \in \RR^{*}$ such that $|\theta|<\frac{\pi}{\kappa}$:
\begin{align}
g(z)=&~ \frac{1}{z}\left(\pFq{q+1}{q}{a_1,\ldots, a_n, 1/\kappa, \ldots,\kappa/\kappa}{b_1, \ldots, b_q}{-\left(\frac{1}{z}\right)^{\kappa}} - 1\right) \qquad ~\text{  by } (\ref{def g q+1Fq}) \text{ and Remark } \ref{rem passage de C a W theta pour direction 0} \nonumber\\
=& ~ \frac{1}{z}\frac{\prod\limits_{j=1}^{q} \Gamma(b_{j})}{\prod\limits_{j=1}^{n} \Gamma(a_{j})^{m_j}\prod\limits_{j=1}^{\kappa} \Gamma(\frac{j}{\kappa})}\left(\left(1-\left(\frac{\rho}{z}\right)^{\kappa}\right)^{\nu'}\sum\limits_{k=0}^{+\infty} N_q(k)\left(1-\left(\frac{\rho}{z}\right)^{\kappa}\right)^{k}\right)+ \oo(hol(\rho)) \nonumber\\
& \hspace{10.4cm} \text{  by } (\ref{formule elena}) \text{ and } \rho^{\kappa}=-1 \nonumber\\
=&~ \frac{\prod\limits_{j=1}^{q} \Gamma(b_{j})}{\prod\limits_{j=1}^{n} \Gamma(a_{j})^{m_j}\prod\limits_{j=1}^{\kappa} \Gamma(\frac{j}{\kappa})}~\frac{1}{\rho}\left(\frac{\kappa \varepsilon}{\rho}\right)^{\nu'}\sum\limits_{i=0}^{+\infty} d_i \left(\frac{\varepsilon}{\rho}\right)^{i}+ \oo(hol(\rho)) \quad \text{ by } (\ref{expression elena avec di}) \nonumber \\
=&~ \varpi(\rho)~ (z-\rho)^{\nu'}\sum\limits_{i=0}^{+\infty} \frac{d_i}{\rho^{i}} \left(z-\rho\right)^{i}+ \oo(hol(\rho)) \label{g par elena formule}
\end{align}
where:
\begin{align}
\varpi(\rho) := \frac{\prod\limits_{j=1}^{q} \Gamma(b_{j})}{\prod\limits_{j=1}^{n} \Gamma(a_{j})^{m_j}\prod\limits_{j=1}^{\kappa} \Gamma(\frac{j}{\kappa})}~\frac{1}{\rho}\left(\frac{\kappa}{\rho}\right)^{\nu'}. \label{def varpi elena}
\end{align}

We thus obtain an expression of $g(z)$, up to a holomorphic function in a neighbourhood of $\rho \in \mathbb{U}^{\theta}_{\kappa}(-1)$. Recall from (\ref{def U theta -1}) that $\rho=\rho_m$ if $0<\frac{\pi}{\kappa}(2m+1) <\pi-\theta $ and $\rho=\rho_m e^{-2\ii\pi}$ if $ \pi-\theta <\frac{\pi}{\kappa}(2m+1)<2\pi$. In the first case, Eq. (\ref{g par elena formule}) provides directly an expression of $g(z)$, up to a holomorphic function in a neighbourhood of $\rho_m$.
\bigskip

Moreover, in the second case, $ \pi-\theta <\frac{\pi}{\kappa}(2m+1)<2\pi$, we have:
\begin{align*}
(z-\rho_m e^{-2\ii\pi})^{\nu'}=\left(z-\rho_m\right)^{\nu'}
\end{align*}
because $\arg(z-\rho_m e^{-2\ii\pi})=\arg(z-\rho_m) \simeq \arg(\rho_m e^{-2\ii\pi})$ for $z \in \mathfrak{B}$.\\
Thus, in this case, Eq. (\ref{g par elena formule}) yields:
\begin{align*}
g(z)=&~ \varpi(\rho_m e^{-2\ii\pi})~ (z-\rho_m e^{-2\ii\pi})^{\nu'}\sum\limits_{i=0}^{+\infty} \frac{d_i}{(\rho_m e^{-2\ii\pi})^{i}} \left(z-\rho_m e^{-2\ii\pi}\right)^{i}+ \oo(hol(\rho_m e^{-2\ii\pi}))\\
=&~\varpi(\rho_m e^{-2\ii\pi})~ (z-\rho_m)^{\nu'}\sum\limits_{i=0}^{+\infty} \frac{d_i}{\rho_m^{i}} \left(z-\rho_m\right)^{i}+ \oo(hol(\rho_m))\\
=&~\varpi(\rho_m)(e^{2\ii\pi})^{\nu'} ~(z-\rho_m)^{\nu'}\sum\limits_{i=0}^{+\infty} \frac{d_i}{\rho_m^{i}} \left(z-\rho_m\right)^{i}+ \oo(hol(\rho_m)) \quad \text{ by } (\ref{def varpi elena})
\end{align*}
We have found an expression of $g(z)$, up to a holomorphic function in a neighbourhood of all the $\rho_m \in \mathbb{U}_{\kappa}(-1)$. Thus, for $\theta \in \RR^{*}$ such that $|\theta|<\frac{\pi}{\kappa}$, we deduce the functions $h^{\rho_m}$ of (\ref{thm applique h0 h1 def}), by (\ref{thm E_dev avec lambda def h}) and Remark \ref{rem à holo près}. We indeed recover:
\begin{align*}
\forall & \rho_m \in \mathbb{U}_{\kappa}(-1), \quad h^{\rho_m}(z)= ~\varpi_m(\theta)~ z^{\nu'+1} \sum\limits_{k=0}^{+\infty}\frac{d_k}{\rho_m^{k}~\Gamma(-\nu'-k)}z^{k}\\
\text{where}\quad \quad &\varpi_m(\theta):= \varpi(\rho_m)  \delta_m(\theta):=\left\{
    \begin{array}{ll}
        \varpi(\rho_m) & \mbox{if } 0 < \frac{\pi}{\kappa}(2m+1) < \pi-\theta \\
        \varpi(\rho_m)e^{2\ii\pi\nu'} & \mbox{if } \pi-\theta < \frac{\pi}{\kappa}(2m+1) < 2\pi
    \end{array}
\right..
\end{align*}
\begin{flushright}
$\blacksquare$
\end{flushright}
\end{dem}

\subsection{A simplified expression for the $h^{\rho_m}$}

In this subsection, we simplify the expression (\ref{h p selon elena}) obtained in the previous subsection, using a result of Volkmer \cite[p. 1]{VolkmerpFq}; see also \cite{VolkmerpFp}. Next, we extend this expression of $h^{\rho_m}$ to all non-forbidden directions, by rotation invariance and uniqueness of the asymptotic expansion. Only this simplified expression (\ref{hp toute direction}) of $h^{\rho_m}$ will be used in the rest of the proof of Theorem \ref{thm DA d avec répétition}.
\bigskip

\begin{lem}
\label{lem hp pour tout theta}
Let $\dd \in \ZZ$ and $\theta_0 \in \RR^{*}$ be such that $|\theta_0|<\frac{\pi}{\kappa}$. For $m \in [\![0,\kappa-1]\!]$, we denote by $\tau_m=\tau_m(\dd,\kappa) \in [\![0,\kappa-1]\!]$ the integer satisfying $\dd+m \equiv \tau_m \mod \kappa$. Then, in the asymptotic expansion (\ref{thm applique h0 h1 def}) in a large sector bisected by $\theta = \frac{2\pi\dd}{\kappa} + \theta_0$, we have:
\begin{equation}
h^{\rho_m}\left(\frac{1}{z}\right)= \varpi_{\tau_m}(\theta_0)~\sigma^{-\dd \nu} z^{\nu} \sum_{k=0}^{+\infty} c_k \left(\frac{1}{\rho_m z}\right)^{k}
\label{hp toute direction}
\end{equation}
with Notations \ref{notation 1 kappa nu sigma tau m rho m} and \ref{notation c_k}, and:
\begin{align}
\delta_{\tau_m}(\theta_0) &= \left\{
    \begin{array}{ll}
        1 & \mbox{if }  0 < \frac{\pi}{\kappa}(2\tau_m+1) < \pi-\theta_0  \\
        e^{-2\ii\pi\nu} & \mbox{if } \pi-\theta_0 < \frac{\pi}{\kappa}(2\tau_m+1) < 2\pi
    \end{array}
\right. \qquad \text{ as in } (\ref{def delta tau m theta0}),\nonumber\\
\varpi_{\tau_m}(\theta_0)&= \frac{\prod\limits_{j=1}^{q} \Gamma(b_j)}{\prod\limits_{j=1}^{n} \Gamma(a_{j})^{m_j}} \frac{(2\pi)^{\frac{1}{2}(p - q)}}{\sqrt{\kappa}}  \left(\frac{\rho_{\tau_m}}{\kappa}\right)^{\nu} \delta_{\tau_m}(\theta_0). \label{varpi tau m explicite} 
\end{align}
\end{lem}

The proof is based on the following theorem of Volkmer \cite[p. 1]{VolkmerpFq}, see also \cite{VolkmerpFp}, in which the symbol $\underset{z \to +\infty}\sim $ means that the asymptotic expansion is valid in a small sector ($\arg(z)$ close to $0$); all exponential contributions $e^{\rho z}$ with $\RE(\rho)<0$ are omitted.
\begin{thm}
\label{thm volkmer}
Let $p \leq q \in \NN $, $a_1, \dots, a_p \in \CC$ and $b_1, \dots, b_q \in \CC \setminus -\NN$. Then, \\
\begin{equation*}
\frac{\prod\limits_{j=1}^{p} \Gamma(a_j)}{\prod\limits_{j=1}^{q} \Gamma(b_j)} \pFq{p}{q}{a_1, \dots, a_p}{b_1, \dots, b_q}{z}
\underset{z \to +\infty}\sim  E_{p,q}(z)
\end{equation*}
with:
\begin{align}
E_{p,q}(z) &= (2\pi)^{\frac{1}{2}(p - q)} \kappa^{- \nu - \frac{1}{2}} 
e^{\kappa z^{1/\kappa}} 
\sum_{k=0}^{+\infty} c_k (\kappa z^{1/\kappa})^{\nu - k},\\
\text{where} \quad \nu &= \sum_{j=1}^{p} a_j - \sum_{j=1}^{q} b_j + \frac{1}{2}(q - p) \label{def nu volk}
\end{align}
and $\kappa = q - p + 1$. The coefficients $c_k$, the same as those of Notation \ref{notation c_k}, are determined recursively (when the $b_j$ are all distinct) by $c_0 = 1$ and:
\begin{equation}
c_k = -\frac{1}{k \kappa^\kappa} \sum_{m=0}^{k-1} c_m \, e_{k,m}
\label{def ck par recurrence}
\end{equation}
where:
\begin{equation}
e_{k,m} = \sum_{j=1}^{q+1} (1 - \nu - \kappa b_j + m)_{\kappa + k - m}
\frac{\prod_{r=1}^{p} (a_r - b_j)}{
\prod_{\substack{r = 1 \\ r \ne j}}^{q+1} (b_r - b_j)
} \hspace{1.5cm} \text{ with  } b_{q+1} = 1. 
\label{def e k m pour ck}
\end{equation}
\end{thm}
Volkmer gives also (without any hypothesis on the $b_j$) an explicit formula for the $c_k$ when $\kappa=1$ \cite[Eq. (16), p. 8]{VolkmerpFp}:
\begin{equation}
c_k = \sum_{\substack{k_1 + \ldots + k_q= k}} \frac{ (1 - a_q)_{k_q} \prod_{j=1}^{q-1}\bigl(b_{j+1} - a_j\bigr)_{k_j}\prod_{j=1}^{q}\bigl(B_j + K_{j-1}\bigr)_{k_j}
}{\prod_{j=1}^{q} k_j!}
\label{def ck quand K = 1}
\end{equation}
and when $\kappa>1$ \cite[Eq. (26), p. 7]{VolkmerpFq}:
\begin{equation}
c_k = \sum_{n=0}^{k} \kappa^{n} s_{n} r_{k-n,n} (n- \nu)_{k-n} 
\label{def ck}
\end{equation}
where:
\begin{align}
s_{n} &= \sum_{\substack{k_1 + \ldots + k_{q-1} = n}} \prod_{j=1}^{q-1} \frac{(\alpha_{j+1} + \beta_{j+1} - \alpha_{j})_{k_j} (B_j + K_{j-1})_{k_j}}{k_j!} \\
r_{m,n} &= \sum_{\substack{k_1 + \ldots + k_{\kappa-1} = m}} \prod_{j=1}^{\kappa-1} \frac{(1 + \nu - n)_{k_j}}{k_j! (1 - \sigma^j)^{k_j}} \\
\sigma &= e^{2\pi i/\kappa}\\
\alpha_j & = \begin{cases}
a_j & \text{if } j \in [\![1,p]\!] \\
\frac{q - j + 1}{\kappa} & \text{if } j \in [\![p+1,q]\!] \\
\end{cases}\\
\beta_j &= b_j - \alpha_j \\
B_j&=\sum_{m=1}^{j} \beta_m ~\text{ and }~ K_j=\sum_{m=1}^{j}k_m.
\end{align}\\
In particular, Volkmer \cite[Theorem 3.1]{VolkmerpFp} gives an expression for the $c_k$ in the case $p=q=2$:
\begin{equation}
\label{c_k cas 2 2}
c_k = \sum_{j=0}^{k} 
\frac{(b_2 - a_1)_j (b_1 - a_1)_j (1 - a_2)_{k-j} (b_1 + b_2 - a_1 - a_2 + j)_{k-j}}{j!(k - j)!}.
\end{equation}
\bigskip

\begin{rem}
\label{rem simplifier c_k sans succès}
I tried, without success, to simplify the $c_k$. Their expression is related to the connection formulas linking hypergeometric functions evaluated at $1-z$ to others evaluated at $z$ (see \cite{Buhring1992, Buhring2004, Elena2021newidentity} and the proof of Lemma \ref{lem hp pour tout theta avec Nk} above). This is related (via the Laplace transform, see \cite{qureshi2015transformelaplace, poudel2023transformelaplace}) to expressing the product by the exponential function of a hypergeometric function as a sum of hypergeometric functions. This is something we still do not know how to do except in rare cases, such as for the Kummer transformation \cite{produitpFq}. If a simplification exists, it might involve generalized hypergeometric functions as in \cite{pFqkgeneretude, pFqkgener, pFqkgamma, Besselgeneralised, hypgeneralise2arg}.
\end{rem}
\bigskip

\textbf{Proof of Lemma \ref{lem hp pour tout theta}.} We will use Volkmer's Theorem \ref{thm volkmer} to find a simpler expression of the $h^\rho$. Indeed, for every $\rho \in \mathbb{U}_{\kappa}(-1)$, Theorem \ref{thm volkmer} gives:
\begin{align*}
\frac{\prod\limits_{j=1}^{n} \Gamma(a_{j})^{m_j}}{\prod\limits_{j=1}^{q} \Gamma(b_j)} \pFq{p}{q}{a_1, \dots, a_p}{b_1, \dots, b_q}{\left(\frac{\rho z}{\kappa}\right)^\kappa}
\underset{z \to \rho^{-1}\infty}\sim  E_{p,q}\left(\left(\frac{\rho z }{\kappa}\right)^\kappa\right)
\end{align*}
Choosing $\rho=\rho_0=e^{\frac{\ii\pi}{\kappa}}$, we have $\rho^{-1}=e^{-\frac{\ii\pi}{\kappa}}$, so that $\rho^{-1}$ lies in any large sector bisected by $\theta=\frac{-\pi}{2\kappa}$. Thus, by uniqueness of the dominant term in the asymptotic expansion (\ref{thm applique h0 h1 def}), in the direction $e^{-\frac{\ii\pi}{\kappa}}\infty$, we have: 
\begin{align*}
\frac{\prod\limits_{j=1}^{n} \Gamma(a_{j})^{m_j}}{\prod\limits_{j=1}^{q} \Gamma(b_j)}e^{\rho z} h^{\rho}\left(\frac{1}{z}\right)&=E_{p,q}\left(\left(\frac{\rho z}{\kappa}\right)^{\kappa}\right)\\
&= (2\pi)^{\frac{1}{2}(p - q)} \kappa^{- \nu - \frac{1}{2}} 
e^{\rho z} 
\sum_{k=0}^{+\infty} c_k (\rho z)^{\nu - k}\\
&= e^{\rho z} (2\pi)^{\frac{1}{2}(p - q)} \kappa^{-\frac{1}{2}}  \left(\frac{\rho z}{\kappa}\right)^{\nu}\sum_{k=0}^{+\infty} c_k \left(\frac{1}{\rho z}\right)^{k}.
\end{align*}
Thus, for $\rho=\rho_0$, using (\ref{h p selon elena}) and (\ref{def varpi m theta}) applied to a large sector bisected by $\theta=\frac{-\pi}{2\kappa}$, we get:
\begin{align}
\frac{\prod\limits_{j=1}^{n} \Gamma(a_{j})^{m_j}}{\prod\limits_{j=1}^{q} \Gamma(b_j)}\frac{~\varpi(\rho)~}{z^{\nu'+1}}\sum\limits_{k=0}^{+\infty}\frac{d_k}{\rho^{k}~\Gamma(-\nu'-k)}\frac{1}{z^{k}}= (2\pi)^{\frac{1}{2}(p - q)} \kappa^{-\frac{1}{2}}  \left(\frac{\rho z}{\kappa}\right)^{\nu}\sum_{k=0}^{+\infty} c_k \left(\frac{1}{\rho z}\right)^{k}
\label{egalité h p}
\end{align}
Now, by (\ref{duplication gamma}) with $z=\frac{1}{\kappa}$, we have:
\begin{align*}
\prod\limits_{j=1}^{\kappa} \Gamma\left(\frac{j}{\kappa}\right) =(2\pi)^{\frac{\kappa-1}{2}}\kappa^{-\frac{1}{2}}
\end{align*}
therefore, by (\ref{def varpi elena}) and Remark \ref{rem lien entre les nu}:
\begin{align}
\frac{\prod\limits_{j=1}^{n} \Gamma(a_{j})^{m_j}}{\prod\limits_{j=1}^{q} \Gamma(b_j)}~\varpi(\rho)~=~(2\pi)^{\frac{p-q}{2}}\kappa^{\frac{1}{2}}\frac{1}{\rho}\left(\frac{\kappa}{\rho}\right)^{\nu'}=~(2\pi)^{\frac{p-q}{2}}\kappa^{-\nu-\frac{1}{2}}\rho^{\nu}.
\label{simplification varpi elena}
\end{align}
Thus, by Remark \ref{rem lien entre les nu}, (\ref{egalité h p}) becomes:
\begin{align*}
\sum\limits_{k=0}^{+\infty}\frac{d_k}{\Gamma(-\nu'-k)}\left(\frac{1}{\rho z}\right)^{k}= \sum_{k=0}^{+\infty} c_k \left(\frac{1}{\rho z}\right)^{k}.
\end{align*}
This implies:
\begin{align}
\forall k \in \NN, \quad \frac{d_k}{\Gamma(-\nu'-k)}=c_k.
\label{ck = simplification dk}
\end{align}

Finally, by (\ref{h p selon elena}), (\ref{def varpi m theta}), (\ref{simplification varpi elena}), (\ref{ck = simplification dk}) and Remark \ref{rem lien entre les nu}, for $\theta \in \RR^{*}$ such that $|\theta|<\frac{\pi}{\kappa}$, we have:
\begin{align}
\forall \rho_m \in \mathbb{U}_{\kappa}(-1)&, \quad h^{\rho_m}\left(\frac{1}{z}\right) = \varpi_m(\theta)~ z^{\nu} \sum_{k=0}^{+\infty} c_k \left(\frac{1}{\rho_m z}\right)^{k} \label{hp explicite}\\
\text{where} \quad \varpi_m(\theta)&= \frac{\prod\limits_{j=1}^{q} \Gamma(b_j)}{\prod\limits_{j=1}^{n} \Gamma(a_{j})^{m_j}} \frac{(2\pi)^{\frac{1}{2}(p - q)}}{\sqrt{\kappa}}  \left(\frac{\rho_m}{\kappa}\right)^{\nu} \delta_m(\theta) \label{varpi m explicite} \\
\text{and} \quad  \delta_m(\theta) &= \left\{
    \begin{array}{ll}
        1 & \mbox{if }  0 < \frac{\pi}{\kappa}(2m+1) < \pi-\theta  \\
        e^{-2\ii\pi\nu} & \mbox{if } \pi-\theta < \frac{\pi}{\kappa}(2m+1) < 2\pi
    \end{array}
\right..
\label{delta m theta explicite}
\end{align}
\bigskip

We thus have computed explicitly the $h^{\rho_m}\left(\frac{1}{z}\right)$ for $\theta \in \RR^{*}$ such that $|\theta|<\frac{\pi}{\kappa}$. We will finish the proof of Lemma \ref{lem hp pour tout theta} by determining the $h^{\rho_m}$ for every non-forbidden direction.
\bigskip

By (\ref{def E}) and (\ref{thm applique h0 h1 def}), denoting $\sigma=e^{\frac{2\ii\pi}{\kappa}}$, we have the following two asymptotic expansions, since $E(z)$ is a holomorphic function of $z^{\kappa}$:
\begin{align*}
E&(z) \underset{z \to \infty} \approx h^{0}\left(\frac{1}{z}\right)+\sum_{\rho \in \mathbb{U}_{\kappa}(-1)} e^{\rho z} h^{\rho}\left(\frac{1}{z}\right)\\
&\rotatebox{90}{=} \\
E&(\sigma^{-\dd}z) \underset{z \to \infty}\approx h^{0}\left(\frac{1}{\sigma^{-\dd}z}\right)+\sum_{\rho \in \mathbb{U}_{\kappa}(-1)} e^{\rho \sigma^{-\dd} z} h^{\rho}\left(\frac{1}{\sigma^{-\dd} z}\right).
\end{align*}
We note that multiplying the $\rho \in \mathbb{U}_{\kappa}(-1)$ by $\sigma^{-\dd}$ produces a rotation on the summation index. Let us look for which $\rho' \in \mathbb{U}_{\kappa}(-1)$, we obtain, after this rotation, the term corresponding to $\rho_m$ which can be identified by way of the exponential. We therefore look for $\rho' \in \mathbb{U}_{\kappa}(-1)$ such that:
\begin{align*}
& e^{\rho' \sigma^{-\dd} z}=e^{\rho_m z} \iff \arg(\rho')+\arg(\sigma^{-\dd}) \equiv \arg(\rho_m) \mod 2\pi \\
& \iff \arg(\rho') \equiv \frac{\pi}{\kappa}(2(m+\dd)+1) \equiv \frac{\pi}{\kappa}(2 \tau_m +1) \mod 2\pi
\end{align*}
and since $\tau_m \in [\![0,\kappa-1]\!]$, we deduce $\rho'=\rho_{\tau_m} \in \mathbb{U}_{\kappa}(-1)$.\\
Thus, by uniqueness of the asymptotic expansion of $E(z)$, we indeed have:
\begin{align*}
h^{\rho_m}\left(\frac{1}{z}\right)&=h^{\rho_{\tau_m}}\left(\frac{1}{\sigma^{-\dd} z}\right)\\
&= \varpi_{\tau_m}(\theta_0)~ (\sigma^{-\dd}z)^{\nu} \sum_{k=0}^{+\infty} c_k \left(\frac{1}{\rho_{\tau_m} \sigma^{-\dd} z}\right)^{k}\\
&= \varpi_{\tau_m}(\theta_0)~ \sigma^{-\dd \nu}z^{\nu} \sum_{k=0}^{+\infty} c_k \left(\frac{1}{\rho_m z}\right)^{k} \quad \quad \text{by } (\ref{z0 puissance nu}).
\end{align*}
\begin{flushright}
$\blacksquare$
\end{flushright}

\section{End of the proof of Theorems \ref{thm DA alpha sans rep}, \ref{thm DA alpha avec rep}, \ref{thm DA d sans répétition} and \ref{thm DA d avec répétition}}

In this section we complete the proofs of Theorems \ref{thm DA alpha sans rep}, \ref{thm DA alpha avec rep}, \ref{thm DA d sans répétition} and \ref{thm DA d avec répétition}. To this end, we combine the results of the previous four steps, namely equations (\ref{def E}), (\ref{thm applique h0 h1 def}), (\ref{h0 explicite}), (\ref{h0 explicite avec B Psi dehors}) and (\ref{hp toute direction}), together with the following observation, which allows us to pass from $\dd$ to $-\dd$.

\begin{rem}
\label{passage d à -d}
By Remark \ref{rem passage de C à W theta}, equalities (\ref{h0 explicite}) and (\ref{h0 explicite avec B Psi dehors}), obtained in Section 4.6, give two explicit expressions of $h^{0}(z)$ corresponding to $\theta = - \frac{2 \pi\dd}{\kappa}-\theta_0$, where $\dd \in \ZZ$ and $|\theta_0|<\frac{\pi}{\kappa}$. To obtain an asymptotic expansion in the direction $\theta=\frac{2\pi}{\kappa}\dd+\theta_0$, it suffices to replace $\dd$ by $-\dd$ because $h^{0}(z)$ does not depend on $\theta_0$.
\end{rem}

Thus, in a large sector bisected by $\theta = \frac{2\pi\dd}{\kappa} + \theta_0$, a non-forbidden direction, we obtain  the following two expressions for the asymptotic expansion of the hypergeometric functions evaluated at
$-\left(\frac{z}{\kappa}\right)^{\kappa}$:
\begin{align*}
& \frac{\prod_{j=1}^{n}\Gamma(a_{j})^{m_j}}{\prod_{j=1}^{q}\Gamma(b_{j})} \pFq{p}{q}{a_1, \ldots, a_1,a_2, \ldots, a_2,  \ldots, a_n\ldots, a_n}{b_1, \ldots, b_q}{-\left(\frac{z}{\kappa}\right)^{\kappa}} \\
\underset{z \to \infty}\approx &\sum_{i = 1}^{n} \frac{(-1)^{m_i-1}}{(m_i-1)!} \frac{d^{m_i-1}}{ds^{m_i-1}} \Bigg( \left(\frac{\kappa \sigma^{\dd}}{z}\right)^{\kappa s} \frac{\prod_{j=1,j\neq i }^{n} \Gamma(a_j-s)^{m_j}}{\prod_{j=1}^{q} \Gamma(b_j-s)} \\
&\Gamma(s)\Gamma(s-a_i+1)^{m_i} \pFq{q+2}{p}{1,s,1+s-b_1,\ldots,1+s-b_q}{1+s-a_1,\ldots,1+s-a_n}{-\left(\frac{-\kappa}{z}\right)^{\kappa}} \Bigg)\Bigg|_{s=a_i}\\
&+\frac{(2\pi)^{\frac{1}{2}(p - q)}}{\sqrt{\kappa}}  \sum_{m=0}^{\kappa-1} e^{\rho_m z} \delta_{\tau_m}(\theta_0) \sigma^{-\dd\nu} \left(\frac{\rho_{\tau_m}}{\kappa}\right)^{\nu}z^{\nu} \sum_{k=0}^{+\infty} c_k \left(\frac{1}{\rho_m z}\right)^{k}\\
\underset{z \to \infty}\approx & \sum_{i = 1}^{n}\sum _{r=0}^{m_i-1} \left(\frac{\kappa}{z}\right)^{\kappa a_i} \frac{\Gamma(a_i) e^{2\ii\pi\dd a_i}}{r!(m_i-1-r)!}B_{m_i-1-r}(\Psi_{i,0}-2\ii\pi\dd,\Psi_{i,1},\ldots ,\Psi_{i,m_i-r-2})\\
& \frac{\prod_{j=1,j \neq i}^{n}\Gamma(a_j -a_i)^{m_j}}{\prod_{j=1}^{q} \Gamma(b_j -a_i)} \sum\limits_{k=0}^{+\infty} \frac{(a_i)_k \prod_{j=1}^{q} (1+a_i-b_j)_k}{k!^{m_i} \prod_{j=1,j \neq i}^{n} (1-a_j+a_i)^{m_j}_k}\left(-\left(\frac{-\kappa}{z}\right)^{\kappa}\right)^{k} \\
& B_{r}\left(P_{i,0}(k)-\kappa \log\left(\frac{\kappa}{z}\right),P_{i,1}(k),\ldots ,P_{i,r-1}(k)\right)\\ 
&+\frac{(2\pi)^{\frac{1}{2}(p - q)}}{\sqrt{\kappa}}  \sum_{m=0}^{\kappa-1} e^{\rho_m z} \delta_{\tau_m}(\theta_0) \sigma^{-\dd\nu}\left(\frac{\rho_{\tau_m}}{\kappa}\right)^{\nu}z^{\nu}\sum_{k=0}^{+\infty} c_k \left(\frac{1}{\rho_m z}\right)^{k}.
\end{align*}
\bigskip

As announced at the beginning of the plan of the proof (§ 4.3), we can now pass to the limit in the previous asymptotic expansion and extend this result to the cases where $\nu \in \ZZ$, where a difference $b_j-a_i \in \NN$, or some parameters $a_1, \ldots, a_n, b_{1},\ldots, b_{q} \in \frac{1}{\kappa}\ZZ \setminus -\NN$. Indeed, these passages to the limit do not give rise to any singularity.
\bigskip

Moreover, without changing the large sector, we can rewrite this expansion by replacing $z$ by $\kappa z$. This completes the proof of Theorem \ref{thm DA d avec répétition}.
\begin{flushright}
$\blacksquare$
\end{flushright}

\section{Additional results}
\label{section résultats complémentaires}

In this section, we propose three additional algebraic results related to the theorems and proofs of this chapter. The first one gives an explicit basis of formal solutions at infinity for a hypergeometric differential equation. The second one proposes a structural verification, suggested by \cite{fischler2014Gvaleurs}, giving explicitly a decomposition of the Laplace transform $g$ similar to (\ref{g(d)}) in which the functions have rational coefficients and the constants belong to $\mathbf{G}$. The third one verifies that the asymptotic expansion is indeed invariant under rotation.
\bigskip

Recall that, as in Theorem \ref{thm DA d avec répétition}, we assume that $ n \leq p \leq q$ are integers, and we set $\kappa=q-p+1 \in \NN^{*}$. Let $a_1, \ldots, a_n, b_{1},\ldots, b_{q} \in \QQ \setminus -\NN$. The $a_i$ are pairwise distinct, and each $a_i$ occurs $m_i$ times in the hypergeometric function considered, with $\sum_{i=1}^{n}m_i=p$. We assume that $a_i-b_j \notin \NN$ for all $i \in  [\![1,n]\!]$ and for all $j \in  [\![1,q]\!]$, and that $a_i-a_j \notin \ZZ$ for all distinct $i,j\in [\![1,n]\!]$.
\bigskip

\subsection{A basis of formal solutions at infinity for the hypergeometric differential equation}

In this subsection we expand Remark \ref{rem base à l'infini}. Using Notations \ref{notation 1 kappa nu sigma tau m rho m}, \ref{notation c_k}, \ref{notation psi et P} and the complete Bell polynomials defined in (\ref{def bell}), we prove the following result:

\begin{propo}
The family $((H_{i,r}), (H_m))$, defined in (\ref{def H i r avec d}) and (\ref{def H m avec d}) for every $ i \in [\![1, n]\!]$, $ r \in [\![0, m_i-1]\!]$ and $ m \in [\![0,\kappa-1]\!]$ by: 
\begin{align*}
H_{i,r}(z)&= z^{-\kappa a_i} \sum\limits_{k=0}^{+\infty} \frac{(a_i)_k \prod_{j=1}^{q} (1+a_i-b_j)_k}{k!^{m_i} \prod_{j=1,j \neq i}^{n} (1-a_j+a_i)^{m_j}_k}\left(-\left(\frac{-1}{z}\right)^{\kappa}\right)^{k} \nonumber \\
& \quad \quad B_{r}\left(P_{i,0}(k)-\kappa \log\left(\frac{1}{z}\right),P_{i,1}(k),\ldots ,P_{i,r-1}(k)\right) \\
\text{ and } \quad H_{m}(z)&= e^{\kappa \rho_m z}  z^{\nu} \sum_{k=0}^{+\infty} c_k \left(\frac{1}{\kappa \rho_m  z}\right)^{k}
\end{align*}
forms a basis of formal solutions at infinity of the differential operator defined by:
\begin{equation}
\label{operateur de pFq sans -1}
z \frac{d}{dz} \prod_{j=1}^q \left(z \frac{d}{dz}+ \kappa(b_j - 1)\right) +(\kappa z)^{\kappa} \prod_{i=1}^n \left(z \frac{d}{dz}+ \kappa a_i\right)^{m_i}.
\end{equation}
\end{propo}

\begin{dem}
On the one hand, the family consisting of the functions $H_{i,r}$ and $H_m$ has cardinality $\sum_{i=1}^{n}m_i+\kappa=q+1$. On the other hand, by ($\ref{Lpq eq pFq}$), $\pFq{p}{q}{a_1,\ldots, a_n}{b_1, \ldots, b_q}{y}$ is annihilated by:
\begin{equation*}
L_{p,q} = \delta \prod_{j=1}^q (\delta + b_j - 1) - y \prod_{i=1}^n (\delta + a_i)^{m_i}~~~~\text{where}~~ \delta := y \frac{d}{dy}.
\end{equation*}
Making the following change of variable:
\begin{align*}
y&=-z^{\kappa}\\
\frac{d}{dy}&=\frac{-1}{\kappa z^{\kappa-1}}\frac{d}{dz}\\
\delta &= \frac{z}{\kappa}\frac{d}{dz},
\end{align*}
we obtain that the differential operator defined in (\ref{operateur de pFq sans -1}), which has order $q+1$, annihilates $\pFq{p}{q}{a_1,\ldots, a_n}{b_1, \ldots, b_q}{-z^{\kappa}}$. 
\bigskip

Moreover, by construction \cite{fischler2016arithmetic} and by the preceding proof of theorem \ref{thm DA d avec répétition}, the functions $H_{i,r}$ and $H_m$ are solutions of the operator defined in (\ref{operateur de pFq sans -1}).
\bigskip

To prove that the family $((H_{i,r}), (H_m))$ is a basis of formal solutions at infinity, it suffices to show that its elements are linearly independent.
\bigskip

Consider complex numbers $\lambda_{i,r}$ and $\lambda_m$ such that:
\begin{equation*}
\sum_{i = 1}^{n}\sum _{r=0}^{m_i-1} \lambda_{i,r} H_{i,r} + \sum_{m=0}^{\kappa-1} \lambda_m H_m = 0.
\end{equation*}
Recall that 
\begin{equation}
\label{espaces de Hir et Hm}
H_{i,r} \in z^{-\kappa a_i} \mathbb{C}\left[\log\left(\frac{1}{z}\right)\right]\left[\left[\frac{1}{z^{\kappa}}\right]\right] \quad \text{and} \quad H_m \in e^{\kappa \rho_{m} z} z^{\nu} ~ \mathbb{C}\left[\left[\frac{1}{z}\right]\right].
\end{equation}
Since the spaces $e^{\rho z} \mathbb{C}\left[\log\left(\frac{1}{z}\right), z^{\nu} \right]\left[\left[\frac{1}{z}\right]\right]$, where $\nu \in \QQ$, are in direct sum for $\rho \in \qbar$ we deduce that:
\begin{equation*}
\forall m \in \intervv{0,\kappa-1}, \quad \lambda_m = 0.
\end{equation*}
The linear combination then reduces to:
\begin{equation*}
\sum_{i = 1}^{n}\sum _{r=0}^{m_i-1} \lambda_{i,r} H_{i,r} = 0.
\end{equation*}
Since, for $i \neq j$:
\begin{equation*}
\kappa a_i - \kappa a_j \notin \kappa\mathbb{Z}
\end{equation*}
the spaces $z^{-\kappa a_i} \mathbb{C}[\log(1/z)][[1/z^{\kappa}]]$ for $i \in \intervv{1,n}$ are in direct sum. Thus Eq. (\ref{espaces de Hir et Hm}) implies:
\begin{equation*}
\forall i \in \intervv{1,n}, \quad \sum _{r=0}^{m_i-1} \lambda_{i,r} H_{i,r} = 0.
\end{equation*}
Moreover, for fixed $i$, the functions $H_{i,r}$ are elements of $z^{-\kappa a_i} (\mathbb{C}[[1/z^{\kappa}]]) [\log(1/z)]$. 
By (\ref{bell x1 + alpha}), the degree of $H_{i,r}$ in $\log(1/z)$ is $r$. Thus, the family  $(H_{i,r})_r$ is graded in degree with respect to $\log(1/z)$. We deduce:
\begin{equation*}
\forall i \in \intervv{1,n}, \forall r \in \intervv{0,m_i-1}, \quad  \lambda_{i,r} = 0 
\end{equation*}
The coefficients $\lambda_{i,r}$ and $\lambda_m$ are therefore all zero and the family $((H_{i,r}), (H_m))$ is free.
\begin{flushright}
$\blacksquare$
\end{flushright}
\end{dem}

\subsection{Arithmetic nature of the connection constants}
\label{sous-section omega(d) dans G}

In this subsection, we establish a result on arithmetic consistency. Following Remark \ref{rem les coeff ne sont pas dans G}, we verify explicitly here that it is possible to write, as expected \cite{fischler2014Gvaleurs}, a decomposition of $g$ similar to (\ref{g(d)}) with functions having rational coefficients and constants belonging to $\mathbf{G}$, the set of values of $G$-functions at algebraic points.
\bigskip

Indeed, starting from (\ref{def f n+i}), (\ref{g(d)}), (\ref{w(d) n}), (\ref{w(d) K}) and using the properties of the digamma (\ref{def digamma}) and polygamma (\ref{def polygamma}) functions and of the complete Bell polynomials (\ref{def bell}), we deduce the following result:
\begin{lem}
Let $\dd \in \ZZ$. Then we have:
\label{lem g avec G et coeff rat}
\begin{align}
\forall z \in \CC^{*},\left| \arg(z)- \frac{2\pi}{\kappa} \dd \right|\! <\! \frac{\pi}{\kappa},~~ g(z)=\sum_{i=1}^{\kappa} \omega_{n+i,0}^{0}(\dd) f_{n+i,0}^{0}(z)+\sum_{i=1}^{n} \sum_{\w=0}^{m_i-1} \widehat{\omega_{i,\w}^{0}(\dd)} \widehat{f_{i,\w}^{0}(z)} \label{g(d) algébrique}
\end{align}
with:
\begin{align}
\widehat{\omega_{i,\w}^{0}(\dd)}&:= \sum _{r=0}^{m_i-1-\w}  \frac{(-\kappa)^{m_i-1-\w-r}\omega_{i,\w+r}^{0}(\dd)}{r!\w!} B_{r}\left(\chi_{i,0},\ldots ,\chi_{i,r-1}\right) \label{def omega i u chapeau}\\
\text{and} \quad \widehat{f_{i,\w}^{0}(z)}&:= z^{\kappa a_i-1} \sum_{k=0}^{+\infty} \frac{(a_i)_k \prod_{j=1}^{q} (1+a_i-b_j)_k}{(k!)^{m_i} \prod_{j=1,j \neq i}^{n} (1-a_j+a_i)^{m_j}_k \prod_{j=1}^{\kappa} (1-j/\kappa +a_i)_k} \nonumber \\
& \qquad \qquad \qquad B_{\w}(Q_{i,0}(k)-\kappa \log(z),Q_{i,1}(k),\ldots ,Q_{i,\w-1}(k))  (-z^{\kappa})^{k} \label{def f i u chapeau}
\end{align}
where the $\chi_{i,\ell}$ are defined in (\ref{def chi 0 pour S0}) and (\ref{def chi l pour Sl}) and the $Q_{i,\ell}(k)$ are defined in (\ref{def Q 0 pour S0}) and (\ref{def Q l pour Sl}) below. Moreover, the functions $f_{n+i,0}^{0}(z),~\widehat{f_{i,\w}^{0}(z)}$ have rational coefficients and the connection constants $\omega_{n+i,0}^{0}(\dd),~\widehat{\omega_{i,\w}^{0}(\dd)}$ belong to the ring $\mathbf{G}$.
\end{lem}

\begin{dem} Using Lemma \ref{lem g(d) dans C} and Notation \ref{notation omega g f i u}, we recall that:
\begin{equation}
\label{g(d) recopie}
g(z)=\sum_{i=1}^{n+\kappa} \sum_{\w=0}^{m_i-1} \omega_{i,\w}^{0}(\dd) f_{i,\w}^{0}(z) 
\end{equation}
with:
\begin{align*}
\forall i \in [\![1,n]\!], \forall \w \in [\![0,m_i-1]\!], \quad \omega_{i,\w}^{0}(\dd)&= \sigma^{-\dd\kappa a_i}  \omega_{i,m_i-1}^{0} \frac{\left(-2\ii\pi\frac{\dd}{\kappa}\right)^{m_i-1-\w}}{(m_i-1-\w)!} \\
\text{and} \quad \quad \forall i \in [\![1,\kappa]\!],\quad \omega_{n+i,0}^{0}(\dd)&=e^{\frac{-2\ii\pi}{\kappa}\dd i} ~ \omega_{n+i,0}^{0}. 
\end{align*}
\bigskip
Thus, we already have the part involving $\sum_{i=1}^{\kappa} \omega_{n+i,0}^{0}(\dd) f_{n+i,0}^{0}(z)$; let us obtain the other one. Indeed, on the one hand, by (\ref{psi(z+k)}), (\ref{psi(z-k)}) and (\ref{limite de S0}), for all $i \in \intervv{1,n}$ we have:
\begin{equation}
S^{0}(-a_i-k)=\chi_{i,0}+Q_{i,0}(k) \label{decomposition S0}
\end{equation}
with:
\begin{align}
\chi_{i,0}&:=-\sum_{j=1}^{q}\psi(b_j-a_i)+\sum_{j=1,j \neq i}^{n}m_j \psi(a_j-a_i)\nonumber \\
& \qquad+\sum_{j=1}^{\kappa}\psi(j/\kappa-a_i)-\psi(a_i)+m_i \psi(1) \label{def chi 0 pour S0}\\
\text{and} \quad Q_{i,0}(k)&:=\sum_{t=1}^{k}\Bigg(\sum_{j=1}^{q}\frac{1}{b_j-a_i-t}-\sum_{j=1,j \neq i}^{n} \frac{m_j}{a_j-a_i-t}\nonumber \\
& \qquad -\sum_{j=1}^{\kappa}\frac{1}{j/\kappa-a_i-t}-\frac{1}{a_i+t-1}+\frac{m_i}{t}\Bigg).\label{def Q 0 pour S0}
\end{align}
On the other hand, by (\ref{polygamma(z+k)}), (\ref{polygamma(z-k)}) and (\ref{limite de Sl}), for all $i \in \intervv{1,n}$ and $\ell \ge 1$ we have:
\begin{equation}
S^{\ell}(-a_i-k)=\chi_{i,\ell}+Q_{i,\ell}(k) \label{decomposition Sl}
\end{equation}
with:
\begin{align}
\chi_{i,\ell}&:=-\sum_{j=1}^{q}\psi_{\ell}(b_j-a_i) +\sum_{j=1,j \neq i}^{n}m_j \psi_{\ell}(a_j-a_i) \nonumber\\
&\quad +\sum_{j=1}^{\kappa}\psi_{\ell}(j/\kappa-a_i)-(-1)^{\ell}\psi_{\ell}(a_i)+m_i \psi_{\ell}(1) \label{def chi l pour Sl}\\
\text{and} \quad Q_{i,\ell}(k)&:= \ell!\sum_{t=1}^{k}\Bigg(\sum_{j=1}^{q}\frac{(-1)^{\ell}}{(b_j-a_i-t)^{\ell+1}}-\sum_{j=1,j \neq i}^{n} \frac{m_j(-1)^{\ell}}{(a_j-a_i-t)^{\ell+1}} \nonumber\\
&\hspace{2cm} -\sum_{j=1}^{\kappa}\frac{(-1)^{\ell}}{(j/\kappa-a_i-t)^{\ell+1}}-\frac{1}{(a_i+t-1)^{\ell+1}}+\frac{m_i}{t^{\ell+1}}\Bigg). \label{def Q l pour Sl} 
\end{align}
Thus, by (\ref{decomposition S0}), (\ref{decomposition Sl}) and (\ref{bell xi + yi somme}), we have:
\begin{align*}
&B_{\w-\ell}\left(S^{0}(-a_i-k), \dots, S^{\w-\ell-1}(-a_i-k)\right)=B_{\w-\ell}\left(\chi_{i,0}+Q_{i,0}(k), \dots, \chi_{i,\w-\ell-1}+Q_{i,\w-\ell-1}(k)\right)\\
&=\sum _{r=0}^{\w-\ell}{\w-\ell \choose r}B_{r}\left(\chi_{i,0},\ldots ,\chi_{i,r-1}\right)B_{\w-\ell-r}(Q_{i,0}(k),\ldots ,Q_{i,\w-\ell-r-1}(k)).
\end{align*}
Finally, by (\ref{def g i}) and (\ref{def f i}), we obtain, for every  $ i \in [\![1,n]\!]$ and $ \w \in [\![0,m_i-1]\!]$, that:
\begin{align*}
f_{i,\w}^{0}(z) &= \sum_{\ell=0}^{\w} \frac{(\log(z))^{\ell}}{\ell!} \sum_{k=0}^{+\infty}\frac{(a_i)_k \prod_{j=1}^{q} (1+a_i-b_j)_k (-\kappa)^{m_i-1-\w+\ell} }{(k!)^{m_i} \prod_{j=1,j \neq i}^{n} (1-a_j+a_i)^{m_j}_k \prod_{j=1}^{\kappa} (1-j/\kappa +a_i)_k (\w-\ell)!} \\
&\sum _{r=0}^{\w-\ell}{\w-\ell \choose r}B_{r}\left(\chi_{i,0},\ldots ,\chi_{i,r-1}\right)B_{\w-\ell-r}(Q_{i,0}(k),\ldots ,Q_{i,\w-\ell-r-1}(k))(-z^{\kappa})^{k} z^{\kappa a_i-1}\\
&= \sum _{r=0}^{\w} B_{r}\left(\chi_{i,0},\ldots ,\chi_{i,r-1}\right) \sum_{k=0}^{+\infty}\frac{(a_i)_k \prod_{j=1}^{q} (1+a_i-b_j)_k (-\kappa)^{m_i-1-\w} }{(k!)^{m_i} \prod_{j=1,j \neq i}^{n} (1-a_j+a_i)^{m_j}_k \prod_{j=1}^{\kappa} (1-j/\kappa +a_i)_k} \\
&\sum_{\ell=0}^{\w-r} \frac{(-\kappa \log(z))^{\ell}}{\ell!r!(\w-\ell-r)!} B_{\w-\ell-r}(Q_{i,0}(k),\ldots ,Q_{i,\w-\ell-r-1}(k))(-z^{\kappa})^{k} z^{\kappa a_i-1}\\
&= \sum _{r=0}^{\w} \frac{B_{r}\left(\chi_{i,0},\ldots ,\chi_{i,r-1}\right)}{r!(\w-r)!} \sum_{k=0}^{+\infty}\frac{(a_i)_k \prod_{j=1}^{q} (1+a_i-b_j)_k (-\kappa)^{m_i-1-\w} }{(k!)^{m_i} \prod_{j=1,j \neq i}^{n} (1-a_j+a_i)^{m_j}_k \prod_{j=1}^{\kappa} (1-j/\kappa +a_i)_k} \\
& B_{\w-r}(Q_{i,0}(k)-\kappa \log(z),Q_{i,1}(k),\ldots ,Q_{i,\w-r-1}(k))(-z^{\kappa})^{k} z^{\kappa a_i-1} \quad \text{ by } (\ref{bell x1 + alpha}).
\end{align*}
Summing over $\w$, we have:
\begin{align*}
\sum_{\w=0}^{m_i-1} \omega_{i,\w}^{0}(\dd) f_{i,\w}^{0}(z)
=&\sum _{r=0}^{m_i-1} \sum_{\w=0}^{m_i-1-r} \omega_{i,\w+r}^{0}(\dd) \frac{B_{r}\left(\chi_{i,0},\ldots ,\chi_{i,r-1}\right)}{r!\w!} z^{\kappa a_i-1} \\
&\sum_{k=0}^{+\infty} B_{\w}(Q_{i,0}(k)- \kappa \log(z),Q_{i,1}(k),\ldots ,Q_{i,\w-1}(k))\\
&\frac{(a_i)_k \prod_{j=1}^{q} (1+a_i-b_j)_k (-\kappa)^{m_i-1-\w-r} }{(k!)^{m_i} \prod_{j=1,j \neq i}^{n} (1-a_j+a_i)^{m_j}_k \prod_{j=1}^{\kappa} (1-j/\kappa +a_i)_k} (-z^{\kappa})^{k}\\
=&\sum_{\w=0}^{m_i-1} \sum _{r=0}^{m_i-1-\w} \omega_{i,\w+r}^{0}(\dd) \frac{B_{r}\left(\chi_{i,0},\ldots ,\chi_{i,r-1}\right)}{r!\w!} (-\kappa)^{m_i-1-\w-r} z^{\kappa a_i-1} \\
&\sum_{k=0}^{+\infty} B_{\w}(Q_{i,0}(k)-\kappa \log(z),Q_{i,1}(k),\ldots ,Q_{i,\w-1}(k))\\
& \frac{(a_i)_k \prod_{j=1}^{q} (1+a_i-b_j)_k}{(k!)^{m_i} \prod_{j=1,j \neq i}^{n} (1-a_j+a_i)^{m_j}_k \prod_{j=1}^{\kappa} (1-j/\kappa +a_i)_k} (-z^{\kappa})^{k}\\
=& \sum_{\w=0}^{m_i-1} \widehat{\omega_{i,\w}^{0}(\dd)} \widehat{f_{i,\w}^{0}(z)} \qquad \text{using } (\ref{def omega i u chapeau}) \text{ and } (\ref{def f i u chapeau}).
\end{align*}
Finally, (\ref{g(d) recopie}) becomes:
\begin{align*}
g(z)&=\sum_{i=1}^{n+\kappa} \sum_{\w=0}^{m_i-1} \omega_{i,\w}^{0}(\dd) f_{i,\w}^{0}(z)\nonumber\\
&=\sum_{i=1}^{\kappa} \omega_{n+i,0}^{0}(\dd) f_{n+i,0}^{0}(z)+\sum_{i=1}^{n} \sum_{\w=0}^{m_i-1} \omega_{i,\w}^{0}(\dd) f_{i,\w}^{0}(z)\nonumber\\
&=\sum_{i=1}^{\kappa} \omega_{n+i,0}^{0}(\dd) f_{n+i,0}^{0}(z)+\sum_{i=1}^{n} \sum_{\w=0}^{m_i-1} \widehat{\omega_{i,\w}^{0}(\dd)} \widehat{f_{i,\w}^{0}(z)}
\end{align*}
We indeed recover equation (\ref{g(d) algébrique}).
\bigskip

Thus, the function $g$ is expressed with the functions $f_{n+i,0}^{0}$ and $\widehat{f_{i,\w}^{0}}$ which have rational coefficients by (\ref{def f n+i}), (\ref{def g n+i}), (\ref{def f n+K}), (\ref{def g n+K}), (\ref{def f i u chapeau}), (\ref{def Q 0 pour S0}), (\ref{def Q l pour Sl}) and Remark \ref{rem coeff de bell}. We will prove now that the constants $\omega_{n+i,0}^{0}(\dd)$ and $\widehat{\omega_{i,\w}^{0}(\dd)}$ belong to $\GG$, the set of values of $G$-functions evaluated at algebraic points, which is consistent with \cite{fischler2014Gvaleurs}.
\bigskip

We know that $\GG$ contains the algebraic numbers and is stable under addition and multiplication. Therefore, by (\ref{def omega i u chapeau}), (\ref{def bell}), (\ref{w(d) n}), (\ref{w(d) K}) and (\ref{def omega n+K}), it suffices to show that for every $i \in [\![1,n]\!],~\omega_{i,m_i-1}^{0} \in \GG$, for every $i \in [\![1,\kappa-1]\!],~\omega_{n+i,0}^{0} \in \GG$ and that for every $\ell \in [\![0,m_i-1]\!],~\chi_{i,\ell} \in \GG$.
\bigskip

To begin with, by (\ref{def omega n+i}), since $\kappa=q-p+1$ and $\sum_{i=1}^{n}m_i=p$, we have for every $i \in [\![1,\kappa-1]\!]$:
\begin{align*}
\omega_{n+i,0}^{0}&= \left(\prod_{j=1}^{q}\frac{\Gamma(b_{j})}{\Gamma(b_j -\frac{i}{\kappa})}\right)\left(\prod_{j=1}^{n}\frac{\Gamma(a_j -\frac{i}{\kappa})^{m_j}}{\Gamma(a_{j})^{m_j}}\right)\left(\prod_{j=1, j \neq i}^{\kappa}\frac{\Gamma(\frac{j-i}{\kappa})}{\Gamma(\frac{j}{\kappa})}\right)\\
&= \left(\prod_{j=1}^{q}\frac{\Gamma(b_{j})\Gamma(-i/\kappa)}{\Gamma(b_j -\frac{i}{\kappa})}\right)\left(\prod_{j=1}^{n}\frac{\Gamma(a_j -\frac{i}{\kappa})^{m_j}}{\Gamma(a_{j})^{m_j}\Gamma(-i/\kappa)^{m_j}}\right)\left(\prod_{j=1, j \neq i}^{\kappa}\frac{\Gamma(\frac{j-i}{\kappa})}{\Gamma(\frac{j}{\kappa})\Gamma(-i/\kappa)}\right)\\
&=\frac{\prod_{j=1}^{q} B(b_j,-i/\kappa)}{\prod_{j=1}^{n}B(a_j,-i/\kappa)^{m_j}\prod_{j=1, j \neq i}^{\kappa}B(j/\kappa,-i/\kappa)} \in \GG
\end{align*}
since the values at rational numbers of the beta function (\ref{fonction beta def et prop}) are units of the ring $\GG$ \cite{fischler2014Gvaleurs}.\\
Similarly, by (\ref{def omega i}), we have for every $i \in [\![1,n]\!]$:
\begin{align*}
&\omega_{i,m_i-1}^{0}= \left(\prod_{j=1}^{q} \frac{\Gamma(b_{j})}{\Gamma(b_j -a_i)}\right)\left(\prod_{j=1,j \neq i}^{n}\frac{\Gamma(a_j -a_i)^{m_j}}{\Gamma(a_{j})^{m_j}}\right)\left(\prod_{j=1}^{\kappa}\frac{\Gamma(j/\kappa -a_i)}{\Gamma(\frac{j}{\kappa})}\right)\frac{1}{\Gamma(a_i)^{m_i-1}}\\
=&\prod_{j=1}^{q} \frac{\Gamma(b_{j})\Gamma(-a_i)}{\Gamma(b_j -a_i)}\prod_{j=1,j \neq i}^{n}\frac{\Gamma(a_j -a_i)^{m_j}}{\Gamma(a_{j})^{m_j}\Gamma(-a_i)^{m_j}}\prod_{j=1}^{\kappa}\frac{\Gamma(j/\kappa -a_i)}{\Gamma(\frac{j}{\kappa})\Gamma(-a_i)}\frac{1}{\Gamma(a_i)^{m_i-1}\Gamma(-a_i)^{m_i-1}}\\
=&\frac{\prod_{j=1}^{q} B(b_j,-a_i)}{\prod_{j=1,j \neq i}^{n} B(a_j,-a_i)^{m_j}\prod_{j=1}^{\kappa}B(j/\kappa,-a_i)}\left(\frac{-a_i}{B(a_i,1-a_i)}\right)^{m_i-1} \in \GG.
\end{align*}
At last, by (\ref{def polygamma}), for any $\ell \geq 1$, we have:
\begin{align*}
\forall a \in \QQ,\quad \psi_{\ell}(a)&= (-1)^{\ell+1} \ell! \sum_{k=0}^{+\infty} \frac{1}{(a + k)^{\ell+1}}=T_{\ell}(1)\\
\text{ where } \quad T_{\ell}(z)&= (-1)^{\ell+1} \ell! \sum_{k=0}^{+\infty} \frac{z^k}{(a + k)^{\ell+1}} \quad \text{ is a $G$-function}. 
\end{align*}
Consequently, the values of the polygamma functions at rational points belong to $\GG$, and by (\ref{def chi l pour Sl}), it follows that for every $\ell \geq 1$ and $i \in \intervv{1,n},~ \chi_{i,\ell} \in \GG$.\\
It remains to show that $\chi_{i,0} \in \GG$. By \cite[Eq. (2.2)]{fischlerPadova}, we have:
\begin{align*}
\forall ~ p_a \leq q_a \in \NN^*, \quad &\psi\left(\frac{p_a}{q_a}\right) = -\gamma - \log(q_a) - \sum_{n=1}^{q_a-1} \mu^{-np_a} \Li_1(\mu^n)\\
\text{where} \quad &\mu:= \exp\left(\frac{2\ii\pi}{q_a}\right) \quad \text{and} \quad \Li_1(z):=\sum_{n=1}^{+\infty}\frac{z^n}{n}.
\end{align*}
Therefore, for every $p_a \leq q_a \in \NN^*$ and for every $p_b \leq q_b \in \NN^*$, we have:
\begin{align*}
\psi\left(\frac{p_a}{q_a}\right)-\psi\left(\frac{p_b}{q_b}\right) &= \log(q_b)- \log(q_a) +\sum_{n=1}^{q_b-1} \mu^{-np_b} \Li_1(\mu^n)- \sum_{n=1}^{q_a-1} \mu^{-np_a} \Li_1(\mu^n)\\
&\in \GG \quad \text{because } z \mapsto \log(1-z) \text{ and } \Li_1 \text{ are } G\text{-functions}.
\end{align*}
Moreover, (\ref{def chi 0 pour S0}) can be written as a sum of $q+1$ differences of digamma functions evaluated at rational numbers, that can be brought back to rational numbers between $0$ and $1$ by formulas (\ref{psi(z+k)}) and (\ref{psi(z-k)}). Thus $\chi_{i,0} \in \GG$. Hence, we have indeed shown that all connection constants in Lemma \ref{lem g avec G et coeff rat} belong to $\GG$.
\begin{flushright}
$\blacksquare$
\end{flushright}
\end{dem}

\subsection{Invariance of the asymptotic expansion under rotation}

In this subsection, we prove the rotation invariance of the asymptotic expansions of Theorems \ref{thm DA alpha sans rep}, \ref{thm DA alpha avec rep}, \ref{thm DA d sans répétition} and \ref{thm DA d avec répétition}, mentioned in Remark \ref{rem invariance par rotation}.

\begin{dem} Let $\dd \in \ZZ$, and $\theta_0 \in \RR^{*}$ be such that $|\theta_0|<\frac{\pi}{\kappa}$. Let $z \in \CC^{*}$ be in a large sector bisected by $\theta=\frac{2\pi}{\kappa}\dd+\theta_0 $. Then, we have:
\begin{align*}
\pFq{p}{q}{a_1,\ldots, a_n}{b_1, \ldots, b_q}{-z_0^{\kappa}}=\pFq{p}{q}{a_1,\ldots, a_n}{b_1, \ldots, b_q}{-z^{\kappa}} \qquad \text{ where } z_0=z \sigma^{-\dd} \text{ and } \sigma = e^{2\pi i/\kappa};
\end{align*} 
moreover $z_0$ lies in a large sector bisected by $\theta_0$.
\bigskip

By (\ref{def C m}) and (\ref{def H m avec d}), we have:
\begin{align*}
\sum_{m=0}^{\kappa-1} C_{m}(0) H_{m}(z_0)&=
\sum_{m=0}^{\kappa-1} \frac{\prod_{j=1}^{q}\Gamma(b_{j})}{\prod_{j=1}^{p}\Gamma(a_{j})} \frac{(2\pi)^{\frac{1}{2}(p - q)}}{\sqrt{\kappa}}  \delta_{m}(\theta_0) \rho_{m}^{\nu} ~~ e^{\kappa \rho_m z_0}  z_0^{\nu} \sum_{k=0}^{+\infty} c_k \left(\frac{1}{\kappa \rho_m  z_0}\right)^{k}\\
&= \sum_{m=0}^{\kappa-1} \frac{\prod_{j=1}^{q}\Gamma(b_{j})}{\prod_{j=1}^{p}\Gamma(a_{j})} \frac{(2\pi)^{\frac{1}{2}(p - q)}}{\sqrt{\kappa}}  \delta_{m}(\theta_0) \rho_{m}^{\nu} ~~ e^{\kappa \rho_m z \sigma^{-\dd}}  z^{\nu} \sigma^{-\dd \nu} \sum_{k=0}^{+\infty} c_k \left(\frac{1}{\kappa \rho_m  z \sigma^{-\dd}}\right)^{k}.
\end{align*}
After the change of summation index $m \mapsto \tau_m$, we obtain
\begin{align*}
&= \sum_{m=0}^{\kappa-1} \frac{\prod_{j=1}^{q}\Gamma(b_{j})}{\prod_{j=1}^{p}\Gamma(a_{j})} \frac{(2\pi)^{\frac{1}{2}(p - q)}}{\sqrt{\kappa}}  \delta_{\tau_m}(\theta_0) \rho_{\tau_m}^{\nu} ~~ e^{\kappa \rho_{\tau_m} z \sigma^{-\dd}}  z^{\nu} \sigma^{-\dd \nu} \sum_{k=0}^{+\infty} c_k \left(\frac{1}{\kappa \rho_{\tau_m}  z \sigma^{-\dd}}\right)^{k}\\
&= \sum_{m=0}^{\kappa-1} \frac{\prod_{j=1}^{q}\Gamma(b_{j})}{\prod_{j=1}^{p}\Gamma(a_{j})} \frac{(2\pi)^{\frac{1}{2}(p - q)}}{\sqrt{\kappa}}  \delta_{\tau_m}(\theta_0) \sigma^{-\dd \nu} \rho_{\tau_m}^{\nu} ~~ e^{\kappa \rho_{m} z}  z^{\nu} \sum_{k=0}^{+\infty} c_k \left(\frac{1}{\kappa \rho_{m}  z}\right)^{k} \quad \text{since } \rho_{\tau_m}\sigma^{-\dd}=\rho_{m}\\
&=\sum_{m=0}^{\kappa-1} C_{m}(\dd) H_{m}(z).
\end{align*}

Let us show that the same holds for the part $\sum_{i = 1}^{n}\sum _{r=0}^{m_i-1} C_{i,r}(\dd) H_{i,r}(z)$.
\bigskip

Indeed, we have:
\begin{align*}
(z \sigma^{-\dd})^{-\kappa a_i}&=z^{-\kappa a_i} e^{2\ii\pi\dd a_i} \\
\text{and } \quad -\kappa \log\left(\frac{1}{z \sigma^{-\dd}}\right)&= -\kappa \log\left(\frac{1}{z}\right)-\kappa \log\left(\sigma^{\dd}\right) = -\kappa \log\left(\frac{1}{z}\right)- 2 \ii \pi \dd.
\end{align*}
By (\ref{def C i r avec d}) and (\ref{def H i r avec d}), we deduce:
\begin{align*}
&\sum_{i = 1}^{n}\sum _{r=0}^{m_i-1} C_{i,r}(0) H_{i,r}(z_0)\\
=& \sum_{i = 1}^{n}\sum _{r=0}^{m_i-1} \frac{\prod_{j=1}^{q}\Gamma(b_{j})}{\prod_{j=1}^{n}\Gamma(a_{j})^{m_j}} \frac{\prod_{j=1,j \neq i}^{n}\Gamma(a_j -a_i)^{m_j}}{\prod_{j=1}^{q} \Gamma(b_j -a_i)}\frac{\Gamma(a_i)}{r!(m_i-1-r)!} (z \sigma^{-\dd})^{-\kappa a_i}\\
& \quad  B_{m_i-1-r}(\Psi_{i,0},\Psi_{i,1},\ldots ,\Psi_{i,m_i-r-2})  \sum\limits_{k=0}^{+\infty} \frac{(a_i)_k \prod_{j=1}^{q} (1+a_i-b_j)_k}{k!^{m_i} \prod_{j=1,j \neq i}^{n} (1-a_j+a_i)^{m_j}_k}\left(-\left(\frac{-1}{z}\right)^{\kappa}\right)^{k} \\
& \quad B_{r}\left(P_{i,0}(k)-\kappa \log\left(\frac{1}{z \sigma^{-\dd}}\right),P_{i,1}(k),\ldots ,P_{i,r-1}(k)\right)\\
=& \sum_{i = 1}^{n}\sum _{r=0}^{m_i-1} \frac{\prod_{j=1}^{q}\Gamma(b_{j})}{\prod_{j=1}^{n}\Gamma(a_{j})^{m_j}} \frac{\prod_{j=1,j \neq i}^{n}\Gamma(a_j -a_i)^{m_j}}{\prod_{j=1}^{q} \Gamma(b_j -a_i)}\frac{\Gamma(a_i)}{r!(m_i-1-r)!} z^{-\kappa a_i} e^{2\ii\pi\dd a_i}\\
& \quad  B_{m_i-1-r}(\Psi_{i,0},\Psi_{i,1},\ldots ,\Psi_{i,m_i-r-2}) \sum\limits_{k=0}^{+\infty} \frac{(a_i)_k \prod_{j=1}^{q} (1+a_i-b_j)_k}{k!^{m_i} \prod_{j=1,j \neq i}^{n} (1-a_j+a_i)^{m_j}_k}\left(-\left(\frac{-1}{z}\right)^{\kappa}\right)^{k} \nonumber \\
& \quad B_{r}\left(P_{i,0}(k)-\kappa \log\left(\frac{1}{z}\right)- 2 \ii \pi \dd, P_{i,1}(k),\ldots ,P_{i,r-1}(k)\right)\\
=& \sum_{i = 1}^{n}\sum _{r=0}^{m_i-1} \frac{\prod_{j=1}^{q}\Gamma(b_{j})}{\prod_{j=1}^{n}\Gamma(a_{j})^{m_j}} \frac{\prod_{j=1,j \neq i}^{n}\Gamma(a_j -a_i)^{m_j}}{\prod_{j=1}^{q} \Gamma(b_j -a_i)}\frac{\Gamma(a_i)}{r!(m_i-1-r)!} z^{-\kappa a_i} e^{2\ii\pi\dd a_i}\\
& \quad  B_{m_i-1-r}(\Psi_{i,0} - 2 \ii \pi \dd,\Psi_{i,1},\ldots ,\Psi_{i,m_i-r-2}) \hspace{6cm} \text{ by } (\ref{bell manipulation x+a vers y+a})\\
& \quad \sum\limits_{k=0}^{+\infty} \frac{(a_i)_k \prod_{j=1}^{q} (1+a_i-b_j)_k}{k!^{m_i} \prod_{j=1,j \neq i}^{n} (1-a_j+a_i)^{m_j}_k}\left(-\left(\frac{-1}{z}\right)^{\kappa}\right)^{k} \nonumber \\
& \quad B_{r}\left(P_{i,0}(k)-\kappa \log\left(\frac{1}{z}\right), P_{i,1}(k),\ldots ,P_{i,r-1}(k)\right)\\
=&\sum_{i = 1}^{n}\sum _{r=0}^{m_i-1} C_{i,r}(\dd) H_{i,r}(z).
\end{align*}
The above proves that the asymptotic expansion is invariant under rotation.
\begin{flushright}
$\blacksquare$
\end{flushright}
\end{dem}

\chapter{Corollaries and examples}

The explicit asymptotic expansion of hypergeometric $E$-functions was established in the previous chapter. We now explore immediate extensions and concrete applications. The goal of this chapter is to state two corollaries that make the result easier to handle and allow us to recover many results, until now scattered in the literature, by providing a unifying framework.
\bigskip

The following chapters make explicit the matrix of the asymptotic expansion and the Stokes matrices in the case of hypergeometric $E$-functions. However, in some examples below we shall already compute them because these examples do not fit exactly into the setting of Chapters 6 and 7.

\section{Corollaries}

The first corollary \ref{cor 1 en z} gives a reformulation of Theorem \ref{thm DA} when the variable $-z^{\kappa}$ is replaced by $y$. This reformulation, although formally equivalent, may turn out to be easier to use. The second corollary \ref{cor 2 xi z mu} extends the result by allowing an argument of the form $\xi z^{\mu}$, where $\xi \in \CC^*$ and $\mu \in \QQ^*$, instead of the $y$ of Corollary \ref{cor 1 en z}. These changes of variable require adjustments in the angular sectors, which are explicitly given in the statements (see also Remark \ref{rem def DA autre que E fct}). In summary, these two corollaries make it possible to obtain the asymptotic expansion of an entire hypergeometric function without having to make a change of variable first.
\bigskip

With Notations \ref{notation 1 kappa nu sigma tau m rho m}, \ref{notation c_k}, \ref{notation psi et P} and (\ref{def delta tau m theta0}), we have the following corollary:

\begin{cor}
\label{cor 1 en z}
Let $ n \leq p \leq q \in \NN$.\\
Let $a_1, \ldots, a_n, b_{1},\ldots, b_{q} \in \QQ \setminus -\NN $ (where the $a_i$, pairwise distinct, are repeated $m_i$ times in the hypergeometric function below, with $\sum_{i=1}^{n}m_i=p$) be such that for all $i \in  [\![1,n]\!]$ and for all $j \in  [\![1,q]\!]$,~$a_i-b_j \notin \NN$ and for all $i \neq j \in  [\![1,n]\!]$, $a_i-a_j \notin \ZZ$. \\
Write $\arg(y)=2\pi\dd+\theta_0$ with $\dd \in \ZZ$ and $\theta_0 \in \RR^{*}$ such that $|\theta_0|<\pi$. Then,\\
$\bullet$ if $\theta_0<0$, for $\arg(y) \in \left]2\pi(\dd-1)-\frac{\kappa\pi}{2},2\pi\dd+\frac{\kappa\pi}{2}-\pi\right[$, we have the following asymptotic expansions, as $|y|\to +\infty$:\\
\begin{align*}
&\hspace{2cm} \pFq{p}{q}{a_1, \ldots, a_1,a_2, \ldots, a_2,  \ldots, a_n\ldots, a_n}{b_1, \ldots, b_q}{y} \\
&\hspace{-0.8cm} \underset{y \to \infty}\approx  \frac{\prod_{j=1}^{q}\Gamma(b_{j})}{\prod_{j=1}^{n}\Gamma(a_{j})^{m_j}}\sum_{i = 1}^{n} \frac{(-1)^{m_i-1}}{(m_i-1)!} \frac{d^{m_i-1}}{ds^{m_i-1}} \Bigg( \frac{e^{\ii\pi(2\dd-1)s}}{y^{s}} \frac{\prod_{j=1,j\neq i }^{n} \Gamma(a_j-s)^{m_j}}{\prod_{j=1}^{q} \Gamma(b_j-s)} \\
&\Gamma(s)\Gamma(s-a_i+1)^{m_i} \pFq{q+2}{p}{1,s,1+s-b_1,\ldots,1+s-b_q}{1+s-a_1,\ldots,1+s-a_n}{\frac{(-1)^{\kappa}}{y}} \Bigg)\Bigg|_{s=a_i}\\
+&\frac{\prod_{j=1}^{q}\Gamma(b_{j})}{\prod_{j=1}^{n}\Gamma(a_{j})^{m_j}}\frac{(2\pi)^{\frac{1}{2}(p - q)}}{\sqrt{\kappa}}  \sum_{m=0}^{\kappa-1} e^{\kappa \sigma^{m+1} y^{\frac{1}{\kappa}}}  \delta_{\tau_m}(-\theta_0) \sigma^{(\tau_m+1-\dd)\nu} y^{\frac{\nu}{\kappa}} \sum_{k=0}^{+\infty} c_k \left(\frac{1}{\kappa \sigma^{m+1} y^{\frac{1}{\kappa}}}\right)^{k}\\
\underset{y \to \infty}\approx &  \sum_{i = 1}^{n}\sum _{r=0}^{m_i-1} \widehat{C_{i,r}}(\dd) \widehat{H_{i,r}}(y) + \sum_{m=0}^{\kappa-1} \widehat{C_{m}}(\dd) \widehat{H_{m}}(y)
\end{align*}
valid in a large sector (of opening greater than $\kappa\pi$) bisected by any direction of $\left]2\pi(\dd-1),2\pi\dd-\pi\right[$.\\
$\bullet$ if $\theta_0>0$, for $ \arg(y) \in \left]2\pi\dd-\frac{\kappa\pi}{2}-\pi,2\pi\dd+\frac{\kappa\pi}{2}\right[$, we have:
\begin{align*}
&\hspace{2cm} \pFq{p}{q}{a_1, \ldots, a_1,a_2, \ldots, a_2,  \ldots, a_n\ldots, a_n}{b_1, \ldots, b_q}{y} \\
&\hspace{-0.8cm} \underset{y \to \infty}\approx  \frac{\prod_{j=1}^{q}\Gamma(b_{j})}{\prod_{j=1}^{n}\Gamma(a_{j})^{m_j}}\sum_{i = 1}^{n} \frac{(-1)^{m_i-1}}{(m_i-1)!} \frac{d^{m_i-1}}{ds^{m_i-1}} \Bigg( \frac{e^{\ii\pi(2\dd+1)s}}{y^{s}} \frac{\prod_{j=1,j\neq i }^{n} \Gamma(a_j-s)^{m_j}}{\prod_{j=1}^{q} \Gamma(b_j-s)} \\
&\Gamma(s)\Gamma(s-a_i+1)^{m_i} \pFq{q+2}{p}{1,s,1+s-b_1,\ldots,1+s-b_q}{1+s-a_1,\ldots,1+s-a_n}{\frac{(-1)^{\kappa}}{y}} \Bigg)\Bigg|_{s=a_i}\\
+&\frac{\prod_{j=1}^{q}\Gamma(b_{j})}{\prod_{j=1}^{n}\Gamma(a_{j})^{m_j}}\frac{(2\pi)^{\frac{1}{2}(p - q)}}{\sqrt{\kappa}}  \sum_{m=0}^{\kappa-1} e^{\kappa \sigma^{m+1} y^{1/\kappa}}  \delta_{\tau_m}(-\theta_0) \sigma^{(\tau_m-\dd)\nu} y^{\frac{\nu}{\kappa}} \sum_{k=0}^{+\infty} c_k \left(\frac{1}{\kappa \sigma^{m+1} y^{1/\kappa}}\right)^{k}\\
\underset{y \to \infty}\approx & \sum_{i = 1}^{n}\sum _{r=0}^{m_i-1} \widehat{C_{i,r}}(\dd+1) \widehat{H_{i,r}}(y) + \sum_{m=0}^{\kappa-1} \widehat{C_{m}}(\dd+1) \widehat{H_{m}}(y)
\end{align*}
valid in a large sector (of opening greater than $\kappa\pi$) bisected by any direction of $\left]2\pi\dd-\pi,2\pi\dd\right[$.\\
We use the following notations:
\begin{align}
\widehat{C_{i,r}}(\dd)&:=  \frac{\prod_{j=1}^{q}\Gamma(b_{j})}{\prod_{j=1}^{n}\Gamma(a_{j})^{m_j}} \frac{\prod_{j=1,j \neq i}^{n}\Gamma(a_j -a_i)^{m_j}}{\prod_{j=1}^{q} \Gamma(b_j -a_i)}\frac{\Gamma(a_i) e^{2\ii\pi\dd a_i}e^{-\ii\pi a_i}}{r!(m_i-1-r)!}\nonumber \\
& \quad \quad B_{m_i-1-r}(\Psi_{i,0}-2\ii\pi\dd+\ii\pi,\Psi_{i,1},\ldots ,\Psi_{i,m_i-r-2}) \label{def C chap i r}\\
\widehat{H_{i,r}}(y)&:= y^{-a_i} \sum\limits_{k=0}^{+\infty} \frac{(a_i)_k \prod_{j=1}^{q} (1+a_i-b_j)_k}{k!^{m_i} \prod_{j=1,j \neq i}^{n} (1-a_j+a_i)^{m_j}_k}\left(\frac{(-1)^\kappa}{y}\right)^{k} \nonumber \\
& \quad \quad B_{r}\left(P_{i,0}(k)-\log\left(\frac{1}{y}\right),P_{i,1}(k),\ldots ,P_{i,r-1}(k)\right) \label{def H chap i r}\\
\widehat{C_{m}}(\dd)&:=  \frac{\prod_{j=1}^{q}\Gamma(b_{j})}{\prod_{j=1}^{n}\Gamma(a_{j})^{m_j}} \frac{(2\pi)^{\frac{1}{2}(p - q)}}{\sqrt{\kappa}} \sigma^{(\tau_m+1-\dd)\nu} \delta_{\tau_m}(-\theta_0) \label{def C chap m}\\
\widehat{H_{m}}(y)&:= e^{\kappa \sigma^{m+1} y^{1/\kappa}} y^{\frac{\nu}{\kappa}} \sum_{k=0}^{+\infty} c_k \left(\frac{1}{\kappa \sigma^{m+1} y^{1/\kappa}}\right)^{k} \label{def H chap m}.
\end{align}
\end{cor}
\begin{dem}
We make the change of variable $z=\rho_0 y^{1/\kappa}$ in Theorem \ref{thm DA} where $\rho_0 =e^{\frac{\ii\pi}{\kappa}}$. We have $\arg(z)=\frac{\pi}{\kappa}+\frac{\arg(y)}{\kappa}$, that is, $\arg(y)=\kappa \arg(z)-\pi$, so this change of variable changes the opening of the sectors on which the asymptotic expansion is valid. Indeed, Theorem \ref{thm DA} gives large sectors of opening $\pi+\frac{\pi}{\kappa}$. More precisely, for $\theta_0<0$, we have the sectors $\left]\frac{2\pi}{\kappa}\dd-\frac{\pi}{\kappa}-\frac{\pi}{2},\frac{2\pi}{\kappa}\dd+\frac{\pi}{2}\right[$ and for $\theta_0>0$ we have $\left]\frac{2\pi}{\kappa}\dd-\frac{\pi}{2},\frac{2\pi}{\kappa}\dd+\frac{\pi}{\kappa}+\frac{\pi}{2}\right[$. These sectors become of opening $\kappa\pi+\pi$ after the change of variable. More precisely, for $\theta_0<0$, we obtain $\big]2\pi(\dd-1)-\frac{\kappa\pi}{2},2\pi\dd+\frac{\kappa\pi}{2}-\pi\big[$, and for $\theta_0>0$, $\left]2\pi\dd-\frac{\kappa\pi}{2}-\pi,2\pi\dd+\frac{\kappa\pi}{2}\right[$.\\
Thus, we obtain the asymptotic expansion in a large sector bisected by $\arg(y)=2\pi\dd+\theta_0$ with $\theta_0 \in \left]-\pi,0\right[$ from the one in a large sector bisected by $\arg(z)=\frac{2\pi}{\kappa}\dd+\frac{\pi+\theta_0}{\kappa}$ that is, with $\theta_0'=\frac{\pi+\theta_0}{\kappa}>0$. In the same way, we obtain the one in a large sector bisected by $\arg(y)=2\pi\dd+\theta_0$ with $\theta_0 \in \left]0,\pi\right[$ from the one in a large sector bisected by $\arg(z)=\frac{2\pi}{\kappa}(\dd+1)+\frac{\theta_0-\pi}{\kappa}$ that is, with $\theta_0'=\frac{\theta_0-\pi}{\kappa}<0$.\\
Moreover, we have:
\begin{align*}
\left(\frac{\sigma^{\dd}}{\rho_0 y^{1/\kappa}}\right)^{\kappa s}&=\frac{e^{\ii\pi(2\dd-1)s}}{y^{s}}\\
 -\left(\frac{-1}{\rho_0 y^{1/\kappa}}\right)^{\kappa}&=\frac{(-1)^{\kappa}}{y}\\
(\rho_0 y^{1/\kappa})^{-\kappa a_i}&=e^{-\ii\pi a_i}y^{-a_i}\\
-\kappa \log\left(\frac{1}{\rho_0 y^{1/\kappa}}\right)&= -\kappa \log\left(e^{\frac{-\ii\pi}{\kappa}}\right)-\kappa\log\left(\frac{1}{y^{1/\kappa}}\right)=\ii\pi-\log\left(\frac{1}{y}\right)\\
\rho_m \rho_0 y^{1/\kappa}&=\sigma^{m+1} y^{1/\kappa}\\
(\rho_0 y^{1/\kappa})^{\nu}&=e^{\frac{\ii\pi\nu}{\kappa}} y^{\frac{\nu}{\kappa}}\\
\text{and } \quad  \sigma^{-\dd\nu} \rho_{\tau_m}^{\nu} e^{\frac{\ii\pi\nu}{\kappa}}&=\sigma^{(\tau_m+1-\dd)\nu}.
\end{align*}
Thus, using (\ref{bell manipulation x+a vers y+a}) to transfer the $\ii\pi$ from one Bell polynomial to the other, and recalling from Remark \ref{rem simplification delta 0 thm4} that $\delta_{\tau_m}(\theta_0)$ depends only on the sign of $\theta_0$, we indeed obtain the stated result.
\begin{flushright}
$\blacksquare$
\end{flushright}
\end{dem}

\begin{rem}
\label{rem correspondance alpha d cor 1}
With the correspondence described at the beginning of Section \ref{section une autre notation des angles}, it is possible to reformulate this corollary on a sector defined by $\arg(y) \in \big]\pi\alpha-\frac{\kappa\pi}{2}-\pi,\pi\alpha+\frac{\kappa\pi}{2}\big[$ with $\alpha \in \ZZ$. The case $\theta_0<0$ corresponds to the case where $\alpha$ is odd, and the case $\theta_0>0$ corresponds to the case where $\alpha$ is even.
\end{rem}

\begin{rem}
The exponential part of Corollary \ref{cor 1 en z}, namely (\ref{def C chap m}) and (\ref{def H chap m}), is consistent with \cite{VolkmerpFp,VolkmerpFq} and \cite[\href{https://dlmf.nist.gov/16.11.E7}{(16.11.7)}, \href{https://dlmf.nist.gov/16.11.E8}{(16.11.8)} and \href{https://dlmf.nist.gov/16.11.E9}{(16.11.9)}]{NIST:DLMF}.
\end{rem}

With Notations \ref{notation 1 kappa nu sigma tau m rho m}, \ref{notation c_k}, \ref{notation psi et P} and (\ref{def delta tau m theta0}), we have the following corollary concerning hypergeometric functions taken at $\xi z^{\mu}$.

\begin{cor}
\label{cor 2 xi z mu}
Let $ n \leq p \leq q \in \NN$.\\
Let $a_1, \ldots, a_n, b_{1},\ldots, b_{q} \in \QQ \setminus -\NN $ (where the $a_i$, pairwise distinct, are repeated $m_i$ times in the hypergeometric function below, with $\sum_{i=1}^{n}m_i=p$) be such that for all $i \in  [\![1,n]\!]$ and for all $j \in  [\![1,q]\!]$,~$a_i-b_j \notin \NN$ and for all $i \neq j \in  [\![1,n]\!]$, $a_i-a_j \notin \ZZ$. \\
We set $\xi \in \CC^{*}$, $\mu \in \QQ^{*}$ and write $\arg(z)=\frac{2\pi\dd-\arg(\xi)}{\mu}+\theta_0$, with $\dd \in \ZZ$ and $\theta_0 \in \RR^{*}$ such that $|\theta_0|<\frac{\pi}{|\mu|}$. Then,\\
$\bullet$ if $\mu\theta_0<0$, for $ \arg(z) \in \Big]\frac{1}{\mu}(2\pi(\dd-1)-\arg(\xi)-\frac{\kappa\pi}{2}), \frac{1}{\mu}(2\pi\dd-\arg(\xi)+\frac{\kappa\pi}{2}-\pi)\Big[$ (unordered), we have the following asymptotic expansions, as $|z|\to +\infty$:
\begin{align*}
&\hspace{2cm} \pFq{p}{q}{a_1, \ldots, a_1,a_2, \ldots, a_2,  \ldots, a_n\ldots, a_n}{b_1, \ldots, b_q}{\xi z^{\mu}} \\
&\hspace{-0.8cm} \underset{z \to \infty}\approx  \frac{\prod_{j=1}^{q}\Gamma(b_{j})}{\prod_{j=1}^{n}\Gamma(a_{j})^{m_j}}\sum_{i = 1}^{n} \frac{(-1)^{m_i-1}}{(m_i-1)!} \frac{d^{m_i-1}}{ds^{m_i-1}} \Bigg( \frac{e^{\ii\pi(2\dd-1)s}}{\xi^{s}z^{\mu s}} \frac{\prod_{j=1,j\neq i }^{n} \Gamma(a_j-s)^{m_j}}{\prod_{j=1}^{q} \Gamma(b_j-s)} \\
&\!\!\!\!\!\!\!\! \Gamma(s)\Gamma(s-a_i+1)^{m_i} \pFq{q+2}{p}{1,s,1+s-b_1,\ldots,1+s-b_q}{1+s-a_1,\ldots,1+s-a_n}{\frac{(-1)^{\kappa}}{\xi z^{\mu}}} \Bigg)\Bigg|_{s=a_i}\!\!\!\!\!\!\!\! +\frac{(2\pi)^{\frac{1}{2}(p - q)}}{\sqrt{\kappa}}\\
&\frac{\prod_{j=1}^{q}\Gamma(b_{j})}{\prod_{j=1}^{n}\Gamma(a_{j})^{m_j}}  \sum_{m=0}^{\kappa-1} e^{\kappa \sigma^{m+1} \xi^{1/\kappa}z^{\mu/\kappa}}  \delta_{\tau_m}(-\mu\theta_0) \sigma^{(\tau_m+1-\dd)\nu} \xi^{\frac{\nu}{\kappa}}z^{\frac{\nu \mu}{\kappa}} \sum_{k=0}^{+\infty} c_k \left(\frac{1}{\kappa \sigma^{m+1} \xi^{1/\kappa}z^{\mu/\kappa}}\right)^{k}\\
\underset{z \to \infty}\approx &  \sum_{i = 1}^{n}\sum _{r=0}^{m_i-1} C_{i,r}^{\mu,\xi}(\dd) H_{i,r}^{\mu,\xi}(z) + \sum_{m=0}^{\kappa-1} C_{m}^{\mu,\xi}(\dd) H_{m}^{\mu,\xi}(z)
\end{align*}
valid in a large sector (of opening greater than $\frac{\kappa\pi}{|\mu|}$) bisected by any direction of $\Big]\frac{1}{\mu}(2\pi(\dd-1)-\arg(\xi)), \frac{1}{\mu}(2\pi\dd-\arg(\xi)-\pi)\Big[$ (unordered).\\
$\bullet$ if $\mu\theta_0>0$, for $ \arg(z) \in \Big]\frac{1}{\mu}\big(2\pi\dd-\arg(\xi)-\frac{\kappa\pi}{2}-\pi\big)$, $\frac{1}{\mu}\big(2\pi\dd-\arg(\xi)+\frac{\kappa\pi}{2}\big)\Big[$ (unordered), we have:
\begin{align*}
&\hspace{2cm} \pFq{p}{q}{a_1, \ldots, a_1,a_2, \ldots, a_2,  \ldots, a_n\ldots, a_n}{b_1, \ldots, b_q}{\xi z^{\mu}} \\
&\hspace{-0.8cm} \underset{z \to \infty}\approx  \frac{\prod_{j=1}^{q}\Gamma(b_{j})}{\prod_{j=1}^{n}\Gamma(a_{j})^{m_j}}\sum_{i = 1}^{n} \frac{(-1)^{m_i-1}}{(m_i-1)!} \frac{d^{m_i-1}}{ds^{m_i-1}} \Bigg( \frac{e^{\ii\pi(2\dd+1)s}}{\xi^{s}z^{\mu s}} \frac{\prod_{j=1,j\neq i }^{n} \Gamma(a_j-s)^{m_j}}{\prod_{j=1}^{q} \Gamma(b_j-s)} \\
&\!\!\!\!\!\!\!\! \Gamma(s)\Gamma(s-a_i+1)^{m_i} \pFq{q+2}{p}{1,s,1+s-b_1,\ldots,1+s-b_q}{1+s-a_1,\ldots,1+s-a_n}{\frac{(-1)^{\kappa}}{\xi z^{\mu}}} \Bigg)\Bigg|_{s=a_i} \!\!\!\!\!\!\!\! +\frac{(2\pi)^{\frac{1}{2}(p - q)}}{\sqrt{\kappa}}\\
&\frac{\prod_{j=1}^{q}\Gamma(b_{j})}{\prod_{j=1}^{n}\Gamma(a_{j})^{m_j}}  \sum_{m=0}^{\kappa-1} e^{\kappa \sigma^{m+1} \xi^{1/\kappa}z^{\mu/\kappa}}  \delta_{\tau_m}(-\mu\theta_0) \sigma^{(\tau_m-\dd)\nu} \xi^{\frac{\nu}{\kappa}}z^{\frac{\nu \mu}{\kappa}} \sum_{k=0}^{+\infty} c_k \left(\frac{1}{\kappa \sigma^{m+1} \xi^{1/\kappa}z^{\mu/\kappa}}\right)^{k}\\
\underset{z \to \infty}\approx & \sum_{i = 1}^{n}\sum _{r=0}^{m_i-1} C_{i,r}^{\mu,\xi}(\dd+1)H_{i,r}^{\mu,\xi}(z) + \sum_{m=0}^{\kappa-1} C_{m}^{\mu,\xi}(\dd+1) H_{m}^{\mu,\xi}(z)
\end{align*}
valid in a large sector (of opening greater than $\frac{\kappa\pi}{|\mu|}$) bisected by any direction of $\Big]\frac{1}{\mu}\big(2\pi\dd-\arg(\xi)-\pi\big)$, $\frac{1}{\mu}\big(2\pi\dd-\arg(\xi)\big)\Big[$ (unordered).\\
We use the following notations:
\begin{align}
C_{i,r}^{\mu,\xi}(\dd)&:=  \frac{\prod_{j=1}^{q}\Gamma(b_{j})}{\prod_{j=1}^{n}\Gamma(a_{j})^{m_j}} \frac{\prod_{j=1,j \neq i}^{n}\Gamma(a_j -a_i)^{m_j}}{\prod_{j=1}^{q} \Gamma(b_j -a_i)}\frac{\Gamma(a_i) e^{2\ii\pi\dd a_i}e^{-\ii\pi a_i}\xi^{-a_i}}{r!(m_i-1-r)!}\nonumber \\
& \quad \quad B_{m_i-1-r}\Big(\Psi_{i,0}-2\ii\pi\dd+\ii\pi-\log\left(\frac{1}{\xi}\right),\Psi_{i,1},\ldots ,\Psi_{i,m_i-r-2}\Big) \label{def C chap mu i r}\\
H_{i,r}^{\mu,\xi}(z)&:= z^{- \mu a_i} \sum\limits_{k=0}^{+\infty} \frac{(a_i)_k \prod_{j=1}^{q} (1+a_i-b_j)_k}{k!^{m_i} \prod_{j=1,j \neq i}^{n} (1-a_j+a_i)^{m_j}_k}\left(\frac{(-1)^\kappa}{\xi z^{\mu}}\right)^{k} \nonumber \\
& \quad \quad B_{r}\left(P_{i,0}(k)-\mu \log\left(\frac{1}{z}\right),P_{i,1}(k),\ldots ,P_{i,r-1}(k)\right) \label{def H chap mu i r}\\
C_{m}^{\mu,\xi}(\dd)&:=  \frac{\prod_{j=1}^{q}\Gamma(b_{j})}{\prod_{j=1}^{n}\Gamma(a_{j})^{m_j}} \frac{(2\pi)^{\frac{1}{2}(p - q)}}{\sqrt{\kappa}} \sigma^{(\tau_m+1-\dd)\nu} \xi^{\frac{\nu}{\kappa}} \delta_{\tau_m}(-\mu\theta_0) \label{def C chap mu m}\\
H_{m}^{\mu,\xi}(z)&:= e^{\kappa \sigma^{m+1} \xi^{1/\kappa}z^{\mu/\kappa}} z^{\frac{\nu \mu}{\kappa}} \sum_{k=0}^{+\infty} c_k \left(\frac{1}{\kappa \sigma^{m+1} \xi^{1/\kappa}z^{\mu/\kappa}}\right)^{k} \label{def H chap mu m}.
\end{align}
\end{cor}
\begin{rem}
The notation $]a,b[$ (unordered) means the open interval $]a,b[$ if $a<b$, and the open interval $]b,a[$ otherwise.
\end{rem}
\begin{dem}
We make the change of variable $y=\xi z^{\mu}$ in Corollary \ref{cor 1 en z}. We then have $\arg(y)=\arg(\xi) + \mu \arg(z)$, that is, $\arg(z)=\frac{\arg(y)-\arg(\xi)}{\mu}$. Thus this change of variable changes the opening of the sectors on which the asymptotic expansion is valid. We thus obtain the asymptotic expansion in a large sector bisected by $\arg(z)=\frac{2\pi\dd-\arg(\xi)}{\mu}+\theta_0$,$~|\theta_0|<\frac{\pi}{|\mu|}$ from the one in a large sector bisected by $\arg(y)=2\pi\dd+\mu\theta_0$. However, Corollary \ref{cor 1 en z} gives large sectors of opening $\kappa\pi+\pi$ namely, for $\theta_0<0$, $\left]2\pi(\dd-1)-\frac{\kappa\pi}{2},2\pi\dd+\frac{\kappa\pi}{2}-\pi\right[$, and for $\theta_0>0$, $\left]2\pi\dd-\frac{\kappa\pi}{2}-\pi,2\pi\dd+\frac{\kappa\pi}{2}\right[$. After the change of variable, the sectors become of opening $\frac{1}{|\mu|}(\kappa\pi+\pi)$. More precisely, for $\mu \theta_0<0$, we have the sector $\Big]\frac{1}{\mu} \left(2\pi(\dd-1) -\arg(\xi)- \frac{\kappa\pi}{2} \right), \frac{1}{\mu}(2\pi\dd - \arg(\xi) + \frac{\kappa\pi}{2} - \pi)\Big[$ (unordered), and for $\mu\theta_0>0$, the sector $\Big]\frac{1}{\mu}\left(2\pi\dd-\frac{\kappa\pi}{2}-\pi-\arg(\xi)\right),\frac{1}{\mu}\left(2\pi\dd+\frac{\kappa\pi}{2}-\arg(\xi)\right)\Big[$ (unordered).\\
Moreover, we have:
\begin{align*}
\left(\xi z^{\mu}\right)^{s}&=\xi^{s}z^{\mu s}\\
\left(\xi z^{\mu}\right)^{-a_i}&=\xi^{-a_i}z^{- \mu a_i}\\
\left(\xi z^{\mu}\right)^{\frac{1}{\kappa}}&=\xi^{\frac{1}{\kappa}}z^{\frac{\mu}{\kappa}}\\
\left(\xi z^{\mu}\right)^{\frac{\nu}{\kappa}}&=\xi^{\frac{\nu}{\kappa}}z^{\frac{\nu \mu}{\kappa}}\\
\log\left(\frac{1}{\xi z^{\mu}}\right)&=\log\left(\frac{1}{\xi}\right)+\mu\log\left(\frac{1}{z}\right).
\end{align*}
Thus, using (\ref{bell manipulation x+a vers y+a}) to transfer the $\log\left(\frac{1}{\xi}\right)$ from one Bell polynomial to the other, we indeed obtain the stated result.
\begin{flushright}
$\blacksquare$
\end{flushright}
\end{dem}

\begin{rem}
With the correspondence described at the beginning of Section \ref{section une autre notation des angles}, it is possible to reformulate this corollary using the notation $\alpha$ (as in Remark \ref{rem correspondance alpha d cor 1}).
\end{rem}

\begin{rem}
We recover Theorem \ref{thm DA} by taking $\xi=e^{\ii\pi}$ or $\xi=e^{-\ii\pi}$ and $\mu=\kappa$. 
\end{rem}

\begin{rem}
\label{rem direction de Stokes selon corollaire}
Theorem \ref{thm DA}, and the preceding corollaries, give explicitly the anti-Stokes directions. By Remark \ref{rem direction anti-Stokes au chap 4}, the anti-Stokes directions in Theorem \ref{thm DA} are the directions $\frac{\pi\dd}{\kappa}$ with $\dd \in \ZZ$ if $\kappa$ is odd, and with $\dd$ odd if $\kappa$ is even. The anti-Stokes directions in Corollary \ref{cor 1 en z} are the directions $\pi\dd$ with $\dd \in \ZZ$ if $\kappa$ is odd, and with $\dd$ even if $\kappa$ is even (note that the parity of $\dd$ changes when $\kappa$ is even since the change of variable is $y=-z^{\kappa}$). Finally, the anti-Stokes directions in Corollary \ref{cor 2 xi z mu} are the directions $\frac{\pi\dd-\arg(\xi)}{\mu}$ with $\dd \in \ZZ$ if $\kappa$ is odd, and with $\dd$ even if $\kappa$ is even. 
\end{rem}

\section{Examples}

We shall illustrate Theorem \ref{thm DA} on several classical special functions. Most of them are not exactly hypergeometric functions. The results of the following chapters, which are devoted to the case of hypergeometric functions, will not apply directly. For this reason we compute here the matrix of the asymptotic expansion and Stokes matrices.
\bigskip

We shall follow the same procedure for all examples: 
\begin{enumerate}[label=\roman*)]
\item relate the special function to a hypergeometric function,
\item identify the parameters $p$, $q$, $\kappa$, $a_i$, $b_j$,
\item compute the coefficients $c_k$ and the constants $C_{i,r}$ and $C_m$,
\item determine, when possible, the associated Stokes matrices,
\item compare with known results in the literature: in general the asymptotic expansion and the Stokes matrices obtained here were known already, at least for directions near zero; for each of them, we provide the references found.
\end{enumerate}

These examples thus provide a systematic method for determining explicitly the asymptotic expansions (and the Stokes matrices) of functions related to hypergeometric functions. They also provide a unified framework for several results scattered in the literature.
\bigskip

\begin{rem}
In some cases (for example $_{0}F_{1}$, $_{1}F_{2}$ and $_{0}F_{2}$), it is possible to use a simplified expression for the coefficients $c_k$ due to Volkmer (see \cite{VolkmerpFq}).
\end{rem}

\subsection{The Kummer function $\pFq{1}{1}{a}{b}{}$}
\label{subssection ex 1F1}

One can recover the asymptotic expansion of the hypergeometric function $\pFq{1}{1}{a}{b}{-z}$. Indeed, we apply Theorem \ref{thm DA d sans répétition} with $p=q=\kappa=1$, $a, b \in  \QQ \setminus -\NN$ such that $a-b \notin \NN$, $\rho_0=e^{\ii\pi}$, $\nu=a-b,~\tau_0=0$ and by Remark \ref{rem simplification delta 0 thm4}  $~\delta_0(\theta_0)\sigma^{-\dd\nu} \rho_{0}^{\nu} = \left\{
    \begin{array}{ll}
        e^{\ii\pi\nu(1-2\dd)} & \mbox{if } \theta_0 < 0 \\
        e^{\ii\pi\nu(-1-2\dd)} & \mbox{if } 0<\theta_0
    \end{array}
\right.$.\\
Moreover, by (\ref{c_k cas 2 2}) applied to $a_1=a, b_1=b$ and $a_2=b_2=1$, we have:
$$c_k=\frac{(1-a)_k(b-a)_k}{k!}$$
Thus, in a large sector bisected by $\theta=2\pi\dd+\theta_0$, with $\dd \in \ZZ$ and $|\theta_0|<\pi$, Theorem \ref{thm DA d sans répétition} yields:\\
if $\theta_0 < 0$ :
\begin{align}
\pFq{1}{1}{a}{b}{-z}
\underset{z \to \infty}\approx ~~ & \frac{\Gamma(b)}{\Gamma(b-a)}e^{2\ii\pi\dd a} z^{-a} \pFq{2}{0}{a,1+a-b}{}{\frac{1}{z}}\nonumber\\
& +\frac{\Gamma(b)}{\Gamma(a)} e^{\ii\pi(a-b)(1-2\dd)} e^{-z} z^{a-b} \pFq{2}{0}{1-a,b-a}{}{\frac{-1}{z}}
\label{DA 1F1 -z}
\end{align}
and if $0 < \theta_0 $ :
\begin{align}
\pFq{1}{1}{a}{b}{-z}
\underset{z \to \infty}\approx ~~ & \frac{\Gamma(b)}{\Gamma(b-a)}e^{2\ii\pi\dd a} z^{-a} \pFq{2}{0}{a,1+a-b}{}{\frac{1}{z}} \nonumber\\
&+\frac{\Gamma(b)}{\Gamma(a)} e^{\ii\pi(a-b)(-1-2\dd)} e^{-z} z^{a-b} \pFq{2}{0}{1-a,b-a}{}{\frac{-1}{z}}.
\label{DA 1F1 -z bis}
\end{align}
It is possible to make the change of variable $z=e^{\ii\pi}y$ to obtain the asymptotic expansion of $\pFq{1}{1}{a}{b}{y}$. We obtain the one in a large sector bisected by $\arg(y)=2\pi\dd+\theta_0$ with $\theta_0>0$ from the one in a large sector bisected by $\arg(z)=2\pi(\dd+1)+\theta_0'$ with $\theta_0'=\theta_0-\pi<0$, and the one in a large sector bisected by $\arg(y)=2\pi\dd+\theta_0$ with $\theta_0<0$ from the one in a large sector bisected by $\arg(z)=2\pi\dd+\theta_0'$ with $\theta_0'=\theta_0+\pi>0$. \\
Thus, in a large sector bisected by $2\pi\dd+\theta_0$, with $\dd \in \ZZ$ and $|\theta_0|<\pi$, we deduce from (\ref{DA 1F1 -z}) (or from a direct application of Corollary \ref{cor 1 en z}): \\
if $\theta_0 < 0$ :
\begin{align}
\pFq{1}{1}{a}{b}{y}
\underset{y \to \infty}\approx ~~ & \frac{\Gamma(b)}{\Gamma(b-a)}e^{\ii\pi a (2 \dd-1)} y^{-a} \pFq{2}{0}{a,1+a-b}{}{\frac{-1}{y}} \nonumber\\
&+\frac{\Gamma(b)}{\Gamma(a)} e^{-2\ii\dd\pi(a-b)} e^{y} y^{a-b} \pFq{2}{0}{1-a,b-a}{}{\frac{1}{y}}
\label{DA 1F1 +z non fusionne}
\end{align}
and if $0 < \theta_0 $ :
\begin{align}
\pFq{1}{1}{a}{b}{y}
\underset{y \to \infty}\approx ~~ & \frac{\Gamma(b)}{\Gamma(b-a)}e^{\ii\pi a (2\dd+1)} y^{-a} \pFq{2}{0}{a,1+a-b}{}{\frac{-1}{y}}\nonumber\\
& +\frac{\Gamma(b)}{\Gamma(a)} e^{-2\ii\dd\pi(a-b)} e^{y} y^{a-b} \pFq{2}{0}{1-a,b-a}{}{\frac{1}{y}}.
\label{DA 1F1 +z non fusionne bis}
\end{align}
This generalizes the case $\dd=0$ stated in \cite[\href{https://dlmf.nist.gov/13.7.E2}{(13.7.2)}]{NIST:DLMF}.
\bigskip

Moreover, one can also compute the associated Stokes matrices. Indeed, by \cite[\href{https://dlmf.nist.gov/13.2.E26}{(13.2.26)}]{NIST:DLMF}, we know that $(\pFq{1}{1}{a}{b}{z},z^{1-b}\pFq{1}{1}{1+a-b}{2-b}{z})$ is a basis of solutions of the Kummer differential equation:
$$z \, \frac{d^2 w}{dz^2} + (b - z) \, \frac{dw}{dz} - a \, w = 0. $$
Now, denoting by $\pm$ the sign of $\theta_0$, in a large sector bisected by $2\pi\dd+\theta_0$, Eqns. (\ref{DA 1F1 +z non fusionne}) and (\ref{DA 1F1 +z non fusionne bis}) can be combined as:
\begin{align}
\pFq{1}{1}{a}{b}{y}
\underset{y \to \infty}\approx ~~ & \frac{\Gamma(b)}{\Gamma(b-a)}e^{\ii\pi a (2 \dd \pm 1)} y^{-a} \pFq{2}{0}{a,1+a-b}{}{\frac{-1}{y}}\nonumber \\
&+\frac{\Gamma(b)}{\Gamma(a)} e^{-2\ii\dd\pi(a-b)} e^{y} y^{a-b} \pFq{2}{0}{1-a,b-a}{}{\frac{1}{y}}
\label{DA 1F1 +z}
\end{align}
and we deduce that
\begin{align*}
y^{1-b}\pFq{1}{1}{1+a-b}{2-b}{y}
\underset{y \to \infty}\approx ~~ & \frac{\Gamma(2-b)}{\Gamma(1-a)}e^{\ii\pi (1+a-b) (2 \dd \pm 1)} y^{-a} \pFq{2}{0}{a,1+a-b}{}{\frac{-1}{y}}\\
&+\frac{\Gamma(2-b)}{\Gamma(1+a-b)} e^{-2\ii\dd\pi(a-1)} e^{y} y^{a-b} \pFq{2}{0}{1-a,b-a}{}{\frac{1}{y}}.
\end{align*}
We can therefore compute the matrix $M^{\pm}(\dd)$ of the asymptotic expansion in a large sector bisected by $2\pi\dd+\theta_0$, with $\dd \in \ZZ$ and $|\theta_0|<\pi$, which depends only on $\dd$ and on the sign $\pm$ of $\theta_0$:
\begin{align}
\label{matrice DA 1F1}
M^{\pm}(\dd):=\begin{pmatrix}
\frac{\Gamma(b)}{\Gamma(b-a)}e^{\ii\pi a (2 \dd \pm 1)} &\frac{\Gamma(2-b)}{\Gamma(1-a)}e^{\ii\pi (1+a-b) (2 \dd \pm 1)}\\
\frac{\Gamma(b)}{\Gamma(a)} e^{-2\ii\dd\pi(a-b)}&\frac{\Gamma(2-b)}{\Gamma(1+a-b)} e^{-2\ii\dd\pi(a-1)} 
\end{pmatrix}
\end{align}
Moreover, the anti-Stokes directions are the directions $ k \pi$ for $k \in \ZZ$. Indeed, the matrix $M^{\pm}(\dd)$, giving the asymptotic expansion in the direction $2\pi\dd+\theta_0$, changes sign $\pm$ when crossing the directions $ k \pi$ where $k$ is even, and changes sign and changes $\dd$ when crossing the directions $ k \pi$ where  $k$ is odd. Thus, the associated Stokes matrices are obtained by:\\
if $k$ is even:
\begin{align}
S_{k\pi}= M^{+}\left(\frac{k}{2}\right)\left(M^{-}\left(\frac{k}{2}\right)\right)^{-1}=\begin{pmatrix}
1&\frac{2\ii\pi}{\Gamma(1-a)\Gamma(b-a)}e^{\ii k \pi(2a-b)}\\
0&1
\end{pmatrix}
\end{align}
and if $k$ is odd:
\begin{align}
S_{k\pi}=M^{-}\left(\frac{k+1}{2}\right)\left(M^{+}\left(\frac{k-1}{2}\right)\right)^{-1}=\begin{pmatrix}
1&0\\
\frac{2\ii\pi }{\Gamma(a)\Gamma(1+a-b)}e^{-\ii k \pi(2a-b)}&1
\end{pmatrix}.
\end{align}
This generalizes the matrices stated in \cite[Lemma 4, p. 13]{Marco1F1Stokes} for the anti-Stokes directions $0$ and $\pi$.

\begin{rem}
Moreover, the asymptotic expansions stated in (\ref{DA 1F1 -z}), (\ref{DA 1F1 -z bis}) and (\ref{DA 1F1 +z}) agree with the following Kummer identity:
$$\pFq{1}{1}{a}{b}{z}=e^{z} \pFq{1}{1}{b-a}{b}{-z}.$$ 
\end{rem}

\subsection{The Bessel function $J_{\alpha}$}
\label{subsection ex bessel}

One can also recover the asymptotic expansion of the Bessel functions, for every $\alpha \in \QQ \setminus \ZZ$ :
$$ J_{\alpha}(z)=\left(\frac{z}{2}\right)^{\alpha}\frac{1}{\Gamma (\alpha +1)}\pFq{0}{1}{}{\alpha+1}{-\frac {z^{2}}{4}} \quad \text{by \cite[\href{https://dlmf.nist.gov/10.16.E9}{(10.16.9)}]{NIST:DLMF}}.$$
Indeed, in a large sector bisected by $\theta=\pi\dd+\theta_0$, with $\dd \in \ZZ$ and $|\theta_0|<\frac{\pi}{2}$, we apply Theorem \ref{thm DA d sans répétition} at $z/2$ with: \\ 
$p=0, q=1, \kappa=2, b=\alpha+1, ~\rho_0=e^{\frac{\ii\pi}{2}},\rho_1=e^{\frac{3\ii\pi}{2}}$, $\sigma=e^{\ii\pi}$, $\nu=-\alpha-\frac{1}{2}$, $\tau_0 = \left\{
    \begin{array}{ll}
        0 & \mbox{if } \dd \text{ is even} \\
        1 & \mbox{otherwise }
    \end{array}
\right.$, $~\tau_1=1-\tau_0$, $~\delta_0(\theta_0) =1$ and $\delta_1(\theta_0) =e^{-2\ii\pi\nu}$. Theorem \ref{thm DA d sans répétition} yields:
\begin{align*}
J_{\alpha}(z) 
& \underset{z \to \infty}\approx  \left(\frac{z}{2}\right)^{\alpha} \frac{(2\pi)^{-\frac{1}{2}}}{\sqrt{2}}  \sum_{m=0}^{1} e^{\rho_m z}  \delta_{\tau_m}(\theta_0) \sigma^{\dd(\alpha+\frac{1}{2})}  \rho_{\tau_m}^{-\alpha-\frac{1}{2}} \left(\frac{z}{2}\right)^{-\alpha-\frac{1}{2}}\sum_{k=0}^{+\infty} c_k \left(\frac{1}{\rho_m z}\right)^{k}\\
& \underset{z \to \infty}\approx  \frac{1}{\sqrt{2\pi}} z^{-\frac{1}{2}} \sum_{m=0}^{1} e^{\rho_m z}  \delta_{\tau_m}(\theta_0) \sigma^{\dd(\alpha+\frac{1}{2})}  \rho_{\tau_m}^{-\alpha-\frac{1}{2}} \sum_{k=0}^{+\infty} c_k \left(\frac{1}{\rho_m z}\right)^{k}.
\end{align*}
Now, since $q=1$, all the $s_n$, for $n \ge 1$, in (\ref{def ck})  vanish, and $s_0=1$. Eq. (\ref{def ck}) yields (in agreement with \cite[Eq. (30), p. 7]{VolkmerpFq}): 
$$c_k=r_{k,0}(-\nu)_k=\frac{(1+\nu)_k (-\nu)_k}{k!(1-(-1))^k}=\frac{(\alpha+\frac{1}{2})_k (\frac{1}{2}-\alpha)_k}{k!2^{k}}.$$
Thus, we indeed recover:\\
if $\dd$ is even:
\begin{align}
J_{\alpha}(z) 
\underset{z \to \infty}\approx  & \frac{\left(e^{\frac{\ii\pi}{2}(1-2\dd)}\right)^{-\alpha-\frac{1}{2}}}{\sqrt{2\pi}} e^{i z}  z^{-\frac{1}{2}} \pFq{2}{0}{\alpha+\frac{1}{2},\frac{1}{2}-\alpha}{}{\frac{1}{2 i z}}\nonumber\\
&+\frac{\left(e^{\frac{\ii\pi}{2}(-1-2\dd)}\right)^{-\alpha-\frac{1}{2}}}{\sqrt{2\pi}} e^{-i z} z^{-\frac{1}{2}} \pFq{2}{0}{\alpha+\frac{1}{2},\frac{1}{2}-\alpha}{}{\frac{-1}{2 i z}}
\label{DA Bessel J d pair}
\end{align}
and if $\dd$ is odd:
\begin{align}
J_{\alpha}(z) 
\underset{z \to \infty}\approx  & \frac{\left(e^{\frac{\ii\pi}{2}(-1-2\dd)}\right)^{-\alpha-\frac{1}{2}}}{\sqrt{2\pi}} e^{i z}  z^{-\frac{1}{2}} \pFq{2}{0}{\alpha+\frac{1}{2},\frac{1}{2}-\alpha}{}{\frac{1}{2 i z}}\nonumber\\
&+ \frac{\left(e^{\frac{\ii\pi}{2}(1-2\dd)}\right)^{-\alpha-\frac{1}{2}}}{\sqrt{2\pi}} e^{-i z} z^{-\frac{1}{2}} \pFq{2}{0}{\alpha+\frac{1}{2},\frac{1}{2}-\alpha}{}{\frac{-1}{2 i z}}.
\label{DA Bessel J d impair}
\end{align}
This is consistent for every $\dd \in \ZZ$ with \cite[Eq. (7.22), p. 202]{WatsonBessel}. It also agrees with \cite[\href{https://dlmf.nist.gov/10.11.E1}{(10.11.1)}, \href{https://dlmf.nist.gov/10.17.E1}{(10.17.1)}, \href{https://dlmf.nist.gov/10.17.E2}{(10.17.2)} and \href{https://dlmf.nist.gov/10.17.E3}{(10.17.3)}]{NIST:DLMF} which gives:
\begin{align*}
J_{\alpha}(z) 
\underset{z \to \infty}\approx  &  \left(\frac{2}{\pi z}\right)^{\frac{1}{2}}
\left(\cos(\omega) P(z)~+\ii~\sin (\omega) Q(z) \right) \text{ for } |\arg(z)|<\pi	\\
& \text{where } P(z):=\sum_{k=0}^{+\infty} \ii^{2k} a_{2k}(\alpha) z^{-2k},~Q(z):= \sum_{k=0}^{+\infty} \ii^{2k+1} a_{2k+1}(\alpha) z^{-2k-1},\\
& \qquad \quad a_k(\alpha):= \frac{\left(\frac{1}{2} - \alpha\right)_k \left(\frac{1}{2} + \alpha\right)_k}{k!(-2)^k}  \text{ and } \omega := z - \frac{1}{2}\alpha\pi - \frac{1}{4}\pi \\
\iff J_{\alpha}(z)
\underset{z \to \infty}\approx  &  \left(\frac{2}{\pi z}\right)^{\frac{1}{2}}
\left(\frac{e^{\ii\omega}+e^{-\ii\omega}}{2} P(z)~+~\frac{e^{\ii\omega}-e^{-\ii\omega}}{2} Q(z) \right)\\
\iff J_{\alpha}(z)
\underset{z \to \infty}\approx  &  \left(\frac{1}{2 \pi z}\right)^{\frac{1}{2}}
\left(e^{\ii\omega}(P(z)+Q(z))~+~e^{-\ii\omega}(P(z)-Q(z)) \right)\\
\iff J_{\alpha}(z) 
\underset{z \to \infty}\approx  & \frac{e^{\frac{-\ii\pi}{2}(\alpha+\frac{1}{2})}}{\sqrt{2\pi z}} e^{i z} \pFq{2}{0}{\alpha+\frac{1}{2},\frac{1}{2}-\alpha}{}{\frac{1}{2 i z}}+\frac{e^{\frac{\ii\pi}{2}(\alpha+\frac{1}{2})}}{\sqrt{2\pi z}} e^{-i z} \pFq{2}{0}{\alpha+\frac{1}{2},\frac{1}{2}-\alpha}{}{\frac{-1}{2 i z}}.
\end{align*}
\bigskip

Moreover, one can also compute the associated Stokes matrices. Indeed, since $\alpha \in \QQ \setminus \ZZ$, $(J_\alpha,J_{-\alpha})$ is a basis of solutions of the Bessel differential equation:
$$z^2 \frac{d^2 w}{dz^2} + z \frac{dw}{dz} + (z^2 - \alpha^2) w = 0.$$
We note that their asymptotic expansions depend only on $\dd$ and not on $\theta_0$. Thus, the anti-Stokes directions are the directions $ k \pi + \frac{\pi}{2}$ for $k \in \ZZ$. We denote by $M(\dd)$, the matrix of the asymptotic expansion in a large sector bisected by $\theta=\pi\dd+\theta_0$, with $\dd \in \ZZ$ and $|\theta_0|<\frac{\pi}{2}$:
\begin{align}
&M(\dd):=\frac{1}{\sqrt{2\pi}}\begin{pmatrix}
e^{\frac{\ii\pi}{2}(\pm 1-2\dd)\left(-\alpha-\frac{1}{2}\right)} & e^{\frac{\ii\pi}{2}(\pm 1-2\dd)\left(\alpha-\frac{1}{2}\right)}\\
e^{\frac{\ii\pi}{2}(\mp 1-2\dd)\left(-\alpha-\frac{1}{2}\right)} & e^{\frac{\ii\pi}{2}(\mp 1-2\dd)\left(\alpha-\frac{1}{2}\right)}
\end{pmatrix}
\label{matrice DA bessel J}\\
&\text{with the upper sign if $\dd$ is even and the lower sign if $\dd$ is odd.} \nonumber
\end{align}
\bigskip

Thus, we obtain the Stokes matrices by:\\
\begin{align}
S_{2k\pi+\frac{\pi}{2}}&=M(2k+1)\left(M(2k)\right)^{-1}=\begin{pmatrix}
1&2\ii\cos(\alpha\pi)\\
0&1
\end{pmatrix}\\
\text{ and } \quad S_{2k\pi+\frac{3\pi}{2}}&=M(2k+2)\left(M(2k+1)\right)^{-1}=\begin{pmatrix}
1&0\\
2\ii\cos(\alpha\pi)&1
\end{pmatrix}
\end{align}
This is confirmed by \cite[Eq. (35), p. 124]{Gurarie2002stokesstructure}  and \cite[p. 440]{Heading1957b}. We also note that these Stokes matrices are independent of $k$.

\subsection{The modified Bessel function $I_{\alpha}$}

One can deduce the asymptotic expansion and the associated Stokes matrices for the modified Bessel functions from the previous example. Indeed, we have the following relation:
\begin{align*}
I_\alpha(z)=\ii^{-\alpha}J_{\alpha}(\ii z).
\end{align*}
We shall therefore make the change of variable $z=\ii y$ in the asymptotic expansion of $J_{\alpha}$. Let $\dd \in \ZZ$ and $\theta_0 \in \RR^{*}$ with $|\theta_0|<\pi$. We obtain the one in a large sector bisected by $\arg(y)=2\pi\dd+\theta_0$ with $\theta_0 \in \left]0,\pi\right[$ from the one in a large sector bisected by $\arg(z)=2\pi\dd+\theta_0+\frac{\pi}{2}=\pi(2\dd+1)+\theta_0-\frac{\pi}{2}$. Similarly, we obtain the one in a large sector bisected by $\arg(y)=2\pi\dd+\theta_0$ with $\theta_0 \in \left]-\pi,0\right[$ from the one in a large sector bisected by $\arg(z)=\pi(2\dd)+\theta_0+\frac{\pi}{2}$.\\
Thus, in a large sector bisected by $2\pi\dd+\theta_0$, with $|\theta_0|<\pi$:\\ 
if $\theta_0 < 0$, we deduce from (\ref{DA Bessel J d pair}):
\begin{align}
I_{\alpha}(y) 
\underset{y \to \infty}\approx  & \frac{e^{\ii\pi(2\dd-1)(\alpha+\frac{1}{2})}}{\sqrt{2\pi}} e^{-y}  y^{-\frac{1}{2}} \pFq{2}{0}{\alpha+\frac{1}{2},\frac{1}{2}-\alpha}{}{\frac{1}{-2y}} \nonumber\\
&+\frac{e^{2\ii\pi\dd(\alpha+\frac{1}{2})}}{\sqrt{2\pi}} e^{y} y^{-\frac{1}{2}} \pFq{2}{0}{\alpha+\frac{1}{2},\frac{1}{2}-\alpha}{}{\frac{1}{2 y}} \label{DA bessel modifié +}
\end{align}
and if $\theta_0 > 0$, we deduce from (\ref{DA Bessel J d impair}):
\begin{align}
I_{\alpha}(y) 
\underset{y \to \infty}\approx  & \frac{e^{\ii\pi(2\dd+1)(\alpha+\frac{1}{2})}}{\sqrt{2\pi}} e^{-y}  y^{-\frac{1}{2}} \pFq{2}{0}{\alpha+\frac{1}{2},\frac{1}{2}-\alpha}{}{\frac{1}{-2y}}\nonumber\\
&+\frac{e^{2\ii\pi\dd(\alpha+\frac{1}{2})}}{\sqrt{2\pi}} e^{y} y^{-\frac{1}{2}} \pFq{2}{0}{\alpha+\frac{1}{2},\frac{1}{2}-\alpha}{}{\frac{1}{2 y}} \label{DA bessel modifié + bis}
\end{align}
\bigskip

Moreover, one can also compute the associated Stokes matrices. Indeed, since  $\alpha \in \QQ \setminus \ZZ$, $(I_\alpha,I_{-\alpha})$ is a basis of solutions of the modified Bessel differential equation:
$$z^2 \frac{d^2 w}{dz^2} + z \frac{dw}{dz} - (z^2 + \alpha^2) w = 0.$$
We can denote by $M^{\pm}(\dd)$ the matrix of the asymptotic expansion in a large sector bisected by $2\pi\dd+\theta_0$, with $\dd \in \ZZ$ and $|\theta_0|<\pi$, because it depends only on $\dd$ and on the sign $\pm$ of $\theta_0$:
\begin{align}
\label{matrice DA bessel modifié}
M^{\pm}(\dd):=\frac{1}{\sqrt{2\pi}}\begin{pmatrix}
e^{\ii\pi(2\dd \pm 1)\left(\alpha+\frac{1}{2}\right)} & e^{\ii\pi(2\dd \pm 1)\left(-\alpha+\frac{1}{2}\right)}\\
e^{2\ii\pi\dd\left(\alpha+\frac{1}{2}\right)} & e^{2\ii\pi\dd\left(-\alpha+\frac{1}{2}\right)}
\end{pmatrix}
\end{align}
The anti-Stokes directions are the directions $ k \pi$ for $k \in \ZZ$, and we obtain the associated Stokes matrices by:\\
if $k$ is even:
\begin{align}
S_{k\pi}= M^{+}\left(\frac{k}{2}\right)M^{-}\left(\frac{k}{2}\right)^{-1}=\begin{pmatrix}
1&2\ii\cos(\alpha\pi)\\
0&1
\end{pmatrix}
\end{align}
and if $k$ is odd:
\begin{align}
S_{k\pi}=M^{-}\left(\frac{k+1}{2}\right)M^{+}\left(\frac{k-1}{2}\right)^{-1}=\begin{pmatrix}
1&0\\
2\ii\cos(\alpha\pi)&1
\end{pmatrix}.
\end{align}
This extends the case $k=0$ treated in \cite{Fantini2024Video4}.

\subsection{The $p$-Bessel functions}

Kitajima introduced the $p$-Bessel functions, defined in \cite[(3.6), p.10]{pBesselconj} for $\frac{2}{p} \in \{3,4,\cdots\}$ and $\omega \ge 0$, by:
\begin{align*}
J^{[p]}_{\omega}(r)= \frac{\left(\frac{2}{p}\right)^2 r^{\omega}}{p^{\omega-1}\,\Gamma\!\left(\omega+\frac{1}{p}\right)\,\Gamma\!\left(\frac{1}{p}\right)} 
\int_{0}^{1} \cos(ru) \,(1-u^{p})^{\frac{1}{p}+\omega-1}\,du.
\end{align*}
In \cite[§ 3.5, p. 12]{pBesselconj}, he examines the asymptotic behavior of these functions as $r \to +\infty$.\\
Theorem \ref{thm DA} provides the complete asymptotic expansion, which does not seem to be known yet, thereby determining their asymptotic behavior.
\bigskip

Expanding the cosine in power series and making the change of variable $y=u^{p}$, we have:
\begin{align*}
J^{[p]}_{\omega}(r)&= \frac{\left(\frac{2}{p}\right)^2 r^{\omega}}{p^{\omega-1}\,\Gamma\!\left(\omega+\frac{1}{p}\right)\,\Gamma\!\left(\frac{1}{p}\right)} \int_{0}^{1} \sum_{k=0}^{+\infty}\frac{(-1)^{k} (ru)^{2k}}{(2k)!} \,(1-u^{p})^{\frac{1}{p}+\omega-1}\,du \\
&= \frac{4 ~ r^{\omega}}{p^{\omega+1}\,\Gamma\!\left(\omega+\frac{1}{p}\right)\,\Gamma\!\left(\frac{1}{p}\right)} \sum_{k=0}^{+\infty}\frac{(-1)^{k} r^{2k}}{(2k)!} \int_{0}^{1} (u^{p})^{\frac{2k}{p}}(1-u^{p})^{\frac{1}{p}+\omega-1}\,du \\
&= \frac{4 ~ r^{\omega}}{p^{\omega+1}\,\Gamma\!\left(\omega+\frac{1}{p}\right)\,\Gamma\!\left(\frac{1}{p}\right)} \sum_{k=0}^{+\infty}\frac{(-1)^{k} r^{2k}}{(2k)! p} \int_{0}^{1} y^{\frac{2k}{p}+\frac{1-p}{p}}(1-y)^{\frac{1}{p}+\omega-1}\,dy
\end{align*}
We recognize the beta function defined in (\ref{fonction beta def et prop}). This gives:
\begin{align*}
J^{[p]}_{\omega}(r)&= \frac{4 ~ r^{\omega}}{p^{\omega+2}\,\Gamma\!\left(\omega+\frac{1}{p}\right)\,\Gamma\!\left(\frac{1}{p}\right)} \sum_{k=0}^{+\infty}\frac{(-1)^{k} r^{2k}}{(2k)!} \frac{\Gamma\left(\frac{2k+1}{p}\right)\Gamma\left(\frac{1}{p}+\omega\right)}{\Gamma\left(\frac{2k+2}{p}+\omega\right)}.
\end{align*}
Now, setting $K=\frac{2}{p}	\in \{3,4,\cdots\}$, by (\ref{Gamma(K(y+n))=}) applied to $y=\frac{1}{pK}=\frac{1}{2}$ and $n=k$, we have:
\begin{align*}
\Gamma\left(\frac{2k+1}{p}\right)=\Gamma\left(K\left(k+\frac{1}{pK}\right)\right)=\Gamma\left(\frac{1}{p}\right)K^{K k}\prod_{i=0}^{K-1}\left(\frac{1}{2}+\frac{i}{K}\right)_k
\end{align*}
and by (\ref{Gamma(K(y+n))=}) applied to $y=1+\frac{\omega}{K}$ and $n=k$, we have:
\begin{align*}
\Gamma\left(\frac{2k+2}{p}+\omega\right)=\Gamma\left(K\left(k+1+\frac{\omega}{K}\right)\right)=\Gamma\left(K+\omega\right)K^{K k}\prod_{i=0}^{K-1}\left(1+\frac{\omega+i}{K}\right)_k.
\end{align*}
By (\ref{prod (i/K)n = factorielle}), we have $(2k)!=2^{2k}\left(\frac{1}{2}\right)_k k!$. Hence, we obtain:
\begin{align*}
J^{[p]}_{\omega}(r)&= \frac{4 ~ r^{\omega}}{p^{\omega+2}\Gamma\left(K+\omega\right)} \sum_{k=0}^{+\infty}\frac{(-1)^{k} r^{2k}}{2^{2k}\left(\frac{1}{2}\right)_k k!} \frac{\prod_{i=0}^{K-1}\left(\frac{1}{2}+\frac{i}{K}\right)_k}{\prod_{i=0}^{K-1}\left(1+\frac{\omega+i}{K}\right)_k}\\
&= \frac{4 ~ r^{\omega}}{p^{\omega+2}\Gamma\left(K+\omega\right)} \pFq{K-1}{K}{\left(\frac{1}{2}+\frac{i}{K}\right)_{1 \leq i \leq K-1}}{\left(1+\frac{\omega+i}{K}\right)_{0 \leq i \leq K-1}}{-\frac{r^{2}}{4}}.
\end{align*}
We recover a hypergeometric $E$-function. By Theorem \ref{thm DA}, we have the complete asymptotic expansion.\\
Let us compute the dominant terms. There are two dominant terms of the form $H_m(r)$ in the complete asymptotic expansion of this $_{K-1}F_{K}$, one in $e^{\ii r}  r^{\nu} \sum_{k=0}^{+\infty} c_k \left(\frac{1}{\ii  r}\right)^{k} $ and the other in $e^{-\ii r}  r^{\nu} \sum_{k=0}^{+\infty} c_k \left(\frac{-1}{\ii  r}\right)^{k} $, where:
\begin{align*}
\nu&=\sum_{i=1}^{K-1}\left(\frac{1}{2}+\frac{i}{K}\right)-\sum_{i=0}^{K-1}\left(1+\frac{\omega+i}{K}\right)+\frac{1}{2}\\
&=\frac{K}{2}-K-\omega=-\frac{1}{p}-\omega.
\end{align*}
Moreover, for $\dd=0$, $\tau_m=m$ and by Remark \ref{rem simplification delta 0 thm4}, we have:
\begin{align*}
C_0(0)&=\frac{\prod_{i=0}^{K-1}\Gamma\left(1+\frac{\omega+i}{K}\right)}{\prod_{i=1}^{K-1}\Gamma\left(\frac{1}{pK}+\frac{i}{K}\right)} \frac{1}{\sqrt{\pi}~2^{-\frac{1}{p}-\omega+1}}  e^{\frac{-\ii\pi}{2}\left(\frac{1}{p}+\omega\right)} \\
C_1(0)&=\frac{\prod_{i=0}^{K-1}\Gamma\left(1+\frac{\omega+i}{K}\right)}{\prod_{i=1}^{K-1}\Gamma\left(\frac{1}{pK}+\frac{i}{K}\right)} \frac{1}{\sqrt{\pi}~2^{-\frac{1}{p}-\omega+1}}  e^{\frac{\ii\pi}{2}\left(\frac{1}{p}+\omega\right)}
\end{align*}
Thus, since $c_0=1$, keeping only the dominant term, we obtain:
\begin{align*}
J^{[p]}_{\omega}(r) &\underset{r \to +\infty}\sim  \frac{4 ~ r^{\omega}}{p^{\omega+2}\Gamma\left(K+\omega\right)}\left(C_0(0)e^{\ii r}  r^{-\frac{1}{p}-\omega}+C_1(0)e^{-\ii r}  r^{-\frac{1}{p}-\omega}\right)\\
&\underset{r \to +\infty}\sim  \frac{2^{\frac{1}{p}+\omega+1}}{p^{\omega+2}\Gamma\left(K+\omega\right)}\frac{\prod_{i=0}^{K-1}\Gamma\left(1+\frac{\omega+i}{K}\right)}{\prod_{i=0}^{K-1}\Gamma\left(\frac{1}{pK}+\frac{i}{K}\right)} \left(e^{\ii r}e^{\frac{-\ii\pi}{2}\left(\frac{1}{p}+\omega\right)} + e^{-\ii r} e^{\frac{\ii\pi}{2}\left(\frac{1}{p}+\omega\right)}\right) r^{-\frac{1}{p}}.
\end{align*}
Therefore, by (\ref{duplication gamma}) applied to $z=1+\frac{\omega}{K}$ and to $z=\frac{1}{pK}=\frac{1}{2}$, we have:
\begin{align*}
J^{[p]}_{\omega}(r) &\underset{r \to +\infty}\sim  \frac{2^{\frac{1}{p}+\omega+1}K^{-K-\omega+\frac{1}{p}}}{p^{\omega+2}\Gamma\left(\frac{1}{p}\right)} \left(e^{\ii r}e^{\frac{-\ii\pi}{2}\left(\frac{1}{p}+\omega\right)} + e^{-\ii r} e^{\frac{\ii\pi}{2}\left(\frac{1}{p}+\omega\right)}\right) r^{-\frac{1}{p}}\\
&\underset{r \to +\infty}\sim  \frac{2^{\frac{1}{p}+\omega+2}K^{-K-\omega+\frac{1}{p}}}{p^{\omega+2}\Gamma\left(\frac{1}{p}\right)} \cos\left(r-\frac{\pi}{2}\left(\frac{1}{p}+\omega\right)\right) r^{-\frac{1}{p}}\\
&\underset{r \to +\infty}\sim  \frac{4}{p^{2-\frac{1}{p}}\Gamma\left(\frac{1}{p}\right)} \cos\left(r-\frac{\pi}{2}\left(\frac{1}{p}+\omega\right)\right) r^{-\frac{1}{p}}
\end{align*}
This is in perfect agreement with \cite[(3.8), p.11]{pBesselconj}. The amplitude is independent of $\omega$ (only the oscillation phase depends on $\omega$), as conjectured by Kitajima in \cite[\S 3.5, p. 12]{pBesselconj}, and the decay is in $r^{-\frac{1}{p}}=r^{-\frac{K}{2}}$. In particular, for $p=2$, we recover the known asymptotic behavior mentioned in \cite[p. 12]{pBesselconj}:
\begin{align*}
J^{[2]}_{\omega}(r)=J_{\omega}(r) \sim \sqrt{\frac{2}{\pi r}} \cos\!\left(r - \frac{\pi}{2}\omega - \frac{\pi}{4}\right).
\end{align*}

\subsection{Kummer's second theorem}
\begin{rem}
We have the following relation, sometimes called Kummer's second theorem, cf. \cite[Eq. (13), p. 49]{secondKummer2023} :
\begin{align}
e^{-z}\pFq{1}{1}{a}{2a}{2z}=\pFq{0}{1}{}{a+\frac{1}{2}}{\frac{z^{2}}{4}}.
\end{align}
We will check that these two expressions have the same asymptotic expansion.
\bigskip

Indeed, on the one hand, by (\ref{DA 1F1 +z}), denoting by $\pm$ the sign of $\theta_0$, in a large sector bisected by $2\pi\dd+\theta_0$ with $|\theta_0|<\pi$, we have:
\begin{align}
e^{-z}\pFq{1}{1}{a}{2a}{2z}
\underset{z \to \infty}\approx ~~ & \frac{\Gamma(2a)}{\Gamma(a)}e^{\ii\pi a (2 \dd \pm 1)} e^{-z} (2z)^{-a} \pFq{2}{0}{a,1-a}{}{\frac{-1}{2z}}\nonumber\\
&+\frac{\Gamma(2a)}{\Gamma(a)} e^{2\ii\dd\pi a} e^{z} (2z)^{-a} \pFq{2}{0}{1-a,a}{}{\frac{1}{2z}}. \label{DA pour second kummer}
\end{align}
On the other hand, by (\ref{DA Bessel J d pair}) and (\ref{DA Bessel J d impair}), replacing $\alpha$ by $a-\frac{1}{2}$, in a large sector bisected by $\theta=\pi\dd+\theta_0$,  with $|\theta_0|<\frac{\pi}{2}$, we have: \\
if $\dd$ is even:
\begin{align}
\frac{1}{\Gamma (a+\frac{1}{2})}\pFq{0}{1}{}{a+\frac{1}{2}}{-\frac {z^{2}}{4}} \underset{z \to \infty}\approx & \frac{(2\pi)^{-\frac{1}{2}}}{\sqrt{2}} \Bigg( e^{\ii z} e^{\ii\pi\dd a}  e^{\frac{-\ii\pi}{2}a} \left(\frac{z}{2}\right)^{-a}\pFq{2}{0}{a,1-a}{}{\frac{1}{2 \ii z}}\nonumber\\
&+e^{-\ii z}  e^{2\ii\pi a} e^{\ii\pi\dd a} e^{\frac{-3\ii\pi}{2}a} \left(\frac{z}{2}\right)^{-a}\pFq{2}{0}{a,1-a}{}{\frac{1}{-2\ii z}}\Bigg)
\label{DA 0F1 - d pair}
\end{align}
and if $\dd$ is odd:
\begin{align}
\frac{1}{\Gamma (a+\frac{1}{2})}\pFq{0}{1}{}{a+\frac{1}{2}}{-\frac {z^{2}}{4}} \underset{z \to \infty}\approx & \frac{(2\pi)^{-\frac{1}{2}}}{\sqrt{2}} \Bigg( e^{\ii z} e^{2\ii\pi a} e^{\ii\pi\dd a}  e^{\frac{-3\ii\pi}{2}a} \left(\frac{z}{2}\right)^{-a}\pFq{2}{0}{a,1-a}{}{\frac{1}{2 \ii z}}\nonumber\\
&+e^{-\ii z} e^{\ii\pi\dd a} e^{\frac{-\ii\pi}{2}a} \left(\frac{z}{2}\right)^{-a}\pFq{2}{0}{a,1-a}{}{\frac{1}{-2\ii z}}\Bigg)
\label{DA 0F1 - d impair}
\end{align}
We make the change of variable $z=\ii y$ to obtain the asymptotic expansion of $\pFq{0}{1}{}{a+\frac{1}{2}}{\frac{y^{2}}{4}}$. We obtain the one in a large sector bisected by $\arg(y)=2\pi\dd+\theta_0$ with $\theta_0 \in \left]0,\pi\right[$ from the one in a large sector bisected by $\arg(z)=2\pi\dd+\theta_0+\frac{\pi}{2}=\pi(2\dd+1)+\theta_0-\frac{\pi}{2}$, and the one in a large sector bisected by $\arg(y)=2\pi\dd+\theta_0$ with $\theta_0 \in \left]-\pi,0\right[$ from the one in a large sector bisected by $\arg(z)=\pi(2\dd)+\theta_0+\frac{\pi}{2}$.\\
Thus, in a large sector bisected by $2\pi\dd+\theta_0$,$~|\theta_0|<\pi$, we have: \\
if $\theta_0 < 0$, by (\ref{DA 0F1 - d pair}):
\begin{align}
\pFq{0}{1}{}{a+\frac{1}{2}}{\frac {y^{2}}{4}} \underset{y \to \infty}\approx & \frac{2^{a} \Gamma (a+\frac{1}{2})}{2\sqrt{\pi}} \Bigg( e^{-y} e^{2\ii\pi\dd a}  e^{\frac{-\ii\pi}{2}a} (\ii y)^{-a}\pFq{2}{0}{a,1-a}{}{\frac{1}{-2y}}\nonumber\\
&+e^{y}  e^{2\ii\pi a} e^{2\ii\pi\dd a} e^{\frac{-3\ii\pi}{2}a} (\ii y)^{-a}\pFq{2}{0}{a,1-a}{}{\frac{1}{2y}}\Bigg)
\label{DA 0F1 + d pair}
\end{align}
and if $\theta_0 > 0$, by (\ref{DA 0F1 - d impair}):
\begin{align}
\pFq{0}{1}{}{a+\frac{1}{2}}{\frac {y^{2}}{4}} \underset{y \to \infty}\approx & \frac{2^{a} \Gamma (a+\frac{1}{2})}{2\sqrt{\pi}} \Bigg( e^{-y} e^{2\ii\pi a} e^{\ii\pi(2\dd+1) a}  e^{\frac{-3\ii\pi}{2}a} (\ii y)^{-a}\pFq{2}{0}{a,1-a}{}{\frac{1}{-2y}}\nonumber\\
&+e^{y} e^{\ii\pi(2\dd+1) a} e^{\frac{-\ii\pi}{2}a} (\ii y)^{-a}\pFq{2}{0}{a,1-a}{}{\frac{1}{2y}}\Bigg).
\label{DA 0F1 + d impair}
\end{align}
Now, (\ref{duplication gamma}) applied to $m=2$ and $z=a$ gives:
\begin{align*}
\Gamma\left(a+\frac{1}{2}\right)\Gamma(a)&=(2\pi)^{\frac{1}{2}}2^{\frac{1}{2}-2a}\Gamma(2a)\\
\text{so that} \qquad \frac{\Gamma(2a)2^{-a}}{\Gamma(a)}&=\frac{2^{a} \Gamma (a+\frac{1}{2})}{2\sqrt{\pi}}
\end{align*}
and since:
\begin{align*}
e^{2\ii\pi\dd a}  e^{\frac{-\ii\pi}{2}a} \ii^{-a}&=e^{\ii\pi a(2\dd-1)}\\
e^{2\ii\pi a} e^{2\ii\pi\dd a} e^{\frac{-3\ii\pi}{2}a} \ii^{-a}&=e^{2\ii\pi\dd a}\\
e^{2\ii\pi a} e^{\ii\pi(2\dd+1) a}  e^{\frac{-3\ii\pi}{2}a} \ii^{-a}&=e^{\ii\pi(2\dd+1) a}\\
e^{\ii\pi(2\dd+1) a} e^{\frac{-\ii\pi}{2}a} \ii^{-a}&=e^{2\ii\pi\dd a}
\end{align*}
the formulas (\ref{DA 0F1 + d pair}) and (\ref{DA 0F1 + d impair}) coincide with (\ref{DA pour second kummer}).
\end{rem}

\subsection{The Whittaker function $W_{k,m}$}

Theorem \ref{thm DA} also allows us to recover the asymptotic expansion of the Whittaker function, in the generic case, see \cite[Eq. (4), p. 1]{HeadingStokesWhittaker}, \cite[p. 723]{andre2000series} or \cite[\href{https://dlmf.nist.gov/13.14.E33}{(13.14.33)}]{NIST:DLMF}:
\begin{align*}
W_{k,m}\left(z\right)=\frac{\Gamma\left(-2m\right)}{\Gamma\left(\frac{1}{2}-m-k\right)}M_{k,m}\left(z\right)+\frac{\Gamma\left(2m\right)}{\Gamma\left(\frac{1}{2}+m-k\right)}M_{k,-m}\left(z\right)
\end{align*}
where, see \cite[p. 723]{andre2000series} or \cite[\href{https://dlmf.nist.gov/13.14.E2}{(13.14.2)}]{NIST:DLMF}:
\begin{align*}
M_{k,m}(z) = z^{\frac{1}{2} +m} e^{-\frac{z}{2}} \pFq{1}{1}{\frac{1}{2} +m- k}{1+2m}{z}.
\end{align*}
Now, by (\ref{DA 1F1 +z}), in a large sector bisected by $\theta=2\pi\dd+\theta_0$,  with $|\theta_0|<\pi$, we have:
\begin{align*}
& \pFq{1}{1}{\frac{1}{2} +m- k}{1+2m}{z}\\
\underset{z \to \infty}\approx ~~ & \frac{\Gamma(1+2m)}{\Gamma(\frac{1}{2}+m+k)}e^{\ii\pi (\frac{1}{2} +m- k) (2 \dd \pm 1)} z^{-\frac{1}{2} -m+ k} \pFq{2}{0}{\frac{1}{2} +m- k,\frac{1}{2} -m- k}{}{\frac{-1}{z}}\\
+&\frac{\Gamma(1+2m)}{\Gamma(\frac{1}{2} +m- k)} e^{2\ii\dd\pi(\frac{1}{2} +m+k)} e^{z} z^{-\frac{1}{2} -m- k} \pFq{2}{0}{\frac{1}{2}-m+k,\frac{1}{2}+m+ k}{}{\frac{1}{z}}
\end{align*}
so, we have:
\begin{align*}
M_{k,m}(z) 
\underset{z \to \infty}\approx ~~ & \frac{\Gamma(1+2m)}{\Gamma(\frac{1}{2}+m+k)}e^{\ii\pi (\frac{1}{2} +m- k) (2 \dd \pm 1)} e^{-\frac{z}{2}} z^{k} \pFq{2}{0}{\frac{1}{2} +m- k,\frac{1}{2} -m- k}{}{\frac{-1}{z}}\\
+&\frac{\Gamma(1+2m)}{\Gamma(\frac{1}{2} +m- k)} e^{2\ii\dd\pi(\frac{1}{2} +m+k)} e^{\frac{z}{2}} z^{- k} \pFq{2}{0}{\frac{1}{2}-m+k,\frac{1}{2}+m+ k}{}{\frac{1}{z}}.
\end{align*}
A similar asymptotic expansion holds for $M_{k,-m}\left(z\right)$, replacing $m$ by $-m$. Thus, letting
\begin{align*}
\phi_{+}(z)&=e^{\frac{z}{2}} z^{- k} \pFq{2}{0}{\frac{1}{2}+m+ k,\frac{1}{2}-m+k}{}{\frac{1}{z}}\\
\text{ and } \quad \phi_{-}(z)&=e^{-\frac{z}{2}} z^{k} \pFq{2}{0}{\frac{1}{2} +m- k,\frac{1}{2} -m- k}{}{\frac{-1}{z}},
\end{align*}
in a large sector bisected by $\arg(z)=2\pi\dd+\theta_0$, $|\theta_0|<\pi$ and $\theta_0$ of sign $\pm$, we have:
\begin{align*}
W_{k,m}\left(z\right) \underset{z \to \infty}\approx ~ & A^{\pm}_{0}(\dd)\phi_{-}(z)+A_{1}(\dd)\phi_{+}(z)\\
\text{where }\quad A^{\pm}_{0}(\dd):=~&\frac{\Gamma\left(-2m\right)}{\Gamma\left(\frac{1}{2}-m-k\right)}\frac{\Gamma(1+2m)}{\Gamma(\frac{1}{2}+m+k)}e^{\ii\pi (\frac{1}{2} +m-k) (2 \dd \pm 1)} \\
+&\frac{\Gamma\left(2m\right)}{\Gamma\left(\frac{1}{2}+m-k\right)} \frac{\Gamma(1-2m)}{\Gamma(\frac{1}{2}-m+k)}e^{\ii\pi (\frac{1}{2} -m- k) (2 \dd \pm 1)} \\
\text{and }\quad A_{1}(\dd):=~& \frac{\Gamma\left(-2m\right)}{\Gamma\left(\frac{1}{2}-m-k\right)}\frac{\Gamma(1+2m)}{\Gamma(\frac{1}{2} +m-k)} e^{2\ii\dd\pi(\frac{1}{2} +m+k)}\\
+&\frac{\Gamma\left(2m\right)}{\Gamma\left(\frac{1}{2}+m-k\right)}\frac{\Gamma(1-2m)}{\Gamma(\frac{1}{2} -m- k)} e^{2\ii\dd\pi(\frac{1}{2} -m+k)}.
\end{align*}
In particular, for $\dd=0$, using the //FullSimplify command of Mathematica, we have $A^{\pm}_{0}(0)=1$ and $A_{1}(0)=0$. Hence, for $|\arg(z)|<\pi$, we have $W_{k,m}\left(z\right) \underset{z \to \infty}\approx \phi_{-}(z)$. This is the same asymptotic expansion as stated in \cite[p. 723]{andre2000series} .
\bigskip

Moreover, one can compute the associated Stokes matrices. Indeed, the Whittaker differential equation: 
$$\frac{d^2 W}{dz^2} + \Big(-\frac{1}{4} + \frac{k}{z} + \frac{\frac{1}{4} - m^2}{z^2} \Big) W = 0$$
admits $(W_{k,m}(z), W_{-k,m}(-z))$ as a basis of solutions. By (\ref{DA 1F1 -z}) and (\ref{DA 1F1 -z bis}), we have:
\begin{align*}
&\pFq{1}{1}{\frac{1}{2} +m+ k}{1+2m}{-z} \\
\underset{z \to \infty}\approx ~ & \frac{\Gamma(1+2m)}{\Gamma(\frac{1}{2}+m-k)}e^{2\ii\pi\dd (\frac{1}{2} +m+ k)} z^{-\frac{1}{2} -m- k} \pFq{2}{0}{\frac{1}{2} +m+ k,\frac{1}{2} -m+ k}{}{\frac{1}{z}}\\
&\hspace{-3cm}+\frac{\Gamma(1+2m)}{\Gamma(\frac{1}{2} +m+ k)} e^{\ii\pi(\frac{1}{2}+m-k)(2\dd \pm 1)} e^{-z} z^{-\frac{1}{2}-m+k} \pFq{2}{0}{\frac{1}{2} -m-k,\frac{1}{2}+m-k}{}{\frac{-1}{z}}.
\end{align*}
Thus, we have:
\begin{align*}
&M_{-k,m}(-z) = ~ e^{\ii\pi(\frac{1}{2} +m)}z^{\frac{1}{2} +m} e^{\frac{z}{2}} \pFq{1}{1}{\frac{1}{2} +m+ k}{1+2m}{-z}\\
\underset{z \to \infty}\approx ~ & \frac{\Gamma(1+2m)}{\Gamma(\frac{1}{2}+m- k)}e^{\ii\pi(\frac{1}{2} +m)}e^{2\ii\pi\dd (\frac{1}{2} +m+ k)} \phi_{+}(z) \\
&+\frac{\Gamma(1+2m)}{\Gamma(\frac{1}{2} +m+ k)} e^{\ii\pi(\frac{1}{2} +m)}e^{\ii\pi(\frac{1}{2}+m-k)(2\dd \pm 1)} \phi_{-}(z).
\end{align*}
We deduce $M_{-k,-m}(-z)$ by replacing $m$ by $-m$, and then:
\begin{align*}
W_{-k,m}\left(-z\right)\underset{z \to \infty}\approx ~ & B^{\pm}_{0}(\dd)\phi_{-}(z)+B_{1}(\dd)\phi_{+}(z)\\
\text{where }\quad B^{\pm}_{0} :=~& \frac{\Gamma\left(-2m\right)}{\Gamma\left(\frac{1}{2}-m+k\right)}\frac{\Gamma(1+2m)}{\Gamma(\frac{1}{2} +m+ k)} e^{\ii\pi(\frac{1}{2} +m)}e^{\ii\pi(\frac{1}{2}+m-k)(2\dd \pm 1)} \\
+&\frac{\Gamma\left(2m\right)}{\Gamma\left(\frac{1}{2}+m+k\right)}\frac{\Gamma(1-2m)}{\Gamma(\frac{1}{2} -m+ k)} e^{\ii\pi(\frac{1}{2} -m)}e^{\ii\pi(\frac{1}{2}-m-k)(2\dd \pm 1)}  \\
\text{and }\quad B_{1}(\dd):=~& \frac{\Gamma\left(-2m\right)}{\Gamma\left(\frac{1}{2}-m+k\right)}\frac{\Gamma(1+2m)}{\Gamma(\frac{1}{2}+m- k)}e^{\ii\pi(\frac{1}{2} +m)}e^{2\ii\pi\dd (\frac{1}{2} +m+ k)}  \\
+&\frac{\Gamma\left(2m\right)}{\Gamma\left(\frac{1}{2}+m+k\right)} \frac{\Gamma(1-2m)}{\Gamma(\frac{1}{2}-m-k)}e^{\ii\pi(\frac{1}{2} -m)}e^{2\ii\pi\dd (\frac{1}{2} -m+ k)} .
\end{align*}
Thus, we can denote by $M^{\pm}(\dd)$ the matrix of the asymptotic expansion in a large sector bisected by $\arg(z)=2\pi\dd+\theta_0$, with $\dd \in \ZZ$, $|\theta_0|<\pi$, because it depends only on $\dd$ and on the sign $\pm$ of $\theta_0$:
\begin{align}
\label{matrice DA Whittaker}
M^{\pm}(\dd):=\begin{pmatrix}
A^{\pm}_{0}(\dd) & B^{\pm}_{0}(\dd)\\
A_{1}(\dd) & B_{1}(\dd)
\end{pmatrix}
\end{align}
The anti-Stokes directions are the directions $ \dd \pi$ for $\dd  \in \ZZ$, and we obtain, using the //FullSimplify command of Mathematica, the associated Stokes matrices by:\\
if $\dd $ is even:
\begin{align}
S_{\dd \pi}&= M^{+}\left(\frac{\dd }{2}\right)\left(M^{-}\left(\frac{\dd }{2}\right)\right)^{-1}\nonumber\\
&=\begin{pmatrix}
1&\frac{\ii e^{-2\ii\dd k\pi}}{\pi}\left(\cos(2k\pi)+\cos(2\pi m)\right)\Gamma(\frac{1}{2} -m- k)\Gamma(\frac{1}{2} +m-k)\\
0&1
\end{pmatrix}
\end{align}
and if $\dd $ is odd:
\begin{align}
S_{\dd \pi}&=M^{-}\left(\frac{\dd +1}{2}\right)\left(M^{+}\left(\frac{\dd -1}{2}\right)\right)^{-1}\nonumber\\
&=\begin{pmatrix}
1&0\\
\frac{\ii e^{2\ii\dd k\pi}}{\pi}\left(\cos(2k\pi)+\cos(2m\pi)\right)\Gamma(\frac{1}{2} -m+k)\Gamma(\frac{1}{2} +m+k)&1
\end{pmatrix}.
\end{align}
One can simplify further. Indeed, we have:
\begin{align*}
\cos(2k\pi)+\cos(2m\pi)&=2\cos((k+m)\pi)\cos((k-m)\pi)\\
&=2\sin\left(\left(\frac{1}{2}-k-m\right)\pi\right)\sin\left(\left(\frac{1}{2}-k+m\right)\pi\right)\\
&=2\frac{\pi}{\Gamma(\frac{1}{2} -m-k)\Gamma(\frac{1}{2} +m+k)}\frac{\pi}{\Gamma(\frac{1}{2} +m-k)\Gamma(\frac{1}{2} -m+k)}
\end{align*}
We finally obtain:\\
if $\dd$ is even:
\begin{align}
S_{\dd \pi}=\begin{pmatrix}
1&\frac{2\ii\pi e^{-2\ii\dd k\pi}}{\Gamma(\frac{1}{2} +m+ k)\Gamma(\frac{1}{2} -m+k)}\\
0&1
\end{pmatrix}
\end{align}
and if $\dd $ is odd:
\begin{align}
S_{\dd \pi}=\begin{pmatrix}
1&0\\
\frac{2\ii\pi e^{2\ii\dd k\pi}}{\Gamma(\frac{1}{2} -m-k)\Gamma(\frac{1}{2} +m-k)}&1
\end{pmatrix}.
\end{align}
This is the same result as stated in \cite[Eqns. (16) and (17), p. 201]{HeadingStokesWhittaker}.

\subsection{The Fresnel function $F=C+\ii S$}

One can recover the asymptotic expansion of the Fresnel function. By \cite[\href{https://dlmf.nist.gov/7.11.E6}{(7.11.6)}]{NIST:DLMF} or \cite[Eqns. (4.06) and (4.07), p. 44]{Olver1997}, the Fresnel function is defined by:
\begin{align*}
F(z)&:=C(z)+\ii S(z)=z e^{\frac{\ii\pi}{2}z^{2}}\pFq{1}{1}{1}{\frac{3}{2}}{-\frac{\ii\pi}{2}z^{2}}\\
\text{where} \quad C(z) &= \int_{0}^{z} \cos\left(\frac{1}{2}\pi t^{2}\right) \, dt \quad \text{and} \quad
S(z) = \int_{0}^{z} \sin\left(\frac{1}{2}\pi t^{2}\right) \, dt.
\end{align*} 
Using Corollary \ref{cor 2 xi z mu}, with $\xi=-\frac{\ii\pi}{2},~\arg(\xi)=-\frac{\pi}{2}$, $\mu=2$, and $p=q=\kappa=1$, $a=1$, $b=3/2$, $\nu=\frac{-1}{2}$, $\sigma=e^{2\ii\pi}$, we have in a large sector bisected by  $\arg(z)=\pi\dd+\theta_0+\frac{\pi}{4}$, with $\dd \in \ZZ$ and $|\theta_0|<\frac{\pi}{2}$:\\
if $\theta_0 <0$:
\begin{align}
& \pFq{1}{1}{1}{\frac{3}{2}}{-\frac{\ii\pi}{2}z^{2}} \underset{z \to \infty}\approx \frac{e^{\ii\pi(2\dd-1)}}{-\ii\pi} z^{-2} \sum\limits_{k=0}^{+\infty} \frac{(1)_k (\frac{1}{2})_k}{k!}\left(\frac{2}{\ii\pi z^{2}}\right)^{k} \nonumber \\
&+\frac{e^{\ii\pi(\dd-1)}}{\sqrt{2}\sqrt{-\ii}} \delta_{0}(-\theta_0) e^{-\frac{\ii\pi}{2} z^{2}} z^{-1} \sum_{k=0}^{+\infty} c_k \left(\frac{-2}{\ii\pi z^{2}}\right)^{k}
\label{DA 1F1 z2 theta-}
\end{align}
and if $\theta_0 >0$:
\begin{align}
& \pFq{1}{1}{1}{\frac{3}{2}}{-\frac{\ii\pi}{2}z^{2}} \underset{z \to \infty}\approx \frac{e^{\ii\pi(2\dd+1)}}{-\ii\pi} z^{-2} \sum\limits_{k=0}^{+\infty} \frac{(1)_k (\frac{1}{2})_k}{k!}\left(\frac{2}{\ii\pi z^{2}}\right)^{k} \nonumber \\
&+\frac{e^{\ii\pi\dd}}{\sqrt{2}\sqrt{-\ii}} \delta_{0}(-\theta_0) e^{-\frac{\ii\pi}{2} z^{2}} z^{-1} \sum_{k=0}^{+\infty} c_k \left(\frac{-2}{\ii\pi z^{2}}\right)^{k}
\label{DA 1F1 z2 theta+}
\end{align}

We get $c_k=\frac{(0)_k(\frac{1}{2})_k}{k!} = \left\{
    \begin{array}{ll}
        1 & \mbox{if } k=0 \\
        0 & \mbox{otherwise }
    \end{array}
\right.$ by (\ref{c_k cas 2 2}), and $\delta_{0}(-\theta_0) = \left\{
    \begin{array}{ll}
        1 & \mbox{if }  0 < \theta_0  \\
        e^{\ii\pi} & \mbox{if } \theta_0 < 0
    \end{array}
\right.$ by Remark \ref{rem delta ne depend que du signe de theta 0}.
Thus, denoting by $\pm$ the sign of $\theta_0$, in a large sector bisected by $\pi\dd+\theta_0+\frac{\pi}{4}$, with $\dd \in \ZZ$ and $|\theta_0|<\frac{\pi}{2}$, Eqns. (\ref{DA 1F1 z2 theta-}) and (\ref{DA 1F1 z2 theta+}) can be combined as:
\begin{align*}
\pFq{1}{1}{1}{\frac{3}{2}}{-\frac{\ii\pi}{2}z^{2}} \underset{z \to \infty}\approx \frac{e^{\ii\pi(2\dd \pm 1)}}{-\ii\pi} z^{-2} \pFq{2}{0}{1,\frac{1}{2}}{}{\frac{2}{\ii\pi z^{2}}}+\frac{e^{\ii\pi\dd}}{\sqrt{2}\sqrt{-\ii}} e^{-\frac{\ii\pi}{2} z^{2}} z^{-1}.
\end{align*}
Thus, we obtain:
\begin{align*}
F(z) \underset{z \to \infty}\approx \frac{e^{\ii\pi(2\dd \pm 1)}}{-\ii\pi z} e^{\frac{\ii\pi}{2} z^{2}} \pFq{2}{0}{1,\frac{1}{2}}{}{\frac{2}{\ii\pi z^{2}}}+e^{\ii\pi\dd}\frac{1+\ii}{2}.
\end{align*}
This generalizes the case $d=0$ stated in \cite[Ex1.4 Ch.3 p. 67]{Olver1997}.
\bigskip

Moreover, one can also compute the associated Stokes matrices. Indeed, $F(z)= \int_{0}^{z} e^{\frac{\ii\pi t^{2}}{2}} \, dt$ hence $\left(F,1\right)$ is a basis of solutions of the Fresnel  differential equation:
$$y''-\ii\pi z y'=0.$$
We then denote by $M^{\pm}(\dd)$ the matrix of the asymptotic expansion in a large sector bisected by $\arg(z)=\pi\dd+\theta_0+\frac{\pi}{4},$ with $\dd \in \ZZ$ and $|\theta_0|<\frac{\pi}{2}$, which depends only on $\dd$ and on the sign $\pm$ of $\theta_0$. We have:
\begin{align}
\label{matrice DA Fresnel}
M^{\pm}(\dd):=\begin{pmatrix}
\frac{e^{\ii\pi(2\dd \pm 1)}}{-\ii\pi} & 0\\
e^{\ii\pi\dd}\,\frac{1+\ii}{2} & 1
\end{pmatrix}
\end{align}
The anti-Stokes directions are among the directions $ k \frac{\pi}{2}+\frac{\pi}{4}$ for $k \in \ZZ$. Moreover, we have: 
\begin{align}
S_{k\pi+\frac{\pi}{4}}&= M^{+}\left(k\right)\left(M^{-}\left(k\right)\right)^{-1}\nonumber\\
&=\begin{pmatrix}
1&0\\
0&1
\end{pmatrix}\\
\text{and} \qquad S_{k\pi-\frac{\pi}{4}}&=M^{-}\left(k\right)\left(M^{+}\left(k-1\right)\right)^{-1}\nonumber\\
&=\begin{pmatrix}
1&0\\
\pi(\ii-1)e^{\ii k \pi}&1
\end{pmatrix}.
\end{align}
The anti-Stokes directions are therefore the directions $ k \frac{\pi}{2}+\frac{\pi}{4}$ for $k$ odd. The Stokes matrices are the matrices $S_{k\pi-\frac{\pi}{4}}$.

\subsection{The exponential integral $\operatorname {E_1}$}

In \cite{tanguyExGompertz}, Rivoal introduces, for every $z \in \mathbb{C}$ and $\alpha \in \mathbb{C}\setminus -\NN$, the following functions:
\begin{align*}
\mathcal{G}_\alpha(z) & := z^{-\alpha} \int_0^{+\infty} (t + z)^{\alpha - 1} e^{-t} \, dt \underset{z \to \infty}\approx \sum_{m=0}^{+\infty} \frac{(-1)^m (1 - \alpha)_m}{z^{m+1}}=\frac{1}{z}\pFq{2}{0}{1,1-\alpha}{}{\frac{-1}{z}}\\
\mathcal{E}_{\alpha}(z) &:= \sum_{m=0}^{+\infty} \frac{z^m}{m! \, (m + \alpha + 1)}=\int_0^1  t^{\alpha} e^{tz} \, dt=\frac{1}{\alpha+1}\pFq{1}{1}{\alpha+1}{\alpha+2}{z}\\
\mathcal{E}(z) &:= \sum_{m=1}^{+\infty} \frac{z^m}{m! \, m}=\sum_{m=0}^{+\infty} \frac{z^{m+1}}{m! \, (m+1)^{2}}=z \pFq{2}{2}{1,1}{2,2}{z}.
\end{align*}
We show that one can recover the asymptotic expansions of \cite[Prop. 1]{tanguyExGompertz} when $\alpha \in \QQ \setminus -\NN$, namely for every $z \in \mathbb{C} \setminus (-\infty, 0]$:
\begin{align*}
\frac{\Gamma(\alpha + 1)}{z^{\alpha+1}} &= \mathcal{E}_{\alpha}(-z) + e^{-z} \mathcal{G}_{\alpha+1}(z)\\
\text{ and } \quad \gamma + \log(z) &= -\mathcal{E}(-z) - e^{-z} \mathcal{G}_0(z).
\end{align*}
Indeed, by (\ref{DA 1F1 -z}) and (\ref{DA 1F1 -z bis}), we have in a large sector bisected by $\theta$ with $|\theta_0|<\pi$:
\begin{align*}
&\mathcal{E}_{\alpha}(-z)=\frac{1}{\alpha+1}\pFq{1}{1}{\alpha+1}{\alpha+2}{-z}\\
\underset{z \to \infty}\approx  & \frac{1}{\alpha+1}\Bigg( \frac{\Gamma(\alpha+2)}{\Gamma(1)} z^{-(\alpha+1)} \pFq{2}{0}{\alpha+1,0}{}{\frac{1}{z}}\\
& -\frac{\Gamma(\alpha+2)}{\Gamma(\alpha+1)} e^{-z} z^{-1} \pFq{2}{0}{-\alpha,1}{}{\frac{-1}{z}}\Bigg)\\
\underset{z \to \infty}\approx & \frac{\Gamma(\alpha+1)}{z^{\alpha+1}}-\frac{e^{-z}}{z} \pFq{2}{0}{-\alpha,1}{}{\frac{-1}{z}} \\
 \underset{z \to \infty}\approx & \frac{\Gamma(\alpha+1)}{z^{\alpha+1}}-e^{-z} \mathcal{G}_{\alpha+1}(z).
\end{align*}
\bigskip

For the case of $\mathcal{E}(z)$, we have $\kappa=1,$ $n=1, m_1=2,$ $a_i=1,$ $b_i=2,$ $\nu=-2,$ $\rho_0=-1$, $\delta_0(\theta)=1$ since  $\nu \in \ZZ$, and by (\ref{c_k cas 2 2}) : $$c_k=\frac{(1)_k(1)_k}{k!}=k!$$
Using Theorem \ref{thm DA d avec répétition}, in a large sector bisected by $\theta$ with $|\theta_0|<\pi$, we have:
\begin{align*}
&\pFq{2}{2}{1,1}{2,2}{-z} \\
\underset{z \to \infty}\approx & \sum_{r = 0}^{1} \frac{1}{r!(1-r)!}B_{1-r}(\Psi_{1,-r})z^{-1}\sum\limits_{k=0}^{+\infty} \frac{(1)_k (0)_k^{2}}{(1)^{2}_k}\left(\frac{1}{z}\right)^{k} B_{r} \Big(P_{1,r-1}(k)- \log\left(\frac{1}{z}\right)\Big)\\
&+e^{-z}  \left(\frac{-z}{1}\right)^{-2}\sum_{k=0}^{+\infty} k! \left(\frac{-1}{z}\right)^k\\
\underset{z \to \infty}\approx & ~~
\frac{1}{z} ~ \Psi_{1,0}-\frac{1}{z}\log\left(\frac{1}{z}\right)+e^{-z}  z^{-2} \pFq{2}{0}{1,1}{}{\frac{-1}{z}} \quad \text{ by } (\ref{premiers bell B0 B1}) \text{, since } P_{1,0}(0)=0.
\end{align*}
Now, by (\ref{def v0}) and (\ref{digamma serie harmonique}), we have:
\begin{align*}
\Psi_{1,0}=-\sum_{j=1}^{2}\psi(1)-\psi(1)+2\psi(1)=-\psi(1)=\gamma
\end{align*}
Thus, we indeed recover:
\begin{align*}
\mathcal{E}(-z)&= -z \pFq{2}{2}{1,1}{2,2}{-z}\\
\underset{z \to \infty}\approx & ~~
-\gamma +\log\left(\frac{1}{z}\right)-\frac{e^{-z}}{z} \pFq{2}{0}{1,1}{}{\frac{-1}{z}}\\
\underset{z \to \infty}\approx & ~~
-\gamma -\log(z)-e^{-z} \mathcal{G}_{0}(z).
\end{align*}

Consequently, the exponential integral (see \cite[\href{https://dlmf.nist.gov/6.6.E2}{(6.6.2)}]{NIST:DLMF}) satisfies in a large sector bisected by $\theta$ with $|\theta_0|<\pi$:
\begin{align*}
\operatorname{E_1}(z):=&-\gamma-\log(z)+z\pFq{2}{2}{1,1}{2,2}{-z}\\
\underset{z \to \infty}\approx &  \frac{e^{-z}}{z}\pFq{2}{0}{1,1}{}{\frac{-1}{z}}.
\end{align*}
We thus recover \cite[\href{https://dlmf.nist.gov/6.12.E1}{(6.12.1)}]{NIST:DLMF}.

\subsection{The parabolic cylinder function $U(a,z)$}

One can also recover the asymptotic expansion of the parabolic cylinder functions by making a change of variable in (\ref{DA 1F1 +z}) or by applying Corollary \ref{cor 2 xi z mu}. According to \cite[\href{https://dlmf.nist.gov/12.7.E14}{(12.7.14)} and \href{https://dlmf.nist.gov/13.2.E42}{(13.2.42)}]{NIST:DLMF}, the parabolic cylinder function can be expressed as:
\begin{align}
U(a, z)=2^{-\frac{1}{4}-\frac{a}{2}} e^{\frac{-z^2}{4}}\left(\frac{\Gamma(\frac{1}{2})}{\Gamma(\frac{a}{2}+\frac{3}{4})}\pFq{1}{1}{\frac{a}{2}+\frac{1}{4}}{\frac{1}{2}}{\frac{z^2}{2}}+ \frac{\Gamma(\frac{-1}{2})}{\Gamma(\frac{a}{2}+\frac{1}{4})}\frac{z}{\sqrt{2}}\pFq{1}{1}{\frac{a}{2}+\frac{3}{4}}{\frac{3}{2}}{\frac{z^2}{2}}\right).
\label{fonction parabolique U(a,z) def}
\end{align}
We make the change of variable $y=\frac{z^{2}}{2}$ in (\ref{DA 1F1 +z}). We have $\arg(y)=2\arg(z)$, so this change of variable changes the opening of the sectors on which the asymptotic expansion  is valid. We obtain the asymptotic expansion in a large sector bisected by $\arg(z)=\pi\dd+\theta_0$, with $\dd \in \ZZ$ and $\theta_0\in \RR^{*}$ such that $|\theta_0|<\frac{\pi}{2}$ from the one in a large sector bisected by $\arg(y)=2\pi\dd+2\theta_0$ that is, with $|\theta_0'|=|2\theta_0|<\pi$, where $\theta_0'$ and $\theta_0$ have the same sign $\pm$.\\
Thus, in a large sector (of opening >$\frac{\pi}{2}$) bisected by $\arg(z)=\pi\dd+\theta_0$, with $\dd \in \ZZ$ and $\theta_0\in \RR^{*}$ such that $|\theta_0|<\frac{\pi}{2}$, Eq. (\ref{DA 1F1 +z}) yields:
\begin{align}
\pFq{1}{1}{a}{b}{\frac{z^2}{2}}
\underset{z \to \infty}\approx ~~ & \frac{\Gamma(b)}{\Gamma(b-a)}e^{\ii\pi a (2 \dd \pm 1)} \frac{z^{-2a}}{2^{-a}} \pFq{2}{0}{a,1+a-b}{}{\frac{-2}{z^2}}\nonumber \\
&+\frac{\Gamma(b)}{\Gamma(a)} e^{-2\ii\dd\pi(a-b)} e^{\frac{z^2}{2}} \frac{z^{2a-2b}}{2^{a-b}} \pFq{2}{0}{1-a,b-a}{}{\frac{2}{z^2}}
\label{DA 1F1 z2}
\end{align}
Denoting:
\begin{align*}
\phi_{-}(z):=~ & e^{\frac{-z^2}{4}}z^{-a-\frac{1}{2}}\pFq{2}{0}{\frac{1}{4}+\frac{a}{2},\frac{3}{4}+\frac{a}{2}}{}{\frac{-2}{z^2}}\\
\phi_{+}(z):=~ & e^{\frac{z^2}{4}}z^{a-\frac{1}{2}}\pFq{2}{0}{\frac{1}{4}-\frac{a}{2},\frac{3}{4}-\frac{a}{2}}{}{\frac{2}{z^2}}
\end{align*}
and applying (\ref{DA 1F1 z2}) twice, with $(a,b)=\left(\tfrac{a}{2}+\tfrac14,\tfrac12\right)$ and then $(a,b)=\left(\tfrac{a}{2}+\tfrac34,\tfrac32\right)$, we deduce from (\ref{fonction parabolique U(a,z) def}) that in a large sector (of opening >$\frac{\pi}{2}$) bisected by $\arg(z)=\pi\dd+\theta_0$, with $\dd \in \ZZ$ and $|\theta_0|<\frac{\pi}{2}$:
\begin{align*}
U(a,z) \underset{z \to \infty}\approx ~~ & \frac{\Gamma(\frac{1}{2})}{\Gamma(\frac{a}{2}+\frac{3}{4})}\Bigg(\frac{\Gamma(\frac{1}{2})}{\Gamma(\frac{1}{4}-\frac{a}{2})}e^{\ii\pi(\frac{a}{2}+\frac{1}{4})(2\dd\pm1)}\phi_{-}(z)+\frac{\Gamma(\frac{1}{2})}{2^{a}\Gamma(\frac{a}{2}+\frac{1}{4})}e^{2\ii\pi\dd(\frac{1}{4}-\frac{a}{2})}\phi_{+}(z)\Bigg)\\
+&\frac{\Gamma(\frac{-1}{2})}{\Gamma(\frac{a}{2}+\frac{1}{4})}\Bigg( \frac{\Gamma(\frac{3}{2})}{\Gamma(\frac{3}{4}-\frac{a}{2})}e^{\ii\pi(\frac{a}{2}+\frac{3}{4})(2\dd\pm1)}\phi_{-}(z)+\frac{\Gamma(\frac{3}{2})}{2^{a}\Gamma(\frac{a}{2}+\frac{3}{4})}e^{2\ii\pi\dd(\frac{3}{4}-\frac{a}{2})}\phi_{+}(z) \Bigg)\\
\underset{z \to \infty}\approx ~~ & A^{\pm}_{0}(d) \phi_{-}(z) + A_{1}(d) \phi_{+}(z)
\end{align*}
with:
\begin{align*}
A^{\pm}_{0}(d):=&\frac{\pi e^{\ii\pi(\frac{a}{2}+\frac{1}{4})(2\dd\pm1)}}{\Gamma(\frac{a}{2}+\frac{3}{4})\Gamma(\frac{1}{4}-\frac{a}{2})}-\frac{\pi e^{\ii\pi(\frac{a}{2}+\frac{3}{4})(2\dd\pm1)}}{\Gamma(\frac{a}{2}+\frac{1}{4})\Gamma(\frac{3}{4}-\frac{a}{2})}\\
=&\cos\left(\pi\left(\frac{1}{4}+\frac{a}{2}\right)\right)e^{\ii\pi(\frac{a}{2}+\frac{1}{4})(2\dd\pm1)}-\sin\left(\pi\left(\frac{1}{4}+\frac{a}{2}\right)\right)e^{\ii\pi(\frac{a}{2}+\frac{3}{4})(2\dd\pm1)}\\
A_{1}(d):=&\frac{\pi e^{2\ii\pi\dd(\frac{1}{4}-\frac{a}{2})}}{2^{a}\Gamma(\frac{a}{2}+\frac{3}{4})\Gamma(\frac{a}{2}+\frac{1}{4})}(1-e^{\ii\pi\dd})=\sqrt{\frac{\pi}{2}}\frac{e^{2\ii\pi\dd(\frac{1}{4}-\frac{a}{2})}}{\Gamma(a+\frac{1}{2})}(1-e^{\ii\pi\dd}).
\end{align*}
\bigskip

In particular, we have $A^{\pm}_{0}(0)=1$, $A^{-}_{0}(1)=1$, $A^{+}_{0}(-1)=1$, $A_{1}(0)=0$, $A_{1}(-1)=\sqrt{2\pi}\frac{-\ii e^{\ii\pi a}}{\Gamma(a+\frac{1}{2})}$, and $A_{1}(1)=\sqrt{2\pi}\frac{\ii e^{-a\ii\pi}}{\Gamma(a+\frac{1}{2})}$. We recover the results stated in \cite[\href{https://dlmf.nist.gov/12.9.E1}{(12.9.1)}]{NIST:DLMF} for $|\arg(z)|<\frac{3}{4}\pi$ and in \cite[\href{https://dlmf.nist.gov/12.9.E3}{(12.9.3)}]{NIST:DLMF} for $\frac{1}{4}\pi < \pm \arg(z)<\frac{5}{4}\pi$.
\bigskip

Moreover, one can determine the associated Stokes matrices. Indeed, $(U(a,z),U(a,-z))$ is a basis of solutions \cite[\href{https://dlmf.nist.gov/12.2.E2}{(12.2.2)}]{NIST:DLMF} of the differential equation:
$$\frac{d^2 w}{dz^2} - \left(\frac{1}{4}z^2 + a\right) w = 0.$$
Setting:
\begin{align*}
B^{\pm}_{0}(d):=&\frac{\pi e^{\ii\pi(\frac{a}{2}+\frac{1}{4})(2\dd\pm1)}}{\Gamma(\frac{a}{2}+\frac{3}{4})\Gamma(\frac{1}{4}-\frac{a}{2})}+\frac{\pi e^{\ii\pi(\frac{a}{2}+\frac{3}{4})(2\dd\pm1)}}{\Gamma(\frac{a}{2}+\frac{1}{4})\Gamma(\frac{3}{4}-\frac{a}{2})}\\
\text{and } \qquad B_{1}(d):=&\sqrt{\frac{\pi}{2}}\frac{e^{2\ii\pi\dd(\frac{1}{4}-\frac{a}{2})}}{\Gamma(a+\frac{1}{2})}(1+e^{\ii\pi\dd}),
\end{align*}
in a large sector (of opening >$\frac{\pi}{2}$) bisected by $\arg(z)=\pi\dd+\theta_0$, with $\dd \in \ZZ$ and $|\theta_0|<\frac{\pi}{2}$, we have the following asymptotic expansion, as $|z| \to +\infty$:
\begin{align*}
U(a,-z) \underset{z \to \infty}\approx ~~ & B^{\pm}_{0}(d) \phi_{-}(z) + B_{1}(d) \phi_{+}(z).
\end{align*}
We can then denote by $M^{\pm}(\dd)$ the matrix of the asymptotic expansion in a large sector bisected by $\arg(z)=\pi\dd+\theta_0$, with $\dd \in \ZZ$ and $|\theta_0|<\frac{\pi}{2}$, which depends only on $\dd$ and on the sign $\pm$ of $\theta_0$. We have:
\begin{align} 
\label{matrice DA U parabolique}
M^{\pm}(\dd):=\begin{pmatrix}
A^{\pm}_{0}(\dd) & B^{\pm}_{0}(\dd)\\
A_{1}(\dd) & B_{1}(\dd)
\end{pmatrix}
\end{align}
The anti-Stokes directions are the directions $ k \frac{\pi}{2}$ for $k \in \ZZ$, and we obtain, using the //FullSimplify command of Mathematica, the associated Stokes matrices by:
\begin{align}
S_{k\pi}&=M^{+}\left(k\right)\left(M^{-}\left(k\right)\right)^{-1}\nonumber\\
&=\begin{pmatrix}
1 & \ii e^{2 \ii a k \pi} \sqrt{\frac{2}{\pi}} \cos(a \pi) \, \Gamma\left(\frac{1}{2} + a\right) \\
0 & 1
\end{pmatrix}
\label{Mat Stokes U -}\\
S_{k\pi+\frac{\pi}{2}}&= M^{-}\left(k+1\right)\left(M^{+}\left(k\right)\right)^{-1}\nonumber\\
&=\begin{pmatrix}
1 & 0 \\[6pt]
\dfrac{\ii e^{-\ii a (1 + 2k) \pi} \sqrt{2\pi}}{\Gamma\left(\frac{1}{2} + a\right)} & 1
\end{pmatrix}
\label{Mat Stokes U +}.
\end{align}

\subsection{The Weber function $D_m$}

The previous example also gives the asymptotic expansion and the associated Stokes matrices for the Weber function. It is defined \cite[\href{https://dlmf.nist.gov/12.2.E5}{(12.2.5)}]{NIST:DLMF} as the following parabolic cylinder function:
\begin{align*}
D_m(z) = U\left(-\frac{1}{2} - m, z\right).
\end{align*}
Thus, replacing $a$ by $-\frac{1}{2} - m$ in (\ref{Mat Stokes U -}) and (\ref{Mat Stokes U +}), we obtain the Stokes matrices of the Weber function:
\begin{align}
S_{k\pi}&=\begin{pmatrix}
1 & -\ii e^{- \ii k \pi (1+2 m) } \sqrt{\frac{2}{\pi}} \sin(m\pi) \, \Gamma\left(-m\right) \\
0 & 1
\end{pmatrix}\\
S_{k\pi+\frac{\pi}{2}}&= \begin{pmatrix}
1 & 0 \\[6pt]
\sqrt{2\pi}~\dfrac{\ii e^{\frac{\ii\pi}{2}(1+ 2 m) (1 + 2k)}}{\Gamma\left(-m\right)} & 1
\end{pmatrix}
\end{align}

\begin{comment}
These computations confirm the remark in \cite[p. 737]{andre2000series}: we recover via $(S_{-\frac{\pi}{2}})^{-1}$ the Stokes coefficient $\frac{-\sqrt{2\pi}}{\Gamma(-m)} e^{-\ii\pi m}$. According to André's conventions, this corresponds to the coefficient $\frac{-\sqrt{2\pi}}{\Gamma(-m)}$ when crossing the line at an angle of $-\frac{\pi}{4}$ in a clockwise direction.
\end{comment}

\subsection{The Airy function $\operatorname{Ai}$}

One can also recover the asymptotic expansion, for any non-forbidden direction, of the Airy function $\operatorname{Ai}(z)$, solution of the Airy differential equation:
\begin{align}
y''- x y=0.
\label{eq diff airy}
\end{align}
Indeed, by \cite[\href{https://dlmf.nist.gov/9.6.E1}{(9.6.1)} and \href{https://dlmf.nist.gov/9.6.E2}{(9.6.2)}]{NIST:DLMF}, the Airy function is related to the modified Bessel functions by the relation:
\begin{align*}
\operatorname{Ai}(z) = \frac{1}{3} \sqrt{z} \left( I_{-\frac{1}{3}}(y) - I_{\frac{1}{3}}(y) \right) \quad \quad
\text{where } \quad  y := \frac{2}{3} z^{\frac{3}{2}}.
\end{align*}
Now, for $\alpha \in \QQ \setminus \ZZ$, by (\ref{DA bessel modifié +}) and (\ref{DA bessel modifié + bis}), in a large sector bisected by $2\pi\dd+\theta_0$, with $|\theta_0|<\pi$, $\theta_0$ of sign $\pm$, we have: 
\begin{align*}
I_{\alpha}(y) 
\underset{z \to \infty}\approx  & \frac{e^{\ii\pi(2\dd \pm 1)(\alpha+\frac{1}{2})}}{\sqrt{2\pi}} e^{-y}  y^{-\frac{1}{2}} \pFq{2}{0}{\alpha+\frac{1}{2},\frac{1}{2}-\alpha}{}{\frac{1}{-2y}}\\
&+\frac{e^{2\ii\pi\dd(\alpha+\frac{1}{2})}}{\sqrt{2\pi}} e^{y} y^{-\frac{1}{2}} \pFq{2}{0}{\alpha+\frac{1}{2},\frac{1}{2}-\alpha}{}{\frac{1}{2 y}}.
\end{align*}
Thus, we make the change of variable $y = \frac{2}{3} z^{\frac{3}{2}}$, which modifies the opening of the sectors since $\arg(y)=\frac{3}{2}\arg(z)$. More precisely, we obtain the asymptotic expansion for $\arg(z)=\frac{4\pi}{3}\dd + \theta_0$, with $|\theta_0|<\frac{2\pi}{3}$ from the one for $\arg(y)=2\pi\dd+\frac{3}{2}\theta_0$, that is, with $|\theta_0'|=|\frac{3}{2}\theta_0|<\pi$, where $\theta_0'$ and $\theta_0$ have the same sign $\pm$. We therefore have, for every $\alpha$:
\begin{align*}
I_{\alpha}\left(\frac{2}{3} z^{\frac{3}{2}}\right) 
\underset{z \to \infty}\approx  & \frac{e^{\ii\pi(2\dd \pm 1)(\alpha+\frac{1}{2})}}{\sqrt{2\pi}} e^{-\frac{2}{3} z^{\frac{3}{2}}}  \sqrt{\frac{3}{2}}z^{\frac{-3}{4}} \pFq{2}{0}{\alpha+\frac{1}{2},\frac{1}{2}-\alpha}{}{\frac{-3}{4 z^{\frac{3}{2}}}}\\
&+\frac{e^{2\ii\pi\dd(\alpha+\frac{1}{2})}}{\sqrt{2\pi}} e^{\frac{2}{3} z^{\frac{3}{2}}} \sqrt{\frac{3}{2}}z^{\frac{-3}{4}} \pFq{2}{0}{\alpha+\frac{1}{2},\frac{1}{2}-\alpha}{}{\frac{3}{4 z^{\frac{3}{2}}}}
\end{align*}
Applying this with $\alpha=\frac{1}{3}$ and $\alpha=-\frac{1}{3}$, and setting:
\begin{align*}
\phi_{-}(z):=~ & e^{-\frac{2}{3} z^{\frac{3}{2}}} z^{\frac{-1}{4}} \pFq{2}{0}{\frac{1}{6},\frac{5}{6}}{}{\frac{-3}{4 z^{\frac{3}{2}}}}\\
\phi_{+}(z):=~ & e^{\frac{2}{3} z^{\frac{3}{2}}} z^{\frac{-1}{4}} \pFq{2}{0}{\frac{1}{6},\frac{5}{6}}{}{\frac{3}{4 z^{\frac{3}{2}}}}
\end{align*}
we obtain in a large sector (of opening >$\frac{2\pi}{3}$) bisected by $\arg(z)=\frac{4\pi}{3}\dd + \theta_0$, with $|\theta_0|<\frac{2\pi}{3}$:
\begin{align*}
\operatorname{Ai}(z) \underset{z \to \infty}\approx &  C^{\pm}_{0}(d) \phi_{-}(z) + C_{1}(d) \phi_{+}(z)\\
\text{where} \quad C^{\pm}_{0}(d) &:= \frac{e^{\frac{\ii\pi}{6}(2\dd \pm 1)}-e^{\frac{5\ii\pi}{6}(2\dd \pm 1)}}{2\sqrt{3\pi}}=\frac{e^{\ii\dd\pi}\sin{\left(\frac{\pi\pm 2\dd\pi}{3}\right)}}{\sqrt{3\pi}}\\
\text{and} \quad C_{1}(d) &:= \frac{e^{\frac{\ii\pi\dd}{3}}-e^{\frac{5\ii\pi\dd}{3}}}{2\sqrt{3\pi}}=\frac{-\ii e^{\ii\dd\pi}\sin{\left(\frac{2\dd\pi}{3}\right)}}{\sqrt{3\pi}}.
\end{align*}
In particular, we have $C^{\pm}_{0}(0)=\frac{1}{2\sqrt{\pi}}$ and $C_{1}(0)=0$. We indeed recover the result stated in \cite[p. 707]{andre2000series}, for $|\arg(z)|<\frac{2\pi}{3}$.
\bigskip

Moreover, one can determine the associated Stokes matrices. Indeed, by \cite[\href{https://dlmf.nist.gov/9.2.E2}{(9.2.2)}]{NIST:DLMF}, $(\operatorname{Ai}, \operatorname{Bi})$ is a basis of solutions of the Airy differential equation (\ref{eq diff airy}) with \cite[\href{https://dlmf.nist.gov/9.6.E4}{(9.6.4)}]{NIST:DLMF}:
\begin{align*}
\operatorname{Bi}(z) = \sqrt{\frac{z}{3}} \left( I_{-\frac{1}{3}}(y) + I_{\frac{1}{3}}(y) \right) \quad \quad
\text{where } \quad  y := \frac{2}{3} z^{\frac{3}{2}}.
\end{align*}
Proceeding in the same way, we obtain for $\arg(z)=\frac{4\pi}{3}\dd + \theta_0, ~|\theta_0|<\frac{2\pi}{3}, \theta_0$ of sign $\pm$ :
\begin{align*}
\operatorname{Bi}(z) \underset{z \to \infty}\approx &  D^{\pm}_{0}(d) \phi_{-}(z) + D_{1}(d) \phi_{+}(z)\\
\text{where} \quad D^{\pm}_{0}(d) &:= \frac{e^{\frac{\ii\pi}{6}(2\dd \pm 1)}+e^{\frac{5\ii\pi}{6}(2\dd \pm 1)}}{2\sqrt{\pi}}=\frac{\pm \ii e^{\ii\dd\pi}\cos{\left(\frac{\pi\pm 2\dd\pi}{3}\right)}}{\sqrt{\pi}}\\
\text{and} \quad D_{1}(d) &:= \frac{e^{\frac{\ii\pi\dd}{3}}+e^{\frac{5\ii\pi\dd}{3}}}{2\sqrt{\pi}}=\frac{e^{\ii\dd\pi}\cos{\left(\frac{2\dd\pi}{3}\right)}}{\sqrt{\pi}}.
\end{align*}
We can then denote by $M^{\pm}(\dd)$ the matrix of the asymptotic expansion, which depends only on $\dd$ and on the sign $\pm$ of $\theta_0$. We have:
\begin{align}
\label{matrice DA Airy}
M^{\pm}(\dd):=\begin{pmatrix}
C^{\pm}_{0}(\dd) & D^{\pm}_{0}(\dd)\\
C_{1}(\dd) & D_{1}(\dd)
\end{pmatrix}
\end{align}
The anti-Stokes directions are the directions $ \frac{2 \pi}{3}k$ for $k \in \ZZ$, and we obtain the associated Stokes matrices by:
\begin{align*}
S_{4 k\pi}&= M^{+}\left(3k\right)\left(M^{-}\left(3k\right)\right)^{-1}\\
S_{4 k\pi+\frac{2\pi}{3}}&= M^{-}\left(3k+1\right)\left(M^{+}\left(3k\right)\right)^{-1}\\
S_{4 k\pi+\frac{4 \pi}{3}}&=M^{+}\left(3k+1\right)\left(M^{-}\left(3k+1\right)\right)^{-1}\\
S_{4 k\pi+2\pi}&= M^{-}\left(3k+2\right)\left(M^{+}\left(3k+1\right)\right)^{-1}\\
S_{4 k\pi-\frac{4 \pi}{3}}&=M^{+}\left(3k-1\right)\left(M^{-}\left(3k-1\right)\right)^{-1}\\
S_{4 k\pi-\frac{2 \pi}{3}}&=M^{-}\left(3k\right)\left(M^{+}\left(3k-1\right)\right)^{-1}
\end{align*}
namely $~S_{j \frac{2\pi}{3}}=\begin{pmatrix}
1 & \ii\\
0 & 1
\end{pmatrix}$ if $j$ is even and $S_{j \frac{2\pi}{3}}=\begin{pmatrix}
1 & 0\\
\ii & 1
\end{pmatrix}$ if $j$ is odd.

\chapter{Explicit asymptotic expansion matrices}

The purpose of this chapter is to give an explicit formula for the asymptotic expansion matrix associated with hypergeometric functions, in the general case and for any non-anti-Stokes direction. In order to deal with the general case where both upper and lower parameters may be repeated we introduce the following notation.

\begin{nota}
\label{nota pFa bj0 bw}
Let $ n \leq p \leq q \in \NN$ and $\rw \leq q \in \NN$. Let $a_1, \ldots, a_n,~ b_0=1,~ b_{1},\ldots, b_{\rw} \in \QQ \setminus -\NN $ be pairwise distinct and $ m_1, \ldots, m_n, w_0,~ w_1 \ldots, w_{\rw} \in \NN^{*}$. We set $j_{0}:=
\begin{cases}
    1 & \text{if } w_0 = 1 \\
    0 & \text{if } w_0 > 1
\end{cases}$. \\
We then write:
\begin{equation}
\pFq{p}{q}{a_1, \dots, a_n}{b_{j_{0}}, \dots, b_{\rw}}{-z^{\kappa}}
=
\pFq{p}{q}{
  \underbrace{a_1, \dots, a_1}_{m_1}, \dots, \underbrace{a_n, \dots, a_n}_{m_n}
}{
  \underbrace{1, \dots, 1}_{w_0-1}, \underbrace{b_1, \dots, b_1}_{w_1}, \dots, \underbrace{b_{\rw}, \dots, b_{\rw}}_{w_{\rw}}
}{-z^{\kappa}}.
\label{nota  eq pFq bj0 bw}
\end{equation}
The $a_i$ are thus repeated $m_i$ times in the hypergeometric function above with $\sum_{i=1}^{n}m_i=p$, and the $b_{\ell}$ are repeated $w_{\ell}$ times for $\ell \ge 1$ ($w_{0}-1$ times for $\ell=0$) in the hypergeometric function above with $\sum_{\ell=0}^{\rw}w_{\ell}=q+1$.\\
This notation will often be used, even without explicit reference.
\end{nota}

\begin{rem}
The parameter $b_0=1$ corresponds to the usual factor $(1)_k$. When $w_0=1$, it has to be omitted from the list of pairwise distinct lower parameters; this list is then denoted by $b_{1}, \ldots, b_{\rw}$. On the other hand, when $w_0>1$, this parameter must be included in the list, which is then denoted by $b_{0}, \ldots, b_{\rw}$. The notation $j_{0}$ was introduced to unify these two cases. Indeed, in both cases the pairwise distinct lower parameters can be denoted by $b_{j_{0}}, \ldots, b_{\rw}$.
\end{rem}
\bigskip

Recall from (\ref{operateur de pFq sans -1}), that the hypergeometric function $\pFq{p}{q}{a_1,\ldots, a_n}{b_{j_{0}}, \ldots, b_{\rw}}{-z^{\kappa}}$ is annihilated by the following operator $T$:
\begin{equation}
T:=\prod_{j=0}^{\rw} \left(z \frac{d}{dz}+ \kappa(b_j - 1)\right)^{w_j} +(\kappa z)^{\kappa} \prod_{i=1}^n \left(z \frac{d}{dz}+ \kappa a_i\right)^{m_i}
\label{def T ed diff}
\end{equation}
since $b_0$ is repeated only $w_{0}-1$ times so that the factor $z \frac{d}{dz}$ in Eq. (\ref{operateur de pFq sans -1}) is included in the factor $j=0$ of the first product.
\bigskip

This chapter is organized as follows. First, in Section 6.1, we exhibit a basis of solutions $(V^{\ell,\w})$ at $0$ with rational coefficients of the hypergeometric differential operator $T$. Precisely, for all $\ell \in [\![0, \rw]\!]$ and $\w \in[\![0, w_{\ell}-1]\!]$, the function $V^{\ell,\w}$ is defined by:\\
\begin{align}
\label{V l u sol de T}
V^{\ell,\w}(z)=\frac{d^{\w}}{ds^{\w}}\Bigg(z^{\kappa(1-s)}\pFq{p+1}{q+1}{1,1+a_1-s,\ldots, 1+a_n-s}{1+b_{0}-s, \ldots, 1+b_{\rw}-s}{-z^{\kappa}}\Bigg)\Bigg|_{s=b_{\ell}}
\end{align}
We also give alternative expressions of $V^{\ell,\w}(z)$ (see Eqns. (\ref{Vlu autre expression sum}) and (\ref{Vlu avec log dans bell})).
\bigskip

Then, in Section 6.2, using Theorem \ref{thm DA}, we determine the asymptotic expansion of each $V^{\ell,\w}$ in the common formal basis at infinity consisting of the $H_{i,r}$ and $H_m$. The coefficients of this expansion, valid in a large sector bisected by $\frac{2\pi}{\kappa} \dd + \theta_0$ with  $\dd \in \ZZ$ and $|\theta_0|<\frac{\pi}{\kappa}$, define precisely the asymptotic expansion matrix $M^{\pm}(\dd)$ where $\pm$ is the sign of $\theta_0 \in \RR^{*}$: see Section 6.3.
\bigskip

The asymptotic expansion matrix, denoted by $M^{\pm}(\dd)$, plays a central role in what follows. By inverting it, one can deduce Borel-Laplace summation (Chapter 7) and Stokes matrices (Chapter 8).
\bigskip

In the simpler case where the $a_i$ and $b_j$ are distinct, the result we prove in §6.3 is the following.

\begin{thm}[case without repetition of parameters]\,\\ 
Let $ p \leq q \in \NN$. We set $\kappa=q-p+1 \in \NN^{*}$.\\
Let $a_1, \ldots, a_p, b_0=1,~b_{1},\ldots, b_{q} \in \QQ \setminus -\NN $ be such that for all $j \in  [\![1,p]\!]$ and for all $\ell \in  [\![1,q]\!]$,~$a_j-b_{\ell} \notin \ZZ$. We also require that for all $i \neq j \in  [\![1,p]\!]$, $a_i-a_j \notin \ZZ$ and that for all $\ell \neq j \in  [\![0,q]\!]$, $b_{\ell}-b_j \notin \ZZ$.\\
Let $T$ be the hypergeometric differential operator:
\begin{equation}
\label{operateur T sans rep}
T=z \frac{d}{dz} \prod_{j=1}^q \left(z \frac{d}{dz}+ \kappa(b_j - 1)\right) +(\kappa z)^{\kappa} \prod_{i=1}^n \left(z \frac{d}{dz}+ \kappa a_i\right)^{m_i}.
\end{equation} 
Let $\dd \in \ZZ$ and $\theta_0 \in \RR^{*}$ of sign $\pm$ be such that $|\theta_0|<\frac{\pi}{\kappa}$.\\
Then, in a large sector bisected by $\frac{2\pi}{\kappa} \dd + \theta_0$, the matrix associated with the asymptotic expansions of solutions of the hypergeometric differential equation $T y=0$, satisfied by $\pFq{p}{q}{a_1,\ldots, a_p}{b_1, \ldots, b_q}{-z^{\kappa}}$ is given by:
\label{thm matrice sans rep}
\begin{align}
\label{MATRICE DA cas sans répétition}
M^{\pm}(\dd) := \begin{pmatrix}
C_{1,0}^{0,0}(\dd) & C_{1,0}^{1,0}(\dd) & \cdots & C_{1,0}^{q,0}(\dd) \\[2pt]
C_{2,0}^{0,0}(\dd) & C_{2,0}^{1,0}(\dd) & \cdots & C_{2,0}^{q,0}(\dd) \\[2pt]
\vdots              & \vdots              & \ddots & \vdots              \\[2pt]
C_{p,0}^{0,0}(\dd) & C_{p,0}^{1,0}(\dd) & \cdots & C_{p,0}^{q,0}(\dd) \\[4pt]
C_{0}^{0,0}(\dd)   & C_{0}^{1,0}(\dd)   & \cdots & C_{0}^{q,0}(\dd)   \\[2pt]
C_{1}^{0,0}(\dd)   & C_{1}^{1,0}(\dd)   & \cdots & C_{1}^{q,0}(\dd)   \\[2pt]
\vdots             & \vdots             & \ddots & \vdots             \\[2pt]
C_{\kappa-1}^{0,0}(\dd) & C_{\kappa-1}^{1,0}(\dd) & \cdots & C_{\kappa-1}^{q,0}(\dd)
\end{pmatrix}
= \left(
\begin{array}{c}
\displaystyle
\left(C_{i,0}^{\ell,0}(\dd)\right)_{\substack{1\le i\le p\\[1pt] 0\le \ell\le q}} \\[2em]
\displaystyle
\left(C_{m}^{\ell,0}(\dd)\right)_{\substack{0\le m\le \kappa-1\\[1pt] 0\le \ell\le q}}
\end{array}
\right) \in \mathcal{M}_{q+1}(\CC)
\end{align}
with:
\begin{align}
C_{i,0}^{\ell,0}(\dd)&:=  \gamma(b_{\ell},\dd) C_{i,0}(\dd) \frac{\sin(\pi a_i)}{\sin(\pi(b_{\ell}-a_i))} \label{def C i r l u sans rep} \\
C_{m}^{\ell,0}(\dd)&:= C_{m}(\dd) \gamma(b_{\ell},\dd) e^{\ii\pi(b_\ell-1)(1+2 \tau_{m, \kappa})} \label{def C m l u  sans rep}\\
\gamma(s,\dd)&:=\frac{\prod_{j=0}^{q}\Gamma(1+b_{j}-s)}{\prod_{j=1}^{p}\Gamma(1+a_{j}-s)}  e^{2\ii\pi\dd(1-s)} \frac{\prod_{j=1}^{p}\Gamma(a_{j})}{\prod_{j=0}^{q}\Gamma(b_{j})}\label{def gamma s d  sans rep} \\
\tau_{m, \kappa}&:=\left\{
    \begin{array}{ll}
        \tau_m & \mbox{if } 0 < \frac{\pi}{\kappa}(2\tau_m+1) < \pi-\theta_0 \\
        \tau_m-\kappa & \mbox{if } \pi-\theta_0 < \frac{\pi}{\kappa}(2\tau_m+1) < 2\pi
    \end{array}
\right.
\label{def tau m kappa  sans rep}
\end{align}
where $C_{i,0}(\dd)$ is defined in (\ref{def C i r sans rep}) and $C_{m}(\dd)$  in (\ref{def C m sans rep}), that is (see Notation \ref{notation 1 kappa nu sigma tau m rho m} and (\ref{def delta tau m theta0})):
\begin{align*}
C_{i,0}(\dd)&=  \frac{\prod_{j=1}^{q}\Gamma(b_{j})}{\prod_{j=1}^{p}\Gamma(a_{j})} \frac{\prod_{j=1,j \neq i}^{p}\Gamma(a_j -a_i)}{\prod_{j=1}^{q} \Gamma(b_j -a_i)}\Gamma(a_i) e^{2\ii\pi\dd a_i}\\
C_{m}(\dd)&=  \frac{\prod_{j=1}^{q}\Gamma(b_{j})}{\prod_{j=1}^{p}\Gamma(a_{j})} \frac{(2\pi)^{\frac{1}{2}(p - q)}}{\sqrt{\kappa}}  \delta_{\tau_m}(\theta_0) \sigma^{-\dd\nu} \rho_{\tau_m}^{\nu}.
\end{align*}

The columns of $M^{\pm}(\dd)$ are indexed by the indices $\ell \in [\![0, q]\!]$, while the rows are indexed by the indices $i \in [\![1,p]\!]$ and $m \in [\![0,\kappa-1]\!]$. Thus, this matrix is indeed square of size $q+1=p+\kappa$.
\end{thm}

\begin{rem}
We highlight a remarkable factorization of $M^{\pm}(\dd)$, in the case without repetition of parameters, in Theorem \ref{thm factorisation 6 matrice sans rep}.
\end{rem}

\begin{rem}
In the asymptotic expansion theorems of Chapter 4, we assumed that for all $i \in [\![1,n]\!]$ and for all $j \in [\![1,q]\!]$, $a_i-b_j \notin \NN$. From now on, we will need the stronger hypothesis that for all $i \in [\![1,n]\!]$ and for all $j \in [\![1,\rw]\!]$, $a_i-b_j \notin \ZZ$. Indeed, Lemma~\ref{lem DA F(s,z)} requires $s-a_i\notin\ZZ$ and $s-b_j\notin\NN$, and in Property~\ref{prop DA V l u}  we let $s$ tend to $b_\ell$; hence $b_\ell-a_i\notin\ZZ$.
\end{rem}

In the case where parameters may be repeated, we have the following theorem (Theorem \ref{thm matrice avec rep}), which generalizes Theorem \ref{thm matrice sans rep}; the latter can be deduced from the former by taking $n=p, ~\rw=q$ and $m_i=w_j=1$ for all $i \in [\![1,p]\!]$ and for all $j \in [\![0,q]\!]$.
\bigskip

\begin{thm}[case with possible repetition of parameters]\! \\
Let $ n \leq p \leq q \in \NN$ and $\rw \leq q \in \NN$. We set $\kappa=q-p+1 \in \NN^{*}$.\\
Let $a_1, \ldots, a_n,~ b_0=1,~ b_{1},\ldots, b_{\rw} \in \QQ \setminus -\NN $, $ m_1, \ldots, m_n, w_0,~ w_1 \ldots, w_{\rw} \in \NN^{*}$ and $j_{0}$ be as in Notation \ref{nota pFa bj0 bw}. We require that for all $j \in  [\![1,n]\!]$ and for all $\ell \in  [\![j_{0},\rw]\!]$,~$a_j-b_{\ell} \notin \ZZ$ ; that for all $i \neq j \in  [\![1,n]\!]$, $a_i-a_j \notin \ZZ$ and that for all $\ell \neq j \in  [\![0,\rw]\!]$, $b_{\ell}-b_j \notin \ZZ$.\\
Let $\dd \in \ZZ$ and $\theta_0 \in \RR^{*}$ of sign $\pm$ be such that $|\theta_0|<\frac{\pi}{\kappa}$.\\
Then, in a large sector bisected by $\frac{2\pi}{\kappa} \dd + \theta_0$, the matrix associated with the asymptotic expansions of solutions of the hypergeometric differential equation (\ref{def T ed diff}) satisfied by $\pFq{p}{q}{a_1, \dots, a_n}{b_{j_{0}}, \dots, b_{\rw}}{-z^{\kappa}}$ is given by:
\label{thm matrice avec rep}
\begin{align}
\label{MATRICE DA cas général}
M^{\pm}(\dd):=&\begin{pmatrix}
C^{0,0}_{1,0}(\dd) & \ldots & C^{0,w_{0}-1}_{1,0}(\dd)
& \cdots &
C^{\rw,0}_{1,0}(\dd) & \ldots & C^{\rw, w_{\rw}-1}_{1,0}(\dd)\\
\vdots & \vdots & \vdots & \vdots & \vdots & \vdots & \vdots\\
C^{0,0}_{1,m_1-1}(\dd) & \ldots & C^{0,w_{0}-1}_{1,m_1-1}(\dd)
& \cdots &
C^{\rw,0}_{1,m_1-1}(\dd) & \ldots & C^{\rw, w_{\rw}-1}_{1,m_1-1}(\dd)\\
C^{0,0}_{2,0}(\dd) & \ldots & C^{0,w_{0}-1}_{2,0}(\dd)
& \cdots &
C^{\rw,0}_{2,0}(\dd) & \ldots & C^{\rw, w_{\rw}-1}_{2,0}(\dd)\\
\vdots & \vdots & \vdots & \vdots & \vdots & \vdots & \vdots\\
C^{0,0}_{n,m_n-1}(\dd) & \ldots & C^{0,w_{0}-1}_{n,m_n-1}(\dd)
& \cdots &
C^{\rw,0}_{n,m_n-1}(\dd) & \ldots & C^{\rw, w_{\rw}-1}_{n,m_n-1}(\dd)\\
C^{0,0}_{0}(\dd) & \ldots & C^{0,w_{0}-1}_{0}(\dd)
& \cdots &
C^{\rw,0}_{0}(\dd) & \ldots & C^{\rw, w_{\rw}-1}_{0}(\dd)\\
\vdots & \vdots & \vdots & \vdots & \vdots & \vdots & \vdots\\
C^{0,0}_{\kappa-1}(\dd) & \ldots & C^{0,w_{0}-1}_{\kappa-1}(\dd)
& \cdots &
C^{\rw,0}_{\kappa-1}(\dd) & \ldots & C^{\rw, w_{\rw}-1}_{\kappa-1}(\dd)
\end{pmatrix}\\
=& \left(
\begin{array}{c}
\displaystyle
\left(C_{i,r}^{\ell,\w}(\dd)
\right)_{\substack{
1\le i\le n,\ 0\le r\le m_i-1\\[1pt]
0\le \ell\le \rw,\ 0\le \w\le w_\ell-1}}\\[2em]
\displaystyle
\left(C_{m}^{\ell,\w}(\dd)
\right)_{\substack{
0\le m\le \kappa-1\\[1pt]
0\le \ell\le \rw,\ 0\le \w\le w_\ell-1}}
\end{array}
\right) \in \mathcal{M}_{q+1}(\CC) \nonumber
\end{align}
with:
\begin{align}
C_{i,r}^{\ell,\w}(\dd)&:= \sum_{k=0}^{\w} {\w \choose k} \gamma^{(\w-k)}(b_{\ell},\dd)  \sum _{h=0}^{m_i-1-r} {r+h \choose h} C_{i,r+h}(\dd) ~\Lambda_{i,h}^{\ell,k} \label{def C i r l u} \\
C_{m}^{\ell,\w}(\dd)&:= C_{m}(\dd) \sum_{k=0}^{\w} {\w \choose k} \gamma^{(\w-k)}(b_{\ell},\dd) (\ii\pi (1+2 \tau_{m, \kappa}))^{k} e^{\ii\pi(b_\ell-1)(1+2 \tau_{m, \kappa})} \label{def C m l u}\\
\Lambda_{i,h}^{\ell,k} &:= (-1)^{h}\frac{\partial^{k}}{\partial b_{\ell}^{k}}\,\frac{\partial^{h}}{\partial a_i^{h}}\left(\frac{\sin(\pi a_i)}{\sin(\pi(b_{\ell}-a_i))}\right) \label{def Lambda i k l h} \\
\gamma(s,\dd)&:=\frac{\prod_{j=0}^{\rw}\Gamma(1+b_{j}-s)^{w_j}}{\prod_{j=1}^{n}\Gamma(1+a_{j}-s)^{m_j}}  e^{2\ii\pi\dd(1-s)} \frac{\prod_{j=1}^{n}\Gamma(a_{j})^{m_j}}{\prod_{j=0}^{\rw}\Gamma(b_{j})^{w_j}}\label{def gamma s d}\\
\gamma^{(u)}(b_\ell,\dd)&:= \frac{d^u}{ds^u} \left(\gamma(s,\dd) \right)\big|_{s=b_\ell}\label{def derivé gamma s d}\\
\tau_{m, \kappa}&:=\left\{
    \begin{array}{ll}
        \tau_m & \mbox{if } 0 < \frac{\pi}{\kappa}(2\tau_m+1) < \pi-\theta_0 \\
        \tau_m-\kappa & \mbox{if } \pi-\theta_0 < \frac{\pi}{\kappa}(2\tau_m+1) < 2\pi
    \end{array}
\right.
\label{def tau m kappa}
\end{align}
where $C_{i,r+h}(\dd)$ is defined in (\ref{def C i r}) and $C_{m}(\dd)$  in (\ref{def C m}), that is (see Notations \ref{notation 1 kappa nu sigma tau m rho m}, \ref{notation psi et P} and (\ref{def delta tau m theta0})):
\begin{align*}
C_{i,r}(\dd)&=  \frac{\prod_{j=1}^{\rw}\Gamma(b_{j})^{w_{j}}}{\prod_{j=1}^{n}\Gamma(a_{j})^{m_j}} \frac{\prod_{j=1,j \neq i}^{n}\Gamma(a_j -a_i)^{m_j}}{\prod_{j=0}^{\rw} \Gamma(b_j -a_i)^{w_{j}}}\frac{\Gamma(1-a_i)\Gamma(a_i) e^{2\ii\pi\dd a_i}}{r!(m_i-1-r)!}\nonumber \\
& \quad \quad B_{m_i-1-r}(\Psi_{i,0}-2\ii\pi\dd,\Psi_{i,1},\ldots ,\Psi_{i,m_i-r-2})\\
C_{m}(\dd)&=  \frac{\prod_{j=1}^{\rw}\Gamma(b_{j})^{w_{j}}}{\prod_{j=1}^{n}\Gamma(a_{j})^{m_j}} \frac{(2\pi)^{\frac{1}{2}(p - q)}}{\sqrt{\kappa}}  \delta_{\tau_m}(\theta_0) \sigma^{-\dd\nu} \rho_{\tau_m}^{\nu}.
\end{align*}
\bigskip

The columns of $M^{\pm}(\dd)$ are indexed by the pairs $(\ell,\w)$ with $\ell \in [\![0, \rw]\!]$ and $\w \in[\![0, w_{\ell}-1]\!]$, while the rows are indexed by the pairs $(i,r)$ and then the indices $m$ with $i \in [\![1,n]\!], ~r \in [\![0,m_i-1]\!]$ and $m \in [\![0,\kappa-1]\!]$. Thus, this matrix is indeed square of size $\sum_{\ell=0}^{\rw}w_{\ell}=q+1=p+\kappa=\sum_{i=1}^{n}m_i+\kappa$. When rows or columns are indexed by pairs such as $(\ell,\w)$ or $(i,r)$, these pairs are always taken in lexicographic order.
\end{thm}

\begin{rem}
We highlight a remarkable factorization of $M^{\pm}(\dd)$, in the case with possible repetition of parameters, in Theorem \ref{thm factorisation 8 matrice avec rep}.
\end{rem}

\section{A basis of solutions with rational coefficients of the hypergeometric differential equation}

In the following lemma we construct a basis of solutions of the hypergeometric differential operator (\ref{def T ed diff}), whose coefficients are rational.

\begin{lem}
\label{lem base de sol de T}
In the setting of Notation \ref{nota pFa bj0 bw}, for all $\ell \in [\![0, \rw]\!]$ and for all $\w \in[\![0, w_{\ell}-1]\!],$ the function $~V^{\ell,\w}$ of (\ref{V l u sol de T}) is a solution of the hypergeometric differential operator $T$ given by (\ref{def T ed diff}); recall that:
\begin{align}
&T=\prod_{j=0}^{\rw} \left(z \frac{d}{dz}+ \kappa(b_j - 1)\right)^{w_j} +(\kappa z)^{\kappa} \prod_{i=1}^n \left(z \frac{d}{dz}+ \kappa a_i\right)^{m_i}\nonumber\\
&V^{\ell,\w}(z):=\frac{d^{\w}}{ds^{\w}}\Bigg(F(s,z)\Bigg)\Bigg|_{s=b_{\ell}}\label{V l u sol de T dans le lemme} \\
\text{and}\quad &F(s,z):=z^{\kappa(1-s)}\pFq{p+1}{q+1}{1,1+a_1-s,\ldots, 1+a_n-s}{1+b_{0}-s, \ldots, 1+b_{\rw}-s}{-z^{\kappa}}\label{def F(s,z) de V l u}
\end{align}
where each $b_{\ell}$ is repeated $w_{\ell}$ times in the $\pFq{p+1}{q+1}{}{}{}$, for $0 \le \ell \le \rw$. Furthermore, $V^{\ell,\w}$ has rational coefficients, and the $V^{\ell,\w}$ form a basis of solutions of the operator $T$.
\end{lem}

\begin{rem}
\label{rem V00}
In particular, we have $V^{0,0}(z)=\pFq{p}{q}{a_1, \dots, a_n}{b_{j_{0}}, \dots, b_{\rw}}{-z^{\kappa}}$.
\end{rem}
\begin{rem}
This lemma generalizes the basis of solutions proposed in \cite[\href{https://dlmf.nist.gov/16.8.E6}{(16.8.6)}]{NIST:DLMF} when none of $b_1 \ldots b_q$ is an integer and they pairwise do not differ by an integer (so that, in particular, they are distinct). It is the basis $V^{0,0},\ldots,V^{q,0}$ where: $$V^{\ell,0}(z):=z^{\kappa(1-b_{\ell})}\pFq{p}{q}{1+a_1-b_{\ell},\ldots, 1+a_n-b_{\ell}}{1+b_1-b_{\ell}, \widehat{\ldots}, 1+b_q-b_{\ell},2-b_{\ell}}{-z^{\kappa}}.$$
\end{rem}
\begin{rem}
Lemma \ref{lem autre ecriture de f i u} is at the origin of the intuition that leads to the statement of Lemma \ref{lem base de sol de T}.
\end{rem}
\begin{rem}
We shall give in the proof an alternative formula for $V^{\ell,\w}(z)$ in terms of Bell polynomials (see Eq. (\ref{Vlu avec log dans bell})).
\end{rem}

\begin{dem}
Let $\ell \in [\![0,\rw]\!]$ and $\w \in [\![0,w_\ell-1]\!]$.\\
$\bullet$  We first show that $~V^{\ell,\w}$ is indeed a solution of the differential operator $T$ given by (\ref{def T ed diff}). Precisely, proceeding as in the proof of Lemma \ref{lem f i u sol de D}, we shall prove that:
\begin{align*}
\frac{d^{\w}}{ds^{\w}}T(F(s,z))\bigg|_{s=b_\ell}=0.
\end{align*}
By (\ref{def F(s,z) de V l u}), we have:
\begin{align}
F(s,z)=\sum_{k=0}^{+\infty} \frac{\prod_{j=1}^{n}(1+a_j-s)_k^{m_j}}{\prod_{j=0}^{\rw}(1+b_j-s)_k^{w_j}}(-1)^k z^{\kappa(k+1-s)}.\label{F(s,z) autre exp}
\end{align}
We now compute $T(F(s,z))$. On the one hand, we have:
\begin{align*}
&(\kappa z)^{\kappa}\prod_{i=1}^n\left(z\frac{d}{dz}+\kappa a_i\right)^{m_i}(F(s,z))\\
&=\sum_{k=0}^{+\infty} \frac{\prod_{j=1}^{n}(1+a_j-s)_k^{m_j}}{\prod_{j=0}^{\rw}(1+b_j-s)_k^{w_j}}(-1)^k~(\kappa z)^\kappa \prod_{i=1}^n\left(\kappa(k+1-s+a_i)\right)^{m_i} z^{\kappa(k+1-s)}\\
&=\sum_{k=0}^{+\infty} \frac{\prod_{j=1}^{n}(1+a_j-s)_k^{m_j}}{\prod_{j=0}^{\rw}(1+b_j-s)_k^{w_j}}(-1)^k \kappa^{q+1}\prod_{i=1}^n(k+1-s+a_i)^{m_i} z^{\kappa(k+2-s)}\\
&=\sum_{k=0}^{+\infty} \frac{\prod_{j=1}^{n}(1+a_j-s)_{k+1}^{m_j}}{\prod_{j=0}^{\rw}(1+b_j-s)_k^{w_j}}(-1)^k \kappa^{q+1} z^{\kappa(k+2-s)}.
\end{align*}
On the other hand, we have:
\begin{align*}
&\prod_{j=0}^{\rw}\left(z\frac{d}{dz}+\kappa(b_j-1)\right)^{w_j}(F(s,z))\\
&=\sum_{k=0}^{+\infty} \frac{\prod_{j=1}^{n}(1+a_j-s)_k^{m_j}}{\prod_{j=0}^{\rw}(1+b_j-s)_k^{w_j}}(-1)^k ~ \prod_{j=0}^{\rw}\left(\kappa(k+1-s+b_j-1)\right)^{w_j}z^{\kappa(k+1-s)}\\
&=\sum_{k=0}^{+\infty} \frac{\prod_{j=1}^{n}(1+a_j-s)_k^{m_j}}{\prod_{j=0}^{\rw}(1+b_j-s)_k^{w_j}}(-1)^k \kappa^{q+1}\prod_{j=0}^{\rw}(k-s+b_j)^{w_j}~z^{\kappa(k+1-s)}.
\end{align*}
Isolating the term $k=0$, and then making the change of index $k\mapsto k-1$, we obtain:
\begin{align*}
&\prod_{j=0}^{\rw}\left(z\frac{d}{dz}+\kappa(b_j-1)\right)^{w_j}(F(s,z))\\
&=\kappa^{q+1}\prod_{j=0}^{\rw}(b_j-s)^{w_j}~z^{\kappa(1-s)}+\sum_{k=0}^{+\infty} \frac{\prod_{j=1}^{n}(1+a_j-s)_{k+1}^{m_j}}{\prod_{j=0}^{\rw}(1+b_j-s)_{k}^{w_j}}(-1)^{k+1} \kappa^{q+1}~z^{\kappa(k+2-s)}.
\end{align*}
Thus, by (\ref{def T ed diff}), we have:
\begin{align*}
T(F(s,z))=\kappa^{q+1}\prod_{j=0}^{\rw}(b_j-s)^{w_j}~z^{\kappa(1-s)}.
\end{align*}
This implies:
\begin{align*}
&\frac{d^{\w}}{ds^{\w}}T(F(s,z))\bigg|_{s=b_\ell}= \frac{d^{\w}}{ds^{\w}}\left((b_\ell-s)^{w_\ell}\kappa^{q+1}\prod_{j=0,j \neq \ell}^{\rw}(b_j-s)^{w_j}~z^{\kappa(1-s)}\right)\bigg|_{s=b_\ell}.
\end{align*}
Since $\w < w_\ell$, we have:
\[
\forall r \leq \w,\quad \frac{d^r}{ds^r}\big((b_\ell-s)^{w_\ell}\big)\Big|_{s=b_\ell}=0.
\]
Hence, by the Leibniz rule, $\frac{d^{\w}}{ds^{\w}}T(F(s,z))\bigg|_{s=b_\ell}=0$. We deduce that $V^{\ell,\w}$ is a solution of the differential operator $T$.
\bigskip

$\bullet$ Let us show that the function $V^{\ell,\w}$ has rational coefficients. By (\ref{V l u sol de T}), (\ref{F(s,z) autre exp}), we have:
\begin{align}
\label{Vlu autre expression sum}
V^{\ell,\w}(z)&=\frac{d^{\w}}{ds^{\w}}\Bigg(\sum_{k=0}^{+\infty} \frac{\prod_{j=1}^{n}(1+a_j-s)_k^{m_j}}{\prod_{j=0}^{\rw}(1+b_j-s)_k^{w_j}}(-1)^k z^{\kappa(k+1-s)}\Bigg)\Bigg|_{s=b_{\ell}}
\end{align}
The series defining $F(s,z)$ and its $s$-derivatives up to order $\w$ converge normally near $s=b_{\ell}$ (as $\kappa\ge 1$); so $F(s,z)$ is holomorphic near $s=b_{\ell}$ and termwise differentiation followed by evaluation at $s=b_{\ell}$ is justified. By (\ref{bell lien derive n ième}) and (\ref{derivee pochhammer}), we get:
\begin{align*}
V^{\ell,\w}(z)&=\Bigg( \sum_{k=0}^{+\infty} \frac{\prod_{j=1}^{n}(1+a_j-s)_k^{m_j}}{\prod_{j=0}^{\rw}(1+b_j-s)_k^{w_j}}(-1)^k z^{\kappa(k+1-s)}\\
&\quad B_{\w}\Big(-\kappa\log(z)-\sum_{j=1}^{n}m_j (\psi(1+a_j-s+k)-\psi(1+a_j-s))\\
&\quad+\sum_{j=0}^{\rw} w_j (\psi(1+b_j-s+k)-\psi(1+b_j-s)),\ldots,\\ 
&\quad -\sum_{j=1}^{n}m_j (-1)^{\w-1}(\psi_{\w-1}(1+a_j-s+k)-\psi_{\w-1}(1+a_j-s))\\
&\quad+\sum_{j=0}^{\rw} w_j (-1)^{\w-1}(\psi_{\w-1}(1+b_j-s+k)-\psi_{\w-1}(1+b_j-s)) \Big)\Bigg)\Bigg|_{s=b_{\ell}}\nonumber.
\end{align*}
Hence, by (\ref{psi(z+k)}) and (\ref{polygamma(z+k)}), we obtain:
\begin{align}
V^{\ell,\w}(z)=& \Bigg( \sum_{k=0}^{+\infty} \frac{\prod_{j=1}^{n}(1+a_j-s)_k^{m_j}}{\prod_{j=0}^{\rw}(1+b_j-s)_k^{w_j}}(-1)^k z^{\kappa(k+1-s)}\nonumber\\
&B_{\w}\Big(-\kappa\log(z)-\sum_{j=1}^{n}m_j \sum_{t=1}^{k}\frac{1}{a_j-s+t}+\sum_{j=0}^{\rw} w_j \sum_{t=1}^{k}\frac{1}{b_j-s+t},\nonumber\\ 
& \ldots,-\sum_{j=1}^{n}m_j \sum_{t=1}^{k}\frac{(\w-1)!}{(a_j-s+t)^{\w}}+\sum_{j=0}^{\rw} w_j \sum_{t=1}^{k}\frac{(\w-1)!}{(b_j-s+t)^{\w}} \Big)\Bigg)\Bigg|_{s=b_{\ell}}\nonumber\\
=& \sum_{k=0}^{+\infty} \frac{\prod_{j=1}^{n}(1+a_j-b_{\ell})_k^{m_j}}{\prod_{j=0}^{\rw}(1+b_j-b_{\ell})_k^{w_j}}(-1)^k z^{\kappa(k+1-b_{\ell})}\nonumber\\
&B_{\w}\Big(-\kappa\log(z)-\sum_{j=1}^{n}m_j \sum_{t=1}^{k}\frac{1}{a_j-b_{\ell}+t}+\sum_{j=0}^{\rw} w_j \sum_{t=1}^{k}\frac{1}{b_j-b_{\ell}+t}, \label{Vlu avec log dans bell}\\ 
& \ldots,-\sum_{j=1}^{n}m_j \sum_{t=1}^{k}\frac{(\w-1)!}{(a_j-b_{\ell}+t)^{\w}}+\sum_{j=0}^{\rw} w_j \sum_{t=1}^{k}\frac{(\w-1)!}{(b_j-b_{\ell}+t)^{\w}} \Big)\nonumber.
\end{align}
Since the complete Bell polynomials have integer coefficients (Remark \ref{rem coeff de bell}) and their arguments belong to $\QQ+\QQ\log(z)$, we deduce that $V^{\ell,\w}$ has rational coefficients.
\bigskip

$\bullet$ Finally, let us show that the functions $V^{\ell,\w}$ form a basis of solutions of the operator $T$ defined in (\ref{def T ed diff}). Since the operator $T$ has order $q+1$ and the family $(V^{\ell,\w})$ has cardinality $\sum_{\ell=0}^{\rw} w_{\ell}=q+1$, it suffices to show that the family $(V^{\ell,\w})$ is linearly independent.\\

Consider complex numbers $\lambda_{\ell,\w}$ such that:
\begin{equation*}
\sum_{\ell=0}^{\rw} \sum_{\w=0}^{w_{\ell}-1} \lambda_{\ell,\w} V^{\ell,\w}= 0.
\end{equation*}
By (\ref{Vlu avec log dans bell}), the function $V^{\ell,\w}$ belongs to $z^{-\kappa b_{\ell}} \CC\left[\log\left(z\right), z^{\kappa}\right]$. Now, for $i \neq j$, $\kappa b_i - \kappa b_j \notin \kappa\mathbb{Z}$, so the spaces $z^{-\kappa b_{\ell}} \CC\left[\log\left(z\right), z^{\kappa}\right]$ for $\ell \in \intervv{0,\rw}$ are in direct sum. Hence,
\begin{equation*}
\forall \ell \in \intervv{0,\rw}, \quad \sum_{\w=0}^{w_{\ell}-1} \lambda_{\ell,\w} V^{\ell,\w}= 0.
\end{equation*}
Now, for fixed $\ell$, by (\ref{bell x1 + alpha}), the degree of $V^{\ell,\w}$ in $\log(z)$ is $\w$. Thus, the family  $(V^{\ell,\w})_{\w}$ is graded in degree with respect to $\log(z)$. We deduce:
\begin{equation*}
\forall \ell \in \intervv{0,\rw}, \forall \w \in \intervv{0,w_{\ell}-1}, \quad  \lambda_{\ell,\w} = 0.
\end{equation*}
The family $(V^{\ell,\w})$ is therefore linearly independent.
\begin{flushright}
$\blacksquare$
\end{flushright}
\end{dem}

\begin{comment}
\begin{rem}
We deduce from this lemma $q+1$ functions that are solutions of $T$. The matrix $M^{\pm}(\dd)$, square of size $q+1$, being invertible (Chapter 7) and $(H_{i,r}(z), H_{m}(z))$ forming a basis of formal solutions at infinity (Subsection 4.9.1), we deduce that it is indeed a basis of solutions of $T$.
\end{rem}
\end{comment}

\section{Asymptotic expansion of the elements of this basis}

Using Theorem \ref{thm DA}, we shall now determine (in the setting of Notation \ref{nota pFa bj0 bw}) the asymptotic expansion of the functions $V^{\ell,\w}$ introduced in Lemma \ref{lem base de sol de T}, in terms of the $H_{i,r}(z)$ and the $H_{m}(z)$ defined in (\ref{def H i r}) and (\ref{def H m}) (see Notations \ref{notation 1 kappa nu sigma tau m rho m}, \ref{notation c_k} and \ref{notation psi et P}) by:
\begin{align*}
H_{i,r}(z)&= z^{-\kappa a_i} \sum\limits_{k=0}^{+\infty} \frac{ \prod_{j=0}^{\rw} (1+a_i-b_j)_k^{w_j}}{k!^{m_i} \prod_{j=1,j \neq i}^{n} (1-a_j+a_i)^{m_j}_k}\left(-\left(\frac{-1}{z}\right)^{\kappa}\right)^{k} \\
& \quad \quad B_{r}\left(P_{i,0}(k)-\kappa \log\left(\frac{1}{z}\right),P_{i,1}(k),\ldots ,P_{i,r-1}(k)\right) \\
\text{and } \quad H_{m}(z)&= e^{\kappa \rho_m z}  z^{\nu} \sum_{k=0}^{+\infty} c_k \left(\frac{1}{\kappa \rho_m  z}\right)^{k}.
\end{align*}
\bigskip

The main result is Property \ref{prop DA V l u} below. The most difficult part of the proof of Property \ref{prop DA V l u} is Lemma \ref{lem DA F(s,z)} below, which gives the asymptotic expansion of $F(s,z)$ defined in (\ref{def F(s,z) de V l u}) by:
\begin{align*}
F(s,z)=z^{\kappa(1-s)}\pFq{p+1}{q+1}{1,1+a_1-s,\ldots, 1+a_n-s}{1+b_{0}-s, \ldots, 1+b_{\rw}-s}{-z^{\kappa}}.
\end{align*}
Recall that each $b_{\ell}$ is repeated $w_{\ell}$ times in this $\pFq{p+1}{q+1}{}{}{}$, for $0 \le \ell \le \rw$.
\bigskip

\begin{lem}
\label{lem DA F(s,z)} 
Let $s \in \QQ$ be such that for all $i \in  [\![1,n]\!], ~s-a_i \notin \ZZ$ and for all $j \in  [\![0,\rw]\!], ~s-b_j \notin \NN$.\\
The asymptotic expansion of $F(s,z)$, in a large sector bisected by $\theta=\frac{2\pi}{\kappa}\dd+\theta_0$ with $\dd \in \ZZ$ and $\theta_0 \in \RR^{*}$ of sign $\pm$ such that $|\theta_0|<\frac{\pi}{\kappa}$, is given by:
\begin{align*}
F(s,z) & \underset{z \to \infty}\approx \gamma(s,\dd) \sum_{i = 1}^{n}\sum _{r=0}^{m_i-1} \sum _{h=0}^{m_i-1-r} {r+h \choose h} \Gamma(1-a_i) (-1)^{h} \frac{\partial^{h}}{\partial a_i^{h}}\left(\frac{\sin(\pi a_i)}{\sin(\pi(s-a_i))}\right) \\
&  C_{i,r+h}(\dd) H_{i,r}(z) + \gamma(s,\dd) \sum_{m=0}^{\kappa-1} e^{\ii\pi(s-1)(1+2 \tau_{m, \kappa})} C_{m}(\dd)  H_{m}(z) \\
& + \frac{\prod_{j=0}^{\rw}(b_{j}-s)^{w_j}}{\prod_{j=1}^{n}(a_{j}-s)^{m_j}}e^{2\ii\pi\dd} z^{-\kappa s} \sum\limits_{k=0}^{+\infty} \frac{\prod_{j=0}^{\rw} (1+s-b_j)^{w_j}_k}{\prod_{j=1}^{n} (1+s-a_j)^{m_j}_k}\left(-\left(\frac{-1}{z}\right)^{\kappa}\right)^{k}
\end{align*}
where:
\begin{align}
\gamma(s,\dd)&:=\frac{\prod_{j=0}^{\rw}\Gamma(1+b_{j}-s)^{w_j}}{\prod_{j=1}^{n}\Gamma(1+a_{j}-s)^{m_j}}  e^{2\ii\pi\dd(1-s)} \frac{\prod_{j=1}^{n}\Gamma(a_{j})^{m_j}}{\prod_{j=0}^{\rw}\Gamma(b_{j})^{w_j}}\label{def gamma s d recopie lemme}\\
\text{and}\quad \tau_{m, \kappa}&:=\left\{
    \begin{array}{ll}
        \tau_m & \mbox{if } 0 < \frac{\pi}{\kappa}(2\tau_m+1) < \pi-\theta_0 \\
        \tau_m-\kappa & \mbox{if } \pi-\theta_0 < \frac{\pi}{\kappa}(2\tau_m+1) < 2\pi
    \end{array}
\right..
\label{def tau m kappa recopie}
\end{align}
\end{lem}
\begin{rem}
\label{rem tau kappa m}
By Remark \ref{rem delta ne depend que du signe de theta 0}, $\tau_{m, \kappa}$ depends only on $\tau_{m}$ and on the sign of $\theta_0$.
\end{rem}
\begin{dem}
By Theorem \ref{thm DA}, we have:
\begin{align}
&\hspace{2cm} \pFq{p+1}{q+1}{1+a_1-s,\ldots, 1+a_n-s,1}{1+b_{0}-s, \ldots, 1+b_{\rw}-s}{-z^{\kappa}} \nonumber \\
&\underset{z \to \infty}\approx \sum_{i = 1}^{n}\sum _{r=0}^{m_i-1} C^{s}_{i,r}(\dd) H^{s}_{i,r}(z) + C^{s}_{p+1,0}(\dd) H^{s}_{p+1,0}(z) + \sum_{m=0}^{\kappa-1} C^{s}_{m}(\dd) H^{s}_{m}(z)
\label{DA p+1Fq-1 de F(s,z)}
\end{align}
where, in general, a quantity with superscript $s$ means the quantity defined in Theorem \ref{thm DA} evaluated with the parameters of this hypergeometric function depending on $s$. For example, $\kappa^{s}=(q+1)-(p+1)+1=q-p+1=\kappa$. Similarly, replacing, in (\ref{def C i r}), (\ref{def H i r}), (\ref{def C m}) and (\ref{def H m}), the $a_i$ by $1+a_i-s$, $a_{p+1}$ by $1$ (with $m_{p+1}=1$), the $b_i$ by $1 +b_i -s $ (repeated $w_{i}$ times, $0 \le i \le \rw$), we have:
\begin{align*}
C^{s}_{i,r}(\dd)&:= \frac{\prod_{j=0}^{\rw}\Gamma(1+b_{j}-s)^{w_j}}{\prod_{j=1}^{n}\Gamma(1+a_{j}-s)^{m_j}}\frac{\Gamma(s-a_i)\prod_{j=1,j \neq i}^{n}\Gamma(a_j-a_i)^{m_j}}{\prod_{j=0}^{\rw} \Gamma(b_j-a_i)^{w_j}}\\
& \quad \frac{\Gamma(1+a_i-s) e^{2\ii\pi\dd (1+a_i-s)}}{r!(m_i-1-r)!} ~~  B_{m_i-1-r}(\Psi^{s}_{i,0}-2\ii\pi\dd,\Psi^{s}_{i,1},\ldots ,\Psi^{s}_{i,m_i-r-2})\\
H^{s}_{i,r}(z) &:= z^{-\kappa (1+a_i-s)} \sum\limits_{k=0}^{+\infty} \frac{\prod_{j=0}^{\rw} (1+a_i-b_j)^{w_j}_k}{k!^{m_i} \prod_{j=1,j \neq i}^{n} (1-a_j+a_i)^{m_j}_k}\left(-\left(\frac{-1}{z}\right)^{\kappa}\right)^{k} \nonumber \\
& \quad \quad B_{r}\left(P^{s}_{i,0}(k)-\kappa \log\left(\frac{1}{z}\right),P^{s}_{i,1}(k),\ldots ,P^{s}_{i,r-1}(k)\right)\\
C^{s}_{p+1,0}(\dd)&:= \frac{\prod_{j=0}^{\rw}\Gamma(1+b_{j}-s)^{w_j}}{\prod_{j=1}^{n}\Gamma(1+a_{j}-s)^{m_j}} \frac{\prod_{j=1}^{n}\Gamma(a_j-s)^{m_j}}{\prod_{j=0}^{\rw} \Gamma(b_j-s)^{w_j}}e^{2\ii\pi\dd}=\frac{\prod_{j=0}^{\rw}(b_{j}-s)^{w_j}}{\prod_{j=1}^{n}(a_{j}-s)^{m_j}}e^{2\ii\pi\dd}\\
H^{s}_{p+1,0}(z)&:= z^{-\kappa} \sum\limits_{k=0}^{+\infty} \frac{\prod_{j=0}^{\rw} (1+s-b_j)^{w_j}_k}{\prod_{j=1}^{n} (1+s-a_j)^{m_j}_k}\left(-\left(\frac{-1}{z}\right)^{\kappa}\right)^{k}\\
C^{s}_{m}(\dd)&:=  \frac{\prod_{j=0}^{\rw}\Gamma(1+b_{j}-s)^{w_j}}{\prod_{j=1}^{n}\Gamma(1+a_{j}-s)^{m_j}} \frac{(2\pi)^{\frac{1}{2}(p - q)}}{\sqrt{\kappa}}  \delta_{\tau_m}(\theta_0) \sigma^{-\dd\nu^{s}} \rho_{\tau_m}^{\nu^{s}}\\
\text{and}\quad H^{s}_{m}(z)&:= e^{\kappa \rho_m z}  z^{\nu^{s}} \sum_{k=0}^{+\infty} c^{s}_k \left(\frac{1}{\kappa \rho_m  z}\right)^{k}.
\end{align*}
It remains to make $\Psi^{s}_{i,\ell},P^{s}_{i,\ell}, \nu^{s}$ and $c^{s}_k$ explicit by making the same replacement of the $a_i$ and the $b_i$ in the expressions (\ref{def Psi 0 pour v}), (\ref{def Psi l pour v}), (\ref{def P 0 pour v}), (\ref{def P l pour v}), (\ref{def nu volk}), (\ref{def ck par recurrence}) and (\ref{def e k m pour ck}). \\
We proceed in four steps.

\subsection*{Step 1: Simplification of $\Psi^{s}_{i,\ell}$ and $C^{s}_{i,r}(\dd)$}

First, for $i \neq p+1$, by (\ref{def Psi 0 pour v}) and (\ref{digamma (1-x) - digamma (x) = pi cot(pi x) }), we have:
\begin{align}
\Psi^{s}_{i,0}&:=-\sum_{j=0}^{\rw}w_j \psi((1+b_j-s)-(1+a_i-s))+ \psi(1-(1+a_i-s))\nonumber\\
&\quad +\sum_{j=1,j \neq i}^{n} m_j \psi((1+a_j-s)-(1+a_i-s))-\psi(1+a_i-s)+m_i \psi(1)\nonumber\\
&=\Psi_{i,0}+\psi(a_i)-\psi(1-a_i)+ \psi(s-a_i)-\psi(1+a_i-s)\nonumber\\
&=\Psi_{i,0}-\pi\cot(\pi(s-a_i))-\pi\cot(\pi a_i).\label{def Psi s 0}
\end{align}
Similarly, for $i \neq p+1$, by (\ref{def Psi l pour v}) and by (\ref{prop polygamma cot nième}), we have, for all $\ell \geq 1$:
\begin{align}
\Psi^{s}_{i,\ell}&:=-\sum_{j=0}^{\rw}w_j \psi_{\ell}((1+b_j-s)-(1+a_i-s))+\psi_{\ell}(1-(1+a_i-s))\nonumber\\
&\quad +\sum_{j=1,j \neq i}^{n}m_j \psi_{\ell}((1+a_j-s)-(1+a_i-s))-(-1)^{\ell}\psi_{\ell}(1+a_i-s)+m_i \psi_{\ell}(1)\nonumber\\
&=\Psi_{i,\ell}+(-1)^{\ell}\psi_{\ell}(a_i)-\psi_{\ell}(1-a_i)+\psi_{\ell}(s-a_i)-(-1)^{\ell}\psi_{\ell}(1+a_i-s)\nonumber\\
&=\Psi_{i,\ell}-\pi^{\ell+1} \cot^{(\ell)}(\pi (s-a_i))-(-1)^{\ell} \pi^{\ell+1} \cot^{(\ell)}(\pi a_i).\label{def Psi s l}
\end{align}
We can see a simplification, knowing that on the one hand:
\begin{align*}
\frac{d}{dz}\log(\sin(z))&=\cot(z)\\
\text{so that} \quad  \frac{d}{da_i} \log\left(\frac{\sin(\pi a_i)}{\sin(\pi(s-a_i))}\right)&=\pi\cot(\pi(s-a_i))+\pi\cot(\pi a_i)
\end{align*}
and on the other hand:
\begin{align*}
\frac{d^{\ell}}{da_i^{\ell}}\left(\pi\cot(\pi(s-a_i))+\pi\cot(\pi a_i)\right)&=-(-\pi)^{\ell+1} \cot^{(\ell)}(\pi (s-a_i))+\pi^{\ell+1} \cot^{(\ell)}(\pi a_i).
\end{align*}
By (\ref{bell lien derive n ième}) and (\ref{bell alpha^n Bn }), for $N\in\NN$, thus we have:
\begin{align*}
&\frac{d^{N}}{da_i^{N}}\left(\frac{\sin(\pi a_i)}{\sin(\pi(s-a_i))}\right)\\
=& \frac{\sin(\pi a_i)}{\sin(\pi(s-a_i))} B_{N}\Big(\pi\cot(\pi(s-a_i))+\pi\cot(\pi a_i), -\pi^{2} \cot(\pi(s-a_i)) \\
& +\pi^{2}\cot(\pi a_i), \dots, -(-\pi)^{N} \cot^{(N-1)}(\pi (s-a_i))+\pi^{N} \cot^{(N-1)}(\pi a_i)\Big)\\
=&\frac{\sin(\pi a_i)}{\sin(\pi(s-a_i))} B_{N}\Big(-(\Psi^{s}_{i,0}-\Psi_{i,0}), \dots, (-1)^{N}(\Psi^{s}_{i,N-1}-\Psi_{i,N-1})\Big)\\
=&\frac{\sin(\pi a_i)}{\sin(\pi(s-a_i))} (-1)^{N} B_{N}\Big(\Psi^{s}_{i,0}-\Psi_{i,0}, \Psi^{s}_{i,1}-\Psi_{i,1}, \dots, \Psi^{s}_{i,N-1}-\Psi_{i,N-1}\Big).
\end{align*}
Thus, by (\ref{bell xi + yi somme}), (\ref{def Psi s 0}), (\ref{def Psi s l}) and using the preceding formula, we obtain:
\begin{align*}
&B_{m_i-1-r}(\Psi^{s}_{i,0}-2\ii\pi\dd,\Psi^{s}_{i,1},\ldots ,\Psi^{s}_{i,m_i-r-2}) = \frac{\sin(\pi(s-a_i))}{\sin(\pi a_i)} \sum _{h=0}^{m_i-1-r}{m_i-1-r \choose h} \\
& \quad (-1)^{h}\frac{\partial^{h}}{\partial a_i^{h}}\left(\frac{\sin(\pi a_i)}{\sin(\pi(s-a_i))}\right)  B_{m_i-1-r-h}(\Psi_{i,0}-2\ii\pi\dd,\Psi_{i,1},\ldots ,\Psi_{i,m_i-2-r-h}).
\end{align*}
Therefore, by (\ref{formule compléments gamma sinus }) and (\ref{def C i r}), we have:
\begin{align*}
C^{s}_{i,r}(\dd)&= \frac{\prod_{j=0}^{\rw}\Gamma(1+b_{j}-s)^{w_j}}{\prod_{j=1}^{n}\Gamma(1+a_{j}-s)^{m_j}}\frac{\Gamma(s-a_i)\prod_{j=1,j \neq i}^{n}\Gamma(a_j-a_i)^{m_j}}{\prod_{j=0}^{\rw} \Gamma(b_j-a_i)^{w_j}}\\
& \quad \frac{\Gamma(1+a_i-s) e^{2\ii\pi\dd (1+a_i-s)}}{r!(m_i-1-r)!} \frac{\sin(\pi(s-a_i))}{\sin(\pi a_i)} \sum _{h=0}^{m_i-1-r}{m_i-1-r \choose h} \\
& \quad (-1)^{h}\frac{\partial^{h}}{\partial a_i^{h}}\left(\frac{\sin(\pi a_i)}{\sin(\pi(s-a_i))}\right)  B_{m_i-1-r-h}(\Psi_{i,0}-2\ii\pi\dd,\Psi_{i,1},\ldots ,\Psi_{i,m_i-2-r-h})\\
&=\frac{\prod_{j=0}^{\rw}\Gamma(1+b_{j}-s)^{w_j}}{\prod_{j=1}^{n}\Gamma(1+a_{j}-s)^{m_j}} e^{2\ii\pi\dd (1-s)} \frac{\pi}{\sin(\pi a_i)} \sum _{h=0}^{m_i-1-r} \frac{\partial^{h}}{\partial a_i^{h}}\left(\frac{\sin(\pi a_i)}{\sin(\pi(s-a_i))}\right) \\
& \qquad \frac{\prod_{\substack{j = 1 \\ j \ne i}}^{n}\Gamma(a_j-a_i)^{m_j}}{\prod_{j=0}^{\rw} \Gamma(b_j-a_i)^{w_j}} \frac{(-1)^{h} e^{2\ii\pi\dd a_i}}{r!(m_i-1-r-h)!h!} \\
& \qquad B_{m_i-1-r-h}(\Psi_{i,0}-2\ii\pi\dd,\Psi_{i,1},\ldots ,\Psi_{i,m_i-2-r-h})\\
&=\frac{\prod_{j=0}^{\rw}\Gamma(1+b_{j}-s)^{w_j}}{\prod_{j=1}^{n}\Gamma(1+a_{j}-s)^{m_j}}e^{2\ii\pi\dd (1-s)} \frac{\prod_{j=1}^{n}\Gamma(a_{j})^{m_j}}{\prod_{j=0}^{\rw}\Gamma(b_{j})^{w_j}} \\
& \quad \sum _{h=0}^{m_i-1-r} {r+h \choose h} (-1)^{h} \frac{\partial^{h}}{\partial a_i^{h}}\left(\frac{\sin(\pi a_i)}{\sin(\pi(s-a_i))}\right) C_{i,r+h}(\dd)
\end{align*}
because $ \frac{\pi}{\sin(\pi a_i)}\frac{1}{\Gamma(1-a_i)\Gamma(a_i)}=1$ by (\ref{formule compléments gamma sinus }).

\subsection*{Step 2: Simplification of $P^{s}_{i,\ell}(k)$}

For $i \neq p+1$, by (\ref{def P l pour v}) which holds also for $\ell=0$ (due to (\ref{def P 0 pour v})), we have for all $\ell \geq 0$:
\begin{align*}
&P^{s}_{i,\ell}(k)\\
:=&\ell!\sum_{t=1}^{k}\Bigg(\sum_{j=0}^{\rw}\frac{w_j (-1)^{\ell}}{((1+b_j-s)-(1+a_i-s)-t)^{\ell+1}}-\frac{(-1)^{\ell}}{(1-(1+a_i-s)-t)^{\ell+1}}\\
& ~ -\sum_{j=1,j \neq i}^{n} \frac{m_j(-1)^{\ell}}{((1+a_j-s)-(1+a_i-s)-t)^{\ell+1}}-\frac{1}{(1+a_i-s+t-1)^{\ell+1}}+\frac{m_i}{t^{\ell+1}}\Bigg)\\
=&\ell!\sum_{t=1}^{k}\left(\sum_{j=0}^{\rw}\frac{w_j (-1)^{\ell}}{(b_j-a_i-t)^{\ell+1}}-\sum_{j=1,j \neq i}^{n} \frac{m_j(-1)^{\ell}}{(a_j-a_i-t)^{\ell+1}}+\frac{m_i}{t^{\ell+1}}\right)\\
=&P_{i,\ell}(k).
\end{align*}

\subsection*{Step 3: Simplification of $\nu^{s}$}

By (\ref{def nu volk}), we have:
\begin{align}
\nu^{s} :=&~ 1+\sum_{j=1}^{n}m_j(1+a_j-s) - \sum_{j=0}^{\rw}w_j(1+b_j-s) + \frac{1}{2}(q-p)\nonumber\\
=&~ \nu+(1-s)\left(\sum_{j=1}^{n}m_j-\sum_{j=0}^{\rw}w_j\right)\nonumber\\
=&~ \nu-\kappa(1-s). \label{remplacement nu}
\end{align}

\subsection*{Step 4: Simplification of $c^{s}_k$}
There are two ways of obtaining an expression for $c_k^{s}$: either by recurrence using (\ref{def ck par recurrence}) and (\ref{def e k m pour ck}), or explicitly by (\ref{def ck quand K = 1}) and (\ref{def ck}). These two expressions coincide. However, we note that the explicit formulas, (\ref{def ck quand K = 1}) and (\ref{def ck}), remain well-defined when the $b_j$ are repeated. By contrast, the recurrence formula involves denominators $b_r-b_j$ and therefore is valid a priori only if the $b_j$ are pairwise distinct. Nevertheless, since both expressions depend continuously on the parameters, we can use the recurrence expression in the generic case and extend the result to potential repetitions by continuity. Thus, in this Step 4, let us proceed as if all the $b_j$ were pairwise distinct (so that the denominators are non-zero). Hence, by (\ref{def e k m pour ck}), setting $b_{q+2} = 1$, for all $k \in \NN$ and for all $m \in [\![0,\kappa-1]\!]$, we have:
\begin{align*}
e^{s}_{k,m} &= \sum_{j=1}^{q+2} (1 - \nu^{s} - \kappa (1+b_j-s) + m)_{\kappa + k - m}
\frac{\prod_{r=1}^{p+1} ((1+a_r-s) - (1+b_j-s))}{
\prod_{\substack{r = 1 \\ r \ne j}}^{q+2} ((1+b_r-s) - (1+b_j-s))
}\\
&= \sum_{j=1}^{q+2} (1 - \nu- \kappa b_j + m)_{\kappa + k - m}
\frac{\prod_{r=1}^{p+1} (a_r - b_j)}{
\prod_{\substack{r = 1 \\ r \ne j}}^{q+2} (b_r - b_j)
}  \qquad \text{by } (\ref{remplacement nu}) \\
&= \sum_{j=1}^{q+1} (1 - \nu- \kappa b_j + m)_{\kappa + k - m}
\frac{\prod_{r=1}^{p+1} (a_r - b_j)}{
\prod_{\substack{r = 1 \\ r \ne j}}^{q+2} (b_r - b_j)
}+(1 - \nu- \kappa + m)_{\kappa + k - m}
\frac{\prod_{r=1}^{p+1} (a_r - 1)}{
\prod_{r = 1}^{q+1} (b_r - 1)
}\\
&= e_{k,m} \qquad \qquad \text{since } a_{p+1}=b_{q+2}=1.
\end{align*}
Consequently, by (\ref{def ck par recurrence}) and by induction on $k$, we obtain:
\begin{align*}
\forall k \in \NN, \quad c^{s}_k=c_k.
\end{align*}

\subsection*{Step 5: Conclusion}
Combining the first four steps, and using (\ref{def C i r}), (\ref{def H i r}), (\ref{def C m}) and (\ref{def H m}) as well as Remark \ref{rem simplification delta 0 thm4}, we have for all $i \in [\![1,n]\!]$, for all $r \in [\![0,m_i-1]\!]$ and for all $m \in [\![0,\kappa-1]\!]$:
\begin{align*}
H^{s}_{i,r}(z) &= z^{-\kappa (1-s)} H_{i,r}(z)\\
H^{s}_{m}(z) &= z^{-\kappa (1-s)} H_{m}(z)\\
C^{s}_{m}(\dd)& = \frac{\prod_{j=0}^{\rw}\Gamma(1+b_{j}-s)^{w_j}}{\prod_{j=1}^{n}\Gamma(1+a_{j}-s)^{m_j}}  e^{2\ii\pi\dd(1-s)} \frac{\prod_{j=1}^{n}\Gamma(a_{j})^{m_j}}{\prod_{j=0}^{\rw}\Gamma(b_{j})^{w_j}} e^{\ii\pi(s-1)(1+2 \tau_{m, \kappa})} C_{m}(\dd) \\
C^{s}_{i,r}(\dd)& =\frac{\prod_{j=0}^{\rw}\Gamma(1+b_{j}-s)^{w_j}}{\prod_{j=1}^{n}\Gamma(1+a_{j}-s)^{m_j}}e^{2\ii\pi\dd (1-s)} \frac{\prod_{j=1}^{n}\Gamma(a_{j})^{m_j}}{\prod_{j=0}^{\rw}\Gamma(b_{j})^{w_j}}  \\
& \quad \sum _{h=0}^{m_i-1-r} {r+h \choose h} (-1)^{h} \frac{\partial^{h}}{\partial a_i^{h}}\left(\frac{\sin(\pi a_i)}{\sin(\pi(s-a_i))}\right) C_{i,r+h}(\dd).
\end{align*}
Thus, by (\ref{def F(s,z) de V l u}), (\ref{DA p+1Fq-1 de F(s,z)}) and the notation $\gamma(s,\dd)$ defined in (\ref{def gamma s d}), we indeed obtain the stated result.
\begin{flushright}
$\blacksquare$
\end{flushright}
\end{dem}

\begin{prop}
\label{prop DA V l u}
In the setting of Notation \ref{nota pFa bj0 bw}, for all $\ell \in [\![0, \rw]\!]$ and for all $\w \in[\![0, w_{\ell}-1]\!],$ the asymptotic expansion of $V^{\ell,\w}(z)$, in a large sector bisected by $\theta=\frac{2\pi}{\kappa}\dd+\theta_0$ with $\dd \in \ZZ$ and $\theta_0 \in \RR^{*}$ of sign $\pm$ such that $|\theta_0|<\frac{\pi}{\kappa}$, is given by:
\begin{align}
V^{\ell,\w}(z)\underset{z \to \infty}\approx & \sum_{i = 1}^{n}\sum _{r=0}^{m_i-1} C_{i,r}^{\ell,\w}(\dd) H_{i,r}(z) + \sum_{m=0}^{\kappa-1} C_{m}^{\ell,\w}(\dd) H_{m}(z) \label{DA pour V l}
\end{align}
with, as in Theorem \ref{thm matrice avec rep}:
\begin{align}
&C_{i,r}^{\ell,\w}(\dd):= \sum_{k=0}^{\w} {\w \choose k} \gamma^{(\w-k)}(b_{\ell},\dd)  \sum _{h=0}^{m_i-1-r} {r+h \choose h} C_{i,r+h}(\dd) ~\Lambda_{i,h}^{\ell,k} \label{def C i r l u recopie} \\
&C_{m}^{\ell,\w}(\dd):= C_{m}(\dd) \sum_{k=0}^{\w} {\w \choose k} \gamma^{(\w-k)}(b_{\ell},\dd) (\ii\pi (1+2 \tau_{m, \kappa}))^{k} e^{\ii\pi(b_\ell-1)(1+2 \tau_{m, \kappa})} \label{def C m l u recopie}\\
&\Lambda_{i,h}^{\ell,k} := (-1)^{h}\frac{\partial^{k}}{\partial b_{\ell}^{k}}\,\frac{\partial^{h}}{\partial a_i^{h}}\left(\frac{\sin(\pi a_i)}{\sin(\pi(b_{\ell}-a_i))}\right) \label{def Lambda i k l h recopie}
\end{align}
Moreover, we have:
\begin{align}
\Lambda_{i,h}^{\ell,k}=-\pi^{k} \cos\left(\frac{k\pi}{2}+\pi b_{\ell}\right)\delta_{h=0} + \pi^{h+k} \sum_{v=0}^{k} {k \choose v} \sin\left(\frac{v \pi}{2}+\pi b_{\ell}\right) \cot^{(h+k-v)}(\pi (b_{\ell}-a_i)).\label{expression double dérivée s et a_i}
\end{align}
\end{prop}

\begin{dem}
To obtain the asymptotic expansion of $V^{\ell,\w}(z)$, defined in (\ref{V l u sol de T}), we differentiate $u$ times the asymptotic expansion of $F(s,z)$ obtained in the previous lemma, and then let $s$ tend to $b_{\ell}$.
\bigskip

First, as in the proof of Lemma \ref{lem base de sol de T}, for any $\w < w_\ell$, we note that:
\begin{align*}
\forall k \leq \w,\quad \frac{d^k}{ds^k}\big((b_\ell-s)^{w_\ell}\big)\Big|_{s=b_\ell}=0.
\end{align*}
Hence, by the Leibniz rule, for any $\ell \in [\![0, \rw]\!]$, and $u \in[\![0, w_{\ell}-1]\!]$, we have:
\begin{align*}
\frac{d^u}{ds^u}\left(\frac{\prod_{j=0}^{\rw}(b_{j}-s)^{w_j}}{\prod_{j=1}^{n}(a_{j}-s)^{m_j}}e^{2\ii\pi\dd} z^{-\kappa s} \sum\limits_{k=0}^{+\infty} \frac{\prod_{j=0}^{\rw} (1+s-b_j)^{w_j}_k}{\prod_{j=1}^{n} (1+s-a_j)^{m_j}_k}\left(-\left(\frac{-1}{z}\right)^{\kappa}\right)^{k}\right)\Bigg|_{s=b_\ell}  =0.
\end{align*}
This allows us to deal with the third term obtained from Lemma \ref{lem DA F(s,z)}. To deal with the second one, we write:
\begin{align*}
\gamma^{(u)}(b_\ell,\dd):= \frac{d^u}{ds^u} \left(\gamma(s,\dd) \right)\big|_{s=b_\ell}
\end{align*} 
so that, by the Leibniz rule:
\begin{align*}
\frac{d^u}{ds^u} \left(\gamma(s,\dd) e^{\ii\pi(s-1)(1+2 \tau_{m, \kappa})}\right)\Big|_{s=b_\ell}= \sum_{k=0}^{u} {u \choose k} \gamma^{(u-k)}(b_{\ell},\dd) (\ii\pi (1+2 \tau_{m, \kappa}))^{k} e^{\ii\pi(b_\ell-1)(1+2 \tau_{m, \kappa})}.
\end{align*}
At last, the first term can be computed as follows using the Leibniz rule:
\begin{align*}
&\frac{d^u}{ds^u} \left(\gamma(s,\dd) \sum _{h=0}^{m_i-1-r} {r+h \choose h} (-1)^{h} \frac{\partial^{h}}{\partial a_i^{h}}\left(\frac{\sin(\pi a_i)}{\sin(\pi(s-a_i))}\right) C_{i,r+h}(\dd)\right) \\
&=\sum _{h=0}^{m_i-1-r} {r+h \choose h} (-1)^{h}  C_{i,r+h}(\dd) \sum_{k=0}^{u} {u \choose k} \gamma^{(u-k)}(s,\dd) \frac{d^{k}}{ds^{k}}\frac{\partial^{h}}{\partial a_i^{h}}\left(\frac{\sin(\pi a_i)}{\sin(\pi(s-a_i))}\right).
\end{align*}
This concludes the proof of Property \ref{prop DA V l u}, except for the alternative expressions (\ref{expression double dérivée s et a_i}). To prove it, we notice that:
\begin{align}
&\hspace{2.5cm} \frac{\sin(\pi a_i)}{\sin(\pi(s-a_i))}=\sin(\pi s) \cot(\pi (s-a_i))-\cos(\pi s) \nonumber\\
&\implies \frac{\partial^{h}}{\partial a_i^{h}}\left(\frac{\sin(\pi a_i)}{\sin(\pi(s-a_i))}\right)=\sin(\pi s) (-\pi)^{h} \cot^{(h)}(\pi (s-a_i))-\cos(\pi s)\delta_{h=0} \nonumber\\
&\implies (-1)^{h}\frac{\partial^{h}}{\partial a_i^{h}}\left(\frac{\sin(\pi a_i)}{\sin(\pi(s-a_i))}\right)=\pi^{h}  \sin(\pi s) \cot^{(h)}(\pi (s-a_i))-\cos(\pi s)\delta_{h=0} \nonumber\\
&\implies (-1)^{h}\frac{d^{k}}{ds^{k}}\frac{\partial^{h}}{\partial a_i^{h}}\left(\frac{\sin(\pi a_i)}{\sin(\pi(s-a_i))}\right)=-\pi^{k} \cos\left(\frac{k\pi}{2}+\pi s\right)\delta_{h=0}\nonumber\\
&\hspace{2cm} + \pi^{h+k} \sum_{v=0}^{k} {k \choose v} \sin\left(\frac{v \pi}{2}+\pi s\right) \cot^{(h+k-v)}(\pi (s-a_i)).
\end{align}
\begin{flushright}
$\blacksquare$
\end{flushright}
\end{dem}
\begin{rem}
It is possible to express $\Lambda_{i,h}^{\ell,k}$, defined in (\ref{def Lambda i k l h recopie}), without cotangent, using polygamma functions, thanks to (\ref{prop polygamma cot nième}). Further expressions of $\Lambda_{i,h}^{\ell,k}$ are certainly possible using \cite{Kolbig1996}.
\end{rem}
\begin{rem}
In particular, for $\ell=\w=0$, by (\ref{def gamma s d}) and (\ref{def Lambda i k l h recopie}), we have:
\begin{align*}
\gamma(s,\dd)\big|_{s=b_0}&=\gamma(1,\dd)=1\\
\text{and } \quad \Lambda_{i,h}^{0,0}&=(-1)^{h}\frac{\partial^{h}}{\partial a_i^{h}}\left(\frac{\sin(\pi a_i)}{\sin(\pi(1-a_i))}\right)=(-1)^{h}\frac{\partial^{h}}{\partial a_i^{h}}\left(1\right)=\delta_{h=0}:=
\begin{cases}
    1 & \text{if } h = 0 \\
    0 & \text{if } h > 0
\end{cases}.
\end{align*}
This indeed gives back $C_{i,r}^{0,0}(\dd)=  C_{i,r}(\dd)$ and $C_{m}^{0,0}(\dd)= C_{m}(\dd)$, as expected from Remark \ref{relation nombre de Stirling 1er et 2eme}, which asserts that $V^{0,0}=\pFq{p}{q}{a_1, \dots, a_n}{b_{j_{0}}, \dots, b_{\rw}}{-z^{\kappa}}$.
\end{rem}

\section{An explicit formula for the asymptotic expansion matrix}

In the setting of Notation \ref{nota pFa bj0 bw}, Property \ref{prop DA V l u} gives, for all $\ell \in [\![0, \rw]\!]$ and for all $\w \in[\![0, w_{\ell}-1]\!]$, in a large sector bisected by $\theta=\frac{2\pi}{\kappa}\dd+\theta_0$ where $\dd \in \ZZ$ and $\theta_0 \in \RR^{*}$ with sign $\pm$ such that $|\theta_0|<\frac{\pi}{\kappa}$, the following asymptotic expansion:
\begin{align*}
V^{\ell,\w}(z)\underset{z \to \infty}\approx & \sum_{i = 1}^{n}\sum _{r=0}^{m_i-1} C_{i,r}^{\ell,\w}(\dd) H_{i,r}(z) + \sum_{m=0}^{\kappa-1} C_{m}^{\ell,\w}(\dd) H_{m}(z).
\end{align*}
We thus obtain the asymptotic expansions matrix which we denote by $M^{\pm}(\dd)$ because it depends only on $\dd$ and on the sign of $\theta_0$. We recover (\ref{MATRICE DA cas général}) and this completes the proof of Theorem \ref{thm matrice avec rep}.

\begin{rem}
We highlight a remarkable factorization of $M^{\pm}(\dd)$, in the case with possible repetition of parameters, in Theorem \ref{thm factorisation 8 matrice avec rep}.
\end{rem}

\begin{rem}
Since the initial and final bases have rational (or algebraic) coefficients, this matrix concentrates all the transcendental constants.
\end{rem}

\chapter{Explicit Borel-Laplace summation of hypergeometric $\antie$-functions}

In the previous chapter, we have explicitly defined the asymptotic expansion matrix $M^{\pm}(\dd)$, which relates the basis of formal solutions at infinity consisting of the $H_{i,r}$ and $H_m$ to the basis of solutions $V^{\ell,\w}$ at $0$ of the hypergeometric differential operator (\ref{def T ed diff}). This matrix is the key tool that will allow us to pass from formal power series to their Borel-Laplace summations (equivalent, in our setting, to 1-summations).
\bigskip

The purpose of this chapter is to make explicit the Borel-Laplace summation of hypergeometric $\antie$-functions. We will do it by identifying each divergent hypergeometric series with a linear combination of asymptotic expansions of convergent hypergeometric series.
\bigskip

In other words, since the inverse operation of asymptotic expansion in a large sector bisected by a non-anti-Stokes direction is 1-summation in this large sector, we will be able to write the 1-summation of hypergeometric $\antie$-functions in a completely explicit way. The proof essentially amounts to determining explicitly the inverse of the matrix $M^{\pm}(\dd)$.
\bigskip

More precisely, writing $\overset{1}{=}$ for 1-summation in a given large sector, we have the following theorem:

\begin{thm}\label{thm 1‑sommation cas général}\! \\
Let $ n \leq p \leq q \in \NN$ and $\rw \leq q \in \NN$. We set $\kappa=q-p+1 \in \NN^{*}$.\\
Let $a_1, \ldots, a_n,~ b_0=1,~ b_{1},\ldots, b_{\rw} \in \QQ \setminus -\NN $, $ m_1, \ldots, m_n, w_0,~ w_1 \ldots, w_{\rw} \in \NN^{*}$ and $j_{0}$ be as in Notation \ref{nota pFa bj0 bw}. We require that for all $j \in  [\![1,n]\!]$ and for all $\ell \in  [\![j_{0},\rw]\!]$,~$a_j-b_{\ell} \notin \ZZ$ ; that for all $i \neq j \in  [\![1,n]\!]$, $a_i-a_j \notin \ZZ$ and that for all $\ell \neq j \in  [\![0,\rw]\!]$, $b_{\ell}-b_j \notin \ZZ$.\\
Let $\dd \in \ZZ$ and $\theta_0 \in \RR^{*}$ be such that $|\theta_0|<\frac{\pi}{\kappa}$. Then, in a large sector bisected by $\theta = \frac{2\pi}{\kappa} \dd + \theta_0$, we have the following explicit 1-summations:\\
For all $i \in [\![1, n]\!]$ and $h \in [\![0, m_i-1]\!]$:
\begin{align}
H_{i,h}(z) & \overset{1}{=}  \sum_{\ell=0}^{\rw} \sum_{k=0}^{w_{\ell}-1} \left((M^{\pm}(\dd))^{-1}\right)_{(\ell,k),(i,h)} ~ V^{\ell,k}(z)
\label{1-sommation H i r}
\end{align}
and for all $m \in [\![0,\kappa-1]\!]$:
\begin{align}
H_{m}(z) & \overset{1}{=}  \sum_{\ell=0}^{\rw} \sum_{k=0}^{w_{\ell}-1} \left((M^{\pm}(\dd))^{-1}\right)_{(\ell,k),p+1+m} ~V^{\ell,k}(z).
\label{1-sommation H m}
\end{align}
\end{thm}
\begin{rem}
The strength of Theorem \ref{thm 1‑sommation cas général} lies in the explicit and effective nature of the coefficients of $(M^{\pm}(\dd))^{-1}$. Indeed, these coefficients, although very complicated, are given in a fully constructive way in the proof that follows. In particular, they can be implemented (without needing to invert a matrix). Thus, Theorem \ref{thm 1‑sommation cas général} provides an efficient 1-summation algorithm.
\end{rem}
Multiplying by $z^{\kappa a_1}$ the term corresponding to $(i,h)=(1,0)$ in (\ref{1-sommation H i r}), using (\ref{def H i r avec d}) and (\ref{V l u sol de T}), we obtain:
\begin{align}
& \pFq{q+1}{p-1}
{ \underbrace{a_1,\ldots,a_1}_{w_0},\ \underbrace{1+a_1-b_1,\ldots,1+a_1-b_1}_{w_1},\ \ldots,\ \underbrace{1+a_1-b_{\rw},\ldots,1+a_1-b_{\rw}}_{w_{\rw}} }
{\underbrace{1,\ldots,1}_{m_1-1},
 \underbrace{1+a_1-a_2,\ldots,1+a_1-a_2}_{m_2},
 \ldots,
 \underbrace{1+a_1-a_n,\ldots,1+a_1-a_n}_{m_n}}
{-\left(\frac{-1}{z}\right)^\kappa} 
\label{1-sommation avec répétition pFq} \\
& \overset{1}{=} \sum_{\ell=0}^{\rw} \sum_{k=0}^{w_{\ell}-1} \left((M^{\pm}(\dd))^{-1}\right)_{(\ell,k),(1,0)} \frac{d^{k}}{ds^{k}}\Bigg(z^{\kappa(1+a_1-s)}\pFq{p+1}{q+1}{1,1+a_1-s,\ldots, 1+a_n-s}{1+b_{0}-s, \ldots, 1+b_{\rw}-s}{-z^{\kappa}}\Bigg)\Bigg|_{s=b_{\ell}} \nonumber 
\end{align}
where the coefficients $\left((M^{\pm}(\dd))^{-1}\right)_{(\ell,k),(1,0)} $ are given in (\ref{def inv M coeff i}).\\
Applying the following change of variables,
\begin{align*}
a_1 &\to a_1\\
\forall j \in [\![2,n]\!],\quad  a_j &\to 1+a_1-a_j \\
\forall j \in [\![1,\rw]\!],\quad b_j &\to 1+a_1-b_j
\end{align*}
we obtain an explicit 1-summation for a hypergeometric function.
\bigskip

In the case without repetition, we deduce a particularly simple corollary: the 1-summation of a hypergeometric series $\pFq{q+1}{p-1}{}{}{}$ is expressed as a sum of $\pFq{p}{q}{}{}{}$ indexed by the upper parameters, with explicit coefficients involving the gamma function.
\bigskip

\begin{thm}
Let $ p \leq q \in \NN$. We set $\kappa=q-p+1 \in \NN^{*}$.\\
Let $a_1, \ldots, a_p, b_{1},\ldots, b_{q} \in \QQ \setminus -\NN $ be such that for all $i \in  [\![1,p]\!]$ and for all $j \in  [\![1,q]\!]$,~$a_i-b_j \notin \ZZ$, for all $i \neq j \in  [\![1,p]\!]$, $a_i-a_j \notin \ZZ$ and for all $i \neq j \in  [\![1,q]\!]$, $b_i-b_j \notin \ZZ$. \\
Let $\dd \in \ZZ$ and $\theta_0 \in \RR^{*}$ be such that $|\theta_0|<\frac{\pi}{\kappa}$.\\
Then, $\theta = \frac{2\pi}{\kappa} \dd + \theta_0$ is not an anti-Stokes direction and in a  large sector bisected by $\theta$, the 1-summation of the following hypergeometric $\antie$-function is given by:
\label{thm 1‑sommation sans répétition}
\begin{align}
&\qquad \pFq{q+1}{p-1}{(b_j)_{1 \leq j \leq q+1}}{(a_j)_{1 \leq j \leq p-1}}{-\left(\frac{-1}{z}\right)^{\kappa}}\label{1‑sommation sans répétition pFq}\\
\overset{1}{=}& \sum_{\ell=1}^{q+1} e^{\ii\pi b_{\ell}(\kappa+2\mu-2\dd)}\frac{\prod_{r=1,r\neq\ell}^{q+1} \Gamma(b_r-b_{\ell})}{\prod_{r=1, r\neq\ell}^{q+1}\Gamma(b_{r})}  \frac{\prod_{j=1}^{p-1}\Gamma(a_{j})}{\prod_{j=1}^{p-1}\Gamma(a_j-b_{\ell})} z^{\kappa b_{\ell}}\pFq{p}{q}{b_{\ell},(1+b_{\ell}-a_j)_{1 \leq j \leq p-1}}{(1+b_{\ell}-b_j)_{1 \leq j \leq q+1,~ j\neq\ell}}{-z^{\kappa}} \nonumber
\end{align}
where $\mu = \min\limits_{0 \leq m < \kappa} \tau_{m, \kappa}$ may depend on the sign of $\theta_0$ since:
\begin{align}
\forall~ m \in [\![0,\kappa-1]\!],~ \tau_m  &\in [\![0,\kappa-1]\!] \text{ is the integer such that } \dd +m \equiv \tau_m \mod \kappa,\\
\text{and } \quad \tau_{m, \kappa}&=\left\{
    \begin{array}{ll}
        \tau_m & \mbox{if } 0 < \frac{\pi}{\kappa}(2\tau_m+1) < \pi-\theta_0 \label{cite mu avec tau m K et tau m}\\
        \tau_m-\kappa & \mbox{if } \pi-\theta_0 < \frac{\pi}{\kappa}(2\tau_m+1) < 2\pi
    \end{array}\right..\nonumber
\end{align}
Moreover, if $\kappa$ is even, then $\mu$ does not depend on the sign of $\theta_0$ and the result holds true when $\theta_0=0$.
\end{thm}

\begin{rem}
It is possible to write this result using the beta function defined in (\ref{fonction beta def et prop}). Indeed, we have:
\begin{align*}
\frac{\prod_{r=1,r\neq\ell}^{q+1} \Gamma(b_r-b_{\ell})}{\prod_{r=1, r\neq\ell}^{q+1}\Gamma(b_{r})}  \frac{\prod_{j=1}^{p-1}\Gamma(a_{j})}{\prod_{j=1}^{p-1}\Gamma(a_j-b_{\ell})}=\frac{\Gamma(-b_{\ell})^{\kappa} \prod_{j=1}^{p-1} B(a_j,-b_{\ell})}{\prod_{r=1,r\neq\ell}^{q+1} B(b_r,-b_{\ell})}.
\end{align*}
\end{rem}
\begin{rem}
This statement can be reformulated as follows: for all $p',q' \in \NN$ such that $p' < q'-1$, setting $\kappa'=q'-p'-1$, we have:
\begin{align}
&\qquad \pFq{q'}{p'}{(b_j)_{1 \leq j \leq q'}}{(a_j)_{1 \leq j \leq p'}}{-\left(\frac{-1}{z}\right)^{\kappa'}}\nonumber\\
& \overset{1}{=}  \sum_{\ell=1}^{q'} e^{\ii\pi b_{\ell}(\kappa'+2\mu-2\dd)}\frac{\prod_{r=1,r\neq\ell}^{q'} \Gamma(b_r-b_{\ell})}{\prod_{r=1, r\neq\ell}^{q'}\Gamma(b_{r})}  \frac{\prod_{j=1}^{p'}\Gamma(a_{j})}{\prod_{j=1}^{p'}\Gamma(a_j-b_{\ell})} z^{\kappa' b_{\ell}}\\
&\qquad\pFq{p'+1}{q'-1}{b_{\ell},(1+b_{\ell}-a_j)_{1 \leq j \leq p'}}{(1+b_{\ell}-b_j)_{1 \leq j \leq q',~j\neq\ell}}{-z^{\kappa'}}.\nonumber
\end{align}
\end{rem}
\begin{rem}
This formula is surprisingly reminiscent of the connection formula, see \cite[\href{https://dlmf.nist.gov/16.8.E8}{(16.8.8)}]{NIST:DLMF}, between $\pFq{p+1}{p}{}{}{\frac{1}{z}}$ and $\pFq{p+1}{p}{}{}{z}$.
\end{rem}
\begin{rem}
\label{rem hyp a_i pour thm 7}
In the proofs, we additionally assume $a_i \notin \ZZ$ for all $i \in [\![1,p]\!]$. This hypothesis is needed in Sections 7.3 and 7.4, where the numbers $\alpha_i=e^{2\ii\pi a_i}$ and $\beta_\ell=e^{2\ii\pi b_\ell}$, defined in (\ref{def alpha_i beta_l}) and (\ref{chg variable alpha_i beta_l avec rep}), must be pairwise distinct. The statements themselves do not require it: the case $a_i \in \NN^{*}$ follows by passing to the limit.
\end{rem}

The computation of the inverse of $M^{\pm}(\dd)$ is based on a factorization of this matrix into six matrices in the case without repetition (see Theorem \ref{thm factorisation 6 matrice sans rep}), and into eight matrices in the case with possible repetition of parameters (see Theorem \ref{thm factorisation 8 matrice avec rep}). These factorizations are stated in Section 7.1. The rest of the chapter consists in proving them, and computing the inverse of each matrix in these factorizations.
\bigskip

In Section 7.2, we establish two preliminary lemmas making explicit the inverses of the matrices $B^\ell$ and $A^i$, and consequently of $D_{A}$ and $D_{B}$. We compute the inverses of the other matrices in the case without repetition (Section 7.3), then in the general case with repetition (Section 7.4). We combine all previous results to provide an explicit formula for the inverse of $M^{\pm}(\dd)$ (Section 7.5). Finally, we complete the proof of Theorem \ref{thm 1‑sommation sans répétition} (Section 7.6).
\bigskip

\section{Factorization property of $M^{\pm}(\dd)$}

The matrix $M^{\pm}(\dd)$, defined in (\ref{MATRICE DA cas sans répétition}) or (\ref{MATRICE DA cas général}), may seem daunting at first sight because of the complexity of its coefficients; yet it factors as a product of six matrices in the case without repetition (see Theorem \ref{thm factorisation 6 matrice sans rep}), and of eight matrices in the case with possible repetition of parameters (see Theorem \ref{thm factorisation 8 matrice avec rep}). Although this decomposition is not immediately obvious, it follows directly from the definitions of the coefficients. It will prove crucial for the explicit inversion of $M^{\pm}(\dd)$ in the following sections and for the computation of the Stokes matrices in the following chapter.
\bigskip

We recall that the rows and columns of all matrices are often numbered starting from $0$.

\begin{thm}[case without repetition of parameters]\,\\ 
Let $ p \leq q \in \NN$. We set $\kappa=q-p+1 \in \NN^{*}$.\\
Let $a_1, \ldots, a_p, b_0=1,~b_{1},\ldots, b_{q} \in \QQ \setminus -\NN $ be such that for all $j \in  [\![1,p]\!]$ and for all $\ell \in  [\![1,q]\!]$,~$a_j-b_{\ell} \notin \ZZ$. We also require that for all $i \neq j \in  [\![1,p]\!]$, $a_i-a_j \notin \ZZ$ and that for all $\ell \neq j \in  [\![0,q]\!]$, $b_{\ell}-b_j \notin \ZZ$.\\
Let $\dd \in \ZZ$ and $\theta_0 \in \RR^{*}$ of sign $\pm$ be such that $|\theta_0|<\frac{\pi}{\kappa}$.\\
Then, in a large sector bisected by $\frac{2\pi}{\kappa} \dd + \theta_0$, the asymptotic expansion matrix $M^{\pm}(\dd)$, defined in (\ref{MATRICE DA cas sans répétition}) from asymptotic expansions of solutions of the hypergeometric differential equation (\ref{operateur T sans rep}) satisfied by $\pFq{p}{q}{a_1, \dots, a_p}{b_{1}, \dots, b_{q}}{-z^{\kappa}}$, admits the following factorization:
\label{thm factorisation 6 matrice sans rep}
\begin{align}
\label{factorisation 6 matrice sans rep}
M^{\pm}(\dd) = D_A ~ D_1 ~ L ~ \tilde{N} ~ D_2 ~ D_B
\end{align}
where:
\begin{align}
D_A&=\begin{pmatrix}
C_{1,0}(\dd)_{\ddots} & 0 & \cdots & 0 \\
0  & C_{p,0}(\dd) & \ddots &  \vdots \\
\vdots  & \ddots & C_0(\dd)_{\ddots} & 0\\
0 & \cdots  & 0 & C_{\kappa-1}(\dd)
\end{pmatrix}, \qquad &&D_1=\begin{pmatrix}
\alpha_1-1 & 0 & \cdots & 0 \\
0 & \ddots & \ddots & \vdots \\
\vdots  & \ddots & \alpha_p-1 & 0\\
0 & \cdots & 0  & -P
\end{pmatrix},\\
L&=\begin{pmatrix}
\text{Diag}(\alpha_i^{-\mu}) & L^{*} \\
0  & I_{\kappa}
\end{pmatrix}, \qquad \qquad
&&\tilde{N}=\begin{pmatrix}
\displaystyle
\left( \frac{1}{\beta_{\ell}-\alpha_i} \right)_{\substack{1 \leq i \leq p\\[1pt] 0 \leq \ell \leq q}} \\[2em]
\displaystyle
\left( \beta_{\ell}^{m} \right)_{\substack{0 \leq m \leq \kappa-1\\[1pt] 0 \leq \ell \leq q}}
\end{pmatrix},\\
D_2&=\begin{pmatrix}
\beta_{0}^{\frac{1}{2}+\mu} & 0 & \cdots & 0 \\
0 & \beta_{1}^{\frac{1}{2}+\mu} & \ddots & \vdots \\
\vdots  & \ddots & \ddots & 0\\
0 & \cdots & 0  & \beta_{q}^{\frac{1}{2}+\mu}
\end{pmatrix} \qquad \qquad \text{and} 
&&D_B=\begin{pmatrix}
\gamma(b_{0},\dd) & 0 & \cdots & 0 \\
0 & \gamma(b_{1},\dd)& \ddots & \vdots \\
\vdots  & \ddots & \ddots & 0\\
0 & \cdots & 0  & \gamma(b_{q},\dd)
\end{pmatrix}
\end{align}
are six matrices of $\mathcal{M}_{q+1}(\CC)$ with $(L)_{i,p+1+m}=(L^{*})_{i,m}=\alpha_i^{-\mu-1-m}$ if $0 \leq m \leq -\mu-1$ and $0$ otherwise; and $P$ the permutation matrix of size $\kappa$ given by $(P)_{m,m'}=\delta_{m',\tau_{m, \kappa}-\mu}$ for any $m,m' \in [\![0,\kappa-1]\!]$. \\
Moreover, $C_{i,0}(\dd)$ is defined in (\ref{def C i r sans rep}), $C_{m}(\dd)$  in (\ref{def C m sans rep}), $\gamma(s,\dd)$ is defined in (\ref{def gamma s d  sans rep}) and $\tau_{m, \kappa}$ is defined in (\ref{cite mu avec tau m K et tau m}) by (see also Notation \ref{notation 1 kappa nu sigma tau m rho m} and (\ref{def delta tau m theta0})):
\begin{align*}
C_{i,0}(\dd)&=  \frac{\prod_{j=1}^{q}\Gamma(b_{j})}{\prod_{j=1}^{p}\Gamma(a_{j})} \frac{\prod_{j=1,j \neq i}^{p}\Gamma(a_j -a_i)}{\prod_{j=1}^{q} \Gamma(b_j -a_i)}\Gamma(a_i) e^{2\ii\pi\dd a_i}\\
C_{m}(\dd)&=  \frac{\prod_{j=1}^{q}\Gamma(b_{j})}{\prod_{j=1}^{p}\Gamma(a_{j})} \frac{(2\pi)^{\frac{1}{2}(p - q)}}{\sqrt{\kappa}}  \delta_{\tau_m}(\theta_0) \sigma^{-\dd\nu} \rho_{\tau_m}^{\nu}\\
\gamma(s,\dd)&=\frac{\prod_{j=0}^{q}\Gamma(1+b_{j}-s)}{\prod_{j=1}^{p}\Gamma(1+a_{j}-s)}  e^{2\ii\pi\dd(1-s)} \frac{\prod_{j=1}^{p}\Gamma(a_{j})}{\prod_{j=0}^{q}\Gamma(b_{j})}\\
\forall i \in [\![1, p]\!],~\alpha_i&=e^{2\ii\pi a_i} \quad \text{ and } \quad \forall \ell \in[\![0, q]\!],~\beta_{\ell}=e^{2\ii\pi b_{\ell}}\\
\text{and}\qquad \mu&=\mu(\kappa, \theta_0)=\min\limits_{0\leq m \leq \kappa-1}\tau_{m, \kappa}~~ \leq ~ 0.
\end{align*}
\end{thm}
\bigskip

\begin{thm}[case with possible repetition of parameters]\! \\
Let $ n \leq p \leq q \in \NN$ and $\rw \leq q \in \NN$. We set $\kappa=q-p+1 \in \NN^{*}$.\\
Let $a_1, \ldots, a_n,~ b_0=1,~ b_{1},\ldots, b_{\rw} \in \QQ \setminus -\NN $, $ m_1, \ldots, m_n, w_0,~ w_1 \ldots, w_{\rw} \in \NN^{*}$ and $j_{0}$ be as in Notation \ref{nota pFa bj0 bw}. We require that for all $j \in  [\![1,n]\!]$ and for all $\ell \in  [\![j_{0},\rw]\!]$,~$a_j-b_{\ell} \notin \ZZ$ ; that for all $i \neq j \in  [\![1,n]\!]$, $a_i-a_j \notin \ZZ$ and that for all $\ell \neq j \in  [\![0,\rw]\!]$, $b_{\ell}-b_j \notin \ZZ$.\\
Let $\dd \in \ZZ$ and $\theta_0 \in \RR^{*}$ of sign $\pm$ be such that $|\theta_0|<\frac{\pi}{\kappa}$.\\
Then, in a large sector bisected by $\frac{2\pi}{\kappa} \dd + \theta_0$, the asymptotic expansion matrix $M^{\pm}(\dd)$, defined in (\ref{MATRICE DA cas général}) from asymptotic expansions of solutions of the hypergeometric differential equation (\ref{def T ed diff}) satisfied by $\pFq{p}{q}{a_1, \dots, a_n}{b_{j_{0}}, \dots, b_{\rw}}{-z^{\kappa}}$, admits the following factorization:
\label{thm factorisation 8 matrice avec rep}
\begin{align}
\label{factorisation 8 matrice avec rep}
M^{\pm}(\dd) = D_A ~ T_1 ~ L ~ S_{\alpha} ~ \hat{N} ~ S_{\beta} ~ T_2 ~ D_B 
\end{align}
where:
\begin{align}
D_A &=\begin{pmatrix}
A^{1}_{\ddots} & 0 & \cdots & 0 \\
0  & A^{n} & \ddots &  \vdots \\
\vdots  & \ddots & C_0(\dd)_{\ddots} & 0\\
0 & \cdots  & 0 & C_{\kappa-1}(\dd)
\end{pmatrix}, \qquad 
&&T_1=\begin{pmatrix}
A_1 & 0 & \cdots & 0 \\
0 & \ddots & \ddots & \vdots \\
\vdots  & \ddots & A_n & 0\\
0 & \cdots & 0  & -P
\end{pmatrix},\\
L&=\begin{pmatrix}
\text{Diag}(\alpha_i^{-\mu}) & L^{*} \\
0  & I_{\kappa}
\end{pmatrix}, \qquad \qquad 
&&S_{\alpha}=\begin{pmatrix}
S_{\alpha_1} & 0 & \cdots & 0 \\
0 & \ddots & \ddots & \vdots \\
\vdots  & \ddots & S_{\alpha_n} & 0\\
0 & \cdots & 0  & I_{\kappa}
\end{pmatrix},\\
\hat{N} &= \left(
\begin{array}{c}
\displaystyle
\left(
\frac{\partial^k}{\partial \beta_{\ell}^k} ~ \frac{\partial^h}{\partial \alpha_i^h}
\frac{1}{\beta_\ell-\alpha_i}
\right)_{(i,h),(\ell,k)}
\\[1em]
\displaystyle
\left(
\frac{\partial^k}{\partial \beta_{\ell}^k}  ~ \beta_\ell^{m}
\right)_{m,(\ell,k)}
\end{array}
\right),\qquad \qquad 
&&S_{\beta} =\begin{pmatrix}
S_{\beta_0} & 0 &  \cdots & 0 \\
0 & S_{\beta_1} &  \ddots & \vdots \\
\vdots  & \ddots & \ddots & 0\\
0 & \cdots & 0  & S_{\beta_w} 
\end{pmatrix},\\
T_2&=\begin{pmatrix}
B_0 & 0 & \cdots & 0 \\
0 & B_1 & \ddots & \vdots \\
\vdots  & \ddots & \ddots & 0\\
0 & \cdots & 0  & B_w
\end{pmatrix} \qquad \qquad \text{and} \quad 
&&D_B=\begin{pmatrix}
B^{0} & 0 & \cdots & 0 \\
0 & B^{1} & \ddots & \vdots \\
\vdots  & \ddots & \ddots & 0\\
0 & \cdots & 0  & B^{\rw}
\end{pmatrix}
\end{align}
are eight matrices of $\mathcal{M}_{q+1}(\CC)$ with $(L)_{(i,h),~p+1+m}=( L_{i}^{*})_{h,m}= (-\mu-1-m)^{h} \alpha_i^{-\mu-1-m}$ if $0 \leq m \leq -\mu-1$ and $0$ otherwise; and $P$ the permutation matrix of size $\kappa$ given by $(P)_{m,m'}=\delta_{m',\tau_{m, \kappa}-\mu}$ for any $m,m' \in [\![0,\kappa-1]\!]$. \\
Moreover, $A^{i} \in \mathcal{M}_{m_i}(\CC)$ is defined in (\ref{def factorisation Ai}), $B^{\ell} \in  \mathcal{M}_{w_{\ell}}(\CC)$ is defined in (\ref{def factorisation Bl}), $C_{i,r+h}(\dd)$ is defined in (\ref{def C i r}), $C_{m}(\dd)$  in (\ref{def C m}), $\gamma(s,\dd)$ is defined in (\ref{def gamma s d  sans rep}), the Stirling numbers $S(h,s)$ and $S(k,r)$ are defined in (\ref{def stirling 2 S(n,k)}) and $\tau_{m, \kappa}$ is defined in (\ref{cite mu avec tau m K et tau m}) by (see Notation \ref{notation 1 kappa nu sigma tau m rho m}, \ref{notation psi et P} and (\ref{def delta tau m theta0})):
\begin{align*}
\forall i \in [\![1, n]\!] \qquad (A^{i})_{r,h} &= \begin{cases}
{r+h \choose h} C_{i,r+h}(\dd) & \text{if } 0 \le r \le m_i-1 \text{ and } 0 \le h \le m_i-1-r,\\[6pt]
0 & \text{if } 0 \le r \le m_i-1 \text{ and } m_i-r \le h \le m_i-1 \end{cases}  \\
\forall \ell \in[\![0, \rw]\!]  \qquad  (B^{\ell})_{k,u} &= \begin{cases} 
{u \choose k} \gamma^{(u-k)}(b_{\ell},\dd) & \text{if } 0 \le k \le u \le w_{\ell}-1,\\[6pt]
0 & \text{if } 0 \le u < k \le w_{\ell}-1
\end{cases} \\
\forall i \in [\![1, n]\!] \qquad  (A_i)_{h,s}&=\begin{cases}
(-1)^h (2i\pi)^{h} \binom{h}{s} (\alpha_i-\delta_{h,s}) & \text{if } 0 \le s \le h \le m_i-1,\\[6pt]
0 & \text{if } 0 \le h<s \le m_i-1
\end{cases} \\
\forall \ell \in[\![0, \rw]\!]  \qquad (B_{\ell})_{r,k}&=\begin{cases}
(2i\pi)^{k} \binom{k}{r} \left(\frac{1}{2}+\mu\right)^{k-r} \beta_{\ell}^{\frac{1}{2}+\mu} & \text{if } 0 \le r \le k \le w_{\ell}-1,\\[6pt]
0 & \text{if } 0 \le k<r \le w_{\ell}-1
\end{cases}  \\
\forall i \in [\![1, n]\!] \qquad (S_{\alpha_i})_{h,s}&=\begin{cases}
S(h,s)\alpha_i^{s} & \text{if } 0 \leq s \leq h \leq m_i-1 ,\\[6pt]
0 & \text{if } 0 \leq  h < s \leq m_i-1
\end{cases}  \\
\forall \ell \in [\![0, \rw]\!]  \qquad  (S_{\beta_{\ell}})_{r,k}&=\begin{cases}
S(k,r) \beta_{\ell}^{r} &  \text{if } 0 \le r \le k \le w_{\ell}-1,\\[6pt]
0 & \text{if } 0 \le k < r  \le w_{\ell}-1
\end{cases}\\
C_{i,r+h}(\dd)&= \frac{\prod_{j=1}^{\rw}\Gamma(b_{j})^{w_{j}}}{\prod_{j=1}^{n}\Gamma(a_{j})^{m_j}} \frac{\prod_{j=1,j \neq i}^{n}\Gamma(a_j -a_i)^{m_j}}{\prod_{j=0}^{\rw} \Gamma(b_j -a_i)^{w_{j}}}\frac{\Gamma(1-a_i)\Gamma(a_i) e^{2\ii\pi\dd a_i}}{(r+h)!(m_i-1-r-h)!} \\
& \quad B_{m_i-1-r-h}(\Psi_{i,0}-2\ii\pi\dd,\Psi_{i,1},\ldots ,\Psi_{i,m_i-r-h-2}) \\
C_{m}(\dd)&=  \frac{\prod_{j=1}^{\rw}\Gamma(b_{j})^{w_{j}}}{\prod_{j=1}^{n}\Gamma(a_{j})^{m_j}} \frac{(2\pi)^{\frac{1}{2}(p - q)}}{\sqrt{\kappa}}  \delta_{\tau_m}(\theta_0) \sigma^{-\dd\nu} \rho_{\tau_m}^{\nu}\\
\gamma(s,\dd)&=\frac{\prod_{j=0}^{q}\Gamma(1+b_{j}-s)}{\prod_{j=1}^{p}\Gamma(1+a_{j}-s)}  e^{2\ii\pi\dd(1-s)} \frac{\prod_{j=1}^{p}\Gamma(a_{j})}{\prod_{j=0}^{q}\Gamma(b_{j})}\\
\gamma^{(u)}(b_\ell,\dd)&= \frac{d^u}{ds^u} \left(\gamma(s,\dd) \right)\big|_{s=b_\ell}\\
\forall i \in [\![1, p]\!],~\alpha_i&=e^{2\ii\pi a_i} \quad \text{ and } \quad \forall \ell \in[\![0, q]\!],~\beta_{\ell}=e^{2\ii\pi b_{\ell}}\\
\text{and} \qquad \mu&=\mu(\kappa, \theta_0)=\min\limits_{0\leq m \leq \kappa-1}\tau_{m, \kappa}~~ \leq ~ 0.
\end{align*}
\end{thm}
\bigskip
\begin{rem}
It would be interesting to find an interpretation of these factorizations.
\end{rem}

The proof of Theorems \ref{thm factorisation 6 matrice sans rep} and \ref{thm factorisation 8 matrice avec rep} begins with the following property.

\begin{prop}
\label{prop factorisation M}
For all $\dd \in \ZZ$, the matrix $M^{\pm}(\dd)$ defined in \eqref{MATRICE DA cas général} admits the following factorization:
\begin{align}
\label{factorisation de M(d) en 3 matrices}
&M^{\pm}(\dd)=D_A N D_B\\
&=\begin{pmatrix}
A^{1}_{\ddots} & 0 & \cdots & 0 \\
0  & A^{n} & \ddots &  \vdots \\
\vdots  & \ddots & C_0(\dd)_{\ddots} & 0\\
0 & \cdots  & 0 & C_{\kappa-1}(\dd)
\end{pmatrix}
\begin{pmatrix}
X_{1}^{0} & X_{1}^{1} & \cdots & X_{1}^{\rw}\\
\vdots  & \vdots  & \vdots  & \vdots  \\
X_{n}^{0} & X_{n}^{1} & \cdots & X_{n}^{\rw}\\
Y^{0} & Y^{1} & \cdots & Y^{\rw}
\end{pmatrix}
\begin{pmatrix}
B^{0} & 0 & \cdots & 0 \\
0 & B^{1} & \ddots & \vdots \\
\vdots  & \ddots & \ddots & 0\\
0 & \cdots & 0  & B^{\rw}
\end{pmatrix}
\nonumber
\end{align}
where these three matrices are square of size $q+1$.
\bigskip

For $i \in[\![1, n]\!]$, the matrices $A^{i}$, of size $m_i$, are upper anti-triangular, defined by:
\begin{align}
\forall r \in [\![0,m_i-1]\!],~\forall h \in [\![0,m_i-1-r]\!],~ (A^{i})_{r,h}= {r+h \choose h} C_{i,r+h}(\dd) \quad \text{and } 0 \text{ elsewhere.}
\label{def factorisation Ai}
\end{align}
The constants $C_{0}(\dd), \cdots, C_{\kappa-1}(\dd)$ are those defined in (\ref{def C m}). For $\ell \in[\![0, \rw]\!]$, the matrices $Y^{\ell}$, of size $\kappa \times w_{\ell}$, are defined by:
\begin{align}
\forall m \in [\![0,\kappa-1]\!],~\forall k \in [\![0,w_{\ell}-1]\!],~ (Y^{\ell})_{m,k}=(\ii\pi (1+2 \tau_{m, \kappa}))^{k} e^{\ii\pi(b_\ell-1)(1+2 \tau_{m, \kappa})}
\label{def factorisation Yl}
\end{align}
For $i \in[\![1, n]\!]$ and $\ell \in[\![0, \rw]\!]$, the matrices $X_{i}^{\ell}$, of size $ m_i \times w_{\ell}$, are defined by:
\begin{align}
\forall h \in [\![0,m_i-1]\!],~\forall k \in [\![0,w_{\ell}-1]\!],~ (X_{i}^{\ell})_{h,k}=\Lambda_{i,h}^{\ell,k}.
\label{def factorisation Xil}
\end{align}
Finally, for $\ell \in[\![0, \rw]\!]$, the matrices $B^{\ell}$, of size $w_{\ell}$, are upper triangular, defined by:
\begin{align}
\forall k \in [\![0,u]\!],~\forall u \in[\![0, w_{\ell}-1]\!],~ (B^{\ell})_{k,u}={u \choose k} \gamma^{(u-k)}(b_{\ell},\dd) \quad \text{and } 0 \text{ elsewhere.}
\label{def factorisation Bl}
\end{align} 
\end{prop}
\begin{dem}
This follows from the matrix product and the definitions (\ref{MATRICE DA cas général}), (\ref{def C i r l u}) and (\ref{def C m l u}).
\end{dem}
\bigskip

\begin{rem} \label{rem DA DB diag sans rep}
In the case without repetition, the matrices $A^{i}$ and $B^{\ell}$ are of size $1\times1$, so the matrices $D_A$ and $D_B$ are diagonal.
\begin{align*}
D_A&=\begin{pmatrix}
C_{1,0}(\dd)_{\ddots} & 0 & \cdots & 0 \\
0  & C_{p,0}(\dd) & \ddots &  \vdots \\
\vdots  & \ddots & C_0(\dd)_{\ddots} & 0\\
0 & \cdots  & 0 & C_{\kappa-1}(\dd)
\end{pmatrix}\quad \text{and} \quad D_B=\begin{pmatrix}
\gamma(b_{0},\dd) & 0 & \cdots & 0 \\
0 & \gamma(b_{1},\dd)& \ddots & \vdots \\
\vdots  & \ddots & \ddots & 0\\
0 & \cdots & 0  & \gamma(b_{q},\dd)
\end{pmatrix}
\end{align*}
Since their diagonal coefficients are non-zero, these two matrices are invertible.
\end{rem}

The proof of Theorem \ref{thm factorisation 6 matrice sans rep} comes to an end with (\ref{factorisation N en 4 matrices sans répétition}) in Section 7.3 and that of Theorem \ref{thm factorisation 8 matrice avec rep} comes to an end with (\ref{factorisation N en 4 matrices avec répétition}) and (\ref{factorisation avec S_alpha et S_beta}) in Section 7.4.

\section{Preliminary lemmas}

The proof of the 1-summation theorem relies on the inversion of the matrix $M^{\pm}(\dd)$, which factorizes, by Property \ref{prop factorisation M}, as $D_A N D_B$. We gather here two lemmas which make explicit the inverses of the matrices $B^\ell$ (upper triangular) and $A^i$ (anti-triangular), and thereby give the inverses of the matrices $D_A$ and $D_B$ (block diagonal) defined in (\ref{factorisation de M(d) en 3 matrices}). As noted in Remark \ref{rem DA DB diag sans rep}, this is straightforward in the case without repetition.
\bigskip

It then remains only to write the matrix $N$ as product and then compute its inverse, what is done in Sections 7.3 and 7.4, in order to obtain explicitly the inverse of the matrix $M^{\pm}(\dd)$ and complete the proofs of Theorems \ref{thm 1‑sommation cas général}, \ref{thm 1‑sommation sans répétition}, \ref{thm factorisation 6 matrice sans rep} and \ref{thm factorisation 8 matrice avec rep}. 
\bigskip

We begin with $B^{\ell}$ because it is less complicated.

\begin{lem}
\label{lem inverse B^l}
For every $\ell \in[\![0, \rw]\!]$, the matrix $B^{\ell}$, defined in Proposition \ref{prop factorisation M}, by $(B^{\ell})_{k,u}={u \choose k} \gamma^{(u-k)}(b_{\ell},\dd)$ for $k \in [\![0,u]\!]$ and $u \in[\![0, w_{\ell}-1]\!]$, and $0$ elsewhere, is invertible and its inverse $(B^{\ell})^{-1}$, upper triangular, is given by:
\begin{align}
\left((B^{\ell})^{-1}\right)_{k,u}:= {u \choose k} \frac{d^{u-k}}{ds^{u-k}} \left(\gamma(s,\dd)^{-1} \right) \big|_{s=b_\ell}
\label{matrice Bl inverse}
\end{align}
with:
\begin{align}
\gamma(s,\dd)&=\frac{\prod_{j=0}^{\rw}\Gamma(1+b_{j}-s)^{w_j}}{\prod_{j=1}^{n}\Gamma(1+a_{j}-s)^{m_j}}  e^{2\ii\pi\dd(1-s)} \frac{\prod_{j=1}^{n}\Gamma(a_{j})^{m_j}}{\prod_{j=0}^{\rw}\Gamma(b_{j})^{w_j}}\label{def gamma s d recopie}
\end{align}
\end{lem}
\begin{dem}
By definition (\ref{def factorisation Bl}), the matrix $B^{\ell}$ is upper triangular. Its diagonal coefficients are $(B^{\ell})_{k,k}=\gamma(b_{\ell},\dd)$, which are non-zero by (\ref{def gamma s d recopie}). Hence the matrix $B^{\ell}$ is invertible. To prove the formula of the inverse, we define the matrix $Y$ by:
\begin{align*}
\left(Y\right)_{k,u}:= \begin{cases}
{u \choose k} \frac{d^{u-k}}{ds^{u-k}} \left(\gamma(s,\dd)^{-1} \right) \big|_{s=b_\ell} & \text{if } 0 \le k \le u,\\[6pt]
0 & \text{otherwise}
\end{cases}
\end{align*} 
and we compute the coefficients of the product of $B^{\ell}$ by $Y$. We have:
\begin{align*}
\left(B^{\ell} Y\right)_{k,u}&=\sum_{i=0}^{w_l-1} (B^{\ell})_{k,i} \left(Y\right)_{i,u}\\
&=\sum_{i=k}^{u} {i \choose k} \gamma^{(i-k)}(b_{\ell},\dd){u \choose i} \frac{d^{u-i}}{ds^{u-i}} \left(\gamma(s,\dd)^{-1} \right) \big|_{s=b_\ell}
\end{align*}
Now, we have:
\begin{align*}
{i \choose k} {u \choose i} = {u \choose k} {u-k \choose i-k}.
\end{align*}
Therefore, by the Leibniz rule, we have:
\begin{align*}
\left(B^{\ell} Y\right)_{k,u}&={u \choose k} \sum_{i=k}^{u} {u-k \choose i-k} \frac{d^{i-k}}{ds^{i-k}} \gamma(s,\dd) \Big|_{s=b_\ell} \frac{d^{u-i}}{ds^{u-i}} \left(\gamma(s,\dd)^{-1} \right) \Big|_{s=b_\ell}\\
&={u \choose k} \sum_{i=0}^{u-k} {u-k \choose i} \frac{d^{i}}{ds^{i}} \gamma(s,\dd) \Big|_{s=b_\ell} \frac{d^{u-k-i}}{ds^{u-k-i}} \left(\gamma(s,\dd)^{-1} \right) \Big|_{s=b_\ell}\\
&={u \choose k} \frac{d^{u-k}}{ds^{u-k}} (1) \hspace{2cm} \text{since  } \gamma(s,\dd)\gamma(s,\dd)^{-1}=1\\
&=\delta_{k=u}.
\end{align*}
Thus, the product $B^{\ell} Y$ is indeed equal to the identity matrix, so that $(B^{\ell})^{-1}=Y$.
\begin{flushright}
$\blacksquare$
\end{flushright}
\end{dem}

Let us move to $A^{i}$. The computation is built on an alternative formula for the coefficients of $A^{i}$.
\begin{lem}
\label{lem inverse A^i}
For every $i \in[\![1, n]\!]$, the matrix $A^{i}$, defined in Proposition \ref{prop factorisation M} by $(A^{i})_{r,h}={r+h \choose h} C_{i,r+h}(\dd)$ for $h \in [\![0,m_i-1-r]\!]$ and $r \in [\![0,m_i-1]\!]$ and $0$ elsewhere, also satisfies, for the same indices $(r,h)$:
\begin{align*}
(A^{i})_{r,h}=\frac{1}{r!h!(m_i-1-h-r)!}\frac{d^{m_i-1-h-r}}{ds^{m_i-1-h-r}} \left(\eta_{i}(s,\dd)\right) \Bigg|_{s=-a_i}
\end{align*} 
with (see (\ref{def C i r}) and Notation \ref{notation psi et P}):
\begin{align}
C_{i,r+h}(\dd)=& \frac{\prod_{j=1}^{\rw}\Gamma(b_{j})^{w_{j}}}{\prod_{j=1}^{n}\Gamma(a_{j})^{m_j}} \frac{\prod_{j=1,j \neq i}^{n}\Gamma(a_j -a_i)^{m_j}}{\prod_{j=0}^{\rw} \Gamma(b_j -a_i)^{w_{j}}}\frac{\Gamma(1-a_i)\Gamma(a_i) e^{2\ii\pi\dd a_i}}{(r+h)!(m_i-1-r-h)!} \nonumber \\
& \quad B_{m_i-1-r-h}(\Psi_{i,0}-2\ii\pi\dd,\Psi_{i,1},\ldots ,\Psi_{i,m_i-r-h-2}) \label{C i r recopie pour lemme A}\\
\text{and } \quad \eta_{i}(s,\dd):=&\frac{\prod_{j=0}^{\rw}\Gamma(b_{j})^{w_j}}{\prod_{j=1}^{n}\Gamma(a_{j})^{m_j}} \frac{\prod_{\substack{j = 1 \\ j \ne i}}^{n}\Gamma(a_j+s)^{m_j}}{\prod_{j=1}^{\rw} \Gamma(b_j+s)^{w_j}}\frac{\Gamma(-s)\Gamma(1+a_i+s)^{m_i}e^{- 2\ii\pi\dd s}}{\Gamma(1+s)^{w_0-1} }.
\label{def eta s d}
\end{align}
Moreover, the matrix $A^{i}$ is invertible and its inverse $(A^{i})^{-1}$, lower anti-triangular, is given for all $h \in \intervv{0,m_i-1}$ and $r \in \intervv{m_i-1-h,m_i-1}$ by:
\begin{align*}
\left((A^{i})^{-1}\right)_{r,h} = \frac{r!h!}{(h+r-m_i+1)!}
\frac{d^{h+r-m_i+1}}{ds^{h+r-m_i+1}}
\left(\eta_{i}(s,\dd)^{-1}\right)\Big|_{s=-a_i}.
\end{align*}
\end{lem}
\begin{dem} 
First, by Notation \ref{notation psi et P}, (\ref{C i r recopie pour lemme A}), (\ref{bell lien derive n ième}) and (\ref{def eta s d}), we have:
\begin{align*}
&(A^{i})_{r,h}={r+h \choose h} \frac{\prod_{j=0}^{\rw}\Gamma(b_{j})^{w_j}}{\prod_{j=1}^{n}\Gamma(a_{j})^{m_j}} \frac{\prod_{j=1,j \neq i}^{n}\Gamma(a_j -a_i)^{m_j}}{\Gamma(b_0 -a_i)^{w_0-1} \prod_{j=1}^{\rw} \Gamma(b_j -a_i)^{w_j}} \\
& \qquad \frac{\Gamma(a_i) e^{2\ii\pi\dd a_i}}{(r+h)!(m_i-1-h-r)!}  B_{m_i-1-h-r}(\Psi_{i,0}-2\ii\pi\dd,\Psi_{i,1},\ldots ,\Psi_{i,m_i-h-r-2})\\
&= \! {r+h \choose h}\frac{1}{(r+h)!(m_i-1-h-r)!}\\
& \quad  \frac{d^{m_i-1-h-r}}{ds^{m_i-1-h-r}} \!\left(\! \frac{\prod_{j=0}^{\rw}\Gamma(b_{j})^{w_j}}{\prod_{j=1}^{n}\Gamma(a_{j})^{m_j}} \frac{\prod_{\substack{j = 1 \\ j \ne i}}^{n}\Gamma(a_j+s)^{m_j}}{\prod_{j=1}^{\rw} \Gamma(b_j+s)^{w_j}}\frac{\Gamma(-s)\Gamma(1+a_i+s)^{m_i}e^{- 2\ii\pi\dd s}}{\Gamma(1+s)^{w_0-1} } \! \right)\!\! \Bigg|_{s=-a_i}\\
&=\frac{1}{r!h!(m_i-1-h-r)!}\frac{d^{m_i-1-h-r}}{ds^{m_i-1-h-r}} \left(\eta_{i}(s,\dd)\right) \Bigg|_{s=-a_i}.
\end{align*} 
The matrix $A^{i}$ is anti-triangular and its anti-diagonal coefficients are $(A^{i})_{r,m_i-1-r} =$ \\ $\frac{1}{r!(m_i-1-r)!} \eta_{i}(-a_i,\dd)$, which are non-zero by (\ref{def eta s d}). Hence the matrix $A^{i}$ is invertible.\\
To prove the formula of the inverse, we define the matrix $Y$ by:
\begin{align*}
\left(Y\right)_{r,h}:= \begin{cases}
\frac{r!h!}{(h+r-m_i+1)!}
\frac{d^{h+r-m_i+1}}{ds^{h+r-m_i+1}}
\left(\eta_{i}(s,\dd)^{-1}\right)\Big|_{s=-a_i} & \text{if } h \in \intervv{0,m_i-1}, r \in \intervv{m_i-1-h,m_i-1}\\[6pt]
0 & \text{otherwise}
\end{cases}
\end{align*} 
and we compute the coefficients of the product $A^{i} Y$. As in the previous lemma, by the Leibniz rule, we have:
\begin{align*}
\left(A^{i} Y\right)_{r,u}&=\sum_{h'=0}^{m_i-1} (A^{i})_{r,h'} \left(Y\right)_{h',u}\\
&=\sum_{h=0}^{m_i-1} (A^{i})_{r,m_i-1-h} \left(Y\right)_{m_i-1-h,u} \quad \text{by letting } h=m_i-1-h'\\
&=\sum_{h=r}^{u} \frac{u!(m_i-1-h)!}{r!(h-r)!(u-h)!(m_i-1-h)!}\frac{d^{h-r}}{ds^{h-r}} \left(\eta_{i}(s,\dd)\right) \Big|_{s=-a_i}
\frac{d^{u-h}}{ds^{u-h}} \left(\eta_{i}(s,\dd)^{-1}\right)\Big|_{s=-a_i}\\
&=\sum_{h=r}^{u} {h \choose r} {u \choose h} \frac{d^{h-r}}{ds^{h-r}} \left(\eta_{i}(s,\dd)\right) \Big|_{s=-a_i}
\frac{d^{u-h}}{ds^{u-h}} \left(\eta_{i}(s,\dd)^{-1}\right)\Big|_{s=-a_i}\\
&={u \choose r} \sum_{h=r}^{u} {u-r \choose h-r} \frac{d^{h-r}}{ds^{h-r}} \left(\eta_{i}(s,\dd)\right) \Big|_{s=-a_i}
\frac{d^{u-h}}{ds^{u-h}} \left(\eta_{i}(s,\dd)^{-1}\right)\Big|_{s=-a_i}\\
&={u \choose r} \sum_{h=0}^{u-r} {u-r \choose h} \frac{d^{h}}{ds^{h}} \left(\eta_{i}(s,\dd)\right) \Big|_{s=-a_i}
\frac{d^{u-r-h}}{ds^{u-r-h}}
\left(\eta_{i}(s,\dd)^{-1}\right)\Big|_{s=-a_i}\\
&={u \choose r} \frac{d^{u-r}}{ds^{u-r}}
\left(1\right) \hspace{2cm} \text{since  } \eta_{i}(s,\dd)\eta_{i}(s,\dd)^{-1}=1\\
&=\delta_{u=r}.
\end{align*}
Thus, the product $A^{i} Y$ is indeed equal to the identity matrix, so that $(A^{i})^{-1}=Y$.

\begin{flushright}
$\blacksquare$
\end{flushright}
\end{dem}

\section{Explicit formula for $N^{-1}$: the case without repetition}

We will prove Theorem \ref{thm factorisation 6 matrice sans rep}, which will be finished after (\ref{factorisation N en 4 matrices sans répétition}), compute the inverse of $N$ for the case without repetition, and deduce $(M^{\pm}(\dd))^{-1}$ from it.
\bigskip

It remains to invert the central matrix $N$ in the factorization (\ref{factorisation de M(d) en 3 matrices}). We begin with the case without repetition $(m_i=1,~ w_{\ell}=1$ for any $i,\ell)$. Since $\tau_{m, \kappa} \in \ZZ$, by (\ref{def factorisation Yl}), (\ref{def factorisation Xil}) and (\ref{def Lambda i k l h}), the matrix $N$ is defined by:
\begin{align}
  \begin{split}
    &\forall i \in [\![1, p]\!],~ \forall \ell \in[\![0, q]\!], \quad  (N)_{i,\ell}=\frac{\sin(\pi a_i)}{\sin(\pi(b_{\ell}-a_i))}=\frac{1}{\sin(\pi b_{\ell})}~\frac{1}{\cot(\pi a_i)-\cot(\pi b_{\ell})}\\
    &\forall m \in [\![0,\kappa-1]\!],~ \forall \ell \in[\![0, q]\!], \quad  (N)_{p+1+m,\ell}=-e^{\ii\pi (2 \tau_{m, \kappa} +1)  b_{\ell}}.
  \end{split}
\label{def N sans répétition}
\end{align} 
\begin{rem}
We note that the matrix $N$ looks like a Cauchy matrix in its first $p$ rows and a Vandermonde matrix in its last $\kappa$ rows. We will therefore follow \cite{cauchyvandsimple1993} (in the case without repetition) and \cite{cauchyvandvavrin1997} (in the case with repetition) to compute $N^{-1}$ explicitly.
\end{rem}
To make the inverse of $N$ explicit, we set:
\begin{align}
\forall i \in [\![1, p]\!],~\alpha_i:=e^{2\ii\pi a_i} \quad \text{ and } \quad \forall \ell \in[\![0, q]\!],~\beta_{\ell}:=e^{2\ii\pi b_{\ell}}. 
\label{def alpha_i beta_l}
\end{align} 
By hypothesis (see Remark \ref{rem hyp a_i pour thm 7}), all the $\alpha_i$ and the $\beta_\ell$ are distinct. In particular, the $\alpha_i$ are different from $\beta_0=1$, and we have:
\begin{align}
\label{coeff de N i l en fct de alpha et beta}
\frac{\sin(\pi a_i)}{\sin(\pi(b_{\ell}-a_i))}&=\frac{e^{\ii\pi a_i}-e^{-\ii\pi a_i}}{e^{\ii\pi (b_{\ell}-a_i)}-e^{-\ii\pi (b_{\ell}-a_i)}}=\beta_{\ell}^{\frac{1}{2}}\frac{\alpha_i-1}{\beta_{\ell}-\alpha_i}\\
\label{coeff de N p+1+m en fct de alpha et beta}
\text{and } \quad  -e^{\ii\pi (2 \tau_{m, \kappa} +1)  b_{\ell}}&=-\beta_{\ell}^{\tau_{m, \kappa}+\frac{1}{2}}.
\end{align}
Furthermore, the integers $\tau_{m, \kappa}$, defined in (\ref{def tau m kappa  sans rep}), belong to $[\![-\kappa,\kappa-1]\!]$ and are consecutive as $m$ varies in $\intervv{0,\kappa-1}$. We note their minimum by:
\begin{align}
\label{def mu min tau m K}
\mu=\mu(\kappa, \theta_0)=\min\limits_{0\leq m \leq \kappa-1}\tau_{m, \kappa}~~ \leq ~ 0.
\end{align}
The integers $\tau_{m, \kappa}-\mu $ as $m$ varies in $\intervv{0,\kappa-1}$ are, up to a permutation, the integers $\intervv{0,\kappa-1}$. Combining (\ref{def N sans répétition}), (\ref{coeff de N i l en fct de alpha et beta}) and (\ref{coeff de N p+1+m en fct de alpha et beta}), we obtain the following factorization:
\begin{align*}
N=D_1 \begin{pmatrix}
\displaystyle
\left( \frac{\beta_{\ell}^{-\mu}}{\beta_{\ell}-\alpha_i} \right)_{\substack{1 \leq i \leq p\\[1pt] 0 \leq \ell \leq q}} \\[2em]
\displaystyle
\left( \beta_{\ell}^{m} \right)_{\substack{0 \leq m \leq \kappa-1\\[1pt] 0 \leq \ell \leq q}}
\end{pmatrix}
D_2
\end{align*}
where:
\begin{align*}
D_1:=\begin{pmatrix}
\alpha_1-1 & 0 & \cdots & 0 \\
0 & \ddots & \ddots & \vdots \\
\vdots  & \ddots & \alpha_p-1 & 0\\
0 & \cdots & 0  & -P
\end{pmatrix} \quad \text{ and } \quad D_2:=\begin{pmatrix}
\beta_{0}^{\frac{1}{2}+\mu} & 0 & \cdots & 0 \\
0 & \beta_{1}^{\frac{1}{2}+\mu} & \ddots & \vdots \\
\vdots  & \ddots & \ddots & 0\\
0 & \cdots & 0  & \beta_{q}^{\frac{1}{2}+\mu}
\end{pmatrix}
\end{align*}
are two matrices of $\mathcal{M}_{q+1}(\qbar)$ with $P$ the permutation matrix of size $\kappa$ sending the rows $\beta_{\ell}^{m}$ to the rows $\beta_{\ell}^{\tau_{m, \kappa}-\mu}$. Explicitly, for any $m,m' \in [\![0,\kappa-1]\!],$ $~(P)_{m,m'}=\delta_{m',\tau_{m, \kappa}-\mu}$.\\
Now, since $-\mu \in \NN$, we note that:
\begin{align}
\frac{\beta_{\ell}^{-\mu}}{\beta_{\ell}-\alpha_i}&=\frac{\beta_{\ell}^{-\mu}-\alpha_i^{-\mu}}{\beta_{\ell}-\alpha_i}+\frac{\alpha_i^{-\mu}}{\beta_{\ell}-\alpha_i}\nonumber\\
&=\frac{\alpha_i^{-\mu}}{\beta_{\ell}-\alpha_i}+\sum_{j=0}^{-\mu-1}\alpha_i^{-\mu-1-j}\beta_{\ell}^{j}.
\label{astuce simplification matrice -mu}
\end{align}
This implies $\begin{pmatrix}
\displaystyle
\left( \frac{\beta_{\ell}^{-\mu}}{\beta_{\ell}-\alpha_i} \right)_{\substack{1 \leq i \leq p\\[1pt] 0 \leq \ell \leq q}} \\[2em]
\displaystyle
\left( \beta_{\ell}^{m} \right)_{\substack{0 \leq m \leq \kappa-1\\[1pt] 0 \leq \ell \leq q}}
\end{pmatrix} = L\tilde{N}$, where:
\begin{align*}
L:=\begin{pmatrix}
\text{Diag}(\alpha_i^{-\mu}) & L^{*} \\
0  & I_{\kappa}
\end{pmatrix} \in \mathcal{M}_{q+1}(\qbar) \quad \text{and} \quad 
\tilde{N}:=\begin{pmatrix}
\displaystyle
\left( \frac{1}{\beta_{\ell}-\alpha_i} \right)_{\substack{1 \leq i \leq p\\[1pt] 0 \leq \ell \leq q}} \\[2em]
\displaystyle
\left( \beta_{\ell}^{m} \right)_{\substack{0 \leq m \leq \kappa-1\\[1pt] 0 \leq \ell \leq q}}
\end{pmatrix} \in \mathcal{M}_{q+1}(\qbar)
\end{align*}
with $(L)_{i,p+1+m}=(L^{*})_{i,m}:=\alpha_i^{-\mu-1-m}$ if $0 \leq m \leq -\mu-1$ and $0$ otherwise. If $\mu=0$, we recover $L=I_{q+1}$. We finally obtain:
\begin{align}
N=D_1 ~ L ~ \tilde{N} ~ D_2.
\label{factorisation N en 4 matrices sans répétition}
\end{align}

Combining (\ref{factorisation de M(d) en 3 matrices}) and (\ref{factorisation N en 4 matrices sans répétition}), we have completed the proof of Theorem \ref{thm factorisation 6 matrice sans rep}.
\bigskip

We have managed to reduce the computation of $N^{-1}$ to the case of a Cauchy-Vandermonde matrix $\tilde{N}$. Indeed, the diagonal matrices $D_1,~D_2$ as well as $L$ are easily inverted:
\begin{align*}
&L^{-1}=\begin{pmatrix}
\text{Diag}(\alpha_i^{\mu}) & * \\
0  & I_{\kappa}
\end{pmatrix}\\
&(L^{-1})_{i,p+1+m}=-\alpha_i^{-1-m} \text{ if } 0 \leq m \leq -\mu-1 ~ \text{and } 0 ~\text{ otherwise}.
\end{align*}
It remains to invert the matrix $\tilde{N}$ which is a Cauchy-Vandermonde matrix. \\
To do this, following \cite{cauchyvandsimple1993}, we denote by $A(X)$ the polynomial $\prod_{i=1}^{p}(X-\alpha_i)$ and by $B(X)$ the polynomial $\prod_{\ell=0}^{q}(X-\beta_\ell)$. Recall that, by hypothesis, $A(X)$ and $B(X)$ have no common root.\\
For $\ell \in[\![0, q]\!]$, we introduce an interpolating rational fraction:
\begin{align}
L_\ell(X):=\frac{B(X)}{(X-\beta_\ell)B'(\beta_\ell)}\frac{A(\beta_\ell)}{A(X)} \in \qbar(X)
\label{def L l X polynôme interpolateur}
\end{align}
which satisfies, for all $r \in[\![0, q]\!]$, $L_\ell(\beta_r)=\delta_{\ell,r}$. We define the polynomial $\sum_{m=0}^{\kappa-1}q_{\ell,m}X^{m} \in \qbar[X]$ (of degree $q-p=\kappa-1$) as the quotient in the Euclidean division of $A(X)L_\ell(X)$ (of degree $q$) by $A(X)$ (of degree $p$). Then we divide by $A(X)$ and decompose into partial fractions the part associated with the remainder of the Euclidean division. This gives another expression for $L_\ell(X)$:
\begin{align}
L_\ell(X)=\sum_{m=0}^{\kappa-1}q_{\ell,m}X^{m}+\sum_{i=1}^{p}\frac{c_{\ell,i}}{X-\alpha_i}\qquad \text{ with}\quad  c_{\ell,i} \in \qbar.
\label{L l X decomposition en élément simple cas sans rep}
\end{align}
Since $L_\ell(\beta_r)=\delta_{\ell,r}$ for any $r, \ell \in[\![0, q]\!]$, and by (\ref{L l X decomposition en élément simple cas sans rep}), $(c_{\ell,i},~q_{\ell,m})_{1 \leq i \leq p,~0 \leq m \leq \kappa-1}$ provide the coefficients of the inverse matrix $\tilde{N}^{-1}$. Indeed, we have:
\begin{align*}
&\forall \ell \in[\![0, q]\!],~\forall i \in [\![1, p]\!], \quad  (\tilde{N}^{-1})_{\ell,i}=c_{\ell,i}\\
&\forall \ell \in[\![0, q]\!],~\forall m \in [\![0,\kappa-1]\!], \quad  (\tilde{N}^{-1})_{\ell,p+1+m}=q_{\ell,m}
\end{align*}
Then, by (\ref{factorisation N en 4 matrices sans répétition}), we have:
\begin{align*}
N^{-1}=D_2^{-1} ~ \tilde{N}^{-1} ~ L^{-1} ~ D_1^{-1}.
\end{align*}
To conclude the computation of $(M^{\pm}(\dd))^{-1}$, it remains only to make the coefficients $c_{\ell,i}$ and $q_{\ell,m}$ explicit.
\begin{align}
c_{\ell,i}=\lim\limits_{x \rightarrow \alpha_i} ((x-\alpha_i)L_\ell(x))=\frac{B(\alpha_i)\,A(\beta_\ell)}
{(\alpha_i-\beta_\ell)\,B'(\beta_\ell)\,A'(\alpha_i)}.
\label{c l i explicitement}
\end{align}
Moreover, the coefficients $q_{\ell,m}$ can be written explicitly in two other ways. On the one hand, using the elementary symmetric functions introduced in (\ref{def ek fct symétrique elementaire}), we have:
\begin{align*}
\frac{B(X)}{X-\beta_\ell}=\prod_{r\neq\ell}(X-\beta_r)=\sum_{s=0}^{q} (-1)^{q-s} e_{q-s}(\hat{\beta_{\ell}})X^{s}
\end{align*}
where $\hat{\beta_{\ell}}=(\beta_0,\cdots,\beta_{\ell-1},\beta_{\ell+1},\cdots,\beta_q)$. We also have, with the complete homogeneous symmetric functions, see (\ref{fct symétrique series génératrices}):
\begin{align*}
\frac{1}{A(X)}=\frac{1}{X^{p}}\prod_{i=1}^{p}\left(1-\frac{\alpha_i}{X}\right)^{-1}=\sum_{k\geq 0} \frac{h_{k}(\alpha_1,\dots,\alpha_p)}{X^{p+k}}.
\end{align*}
We can thus write $L_\ell(X)$ as the sum of a polynomial in $X$ and a formal series in $\frac{1}{X}$. Then $q_{\ell,m}$ is the coefficient of $X^{m}$:
\begin{align}
q_{\ell,m}&=[X^{m}]L_\ell(X)\nonumber\\
&=[X^{m}]\frac{A(\beta_\ell)}{B'(\beta_\ell)}\sum_{s=0}^{q}  \sum_{k\geq 0} (-1)^{q-s} e_{q-s}(\hat{\beta_{\ell}}) h_{k}(\alpha_1,\dots,\alpha_p)X^{s-p-k}\nonumber\\
&= \frac{A(\beta_\ell)}{B'(\beta_\ell)}\sum_{s=p+m}^{q} (-1)^{q-s} e_{q-s}(\hat{\beta_{\ell}}) h_{s-p-m}(\alpha_1,\dots,\alpha_p)\nonumber\\
&= \frac{A(\beta_\ell)}{B'(\beta_\ell)}\sum_{t=0}^{\kappa-1-m} (-1)^{\kappa-1-m-t} e_{\kappa-1-m-t}(\hat{\beta_{\ell}}) h_{t}(\alpha_1,\dots,\alpha_p).
\label{q l m explicitement avec ek hk}
\end{align}

On the other hand, we can obtain another expression of $q_{\ell,m}$, by (\ref{def bell}), using Bell polynomials. Indeed, setting, for all $k \geq 1$:
\begin{align*}
S_{\ell,k}:=\sum_{j=1}^{p} \alpha_j^{k}-\sum_{r=0,r\neq\ell}^{q} 
\beta_r^{k} 
\end{align*} 
we have formally in $\qbar[X][[\frac{1}{X}]]$:
\begin{align}
q_{\ell,m}&=\frac{A(\beta_\ell)}{B'(\beta_\ell)} [X^{m}]\frac{B(X)}{(X-\beta_\ell)A(X)} \nonumber\\
&=\frac{A(\beta_\ell)}{B'(\beta_\ell)} [X^{m}]X^{q-p} \frac{\prod_{r=0,r\neq\ell}^{q}(1-\beta_r/X)}{\prod_{j=1}^{p}(1-\alpha_j/X)} \nonumber\\
&=\frac{A(\beta_\ell)}{B'(\beta_\ell)} [X^{m-\kappa+1}]\exp\left(\sum_{r=0,r\neq\ell}^{q} \ln(1-\beta_r/X) - \sum_{j=1}^{p} \ln(1-\alpha_j/X) \right) \nonumber\\
&=\frac{A(\beta_\ell)}{B'(\beta_\ell)} [X^{m-\kappa+1}]\exp\left(-\sum_{r=0,r\neq\ell}^{q} \sum_{k \geq 1}\frac{\left(\beta_r/X\right)^{k}}{k} + \sum_{j=1}^{p} \sum_{k \geq 1}\frac{\left(\alpha_j/X\right)^{k}}{k} \right) \nonumber\\
&=\frac{A(\beta_\ell)}{B'(\beta_\ell)} [X^{m-\kappa+1}]\exp\left(\sum_{k \geq 1} \frac{(k-1)! S_{\ell,k}}{k!} \frac{1}{X^k} \right) \nonumber\\
&=\frac{A(\beta_\ell)}{B'(\beta_\ell)} [Y^{\kappa-1-m}]\exp\left(\sum_{k \geq 1} \frac{(k-1)! S_{\ell,k}}{k!} Y^k \right) \nonumber\\
&=\frac{A(\beta_\ell)}{B'(\beta_\ell)} \frac{1}{(\kappa-1-m)!} B_{\kappa-1-m}\left(0! S_{\ell,1} ,1! S_{\ell,2} ,\cdots,(\kappa-m-2)! S_{\ell,\kappa-1-m} \right).
\label{q l m explicitement avec bell}
\end{align}
Moreover, knowing that:
\begin{align*}
(P^{-1})_{m,m'} = (P^{\mathsf{T}})_{m,m'} = (P)_{m',m} = \delta_{m,\; \tau_{m'}^{\kappa} - \mu}
\end{align*}
we obtain:
\begin{align}
&\forall \ell \in[\![0, q]\!],~\forall i \in [\![1, p]\!], \quad  ({N}^{-1})_{\ell,i}=\frac{\alpha_i^{\mu}\beta_{\ell}^{-\frac{1}{2}-\mu}}{\alpha_i-1} c_{\ell,i} \nonumber\\
&\forall \ell \in[\![0, q]\!],~\forall m \in [\![0,\kappa-1]\!], \quad  ({N}^{-1})_{\ell,p+1+m}=\beta_{\ell}^{-\frac{1}{2}-\mu} \left( \mathds{1}_{\tau_{m, \kappa}\leq -1} \sum_{i=1}^{p}c_{\ell,i}\alpha_{i}^{\mu-1-\tau_{m, \kappa}}-q_{\ell,\tau_{m, \kappa}-\mu}\right).
\label{N-1 sans répétition avec c l i et q l tau m}
\end{align}
It is possible to write these formulas in trigonometric form. Indeed, by (\ref{def alpha_i beta_l}), we have:
\begin{align*}
\alpha_i-1&=2\ii\alpha_i^{1/2}\sin(\pi a_i)\\
\alpha_j-\alpha_i&=2\ii\alpha_i^{1/2}\alpha_j^{1/2}\sin(\pi (a_{j}-a_i))\\
\beta_{\ell}-\beta_{r}&=2\ii\beta_{r}^{1/2}\beta_{\ell}^{1/2}\sin(\pi (b_{\ell}-b_r))\\
\text{and } \quad \beta_{\ell}-\alpha_i&=2\ii\alpha_i^{1/2}\beta_{\ell}^{1/2}\sin(\pi (b_{\ell}-a_i)).
\end{align*}
This gives:
\begin{align*}
\frac{B(\alpha_i)}{(\alpha_i-\beta_\ell) A'(\alpha_i)}&=\frac{\prod_{r=0,r\neq\ell}^{q}(\alpha_i-\beta_r)}{\prod_{j=1, j\neq i}^{p}(\alpha_i-\alpha_j)}=\frac{\prod_{r=0,r\neq\ell}^{q}2\ii\alpha_i^{1/2}\beta_{r}^{1/2}\sin(\pi (a_i-b_{r}))}{\prod_{j=1, j\neq i}^{p}2\ii\alpha_j^{1/2}\alpha_i^{1/2}\sin(\pi (a_i-a_j))}\\
&=\left(2\ii e^{\ii\pi a_i} \right)^{\kappa} e^{\ii\pi \left(\sum_{r=0,r\neq\ell}^{q} b_r - \sum_{j=1, j\neq i}^{p} a_j \right)} \frac{\prod_{r=0, r\neq \ell}^{q} \sin(\pi (a_i-b_{r}))}{\prod_{j=1, j\neq i}^{p} \sin(\pi (a_i-a_j))}
\end{align*}
and
\begin{align*}
\frac{A(\beta_\ell)}{B'(\beta_\ell)}&=\frac{\prod_{j=1}^{p}( \beta_\ell-\alpha_j)}{\prod_{r=0,r\neq\ell}^{q}(\beta_\ell-\beta_r)}=\frac{\prod_{j=1}^{p}2\ii\alpha_j^{1/2}\beta_{\ell}^{1/2}\sin(\pi (b_{\ell}-a_j))}{\prod_{r=0,r\neq\ell}^{q}2\ii\beta_r^{1/2}\beta_{\ell}^{1/2}\sin(\pi (b_{\ell}-b_r))}\\
&=\left(2\ii e^{\ii\pi b_{\ell}} \right)^{1-\kappa} e^{\ii\pi \left(\sum_{j=1}^{p} a_j -\sum_{r=0,r\neq\ell}^{q} b_r \right)}\frac{\prod_{j=1}^{p} \sin(\pi (b_{\ell}-a_j))}{\prod_{r=0,r\neq\ell}^{q} \sin(\pi (b_{\ell}-b_r))}.
\end{align*}
By (\ref{c l i explicitement}), we obtain:
\begin{align*}
c_{\ell,i}=2\ii e^{\ii\pi a_i (\kappa+1)} e^{\ii\pi b_{\ell} (1-\kappa)}  \frac{\prod_{r=0, r\neq \ell}^{q} \sin(\pi (a_i-b_{r}))}{\prod_{j=1, j\neq i}^{p} \sin(\pi (a_i-a_j))} \frac{\prod_{j=1}^{p} \sin(\pi (b_{\ell}-a_j))}{\prod_{r=0,r\neq\ell}^{q} \sin(\pi (b_{\ell}-b_r))}.
\end{align*}
Then, for all $i \in [\![1, p]\!]$ and for all $\ell \in[\![0, q]\!],$ we finally have:
\begin{align}
({N}^{-1})_{\ell,i}&=\frac{\alpha_i^{\mu}\beta_{\ell}^{-\frac{1}{2}-\mu}}{\alpha_i-1} c_{\ell,i}=\frac{e^{\ii\pi a_i(-1+2\mu)} e^{-\ii\pi b_{\ell}\left(1+2\mu\right)}}{2\ii\sin(\pi a_i)} c_{\ell,i}\nonumber\\
&=\frac{e^{\ii\pi (a_i-b_{\ell})(\kappa+2\mu)}}{\sin(\pi a_i)} \frac{\prod_{r=0, r\neq \ell}^{q} \sin(\pi (a_i-b_{r}))}{\prod_{j=1, j\neq i}^{p} \sin(\pi (a_i-a_j))} \frac{\prod_{j=1}^{p} \sin(\pi (b_{\ell}-a_j))}{\prod_{r=0,r\neq\ell}^{q} \sin(\pi (b_{\ell}-b_r))}. \label{N-1 l i sans répétition}
\end{align}
Moreover, by (\ref{q l m explicitement avec bell}), we have:
\begin{align*}
q_{\ell,m}&= \left(2\ii e^{\ii\pi b_{\ell}} \right)^{1-\kappa} e^{\ii\pi \left(\sum_{j=1}^{p} a_j -\sum_{r=0,r\neq\ell}^{q} b_r \right)}\frac{\prod_{j=1}^{p} \sin(\pi (b_{\ell}-a_j))}{\prod_{r=0,r\neq\ell}^{q} \sin(\pi (b_{\ell}-b_r))}\\
& \frac{1}{(\kappa-1-m)!} B_{\kappa-1-m}\left(0! S_{\ell,1} ,1! S_{\ell,2} ,\cdots,(\kappa-m-2)! S_{\ell,\kappa-1-m} \right)\\
&= \frac{\left(2\ii\right)^{1-\kappa} e^{\ii\pi b_{\ell}(2-\kappa)}}{(\kappa-1-m)!} e^{\ii\pi \left(\sum_{j=1}^{p} a_j -\sum_{r=0}^{q} b_r \right)}\frac{\prod_{j=1}^{p} \sin(\pi (b_{\ell}-a_j))}{\prod_{r=0,r\neq\ell}^{q} \sin(\pi (b_{\ell}-b_r))}\\
&~~ B_{\kappa-1-m}\left(0! S_{\ell,1} ,1! S_{\ell,2} ,\cdots,(\kappa-m-2)! S_{\ell,\kappa-1-m} \right)
\end{align*}
so that, for all $m \in [\![0,\kappa-1]\!]$ and for all $\ell \in[\![0, q]\!]$:
\begin{align}
&({N}^{-1})_{\ell,p+1+m} =~ 2\ii ~ e^{-\ii\pi b_{\ell} (\kappa+2\mu)} \frac{\prod_{j=1}^{p} \sin(\pi (b_{\ell}-a_j))}{\prod_{r=0,r\neq\ell}^{q} \sin(\pi (b_{\ell}-b_r))}   \nonumber\\
&\Bigg(\mathds{1}_{\tau_{m, \kappa}\leq -1}~\sum_{i=1}^{p} e^{\ii\pi a_i (\kappa-1+2\mu-2\tau_{m, \kappa})} \frac{\prod_{r=0, r\neq \ell}^{q} \sin(\pi (a_i-b_{r}))}{\prod_{j=1, j\neq i}^{p} \sin(\pi (a_i-a_j))}-e^{\ii\pi \left(\sum_{j=1}^{p} a_j -\sum_{r=0}^{q} b_r \right)}\label{N-1 l p+1+m sans répétition}\\
&\times \frac{\left(2\ii\right)^{-\kappa} e^{\ii\pi b_{\ell}}}{(\kappa-1-\tau_{m, \kappa}+\mu)!}  B_{\kappa-1-\tau_{m, \kappa}+\mu}\left(0! S_{\ell,1} ,1! S_{\ell,2} ,\cdots,(\kappa-\tau_{m, \kappa}+\mu-2)! S_{\ell,\kappa-1-\tau_{m, \kappa}+\mu} \right)\Bigg).\nonumber
\end{align}

\section{Explicit formula for $N^{-1}$ with possible repetitions}

We will prove Theorem \ref{thm factorisation 8 matrice avec rep}, which will be finished after (\ref{factorisation avec S_alpha et S_beta}), compute the inverse of $N$ for the case with possible repetitions, and deduce $(M^{\pm}(\dd))^{-1}$ from it.
\bigskip

We now adapt the case without repetition to the general case. The strategy is the same, but the Cauchy-Vandermonde matrix $\tilde N$ becomes a confluent one (again denoted $\tilde N$); accordingly, values are replaced by derivatives, and the Euler derivative $D_x = x\frac{d}{d x}$ comes into play. The transition from the Euler derivative to the ordinary derivative is made through the Stirling numbers of the second kind (\ref{def stirling 2 S(n,k)}), which yields a new matrix $\hat{N}$ defined by (\ref{factorisation avec S_alpha et S_beta}) below.
\bigskip

We again let
\begin{align*}
\mu=\mu(\kappa, \theta_0)= \min\limits_{0\leq m \leq \kappa-1}\tau_{m, \kappa}~~ \leq ~ 0.
\end{align*}
The integers $\tau_{m, \kappa}-\mu$ are again, up to a permutation, the integers $\intervv{0,\kappa-1}$.
\bigskip

We make the same change of variable as in (\ref{def alpha_i beta_l}), that is:
\begin{align}
\forall i \in [\![1, n]\!],~\alpha_i=e^{2\ii\pi a_i} \quad \text{ and } \quad \forall \ell \in[\![0, \rw]\!],~\beta_{\ell}=e^{2\ii\pi b_{\ell}}. 
\label{chg variable alpha_i beta_l avec rep}
\end{align}
We again have, by hypothesis (see Remark \ref{rem hyp a_i pour thm 7}), that all the $\alpha_i$ and the $\beta_\ell$ are distinct. In particular, the $\alpha_i$ are different from $\beta_0=1$. We can then rewrite the coefficients of $N$ using the Euler derivative $D_x:=x\frac{d}{d x}$, which satisfies the Leibniz rule: for two functions $f$ and $g$ differentiable as many times as necessary with respect to the variable $x$, by induction and using Pascal's formula, we have:
\begin{align}
D_x^{\,n}(fg) = \sum_{k=0}^{n} \binom{n}{k}\; \bigl(D_x^{\,k}f\bigr)\;\bigl(D_x^{\,n-k}g\bigr).
\label{euler leibniz}
\end{align}
We also have:
\begin{align}
D_{\alpha_i} =\alpha_i\frac{\partial}{\partial\alpha_i} =\frac{1}{2\ii\pi}\frac{\partial}{\partial a_i}, \qquad D_{\beta_\ell}
=\beta_\ell\frac{\partial}{\partial\beta_\ell} =\frac{1}{2\ii\pi}\frac{\partial}{\partial b_\ell}, \label{lien euler et derive ai bl}\\
\text{and} \quad \forall h,k \in\NN,\quad D_{\alpha_i}^{\,h}\bigl(\alpha_i^k\bigr)= k^h\,\alpha_i^k, \qquad D_{\beta_\ell}^{\,h}\bigl(\beta_\ell^k\bigr) = k^h\,\beta_\ell^k \label{euler puissance alpha ou beta}.
\end{align}

Thus, the matrix $N$ is defined in (\ref{factorisation de M(d) en 3 matrices}), (\ref{def factorisation Xil}), (\ref{def factorisation Yl}) and (\ref{def Lambda i k l h}), for all $i \in [\![1, n]\!],~ h \in [\![0, m_i-1]\!],~ \ell \in[\![0, \rw]\!]$ and $k \in[\![0, w_{\ell}-1]\!]$, by:
\begin{align*}
(N)_{(i,h),(\ell,k)}&=(-1)^{h}\frac{\partial^{k}}{\partial b_{\ell}^{k}}\,\frac{\partial^{h}}{\partial a_i^{h}}\left(\frac{\sin(\pi a_i)}{\sin(\pi(b_{\ell}-a_i))}\right)\\
&=(-1)^{h} (2\ii\pi)^{h+k}D_{\beta_{\ell}}^{k} ~ D_{\alpha_i}^{h} ~ \left(\beta_{\ell}^{\frac{1}{2}}\frac{\alpha_i-1}{\beta_{\ell}-\alpha_i}\right) \qquad \qquad  \text{by } (\ref{coeff de N i l en fct de alpha et beta}) ~\text{and } (\ref{lien euler et derive ai bl})\\
&=(-1)^{h} (2\ii\pi)^{h+k}D_{\beta_{\ell}}^{k} ~ \sum_{s=0}^{h} {h \choose s} D_{\alpha_i}^{h-s}(\alpha_i-1)D_{\alpha_i}^{s} ~ \left(\frac{\beta_{\ell}^{\frac{1}{2}}}{\beta_{\ell}-\alpha_i}\right) \qquad &&\text{by } (\ref{euler leibniz})\\
&\hspace{-2cm} =(-1)^{h} (2\ii\pi)^{h+k} \sum_{r=0}^{k} \sum_{s=0}^{h} {k \choose r} {h \choose s} D_{\beta_{\ell}}^{k-r}\left(\beta_{\ell}^{\frac{1}{2}+\mu}\right) D_{\alpha_i}^{h-s}(\alpha_i-1) D_{\beta_{\ell}}^{r} D_{\alpha_i}^{s} \left(\frac{\beta_{\ell}^{-\mu}}{\beta_{\ell}-\alpha_i}\right)\qquad &&\text{by } (\ref{euler leibniz})\\
&\hspace{-2cm}=(-1)^{h} (2\ii\pi)^{h+k} \beta_{\ell}^{\frac{1}{2}+\mu} \sum_{r=0}^{k} \sum_{s=0}^{h} {k \choose r} {h \choose s}\left(\frac{1}{2}+\mu\right)^{k-r} (\alpha_i-\delta_{h,s}) D_{\beta_{\ell}}^{r} D_{\alpha_i}^{s} \left(\frac{\beta_{\ell}^{-\mu}}{\beta_{\ell}-\alpha_i}\right) \qquad &&\text{by } (\ref{euler puissance alpha ou beta})
\end{align*} 
and for all $m \in [\![0,\kappa-1]\!],~ \ell \in[\![0, \rw]\!]$ and $k \in[\![0, w_{\ell}-1]\!]$, by:
\begin{align*} 
(N)_{p+1+m,(\ell,k)}&= -(\ii\pi (1+2 \tau_{m, \kappa}))^{k} e^{\ii\pi b_\ell (1+2 \tau_{m, \kappa})}=-(2\ii\pi)^{k}D_{\beta_{\ell}}^{k}~ \beta_{\ell}^{\frac{1}{2}+\tau_{m, \kappa}} \qquad &&\text{by } (\ref{euler puissance alpha ou beta}) \\
&=-(2\ii\pi)^{k} \sum_{r=0}^{k} {k \choose r} D_{\beta_{\ell}}^{k-r} \left( \beta_{\ell}^{\frac{1}{2}+\mu} \right) ~~ D_{\beta_{\ell}}^{r} \left(\beta_{\ell}^{\tau_{m, \kappa}-\mu}\right)\qquad &&\text{by } (\ref{euler leibniz})\\
&=-(2\ii\pi)^{k}  \beta_{\ell}^{\frac{1}{2}+\mu} \sum_{r=0}^{k} {k \choose r} \left(\frac{1}{2}+\mu\right)^{k-r} D_{\beta_{\ell}}^{r} \left(\beta_{\ell}^{\tau_{m, \kappa}-\mu}\right)\qquad &&\text{by } (\ref{euler puissance alpha ou beta}).
\end{align*} 
We thus obtain the following factorization:\\
\begin{align*}
N=T_1 \begin{pmatrix}
D_{\beta_{\ell}}^{k} D_{\alpha_i}^{h} ~~ \frac{\beta_{\ell}^{-\mu}}{\beta_{\ell}-\alpha_i}\\
\!\\
D_{\beta_{\ell}}^{k} ~ \beta_{\ell}^{m}
\end{pmatrix}_{\substack{(i,h),m\\ (\ell,k)}}
T_2
\end{align*}
with:
\begin{align}
\label{def matrice T1 T2}
T_1:=\begin{pmatrix}
A_1 & 0 & \cdots & 0 \\
0 & \ddots & \ddots & \vdots \\
\vdots  & \ddots & A_n & 0\\
0 & \cdots & 0  & -P
\end{pmatrix}\quad \text{ and } \quad T_2:=\begin{pmatrix}
B_0 & 0 & \cdots & 0 \\
0 & B_1 & \ddots & \vdots \\
\vdots  & \ddots & \ddots & 0\\
0 & \cdots & 0  & B_w
\end{pmatrix}
\end{align}
two lower triangular matrices of $\mathcal{M}_{q+1}(\qbar)$ where $P$ (as in Section 7.3) is the permutation matrix of size $\kappa$ sending the rows $\beta_{\ell}^{m}$ to the rows $\beta_{\ell}^{\tau_{m, \kappa}-\mu}$. Explicitly, for any $m,m' \in [\![0,\kappa-1]\!]$ we have $~(P)_{m,m'}=\delta_{m',\tau_{m, \kappa}-\mu}$. Moreover, for all $i \in [\![1, n]\!]$, the matrix $A_i \in \mathcal{M}_{m_i}(\CC)$ is defined by:
\begin{align*}
(A_i)_{h,s}=\begin{cases}
(-1)^h (2i\pi)^{h} \binom{h}{s} (\alpha_i-\delta_{h,s}) & \text{if } 0 \le s \le h \le m_i-1,\\[6pt]
0 & \text{if } 0 \le h<s \le m_i-1
\end{cases}
\end{align*}
and for all $\ell \in[\![0, \rw]\!]$, the matrix $B_{\ell} \in \mathcal{M}_{w_{\ell}}(\CC)$ is defined by:
\begin{align*}
(B_{\ell})_{r,k}=\begin{cases}
(2i\pi)^{k} \binom{k}{r} \left(\frac{1}{2}+\mu\right)^{k-r} \beta_{\ell}^{\frac{1}{2}+\mu} & \text{if } 0 \le r \le k \le w_{\ell}-1,\\[6pt]
0 & \text{if } 0 \le k<r \le w_{\ell}-1
\end{cases}.
\end{align*}
Now, we have as in Section 7.3 (see Eq.(\ref{astuce simplification matrice -mu})):
\begin{align*}
\frac{\beta_{\ell}^{-\mu}}{\beta_{\ell}-\alpha_i}&=\frac{\beta_{\ell}^{-\mu}-\alpha_i^{-\mu}}{\beta_{\ell}-\alpha_i}+\frac{\alpha_i^{-\mu}}{\beta_{\ell}-\alpha_i}\\
&=\frac{\alpha_i^{-\mu}}{\beta_{\ell}-\alpha_i}+\sum_{j=0}^{-\mu-1}\alpha_i^{-\mu-1-j}\beta_{\ell}^{j}.
\end{align*}
So:
\begin{align*}
&D_{\beta_{\ell}}^{k} D_{\alpha_i}^{h} ~ \left( \frac{\beta_{\ell}^{-\mu}}{\beta_{\ell}-\alpha_i} \right)=\sum_{s=0}^{h} {h \choose s} D_{\alpha_i}^{h-s}(\alpha_i^{-\mu})~ D_{\beta_\ell}^{k}  D_{\alpha_i}^{s} \frac{1}{\beta_\ell-\alpha_i}+\sum_{j=0}^{-\mu-1} D_{\alpha_i}^{h} \alpha_i^{-\mu-1-j} D_{\beta_\ell}^{k} \beta_{\ell}^{j}\\
&=\sum_{s=0}^{h} {h \choose s} (-\mu)^{h-s}\alpha_i^{-\mu} ~~ D_{\beta_\ell}^{k}  D_{\alpha_i}^{s} \frac{1}{\beta_\ell-\alpha_i}+\sum_{j=0}^{-\mu-1} (-\mu-1-j)^{h} \alpha_i^{-\mu-1-j}~~ D_{\beta_\ell}^{k} \beta_{\ell}^{j}.
\end{align*}
We set:
\begin{align*}
L:=\begin{pmatrix}
L_1 & 0 & 0 & L_{1}^{*} \\
0 & \ddots & 0 & \vdots \\
\vdots  & \ddots & L_n &  L_{n}^{*}\\
0 & \cdots & 0  & I_{\kappa}
\end{pmatrix} \in \mathcal{M}_{q+1}(\qbar)\quad \text{and} \quad 
\tilde{N}:=
\left(
\begin{array}{c}
\displaystyle
\left(
D_{\beta_\ell}^{k} ~ D_{\alpha_i}^{h}
\frac{1}{\beta_\ell-\alpha_i}
\right)_{(i,h),(\ell,k)}
\\[1em]
\displaystyle
\left(
D_{\beta_\ell}^{k} ~ \beta_\ell^{m}
\right)_{m,(\ell,k)}
\end{array}
\right) \in \mathcal{M}_{q+1}(\qbar),
\end{align*}
where for all $i \in [\![1, n]\!]$, the matrices $L_i \in \mathcal{M}_{m_i}(\QQ)$ and $L_{i}^{*} \in \mathcal{M}_{m_i, \kappa}(\QQ)$ are defined by:
\begin{align*}
(L_i)_{h,s}&:=\begin{cases}
{h \choose s} (-\mu)^{h-s}\alpha_i^{-\mu} & \text{if } 0 \leq s \leq h \leq m_i-1,\\[6pt]
0 & \text{if } 0 \leq h<s \leq m_i-1
\end{cases}\\
\text{and} \quad (L)_{(i,h),~p+1+m}=( L_{i}^{*})_{h,m}&:=\begin{cases}
(-\mu-1-m)^{h} \alpha_i^{-\mu-1-m} & \text{if } 0 \leq m \leq -\mu-1,\\[6pt]
0 & \text{if } -\mu-1<m
\end{cases}.
\end{align*} 
If $\mu=0$, we recover $L=I_{q+1}$. We finally obtain:
\begin{align}
N=T_1 ~ L ~ \tilde{N} ~ T_2.
\label{factorisation N en 4 matrices avec répétition}
\end{align}
This generalizes the decomposition for the case without repetition (\ref{factorisation N en 4 matrices sans répétition}); however, the matrix $\tilde{N}$ will again be decomposed into a product of three matrices.
\bigskip

We have managed to reduce the computation of $N^{-1}$ to that of the inverse of a confluent Cauchy-Vandermonde matrix $\tilde{N}$. Indeed, the three matrices $T_1,~ T_2$ defined in Eq. (\ref{def matrice T1 T2}) and $L$ are easily inverted:
\begin{align*}
(A^{-1}_i)_{h,s}&=\begin{cases}
(-1)^s (2i\pi)^{-s} \binom{h}{s} D_{\alpha_i}^{h-s}\left(\frac{1}{\alpha_i-1}\right) & \text{if } 0 \le s \le h \le m_i-1,\\[6pt]
0 & \text{if } 0 \le h<s  \le m_i-1
\end{cases}\\
(B^{-1}_{\ell})_{r,k}&=\begin{cases}
(2i\pi)^{-r} \binom{k}{r} \left(-\frac{1}{2}-\mu\right)^{k-r} \beta_{\ell}^{-\frac{1}{2}-\mu} & \text{if } 0 \le r \le k \le w_{\ell}-1,\\[6pt]
0 & \text{if } 0 \le k<r \le w_{\ell}-1
\end{cases}\\
((L_i)^{-1})_{h,s}&=\begin{cases}
{h \choose s} \mu^{h-s}\alpha_i^{\mu} & \text{if } 0 \leq s \leq h \leq m_i-1,\\[6pt]
0 & \text{if } 0 \leq h<s \leq m_i-1
\end{cases}\\
\text{and} \quad (L^{-1})_{(i,h),~p+1+m}&=\begin{cases}
- \alpha_i^{-1-m} \sum_{j=0}^{h} {h \choose j} (-\mu-1-m)^{j} \mu^{h-j}  & \text{if } 0 \leq m \leq -\mu-1 \leq \kappa-1,\\[6pt]
0 & \text{if } -\mu-1<m
\end{cases}.
\end{align*}
It remains to invert the matrix $\tilde{N}$. This is precisely a confluent Cauchy-Vandermonde matrix, but with Euler derivatives. It is closely related to classical confluent Cauchy-Vandermonde matrices \cite{cauchyvandvavrin1997} thanks to the following relation, using the Stirling numbers of the second kind (see Section \ref{section nombre Stirling} and \cite[Eq. (1.3)]{refEulerStirling}):
\begin{align*}
& D_x^k = \left(x\frac{d}{d x}\right)^{k}= \sum_{r=0}^{k} S(k,r)\, x^r \frac{d^r}{d x^r}.
\end{align*}
Indeed it yields:
\begin{align*}
D_{\beta_{\ell}}^k D_\alpha^h \left(\frac{1}{\beta_{\ell}-\alpha_i} \right) = \sum_{r=0}^{k}\sum_{s=0}^{h}
S(k,r)\, S(h,s)\, \beta_{\ell}^r \alpha_i^s\, \frac{d^r}{d \beta_{\ell}^r}  \frac{d^s}{d \alpha_i^s} \left(\frac{1}{\beta_{\ell}-\alpha_i}\right).
\end{align*}
Thus, we have the following factorization:
\begin{align}
\tilde{N}&=S_{\alpha}\hat{N}S_{\beta} \label{factorisation avec S_alpha et S_beta}\\
&=\begin{pmatrix}
S_{\alpha_1} & 0 & \cdots & 0 \\
0 & \ddots & \ddots & \vdots \\
\vdots  & \ddots & S_{\alpha_n} & 0\\
0 & \cdots & 0  & I_{\kappa}
\end{pmatrix} \left(
\begin{array}{c}
\displaystyle
\left(
\frac{\partial^k}{\partial \beta_{\ell}^k} ~ \frac{\partial^h}{\partial \alpha_i^h}
\frac{1}{\beta_\ell-\alpha_i}
\right)_{(i,h),(\ell,k)}
\\[1em]
\displaystyle
\left(
\frac{\partial^k}{\partial \beta_{\ell}^k}  ~ \beta_\ell^{m}
\right)_{m,(\ell,k)}
\end{array}
\right) \begin{pmatrix}
S_{\beta_0} & 0 &  \cdots & 0 \\
0 & S_{\beta_1} &  \ddots & \vdots \\
\vdots  & \ddots & \ddots & 0\\
0 & \cdots & 0  & S_{\beta_w} 
\end{pmatrix} \nonumber
\end{align}
where, for all $i \in [\![1, n]\!]$, the matrix $S_{\alpha_i} \in \mathcal{M}_{m_i}(\qbar)$ is defined by:
\begin{align*}
(S_{\alpha_i})_{h,s}&:=\begin{cases}
S(h,s)\alpha_i^{s} & \text{if } 0 \leq s \leq h \leq m_i-1 ,\\[6pt]
0 & \text{if } 0 \leq  h < s \leq m_i-1
\end{cases}
\end{align*}
and for all $\ell \in [\![0, \rw]\!]$, the matrix $S_{\beta_{\ell}} \in \mathcal{M}_{w_{\ell}}(\qbar)$ is defined by:
\begin{align*}
(S_{\beta_{\ell}})_{r,k}=\begin{cases}
S(k,r) \beta_{\ell}^{r} &  \text{if } 0 \le r \le k \le w_{\ell}-1,\\[6pt]
0 & \text{if } 0 \le k < r  \le w_{\ell}-1
\end{cases}.
\end{align*}

Combining (\ref{factorisation de M(d) en 3 matrices}), (\ref{factorisation N en 4 matrices avec répétition}) and (\ref{factorisation avec S_alpha et S_beta}), we have completed the proof of Theorem \ref{thm factorisation 8 matrice avec rep}.
\bigskip

These matrices $S_{\alpha_i}$ and $S_{\beta_{\ell}}$ are invertible. Indeed, by (\ref{relation nombre de Stirling 1er et 2eme}), using the Stirling numbers of the first kind, we have, for all $i \in [\![1, n]\!]$:
\begin{align*}
(S^{-1}_{\alpha_i})_{h,s}&:=\begin{cases}
s(h,s)\alpha_i^{-h} & \text{if } 0 \leq s \leq h \leq m_i -1,\\[6pt]
0 & \text{if } 0 \leq h<s \leq m_i -1
\end{cases}
\end{align*}
and for all $\ell \in [\![0, \rw]\!]$:
\begin{align*}
(S^{-1}_{\beta_{\ell}})_{r,k}=\begin{cases}
s(k,r) \beta_{\ell}^{-k} &  \text{if } 0 \le r \le k \le w_{\ell}-1,\\[6pt]
0 & \text{if } 0 \le k<r \le w_{\ell}-1
\end{cases}.
\end{align*}
Thus, it remains to invert the central matrix of the last factorization, $\hat{N}$, that is, a confluent Cauchy-Vandermonde matrix with respect to the usual derivation. To do this, following \cite{cauchyvandvavrin1997}, we denote by $A(X)$ the polynomial $\prod_{i=1}^{n}(X-\alpha_i)^{m_i}$ and by $B(X)$ the polynomial $\prod_{\ell=0}^{\rw}(X-\beta_\ell)^{w_{\ell}}$. Recall that, by hypothesis, $A(X)$ and $B(X)$ have no common root. We have $\deg(A)=p$ and $\deg(B)=q+1$.
\bigskip

For $\ell \in[\![0, \rw]\!]$ and $ k \in[\![0, w_{\ell}-1]\!]$, we introduce an interpolating rational fraction:
\begin{align}
L_{\ell,k}(X):=\frac{B(X)}{k!(X-\beta_\ell)^{w_\ell-k}A(X)}
\sum_{s=0}^{w_\ell-1-k}\frac{1}{s!}\frac{d^{s}}{dt^{s}}\left(\frac{(t-\beta_\ell)^{w_\ell}}{B(t)}A(t)\right)_{\!t=\beta_\ell}
(X-\beta_\ell)^{s}
\label{def L l k X polynôme interpolateur}
\end{align}
which satisfies \cite[Prop. 2, p.207]{hermiteref}, for all $r \in[\![0, \rw]\!]$ and all $j \in[\![0, w_r-1]\!]$, $L^{(j)}_{\ell,k}(\beta_r)=\delta_{\ell,r}\delta_{k,j}$. We define the polynomial $\sum_{m=0}^{\kappa-1}q_{\ell,k,m}X^{m}$ (of degree $q-p=\kappa-1$) as the quotient in the Euclidean division of $A(X)L_{\ell,k}(X)$ (of degree $q$) by $A(X)$ (of degree $p$). Then we divide by $A(X)$ and decompose into partial fractions the part associated with the remainder of the Euclidean division. This gives another expression for $L_{\ell,k}(X)$:
\begin{align}
L_{\ell,k}(X)&=\sum_{m=0}^{\kappa-1}q_{\ell,k,m}X^{m}+\sum_{i=1}^{n}\sum_{h=0}^{m_i-1}\frac{c_{\ell,k,i,h} h!}{(X-\alpha_i)^{h+1}}\nonumber\\
&=\sum_{m=0}^{\kappa-1}q_{\ell,k,m}X^{m}+\sum_{i=1}^{n}\sum_{h=0}^{m_i-1}c_{\ell,k,i,h}~\frac{\partial^h}{\partial \alpha_i^h}\frac{1}{X-\alpha_i}.
\label{L l X decomposition en élément simple}
\end{align}
Since $L^{(j)}_{\ell,k}(\beta_r)=\delta_{\ell,r}\delta_{k,j}$ for any $r, \ell \in[\![0, \rw]\!]$ and any $j \in[\![0, w_r-1]\!]$, and by (\ref{L l X decomposition en élément simple}), $(c_{\ell,k,i,h},~q_{\ell,k,m})$ provide the coefficients of the inverse matrix $\hat{N}^{-1}$. Indeed, we have:
\begin{align*}
\forall i \in [\![1, n]\!],~\forall h \in [\![0, m_i-1]\!],~ \forall \ell \in[\![0, \rw]\!],~\forall k \in[\![0, w_{\ell}-1]\!], \quad  (\hat{N}^{-1})_{(\ell,k),(i,h)}&=c_{\ell,k,i,h}\\
\forall m \in [\![0,\kappa-1]\!],~ \forall \ell \in[\![0, \rw]\!],~\forall k \in[\![0, w_{\ell}-1]\!], \quad  (\hat{N}^{-1})_{(\ell,k),p+1+m}&=q_{\ell,k,m}.
\end{align*}
Then, by (\ref{factorisation N en 4 matrices avec répétition}) and (\ref{factorisation avec S_alpha et S_beta}), we have:
\begin{align*}
N^{-1}=T_2^{-1} ~S^{-1}_{\beta}~ \hat{N}^{-1} ~S^{-1}_{\alpha}~ L^{-1} ~ T_1^{-1}.
\end{align*}
Let us make this formula as explicit as possible. We have:
\begin{align}
c_{\ell,k,i,h} &= \frac{1}{h!(m_i-1-h)!}\lim_{x \to \alpha_i} \frac{d^{m_i-1-h}}{dx^{m_i-1-h}} \left( (x - \alpha_i)^{m_i} L_{\ell,k}(x) \right) \nonumber \\
&=  \frac{1}{h!k!(m_i-1-h)!} \sum_{s=0}^{w_\ell - 1 - k} \frac{1}{s!} \frac{d^s}{dt^s} \left( \frac{(t - \beta_\ell)^{w_\ell}}{B(t)} A(t) \right)_{t = \beta_\ell} \nonumber \\
&\qquad \times \frac{d^{m_i-1-h}}{dx^{m_i-1-h}} \left( \frac{B(x) (x - \alpha_i)^{m_i}}{A(x) (x - \beta_\ell)^{w_\ell-k-s} } \right)_{x = \alpha_i}.
\label{c l k i h explicitement}
\end{align}

We therefore obtain the coefficients of the matrix $N^{-1}$, in an explicit and effective way, by making a matrix product of these six matrices. In the following, we denote, for all $i \in [\![1, n]\!],~ h \in [\![0, m_i-1]\!],~ \ell \in[\![0, \rw]\!],~ k \in[\![0, w_{\ell}-1]\!]$ and $m \in [\![0,\kappa-1]\!]$:
\begin{align}
n^{-1}_{\ell,k,i,h}:=({N}^{-1})_{(\ell,k),(i,h)} \qquad \text{and} \qquad n^{-1}_{\ell,k,m}:=({N}^{-1})_{(\ell,k),p+1+m}.
\label{N-1 avec répétition}
\end{align}

\section{End of the proof of Theorem \ref{thm 1‑sommation cas général}}
We now gather the previous results in order to make
Theorem~\ref{thm 1‑sommation cas général} fully constructive. Thanks to the factorization of $M^{\pm}(\dd)$ and to the explicit inverses of $D_A$, $N$ and $D_B$, we obtain an explicit formula for the coefficients of $(M^{\pm}(\dd))^{-1}$.
\bigskip

$\bullet$ In the case without repetition, using Remark \ref{rem DA DB diag sans rep}, (\ref{N-1 l i sans répétition}) and (\ref{N-1 l p+1+m sans répétition}), we obtain a simplified explicit formula for the inverse of the matrix $M^{\pm}(\dd)$. Indeed, for all $i \in [\![1, p]\!]$ and for all $\ell \in[\![0, q]\!]$, we have:
\begin{align}
\left((M^{\pm}(\dd))^{-1}\right)_{\ell,i}=\frac{e^{\ii\pi (a_i-b_{\ell})(\kappa+2\mu)}}{\gamma(b_\ell,\dd) \eta_{i}(-a_i,\dd)  \sin(\pi a_i)} \frac{\prod_{r=0, r\neq \ell}^{q} \sin(\pi (a_i-b_{r}))}{\prod_{j=1, j\neq i}^{p} \sin(\pi (a_i-a_j))} \frac{\prod_{j=1}^{p} \sin(\pi (b_{\ell}-a_j))}{\prod_{r=0,r\neq\ell}^{q} \sin(\pi (b_{\ell}-b_r))} \label{def inv M coeff i sans rep}
\end{align}
and for all $m \in [\![0,\kappa-1]\!]$ and for all $\ell \in[\![0, q]\!],$ we have:
\begin{align}
&\left((M^{\pm}(\dd))^{-1}\right)_{\ell,p+1+m} =~ \frac{2\ii ~ e^{-\ii\pi b_{\ell} (\kappa+2\mu)}}{\gamma(b_\ell,\dd) C_m(\dd)}  \frac{\prod_{j=1}^{p} \sin(\pi (b_{\ell}-a_j))}{\prod_{r=0,r\neq\ell}^{q} \sin(\pi (b_{\ell}-b_r))}   \nonumber\\
&\Bigg(\mathds{1}_{\tau_{m, \kappa}\leq -1}~\sum_{i=1}^{p} e^{\ii\pi a_i (\kappa-1+2\mu-2\tau_{m, \kappa})} \frac{\prod_{r=0, r\neq \ell}^{q} \sin(\pi (a_i-b_{r}))}{\prod_{j=1, j\neq i}^{p} \sin(\pi (a_i-a_j))}-e^{\ii\pi \left(\sum_{j=1}^{p} a_j -\sum_{r=0}^{q} b_r \right)} \label{def inv M coeff p+1+m sans rep}\\
&\times \frac{\left(2\ii\right)^{-\kappa} e^{\ii\pi b_{\ell}}}{(\kappa-1-\tau_{m, \kappa}+\mu)!}  B_{\kappa-1-\tau_{m, \kappa}+\mu}\left(0! S_{\ell,1} ,1! S_{\ell,2} ,\cdots,(\kappa-\tau_{m, \kappa}+\mu-2)! S_{\ell,\kappa-1-\tau_{m, \kappa}+\mu} \right)\Bigg). \nonumber
\end{align}

Formulas (\ref{def inv M coeff i sans rep}) and (\ref{def inv M coeff p+1+m sans rep}) will allow us to prove Theorem \ref{thm 1‑sommation sans répétition} (see §7.6 below).
\bigskip

$\bullet$ In the general case, using Property \ref{prop factorisation M}, Lemmas \ref{lem inverse B^l} and \ref{lem inverse A^i}, and (\ref{N-1 avec répétition}), we have, for all $i \in [\![1, n]\!],~ h \in [\![0, m_i-1]\!],~ \ell \in[\![0, \rw]\!]$ and $k \in[\![0, w_{\ell}-1]\!]$:
\begin{align}
&\left((M^{\pm}(\dd))^{-1}\right)_{(\ell,k),(i,h)}=\sum_{u=k}^{w_{\ell}-1} ((B^{\ell})^{-1})_{k,u} \sum_{r=m_i-1-h}^{m_i-1} (N^{-1})_{(\ell,u),(i,r)}((A^{i})^{-1})_{r,h} \nonumber\\
&=\sum_{u=k}^{w_{\ell}-1} \sum_{r=m_i-1-h}^{m_i-1} {u \choose k} \frac{d^{u-k}}{ds^{u-k}} \left(\gamma(s,\dd)^{-1} \right) \big|_{s=b_\ell} \frac{n^{-1}_{\ell,u,i,r} ~ r!h!}{(h+r-m_i+1)!}
\frac{d^{h+r-m_i+1}}{ds^{h+r-m_i+1}}
\left(\eta_{i}(s,\dd)^{-1}\right)\Big|_{s=-a_i} \label{def inv M coeff i}
\end{align}
and for all $m \in [\![0,\kappa-1]\!],~ \ell \in[\![0, \rw]\!]$ and $k \in[\![0, w_{\ell}-1]\!]$:
\begin{align}
&\left((M^{\pm}(\dd))^{-1}\right)_{(\ell,k),p+1+m}=\sum_{u=k}^{w_{\ell}-1} ((B^{\ell})^{-1})_{k,u} ({N}^{-1})_{(\ell,u),p+1+m} C_{m}(\dd)^{-1} \nonumber\\
&=\sum_{u=k}^{w_{\ell}-1} {u \choose k} \frac{d^{u-k}}{ds^{u-k}} \left(\gamma(s,\dd)^{-1} \right) \big|_{s=b_\ell} n^{-1}_{\ell,u,m} \frac{\prod_{j=1}^{n}\Gamma(a_{j})^{m_j}}{\prod_{j=0}^{\rw}\Gamma(b_{j})^{w_{j}}} \frac{\sqrt{\kappa}}{(2\pi)^{\frac{1}{2}(p - q)}} \frac{1}{\delta_{\tau_m}(\theta_0) \sigma^{-\dd\nu} \rho_{\tau_m}^{\nu}}~ . \label{def inv M coeff p+1+m}
\end{align}
Substituting these formulas into Theorem \ref{thm 1‑sommation cas général}, we obtain explicit expressions for the 1-summation of each function $H_{i,h}$ and $H_m$ as a linear combination of the solutions $V^{\ell,\w}$.
\bigskip

Recall that the coefficients $n^{-1}_{\ell,k,i,h}$ and $n^{-1}_{\ell,k,m}$ of $N^{-1}$ (see (\ref{N-1 avec répétition})) can be computed easily since $N^{-1}$ is the product of six explicit matrices computed in Section 7.4.

\section{Proof of Theorem \ref{thm 1‑sommation sans répétition} (Borel-Laplace summation)}

Let $ p \leq q \in \NN$. We set $\kappa=q-p+1 \in \NN^{*}$.\\
Let $a_1, \ldots, a_p, b_{1},\ldots, b_{q} \in \QQ \setminus -\NN $ be such that for all $i \in  [\![1,p]\!]$ and for all $j \in  [\![1,q]\!]$,~$a_i-b_j \notin \ZZ$, for all $i \neq j \in  [\![1,p]\!]$, $a_i-a_j \notin \ZZ$ and for all $i \neq j \in  [\![1,q]\!]$, $b_i-b_j \notin \ZZ$. \\
Let $\dd \in \ZZ$ and $\theta_0 \in \RR^{*}$ be such that $|\theta_0|<\frac{\pi}{\kappa}$.
By (\ref{def H i r}), we have:
\begin{align*}
H_{1,0}(z)=z^{-\kappa a_1} \pFq{q+1}{p-1}{(1+a_1-b_j)_{0 \leq j \leq q}}{(1+a_1-a_j)_{2 \leq j \leq p}}{-\left(\frac{-1}{z}\right)^{\kappa}}.
\end{align*} 
We apply Theorem \ref{thm 1‑sommation cas général} to $H_{1,0}(z)$. By (\ref{def inv M coeff i sans rep}), we obtain:
\begin{align}
H_{1,0}(z) & \overset{1}{=} \sum_{\ell=0}^{q} \frac{e^{\ii\pi (a_1-b_{\ell})(\kappa+2\mu)}}{\gamma(b_\ell,\dd) \eta_{1}(-a_1,\dd)  \sin(\pi a_1)} \frac{\prod_{r=0, r\neq \ell}^{q} \sin(\pi (a_1-b_{r}))}{\prod_{j=2}^{p} \sin(\pi (a_1-a_j))} \nonumber\\
&  \frac{\prod_{j=1}^{p} \sin(\pi (b_{\ell}-a_j))}{\prod_{r=0,r\neq\ell}^{q} \sin(\pi (b_{\ell}-b_r))}  z^{\kappa(1-b_{\ell})}\pFq{p}{q}{(1+a_j-b_{\ell})_{1 \leq j \leq p}}{(1+b_j-b_{\ell})_{0 \leq j \leq q,~j\neq\ell}}{-z^{\kappa}}.
\label{H10 pour preuve 1sum}
\end{align}
Let us make the following change of variables:
\begin{align*}
b_0 &\to b_0\\
a_1 &\to a_1\\
\forall j \in [\![2,p]\!],\quad  a_j &\to 1+a_1-a_j \\
\forall j \in [\![1,q]\!],\quad b_j &\to 1+a_1-b_j.
\end{align*}
Since $\gamma(1,\dd) =1$, by taking the $\ell=0$ term out of the sum, Eq. (\ref{H10 pour preuve 1sum}) becomes:
\begin{align*}
&\pFq{q+1}{p-1}{a_1,(b_j)_{1 \leq j \leq q}}{(a_j)_{2 \leq j \leq p}}{-\left(\frac{-1}{z}\right)^{\kappa}}
\overset{1}{=} z^{\kappa a_1} \frac{e^{\ii\pi (a_1-1)(\kappa+2\mu)}}{\eta'_{1}(\dd)  \sin(\pi a_1)} \frac{\prod_{r=1}^{q} \sin(\pi (b_{r}-1))}{\prod_{j=2}^{p} \sin(\pi (a_j-1))} \\
&  \frac{\sin(\pi (1-a_1))\prod_{j=2}^{p} \sin(\pi (a_j-a_1))}{\prod_{r=1}^{q} \sin(\pi (b_r-a_1))} \pFq{p}{q}{a_1,(1+a_1-a_j)_{2 \leq j \leq p}}{(1+a_1-b_j)_{1 \leq j \leq q}}{-z^{\kappa}}\\
&+z^{\kappa a_1} \sum_{\ell=1}^{q} \frac{e^{\ii\pi (b_{\ell}-1)(\kappa+2\mu)}}{\gamma'_{\ell}(\dd) \eta'_{1}(\dd)  \sin(\pi a_1)} \frac{\sin(\pi (1-b_{\ell}))\sin(\pi (a_1-1))\prod_{r=1, r\neq \ell}^{q} \sin(\pi (b_{r}-1))}{\sin(\pi (a_1-b_{\ell}))\prod_{j=2}^{p} \sin(\pi (a_j-1))} \\
& \qquad  \frac{\prod_{j=2}^{p} \sin(\pi (a_j-b_{\ell}))}{\prod_{r=1,r\neq\ell}^{q} \sin(\pi (b_r-b_{\ell}))} z^{\kappa(b_{\ell}-a_1)}\pFq{p}{q}{b_{\ell},(1+b_{\ell}-a_j)_{2 \leq j \leq p}}{1+b_{\ell}-a_1,(1+b_{\ell}-b_j)_{1 \leq j \leq q,~j\neq\ell}}{-z^{\kappa}}
\end{align*}
with, by (\ref{def gamma s d}) and (\ref{def eta s d}):
\begin{align*}
\gamma'_{\ell}(\dd) &:=\frac{\Gamma(1-a_1+b_{\ell})\prod_{j=1}^{q}\Gamma(1-b_{j}+b_{\ell})}{\Gamma(b_{\ell})\prod_{j=2}^{p}\Gamma(1-a_{j}+b_{\ell})}  e^{2\ii\pi\dd(b_{\ell}-a_1)} \frac{\Gamma(a_1)\prod_{j=2}^{p}\Gamma(1+a_1-a_{j})}{\prod_{j=1}^{q}\Gamma(1+a_1-b_{j})}\\
\text{and} \quad \eta'_{1}(\dd) &:=\frac{\prod_{j=1}^{q}\Gamma(1+a_1-b_{j})}{\prod_{j=2}^{p}\Gamma(1+a_1-a_{j})} \frac{\prod_{j=2}^{p}\Gamma(1-a_j)}{\prod_{j=1}^{q} \Gamma(1-b_j)}e^{ 2\ii\pi\dd a_1}.
\end{align*}
Accordingly,
\begin{align*}
\gamma'_{\ell}(\dd) \eta'_{1}(\dd) =\frac{\Gamma(a_1)\Gamma(1-a_1+b_{\ell})\prod_{j=1}^{q}\Gamma(1-b_{j}+b_{\ell})}{\Gamma(b_{\ell})\prod_{j=2}^{p}\Gamma(1-a_{j}+b_{\ell})}  \frac{\prod_{j=2}^{p}\Gamma(1-a_j)}{\prod_{j=1}^{q} \Gamma(1-b_j)}e^{2\ii\pi\dd b_{\ell}}
\end{align*}
and the previous expression simplifies to:
\begin{align*}
&\pFq{q+1}{p-1}{a_1,(b_j)_{1 \leq j \leq q}}{(a_j)_{2 \leq j \leq p}}{-\left(\frac{-1}{z}\right)^{\kappa}} \overset{1}{=} z^{\kappa a_1} (-1)^{\kappa} e^{\ii\pi (a_1-1)(\kappa+2\mu)}e^{- 2\ii\pi\dd a_1} \frac{\prod_{j=1}^{q} \Gamma(1-b_j)}{\prod_{j=2}^{p}\Gamma(1-a_j)} \\
&\frac{\prod_{j=2}^{p}\Gamma(1+a_1-a_{j})}{\prod_{j=1}^{q}\Gamma(1+a_1-b_{j})} \frac{\prod_{r=1}^{q} \sin(\pi b_{r})}{\prod_{j=2}^{p} \sin(\pi a_j)} \frac{\prod_{j=2}^{p} \sin(\pi (a_j-a_1))}{\prod_{r=1}^{q} \sin(\pi (b_r-a_1))} \\
& \pFq{p}{q}{a_1,(1+a_1-a_j)_{2 \leq j \leq p}}{(1+a_1-b_j)_{1 \leq j \leq q}}{-z^{\kappa}}+\sum_{\ell=1}^{q} (-1)^{\kappa} e^{\ii\pi (b_{\ell}-1)(\kappa+2\mu)}e^{-2\ii\pi\dd b_{\ell}} \\
& \frac{\Gamma(b_{\ell})\prod_{j=2}^{p}\Gamma(1-a_{j}+b_{\ell})}{\Gamma(a_1)\Gamma(1-a_1+b_{\ell})\prod_{j=1}^{q}\Gamma(1-b_{j}+b_{\ell})}  \frac{\sin(\pi b_{\ell})}{\sin(\pi (a_1-b_{\ell}))} \frac{\prod_{j=1}^{q} \Gamma(1-b_j)}{\prod_{j=2}^{p}\Gamma(1-a_j)}\frac{\prod_{r=1, r\neq \ell}^{q} \sin(\pi b_{r})}{\prod_{j=2}^{p} \sin(\pi a_j)} \\
&  \frac{\prod_{j=2}^{p} \sin(\pi (a_j-b_{\ell}))}{ \prod_{r=1,r\neq\ell}^{q} \sin(\pi (b_r-b_{\ell}))} z^{\kappa b_{\ell}}\pFq{p}{q}{b_{\ell},(1+b_{\ell}-a_j)_{2 \leq j \leq p}}{1+b_{\ell}-a_1,(1+b_{\ell}-b_j)_{1 \leq j \leq q,~j\neq\ell}}{-z^{\kappa}}.
\end{align*}
Then, by (\ref{formule compléments gamma sinus }), since $\mu \in \ZZ$, we have:
\begin{align*}
&\pFq{q+1}{p-1}{a_1,(b_j)_{1 \leq j \leq q}}{(a_j)_{2 \leq j \leq p}}{-\left(\frac{-1}{z}\right)^{\kappa}} \overset{1}{=}   e^{\ii\pi a_1(\kappa+2\mu-2\dd)} \frac{\prod_{j=2}^{p}\Gamma(a_{j})}{\prod_{r=1}^{q}\Gamma(b_{r})} \\
& \frac{\prod_{r=1}^{q} \Gamma(b_r-a_1)}{\prod_{j=2}^{p} \Gamma(a_j-a_1)} z^{\kappa a_1} \pFq{p}{q}{a_1,(1+a_1-a_j)_{2 \leq j \leq p}}{(1+a_1-b_j)_{1 \leq j \leq q}}{-z^{\kappa}}\\
& +\sum_{\ell=1}^{q} e^{\ii\pi b_{\ell}(\kappa+2\mu-2\dd)} \frac{\Gamma(a_1-b_{\ell})}{\Gamma(a_1)}\frac{\prod_{j=2}^{p} \Gamma(a_j)}{\prod_{r=1, r\neq \ell}^{q} \Gamma(b_{r})} \\
&  \frac{\prod_{r=1,r\neq\ell}^{q} \Gamma(b_r-b_{\ell})}{\prod_{j=2}^{p} \Gamma (a_j-b_{\ell})} z^{\kappa b_{\ell}}\pFq{p}{q}{b_{\ell},(1+b_{\ell}-a_j)_{2 \leq j \leq p}}{1+b_{\ell}-a_1,(1+b_{\ell}-b_j)_{1 \leq j \leq q,~j\neq\ell}}{-z^{\kappa}}.
\end{align*}
Finally, setting $b_{q+1}:=a_1$, we have:
\begin{align*}
&\pFq{q+1}{p-1}{(b_j)_{1 \leq j \leq q+1}}{(a_j)_{2 \leq j \leq p}}{-\left(\frac{-1}{z}\right)^{\kappa}} \overset{1}{=} \sum_{\ell=1}^{q+1} e^{\ii\pi b_{\ell}(\kappa+2\mu-2\dd)}\frac{\prod_{j=2}^{p}\Gamma(a_{j})}{\prod_{r=1, r\neq\ell}^{q+1}\Gamma(b_{r})} \\
& \frac{\prod_{r=1,r\neq\ell}^{q+1} \Gamma(b_r-b_{\ell})}{\prod_{j=2}^{p}\Gamma(a_j-b_{\ell})} z^{\kappa b_{\ell}}\pFq{p}{q}{b_{\ell},(1+b_{\ell}-a_j)_{2 \leq j \leq p}}{(1+b_{\ell}-b_j)_{1 \leq j \leq q+1,~j\neq\ell}}{-z^{\kappa}}.
\end{align*}
It suffices to rename $a_p$ as $a_1$ to obtain Theorem \ref{thm 1‑sommation sans répétition} with the notations of the statement.

\begin{ex}
Taking $p=q=1$ in (\ref{cite mu avec tau m K et tau m}), we have $\mu=\left\{
    \begin{array}{ll}
        0  & \mbox{if } \theta_{0} < 0 \\
        -1  & \mbox{if } 0 < \theta_{0}
    \end{array}
\right.$. \\
Then we recover the 1-summation of $\pFq{2}{0}{}{}{}$ (see also §\ref{subssection ex 1F1}):
\begin{align}
\pFq{2}{0}{a,b}{}{\frac{1}{z}} &\overset{1}{=} \frac{\Gamma(b-a)}{\Gamma(b)} e^{\ii\pi a (1+2\mu-2\dd)} z^{a} \pFq{1}{1}{a}{1+a-b}{-z}\nonumber\\
&\quad + \frac{\Gamma(a-b)}{\Gamma(a)} \, e^{\ii\pi b (1+2\mu-2\dd)} z^{b} \pFq{1}{1}{b}{1-a+b}{-z}\\
\text{so that} \quad \pFq{2}{0}{a,1+a-b}{}{\frac{1}{z}} &\overset{1}{=} \frac{\Gamma(1-b)}{\Gamma(a-b+1)} e^{\ii\pi a (1+2\mu-2\dd)} z^{a} \pFq{1}{1}{a}{b}{-z}\nonumber\\
&\quad + \frac{\Gamma(b-1)}{\Gamma(a)} \, e^{\ii\pi (1+a-b) (1+2\mu-2\dd)} z^{1+a-b} \pFq{1}{1}{a-b+1}{2-b}{-z}.
\end{align}
\end{ex}

\chapter{Stokes matrices associated with hypergeometric $E$-functions}

Stokes matrices govern the changes of asymptotic expansion when crossing anti-Stokes directions. In the case of hypergeometric $E$-functions, the asymptotic expansion matrix $M^{\pm}(\dd)$, constructed in Chapter 6, allows us to obtain these Stokes matrices explicitly.
\bigskip

In this chapter, we first provide an explicit formula giving the Stokes matrices $S_{2\dd\pi/\kappa}$ and $S_{(2\dd+1)\pi/\kappa}$ for $\dd \in \ZZ$ in terms of $M^{\pm}(\dd)$ and its inverse; these matrices have already been computed explicitly in Chapters 6 and 7. Then, in the case without repetition, we check a classical result : these matrices are unipotent. This verification relies on non-trivial identities obtained by the residue theorem.

\section{An explicit formula}

We make explicit the Stokes matrices associated with the asymptotic expansion of Theorem \ref{thm DA}, for all anti-Stokes directions. The formula is given in the general case.
\bigskip

With the same notations and hypotheses as in Theorem \ref{thm matrice avec rep}, the anti-Stokes directions are the directions $ \dd \frac{\pi}{\kappa}$:
\begin{align*}
&\bullet \text{ for } \dd \in \ZZ \text{ if } \kappa \text{ is odd}\\
&\bullet \text{ for }  \dd \text{ odd if } \kappa \text{ is even}.
\end{align*}
The Stokes matrices associated with the asymptotic expansion of Theorem \ref{thm DA} are given by:
\begin{align}
S_{2 \dd \frac{\pi}{\kappa}}&= M^{+}\left(\dd\right)\left(M^{-}\left(\dd\right)\right)^{-1}\label{Matrice de Stokes cas général +-}\\
\text{and } \quad S_{(2\dd+1) \frac{\pi}{\kappa}}&=M^{-}\left(\dd+1\right)\left(M^{+}\left(\dd\right)\right)^{-1}. \label{Matrice de Stokes cas général d+1 d}
\end{align}
$\bullet$ In the general case, $M^{\pm}\left(\dd\right)$ is given explicitly in (\ref{MATRICE DA cas général}) and $\left(M^{\pm}\left(\dd\right)\right)^{-1}$ is given explicitly in (\ref{def inv M coeff i}) and (\ref{def inv M coeff p+1+m}).\\
$\bullet$ In the case without repetition, $M^{\pm}\left(\dd\right)$ is given explicitly in (\ref{MATRICE DA cas sans répétition}) and $\left(M^{\pm}\left(\dd\right)\right)^{-1}$ is given explicitly in (\ref{def inv M coeff i sans rep}) and (\ref{def inv M coeff p+1+m sans rep}).

\begin{rem}
By Remark \ref{rem direction de Stokes selon corollaire}, the anti-Stokes directions can change after a change of variable modifying $z$. However, after adapting the initial and final bases, one obtains the same Stokes matrices (for these new directions).
\end{rem}
\bigskip

In the following sections, as expected from the theory, we prove, in the case without repetition, that the Stokes matrices, defined in (\ref{Matrice de Stokes cas général +-}) and (\ref{Matrice de Stokes cas général d+1 d}), are unipotent. Meanwhile, we prove that $S_{(2\dd+1) \frac{\pi}{\kappa}}$ is upper triangular with $1$'s on the diagonal when $\kappa$ is odd (see §8.3.1).
\bigskip

In the process, see (\ref{mu mu- K impair}), (\ref{mu lien mu+ mu-}) and Lemma \ref{lem 2mu+K=0}, we also prove that $\mu$ defined in (\ref{def mu min tau m K}) equals:
\begin{align}
\mu= \begin{cases}
    \frac{-\kappa}{2} & \text{if } \kappa \text{ is even } \\
    \frac{1-\kappa}{2} & \text{if } \kappa \text{ is odd and } \theta_0<0\\
    -\frac{1+\kappa}{2} & \text{if } \kappa \text{ is odd and } \theta_0>0
\end{cases}.
\end{align}
\bigskip

For the proof, we distinguish between three cases according to whether the Stokes matrix is defined in (\ref{Matrice de Stokes cas général +-}) or in (\ref{Matrice de Stokes cas général d+1 d}), and in the latter case according to whether $\kappa$ is even or odd. From now on, we write $\tau_{m,\kappa}^{\pm}$, $\mu^{\pm}$, $D_A^{\pm}, N^{\pm}$, $D_B^{\pm}$, $C_m^{\pm}(\dd)$ with a superscript $\pm$, to mean that we consider these quantities, already defined in (\ref{def tau m kappa}), (\ref{def mu min tau m K}), (\ref{prop factorisation M}) and (\ref{def C m + - sans rep}), when the sign of $\theta_0$ is $+$ or $-$. We know that when $\kappa$ is even these quantities are independent of the sign of $\theta_0$ (see Remark \ref{rem delta ne depend que du signe de theta 0}).
\bigskip

\section{Verification of the unipotence of $S_{2 \dd \frac{\pi}{\kappa}}$}

In this section, we assume there is no repetition. In precise terms, as in Theorem \ref{thm matrice sans rep}, we let $ p \leq q \in \NN,~ \kappa=q-p+1 \in \NN^{*}$. We set $a_1, \ldots, a_p, b_0=1,~b_{1},\ldots, b_{q} \in \QQ \setminus -\NN $ be such that for all $j \in  [\![1,p]\!]$ and for all $\ell \in  [\![1,q]\!]$,~$a_j-b_{\ell} \notin \ZZ$. We also require that for all $i \neq j \in  [\![1,p]\!]$, $a_i-a_j \notin \ZZ$ and that for all $\ell \neq j \in  [\![0,q]\!]$, $b_{\ell}-b_j \notin \ZZ$.
\bigskip

We show that the Stokes matrix $S_{2\dd\pi/\kappa}$, defined in (\ref{Matrice de Stokes cas général +-}), is unipotent, thanks to a residue identity, established in Lemma \ref{lem relation kappa impair} below.
\bigskip

By Remarks \ref{rem delta ne depend que du signe de theta 0} and \ref{rem tau kappa m}, for fixed $\dd$, we have:
\begin{align}
\forall m \in[\![0, \kappa-1]\!], \quad \tau_{m,\kappa}^{+}&=\tau_{m,\kappa}^{-} && \text{if } \kappa \text{ is even} \label{indep du signe si kappa pair}\\
\forall m \in[\![0, \kappa-1]\!], \quad \tau_{m,\kappa}^{+}&= \left\{
    \begin{array}{ll}
        \tau_{m,\kappa}^{-}  & \mbox{if } m \neq m_0 \\
        \tau_{m,\kappa}^{-} - \kappa & \mbox{if } m = m_0
    \end{array}
\right. && \text{if } \kappa=2 \tau_{m_0,\kappa}^{-}+1 \text{ is odd}.\nonumber 
\end{align}

\begin{rem} We recover that $2 \dd \frac{\pi}{\kappa}$ is not an anti-Stokes direction when $\kappa$ is even (see Remark~\ref{rem direction anti-Stokes au chap 4}). This is consistent with the example of Bessel functions §\ref{subsection ex bessel}. If one were to calculate $S_{2 \dd \frac{\pi}{\kappa}}$ nonetheless, one would obtain the identity matrix.
\end{rem}

We assume that $\kappa$ is odd in the rest of this section.

\begin{lem}
\label{lem relation kappa impair}
When $\kappa$ is odd, we have the following two equalities:
\begin{align}
&2\ii\sin\left(\pi \left(\sum_{r=1}^{q} b_r- \sum_{j=1}^{p} a_j \right)\right)=\left(2\ii\right)^{2-\kappa} \sum_{\ell=1}^{q} \frac{\sin(\pi \kappa b_\ell)}{\sin(\pi b_\ell)} \frac{\prod_{j=1}^{p} \sin(\pi (b_{\ell}-a_j))}{\prod_{r=1,r\neq\ell}^{q} \sin(\pi (b_{\ell}-b_r))}\\
&e^{\ii\pi \left(\sum_{r=1}^{q} b_r- \sum_{j=1}^{p} a_j \right)}-e^{-\ii\pi \left(\sum_{r=1}^{q} b_r- \sum_{j=1}^{p} a_j \right)}=\sum_{\ell=1}^{q} \frac{e^{\ii\pi \kappa b_\ell}-e^{-\ii\pi \kappa b_\ell}}{e^{\ii\pi b_\ell}-e^{-\ii\pi b_\ell}} \frac{\prod_{j=1}^{p} e^{\ii\pi (b_{\ell}-a_j)}-e^{-\ii\pi (b_{\ell}-a_j)}}{\prod_{r=1,r\neq\ell}^{q} e^{\ii\pi (b_{\ell}-b_r)}-e^{-\ii\pi (b_{\ell}-b_r)}} 
\label{relation exp pour demo unipotente}
\end{align}
\end{lem}
\begin{dem}
These relations are equivalent to each other by Euler's formula for sine. We prove the second one using the residue theorem. We set:
\begin{align*}
R(z):=\frac{e^{\ii\pi \kappa z}-e^{-\ii\pi \kappa z}}{e^{\ii\pi z}-e^{-\ii\pi z}} \frac{\prod_{j=1}^{p} e^{\ii\pi (z-a_j)}-e^{-\ii\pi (z-a_j)}}{\prod_{r=1}^{q} e^{\ii\pi (z-b_r)}-e^{-\ii\pi (z-b_r)}} 
\end{align*}
Since $\kappa=q-p+1$ is odd, we have:
\begin{align}
R(z+1)=(-1)^{\kappa+p-1-q}R(z)=R(z).
\label{R(z+1)=R(z)}
\end{align}
Moreover, $R$ has only simple poles, which are the $b_{\ell}+k$ for $\ell \in [\![1, q]\!]$ and $k \in \ZZ$. The residues at these poles are:
\begin{align*}
\RES(R,b_{\ell}+k)&=\RES(R,b_{\ell})=\lim\limits_{z \rightarrow b_{\ell}} ((z-b_{\ell})R(z))\\
&=\frac{1}{2\pi\ii}\frac{e^{\ii\pi \kappa b_\ell}-e^{-\ii\pi \kappa b_\ell}}{e^{\ii\pi b_\ell}-e^{-\ii\pi b_\ell}} \frac{\prod_{j=1}^{p} e^{\ii\pi (b_{\ell}-a_j)}-e^{-\ii\pi (b_{\ell}-a_j)}}{\prod_{r=1,r\neq\ell}^{q} e^{\ii\pi (b_{\ell}-b_r)}-e^{-\ii\pi (b_{\ell}-b_r)}}.
\end{align*}
We choose a contour $\gamma_{N}$, positively oriented, rectangular with vertices $(0,\pm \ii N)$ and $(1,\pm \ii N)$ with $N \in \NN$. By the hypotheses on the parameters, this contour avoids the poles. Thus, for all $N \in \NN$, by the residue theorem, we have:
\begin{align}
\int_{\gamma_{N}} R(z) dz &= 2\pi \ii  \sum_{\ell=1}^{q}  \sum_{0<b_{\ell}+k<1} \RES(R,b_{\ell}+k) = 2\pi \ii \sum_{\ell=1}^{q}  \RES(R,b_{\ell}) \nonumber \\
&= \sum_{\ell=1}^{q} \frac{e^{\ii\pi \kappa b_\ell}-e^{-\ii\pi \kappa b_\ell}}{e^{\ii\pi b_\ell}-e^{-\ii\pi b_\ell}} \frac{\prod_{j=1}^{p} e^{\ii\pi (b_{\ell}-a_j)}-e^{-\ii\pi (b_{\ell}-a_j)}}{\prod_{r=1,r\neq\ell}^{q} e^{\ii\pi (b_{\ell}-b_r)}-e^{-\ii\pi (b_{\ell}-b_r)}}. \label{somme résidu pour relation exp}
\end{align}
On the other hand, we have:
\begin{align*}
\int_{\gamma_{N}} R(z) dz &= \int_{0}^{1} R(s-\ii N)-R(s+\ii N) ds +\int_{-N}^{N} R(1+\ii t)-R(\ii t) dt \\
&= \int_{0}^{1} R(s-\ii N)-R(s+\ii N) ds \qquad \text{ by } (\ref{R(z+1)=R(z)}).
\end{align*}
We let $N$ tend to $+\infty$. By definition of $R(z)$, we have for $s \in \left[0,1\right]$ with $z=s+\ii N$:
\begin{align*}
R(s+\ii N)&=e^{-\ii\pi (\kappa-1) z}(1+\underset{N \to +\infty}{\mathcal{O}}\left(e^{-2\pi N}\right)) \frac{\prod_{j=1}^{p} e^{-\ii\pi (z-a_j)}(1+\underset{N \to +\infty}{\mathcal{O}}\left(e^{-2\pi N}\right))}{\prod_{r=1}^{q} e^{-\ii\pi (z-b_r)}(1+\underset{N \to +\infty}{\mathcal{O}}\left(e^{-2\pi N}\right))} \\
&= e^{\ii\pi \left(\sum_{j=1}^{p} a_j-\sum_{r=1}^{q} b_r \right)} (1+\underset{N \to +\infty}{\mathcal{O}}\left(e^{-2\pi N}\right)).
\end{align*}
Here and below the constants implied in the symbols $\underset{N \to +\infty}{\mathcal{O}}$ are uniform in $s \in \left[0,1\right]$.
\bigskip

Since $\kappa=q-p+1$ is odd, changing $z$ to $-z$ and all parameters $a_j$ and $b_r$ to $-a_j$ and $-b_r$, we recover $R(z)$. By this symmetry, we deduce that:
\begin{align*}
R(s-\ii N)= e^{\ii\pi \left(\sum_{r=1}^{q} b_r -\sum_{j=1}^{p} a_j \right)} (1+\underset{N \to +\infty}{\mathcal{O}}\left(e^{-2\pi N}\right)).
\end{align*}
Thus, we obtain:
\begin{align*}
\lim\limits_{N \rightarrow +\infty} \int_{\gamma_{N}} R(z) dz &= \int_{0}^{1} e^{\ii\pi \left(\sum_{r=1}^{q} b_r -\sum_{j=1}^{p} a_j \right)}-e^{\ii\pi \left(\sum_{j=1}^{p} a_j-\sum_{r=1}^{q} b_r \right)} ds\\
&=e^{\ii\pi \left(\sum_{r=1}^{q} b_r -\sum_{j=1}^{p} a_j \right)}-e^{\ii\pi \left(\sum_{j=1}^{p} a_j-\sum_{r=1}^{q} b_r \right)}.
\end{align*}
Combined with (\ref{somme résidu pour relation exp}), this equation yields (\ref{relation exp pour demo unipotente}).
\begin{flushright}
$\blacksquare$
\end{flushright}
\end{dem}

Thanks to this lemma, we can now show that the Stokes matrix $S_{2 \dd \frac{\pi}{\kappa}}$ is unipotent.
\bigskip

\textbf{Proof that $S_{2 \dd \frac{\pi}{\kappa}}$ is unipotent.} Denoting by $m_0$ the integer satisfying $\kappa=2 \tau_{m_0,\kappa}^{-} +1$, by (\ref{def N sans répétition}), the rows of $N^{+}$ are the same as those of $N^{-}$ except for the row $p+1+m_0$. On this row, by (\ref{indep du signe si kappa pair}), we have $(N^{+})_{p+1+m_0,\ell}=e^{-2\ii\pi\kappa b_\ell} (N^{-})_{p+1+m_0,\ell}$; moreover by definition of $m_0$, $(N^{-})_{p+1+m_0,\ell}=-e^{\ii\pi\kappa b_\ell}$. Consequently, for all $j \in[\![1, q+1]\!]$, we have:
\begin{align*}
((N^{+})(N^{-})^{-1})_{p+1+m_0,j}&=\sum_{\ell=0}^{q}(N^{+})_{p+1+m_0,\ell}(N^{-})^{-1}_{\ell,j}\\
&=\sum_{\ell=0}^{q} e^{-2\ii\pi\kappa b_\ell} (N^{-})_{p+1+m_0,\ell}((N^{-})^{-1})_{\ell,j}\\
&=\delta_{p+1+m_0,j}+\sum_{\ell=0}^{q} (e^{-2\ii\pi\kappa b_\ell}-1) (N^{-})_{p+1+m_0,\ell}((N^{-})^{-1})_{\ell,j}\\
&= \delta_{p+1+m_0,j}-\sum_{\ell=0}^{q} (e^{-\ii\pi\kappa b_\ell}-e^{\ii\pi\kappa b_\ell})((N^{-})^{-1})_{\ell,j}\\
&= \delta_{p+1+m_0,j}+2\ii\sum_{\ell=0}^{q} \sin(\pi \kappa b_\ell)((N^{-})^{-1})_{\ell,j}
\end{align*}
Since $b_{0}=0$, we deduce for all $r \in [\![0, q]\!]$ and for all $j \in[\![1, q+1]\!]$:
\begin{align*}
((N^{+})(N^{-})^{-1})_{r,j}= \delta_{r,j}+\delta_{r,p+1+m_0}2\ii\sum_{\ell=1}^{q} \sin(\pi \kappa b_\ell)((N^{-})^{-1})_{\ell,j}.
\end{align*}
Thus, by Property \ref{prop factorisation M}, since we are in the case without repetition and $D_B^{+}=D_B^{-}$, we have for all $i \in [\![1, p]\!]$ and for all $j \in[\![1, q+1]\!]$:
\begin{align*}
(S_{2 \dd \frac{\pi}{\kappa}})_{i,j}&= (M^{+}\left(\dd\right)\left(M^{-}\left(\dd\right)\right)^{-1})_{i,j}\\
&=(D^{+}_A)_{i,i}((N^{+})(N^{-})^{-1})_{i,j}~(D^{-}_A)_{j,j}^{-1}\\
&=\delta_{i,j}
\end{align*}
and for all $m \in[\![0, \kappa-1]\!]$:
\begin{align*}
(S_{2 \dd \frac{\pi}{\kappa}})_{p+1+m,j}&= C^{+}_{m}(\dd)~((N^{+})(N^{-})^{-1})_{p+1+m,j}~(D^{-}_A)_{j,j}^{-1}\\
 &=\begin{cases}
 \frac{C^{+}_{m}(\dd)}{C^{-}_{m}(\dd)}\delta_{p+1+m,j}=\delta_{p+1+m,j}  \qquad \text{ by Remark }\ref{rem simplification delta 0 thm4} &\text{if } m \neq m_0 \\
  \frac{C^{+}_{m}(\dd)}{(D^{-}_A)_{j,j}} \left(\delta_{p+1+m_0,j}+2\ii\sum_{\ell=1}^{q} \sin(\pi \kappa b_\ell)((N^{-})^{-1})_{\ell,j}\right) \quad &\text{if } m = m_0.
  \end{cases}
\end{align*}

To show that $S_{2 \dd \frac{\pi}{\kappa}}$ is unipotent, it therefore suffices to show that $(S_{2 \dd \frac{\pi}{\kappa}})_{p+1+m_0,p+1+m_0}=1$. We will then have that the matrix $S_{2 \dd \frac{\pi}{\kappa}}-I_{q+1}$ has rank $\leq 1$ (because it will have at most one non-zero row) and zero trace, hence is nilpotent.\\
For this, by (\ref{def tau m kappa  sans rep}) and (\ref{indep du signe si kappa pair}), we observe that:
\begin{align}
\kappa = 2 \tau_{m_0,\kappa}^{-}+1 & \implies \tau_{m_0,\kappa}^{-}=\frac{\kappa-1}{2}\nonumber\\
& \implies \tau_{m_0,\kappa}^{-}=\max\limits_{0\leq m \leq \kappa-1}\tau_{m,\kappa}^{-}~ \geq ~ 0 \label{tm0k- >0}\\
\text{and } \quad \tau_{m_0,\kappa}^{+}=\tau_{m_0,\kappa}^{-}-\kappa
& \implies \mu^{+}=\min\limits_{0\leq m \leq \kappa-1}\tau_{m,\kappa}^{+}=\tau_{m_0,\kappa}^{-}-\kappa \nonumber\\
& \implies \mu^{-}=\tau_{m_0,\kappa}^{-}-\kappa+1=\frac{1-\kappa}{2}\label{mu mu- K impair}\\
&\implies \kappa-1-\tau_{m_0,\kappa}^{-}+\mu^{-}=0 \text{ and } \kappa+2\mu^{-}-1=0. \label{relation tm0k-}
\end{align}
Thus, we have:
\begin{align*}
&(S_{2 \dd \frac{\pi}{\kappa}})_{p+1+m_0,p+1+m_0}=\frac{C^{+}_{m_0}(\dd)}{C^{-}_{m_0}(\dd)} \left(1+2\ii\sum_{\ell=1}^{q} \sin(\pi \kappa b_\ell)((N^{-})^{-1})_{\ell,p+1+m_0}\right)\\
&=e^{-2\ii\pi\nu} \Bigg(1-2\ii\sum_{\ell=1}^{q} \sin(\pi \kappa b_\ell) 2\ii e^{-\ii\pi b_{\ell} (\kappa+2\mu^{-})} \frac{\prod_{j=1}^{p} \sin(\pi (b_{\ell}-a_j))}{\prod_{r=0,r\neq\ell}^{q} \sin(\pi (b_{\ell}-b_r))}\\
&\times\Bigg(e^{\ii\pi\left(\sum_{j=1}^{p} a_j - \sum_{r=0}^{q} b_r \right)}\left(2\ii\right)^{-\kappa} e^{\ii\pi b_{\ell}} \Bigg)\Bigg)\quad \text{by Remark \ref{rem simplification delta 0 thm4}, (\ref{N-1 l p+1+m sans répétition}), (\ref{tm0k- >0}), (\ref{relation tm0k-}) and (\ref{premiers bell B0 B1})} \\
&=e^{-2\ii\pi\nu} \left(1-\left(2\ii\right)^{2-\kappa}e^{\ii\pi\left(\sum_{j=1}^{p} a_j - \sum_{r=1}^{q} b_r \right)}\sum_{\ell=1}^{q} \frac{\sin(\pi \kappa b_\ell)}{\sin(\pi b_\ell)} \frac{\prod_{j=1}^{p} \sin(\pi (b_{\ell}-a_j))}{\prod_{r=1,r\neq\ell}^{q} \sin(\pi (b_{\ell}-b_r))}\right) \quad \text{by (\ref{relation tm0k-})}\\
&=e^{-2\ii\pi\nu} \left(1-e^{\ii\pi\left(\sum_{j=1}^{p} a_j - \sum_{r=1}^{q} b_r \right)}\sum_{\ell=1}^{q} \frac{e^{\ii\pi \kappa b_\ell}-e^{-\ii\pi \kappa b_\ell}}{e^{\ii\pi b_\ell}-e^{-\ii\pi b_\ell}} \frac{\prod_{j=1}^{p} e^{\ii\pi (b_{\ell}-a_j)}-e^{-\ii\pi (b_{\ell}-a_j)}}{\prod_{r=1,r\neq\ell}^{q} e^{\ii\pi (b_{\ell}-b_r)}-e^{-\ii\pi (b_{\ell}-b_r)}}\right)\\
&=e^{-2\ii\pi\nu} e^{-2\ii\pi \left(\sum_{r=1}^{q} b_r- \sum_{j=1}^{p} a_j \right)} \qquad \text{by } (\ref{relation exp pour demo unipotente})\\
&=1 \qquad \text{by } (\ref{def nu volk}) \quad \text{since } \kappa \text{ is odd}.
\end{align*}
\begin{flushright}
$\blacksquare$
\end{flushright}

\section{Verification of the unipotence of $S_{(2\dd+1) \frac{\pi}{\kappa}}$}

Recall that we assume there is no repetition. In precise terms, as in Theorem \ref{thm matrice sans rep}, we let $ p \leq q \in \NN,~ \kappa=q-p+1 \in \NN^{*}$. We set $a_1, \ldots, a_p, b_0=1,~b_{1},\ldots, b_{q} \in \QQ \setminus -\NN $ be such that for all $j \in  [\![1,p]\!]$ and for all $\ell \in  [\![1,q]\!]$,~$a_j-b_{\ell} \notin \ZZ$. We also require that for all $i \neq j \in  [\![1,p]\!]$, $a_i-a_j \notin \ZZ$ and that for all $\ell \neq j \in  [\![0,q]\!]$, $b_{\ell}-b_j \notin \ZZ$.
\bigskip

We now treat the second type of Stokes matrices, $S_{(2\dd+1)\pi/\kappa}$, defined in (\ref{Matrice de Stokes cas général d+1 d}). The proof of their unipotence is more technical than the previous one and requires a fine analysis of the permutations of the $\tau_{m,\kappa}^{\pm}$ when $\dd$ is increased by $1$. We distinguish, a little further on, the cases $\kappa$ even and $\kappa$ odd.
\bigskip

First, regardless of the parity of $\kappa$, by Property \ref{prop factorisation M} and Lemma \ref{lem inverse B^l}, we have:
\begin{align}
S_{(2\dd+1) \frac{\pi}{\kappa}}&=M^{-}\left(\dd+1\right)\left(M^{+}\left(\dd\right)\right)^{-1}\nonumber\\
&= D_A^{-}(\dd+1) N^{-}(\dd+1) D_B^{-}(\dd+1) \left(D_B^{+}(\dd)\right)^{-1} \left(N^{+}(\dd)\right)^{-1} \left(D_A^{+}(\dd)\right)^{-1}\nonumber\\
&=D_A^{-}(\dd+1) N^{-}(\dd+1) \begin{pmatrix}
e^{-2\ii\pi b_{0}} & 0 & \cdots & 0 \\
0 & e^{-2\ii\pi b_{1}}& \ddots & \vdots \\
\vdots  & \ddots & \ddots & 0\\
0 & \cdots & 0  & e^{-2\ii\pi b_{q}}
\end{pmatrix} \left(N^{+}(\dd)\right)^{-1} \left(D_A^{+}(\dd)\right)^{-1}. \label{stokes 2ème espèce décomposition}
\end{align}
In what follows, we denote by $\text{diag}(e^{-2\ii\pi b_{\ell}}) \in \mathcal{M}_{q+1}(\CC)$ the diagonal matrix appearing at the center of (\ref{stokes 2ème espèce décomposition}).
\bigskip

Moreover, we have:
\begin{align*}
\tau_m(\dd+1) &\equiv m + \dd + 1  \mod \kappa \nonumber\\
\end{align*}
so that:
\begin{align}
\tau_{m,\kappa}^{\pm}(\dd+1)&= \begin{cases}
    \tau_{m+1,\kappa}^{\pm}(\dd) & \text{if } m < \kappa -1 \\
    \tau_{0,\kappa}^{\pm}(\dd) & \text{if } m = \kappa -1
\end{cases}=:\tau_{m+1[\kappa]}^{\pm}(\dd).
\label{relation tau d+1    tau d}
\end{align}
We deduce that when we add $1$ to $\dd$, the $\tau_{m,\kappa}^{\pm}$ are permuted. Accordingly, $\mu^{\pm}=\min\limits_{0\leq m \leq \kappa-1}\tau_{m,\kappa}^{\pm}$ is independent of $\dd$. Thus, by Remarks \ref{rem delta ne depend que du signe de theta 0} and \ref{rem tau kappa m}, it depends only on the sign $\pm$, and we have:
\begin{align}
\mu^{-}= \begin{cases}
    \mu^{+} & \text{if } \kappa \text{ is even } \\
    \mu^{+}+1 & \text{if } \kappa \text{ is odd.}
\end{cases}
\label{mu lien mu+ mu-}
\end{align}
By (\ref{def N sans répétition}), we therefore have, for all $i \in [\![1, p]\!]$ and for all $\ell \in[\![0, q]\!]$:
\begin{align}
(N^{-}(\dd+1))_{i,\ell}&=(N^{-}(\dd))_{i,\ell}=(N^{+}(\dd))_{i,\ell}
\label{rel N i l d+1}
\end{align}
for all $m \in [\![0,\kappa-2]\!]$ and for all $\ell \in[\![0, q]\!]$:
\begin{align}
(N^{-}(\dd+1))_{p+1+m,\ell} &= (N^{-}(\dd))_{p+1+(m+1),\ell} 
\label{rel N p+1+m}\\
&= (N^{+}(\dd))_{p+1+(m+1),\ell} \qquad \text{except if } \kappa=2 \tau_{m_0,\kappa}^{-} +1 \text{ and } m + 1 = m_0 \nonumber
\end{align}
and, for $m=\kappa-1$ and for all $\ell \in[\![0, q]\!]$:
\begin{align}
(N^{-}(\dd+1))_{p+\kappa,\ell} &= (N^{-}(\dd))_{p+1,\ell} \label{rel N p+K}\\
&=(N^{+}(\dd))_{p+1,\ell} \qquad \text{except if } \kappa=2 \tau_{m_0,\kappa}^{-} +1 \text{ and }  m_0 = 0. \nonumber
\end{align}
By (\ref{N-1 l i sans répétition}), we also have, for all $i \in [\![1, p]\!]$ and for all $\ell \in[\![0, q]\!]$:
\begin{align}
((N^{+}(\dd))^{-1})_{\ell,i} &= ((N^{-}(\dd))^{-1})_{\ell,i}  &&\text{if } \kappa \text{ is even }\label{rel N -1 l i  K pair}\\
   &= e^{-2\ii\pi (a_i-b_{\ell})} ((N^{-}(\dd))^{-1})_{\ell,i}   &&\text{if } \kappa \text{ is odd.} \label{rel N -1 l i  K impair}
\end{align}
\begin{comment}
By (\ref{N-1 l p+1+m sans répétition}), for all $m \in [\![1,\kappa-1]\!]$ and for all $\ell \in[\![0, q]\!]$, we have:
\begin{align*}
((N^{+}(\dd))^{-1})_{\ell,p+1+m}= ((N^{+}(\dd+1))^{-1})_{\ell,p+m}
\end{align*}
and finally for $m=0$ and for all $\ell \in[\![0, q]\!]$, we have:
\begin{align*}
((N^{+}(\dd))^{-1})_{\ell,p+1}= ((N^{+}(\dd+1))^{-1})_{\ell,p+\kappa}.
\end{align*}
\end{comment}
With all these relations, we shall now determine the coefficients of the Stokes matrix $S_{(2\dd+1) \frac{\pi}{\kappa}}$, distinguishing between two cases according to the parity of $\kappa$.

\subsection{Case where $\kappa$ is odd}
We assume that $\kappa$ is odd and denote by $m_0$ the integer satisfying $\kappa=2 \tau_{m_0,\kappa}^{-} +1$.\\
For all $i,j \in [\![1,p]\!]$, we have:
\begin{align}
&\left(N^{-}(\dd+1) \text{diag}(e^{-2\ii\pi b_{\ell}}) \left(N^{+}(\dd)\right)^{-1}\right)_{i,j}\nonumber\\
&=\sum_{\ell=0}^{q} e^{-2\ii\pi b_{\ell}} ~ (N^{-}(\dd))_{i,\ell} ~ e^{-2\ii\pi (a_j-b_{\ell})} ~ ((N^{-}(\dd))^{-1})_{\ell,j}  \qquad \text{by } (\ref{rel N i l d+1})\text{ and } (\ref{rel N -1 l i  K impair})\nonumber\\
&= e^{-2\ii\pi a_i} \delta_{i,j}. \label{unil A}
\end{align}
For all $m \in [\![0,\kappa-2]\!]$, and for all $j \in [\![1,p]\!]$, we have:
\begin{align}
&\left(N^{-}(\dd+1) \text{diag}(e^{-2\ii\pi b_{\ell}}) \left(N^{+}(\dd)\right)^{-1}\right)_{p+1+m,j}\nonumber\\
&=\sum_{\ell=0}^{q} e^{-2\ii\pi b_{\ell}} ~ (N^{-}(\dd+1))_{p+1+m,\ell} ~ e^{-2\ii\pi (a_j-b_{\ell})} ~ ((N^{-}(\dd))^{-1})_{\ell,j} \qquad &&\text{by } (\ref{rel N -1 l i  K impair})\nonumber \\
&= e^{-2\ii\pi a_j} \sum_{\ell=0}^{q} (N^{-}(\dd))_{p+1+m+1,\ell} ~ ((N^{-}(\dd))^{-1})_{\ell,j}  \qquad \qquad &&\text{by } (\ref{rel N p+1+m}) \nonumber\\
&=0.\label{unil B}
\end{align}
Similarly, by (\ref{rel N -1 l i  K impair}) and (\ref{rel N p+K}), for $m=\kappa-1$ and for all $j \in [\![1,p]\!]$, we have:
\begin{align}
\left(N^{-}(\dd+1) \text{diag}(e^{-2\ii\pi b_{\ell}}) \left(N^{+}(\dd)\right)^{-1}\right)_{p+\kappa,j}=0. \label{unil B bis}
\end{align}
For all $m,m' \in [\![0,\kappa-2]\!],~m+1\neq m_0,~$ we have:
\begin{align*}
&\left(N^{-}(\dd+1) \text{diag}(e^{-2\ii\pi b_{\ell}}) \left(N^{+}(\dd)\right)^{-1}\right)_{p+1+m,p+1+m'}\\
&=-\sum_{\ell=0}^{q} e^{-2\ii\pi b_{\ell}} ~ e^{\ii\pi (2 \tau_{m+1,\kappa}^{-}(\dd) +1)  b_{\ell}} ~ ((N^{+}(\dd))^{-1})_{\ell,p+m'+1} \quad \text{by } (\ref{def N sans répétition}) \nonumber\\
&= -\sum_{\ell=0}^{q}  ~ e^{\ii\pi (2 (\tau_{m+1,\kappa}^{+}(\dd) -1)+1)  b_{\ell}} ~ ((N^{+}(\dd))^{-1})_{\ell,p+m'+1}  ~~ \text{ since } m+1\neq m_0 \implies \tau_{m+1,\kappa}^{+}(\dd)=\tau_{m+1,\kappa}^{-}(\dd)\\
&= -\sum_{\ell=0}^{q}  ~ e^{\ii\pi (2 \tau_{m,\kappa}^{+}(\dd) +1)  b_{\ell}} ~ ((N^{+}(\dd))^{-1})_{\ell,p+m'+1}  ~~ \text{   since } m+1\neq m_0 \implies \tau_{m+1,\kappa}^{+}(\dd)=\tau_{m,\kappa}^{+}(\dd)+1\\
&=\sum_{\ell=0}^{q}  ~ (N^{+}(\dd))_{p+m+1,\ell} ~ ((N^{+}(\dd))^{-1})_{\ell,p+m'+1} \quad \text{by } (\ref{def N sans répétition}) \nonumber\\
&=\delta_{m,m'}
\end{align*}
Moreover, for $m+1=m_0$, we have:
\begin{align*}
&\left(N^{-}(\dd+1) \text{diag}(e^{-2\ii\pi b_{\ell}}) \left(N^{+}(\dd)\right)^{-1}\right)_{p+m_0,p+1+m'}\\
&=-\sum_{\ell=0}^{q} e^{-2\ii\pi b_{\ell}} ~ e^{\ii\pi (2 \tau_{m_0,\kappa}^{-}(\dd) +1)  b_{\ell}} ~ ((N^{+}(\dd))^{-1})_{\ell,p+m'+1} \quad \text{by } (\ref{def N sans répétition}) \nonumber \\
&= -\sum_{\ell=0}^{q}  ~ e^{\ii\pi (\kappa-2)  b_{\ell}} ~ ((N^{+}(\dd))^{-1})_{\ell,p+m'+1}  \\
&= -\sum_{\ell=0}^{q}  ~ e^{\ii\pi (2 \tau_{m_0-1,\kappa}^{+}(\dd) +1)  b_{\ell}} ~ ((N^{+}(\dd))^{-1})_{\ell,p+m'+1}  \\
&=\sum_{\ell=0}^{q}  ~ (N^{+}(\dd))_{p+m_0,\ell} ~ ((N^{+}(\dd))^{-1})_{\ell,p+m'+1} \quad \text{by } (\ref{def N sans répétition}) \nonumber\\
&=\delta_{m_0-1,m'}
\end{align*}
By the same method, we obtain for all $m,m' \in [\![0,\kappa-1]\!]$:
\begin{align}
&\left(N^{-}(\dd+1) \text{diag}(e^{-2\ii\pi b_{\ell}}) \left(N^{+}(\dd)\right)^{-1}\right)_{p+1+m,p+1+m'}=\delta_{m,m'}. \label{unil C}
\end{align}
We deduce the coefficients of $S_{(2\dd+1) \frac{\pi}{\kappa}}$. By (\ref{stokes 2ème espèce décomposition}) and Lemma \ref{lem inverse A^i}, Eqns. (\ref{unil A}), (\ref{unil B}), (\ref{unil B bis}) and (\ref{unil C}) yield:\\
For all $i,j \in [\![1,p]\!]$:
\begin{align*}
(S_{(2\dd+1) \frac{\pi}{\kappa}})_{i,j}=\eta_{i}(-a_i,\dd+1) e^{-2\ii\pi a_i} \delta_{i,j} \eta_{j}(-a_j,\dd)^{-1} = \delta_{i,j}
\end{align*}
For all $m \in [\![0,\kappa-1]\!]$, and for all $j \in [\![1,p]\!]$:
\begin{align*}
(S_{(2\dd+1) \frac{\pi}{\kappa}})_{p+1+m,j}=0
\end{align*}
For all $m,m' \in [\![0,\kappa-1]\!]$:
\begin{align*}
(S_{(2\dd+1) \frac{\pi}{\kappa}})_{p+1+m,p+1+m'}&=\frac{C_m^{-}(\dd+1)}{C_m^{+}(\dd)}\delta_{m,m'}=\delta_{m,m'}.
\end{align*}
Indeed, by (\ref{Cm pour unil}), the quotient $\frac{C_m^{-}(\dd+1)}{C_m^{+}(\dd)}$ equals $1$ as soon as 
\begin{align}
\tau_{m,\kappa}^-(\dd+1)=\tau_{m,\kappa}^+(\dd)+1.
\label{fin unil}
\end{align}
This equality follows from (\ref{indep du signe si kappa pair}) and (\ref{relation tau d+1    tau d}):
\begin{itemize}
\item if $m+1[\kappa]\neq m_0$, then $
\tau_{m,\kappa}^-(\dd+1)=\tau_{m+1[\kappa]}^-(\dd)=\tau_{m+1[\kappa]}^+(\dd)=\tau_{m,\kappa}^+(\dd)+1$
\item if $m+1[\kappa]=m_0$, then $m=m_0-1$ if $m_0>0$, and $m=\kappa-1$ if $m_0=0$. In both cases (\ref{fin unil}) holds.
\end{itemize}

Thus, the matrix $S_{(2\dd+1) \frac{\pi}{\kappa}}$ is upper triangular with $1$'s on the diagonal, hence is unipotent.

\subsection{Case where $\kappa$ is even}

We assume that $\kappa$ is even. By (\ref{indep du signe si kappa pair}), the quantities $\tau_{m,\kappa}^{\pm}, \mu^{\pm}, D_A^{\pm}, N^{\pm}, D_B^{\pm}, C_m^{\pm}(\dd)$ do not depend on the sign $\pm$ of $\theta_0$. We may omit the sign $\pm$ in what follows.\\
In this subsection, we denote by $m_0 \in[\![0,\kappa-1]\!]$ the unique index such that:
\begin{align}
\tau_{m+1, \kappa}(\dd) =
\begin{cases}
    \tau_{m,\kappa}(\dd) + 1 & \text{if } m \neq m_0 \\
    \tau_{m,\kappa}(\dd) +1 -\kappa & \text{if } m = m_0
\end{cases}.
\label{m0 cas K pair S2d+1}
\end{align}
\bigskip

We establish four lemmas before proceeding to the proof itself. We will conclude without making explicit all the coefficients of the matrix, thanks to a determinant argument.

\begin{lem}
\label{lem 2mu+K=0}
When $\kappa$ is even, the minimum $\mu = \min\limits_{0\le m\le \kappa-1} \tau_{m,\kappa} $ satisfies $2\mu + \kappa = 0.$
\end{lem}
\begin{dem}
Indeed, when $m$ runs through $\{0,\dots,\kappa-1\}$, the integers $\tau_m$ runs through the same set, so $\frac{\pi}{\kappa}(2\tau_m+1)$ runs through $ \left\{\frac{\pi}{\kappa},\frac{3\pi}{\kappa},\dots,\frac{(2\kappa-1)\pi}{\kappa}\right\}$. \\
If $\kappa$ is even, then we have: $\frac{\pi}{\kappa}(2\tau_m+1)< \pi \iff 2\tau_m+1 < \kappa \iff 2\tau_m+1 \le \kappa -1 \iff \tau_m \le \frac{\kappa}{2}-1$  and $\frac{\pi}{\kappa}(2\tau_m+1) > \pi  \iff \tau_m \ge \frac{\kappa}{2}$. Since $|\theta_0|<\frac{\pi}{\kappa}$, by definition of $\tau_{m,\kappa}$, in (\ref{def tau m kappa}), we deduce:
\begin{align*}
\tau_{m,\kappa} = \begin{cases}
\tau_m, & \text{if } \tau_m \le \frac{\kappa}{2}-1,\\
\tau_m-\kappa, & \text{if } \tau_m \ge \frac{\kappa}{2}.
\end{cases}
\end{align*}
Thus, the minimum $ \mu = \frac{\kappa}{2} - \kappa = -\frac{\kappa}{2}$. Hence, $ 2\mu + \kappa = 0.$
\begin{flushright}
$\blacksquare$
\end{flushright}
\end{dem}

\begin{lem}
\label{lem relation kappa pair}
When $\kappa$ is even, we have the following relation:
\begin{equation}
\sum_{\ell=0}^{q} \frac{e^{-2\ii\pi b_{\ell}}}{\sin(\pi (a_j-b_{\ell}))}
\frac{\prod_{k=1, k\neq i}^{p} \sin(\pi (b_{\ell}-a_k))}{\prod_{r=0,r\neq\ell}^{q} \sin(\pi (b_{\ell}-b_r))}
= \delta_{i,j}\; e^{-2\ii\pi a_i}\,
\frac{\prod_{k=1,k\neq i}^{p} \sin(\pi(a_i-a_k))}{\prod_{r=0}^{q} \sin(\pi(a_i-b_r))}
\label{relation avec residus cas kappa pair}
\end{equation}
\end{lem}

\begin{dem} We use the residue theorem. We set:
\begin{align*}
R(z):=\frac{e^{-2\ii\pi z}}{\sin(\pi (a_j-z))}
\frac{\prod_{k=1, k\neq i}^{p} \sin(\pi (z-a_k))}{\prod_{r=0}^{q} \sin(\pi (z-b_r))}.
\end{align*}
Since $\kappa=q-p+1$ is even, we have:
\begin{align}
R(z+1)=(-1)^{(p-1)-(q+2)}R(z)=R(z).
\label{R(z+1)=R(z) pair}
\end{align}

Moreover, if $i\neq j$, the factor $\sin(\pi(z-a_j))$ of the numerator compensates, up to sign, the factor $\sin(\pi(a_j-z))$ of the denominator, so $R$ has only the simple poles $b_{\ell}+k$, for $\ell\in[\![0,q]\!]$ and $k\in\ZZ$. On the other hand, if $i=j$, then $R$ admits in addition the simple poles $a_j+k$ for $k \in \ZZ$. The residues at these poles are:
\begin{align}
\RES(R,b_{\ell}+k)&=\RES(R,b_{\ell}) =\lim\limits_{z \rightarrow b_{\ell}} ((z-b_{\ell})R(z)) \nonumber\\
&=\frac{1}{\pi}\,\frac{e^{-2\ii\pi b_{\ell}}}{\sin(\pi (a_j-b_{\ell}))}
\frac{\prod_{k=1,k\neq i}^{p} \sin(\pi (b_{\ell}-a_k))}{\prod_{r=0,r\neq\ell}^{q} \sin(\pi (b_{\ell}-b_r))} \label{pour lem res bl}\\
\text{and} \quad \RES(R,a_{j}+k)&=\RES(R,a_{j}) =\lim\limits_{z \rightarrow a_{j}} ((z-a_{j})R(z)) \nonumber \\
&=-\frac{1}{\pi}\,e^{-2\ii\pi a_j}
\frac{\prod_{k=1,k\neq i}^{p} \sin(\pi (a_j-a_k))}{\prod_{r=0}^{q} \sin(\pi (a_j-b_r))}
\qquad (\text{if } i=j). \label{pour lem res ai}
\end{align}

We choose a contour $\gamma_{N}$, positively oriented, rectangular with vertices $(\varepsilon,\pm \ii N)$ and $(1+\varepsilon,\pm \ii N)$ with $N \in \NN$ and $\varepsilon \geq 0$ such that this contour avoids the poles. By the hypotheses on the parameters, each class $a_j+\ZZ$, $b_\ell+\ZZ$ has exactly one representative in the strip $\varepsilon<\RE z<1+\varepsilon$. Thus, for all $N \in \NN$, the residue theorem gives
\begin{align}
\int_{\gamma_{N}} R(z)\,dz = 2\ii\pi\left(\sum_{\ell=0}^{q}\RES(R,b_{\ell})
+\delta_{i,j}\,\RES(R,a_{j})\right).
\label{somme residus cas pair}
\end{align}
On the other hand, by $(\ref{R(z+1)=R(z) pair})$, as in the proof of Lemma \ref{lem relation kappa impair}, the vertical sides cancel, and we obtain:
\begin{align*}
\int_{\gamma_{N}} R(z)\,dz = \int_{\varepsilon}^{1+\varepsilon} R(s-\ii N)-R(s+\ii N)\,ds.
\end{align*}
We let $N$ tend to $+\infty$ in this equality. Indeed, uniformly in $s\in[\varepsilon,1+\varepsilon]$, we have $\sin(\pi(s+\ii N-c))=\frac{\ii}{2}e^{-\ii\pi(s+\ii N-c)}\left(1+\mathcal{O}(e^{-2\pi N})\right)$. Thus, by definition of $R(z)$, counting $p-1$ factors in the numerator and $q+2$ in the denominator, we have:
\begin{align*}
R(s+\ii N)&=2\ii\left(\frac{\ii}{2}\right)^{-\kappa-1}
e^{\ii\pi\left(\sum_{k\neq i} a_k-a_j-\sum_{r=0}^{q} b_r\right)}
e^{\ii\pi \kappa (s+\ii N)}\left(1+\underset{N \to +\infty}{\mathcal{O}}\left(e^{-2\pi N}\right)\right)\\
&=\underset{N \to +\infty}{\mathcal{O}}\left(e^{-\pi \kappa N}\right).
\end{align*}
Similarly, since $\sin(\pi(s-\ii N-c))=-\frac{\ii}{2}e^{\ii\pi(s-\ii N-c)}\left(1+\mathcal{O}(e^{-2\pi N})\right)$, we have:
\begin{align*}
R(s-\ii N)&= -2\ii\left(\frac{-\ii}{2}\right)^{-\kappa-1}
e^{-\ii\pi\left(\sum_{k\neq i} a_k-a_j-\sum_{r=0}^{q} b_r\right)} e^{-\ii\pi(\kappa+4)(s-\ii N)}\left(1+\underset{N \to +\infty}{\mathcal{O}}\left(e^{-2\pi N}\right)\right)\\
&=\underset{N \to +\infty}{\mathcal{O}}\left(e^{-\pi \kappa N}\right).
\end{align*}
Since $\kappa\ge 2$, both terms tend to $0$ uniformly as $N$ tends to $+\infty$, so $\int_{\gamma_{N}} R \to 0$. Accordingly, the right-hand side of $(\ref{somme residus cas pair})$, which does not depend on $N$, is zero. We deduce:
\begin{align}
\sum_{\ell=0}^{q}\RES(R,b_{\ell})=-\,\delta_{i,j}\,\RES(R,a_{j}).
\label{pour lem res =res}
\end{align}
By (\ref{pour lem res bl}) and (\ref{pour lem res ai}), Eq. (\ref{pour lem res =res}) multiplied by $\pi$ yields exactly (\ref{relation avec residus cas kappa pair}).
\begin{flushright}
$\blacksquare$
\end{flushright}
\end{dem}

\begin{lem}
\label{lem pour kappa pair m0 m0}
When $\kappa$ is even, we have the following relation:
\begin{equation}
2\ii \sum_{\ell=0}^{q}  ~ e^{2 \ii\pi \mu b_{\ell}}  \frac{\prod_{j=1}^{p} \sin(\pi (b_{\ell}-a_j))}{\prod_{r=0,r\neq\ell}^{q} \sin(\pi (b_{\ell}-b_r))}
= - \left(\frac{\ii}{2}\right)^{-\kappa}  e^{\ii\pi \left(\sum_{j=1}^{p} a_j -\sum_{r=0}^{q} b_{r} \right)}
\end{equation}
\end{lem}

\begin{dem}
We use the residue theorem by considering the meromorphic function
\begin{align*}
R(z):= e^{2\ii\pi \mu z} \frac{\prod_{j=1}^{p} \sin(\pi (z-a_j))}{\prod_{r=0}^{q} \sin(\pi (z-b_r))}.
\end{align*}
Since $\mu$ is an integer and $\kappa = q-p+1$ is even, we have:
\begin{equation*}
R(z+1)= (-1)^{p-(q+1)} R(z)= R(z).
\end{equation*}

Moreover, $R$ has only simple poles, which are the $b_{\ell}+k$ for $\ell \in [\![0, q]\!]$ and $k \in \ZZ$. The residues at these poles are:
\begin{align*}
\RES(R,b_\ell+k)=\RES(R,b_\ell) &= \lim_{z\to b_\ell} (z-b_\ell) R(z) \\
&= \frac{1}{\pi} e^{2\ii\pi \mu b_\ell}
\frac{\prod_{j=1}^{p} \sin(\pi (b_\ell-a_j))}{\prod_{r=0,r\neq\ell}^{q} \sin(\pi (b_\ell-b_r))}.
\end{align*}

We choose a contour $\gamma_{N}$, positively oriented, rectangular with vertices $(\varepsilon,\pm \ii N)$ and $(1+\varepsilon,\pm \ii N)$ with $N \in \NN$ and $\varepsilon \geq 0$ such that this contour avoids the poles. By the hypotheses on the parameters, each class $a_j+\ZZ$, $b_\ell+\ZZ$ has exactly one representative in the strip $\varepsilon<\RE z<1+\varepsilon$. Thus, for all $N \in \NN$, the residue theorem gives
\begin{equation*}
\int_{\gamma_N} R(z)\,dz = 2\ii\pi \sum_{\ell=0}^q \RES(R,b_\ell).
\end{equation*}

On the other hand, by the periodicity of $R$, as in the proof of Lemma \ref{lem relation kappa impair}, the vertical sides cancel, and we obtain:
\begin{align*}
\int_{\gamma_{N}} R(z)\,dz = \int_{\varepsilon}^{1+\varepsilon} R(s-\ii N)-R(s+\ii N)\,ds.
\end{align*}
We let $N$ tend to $+\infty$ in this equality. Indeed, uniformly in $s\in[\varepsilon,1+\varepsilon]$, we have $\sin(\pi(s+\ii N-c))=\frac{\ii}{2}e^{-\ii\pi(s+\ii N-c)}\left(1+\mathcal{O}(e^{-2\pi N})\right)$. Thus, by definition of $R(z)$, counting $p$ factors in the numerator and $q+1$ in the denominator, and since $2\mu+\kappa=0$, we have:
\begin{align*}
R(s+\ii N)=\left(\frac{\ii}{2}\right)^{-\kappa}
e^{\ii\pi\left(\sum_{j} a_j-\sum_{r=0}^{q} b_r\right)} \left(1+\underset{N \to +\infty}{\mathcal{O}}\left(e^{-2\pi N}\right)\right).
\end{align*}
Similarly, since $\sin(\pi(s-\ii N-c))=-\frac{\ii}{2}e^{\ii\pi(s-\ii N-c)}\left(1+\mathcal{O}(e^{-2\pi N})\right)$, we have
\begin{align*}
R(s-\ii N)=\left(\frac{-\ii}{2}\right)^{-\kappa}
e^{-\ii\pi\left(\sum_{j} a_j-\sum_{r=0}^{q} b_r\right)}e^{\ii\pi(s-\ii N)(2\mu-\kappa)} \left(1+\underset{N \to +\infty}{\mathcal{O}}\left(e^{-2\pi N}\right)\right).
\end{align*}
Since $2\mu-\kappa=-2\kappa \leq 0$, the second term tends uniformly to $0$ as $N$ tends to $+\infty$. We deduce:
\begin{align*}
\int_{\gamma_{N}} R(z)\,dz  \underset{N \rightarrow +\infty}{\longrightarrow} - \left(\frac{\ii}{2}\right)^{-\kappa} e^{\ii\pi\left(\sum_{j} a_j-\sum_{r=0}^{q} b_r\right)}.
\end{align*}
Passing to the limit in the residue theorem, we obtain:
\begin{align*}
- \left(\frac{\ii}{2}\right)^{-\kappa} e^{\ii\pi\left(\sum_{j} a_j-\sum_{r=0}^{q} b_r\right)}=2\ii\pi \sum_{\ell=0}^q \frac{1}{\pi} e^{2\ii\pi \mu b_\ell}
\frac{\prod_{j=1}^{p} \sin(\pi (b_\ell-a_j))}{\prod_{r=0,r\neq\ell}^{q} \sin(\pi (b_\ell-b_r))}.
\end{align*}
\begin{flushright}
$\blacksquare$
\end{flushright}
\end{dem}

\begin{lem}\label{lem analogue kappa pair}
When $\kappa$ is even, for all $j \in [\![1,p]\!]$ and $m \in [\![0,\kappa-1]\!],~ m \neq m_0$, we have the following equality:
\begin{align}
\sum_{\ell=0}^{q} e^{\ii\pi(2\tau_{m+1[\kappa],\kappa}-1)b_\ell}\,\frac{\prod_{k=1}^{p}\sin(\pi(b_\ell-a_k))}{\sin(\pi(a_j-b_\ell))  \prod_{r=0,\,r\ne\ell}^{q}\sin(\pi(b_\ell-b_r))}=0
\label{eq du lemme analogue}
\end{align}
where $\tau_{m+1[\kappa],\kappa} \in \ZZ$ is defined in (\ref{relation tau d+1    tau d}) and (\ref{def tau m kappa}).
\end{lem}
\begin{dem}
Similarly to the previous lemmas, we use the residue theorem by considering the meromorphic function
\begin{align*}
R(z):= e^{\ii\pi(2\tau_{m+1[\kappa],\kappa}-1)z}\, \frac{\prod_{k=1}^{p}\sin(\pi(z-a_k))}     {\sin(\pi(a_j-z))\prod_{r=0}^{q}\sin(\pi(z-b_r))}.
\end{align*}
Since $2\tau_{m+1[\kappa],\kappa}-1$ is odd and $\kappa=q-p+1$ is even, $p-q-2=-\kappa-1$ is odd and we have:
\begin{align*}
R(z+1) = e^{\ii\pi(2\tau_{m+1[\kappa],\kappa}-1)} \frac{(-1)^p}{(-1)^{q+2}} R(z)=(-1)\,(-1)^{p-q-2}R(z)=R(z).
\end{align*}
Moreover, $R$ has only simple poles, which are the $b_\ell+k$, for $\ell\in\intervv{0,q}$ and $k\in\ZZ$. The residues at these poles are:
\begin{align*}
\RES(R,b_\ell+k) &= \RES(R,b_\ell) = \lim_{z\to b_\ell} (z-b_\ell) R(z) \\
&=\frac{1}{\pi}\, e^{\ii\pi(2\tau_{m+1[\kappa],\kappa}-1)b_\ell} \frac{\prod_{k=1}^{p}\sin\!\bigl(\pi(b_\ell-a_k)\bigr)}{\sin(\pi(a_j-b_\ell))\prod_{r=0,\,r\ne\ell}^{q}\sin(\pi(b_\ell-b_r))} .
\end{align*}
With the same contour $\gamma_N$ and the same arguments as in the two previous lemmas, the residue theorem gives
\begin{align*}
\int_{\gamma_N} R(z)\,dz = \int_{\varepsilon}^{1+\varepsilon} \bigl( R(s-\ii N) - R(s+\ii N) \bigr)\,ds =2\ii\pi \sum_{\ell=0}^{q} \RES(R,b_\ell).
\end{align*}
Moreover, for all $c \in \CC$, uniformly in $s \in [\varepsilon,1+\varepsilon]$, we have:
\begin{align*}
&\sin(\pi(s+\ii N - c)) = \frac{\ii}{2}\, e^{-\ii\pi(s+\ii N - c)}\Bigl(1+\underset{N \to +\infty}{\mathcal{O}}(e^{-2\pi N})\Bigr)\\
\text{and} \qquad &\sin(\pi(s-\ii N - c)) = -\frac{\ii}{2}\, e^{\ii\pi(s-\ii N - c)}\Bigl(1+\underset{N \to +\infty}{\mathcal{O}}(e^{-2\pi N})\Bigr).
\end{align*}
By definition of $R(z)$, counting the $p$ factors of the numerator and the $q + 2 = \kappa+p+1$ factors of the denominator, we obtain:
\begin{align}
R(s+\ii N) &= -\left(\frac{\ii}{2}\right)^{-\kappa-1}
e^{\ii\pi(s+\ii N)(2\tau_{m+1[\kappa],\kappa}+\kappa)}
e^{\ii\pi\left(-a_j+\sum_{k=1}^{p} a_k-\sum_{r=0}^{q} b_r\right)}
\left(1+\underset{N \to +\infty}{\mathcal{O}}\left(e^{-2\pi N}\right)\right).
\label{R(s+iN) lem K pair}
\end{align}
Similarly, we obtain:
\begin{align}
R(s-\ii N) &= -\left(\frac{-\ii}{2}\right)^{-\kappa-1}
e^{\ii\pi(s-\ii N)(2\tau_{m+1[\kappa],\kappa}-\kappa-2)}
e^{\ii\pi\left(a_j+\sum_{r=0}^{q} b_r-\sum_{k=1}^{p} a_k\right)}
\left(1+\underset{N \to +\infty}{\mathcal{O}}\left(e^{-2\pi N}\right)\right).
\label{R(s-iN) lem K pair}
\end{align}
By (\ref{m0 cas K pair S2d+1}), Lemma \ref{lem 2mu+K=0}, and since $m \neq m_0$, the integers $\tau_{m+1[\kappa],\kappa}$ satisfy:
\begin{align*}
&\tau_{m+1[\kappa],\kappa} \in \intervv{\mu+1,\mu+\kappa-1}\\
&2\tau_{m+1[\kappa],\kappa} + \kappa \ge 1\\
\text{and }\quad &2\tau_{m+1[\kappa],\kappa} - \kappa -2 \le -4.
\end{align*} 
Accordingly, in (\ref{R(s+iN) lem K pair}), the modulus of the factor depending on $N$ equals
\begin{align*}
\bigl|e^{\ii\pi(s+\ii N)(2\tau_{m+1[\kappa],\kappa}+\kappa)}\bigr| = e^{-\pi N\,(2\tau_{m+1[\kappa],\kappa}+\kappa)} \leq e^{-\pi N},
\end{align*}
while in (\ref{R(s-iN) lem K pair}):
\begin{align*}
\bigl|e^{\ii\pi(s-\ii N)(2\tau_{m+1[\kappa],\kappa}-\kappa-2)}\bigr| = e^{-\pi N\,(\kappa+2-2\tau_{m+1[\kappa],\kappa})} \leq e^{-\pi N}.
\end{align*}
These two decays being uniform in $s \in [\varepsilon,1+\varepsilon]$, we deduce:
\begin{align*}
\int_{\gamma_N} R(z)\,dz
= \int_{\varepsilon}^{1+\varepsilon} \bigl( R(s-\ii N) - R(s+\ii N) \bigr)\,ds
\underset{N\to+\infty}{\longrightarrow} 0.
\end{align*}
Passing to the limit, the residue theorem therefore gives:
\begin{align*}
2\ii\pi\sum_{\ell=0}^{q}\RES(R,b_\ell)=0.
\end{align*}
This equality multiplied by $1/2\ii$ yields exactly (\ref{eq du lemme analogue}).
\begin{flushright}
$\blacksquare$
\end{flushright}
\end{dem}

Thanks to these four lemmas, we can now show that the Stokes matrix $S_{(2 \dd+1) \frac{\pi}{\kappa}}$ is unipotent when $\kappa$ is even.
\bigskip

\textbf{Proof that $S_{(2 \dd +1) \frac{\pi}{\kappa}}$ is unipotent.} We denote by $m_0 \in[\![0,\kappa-1]\!]$ the unique index such that:
\begin{align*}
\tau_{m+1, \kappa}(\dd) =
\begin{cases}
    \tau_{m,\kappa}(\dd) + 1 & \text{if } m \neq m_0 \\
    \tau_{m,\kappa}(\dd) +1 -\kappa & \text{if } m = m_0
\end{cases}.
\end{align*}
By (\ref{relation tau d+1    tau d}), we then note that: 
\begin{align}
&\tau_{m_0, \kappa}(\dd+1)=\tau_{m_0+1[\kappa]}(\dd) = \tau_{m_0, \kappa}(\dd) +1 -\kappa = \mu \nonumber \\
\text{so that } \qquad &\tau_{m_0, \kappa}(\dd) +1 -\kappa - \mu  = 0 \quad \text{ and } \quad \tau_{m_0, \kappa}(\dd) \ge 0. \label{relation m_0 cas kappa pair}
\end{align}
\bigskip

We resume the computation stopped at (\ref{stokes 2ème espèce décomposition}).\\
For all $i,j \in [\![1,p]\!]$, since $2\mu^{\pm}+\kappa=0$ by Lemma \ref{lem 2mu+K=0}, we have:
\begin{align}
&\left(N^{-}(\dd+1) \text{diag}(e^{-2\ii\pi b_{\ell}}) \left(N^{+}(\dd)\right)^{-1}\right)_{i,j} \nonumber\\
&=\sum_{\ell=0}^{q} e^{-2\ii\pi b_{\ell}} ~ (N^{-}(\dd))_{i,\ell} ~ ((N^{-}(\dd))^{-1})_{\ell,j} \quad \text{by } (\ref{rel N i l d+1}) \text{ and } (\ref{rel N -1 l i  K pair}) \nonumber\\
&= \sum_{\ell=0}^{q} e^{-2\ii\pi b_{\ell}} e^{\ii\pi (a_j-b_{\ell})(\kappa+2\mu^{-})}\frac{\sin(\pi a_i)}{\sin(\pi a_j)}\frac{\prod_{r=0, r\neq \ell}^{q} \sin(\pi (a_j-b_{r}))}{\prod_{k=1, k\neq j}^{p} \sin(\pi (a_j-a_k))} \frac{\prod_{k=1, k\neq i}^{p} \sin(\pi (b_{\ell}-a_k))}{\prod_{r=0,r\neq\ell}^{q} \sin(\pi (b_{\ell}-b_r))}\quad \text{by } (\ref{N-1 l i sans répétition}) \nonumber\\
&=\frac{\sin(\pi a_i)}{\sin(\pi a_j)}\frac{\prod_{r=0}^{q} \sin(\pi (a_j-b_{r}))}{\prod_{k=1, k\neq j}^{p} \sin(\pi (a_j-a_k))} \sum_{\ell=0}^{q} \frac{e^{-2\ii\pi b_{\ell}}}{\sin(\pi (a_j-b_{\ell}))}  \frac{\prod_{k=1, k\neq i}^{p} \sin(\pi (b_{\ell}-a_k))}{\prod_{r=0,r\neq\ell}^{q} \sin(\pi (b_{\ell}-b_r))}\nonumber\\
&= e^{-2\ii\pi a_i} \delta_{i,j} \quad \text{by Lemma } \ref{lem relation kappa pair}. \label{unil D}
\end{align}

For all $m \in [\![0,\kappa-1]\!],~ m \ne m_0$, and for all $j \in [\![1,p]\!]$, we have:
\begin{align}
&\left(N^{-}(\dd+1) \text{diag}(e^{-2\ii\pi b_{\ell}}) \left(N^{+}(\dd)\right)^{-1}\right)_{p+1+m,j}\nonumber\\
&=\sum_{\ell=0}^{q} e^{-2\ii\pi b_{\ell}} ~ (N(\dd+1))_{p+1+m,\ell} ~ ((N(\dd))^{-1})_{\ell,j}  \nonumber\\
&=-\sum_{\ell=0}^{q} e^{-2\ii\pi b_{\ell}} ~ e^{\ii\pi (2 \tau_{m,\kappa}(\dd+1) +1)  b_{\ell}} ~ ((N(\dd))^{-1})_{\ell,j} \quad \text{by } (\ref{def N sans répétition}) \nonumber\\
&=-\sum_{\ell=0}^{q} ~ e^{\ii\pi (2 \tau_{m+1[\kappa], \kappa}(\dd)-1)  b_{\ell}} ~ ((N(\dd))^{-1})_{\ell,j}  \quad \text{by } (\ref{relation tau d+1    tau d})\nonumber\\
&=0 \qquad \text{ by } (\ref{N-1 l i sans répétition}) \text{ and Lemma } \ref{lem analogue kappa pair}.\label{unil E}
\end{align}

Finally, for all $m,m' \in [\![0,\kappa-1]\!],~  m \neq m_0,$ we have:
\begin{align}
&\left(N^{-}(\dd+1) \text{diag}(e^{-2\ii\pi b_{\ell}}) \left(N^{+}(\dd)\right)^{-1}\right)_{p+1+m,p+1+m'}\nonumber\\
&=-\sum_{\ell=0}^{q} e^{-2\ii\pi b_{\ell}} ~ e^{\ii\pi (2 \tau_{m,\kappa}(\dd+1) +1)  b_{\ell}} ~ ((N(\dd))^{-1})_{\ell,p+m'+1} \quad \text{by } (\ref{def N sans répétition}) \nonumber \\
&= -\sum_{\ell=0}^{q}  ~ e^{\ii\pi (2 (\tau_{m+1[\kappa]}(\dd) -1)+1)  b_{\ell}} ~ ((N(\dd))^{-1})_{\ell,p+m'+1} \nonumber\\
&=\sum_{\ell=0}^{q}  ~ (N(\dd))_{p+m+1,\ell} ~ ((N(\dd))^{-1})_{\ell,p+m'+1}  \qquad \text{since } \tau_{m+1[\kappa]}(\dd)=\tau_{m,\kappa}(\dd)+1 \nonumber\\
&=\delta_{m,m'} \label{unil F}
\end{align}
and for $m=m'=m_0$, we have:
\begin{align*}
&\left(N^{-}(\dd+1) \text{diag}(e^{-2\ii\pi b_{\ell}}) \left(N^{+}(\dd)\right)^{-1}\right)_{p+1+m,p+1+m'}\\
&=-\sum_{\ell=0}^{q} e^{-2\ii\pi b_{\ell}} ~ e^{\ii\pi (2 \tau_{m_0, \kappa}(\dd+1) +1)  b_{\ell}} ~ ((N(\dd))^{-1})_{\ell,p+m_0+1} \quad \text{by } (\ref{def N sans répétition}) \nonumber \\
&= -\sum_{\ell=0}^{q}  ~ e^{\ii\pi (2 \mu-1)  b_{\ell}} ~ ((N(\dd))^{-1})_{\ell,p+m_0+1} \quad \text{by } (\ref{relation tau d+1    tau d}) \text{ and } (\ref{relation m_0 cas kappa pair})\\
&= \sum_{\ell=0}^{q}  ~ e^{\ii\pi (2 \mu-1)  b_{\ell}} 2\ii \frac{\prod_{j=1}^{p} \sin(\pi (b_{\ell}-a_j))}{\prod_{r=0,r\neq\ell}^{q} \sin(\pi (b_{\ell}-b_r))} e^{\ii\pi \left(\sum_{j=1}^{p} a_j -\sum_{r=0}^{q} b_r \right)}\left(2\ii\right)^{-\kappa} e^{\ii\pi b_{\ell}} \quad \text{by } (\ref{N-1 l p+1+m sans répétition}) \text{ and } (\ref{relation m_0 cas kappa pair})\\
&= (2\ii)^{1-\kappa} e^{\ii\pi \left(\sum_{j=1}^{p} a_j -\sum_{r=0}^{q} b_r \right)} \sum_{\ell=0}^{q}  ~ e^{2 \ii\pi \mu b_{\ell}}  \frac{\prod_{j=1}^{p} \sin(\pi (b_{\ell}-a_j))}{\prod_{r=0,r\neq\ell}^{q} \sin(\pi (b_{\ell}-b_r))}.
\end{align*}

Finally, by Lemma \ref{lem pour kappa pair m0 m0}, we obtain:
\begin{align}
\left(N^{-}(\dd+1) \text{diag}(e^{-2\ii\pi b_{\ell}}) \left(N^{+}(\dd)\right)^{-1}\right)_{p+1+m_0,p+1+m_0}&= -(2\ii)^{-\kappa} e^{2\ii\pi \left(\sum_{j=1}^{p} a_j -\sum_{\ell=0}^{q} b_{\ell} \right)}\left(\frac{\ii}{2}\right)^{-\kappa} \nonumber\\
&=-e^{2\ii\pi\left(\sum_{j=1}^{p} a_j -\sum_{\ell=0}^{q} b_{\ell}\right)}. \label{unil G} 
\end{align}

As in the case $\kappa$ odd, we deduce certain coefficients of $S_{(2\dd+1) \frac{\pi}{\kappa}}$.\\
By (\ref{stokes 2ème espèce décomposition}) and Lemma \ref{lem inverse A^i}, Eqns. (\ref{unil D}), (\ref{unil E}), (\ref{unil F}) and (\ref{unil G}) yield:\\
For all $i,j \in [\![1,p]\!]$:
\begin{align}
(S_{(2\dd+1) \frac{\pi}{\kappa}})_{i,j}=\eta_{i}(-a_i,\dd+1) e^{-2\ii\pi a_i} \delta_{i,j} \eta_{j}(-a_j,\dd)^{-1} = \delta_{i,j}
\label{eq 1 S2d+1}
\end{align}
For all $m \in [\![0,\kappa-1]\!],~ m \ne m_0$, and for all $j \in [\![1,p]\!]$:
\begin{align}
(S_{(2\dd+1) \frac{\pi}{\kappa}})_{p+1+m,j}=0
\label{eq 2 S2d+1}
\end{align}
Finally, for all $m,m' \in [\![0,\kappa-1]\!],~ m \neq m_0$, by Remark \ref{rem simplification delta 0 thm4}:
\begin{align}
(S_{(2\dd+1) \frac{\pi}{\kappa}})_{p+1+m,p+1+m'}&=\frac{C_m(\dd+1)}{C_m(\dd)} \delta_{m,m'}=\delta_{m,m'}
\label{eq 3 S2d+1}
\end{align}
and for $m=m'=m_0$:
\begin{align}
(S_{(2\dd+1) \frac{\pi}{\kappa}})_{p+1+m_0,p+1+m_0}&=\frac{-C_{m_0}(\dd+1)}{C_{m_0}(\dd)} e^{2\ii\pi\left(\sum_{j=1}^{p} a_j -\sum_{\ell=0}^{q} b_{\ell}\right)}=1.
\label{eq 4 S2d+1}
\end{align}

On the other hand, the row $p+1+m_0$ of the lower-left block of $S_{(2\dd+1) \frac{\pi}{\kappa}}$ is not necessarily zero, and the upper-right block has not been made explicit. We will see that these missing coefficients do not prevent us from reaching a conclusion.
\bigskip

We set
$$S:=S_{(2\dd+1)\frac{\pi}{\kappa}},
\qquad
S^{*}:=\bigl(S_{i,p+1+m}\bigr)_{\substack{1\le i\le p\\0\le m\le\kappa-1}},
\qquad
w_j:= \begin{cases}
    (S)_{p+1+m_0,j}  & \text{if } j\ne p+1+m_0 \\
    0 & \text{if } j = p+1+m_0
\end{cases}$$
in order to write, by (\ref{eq 1 S2d+1}), (\ref{eq 2 S2d+1}), (\ref{eq 3 S2d+1}) and (\ref{eq 4 S2d+1}), the matrix $S$ in the form
\begin{equation}
\label{structure S kappa pair corrigee}
S=\mathrm{Id}_{q+1}+\begin{pmatrix}
0 & S^{*}\\
0 & 0
\end{pmatrix}+e_{p+1+m_0}(w_1,\dots,w_{q+1})
\end{equation}
where $e_{p+1+m_0}$ is the $(p+1+m_0)$-th vector of the canonical basis of $\CC^{q+1}$.
\bigskip

We set
\begin{align*}
N_{0}:=S-\mathrm{Id}_{q+1},\qquad A:=\begin{pmatrix}
0 & S^{*}\\
0 & 0
\end{pmatrix}, \qquad u:=e_{p+1+m_0},\\
v^{\top}:= (w_1,\dots,w_{q+1}),\qquad \lambda:=v^{\top}A u = \sum_{j=1}^{p}w_j S^{*}_{j,m_0+1}.
\end{align*} 
We then have
\begin{align}
A^2=0,
\qquad \text{and} \qquad
v^{\top}u=w_{p+1+m_0}=0
\label{A2=0 vu=0}
\end{align}
and by (\ref{structure S kappa pair corrigee}), we can write
$$N_{0}=A+uv^{\top}.$$
This gives
\begin{align*}
N_{0}^2&=\left(A+uv^{\top}\right)\left(A+uv^{\top}\right)\\
&=A^2+Auv^{\top}+uv^{\top}A+u(v^{\top}u)v^{\top}\\
&=Auv^{\top}+uv^{\top}A.
\end{align*}
Then, using again (\ref{A2=0 vu=0}),
\begin{align*}
N_{0}^4&=\left(Auv^{\top}+uv^{\top}A\right)\left(Auv^{\top}+uv^{\top}A\right)\\
&=Au(v^{\top}Au)v^{\top}+Au(v^{\top}u)v^{\top}A+uv^{\top}A^2uv^{\top}+u(v^{\top}Au)v^{\top}A\\
&=\lambda \left(Auv^{\top}+uv^{\top}A\right)\\
&=\lambda N_{0}^2.
\end{align*}
Thus the polynomial $Y^4-\lambda Y^2=Y^2(Y^2-\lambda)$ annihilates $N_{0}$. Consequently, the eigenvalues of $N_{0}$ are contained in $\{0,\sqrt{\lambda},-\sqrt{\lambda}\}$. And since $\operatorname{tr}(N_{0})=0$ and $\operatorname{tr}(N_{0}^2)=\operatorname{tr}(Au\,v^{\top})+\operatorname{tr}(u\,v^{\top}A)=2v^{\top}Au=2\lambda$, it follows that the possible non-zero eigenvalues $+\sqrt{\lambda}$ and $-\sqrt{\lambda}$ each have multiplicity $1$. Thus, we have:
\begin{align}
\det(S)=\det(\mathrm{Id}_{q+1}+N_{0})
=(1+\sqrt{\lambda})(1-\sqrt{\lambda})
=1-\lambda.
\label{equivalent pour det(S)}
\end{align}
We deduce that
$$ S\text{ is unipotent} \iff \lambda=0 \iff \det(S)=1.$$

We show that $\det(S)=1$ thanks to the factorization (\ref{stokes 2ème espèce décomposition}). We have:
$$ \det(S) = \frac{\det D_A(\dd+1)}{\det D_A(\dd)}\frac{\det N(\dd+1)}{\det N(\dd)} \det\begin{pmatrix}e^{-2\ii\pi b_{0}} & 0 & \cdots & 0 \\
0 & e^{-2\ii\pi b_{1}}& \ddots & \vdots \\
\vdots  & \ddots & \ddots & 0\\
0 & \cdots & 0  & e^{-2\ii\pi b_{q}}
\end{pmatrix}.$$
Now the cyclic permutation of the last $\kappa$ rows gives $N(\dd+1)=P\,N(\dd)$ where $P$ is a cyclic permutation matrix; it satisfies $\det(P)=(-1)^{\kappa-1}=-1$ since $\kappa$ is even. Thus
$$\frac{\det N(\dd+1)}{\det N(\dd)}=-1.$$
Moreover, by (\ref{def C m sans rep}), (\ref{def eta s d}) and (\ref{factorisation de M(d) en 3 matrices}), we have:
$$ \frac{\eta_i(-a_i,\dd+1)}{\eta_i(-a_i,\dd)}=e^{2\ii\pi a_i} \qquad(1\le i\le p),$$
and
$$\frac{C_m(\dd+1)}{C_m(\dd)}=1\quad(m\neq m_0),\qquad \frac{C_{m_0}(\dd+1)}{C_{m_0}(\dd)}=-e^{-2\ii\pi\left(\sum_{j=1}^{p}a_j-\sum_{\ell=0}^{q}b_{\ell}\right)}.$$
Combining all this, we obtain
\begin{align*}
\det(S)=e^{2\ii\pi\sum_{i=1}^{p}a_i}\left(-e^{-2\ii\pi\left(\sum_{j=1}^{p}a_j-\sum_{\ell=0}^{q}b_{\ell}\right)}\right) (-1) e^{-2\ii\pi\sum_{\ell=0}^{q}b_{\ell}}=1.
\end{align*}

By (\ref{equivalent pour det(S)}), we therefore have $1-\lambda=1$, that is $\lambda=0$. Accordingly $N_{0}^4=0$, and $S_{(2\dd+1)\frac{\pi}{\kappa}}=\mathrm{Id}_{q+1}+N_{0}$ is unipotent.
\begin{flushright}
$\blacksquare$
\end{flushright}

\bibliographystyle{smfalpha}
\bibliography{bibliopFq.bib}

\end{document}